\documentclass[11pt,a4paper]{article}
\usepackage[utf8]{inputenc}
\usepackage[T1]{fontenc}
\usepackage{lmodern}
\usepackage[english]{babel}
\usepackage[margin=25mm,headheight=15pt,headsep=6mm,footskip=11mm]{geometry}
\usepackage{amsmath,amssymb,amsthm,mathtools,microtype}
\usepackage{array,booktabs,ragged2e,tikz,fancyhdr}
\newcolumntype{L}[1]{>{\RaggedRight\arraybackslash}p{#1}}
\definecolor{navy}{HTML}{183E58}
\definecolor{teal}{HTML}{007872}
\definecolor{rust}{HTML}{A04426}
\colorlet{ink}{navy}
\usepackage[colorlinks=true,linkcolor=navy,citecolor=navy,urlcolor=teal,
  bookmarksnumbered=true,bookmarksopen=true,bookmarksopenlevel=1,
  bookmarksdepth=3,pdfdisplaydoctitle=true]{hyperref}
\hypersetup{pdftitle={Theory and applications of Hardy-space resultants},
  pdfauthor={Henning Wunderlich},
  pdfsubject={Block Toeplitz operators, determinant lines and their applications}}
\renewcommand{\sectionmark}[1]{}
\renewcommand{\subsectionmark}[1]{}
\newcommand{\lawref}[2]{\hyperref[ap:law:#1:#2]{#2}}
\newcommand{\running}[1]{\markboth{#1}{#1}}

\newcommand{\topic}[1]{\subsubsection*{#1}}
\allowdisplaybreaks[1]
\numberwithin{equation}{subsection}
\newtheorem{theorem}{Theorem}[subsection]
\newtheorem{lemma}[theorem]{Lemma}
\newtheorem{corollary}[theorem]{Corollary}
\newtheorem{proposition}[theorem]{Proposition}
\theoremstyle{remark}
\newtheorem{remark}[theorem]{Remark}
\newtheorem{example}[theorem]{Example}
\theoremstyle{definition}
\newtheorem{definition}[theorem]{Definition}
\newtheorem{resultantdefinition}{Definition}[subsection]

\newcommand{\D}{\mathbb D}
\newcommand{\T}{\mathbb T}
\newcommand{\C}{\mathbb C}
\newcommand{\R}{\mathbb R}
\newcommand{\HH}{H^2}
\newcommand{\Hinf}{H^\infty}
\newcommand{\E}{\mathcal E}
\newcommand{\Nm}{\mathcal N}
\newcommand{\fd}{\det_{\!F}}
\newcommand{\norm}[1]{\lVert #1\rVert}
\DeclareMathOperator{\ord}{ord}
\DeclareMathOperator{\ind}{ind}
\DeclareMathOperator{\ran}{ran}
\DeclareMathOperator{\coker}{coker}
\DeclareMathOperator{\codim}{codim}
\DeclareMathOperator{\rank}{rank}
\DeclareMathOperator{\diag}{diag}
\DeclareMathOperator{\Res}{Res}
\DeclareMathOperator{\Disc}{Disc}
\DeclareMathOperator{\tr}{tr}
\newcommand{\dd}{\,\mathrm d}
\newcommand{\Hh}{\mathcal H}

\newcommand{\spec}{\sigma}
\newcommand{\re}{\operatorname{Re}}
\newcommand{\ip}[2]{\langle #1,#2\rangle}
\newcommand{\diagrow}[2]{\mathsf T_{#1,#2}}
\newcommand{\nf}{\mathfrak d}
\newcommand{\RH}{\mathrm{RH}}
\newcommand{\RR}{\mathcal R}
\newcommand{\EE}{\mathcal E}

\title{\textbf{Theory and applications of Hardy-space resultants}}
\author{Henning Wunderlich\thanks{Offenbach, Germany.
E-mail: \href{mailto:HenningWunderlich@t-online.de}{\texttt{HenningWunderlich@t-online.de}}}}
\date{}
\begin{document}
\maketitle
\begin{abstract}
The classical resultant detects whether two polynomials have a common root.
We extend this test to functions in the Hardy space $H^2$ of the unit disk by replacing the Sylvester matrix with a block Toeplitz operator.
For $0<r<1$, the operator for $f(r\,\cdot)$ and $g(r\,\cdot)$ is surjective exactly when $f$ and $g$ have no common zero in $|z|\le r$.
We determine which classical properties carry over and show how to recover common zeros and their multiplicities from a growing sequence of Taylor coefficient matrices.
Applications range from detecting repeated eigenvalues to estimating the cost of observing heat flow with a single sensor.
We also use Hardy resultant theory to rederive the known finite-radius Jensen criterion for the Riemann hypothesis.
\end{abstract}

\medskip
{\small\noindent\textbf{Keywords.} Resultants, Hardy spaces, block Toeplitz matrices, Fredholm determinants, inner functions, singular values, Riemann hypothesis.\par
\smallskip\noindent\textbf{2020 Mathematics Subject Classification.} Primary 47B35, Secondary 30H10, 47A53, 13P15, 11M26.\par}

\running{Contents}
\pdfbookmark[1]{Contents}{contents}
\begingroup
\fontsize{10pt}{10.25pt}\selectfont
\tableofcontents
\clearpage
\endgroup

\begingroup
\linespread{1.00}\selectfont
\section{Introduction}\label{intro}
\running{Introduction}

How can we tell from the Taylor coefficients of two functions
whether they vanish at the same point? One reason to ask is that
a collision of eigenvalues can change the behavior of a dynamical
system. If its characteristic polynomial is $p$, a collision
produces a multiple root, hence a common zero of $p$ and its
derivative $p'$. Often only roots in a specified region matter.
For a differential equation the characteristic function may
even have infinitely many terms. We want a test that still works
in this setting and tells us where the common zeros are and how
many times to count them.

\paragraph{What the polynomial resultant tests.}
For polynomials $f,g$ of positive degrees $m,n$ over $\C$,
consider the map
\[
 (u,v)\longmapsto fu+gv,\qquad \deg u<n,\quad \deg v<m.
\]
Both the input and the output of degree less than $m+n$ have
$m+n$ coefficients. In descending powers, with the $u$ coefficients
first, the matrix of this map is the Sylvester matrix. Its
determinant is the resultant. A common root forces every output
to vanish there, so we cannot obtain $1$. Conversely, if there
is no common root, $f$ is invertible modulo $g$. For any target
$h$ of degree less than $m+n$, take $u$ to be the remainder of
$hf^{-1}$ modulo $g$ and set $v=(h-fu)/g$. Both degree bounds
hold. Thus a nonzero determinant, absence of common roots and
surjectivity (the ability to reach every target) are equivalent.

\paragraph{Why the disk changes the question.}
The Hardy space $H^2(\D)$ on the unit disk $\D=\{z\in\C:|z|<1\}$
consists of analytic functions $f(z)=\sum_{j\ge0}a_jz^j$ with
$\sum_{j\ge0}|a_j|^2<\infty$. Let $g(z)=\sum_{j\ge0}b_jz^j$
also belong to $H^2$, and suppose at least one of $f,g$ is
nonzero. Our \emph{Hardy-space resultant operator} is
$\mathsf T_{f,g}(u,v)=fu+gv$ on all pairs $u,v\in H^2$ for
which the sum belongs to $H^2$. Products of two $H^2$ functions
need not belong to $H^2$. For bounded analytic $f,g$, written
$f,g\in H^\infty$, every input is allowed. By
Definition~\ref{th:resultant:def} the Hardy-space resultant
\emph{vanishes} precisely when the operator fails to be onto.

A common zero still prevents us from producing $1$. But take
$f=g=1-z$. Neither function vanishes in $\D$, yet producing
$1$ requires $u+v=1/(1-z)$, whose coefficients are all one.
Thus even for polynomials the absence of common zeros
\emph{inside the disk} does not imply surjectivity on $H^2$.
On every smaller disk, however, multiplication by $1-rz$ has
the bounded inverse $1/(1-rz)$. We must distinguish surjectivity
of the original operator from that of each dilation
$\mathsf T^{(r)}_{f,g}=\mathsf T_{f(r\,\cdot),g(r\,\cdot)}$.

\paragraph{The matrix of Taylor coefficients.}
The coefficient of $z^i$ in the output is
$\sum_{j=0}^i(a_{i-j}u_j+b_{i-j}v_j)$.
Group the input coefficients in pairs $(u_j,v_j)$ and set
$C_j=[a_j\ b_j]$. The first $N$ output coefficients are given by
\[
 A_N=\begin{bmatrix}
 C_0 & 0 & \cdots & 0\\
 C_1 & C_0 & \ddots & \vdots\\
 \vdots & \ddots & \ddots & 0\\
 C_{N-1}&\cdots&C_1&C_0
 \end{bmatrix},
 \qquad G_N(f,g)=A_NA_N^* .
\]
The blocks are constant on diagonals. Thus $A_N$ is the first
$N$ block rows and columns of an infinite \emph{block Toeplitz}
matrix. It has $N$ rows and $2N$ scalar columns. Its row Gram
matrix $G_N$ is square, and $*$ denotes conjugate transpose.
The least eigenvalue of $G_N$ is the minimum of $\|A_N^*v\|^2$
over unit vectors $v$. It measures how close the rows are to
linear dependence. Its square root is the least singular value of
$A_N$ in the list of $N$ square roots of Gram eigenvalues.

Take $f=g=z-a$ with $0<|a|<1$. Multiplication by $z-a$ on the
first $N$ coefficients has matrix $L_N$ with diagonal $-a$,
ones immediately below it and zeros elsewhere. Hence
\[
 G_N=2L_NL_N^*,\qquad \det G_N=2^N|a|^{2N}.
\]
The determinant can grow without bound despite the common zero.
Evaluation at $a$ shows where to look for evidence of that zero.
For $v_N=(1,\bar a,\ldots,\bar a^{N-1})^t$, only the last entry
of $L_N^*v_N$ survives, and it equals $-\bar a^N$. Consequently
\[
 \lambda_{\min}(G_N)\le\frac{v_N^*G_Nv_N}{v_N^*v_N}
 =\frac{2|a|^{2N}}{1+|a|^2+\cdots+|a|^{2N-2}}.
\]
The exponential rate in this bound records the distance of the zero from
the origin.

\paragraph{Three conclusions of Section~\ref{theory}.}
First, call $0<r<1$ \emph{regular} if there is no common zero
on $|z|=r$. Fix such an $r$. At a common
zero $b$ write $\mu(b)$ for the smaller order of vanishing,
using order $+\infty$ for the identically zero function.
Corollary~\ref{th:sp:angles} gives, for all sufficiently large $N$,
\[
 \#\{\text{eigenvalues of }G_N(f,g)\text{ below }r^{2N}\}
                   =\sum_{|b|<r}\mu(b),
\]
where both sides count multiplicities. The cutoff depends on
the functions. For any proposed $N$, the pairs $(1,1)$ and
$(1-(z/b)^N,1-(z/b)^N)$ with $0<|b|<r$ give the same $A_N$
and different answers.

A common zero at the origin gives exact zero eigenvalues once
$N$ is large enough. Two simple common zeros of modulus $\rho>0$
give two eigenvalues of order $\rho^{2N}$. A double common zero
there gives orders $N^{-2}\rho^{2N}$ and $N^2\rho^{2N}$.
Theorem~\ref{th:sp:product} approximates the positive eigenvalues
in these groups with relative error tending to zero. To recover
the arguments we first remove the common power of $z$ and
then use the small-eigenvalue subspace. On this subspace we compress the backward shift,
which deletes the first coefficient and shifts the rest down by
one. Its limiting eigenvalues give the conjugates of the zeros.

Second, $\mathsf T^{(r)}_{f,g}$ is onto exactly when the closed
disk $|z|\le r$ contains no common zero. At a regular radius its
failure to be onto has a local holomorphic equation $D(f,g)=0$.
The order of $D$ in the space of pairs is the sum above
(Theorem~\ref{th:div:geometry}). Along a parameter curve the order
can increase. These equations define the \emph{resultant divisor}.
Why use local equations? On the space of pairs regular at $r$,
no single holomorphic function has precisely this zero set
(Proposition~\ref{th:div:obstruction}).

Now use the dilated pair $x(z)=f(rz),\ y(z)=g(rz)$. Put
\[
 L_r=\exp\int_0^{2\pi}\log\big(|x(e^{it})|^2+|y(e^{it})|^2\big)
           \frac{dt}{2\pi},\qquad
 \E_{N,r}=\frac{\det G_N(x,y)}{L_r^N}.
\]
Regularity makes $L_r$ positive. The limit of $\E_{N,r}$ equals
$|D(f,g)|^2$ times a positive real analytic weight. Changing the
local equation changes the weight but leaves the limit unchanged.
This gives the Szeg\H{o}--Widom metric (Theorem~\ref{th:met:main}).

Third, the full-disk operator is onto exactly when
$\inf_N\lambda_{\min}(G_N)>0$ (Theorem~\ref{th:row:gap}).
This detects the obstruction in $f=g=1-z$. The determinants
also detect common factors that have no zeros. An \emph{inner}
function is a bounded analytic function with boundary values of
modulus one almost everywhere. Write $\Theta$ for the greatest
common inner divisor of $f,g$, including its singular part.
If $f(0)\ne0$, successive ratios of the normalized full-disk
determinants increase to $|\Theta(0)|^2$ (Theorem~\ref{rh:rat}).
For arbitrary inner functions $u,v$, a relative determinant compares
the spaces $H^2\ominus uH^2$ and $H^2\ominus vH^2$ even when the
ordinary normalized limit vanishes (Theorem~\ref{th:in:ratio}).
Here $\ominus$ denotes the orthogonal complement within $H^2$.

For reduced fractions, four pairings of numerators and denominators
distinguish common zeros, common poles and zeros meeting poles.
Both $1/z$ and $1/z+1/z^2$ have residue one. To detect repeated
poles we form a polynomial listing the poles by contour integration
and take its discriminant.

\paragraph{Which classical laws survive?}
Suppose $f$ has no zero on $|z|=r$. Multiplication by $g(r\,\cdot)$ on
$H^2/f(r\,\cdot)H^2$ has a determinant, the evaluation in
Definition~\ref{ap:th:frac:disk}. It vanishes exactly when the
dilated block Toeplitz operator fails to be onto. These determinants
multiply under $g\mapsto gh$. If \emph{both} functions have no zero
on the circle, we can also use the normalized scalar resultant of
Definition~\ref{ap:th:resultant:value}. For polynomials with all
roots inside, this normalization recovers the classical value.

Section~\ref{th:bridge} tests all twenty laws of Appendix~\ref{ap:theory}.
For bounded data the block Toeplitz operator $\mathsf T_{fh,g}$
is onto exactly when both $\mathsf T_{f,g}$ and $\mathsf T_{h,g}$ are.
Missing dimensions need not add. Both $\mathsf T_{z,z}$ and
$\mathsf T_{z^2,z}$ have range $zH^2$.
To apply the index theorem (Theorem~\ref{th:row:blockindex}),
Proposition~\ref{th:row:index} completes the rectangular operator
to an injective square Toeplitz operator. At a regular
radius the determinant of its matrix symbol winds around zero once
for each missing dimension (Corollary~\ref{th:row:windtest}).
The winding number is the change of
argument on one counterclockwise circuit divided by $2\pi$.

The same count is the slope of a determinant decay rate, with a
correction at zero. Remove the common power $z^\ell$ and denote
the normalized determinants of the reduced pair by $\E^{\rm red}_{N,r}$.
For $t=\log r$ put
\[
 J(t)=-\lim_{N\to\infty}\frac{1}{2N}\log \E^{\rm red}_{N,e^t}.
\]
At a regular radius the winding number equals $\ell+J'(t)$.
At a crossing the jump in slope counts the common orders on the
circle (Corollary~\ref{th:bridge:slope}).

Theorem~\ref{th:onefinite} also gives a finite test. For any
$0<r<1$, surjectivity at $r$ is equivalent to
$\E_{N,s}>(r/s)^{2N}$ for some $r<s<1$ and some $N\ge1$.
The larger disk detects zeros on the original circle. This
test uses the boundary mean as well as a finite matrix.

With a parameter $w$ the quotient determinant permits further
elimination. For $z^m$ the root product is $g(0,w)^m$.
More generally, consider a holomorphic family of multisets $A(w)$
of $m$ roots in $|z|\le r<1$. Appendix~\ref{th:moving} bounds the
$H^{2/m}$ size of $\prod_{a\in A(w)}g(a,w)$ by a constant times
$\|g\|_{H^2(\D^2)}^m$, where the squared bidisk norm is the sum of
the squared moduli of all Taylor coefficients. The best constant
uniform over all such families is $(1-r^2)^{-m/2}$
(Proposition~\ref{th:moving:radius}). For an individual family the
best constant can be smaller, as the fixed pair $\{r,-r\}$ shows
(Remark~\ref{ap:moving:twonorms}). Theorem~\ref{th:moving:norm} computes
it. A family admits a nonzero input attaining its own best constant
exactly when the multiset is constant, counting multiplicities
(Theorem~\ref{th:moving:attain}). The extension to other Hilbert
spaces requires additional hypotheses (Theorem~\ref{th:moving:rkhs}).

\paragraph{Seven applications in Section~\ref{applications}.}
The dimension missing from the range counts independent constraints.
For a bounded onto block Toeplitz operator $T$, the smallest norm of
a bounded right inverse is $1/\sqrt{\Gamma}$, where
$\Gamma=\inf\sigma(TT^*)=\lim_{N\to\infty}\lambda_{\min}(G_N)$.
The spectral infimum need not be an eigenvalue.
For example, for the pair $(2-z,0)$ the operator is onto and
$\|T^*h\|=\|(2I-S^*)h\|\ge\|h\|$, where $S$ is the shift.
Normalized reproducing kernels at $r\uparrow1$ approach equality.
Equality for a nonzero $h$ would require $S^*h=h$, impossible
for a square-summable sequence.
Restricting to a subspace and projecting the output back onto it,
an operation called \emph{compression}, isolates individual modes.

In stability theory generic probes with increasing numbers of channels
recover the Jordan block lengths at an isolated eigenvalue of finite
algebraic multiplicity (Theorem~\ref{app:blocks}). A power of time
multiplying a decaying exponential need not cause instability.

In spectral theory consider the roots $z_\pm$ of $p_t(z)=z^2-t$,
$0<|t|<1$. Example~\ref{app:exact} gives
\[
 \lim_{N\to\infty}\lambda_{\min}G_N(p_t,p_t')
   =\tfrac45|t|^2=\tfrac1{20}|z_+-z_-|^4.
\]
Theorem~\ref{app:leading} computes the leading constant in a
general fourth-power law. For the derivative pair we require
continuity in the supremum norm of both functions, an interior
double zero at the collision and a limiting range consisting
of all $H^2$ functions vanishing at that point. The limit in $N$ precedes the collision limit.

For the heat equation with a point sensor, compression of the Gram
operator isolates the modes for a given observation time \eqref{app:rowcost}. As time decreases to a positive finite
unattained threshold, the optimal cost (the square root of the
best constant in \eqref{app:obs}) is asymptotic to the largest
mode weight (Theorem~\ref{app:cost}).

In scattering theory resonances can approach one another
without meeting. For the shared leading lattice in
Theorem~\ref{app:closedtail}, the multiplication map has closed
range exactly when all but finitely many paired resonances coincide.

In inverse spectral theory a perturbation through the heat sensor preserves the eigenvalues of
invisible modes (Theorem~\ref{app:twospec}). For disjoint spectra,
given the original frequencies and coupling strength, a single full
sequence of gaps $(e_n)$ for the block Toeplitz operators determines
the cost by \eqref{app:recoverz}. Two gaps for one mode need not
determine its weight.

For a rational control system let the denominator $D$ and numerator
$N$ be finite Blaschke products of degrees $m\ge1,n\ge0$, built from
$(z-b)/(1-\bar b z)$, $|b|<1$, and unimodular constants.
Fix $D$, $n$ and the greatest common inner divisor of $D,N$, of degree $d$.
Multiplication by $N$ compressed to $H^2\ominus DH^2$ has exactly
$d$ zero singular values and $\max(m-n,0)$ ones. All others can
be prescribed freely in $(0,1)$, including repetitions
(Theorem~\ref{app:closedlist}).

\paragraph{Which zeta zeros does the Hardy discriminant detect?}
The number-theoretic application in \S\ref{riemann} concerns the
Riemann hypothesis (RH), which says that every nontrivial zero of
the Riemann zeta function $\zeta$ lies on $\re s=1/2$. By the
functional equation it suffices to rule out zeros of $\zeta$
in the \emph{open} half-plane $\re s>1/2$. Fix $a>1/2$ and set
\[
 s(z)=\tfrac12+a\frac{1+z}{1-z},\quad
 Z_a(z)=\frac{s(z)-1}{s(z)}\zeta(s(z)),\quad
 F_a(z)=(1-z)^4 Z_a(z),\quad W=F_a^2 .
\]
The map takes $\D$ onto that half-plane. The factor $s-1$
removes the pole at $1$, where the normalized function has
value one. The power of $1-z$ controls boundary growth. Neither
operation introduces a zero inside $\D$. Zeros on the critical
line correspond to boundary points and are outside the test.

If $\zeta$ has a zero of order $k$ at $s(b)$ with $b\in\D$,
then $W$ has order $2k$ and $W'$ has order $2k-1$ at $b$.
Squaring makes even a simple zero detectable. By
Proposition~\ref{th:twodiscriminants} the Hardy discriminant of
$W$ is nonvanishing at radius $r$ exactly when $F_a$ has no
zero in $|z|\le r$. Thus Proposition~\ref{rh:Wsurjectivity} gives
\[
 \boxed{\quad\RH\ \Longleftrightarrow\
 \mathsf T^{(r)}_{W,W'}\text{ is onto for every }0<r<1.\quad}
\]
Using Hardy resultant theory, we thus recover the finite-radius
Jensen criterion for RH \cite{Jensen} in \S\ref{riemann}.

\medskip
\noindent\textbf{Reading the paper.}
See Definition~\ref{th:resultant:def} on page~\pageref{th:resultant:def}
for the operator and Table~\ref{th:tab:comparison} for an initial comparison.
Section~\ref{th:bridge} relates all twenty laws of Appendix~\ref{ap:theory}
to the block Toeplitz operator, the winding number and the normalized Gram limit. See \S\ref{th:three-tests}
for the common-zero tests, \S\ref{th:arith:signed} for the signed
Blaschke discriminant and \S\ref{th:moving} for moving roots.
Start the applications with \S\ref{app:intro} for the defect and
Gram lower bound. Section~\ref{app:scattering} applies the collision
estimates of \S\ref{app:spectral} and the high-frequency argument
of Theorem~\ref{app:global} to scattering. For inverse spectral
theory see \S\ref{app:inverse-field} and the heat sensor in
\S\S\ref{app:heat}--\ref{app:endpt}, especially \eqref{app:rowcost}.

\clearpage
\endgroup
\section{Theory of Hardy-space resultants}\label{theory}
\running{Theory}

\subsection{Overview}\label{th:overview}\running{2.1\quad Overview}

The polynomial resultant answers several questions at once. Its
vanishing detects common roots, its matrix measures their common
multiplicity, and its product formula controls what happens under
factorization. In Hardy space these roles separate.
Table~\ref{th:tab:comparison} compares the first fourteen polynomial
laws with their operator counterparts. Appendix~\ref{ap:theory} examines
twenty laws in each setting, including signed Blaschke lists
and moving root families. Section~\ref{th:bridge} takes all twenty
laws in turn and proves which versions hold for the block Toeplitz
operator, the winding number of the square completion in
Proposition~\ref{th:row:index} and the normalized Gram limit.
For division and the relative Gram quotient see
\S\S\ref{th:fractions}--\ref{th:arith}. Section~\ref{th:dettest}
shows how a normalized determinant on a larger disk can decide
surjectivity on a smaller one.

What should replace the degree bounds in the Sylvester matrix
when the two input functions have infinitely many coefficients?
A useful starting point is the equation
\[
             fu+gv=h .
\]
For polynomials the bounds on the degrees of $u$ and $v$ give
a square system for their coefficients. In Hardy space we can
instead retain the first $N$ coefficients of \emph{each} unknown
and match the first $N$ coefficients of $h$. The resulting matrix
$A_N$ has $N$ rows and $2N$ columns. Its Gram matrix
$G_N=A_NA_N^*$ is square, but its determinant has a very different
meaning from the Sylvester determinant.

\paragraph{Why Hardy space enters the global problem.}
For any two functions $f,g$ holomorphic on $\D$, finitely many
Taylor coefficients determine each $A_N$. Passing to the infinite
array raises a further question. When does it send every finitely
supported input to a square-summable output? Write
$f(z)=\sum_{n\ge0}a_nz^n$ and $g(z)=\sum_{n\ge0}b_nz^n$. The
array starts with
\[
 \begin{bmatrix}
  a_0 & b_0 & 0 & 0 & \cdots\\
  a_1 & b_1 & a_0 & b_0 & \cdots\\
  a_2 & b_2 & a_1 & b_1 & \cdots\\
  \vdots & \vdots & \vdots & \vdots & \ddots
 \end{bmatrix}.
\]
The two constant input pairs $(1,0)$ and $(0,1)$ select the
first two columns. Thus we need $\sum_{n\ge0}|a_n|^2<\infty$
and $\sum_{n\ge0}|b_n|^2<\infty$, precisely $f,g\in\HH$.
Conversely, all other columns are shifts of these two, and each
finitely supported input gives a finite linear combination of
columns. This proves sufficiency as well. We use the same norm at
every stage, $\|q\|_2^2=\sum_{n\ge0}|q_n|^2$ for
$q(z)=\sum_{n\ge0}q_nz^n$, with a finite sum for polynomials.

For such $f,g$ the \emph{Hardy-space resultant operator}
(Definition~\ref{th:resultant:def}) is the block Toeplitz operator
\[
 \mathsf T_{f,g}(u,v)=fu+gv,\qquad
 \operatorname{Dom}\mathsf T_{f,g}
 =\{(u,v)\in\HH\oplus\HH:fu+gv\in\HH\}.
\]
The domain contains every polynomial pair and hence is dense.
The operator is closed. Indeed, suppose $(u_j,v_j)\to(u,v)$ in $\HH\oplus\HH$
and $fu_j+gv_j\to h$ in $\HH$. For $w\in\D$, Cauchy--Schwarz
gives $|q(w)|\le\|q\|_2/\sqrt{1-|w|^2}$ for every $q\in\HH$.
Taking pointwise limits gives $fu+gv=h$, proving the claim.
Boundedness on the entire input space requires the stronger
condition $f,g\in\Hinf$, which also suffices.
Proposition~\ref{th:row:closure} proves this equivalence and
also identifies the range closure for a nonzero pair as
$\overline{\ran\mathsf T_{f,g}}=\theta\HH$. Here $\theta$ is
the greatest common inner divisor, the largest factor shared
by $f$ and $g$ among bounded analytic functions of boundary
modulus one almost everywhere, ordered by divisibility.
A zero-free inner function is called singular.

The closed-graph argument above works for any $f,g$ holomorphic
on $\D$ if we keep the same maximal domain. This distinction
matters for surjectivity. Theorem~\ref{th:row:gap} recovers the
optimal solution bound from finite matrices even in this larger
class. The Hardy hypothesis guarantees that every column lies in
the output space and allows the range-closure argument above.

\paragraph{What a smaller disk changes.}
Fix $0<r<1$. Even if $f$ is merely holomorphic on $\D$, the
function $z\mapsto f(rz)$ is holomorphic on $|z|<1/r$ and hence
bounded on the closed unit disk. Surjectivity for the dilated
pair tests for common zeros in $|w|\le r$, including the circle.
Section~\ref{th:fractions} shows how to obtain such inputs
also from meromorphic functions by first clearing the poles.
The next example quantifies what happens to the norm of the
solution as $r$ tends to one.

\begin{example}[The cost of solving on expanding disks]\label{th:overview:cost}
For $f=g=1-z$ the Hardy-space resultant vanishes on the full
disk, although it is nonvanishing at every radius $0<r<1$.
Indeed the block Toeplitz operator for $1-rz,1-rz$ is onto, whereas the undilated
block Toeplitz operator misses the constant target $1$.
\end{example}
\begin{proof}
For $h\in\HH$, take $u=h/(1-rz)$ and $v=0$, since
$|1-rz|^{-1}\le(1-r)^{-1}$. In fact every solution satisfies
$u+v=h/(1-rz)$. For $h=1$ the parallelogram identity and geometric series give
\[
 \|u\|_2^2+\|v\|_2^2
 =\tfrac12\|u-v\|_2^2+\tfrac12\sum_{j\ge0} r^{2j}
 =\tfrac12\|u-v\|_2^2+\frac1{2(1-r^2)} .
\]
Thus the minimum squared norm is $1/(2(1-r^2))$, attained by
splitting the sum equally. It diverges as $r\uparrow1$.
For general $h$, the same argument gives the minimum squared
norm $\tfrac12\|h/(1-rz)\|_2^2$. Its supremum over unit
targets is $1/(2(1-r)^2)$. Indeed the multiplier norm of
$(1-rz)^{-1}$ is at most $(1-r)^{-1}$ by the boundary estimate,
and the unit targets $h_t(z)=\sqrt{1-t^2}/(1-tz)$, $0<t<1$,
give the reverse bound. Indeed evaluation at $t$ gives
$\|h_t/(1-rz)\|_2\ge\sqrt{1-t^2}\,|h_t(t)|/(1-rt)=1/(1-rt)$.
Let $t$ tend to one. Thus the worst squared cost diverges like
$1/(2(1-r)^2)$, whereas the squared cost for $1$ is asymptotic
to $1/(4(1-r))$. At $r=1$ the constant
target would require $u+v$ to have all coefficients equal to one,
which is impossible in $\HH$.
\end{proof}

\paragraph{What finite measurements reveal.}
Now fix the pair and vary $N$.

For example, fix $0<|a|<1$ and take $f=z-a$, $g=z-b$ with $b\in\D$.
If $a\ne b$, subtracting the two functions gives the nonzero
constant $b-a$. We can therefore solve the equation for every
$h\in\HH$ by taking $u=h/(b-a)$ and $v=-u$. If $a=b$, every
attainable $h$ must vanish at $a$. Yet the first $N$ coefficients
can still be matched for \emph{every} target, since multiplication
by $z-a$ gives a triangular matrix with diagonal $-a$. The price
of matching can grow with $N$. For $h=1$ the first $N$ coefficients
of $u+v$ must be $-a^{-1},\ldots,-a^{-N}$.

These two examples suggest three questions.
\begin{enumerate}
\item \emph{Can the equations be solved with uniform control of the
unknowns?} After the comparison in
\S\ref{th:cl:case}, we show in \S\ref{th:row:section} that the
answer is yes exactly when the least eigenvalue of $G_N$ stays
bounded away from zero. This condition is equivalent to global
nonvanishing of the Hardy-space resultant, that is, solvability
for every $h\in\HH$ (Theorem~\ref{th:row:gap}). Example~\ref{th:overview:cost}
explains why testing only smaller disks cannot settle this
global question without uniform estimates.
\item \emph{Can we count common zeros in a chosen disk?}
For $0<r<1$, replacing $z$ by $rz$ gives functions analytic past
the unit circle. If the original functions have
no common zero on $|z|=r$, each shared interior zero imposes
as many conditions on $h$ as the smaller of the two vanishing
orders. Sections~\ref{th:div:sec} and~\ref{th:met:sec} construct
local equations for the existence of these zeros and recover their
total common multiplicity from half the real order of vanishing
of a normalized determinant limit in the space of input pairs.
\item \emph{What can be read from the original coefficients?}
Section~\ref{th:in:section} compares four determinants to separate
the effects of the two inputs for inner functions. Section~\ref{th:sp:section} returns to
arbitrary Hardy functions. The exponential decay rates of the
small eigenvalues give the distances of common zeros from the
origin. Powers of $N$ distinguish different multiplicities at the
same distance. To recover the arguments as well, remove the
common power of $z$ and compress the backward shift to the small
spectral subspace as in Corollary~\ref{th:sp:angles}.
\end{enumerate}
Section~\ref{th:three-tests} compares these answers on concrete
pairs. It brings together the five descriptions of common multiplicity
in \eqref{th:intro:five}. Sections~\ref{th:fractions} and~\ref{th:poles}
distinguish common zeros from common poles and recover the
discriminant of the poles from contour measurements. On a
fixed smaller disk these constructions apply to meromorphic
data. The signed pairing on the whole disk uses quotients of
Hardy functions and requires the four mutual energies of
Corollary~\ref{th:frac:energy} to be finite.

Section~\ref{th:arith} gives calculation rules for the relative
Gram quotient and the metric on pole discriminants.
Section~\ref{th:moving:outersec} uses a finite quotient of the
block Toeplitz operator to compute an optimal product of evaluations.
For successive elimination see Theorem~\ref{th:nest:tower}.
Appendix~\ref{th:moving} treats moving root families. When the roots
move with a parameter within a fixed smaller disk, the product over
$m$ roots maps $H^2(\D^2)$ to $H^{2/m}(\D)$. Theorem~\ref{th:moving:norm}
gives the sharp bound, with both spaces defined in \S\ref{th:moving:spaces}.

\subsection{Classical resultant laws and their Hardy-space counterparts}\label{th:cl:case}
\running{2.2\quad Classical laws and Hardy counterparts}

For the Sylvester matrix, the polynomial resultant $\Res(p,q)$ and
the discriminant $\Disc(p)$ we use Definition~\ref{ap:th:poly:def}.
Write $\mathcal P_k=\C[z]_{<k}$, with $\mathcal P_0=0$.
The order $\ord_a h$ of a holomorphic function at $a$ is the least
power of $z-a$ with nonzero Taylor coefficient, with $\ord_a0=+\infty$.
We count roots with multiplicity and take empty products to be one.
The greatest common divisor of polynomials is monic.

The region matters. For $p=q=z-2$ the polynomial resultant is
zero. The Hardy-space resultant is nonvanishing because $1/(z-2)$
is a bounded analytic inverse on $\D$. The law numbers in
Table~\ref{th:tab:comparison} link to the proofs in \S\ref{ap:th:cl:case}.

\begin{itemize}
\setlength{\itemsep}{2pt}
\item On a \emph{smaller disk} assume the inputs have no common
zero on $|z|=r$. The dilated operator fails to be onto precisely
when there is an interior common zero. We construct a local
holomorphic equation $D=0$ for this failure. We choose $D$ so
that every holomorphic function vanishing on the failure locus
is locally divisible by $D$. Two such generators differ by a
holomorphic unit, a factor with a holomorphic inverse
(Theorem~\ref{th:div:geometry}). At a simple contact $D$ and
$D^2$ have the same zeros but different orders.
\item On the \emph{full disk} we test surjectivity of the original
operator. Its \emph{gap} is $\gamma=\inf_N\sqrt{\lambda_{\min}(G_N)}$.
Surjectivity is equivalent to $\gamma>0$.
\item For a \emph{numerical measure} of the common-root equation
on such a smaller disk we divide the Gram determinant by
its exponential growth factor. The limit has the form $w|D|^2$
with $w$ positive and real analytic. Replacing $D$ by $uD$
for a unit $u$ replaces $w$ by $w/|u|^2$.
\end{itemize}

A \emph{frame} is a local basis of a line bundle.
A \emph{section} assigns a vector in each fiber. Its coordinate in
a frame is a scalar, here the local equation $D$. For a product
in one input we can choose compatible
local equations with $D_{12}=D_1D_2$. With arbitrary choices the
formula is $D_{12}=uD_1D_2$ for a holomorphic unit $u$.
The determinant sections multiply exactly
under the isomorphism of Proposition~\ref{th:met:multiplication}.
Remark~\ref{th:met:distinguish} gives an example where $u\ne1$.

\paragraph{A root product that can be used again.}
Fix $0<r<1$ and $w\in\D$. The two roots of
$p_w(z)=z^2-r^2w$ lie in $|z|<r$, including both copies of zero
at $w=0$. They cannot be labeled by two holomorphic functions of
$w$ near zero since the square of a holomorphic function cannot
have a simple zero. Nevertheless, \eqref{ap:th:cl:product} gives
\[
 E_a(w)=\Res_z(p_w,z-a)=a^2-r^2w .
\]
Multiplying the two values of $z-a$ proves the formula. Adding
$h(z,w)p_w(z)$ leaves both values unchanged if $h$ is holomorphic
at the roots (\S\ref{ap:th:eval}, law~\lawref{6}{10}).
Since $E_a$ is holomorphic, we can eliminate $w$ next. For $b\in\D$,
\[
       \Res_w(w-b,E_a)=E_a(b)=a^2-r^2b .
\]
This vanishes exactly when $p_b(a)=0$. Theorem~\ref{th:nest:tower}
gives the determinant calculation with multiplicities.

For the quotient rule (\S\ref{ap:th:cl:case}, law~\lawref{1}{15}),
take $(z-a)/(z+a)$ with $0<|a|<r$. Its product over the roots
equals $E_a(w)/E_{-a}(w)=1$ away from $w=a^2/r^2$.
There the roots are $a,-a$, a zero and a pole of the fraction.
Cancellation hides both contacts (\S\ref{th:fractions}).

The discriminant $\Disc_z(p_w)=4r^2w$ locates the collision
at $w=0$ by Definition~\ref{ap:th:poly:def}. Example~\ref{th:moving:branched}
gives the sharp product bound for these moving roots and their
higher-degree analogues.

\begin{table}[!ht]
\centering
\fontsize{9.5}{11.2}\selectfont
\setlength{\tabcolsep}{4pt}
\renewcommand{\arraystretch}{1.12}
\begin{tabular}{@{}>{\RaggedRight\arraybackslash\hyphenpenalty=10000}p{.208\linewidth}L{.365\linewidth}L{.377\linewidth}@{}}
\toprule
\textbf{Classical law} & \textbf{What carries over} &
\textbf{Qualification or failure}\\
\midrule
\textbf{\lawref{1}{1}--\lawref{1}{2}.} Determinant and common roots &
The local equation and Gram limit vanish precisely at failure of
surjectivity (Theorems~\ref{th:div:geometry} and~\ref{th:met:main}). &
All finite Gram determinants can be positive at a common zero.
A nonconstant common singular inner factor is zero-free but
prevents dense range on the full disk.\\
\addlinespace[3pt]
\textbf{\lawref{1}{3}.} Corank and minors &
The defect and the negative index of the injective completion count
common multiplicity (Propositions~\ref{th:row:jets} and~\ref{th:row:index}). &
The original kernel is infinite dimensional. Rank tests use a
finite quotient (\S\ref{th:div:normsec}).\\
\addlinespace[3pt]
\textbf{\lawref{1}{4}.} B\'ezout identities &
A bounded analytic solution for $1$ is equivalent to global
nonvanishing (Theorem~\ref{th:row:gap}). &
Coprime inner parts give dense range
(Proposition~\ref{th:row:closure}). Dense range can still miss $1$.\\
\addlinespace[3pt]
\textbf{\lawref{1}{5}.} Root product &
Evaluation at the roots equals a determinant of multiplication on
a finite quotient \eqref{th:div:formula}. &
The function supplying the root list must be nonzero on the circle.
A linear combination can supply that function.\\
\addlinespace[3pt]
\textbf{\lawref{1}{6}.} Irreducibility &
The common-zero locus is an irreducible hypersurface on the
admissible set (Theorem~\ref{th:div:geometry}). &
No single global holomorphic equation suffices
(Proposition~\ref{th:div:obstruction}).\\
\addlinespace[3pt]
\textbf{\lawref{1}{7}.} Products &
Sections, compatible coordinates and the inner pairing multiply
(Propositions~\ref{th:met:multiplication} and~\ref{th:in:pairing}). &
Other frames introduce a unit. The squared norm and gap need
not multiply (Remark~\ref{th:met:distinguish}, \S\ref{th:row:section}).\\
\addlinespace[3pt]
\textbf{\lawref{1}{8}--\lawref{1}{9}.} Scaling and interchange &
Normalizing the nonvanishing factors at zero gives the bidegree
and sign (\S\ref{th:div:swap}). &
Both functions must be nonzero on the circle. An unnormalized root
product changes by a unit on interchange.\\
\addlinespace[3pt]
\textbf{\lawref{1}{10}--\lawref{1}{11}.} Shears and mixing &
Shears in the second input preserve the root product. Bounded
invertible mixing preserves surjectivity
(Corollary~\ref{th:row:corona}). &
The scalar of Definition~\ref{ap:th:resultant:value} can lose shear invariance.
Constant unitary mixing preserves every Gram matrix.\\
\addlinespace[3pt]
\textbf{\lawref{1}{12}.} Variable changes &
Rotation gives the classical factor after normalization. A degree-$k$
Blaschke substitution raises the squared norm to power $k$
\eqref{th:met:compose}. &
General linear substitutions can move roots through the contour.
Disk automorphisms preserve the metric value.\\
\addlinespace[3pt]
\textbf{\lawref{1}{13}--\lawref{1}{14}.}\newline Discriminants &
The derivative detects repeated zeros after removing a unit
(\S\ref{th:div:swap}). For poles use the reduced pole polynomial
(\S\ref{th:poles}). &
The undilated derivative may lie outside $\HH$.
An ordinary residue alone cannot decide simplicity.\\
\bottomrule
\end{tabular}
\caption{Hardy-space counterparts of properties 1--14 in \S\ref{ap:th:cl:case}.
The smaller-disk assertions assume no shared root on the contour.}
\label{th:tab:comparison}
\end{table}
\clearpage

\subsection{The Hardy-space resultant operator and its range}\label{th:row:section}\running{2.3\quad The resultant operator}

From this point the unknowns $u,v$ in $fu+gv=h$ are Hardy
functions. We first specify the operator represented by the
coefficient matrix. This is necessary because two square summable
coefficient sequences can have a convolution that is not square
summable (Example~\ref{th:row:products}).

Let $\T=\partial\D$ carry normalized angular measure
$dm(e^{it})=dt/(2\pi)$. For $0<p<\infty$ the space $H^p(\D)$
consists of holomorphic $h$ with
$\|h\|_{H^p}^p=\sup_{0<\rho<1}\int_\T |h(\rho\zeta)|^p\,dm(\zeta)<\infty$.
For $p<1$ this gives a quasi-norm. For $p=2$ orthogonality of
monomials gives the coefficient norm used above.
We identify a function in $\HH=\HH(\D)$
with its sequence of Taylor coefficients or with its radial
boundary values in $L^2(\T,dm)$. The boundary subspace consists
of functions with vanishing negative Fourier coefficients
\cite{Duren1970}. Inner products are linear in the first variable.
Write $M_v$ for multiplication by $v$, $S=M_z$ for the forward
shift, and $S^*$ for the backward shift, which deletes the
constant coefficient. For a bounded matrix-valued function $v$
on $\T$ (the \emph{symbol}), define
\[
  \widehat v(k)=\int_\T \bar\zeta^{\,k}v(\zeta)\,dm(\zeta),
  \qquad T(v)=(\widehat v(i-j))_{i,j\ge0}.
\]
This Toeplitz operator multiplies by $v$ and projects the output
onto the nonnegative Fourier modes. For a bounded analytic symbol
it is simply multiplication.
Its first $N$ block rows and columns form $T_N(v)$. Let $P_N$
denote truncation to the powers $1,z,\ldots,z^{N-1}$.

\pdfbookmark[3]{Definition of the Hardy-space resultant}{resultant-definition}
\begin{resultantdefinition}[Hardy-space resultant]\label{th:resultant:def}
Let $f=\sum_{k\ge0}a_kz^k$ and $g=\sum_{k\ge0}b_kz^k$ belong
to $\HH$. Put $C_k=[a_k\ b_k]$ for $k\ge0$ and $C_k=0$ otherwise.
The \emph{Hardy-space resultant operator} of $f,g$ is the
maximal block Toeplitz operator
\[
 \mathsf T_{f,g}=(C_{i-j})_{i,j\ge0}=
 \begin{bmatrix}
 C_0 & 0 & 0 & \cdots\\
 C_1 & C_0 & 0 & \cdots\\
 C_2 & C_1 & C_0 & \cdots\\
 \vdots & \vdots & \vdots & \ddots
 \end{bmatrix},
 \qquad
 \mathsf T_{f,g}\binom uv=fu+gv
\]
with domain $\{(u,v)^t\in(\HH)^2:fu+gv\in\HH\}$. Only the
sum is required to lie in $\HH$. We say that the
\emph{Hardy-space resultant vanishes} if this operator fails
to be surjective onto $\HH$. Equivalently,
\[
 \boxed{\quad\text{The Hardy-space resultant of } f,g
 \text{ is nonvanishing}\ \Longleftrightarrow\
 \ran\mathsf T_{f,g}=\HH .\quad}
\]
For $0<r<1$ write $f_r(z)=f(rz)$, $g_r(z)=g(rz)$ and
$\mathsf T^{(r)}_{f,g}=\mathsf T_{f_r,g_r}$. We say the
resultant is \emph{nonvanishing at radius $r$} if
$\mathsf T^{(r)}_{f,g}$ is onto. This last definition makes
sense even for $f,g$ merely holomorphic near $|z|\le r$.
\end{resultantdefinition}

This definition assigns an operator and a vanishing criterion to
each pair. A vanishing resultant can have a nonzero operator with
dense range. For example, the orthogonal complement of
$(1-z)\HH$ consists of solutions of $S^*u=u$, whose coefficients
are constant and hence zero. Example~\ref{th:overview:cost} shows
that this range is proper. For scalar values we use a determinant
on a finite quotient below and, when defined, its normalization
in Definition~\ref{ap:th:resultant:value}.

Each input block is $(u_j,v_j)^t$. For polynomials of degrees $m,n$ the columns for
$u_j$ with $j<n$ and $v_j$ with $j<m$, restricted to the first
$m+n$ rows, give the Sylvester matrix after grouping by input and
putting the powers in each space in decreasing order.
Equal truncations lead to
\begin{equation}\label{th:row:gram}
 \begin{aligned}
 A_N(f,g)&=(C_{i-j})_{0\le i,j<N}\in\C^{N\times 2N},
 &G_N(f,g)&=A_N(f,g)A_N(f,g)^*,\\
 (G_N)_{ij}&=\sum_{k=0}^{\min(i,j)} C_{i-k}C_{j-k}^*,
 &\gamma(f,g)&=\inf_{N\ge1}\sqrt{\lambda_{\min}(G_N)}.
 \end{aligned}
\end{equation}
We call $\gamma$ the gap. If $G_N$ is invertible, the largest
minimum solution norm for $A_N x=b$ over all unit targets $b$
is $1/\sqrt{\lambda_{\min}(G_N)}$, by singular value decomposition.
Thus a positive gap gives a uniform bound on the cost of solving
the finite problems. The matrices $G_N$ are nested principal
submatrices, so the infimum
is a decreasing limit by interlacing. For bounded symbols,
$G_N=P_N\mathsf T_{f,g}\mathsf T_{f,g}^*|_{P_N\HH}$ by triangularity.

Analytic resultant operators were studied by Gohberg and Lerer
\cite{GohbergLerer1978}, Kon and Lerer \cite{KonLerer1986}, and
Lerer and Woerdeman \cite{LererWoerdeman1987I,LererWoerdeman1987II}.
In particular, Kon's mixed matrix \cite[p.~222, Theorem~2]{Kon1986Haifa}
is the transpose of the displayed infinite array. In the bounded
case it equals $J_2^{\rm c}\mathsf T_{f,g}^* J_1^{\rm c}$, where
$J_k^{\rm c}$ conjugates the Taylor coefficients in $(\HH)^k$.
Indeed the matrix entries of the adjoint are the conjugates of
the transposed entries. Conjugation on both spaces removes those
bars, first on coordinate vectors and then by density. The map
$J_1^{\rm c}$ therefore identifies the mixed kernel antilinearly
with $\ker\mathsf T_{f,g}^*$. Its nullity is the codimension
of the closed column span.
A jet of length $k$ at $a$ is the list of Taylor coefficients
$h^{(j)}(a)/j!$, $0\le j<k$. The corresponding linear functionals
are represented by vectors in $\HH$. Kon gives a basis of such
vectors at common roots under the hypothesis that
each symbol is nonzero on the circle. For symbols analytic past
the circle, the extension of this count to a jointly nonvanishing
pair already follows by a change of generators, as we explain
in Remark~\ref{th:row:kon}. Our direct proof also gives
the range, its quotient action and the kernel used for the square
completion.

\subsubsection{Dense range and surjectivity}

Approximating every target $h$ arbitrarily well is a weaker
requirement than solving each equation exactly. The distinction
is governed by factorization in $\HH$. Recall two facts from
\cite{Duren1970}.
An \emph{inner function} is a bounded analytic function with
boundary modulus one almost everywhere. An \emph{outer function}
$Q\in\HH$ is one whose polynomial multiples are dense in $\HH$.
Every nonzero Hardy function is the product of an inner and an
outer function, uniquely when the outer factor is positive at zero.
For an integrable real function $\ell$ on $\T$ with $e^\ell\in L^2$,
the normalized outer function of boundary modulus $e^\ell$ is
\[
 Q(z)=\exp\left(\int_\T\frac{\zeta+z}{\zeta-z}
                             \ell(\zeta)\,dm(\zeta)\right).
\]
In particular it is zero-free. An inner function $\theta$ divides
$f$ if $f\in\theta\HH$. A greatest common inner divisor divides
both entries and is divisible by every other common inner divisor.
It is unique up to a constant of modulus one. A zero-free inner
factor is called singular. If $f,g$ share such a nonconstant
factor $S_\mu$, their range closure lies in the proper
subspace $S_\mu\HH$ by Proposition~\ref{th:row:closure},
even if they have no common zero.

An operator is closed when its graph is closed. A \emph{core}
is a subspace of its domain dense there for the graph norm
$\|u\|+\|Tu\|$. These notions let us pass from finite coefficient
calculations to the maximal block Toeplitz operator.

\begin{proposition}[Range closure]\label{th:row:closure}
For $f,g\in\HH$ the maximal block Toeplitz operator is closed and
densely defined, and the polynomials form a core for its adjoint.
It is bounded on $(\HH)^2$ exactly for
$f,g\in\Hinf$. If the pair is nonzero and $\theta$ is its greatest
common inner divisor, then
\[
 \overline{\ran\mathsf T_{f,g}}
 =\overline{\operatorname{span}}\{z^jf,z^jg:j\ge0\}=\theta\HH .
\]
\end{proposition}
\begin{proof}
Let $L$ be the conjugate transpose of the block array acting on
polynomials. Its adjoint is precisely the maximal block Toeplitz operator, since the
defining relation tested on monomials reads off the coefficients
of $fu+gv$, which must be square summable. Polynomial pairs belong
to the domain of $L^*$. Hence $L^*$ is closed and densely defined,
and $L^{**}=\overline L$ gives the core assertion.
Bounded analytic functions act by bounded multiplication. Conversely,
the adjoint of a bounded multiplier $M_v$ takes
the reproducing kernel $\kappa_w(z)=(1-\bar w z)^{-1}$ to
$\overline{v(w)}\kappa_w$, since $\langle h,\kappa_w\rangle=h(w)$
by the geometric series. Taking norms gives
$|v(w)|\le\norm{M_v}$. Apply this to each entry of a bounded block Toeplitz operator.

The closed span in the assertion is a nonzero invariant subspace of
the shift. By Beurling's theorem \cite{Duren1970} it equals
$\theta\HH$ for an inner function $\theta$. This
$\theta$ divides both inputs and belongs to $\psi\HH$ for every
common inner divisor $\psi$. Its quotient by $\psi$ is inner by
the boundary modulus, proving maximality. The span lies in the
range closure. Conversely, for $h=fu+gv\in\HH$,
$h/\theta=(f/\theta)u+(g/\theta)v$ has $L^1$ boundary values
with Fourier coefficients equal to its Taylor coefficients in
nonnegative degrees and zero otherwise. This follows by polynomial
approximation of the factors in $L^2$. The boundary modulus equals
$|h|$, so Parseval gives $h/\theta\in\HH$.
\end{proof}

Suppose there are $U,V\in\Hinf$ with $fU+gV=1$. Multiplying
by $h$ gives the solution $(Uh,Vh)$ for every target. We call
$(U,V)^t$ a bounded analytic right inverse, or a B\'ezout column.
Its norm is the supremum of $(|U|^2+|V|^2)^{1/2}$ over the disk.
The next result recovers the optimal column norm from the finite
systems.

For bounded symbols the identity is the finite section formula
of Wahls, Boche, and Pohl \cite[Corollary~5 and Theorem~7]{WahlsBochePohl2009},
with their index $N-1$ and matrix $A_N^*$. For a bounded block Toeplitz operator, Arveson \cite[Theorem~6.3, pp.~231--232]{Arveson1975}
obtains a bounded analytic right inverse from a positive lower bound
on its Gram operator. Davidson \cite[\S6, p.~114]{Davidson2012} compares
this operator condition with Carleson's pointwise lower bound.
Leech \cite{Leech2014} treats factorization for contractions commuting
with a shift. For the pointwise kernel formulation see
\cite[Theorem~2.1]{AhmedDasPanja2025}. A scalar kernel $K$ is
positive if the matrix $(K(z_i,z_j))_{i,j}$ is positive semidefinite
for every finite list of points in $\D$. We prove the required
case of Leech factorization directly, so that its application
to symbols without any Hardy norm bound is explicit.

\begin{theorem}[Nonvanishing and the optimal analytic right inverse]\label{th:row:gap}
Let $f,g$ be holomorphic on $\D$. Use their Taylor coefficients
in \eqref{th:row:gram} and take $\mathsf T_{f,g}\binom uv=fu+gv$
on the maximal domain
$\{(u,v)^t\in(\HH)^2:fu+gv\in\HH\}$. Then
\[
 \mathsf T_{f,g}\text{ is onto}\ \Longleftrightarrow\ \gamma(f,g)>0,
 \qquad
 \frac{1}{\gamma(f,g)}
 =\inf_{\substack{U,V\in\Hinf\\ fU+gV=1}}
      \Big\|\binom UV\Big\|_\infty .
\]
Here $1/0=\inf\varnothing=+\infty$ and columns have the Euclidean
norm. The infimum is attained whenever it is finite.
\end{theorem}
\begin{proof}
Point evaluation is continuous on $\HH$, so convergence of
inputs in $(\HH)^2$ and outputs in $\HH$ preserves the identity
$h=fu+gv$ pointwise. Thus the graph is closed and the domain is
complete in the graph norm. No density of this domain is needed.
If the operator is onto, the open mapping theorem gives a constant
$C>0$ such that each $h\in\HH$ admits a solution of input norm at
most $C\|h\|_2$. For $h\in P_N\HH$, truncating both inputs gives
a solution of $A_N x=h$ with the same bound, by triangularity.
Then $\|h\|_2^2=|\langle x,A_N^*h\rangle|
\le C\|h\|_2\|A_N^*h\|_2$, so $G_N\ge C^{-2}I_N$ for every $N$.

Conversely, suppose $G_N\ge c^2I_N$ for every $N$, with $c>0$.
Put $F=[f\ g]$. The kernel
\[
 K(z,w)=\frac{F(z)F(w)^*-c^2}{1-z\bar w}
\]
is positive. Indeed, expanding the geometric series and the two
Taylor series gives the coefficient matrix $G_N-c^2I_N$ for
the powers $z^i\bar w^j$ with $0\le i,j<N$. Each square truncation
therefore defines a positive kernel. The series converges absolutely
and uniformly on $|z|,|w|\le r$ for each $r<1$, so positivity
passes to the limit.

We give the pointwise Leech factorization in this case. Choose
vectors $v_z$ in a Hilbert space $\mathcal H$ with
$\langle v_z,v_w\rangle=K(z,w)$ by taking formal generators with
this Gram form, factoring out its null space and completing.
The identity
\[
 F(z)F(w)^*+z\bar w K(z,w)=c^2+K(z,w)
\]
shows that the assignment
\[
   (F(z)^t,zv_z)\ \longmapsto\ (c,v_z)
\]
preserves Gram matrices, where $t$ denotes ordinary transpose.
Thus linear combinations of norm zero on the left have
norm zero on the right, and the assignment extends to an isometry
on the linear span of the inputs.
Extend it continuously to the closed span and by zero on the
orthogonal complement to obtain a contraction
\[
 L=\begin{pmatrix}A&C\\ B&D\end{pmatrix}
 \colon \C^2\oplus\mathcal H\longrightarrow\C\oplus\mathcal H .
\]
Since $\|D\|\le1$, the Neumann series defines the analytic function
$R(z)=(I-zD)^{-1}B$ on $\D$. Put $W(z)=A+zCR(z)$.
The second component of the assignment gives $v_z=R(z)F(z)^t$,
so the first gives $W(z)F(z)^t=c$. For $x\in\C^2$ we have
$L(x,zR(z)x)=(W(z)x,R(z)x)$. Hence
\[
 |W(z)x|^2+(1-|z|^2)\|R(z)x\|^2\le\|x\|^2 .
\]
Thus $X(z)=W(z)^t$ is an analytic column of norm at most one
and $FX=c$. Multiplication by $X/c$ solves every Hardy target,
since the two inputs are in $(\HH)^2$ and the sum of their products
with $f,g$ equals the target.

For any bounded analytic inverse column $Y$, truncated convolution
gives $A_N T_N(Y)=I_N$. Multiplication by $Y$ has norm at most
$\|Y\|_\infty$ by integration on concentric circles, so the same
holds for its compression $T_N(Y)$. Taking adjoints yields
$G_N\ge\|Y\|_\infty^{-2}I_N$. Thus a zero gap precludes every
such column. At a positive gap we may take $c=\gamma(f,g)$
in the construction above, and $X/c$ attains the lower bound.

For $f,g\in\HH$ there is also a reduction of the factorization
step to the bounded-symbol version of Leech's theorem.
Take $d$ outer with
$|d|^2=(1+|f|^2+|g|^2)^{-1}$ on $\T$. The logarithm is integrable
since $f,g\in\HH$. Then $d\in\Hinf$ and each entry of $dF$ is in
$\HH$ with essentially bounded boundary values, hence in $\Hinf$.
Multiplying $K(z,w)$ by $d(z)\overline{d(w)}$ preserves positivity
and gives the Leech kernel for the bounded data $dF,dc$.
The contractive solution of $(dF)X=dc$ satisfies $FX=c$ since
$d$ has no zeros in $\D$.
\end{proof}

We write $GL_2(\mathcal R)$ for the invertible two-by-two
matrices over a ring $\mathcal R$, so their inverses must also have
entries in $\mathcal R$. A unit is an invertible element of the ring.

\begin{corollary}[Bounded symbols and changes of generators]\label{th:row:corona}
For $f,g\in\Hinf$, surjectivity is equivalent to
$\inf_{\D}(|f|+|g|)>0$. For $f_1,f_2\in\Hinf$ and $g$ holomorphic
on $\D$, the block Toeplitz operator for $(f_1f_2,g)$ is onto
exactly when $\mathsf T_{f_1,g}$ and $\mathsf T_{f_2,g}$ are both onto.

For any holomorphic $F=[f\ g]$ on $\D$ and any $A\in GL_2(\Hinf)$,
with the supremum of the Euclidean operator norm on matrices,
\[
 \gamma(F)/\norm{A^{-1}}_\infty
 \le\gamma(FA)\le\norm{A}_\infty\gamma(F).
\]
\end{corollary}
\begin{proof}
A bounded analytic inverse column gives a pointwise lower bound by
Cauchy--Schwarz. The converse for bounded data is Carleson's corona
theorem \cite{Carleson1962} and Theorem~\ref{th:row:gap}.

If $f_iU_i+gV_i=1$ with $U_i,V_i\in\Hinf$ for $i=1,2$, then
\[
 f_1f_2 U_1U_2+g(V_1+f_1U_1V_2)=1 .
\]
Both coefficients are bounded analytic even when $g$ is unbounded.
Conversely, an inverse for the product gives one for each pair by
absorbing the other bounded factor into the first coefficient.
Theorem~\ref{th:row:gap} gives the assertion on surjectivity.

Finally $X\mapsto A^{-1}X$ bijects the bounded analytic inverse
columns for $F$ with those for $FA$, with inverse $Y\mapsto AY$.
If either set is empty, both gaps vanish. Otherwise
$\|A^{-1}X\|_\infty\le\|A^{-1}\|_\infty\|X\|_\infty$ and
$\|AY\|_\infty\le\|A\|_\infty\|Y\|_\infty$. Take infima and use
the reciprocal formula of Theorem~\ref{th:row:gap}.
\end{proof}

Constant unitary mixing preserves every $G_N$ by \eqref{th:row:gram}.
Common scaling by $\lambda$ scales $\gamma$ by $|\lambda|$.
Already on constants $\gamma(a,b)=\sqrt{|a|^2+|b|^2}$, so separate
homogeneity and multiplicativity fail. For example,
$\gamma(4,1)=\sqrt{17}$ but $\gamma(2,1)^2=5$.
Assuming Treil's stable rank theorem \cite{Treil}, any scalar invariant
under both elementary shears with coefficients in $\Hinf$ is
constant on bounded onto pairs. Indeed, an onto pair is unimodular by Theorem~\ref{th:row:gap}.
The cited theorem gives $h\in\Hinf$
for which $u=f+hg$ is a unit.
The next two shears take $(u,g)$ to $(u,1)$ and then to $(0,1)$,
using coefficients $(1-g)/u$ and $-u$.

\begin{example}[Failure of the product criterion in both directions]\label{th:row:products}
The space $\HH$ is not closed under multiplication. Indeed
$(1-z)^{-b}$ for $b>0$ belongs to $\HH$ exactly when $2b<1$,
by integrating $|1-re^{it}|^{-2b}$ and using
$|1-re^{it}|^2=(1-r)^2+4r\sin^2(t/2)$. Take $b=1/3$ and square.
The following examples keep all the relevant products in $\HH$.

First take $f_1=(1-z)^a$, $f_2=(1-z)^{-a}$ and $g=1-z$ for
$0<a<1/2$. The product is $1$, while $f_1$ and $g$ tend to zero
together at $1$.

For the other direction let $0<a<1/4$ and put
\[
 F_0=1+(1-z)^{-a}\sin(\log(1-z)),\qquad g=1-F_0 ,
\]
using the branch real on the positive axis. The sine is bounded
since the imaginary part of the logarithm is bounded. Thus
$F_0^2\in\HH$. Each copy of $(F_0,g)$ has the constant inverse
$(1,1)^t$. Suppose $UF_0^2+Vg=1$ with $U,V\in\Hinf$. At
\[
 z_n=1-e^{-n\pi},\qquad
 w_n=1-e^{-n\pi-\delta_n},\qquad \delta_n=e^{-a n\pi/2}
\]
we have $F_0(z_n)=1$ and $|F_0(w_n)|\to\infty$ since
$e^{a(n\pi+\delta_n)}\sin\delta_n\to\infty$. Consequently
$U(z_n)=1$ and $U(w_n)\to0$. Put $L=\norm U_\infty+2$. The
disk with centre $z_n$ and radius $e^{-n\pi}$ lies in $\D$.
On it $(U-1)/L$ has modulus less than one and vanishes at $z_n$.
Since $|w_n-z_n|=e^{-n\pi}(1-e^{-\delta_n})$, Schwarz's lemma
on this disk gives
\[
 |U(w_n)-1|\le L(1-e^{-\delta_n})<\tfrac12
\]
for all sufficiently large $n$. This contradicts $U(w_n)\to0$.
Thus Carleson's positive
lower bound alone is insufficient for arbitrary Hardy inputs,
since $|F_0|^2+|1-F_0|\ge |F_0|^2+1-|F_0|\ge3/4$.
\end{example}

\begin{remark}[Topology of the full disk problem]\label{th:row:topology}
Multiplying both inputs by $(t-z)/(1-tz)$, $0<t<1$, creates a
common zero and preserves their norms. As $t\uparrow1$ the products
converge coefficientwise, hence weakly by boundedness, and therefore
in norm. Thus common-zero pairs and nonsurjective pairs are both
dense in $(\HH)^2$. Neither is the zero set of a continuous scalar,
since $(1,0)$ lies in neither set. The infimum in \eqref{th:row:gram}
makes $\gamma$ upper semicontinuous. By nonnegativity and the
density just proved, its continuity points are exactly its zeros.
\end{remark}

\topic{How the operator gives calculation rules}
Surjectivity supplies a vanishing criterion. To obtain calculation rules,
identify two targets if their difference can be produced using
only the first input. For $f\in\HH$ put
\[
 \mathcal I_f=\{fu:u\in\HH,\ fu\in\HH\},\qquad Q_f=\HH/\mathcal I_f .
\]
This is an algebraic quotient. Taking a closure would lose the
distinction between dense range and surjectivity. For $g\in\Hinf$
define the linear map $L_f(g)$ on $Q_f$ by $[h]\mapsto[gh]$.
This is well defined since $g(fu)=f(gu)\in \mathcal I_f$ whenever $fu\in \mathcal I_f$.
\begin{remark}[Calculation on the algebraic quotient]\label{th:row:calculus}
For $f\in\HH$ and $g\in\Hinf$ one has
\begin{equation}\label{th:row:algebra}
 \ran\mathsf T_{f,g}=\HH
 \quad\Longleftrightarrow\quad L_f(g)\text{ is onto}
 \quad\Longleftrightarrow\quad L_f(g)\text{ is invertible}.
\end{equation}
Indeed, for bounded $g$ the range of the block Toeplitz operator is $\mathcal I_f+g\HH$, proving
the first equivalence. If $\mathsf T_{f,g}$ is onto,
Theorem~\ref{th:row:gap} gives $fU+gV=1$ with $U,V\in\Hinf$.
For $h\in\HH$ we have $fUh=(1-gV)h\in \mathcal I_f$, so $L_f(V)$
is a two-sided inverse. The converse is immediate.

On applying the maps to $[h]$ we obtain the identities
\[
 L_f(g_1g_2)=L_f(g_1)L_f(g_2),\qquad
 L_f(g+fk)=L_f(g),\qquad L_f(cg)=cL_f(g)
\]
for bounded analytic $g_1,g_2,g,k$ with $fk$ bounded and $c\in\C$.
If $d=\dim Q_f<\infty$, the determinant $\Nm(f;g)=\det L_f(g)$
therefore satisfies
\[
 \Nm(f;g_1g_2)=\Nm(f;g_1)\Nm(f;g_2),\qquad
 \Nm(f;g+fk)=\Nm(f;g),\qquad \Nm(f;cg)=c^d\Nm(f;g).
\]
On the zero space the determinant is one, with $c^0=1$ even at $c=0$. By
\eqref{th:row:algebra} its vanishing is exactly the vanishing
of the Hardy-space resultant. No finite-dimensional determinant
is assumed to exist for a general pair. Section~\ref{th:div:sec}
constructs these determinants on smaller disks and explains how
they fit together when the first input must be changed.
\end{remark}

\subsubsection{Dilation and the defect on a smaller disk}\label{th:row:dilation}

Let $\mathcal A$ denote the ring of functions holomorphic on a
neighborhood of $\overline\D$. For $0<r<1$ put
\[
 x(z)=f(rz),\qquad y(z)=g(rz),\qquad
 R=\mathsf T^{(r)}_{f,g}=[M_x\ M_y],\qquad G_N(r)=G_N(x,y).
\]
This replaces $C_k$ by $r^k C_k$ in \eqref{th:row:gram}.
The functions $x,y$ belong to $\mathcal A$. Indeed for $1<\rho<1/r$
the bound $\sup_{|z|\le\rho}|f(rz)|\le
\norm f_2(1-r^2\rho^2)^{-1/2}$ follows by Cauchy--Schwarz.
In particular the set
\[
 \mathcal U_r=\{(f,g)\in(\HH)^2: |x|+|y|>0\text{ on }\T\}
\]
is open. The next assertion also applies to arbitrary $x,y\in\mathcal A$.
Each factor $b_a(z)=(z-a)/(1-\bar a z)$, $a\in\D$, is inner.
A product of finitely many of them, up to a constant of modulus
one, is a finite Blaschke product. Its degree counts these factors
with repetitions. For any inner function $u$, multiplication by
$u$ is an isometry, hence $u\HH$ is closed. Its orthogonal
complement $K_u=\HH\ominus u\HH$ is called the model space of
$u$. Write $P_u$ for the orthogonal projection onto it.

A common zero $a$ of order at least $k$ forces the length-$k$
jet of every output to vanish at $a$. We show that these are all
the restrictions on the output. The resulting number of independent
conditions is the \emph{defect}, or dimension of the cokernel
$\coker R=\HH/\ran R$.

\begin{proposition}[Range and jets]\label{th:row:jets}
Suppose $|x|+|y|>0$ on $\T$. Write $\ord_a0=+\infty$ for the
identically zero function and set
\[
 \nu_a=\min(\ord_a x,\ord_a y),\qquad
 d=\sum_{a\in\D}\nu_a,\qquad
 B(z)=\prod_{\nu_a>0}\left(\frac{z-a}{1-\bar a z}\right)^{\nu_a}.
\]
Then, with $X=x/B$ and $Y=y/B$,
\[
 \ran R=B\HH,\qquad \ker R=\binom{-Y}{X}\HH,\qquad
 \ker R^*=K_B,\qquad \dim K_B=d .
\]
Taking Taylor jets at the common zeros gives an isomorphism
of $\Hinf$-modules
\begin{equation}\label{th:row:quotient}
 \HH/B\HH\simeq\bigoplus_{\nu_a>0}\C[w]/(w^{\nu_a}),
 \qquad w=z-a\text{ in the summand at }a .
\end{equation}
\end{proposition}
\begin{proof}
There are finitely many common zeros. The functions $X,Y$
have no common zero on $\overline\D$. If $X\ne0$, interpolate
$1/Y$ by a polynomial $V$ at every zero of $X$ on this closed
disk through one less than its order. Then $U=(1-VY)/X$
belongs to $\mathcal A$. For $X=0$ use $V=1/Y$, $U=0$.
Thus $UX+VY=1$, giving the range assertion. If $Xu+Yv=0$ then
$(u,v)^t=(-Y,X)^t(Uv-Vu)$, proving the kernel assertion.
Hermite interpolation realizes arbitrary jets. A function with
all the specified jets zero is divisible by $B$ in $\HH$ since
the quotient is holomorphic and $1/B$ is bounded near $\T$.
The jet map intertwines multiplication, so \eqref{th:row:quotient}
and the dimension formula follow.
\end{proof}

\begin{remark}[Reduction to Kon's boundary hypothesis]\label{th:row:kon}
Right multiplication by a matrix in $GL_2(\mathcal A)$ preserves
the range and each $\nu_a$, since the matrix and its inverse preserve
the ideal of germs at $a$. Indeed, on a common neighborhood of
the closed disk the determinant is nonzero after shrinking the
neighborhood, so the adjugate formula gives both reverse
combinations there. For a jointly nonvanishing pair on
$\T$, the forbidden parameters for $x+cy$ are the values of $-x/y$
on the part of $\T$ where $y\ne0$. Cover the open set of angles
where $y(e^{it})\ne0$ by the countably many closed intervals
$[a,b]$ with rational endpoints contained in that set.
On each interval the ratio is smooth and hence Lipschitz, with
some constant $K$. Dividing the interval into $n$ equal parts
covers its image by $n$ closed disks of radius $K(b-a)/n$.
Their total area is at most $\pi K^2(b-a)^2/n$, which tends to
zero. Thus the set of forbidden parameters has planar measure
zero. If $y$ vanishes identically this set is empty.
Discarding the first admissible value still leaves admissible
parameters, so choose distinct $c_1,c_2$. The pair
$(x+c_1y,x+c_2y)$ is obtained by an invertible constant change
and both entries are nonzero on the circle. Hence the nullity count
of \cite[p.~222, Theorem~2]{Kon1986Haifa} also gives the count for
the original pair by the transpose relation above.

The surjectivity test for a product in
one slot holds by Corollary~\ref{th:row:corona}. The defects need not
add, since for $x_1=x_2=y=z$ the pairs $(x_i,y)$ and $(x_1x_2,y)$
all have defect one.

For bounded analytic data satisfying
$\liminf_{|z|\to1}(|f(z)|+|g(z)|)>0$ the same range and jet argument works on the full disk.
For removal of the common Blaschke factor and the ensuing corona
argument, see \cite[proof of Theorem~1]{DouglasSarkar2010}.
Indeed, all common zeros lie in a fixed smaller disk, uniformly for
sufficiently small perturbations in supremum norm. The quotients by
the common finite Blaschke product stay bounded and have a positive
joint lower bound near the boundary and on the remaining compact
disk. Carleson's theorem supplies $U,V$.
\end{remark}

\begin{corollary}[Dilation and uniform surjectivity]\label{th:row:exhaustion}
For $f,g\in\HH$ not both zero and $0<r<1$,
the following conditions are equivalent.
\begin{equation}\label{th:dilated:test}
 \mathsf T^{(r)}_{f,g}\text{ is onto}
 \ \Longleftrightarrow\ \gamma(f_r,g_r)>0
 \ \Longleftrightarrow\ f,g\text{ have no common zero in }|z|\le r .
\end{equation}
No contour restriction is needed in this test. Along any sequence
$r_j\uparrow1$, nonvanishing at every $r_j$ tests the absence of
common zeros in $\D$, equivalently the absence of a common nonunit
factor in $\mathcal O(\D)$ by division by $z-a$.

The extra requirement for global nonvanishing is
\emph{uniformity}. In fact
\[
 \gamma(f_r,g_r)\downarrow\gamma(f,g)\quad(r\uparrow1),\qquad
 \mathsf T_{f,g}\text{ is onto}
 \ \Longleftrightarrow\
 \inf_{0<r<1}\gamma(f_r,g_r)>0 .
\]
\end{corollary}
\begin{proof}
A shared boundary zero of $x,y$ forces their joint lower bound
to vanish by continuity. Corollary~\ref{th:row:corona} and
Proposition~\ref{th:row:jets} give \eqref{th:dilated:test}.
The argument works whenever $f,g$ are holomorphic near $|z|\le r$.
Dilation of a bounded inverse column gives monotonicity and the
lower bound. Upper semicontinuity gives the reverse limiting
inequality since dilations converge in $\HH$. Apply
Theorem~\ref{th:row:gap} to conclude.
\end{proof}

\begin{example}[Two failures of uniformity]\label{th:row:localvglobal}
The function $f=g=\exp(-(1+z)/(1-z))$ is zero-free and inner, since
the real part of $(1+z)/(1-z)$ is positive in the disk and zero on
$\T\setminus\{1\}$. The range $f\HH$ is closed and proper since
$1/f(r)$ grows faster than $(1-r^2)^{-1/2}$ as $r\uparrow1$.
The pair $1-z,(1-z)^2$
has dense range $(1-z)\HH$ since the backward shift has no
eigenvector at $1$. The range misses $1$ because
$1/(1-z)\notin\HH$. Both pairs pass every smaller disk test.
\end{example}

\subsubsection{Square completions and the Toeplitz index theorem}\label{ix:sec2}

A Fredholm operator has closed range and finite-dimensional
kernel and cokernel. Its index is the dimension of its kernel
minus the dimension of its cokernel. The block Toeplitz operator $R$ has the correct
cokernel but an infinite-dimensional kernel. We add a second
output which identifies that kernel with a copy of $\HH$. This
produces a square Toeplitz operator whose index records exactly
the defect of the original block Toeplitz operator.

We recall the classical formula in the convention of
\cite[pp.~171--173]{TradlerWilsonZeinalian2016}.
\begin{theorem}[Block Toeplitz index theorem]\label{th:row:blockindex}
For a continuous $n\times n$ matrix symbol $\Phi$ on $\T$,
the Toeplitz operator
$T(\Phi)h=P_+(\Phi h)$ on $(\HH)^n$ is
Fredholm if and only if $\det\Phi$ is nowhere zero on $\T$.
In that case
\[
 \boxed{\quad\ind T(\Phi)=-\operatorname{wind}(\det\Phi,0).\quad}
\]
Here $P_+$ projects onto the nonnegative Fourier modes and
the circle is traversed counterclockwise.
\end{theorem}

For the completion
below we also prove the formula directly.

Under the assumptions of Proposition~\ref{th:row:jets}, put
$s=|x|^2+|y|^2$ on $\T$. For the Fourier coefficients $\ell_j$
of $\log s$ define the normalized outer factor
\begin{equation}\label{th:row:Q}
 Q(z)=\exp\left(\ell_0/2+\sum_{j\ge1}\ell_jz^j\right).
\end{equation}
The function $\log s(e^{it})$ is real analytic and periodic, hence
extends to a strip about the real axis. Shifting the Fourier
integrals gives exponential coefficient decay. Thus $Q,1/Q\in
\mathcal A$, $Q(0)>0$, and $|Q|^2=s$ by conjugate symmetry.
These conditions determine $Q$ by the maximum principle applied
to the ratio and its reciprocal.

\begin{proposition}[Index and coefficient formulas]\label{th:row:index}
Let $w=(p,q)^t=(-Y,X)^t/Q$ and $\mathcal K=\ker R$. Then
$\mathcal K\ominus z\mathcal K=\C w$. The operator
\[
 \mathcal S=\begin{bmatrix}R\\M_w^*\end{bmatrix}=T(\Phi),
 \qquad
 \Phi=\begin{bmatrix}x&y\\\bar p&\bar q\end{bmatrix}
\]
is injective with range $B\HH\oplus\HH$. For $\Psi=\Phi^{-1}$
on $\T$ and $B=\sum_{k\ge0}B_kz^k$, one has
\begin{equation}\label{th:row:indexseries}
 -\ind\mathcal S=d
 =\sum_{k\in\mathbb Z} k\,\tr(\Phi_k\Psi_{-k})
 =\tr P_B=\sum_{k\ge1} k|B_k|^2 ,
\end{equation}
where subscripts on matrix symbols denote Fourier coefficients.
\end{proposition}
\begin{proof}
Multiplication by $w$ is isometric since $|X|^2+|Y|^2=s$ on
$\T$. It maps $\HH$ onto $\mathcal K$ by Proposition~\ref{th:row:jets}.
The assertion about the wandering space follows by taking the
image of $\HH\ominus z\HH$. The adjoint $M_w^*$ maps $\mathcal K$
unitarily onto $\HH$ and annihilates $\mathcal K^\perp$, on which
$R$ is a bijection onto $B\HH$. This proves the index assertion.
Also $\det\Phi=Bs/\bar Q=BQ$ on $\T$. Its winding number is $d$
by the argument principle, in agreement with
Theorem~\ref{th:row:blockindex}. Integrate
$\tr(\Psi\,\partial_t\Phi)/(2\pi i)$ over a period, using Jacobi's
formula and the absolutely convergent differentiated Fourier series,
to obtain the first sum. Finally $P_B=I-M_B M_B^*$ has rank $d$
and $j$th diagonal entry $1-\sum_{k=0}^j|B_k|^2=
\sum_{k>j}|B_k|^2$. Summing gives the last identity.
\end{proof}

\begin{corollary}[Surjectivity test by winding number]\label{th:row:windtest}
Let $0<r<1$ and let $f,g$ be holomorphic near $|z|\le r$ with no common zero on
$|z|=r$. For the injective completion of
Proposition~\ref{th:row:index}, with the
positive orientation on $\T$ we have
\[
  \operatorname{wind}(\det\Phi,0)
    =-\ind T(\Phi)=\dim\coker R
    =\sum_{|a|<r}\min(\ord_a f,\ord_a g).
\]

In particular,
\[
 \boxed{\quad
 R=\mathsf T^{(r)}_{f,g}\text{ is onto}
 \quad\Longleftrightarrow\quad
 \ind\mathcal S=0
 \quad\Longleftrightarrow\quad
 \operatorname{wind}(\det\Phi,0)=0 .\quad}
\]
\end{corollary}
\begin{proof}
Theorem~\ref{th:row:blockindex} identifies the winding number
with $-\ind\mathcal S$. By Proposition~\ref{th:row:index} this
is the codimension of the closed range $B\HH$ of $R$.
The degree of $B$ counts the common orders in $|z|<r$
by Proposition~\ref{th:row:jets}. Thus the codimension is
zero precisely when $R$ is onto.
\end{proof}

A shared
boundary zero already prevents surjectivity by
\eqref{th:dilated:test}. Theorem~\ref{rh:new:index} applies
Corollary~\ref{th:row:windtest} to the Hardy discriminant of a
squared zeta function on regular circles.

\begin{remark}[Choice of completion]\label{th:row:completion}
The second row of $\Phi$ is determined up to phase from the coefficient
equations for $\mathcal K$ and orthogonality to $z\mathcal K$.
Explicitly $\Phi_k$ has rows $r^k[a_k\ b_k]$ and
$[\overline{p_{-k}}\ \overline{q_{-k}}]$, with negative Taylor
subscripts interpreted as zero. Only the germs at zero enter the
scaling of the upper entries. Substitution in a convergent Taylor
series gives $[z^k]f(rz)=r^ka_k$ for $k\ge0$, also for a local
symbol whose dilate is regular. Alternatively, $I-P_B$ is the
strong limit of projections onto the spans of successive columns
of $R$ by the range formula. Both descriptions use only the input
coefficients.

The normalized completion is related to the construction in
\cite[proof of Theorem~2.4]{Treil2004}. Replacing $w$ by
$(-Y,X)^t$ multiplies the second output by the invertible $M_Q^*$
and preserves the index. To relate this to division by a monic
polynomial, write $B=P/D$ with $P$ monic and $D$ a unit.
The column obtained by dividing $(-y,x)^t$ by $B$ is $D$ times
the column obtained by dividing it by $P$. The second output
therefore changes by the invertible $M_D^*$. In fact if the
monic quotients are $u,v$, then
\[
 M_{Du}^*h_2-M_{Dv}^*h_1=M_D^*(M_u^*h_2-M_v^*h_1).
\]
Here we used $M_{Du}=M_uM_D$ and likewise for $v$.
The inverse of $M_D^*$ is $M_{1/D}^*$ since the zeros of $D$
lie outside the closed disk.
Replacing $w$ by $(-y,x)^t$ multiplies the
second output of $\mathcal S$ by $M_{BQ}^*$. This operator is onto
with kernel $K_B$, so the resulting square operator has nullity
and cokernel dimension both equal to $d$. Its index is always
zero, as its symbol determinant $s$ also shows. Thus a winding number counting
the defect here refers to the symbol $\Phi$ of the injective
completion in Proposition~\ref{th:row:index}. The original block
Toeplitz operator has infinite-dimensional kernel.
\end{remark}

\begin{example}[The index as the radius increases]\label{th:row:jumps}
For $f=(z-\tfrac13)^2(z+\tfrac34)^2$ and
$g=(z-\tfrac13)^3(z+\tfrac34)$ the index of $\mathcal S$ is
$0,-2,-3$ on the three successive intervals of $(0,1)$ cut by
$1/3$ and $3/4$. At the two excluded radii the common zero on the
circle violates the hypothesis of Proposition~\ref{th:row:index}.
\end{example}

\subsection{Local determinant formulas for the dilated resultant}\label{th:div:sec}\running{2.4\quad Local determinants}

The condition that $\mathsf T^{(r)}_{f,g}$ is onto gives a
yes-or-no answer for one pair. To follow the pair as it varies
we seek a holomorphic function that vanishes precisely when
surjectivity fails. We construct it as a determinant of the
quotient map in \eqref{th:row:algebra}. Different choices of
the first column lead to different scalar coordinates. They generate
one local ideal and define a section of a line bundle.
Proposition~\ref{th:div:obstruction} will show that even the zero
set of this section admits no single global holomorphic equation.

Throughout this subsection $0<r<1$, $(f,g)\in\mathcal U_r$, and
$x=f(r\,\cdot)$, $y=g(r\,\cdot)$. Thus $x,y$ belong to the ring
$\mathcal A$ of functions holomorphic on a neighborhood of
$\overline\D$. The dilation is bounded from $\HH$ to the supremum
norm on any disk of radius $R<1/r$, by Cauchy--Schwarz. Near any
fixed data all the contour operations below can therefore be performed
on fixed circles, also when the input topology is the $\HH$ norm.
The same formulas in $x,y$ work for functions given directly in
$\mathcal A$.

\subsubsection{The local norm}\label{th:div:normsec}

The word \emph{norm} here means the determinant of multiplication
on a finite-dimensional quotient. We call the function $h$ whose
roots index the evaluation the \emph{pivot}. Let $h\in\mathcal A$
have no zeros on $\T$, so $Q_h$ is finite dimensional by
Proposition~\ref{th:row:jets} applied to $(h,0)$. Write $a$ for
the distinct zeros in $\D$ and $m_a=\ord_a h$. Put
\[
 p_h(z)=\prod_a(z-a)^{m_a},\quad u_h=h/p_h,\quad
 B_h(z)=\prod_a b_a(z)^{m_a},\quad m=\sum_a m_a .
\]
Cancellation at the roots and nonvanishing on $\T$ make $u_h$
a unit in $\mathcal A$. For $y\in\mathcal A$ define disk evaluation by
$\Nm_1(h;y)=\prod_a y(a)^{m_a}$, with value one for the empty list.
Thus $p_h=Z_h$ and $u_h=U_h$ in the unit-disk conventions of
Definition~\ref{ap:th:resultant:value}. Definition~\ref{ap:th:frac:disk}
also treats meromorphic inputs. The next lemma identifies disk
evaluation with the algebraic norm $\Nm(h;y)=\det L_h(y)$
of \S\ref{th:row:section}.
The product defining $\Nm$ is the norm over a finite fiber,
as in Binyamini~\cite[Definition~10]{Binyamini}. For the model-space
determinant compare B\"ottcher~\cite[(6)--(7)]{Bott}.

\begin{lemma}\label{th:div:norm}
Let $C_h$ be multiplication by $z$ on $\C[z]/(p_h)$ and
$Y_h=y(C_h)$ the matrix of multiplication by the Taylor jets
of $y$ in the remainder basis $1,z,\ldots,z^{m-1}$.
The quotient multiplier $L_h(y)$ is represented both by $Y_h$
and by the compression of $M_y$ to $K_{B_h}$. In particular,
\begin{equation}\label{th:div:formula}
 \det(P_{B_h}M_y|_{K_{B_h}})=\Nm(h;y)=\Nm_1(h;y).
\end{equation}
On each chart of fixed degree $m$ the coefficients of $p_h$, the
unit $u_h$, and the matrix $Y_h$ vary holomorphically. More precisely,
fix $c\in\C$ and a Hardy pair for which $h=x+cy$ has no zero on $\T$.
There are a radius $1<\rho<1/r$ and a neighborhood of the pair in
$(\HH)^2$ such that throughout this neighborhood $u_h$ is holomorphic
and zero-free near $|z|\le\rho$, and
\[
 (f,g)\longmapsto u_h|_{\{|z|\le\rho\}}
       \quad\text{is holomorphic into }C(\{|z|\le\rho\},\C)
\]
with its supremum norm. The same disk works when interior roots
coalesce.
\end{lemma}

\begin{proof}
The spaces $h\HH$ and $B_h\HH$ coincide, since $h/B_h$ is a unit.
Hermite interpolation identifies the quotient by this space with the
direct sum of jets at the roots of $p_h$, and also with
$\mathcal P_m$ by polynomial remainders. Orthogonal representatives
give the model space $K_{B_h}$. The two matrices thus
represent the same quotient multiplier. The evaluation and nullity
of the finite matrix are given by \S\ref{ap:th:eval},
properties~\lawref{6}{1} and~\lawref{6}{3}. For fixed $h$ the
identification also works for $y\in\Hinf$, since it uses only the
interior jets and boundedness of $M_y$.

At the base pair choose $1<\rho<R<1/r$ so that $h$ has no zeros
on $1\le |z|\le R$. Such radii exist by compactness. By the
dilation estimate, the map $(f,g)\mapsto (h,y)$ is bounded linear
into the space of continuous pairs on $|z|\le R$ with its supremum
norm. Hence $h$ stays bounded away from zero on this annulus
for all nearby pairs. The argument principle fixes the degree $m$.
For $1\le k\le m$ the power sum of order $k$ of the roots of $p_h$ is
\[
 \frac{1}{2\pi i}\int_{\T}\zeta^k\frac{h'(\zeta)}{h(\zeta)}\,d\zeta .
\]
Restriction of the derivative to $\T$ is bounded by the Cauchy
estimate on the larger disk. Inversion of a nonvanishing continuous
function on the circle is holomorphic by the locally convergent
geometric series. Thus the power sums, and by Newton's identities
the coefficients of $p_h$, are holomorphic in the Hardy data.

On $|\zeta|=R$ the quotient $h/p_h$ now depends holomorphically
on those data in the supremum norm, by the same inversion argument.
The Cauchy integral
\[
 \varphi\longmapsto
 \left[z\longmapsto\frac{1}{2\pi i}
   \int_{|\zeta|=R}\frac{\varphi(\zeta)}{\zeta-z}\,d\zeta\right]
 \qquad (|z|\le\rho)
\]
is bounded between the corresponding spaces of continuous functions,
with norm at most $R/(R-\rho)$. It takes $h/p_h$ on the circle to
$u_h$ on the smaller disk. Exact cancellation with multiplicity
inside $\D$ and nonvanishing on the annulus show that $u_h$ is
holomorphic and zero-free there, including a neighborhood of the
closed disk of radius $\rho$.

Finally, for $m>0$ the companion matrix $C_h$ has polynomial
entries in the coefficients of $p_h$. The formula
\[
 Y_h=\frac{1}{2\pi i}\int_{\T}y(\zeta)(\zeta I-C_h)^{-1}\,d\zeta
\]
follows on each jet block by Cauchy's formula for derivatives.
The resolvent exists on the fixed contour and depends holomorphically
on the matrix there, proving the assertion for $Y_h$. For $m=0$,
$p_h=1$ and the quotient space is zero-dimensional. The argument
also applies directly to $h,y$ varying in supremum norm on any
fixed larger closed disk on which they are holomorphic.
\end{proof}

If $f$ does not vanish on $|z|=r$, the substitution $w=rz$ now gives
\[
 \det L_{f_r}(g_r)=\Nm_r(f;g).
\]
For $f=z-b$, $|b|<r$, this determinant on the one-dimensional
quotient is $g(b)$. Surjectivity alone distinguishes only
$g(b)=0$ from $g(b)\ne0$.

For rank, multiplication, scaling and shears see
\S\ref{ap:th:eval}, properties~\lawref{6}{3}, \lawref{6}{7},
\lawref{6}{8} and~\lawref{6}{10}. The B\'ezout solutions in
property~\lawref{6}{4} there can also be chosen locally
holomorphically in the Hardy data. For $m>0$ the polynomial $V$
representing $\operatorname{adj}(Y_h)[1]$ depends holomorphically
on the matrix entries. For $U=(\Nm(h;y)-yV)/h$, use the same
division on a larger circle and Cauchy integral as in the lemma.
In detail, choose $1<R<1/r$ with $h$ zero-free on the intervening
closed annulus. Restriction after dilation is bounded linear
from $\HH$ to $C(R\T)$ by the reproducing-kernel estimate,
so the lower bound for $|h|$ persists nearby. Inversion in
$C(R\T)$ is holomorphic by the norm-convergent geometric series.
Since the adjugate and determinant are polynomial, the boundary
quotient depends holomorphically on the pair. Cauchy integration
is bounded linear into the supremum norm on every smaller closed
disk. The numerator is divisible by $h$ there by the adjugate
identity in the finite algebra. The integral thus gives the
desired holomorphic choice jointly in the two inputs. For $m=0$
use $U=1/h$ and $V=0$ by the same inversion argument.

For a related Riemann--Hilbert problem Bertola~\cite[Theorem~2.2 and
Remark~3.2]{Bertola} gives a Fredholm determinant test for solvability
and discusses a moment determinant in the remark. In our setting
another matrix with the same determinant up to sign is
\begin{equation}\label{th:div:moment}
 \det\left[\frac1{2\pi i}\int_\T
       \frac{z^{i+j}y(z)}{p_h(z)}\,dz\right]_{i,j=0}^{m-1}
       =(-1)^{m(m-1)/2}\Nm(h;y).
\end{equation}
Taking $y=p_h'$ gives the discriminant of $p_h$. We return to
the general numerator in Proposition~\ref{th:pole:raw}.
For distinct roots $a_k$ the matrix is
$V\diag(y(a_k)/p_h'(a_k))V^t$, where $V_{ik}=a_k^i$.
The squared Vandermonde cancels $\prod_k p_h'(a_k)$ up to the
indicated sign. Perturbing the polynomial to separate its roots
gives the formula for repeated roots by continuity.

\subsubsection{The common-zero locus}

Let $\mathcal Z_r\subset\mathcal U_r$ be the set of pairs that share
a zero in $|z|<r$. If $x$ has a zero on the circle, we cannot
use it as the pivot. Adding a multiple of $y$ leaves all common
zeros unchanged and lets us avoid such a contour zero. For
$c\in\C$ put
\[
 h=x+cy,\qquad D_c(f,g)=\Nm(h;y)
\]
on the open set where $h$ is nonzero on $\T$. We call such a
choice of $c$ admissible and its open set a chart.
Since $(x+cy)u+yv=xu+y(v+cu)$, this change preserves the range of the block Toeplitz operator. Thus on every such chart
\[
 D_c(f,g)=\det L_{x+cy}(y),\qquad
 D_c(f,g)=0\ \Longleftrightarrow\
 \mathsf T^{(r)}_{f,g}\text{ fails to be onto}.
\]
This construction requires no common zero on the contour.
If the two inputs share a contour zero, \eqref{th:dilated:test}
still decides the question even though no such chart is available.

By a holomorphic divisor
here we mean a system of local holomorphic equations whose ratios
extend to nowhere vanishing holomorphic functions on overlaps.
Its support is the set where the local equations vanish. We call
the divisor \emph{reduced} if a local holomorphic equation divides
any holomorphic germ some positive power of which it divides.
Thus the local principal ideal is radical. A germ records a function
up to agreement on a possibly smaller neighborhood. The support
is \emph{irreducible} if it cannot be written as the union of two
proper closed analytic subsets. Order at a pair means the degree of
the first nonzero homogeneous Taylor term in the two functions.
Multiplication by a holomorphic unit leaves this degree unchanged.

\begin{theorem}\label{th:div:geometry}
The equations $D_c$ define a reduced divisor with support
$\mathcal Z_r$. Its order in the full space of Hardy pairs at a point of
$\mathcal U_r$ is
\[
 d=\sum_{a\in\D}\nu_a,\qquad \nu_a=\min(\ord_a x,\ord_a y).
\]
This is the dimension of the cokernel of the dilated block Toeplitz operator.
The support is irreducible, and its smooth points are precisely those
with $d=1$. At each point one may choose $c$ with
$\ord_a h=\nu_a$ at every common zero. For such a choice the leading
term of $D_c$ in variations $(\xi,\eta)$ of $(x,y)$ is a nonzero
constant times
\begin{equation}\label{th:div:cone}
 \prod_{\nu_a>0}
 \left(\eta(a)-(y/h)(a)\big(\xi(a)+c\eta(a)\big)\right)^{\nu_a}.
\end{equation}
\end{theorem}

\begin{proof}
 On $\T$ avoid the values $-x/y$ where $y\ne0$. This image is covered by
countably many smooth arcs and has planar measure zero. Avoid also the
finitely many cancellations of the lowest nonzero jets at common roots. Thus
$h=x+cy$ is nonzero on $\T$ and has order $\nu_a$ at each shared $a$. The
contour condition persists nearby.

If $h_i=x+c_i y$ are two choices, put $m_i=\deg p_{h_i}$, $\delta=c_2-c_1\ne0$. Then
\begin{align*}
 \delta^{m_1}D_{c_1}&=\Res(p_{h_1},p_{h_2})\Nm(h_1;u_{h_2}),\\
 (-\delta)^{m_2}D_{c_2}&=(-1)^{m_1m_2}\Res(p_{h_1},p_{h_2})\Nm(h_2;u_{h_1}).
\end{align*}
The last factors are units. Moreover $\min(\ord_a h,\ord_a y)=\nu_a$ by the
invertible change $(x,y)\mapsto(h,y)$, so every chart detects the same common
zeros and minimum orders. The quotients $u_h$ depend holomorphically by
division on the circle and Cauchy's formula inside. This proves compatibility
even at collisions.

\emph{Order.} By Lemma~\ref{th:div:norm} and
\S\ref{ap:th:eval}, property~\lawref{6}{3}, the nullity of $Y_h$ is $d$. A
holomorphic matrix of nullity $d$ at a point has determinant of order at least
$d$, by constant basis changes and expansion in the $d$ vanishing columns.
Along $(x-ct,y+t)$ the pivot $h$ stays fixed. The product
$\prod_{h(a)=0}(y(a)+t)$ has order exactly $d$ by our choice of $c$. This
proves equality on every chart. The variations correspond to polynomial
changes of the original Hardy data. The range formula in
\S\ref{th:row:section} identifies $d$ with the cokernel dimension.

\emph{Leading term.} For this choice of $c$ we obtain \eqref{th:div:cone} as
follows. The quotient $y/h$ is regular near each shared root. At any nearby
zero of $h+t(\xi+c\eta)$ the perturbed $y+t\eta$ equals $t$ times the bracket
in \eqref{th:div:cone} evaluated there. By the argument principle we multiply
over the $\nu_a$ roots converging to $a$. All other factors have nonzero limits.

\emph{Reducedness.} Fix any admissible $c$. Use the bounded
invertible change of Hardy data $(f,g)\mapsto(f+cg,g)$, denoting
their dilates by $(h,y)$. Write $D(h,y)=\Nm(h;y)$. We show that
every holomorphic germ $\varphi$ vanishing on $\{D=0\}$ is divisible
by $D$. Take representatives on a common neighborhood. At the base
point $D(h,y+t)=\prod_{h(a)=0}(y(a)+t)$ is a monic polynomial in
$t$, possibly the constant one. Choose $\epsilon>0$ so that the
closed $t$-disk stays in this neighborhood and the denominator
has no zero on $|t|=\epsilon$. By compactness the same holds
for all nearby data. The function
\[
 q(h,y)=\frac{1}{2\pi i}\int_{|t|=\epsilon}
           \frac{\varphi(h,y+t)}{D(h,y+t)}\,\frac{dt}{t}
\]
is holomorphic there, by uniform holomorphic dependence on the
circle. For dense nearby data the interior zeros of $h$ are simple
and $y$ takes distinct values on them. Indeed, for nonconstant $h$
a small constant perturbation avoids the finitely many critical
values on the closed disk. A nonzero constant pivot has no zeros.
Next add a small multiple of $z$ to $y$ keeping $h$ fixed, avoiding
finitely many coefficients. Both perturbations lift to arbitrarily
small polynomial perturbations in the original Hardy norm.
For such data all zeros in $t$ are simple and the quotient under
the integral has removable singularities there. Cauchy's formula
gives $\varphi=Dq$, including when $t=0$ is a root. Continuity
extends the equality to all nearby data. In particular, if a power
of a germ belongs to $(D)$, the germ vanishes on the zero set and
so already belongs to $(D)$. In fact $(D)$ is exactly the ideal of
germs vanishing on the locus. Any other generator $E$ of this ideal
has the form $E=uD$ with $u$ a unit. Indeed $D=vE$ for a germ $v$,
so $uv=1$ wherever $D\ne0$, hence throughout by continuity and
the finite order just proved. Equality of zero sets alone does
not give this conclusion. At a point with $d=1$, $D$ and $D^2$
have the same zeros but have orders one and two.

\emph{Smoothness.} Order one gives smoothness by the implicit
function theorem. Conversely, if the support is smooth locally,
straighten it in holomorphic coordinates. Any transverse coordinate
vanishing on this submanifold belongs to $(D)$ by the preceding
argument. Its nonzero differential forces $D$ to have order one.

\emph{Irreducibility.} $\mathcal U_r$ is path connected. If $g=0$, first
change it to $1$ keeping $f$ fixed. For $g\ne0$, add a large constant $C$ to
$f$ along a path avoiding the finitely many forbidden values at zeros of $g$
on the contour. Take $|C|>\max_{|a|=r}|f(a)|$ and follow $(C+tf,tg)$ from
$t=1$ to $0$, leading to $(C,0)$, then to $(1,0)$. The map
$(a,F,G)\mapsto((z-a)F,(z-a)G)$ from $\{|a|<r\}\times\mathcal U_r$ onto
$\mathcal Z_r$ is holomorphic, using $H^2$ division at a zero. Two proper
closed analytic subsets covering $\mathcal Z_r$ would pull back to such a
cover of a connected complex manifold, impossible by the identity theorem.
\end{proof}

\begin{remark}[Comparison with polynomial singularities]\label{th:div:submersion}
Use the Hardy coordinates $(F,G)=(f+cg,g)$, so $h=F_r$ and
$y=G_r$. For $m>0$ write $y=b+p_hv$, where $\deg b<m$
and $v$ is holomorphic near the closed disk. At each root
$a$ of $p_h$ one has $(p_h+b)(a)=y(a)$. Both polynomials are
monic of degree $m$, so the root formula with repetitions gives
\[
 \Res(p_h,p_h+b)=\prod_{p_h(a)=0} y(a)=D_c.
\]
The map to this pair of monic polynomials is a holomorphic
submersion. Indeed, differentiating $h=p_h u_h$
gives $\delta p_h=(\delta h/u_h)\bmod p_h$. Interpolation realizes
every such variation, and with $h$ fixed, polynomial variations of
$y$ give every $\delta b$. The target is finite dimensional, so the
surjective differential has a bounded right inverse. This also
exhibits the local reduction to classical resultant singularities.
Compare the sparse singular-locus result under the support hypotheses
of \cite[Corollary~2.8]{Statnik} and the homogeneous multiplicity
formula via projective degrees in \cite[Theorem~1.4]{Dogan}.
The proof of Theorem~\ref{th:div:geometry} is independent of those results.
\end{remark}

The local products need not agree as numbers. To interpret
them as coordinates of one object, attach a one-dimensional
complex vector space to each pair. Choose a basis vector $e_c$
(a local frame) on each chart and identify the bases on overlaps
by $e_b=(D_c/D_b)e_c$, using the holomorphic unit extending the
quotient even where both products vanish. This defines a line
bundle $\mathcal L_r$. A section assigns a vector in each fiber.
In particular $D_c e_c=D_b e_b$ on overlaps. The units just computed give
its transition functions, satisfying the cocycle identity by
continuity from the complement of the divisor. We call
$\sigma_r=D_c e_c$ the \emph{Hardy resultant section} at radius $r$.
This is the determinant section associated with the dilated operator.
On $\mathcal U_r$ its value is a vector in a one-dimensional space
and its vanishing is independent of the frame. In particular
\[
 \sigma_r(f,g)\ne0
 \ \Longleftrightarrow\ \mathsf T^{(r)}_{f,g}\text{ is onto}.
\]

Why use a line bundle? The next proposition rules out a
single scalar equation. It also measures the obstruction on a
sphere. The first Chern number of a line bundle on a sphere is
the winding number of the change of frame along the common
boundary of two trivializing caps, up to orientation.

\begin{proposition}\label{th:div:obstruction}
There is no holomorphic function on $\mathcal U_r$ whose zero set
is $\mathcal Z_r$. The first Chern class of $\mathcal L_r$ has
pairing of absolute value one with a two-sphere in $\mathcal U_r$.
\end{proposition}

\begin{proof}
Restrict any proposed function to $f=z-a$, $g=b$. As $a$ varies
over $\C$, the winding around zero of its restriction to $|b|=1$
is constant, since every point with $|b|=1$ stays in
$\mathcal U_r\setminus\mathcal Z_r$, even at $|a|=r$. We apply the
argument principle only on slices with $|a|\ne r$.
For $|a|<r$ the only zero in the $b$-plane is $b=0$,
so the winding is positive by the argument principle. For $|a|>r$
it is zero, a contradiction.

Take $a=r+t$ with $t$ real and $t^2+|b|^2=\epsilon^2$,
$0<\epsilon<r$. This entire sphere is in $\mathcal U_r$.
The only zero of $\sigma_r$ occurs at $t=-\epsilon$, $b=0$.
There $c=0$ is an admissible choice and $D_0=b$ in the local
coordinate $b$ on the sphere. Trivialize by $e_0$ on a small cap
and by $\sigma_r$ off the pole. The transition on the boundary of
the cap has winding number of absolute value one, which computes
the Chern number by the clutching description of a line bundle
on a sphere.
\end{proof}

\subsubsection{Interchange, normalization, and discriminants}\label{th:div:swap}

\begin{remark}[Interchange and joint torsion]\label{th:div:jointtorsion}
Suppose $x$ and $y$ are both nonzero on $\T$, and write
$m=\deg p_x$, $n=\deg p_y$. The two orders of evaluation in
\S\ref{ap:th:eval}, properties~\lawref{6}{5} and~\lawref{6}{9},
differ by a holomorphic unit. This unit has an operator interpretation.
We use the Carey--Pincus convention for joint torsion, as in
\cite[preprint, p.~2, (1.2)]{KaadNest}. In this convention
\[
 \operatorname{JT}(M_x,M_y)
 =(-1)^{mn}\frac{\Nm(x;u_y)}{\Nm(y;u_x)} .
\]
Indeed, $M_x,M_y$ commute and are Fredholm since each symbol
is a finite Blaschke product times an invertible multiplier.
For each point $a$ of the union of the two zero sets in $\D$, write
$x=(z-a)^{m_a}x_a$ and $y=(z-a)^{n_a}y_a$ with $x_a(a)y_a(a)\ne0$.
The Carey--Pincus formula gives
\[
 \operatorname{JT}(M_x,M_y)
 =\prod_a(-1)^{m_a n_a}\frac{y_a(a)^{m_a}}{x_a(a)^{n_a}} .
\]
Substitute $x=p_xu_x$ and $y=p_yu_y$. Each ordered pair $a\ne b$
contributes $((a-b)/(b-a))^{m_a n_b}$ from the monic factors.
Together with the signs for $a=b$ these give
$(-1)^{\sum_{a,b}m_a n_b}=(-1)^{mn}$. The units contribute
$\Nm(x;u_y)/\Nm(y;u_x)$. When the zero sets are disjoint the
product is $\Nm(x;y)/\Nm(y;x)$, so the first display extends
that quotient across the common-zero locus. In particular no
cancellation of two zero determinants is involved at a common
root. The product uses only the first nonzero local coefficients
in the fixed coordinate $z-a$. To see joint holomorphy even
at collisions, fix the circle free of boundary zeros. The
counts $m,n$ are locally constant by Rouch\'e's theorem. The
numerator and denominator of the signed quotient are holomorphic
by evaluation in the two finite algebras with the varying unit
as second input. Neither can vanish, since each unit is nonzero
on the entire closed disk. This proves holomorphy and nonvanishing
without choosing local root labels. The product is independent of the order
of the roots and of the bases used to compute the quotient
determinants. In the exact-sequence description the same
basis change in a common homology space multiplies the two
volumes in the ratio by the same determinant, which cancels.

For example, $x=z$ and $y=2$ give joint torsion $2$ in this
convention. The shift has Fredholm index $-1$ here and Koszul index
$+1$ in \cite[preprint, Example~3.4(4)]{KaadNest}. With that
Koszul index, the local symbol in
\cite[preprint, Theorem~5.3 and Proposition~6.6]{KaadNest}
gives $1/2$ in this example. We use (1.2) of that preprint
throughout for the Carey--Pincus torsion.
\end{remark}

\begin{remark}[The normalized scalar as a local equation]\label{th:div:scalarcoordinate}
Still assuming that $x,y$ are separately nonvanishing on $\T$,
the normalized scalar of Definition~\ref{ap:th:resultant:value} is
\[
 \Res^{\mathrm{norm}}_r(f,g)
 =r^{-mn}u_x(0)^nu_y(0)^m\Res(p_x,p_y)
 =r^{-mn}\Res^{\mathrm{norm}}_1(x,y).
\]
Indeed, the monic polynomial of the interior roots of $f$ in the
original coordinate is $r^m p_x(z/r)$, with unit $r^{-m}u_x(z/r)$.
The analogous formulas hold for $g$. Scaling each of the $mn$
root differences contributes $r^{mn}$ and the two unit values
together contribute $r^{-2mn}$, as in \S\ref{ap:th:normalized},
property~\lawref{3}{12}.
Combining \eqref{ap:th:norm:unitproduct} with
Lemma~\ref{th:div:norm} gives the change of frame
\[
 \Res^{\mathrm{norm}}_r(f,g)=
 \frac{r^{-mn}u_x(0)^nu_y(0)^m}{\Nm(x;u_y)}\,D_0(f,g).
\]
The multiplier is holomorphic and never zero. Thus $\Res^{\mathrm{norm}}_r$ vanishes
precisely when $\mathsf T^{(r)}_{f,g}$ fails to be onto, with the
same order $d$ as the determinant section. This coordinate is
available on a smaller open set than $\mathcal U_r$. For example,
$x=1-z,\ y=1$ give surjectivity via the second input, while the
first input has a boundary zero and the normalized scalar is undefined.

For $f=A(z-a)$ and $g=B(z-b)$ with $|a|,|b|<r$ and $AB\ne0$,
the quotient determinant is $B(a-b)$ and the normalized value
is $AB(a-b)$. The product, scaling, interchange and substitution
rules are in \S\ref{ap:th:normalized},
properties~\lawref{3}{7}--\lawref{3}{9} and~\lawref{3}{12}.
\end{remark}
The following example isolates the effect of a shear even when
both second inputs have the same polynomial degree.

\begin{example}[Failure of the shear identity]\label{th:div:shear}
Let $x=z-a$, $y_t=z-b+tz(z-a)$,
$0<a<b<1$. For small $t$, $y_t$ has one interior zero. The unit $u_{y_t}$ is
linear with slope $t$ for $t\ne0$, and tends to $1$. Hence
\[
 \Res^{\mathrm{norm}}_1(x,y_t)=(a-b)\frac{u_{y_t}(0)}{u_{y_t}(a)}
           =(a-b)\big(1-ta+O(t^2)\big).
\]
For $t$ small and nonzero, $y_t$ and $y_{2t}$ both have degree two and
$y_{2t}-y_t=tzx$. The classical shear is allowed and $\Nm(x;y_t)=a-b$ throughout.
The normalized values at $t$ and $2t$ differ even at this fixed
degree. Indeed, write $\beta_t$ for the interior root. Then
$u_{y_t}(z)=1+t(\beta_t-a+z)$ by coefficient comparison.
Equality would give $ta/(1+t\beta_t)=2ta/(1+2t\beta_{2t})$,
hence $1=2t(\beta_{2t}-\beta_t)$. This is impossible for sufficiently
small nonzero $t$, since $|\beta_{2t}-\beta_t|<2$.
\end{example}

\topic{Discriminants and repeated zeros}
By \S\ref{ap:th:eval}, property~\lawref{6}{13}, the unit relating
the evaluation discriminant of $x$ to $\Disc(p_x)$ is
$\Nm(x;u_x)$. Lemma~\ref{th:div:norm} identifies it with an
invertible multiplier's determinant. Differentiating $x=f_r$
in the scaled variable requires no assumption that $f'\in H^2$.
For products of the monic factors we use \eqref{ap:th:cl:disc}.

\begin{remark}[An obstruction to the two shear laws]\label{th:div:shearlaws}

Suppose a scalar is nonzero at some pair with fixed counts $m,n$,
has bidegree $(n,m)$ there under small separate scalings, and is
invariant under all small constant shears in both directions in a
neighborhood. For $E_{ij}(a)=I+a e_{ij}$ and $t=1+ab$ one checks
by multiplication that
\[
 \diag(t,t^{-1})=E_{12}(a)E_{21}(b)E_{12}(-a/t)E_{21}(-bt).
\]
For small $a,b$ all intermediate pairs remain in the neighborhood.
Invariance forces $t^{n-m}=1$ for every $t$ near one. Hence $m=n$.
\end{remark}

\subsection{The Hardy Resultant Divisor and Its Szeg\H{o}--Widom Metric}\label{th:met:sec}\running{2.5\quad The Szeg\H{o}--Widom metric}

The product $D_c$ of \S\ref{th:div:sec} depends on the
chosen pivot $x+cy$. The Gram matrices do not. To measure
the determinant section independently of the pivot,
we seek a positive weight $w_c$ such that $w_c|D_c|^2$ has the
same value in every chart. Equivalently, give the line bundle
$\mathcal L_r$ a Hermitian metric, a squared length
$\|\alpha e_c\|^2=w_c|\alpha|^2$ for each vector in each fiber.
The central question concerns a pair at which $D_c=0$. Does the
ratio of the limiting determinant to $|D_c|^2$ extend there as a
strictly positive weight?

The loop determinant metric and the one-zero insertion factor have
precedents described in Remark~\ref{th:met:prior}. Our aim here is to
express that metric in the holomorphic coordinates of
\S\ref{th:div:sec} on the original Hardy space, including at a
collision. We give two calculations. The first removes a Blaschke factor
and gives the weight in terms of values of analytic functions.
The second constructs the section by taking a quotient of the
block Toeplitz operator. Both calculations will use the determinant of
an operator of the form identity plus a perturbation with
summable singular values.

The pointwise calculations throughout this subsection apply to any
$x,y\in\mathcal A$ with no common zero on $\T$. Indeed any such
pair can be written as $f(r\,\cdot),g(r\,\cdot)$ for some $r<1$
sufficiently close to one, by taking $f(z)=x(z/r)$ and
$g(z)=y(z/r)$. This allows division by Blaschke factors and
composition even if the radius used to represent the data changes.
For the assertions about families on $\mathcal U_r$ we keep $r$ fixed.

Retain $s,Q$ from \eqref{th:row:Q}, and put
\[
 L=\exp\int_\T\log s\,dm=|Q(0)|^2,\quad
 F=x/Q,\quad G=y/Q,\quad H=M_FM_F^*+M_GM_G^* .
\]
Thus $|F|^2+|G|^2=1$ on $\T$. The number $L$ is the geometric
mean of the squared boundary norm. The normalization by $L^N$ will
remove precisely the determinant of the triangular factor
introduced by $Q$.

Recall the operator ideals used below. Singular values are the
eigenvalues of $(T^*T)^{1/2}$ for a compact operator $T$, with
multiplicities. Their $\ell^1$ and $\ell^2$ norms give the trace
norm and Hilbert--Schmidt norm. The operators for which these
norms are finite form the trace class $\mathcal S_1$ and the
Hilbert--Schmidt class $\mathcal S_2$, respectively. The squared
Hilbert--Schmidt norm is also the sum of the squared absolute
matrix entries in orthonormal bases.
For $A\in\mathcal S_1$, write $\fd(I+A)$ for the Fredholm
determinant, the product of $1+\lambda$ over the nonzero
eigenvalues $\lambda$ of $A$ counted with algebraic multiplicity.
We use its standard multiplication, continuity, analyticity and
invertibility properties
\cite[Sections~3 and~5]{Bornemann}. In particular finite-rank
compression of a trace-class perturbation along projections increasing
strongly to the identity gives determinant convergence. This follows
by trace-norm approximation with finite-rank operators.

\begin{theorem}\label{th:met:main}
For $(f,g)\in\mathcal U_r$ the normalized Gram determinants form
a nonincreasing sequence with limit
\begin{equation}\label{th:met:E}
 \E(x,y)=\lim_{N\to\infty}\frac{\det G_N(x,y)}{L^N}
       =\fd H\in[0,1].
\end{equation}
The limit is real analytic in the Hardy data. We measure its real order by
the degree of its first nonzero homogeneous Taylor term in real
coordinates. In the frame $e_c$ of
$\mathcal L_r$ one has
\begin{equation}\label{th:met:weight}
 \E(x,y)=w_c|D_c|^2,\qquad
 w_c=\frac{(1+|c|^2)^m\,\E(p/B_h,q)}{|\Nm(h;Q)|^2},
\end{equation}
where $h=x+cy$, $m=\deg p_h$, and
\[
 p=\frac{x+cy}{\sqrt{1+|c|^2}\,Q},\qquad
 q=\frac{y-\bar c x}{\sqrt{1+|c|^2}\,Q}.
\]
The weights are positive and real analytic. They define a Hermitian
metric by $\|e_c\|^2=w_c$. The real order of $\E$ in the full
space of Hardy pairs at a point with cokernel dimension $d$ is
exactly $2d$.
\end{theorem}

\subsubsection{Two square symbols for the same finite determinants}

The rectangular block Toeplitz operator has no determinant of its own. By adjoining
a row involving conjugated data, we obtain a square matrix with
determinant exactly $\det G_N$. These square symbols serve a different purpose from the symbol
$\Phi$ of Proposition~\ref{th:row:index}. There $\det\Phi=BQ$
has winding $d$, giving $\ind T(\Phi)=-d$. For the Gram calculation set, on $\T$,
\[
 J_0=\begin{pmatrix}\bar y&-\bar x\\x&y\end{pmatrix},
 \qquad K=K(F,G)=\begin{pmatrix}\bar G&-\bar F\\ F&G\end{pmatrix}.
\]
We have $\det J_0=s$, and $K$ is unitary with determinant one
at every point of the circle. Both determinants have winding
zero, hence $T(J_0)$ and $T(K)$ have index zero. Dividing the
rows of the first symbol by $\bar Q,Q$, respectively, gives the
second.

\begin{lemma}\label{th:met:finite}
For every $N\ge1$,
\begin{align}
 \det T_N(J_0)&=\det G_N(x,y),\label{th:met:raw}\\
 \det T_N(K)&=L^{-N}\det G_N(x,y)
            =\det(P_NH|_{P_N\HH}).\label{th:met:normalized}
\end{align}
Moreover the singular values of $T_N(J_0)$ are the square roots
of the eigenvalues of $G_N(x,y)$, each with doubled multiplicity.
This last assertion and \eqref{th:met:raw} hold for any two Hardy inputs,
using just their first $N$ coefficients to form the finite matrix.
\end{lemma}

\begin{proof}
After the same permutation on rows and columns the first matrix is
\[
 \mathcal T_N=\begin{pmatrix}Y^*&-X^*\\X&Y\end{pmatrix},
 \qquad X=T_N(x),\quad Y=T_N(y).
\]
Let $J_N$ be the antilinear isometry of $\C^N$ given by
$(J_Nb)_j=\overline{b_{N-1-j}}$ for $0\le j<N$. Triangular
Toeplitz matrices satisfy $J_NXJ_N=X^*$, and similarly for $Y$.
Since $X,Y$ commute, as do their adjoints, multiplication gives
\[
 \mathcal T_N\mathcal T_N^*
   =\diag(X^*X+Y^*Y,XX^*+YY^*)
   =\diag(J_NG_N(x,y)J_N,G_N(x,y)).
\]
This proves the assertion about singular values. To determine
the determinant including its sign, suppose $Y$ is invertible and take the
Schur complement at $Y^*$ to obtain
\[
 \det(Y+X(Y^*)^{-1}X^*)\det Y^*
   =\det(YY^*+XX^*).
\]
Here $X^*,Y^*$ commute because $X,Y$ are polynomials in the
truncated shift. Perturbing $y$ by a constant gives the remaining
case. This is a commuting-block determinant identity
\cite[Theorem~3 and its variants]{Silvester}. Apply it also to
$F,G$. Triangular convolution gives
\[
 G_N(x,y)=T_N(Q)G_N(F,G)T_N(Q)^*,\qquad
 G_N(F,G)=P_NH|_{P_N\HH}.
\]
Since $\det T_N(Q)=Q(0)^N$, this proves \eqref{th:met:normalized}.
\end{proof}

A loop is a matrix function on $\T$.
For a smooth invertible loop $J$ with determinant of winding zero
we use the convention
\[
  E_{\rm W}(J)=\fd\big(T(J)T(J^{-1})\big)
\]
for the constant in the block limit theorem of Widom~\cite{Widom}.
For this order of the factors and the ratio limit, including zero,
see \cite[pp.~2--3]{BDES}. The order in \cite[Eq.~(1.3)]{CGL} is
reversed. The two products are similar when $T(J)$ is invertible.
Otherwise $T(J)$ has a nonzero kernel and cokernel since its index
is zero. Then both products fail to be invertible and both Fredholm
determinants vanish. The common value is the limit of finite Toeplitz determinants after division
by the $N$th power of the geometric mean of $\det J$, defined
using a continuous logarithm. In our two cases $\det J$ is
positive. For operators we use the commutator convention
$[A,B]=AB-BA$.

\begin{lemma}\label{th:met:hankel}
Equation~\eqref{th:met:E} holds. The limit is real analytic and
vanishes precisely when $d>0$. It is the Szeg\H{o}--Widom constant
of both $J_0$ and $K$.
\end{lemma}

\begin{proof}
For $v(z)=\sum_{j\ge0}v_jz^j$ set $J_v=(v_{i+j+1})_{i,j\ge0}$.
Subtracting the triangular convolutions from the Fourier matrix of
$|F|^2+|G|^2=1$ gives
\begin{equation}\label{th:met:hankels}
 I-H=J_FJ_F^*+J_GJ_G^*,\qquad
 \|J_v\|_{\mathrm{HS}}^2=\sum_{k\ge1} k|v_k|^2 .
\end{equation}
Indeed, in the $(i,j)$ entry the terms missing from $M_vM_v^*$
are $\sum_{l\ge1}v_{i+l}\bar v_{j+l}$. The sums converge for
$v=F,G$ by exponential decay. Thus $H$ is a positive contraction
and $I-H$ is trace class. Lemma~\ref{th:met:finite} and trace-norm
convergence give \eqref{th:met:E}. Interlacing bounds the product of
the smallest $N$ eigenvalues at size $N+1$ by the preceding
determinant, and the remaining eigenvalue is at most one.
The Fredholm determinant vanishes exactly when $H$ has a kernel.
This kernel is $K_B$ by Proposition~\ref{th:row:jets} applied to $F,G$.

For regularity, extend $s$ off the circle as
$x(z)\overline{x(1/\bar z)}+y(z)\overline{y(1/\bar z)}$.
On a fixed thin closed annulus the real part is positive at the base
pair and remains so nearby. The logarithm is real analytic there
as a map of the data into the supremum norm, by its uniformly
convergent local series. The positive Laurent projection is bounded
from this norm to the supremum norm on a disk of slightly smaller
outer radius by Cauchy's estimates. This proves real analyticity
of $Q,1/Q,F,G$ on a common larger disk. The map $v\mapsto J_v$
is bounded from that supremum norm to the Hilbert--Schmidt norm,
by \eqref{th:met:hankels}. Products of two Hilbert--Schmidt operators
are trace class with trace norm bounded by the product of the
two norms. Thus $I-H$ is real analytic in trace norm, which proves
the assertion about $\E$.

We verify this value directly in both cases. Commuting the adjoints
of the analytic multipliers in the off-diagonal entries gives
\begin{equation}\label{th:met:AA}
 A=T(K)=\begin{pmatrix}M_G^*&-M_F^*\\M_F&M_G\end{pmatrix},
 \qquad AA^*=\diag(I,H).
\end{equation}
For $D=M_{1/Q}$, analytic right factors and coanalytic left factors
in Toeplitz products give
\[
 T(J_0)=\diag(M_Q^*,M_Q)A,\qquad
 T(J_0^{-1})=
 \begin{pmatrix}
  D^*M_G&M_F^*D\\
  -D^*M_F&M_G^*D
 \end{pmatrix}.
\]
It follows that
\[
 T(J_0)T(J_0^{-1})=
 \begin{pmatrix}
 I&0\\
 M_Q(M_FD^*M_G-M_GD^*M_F)&M_Q HD
 \end{pmatrix}.
\]
The lower left block is trace class, since
$[M_v^*,M_w]=J_wJ_v^*$ for analytic $v,w\in\mathcal A$ by the
same entry calculation. A triangular shear of the identity with
trace-class off-diagonal block has determinant one, by finite-rank
approximation. The remaining diagonal block is similar to $H$.
This proves both identifications, even when the constant vanishes.
\end{proof}

\subsubsection{Inserting a finite Blaschke product}

\begin{lemma}\label{th:met:remove}
For every finite Blaschke product $B_0$,
\begin{equation}\label{th:met:factor}
 \E(B_0 x,y)=\E(x,y)\prod_{B_0(a)=0}|y(a)/Q(a)|^2 .
\end{equation}
\end{lemma}

\begin{proof}
The same $Q$ works for both pairs since $|B_0|=1$ on $\T$.
Write $\HH=K_{B_0}\oplus E_0$ with $E_0=B_0\HH$. In these
coordinates for the output and the second input,
\[
 [M_{B_0 F}\ M_G]=
 \begin{pmatrix}0&C&0\\U&V&W\end{pmatrix},
 \qquad C=P_{B_0}M_G|_{K_{B_0}} ,
\]
since $M_G E_0\subset E_0$. Multiplying the block Toeplitz operator by its adjoint gives
\[
 \begin{pmatrix}C&0\\ V&I\end{pmatrix}
 \begin{pmatrix}I&0\\0&UU^*+WW^*\end{pmatrix}
 \begin{pmatrix}C^*&V^*\\0&I\end{pmatrix}.
\]
The outer factors are finite-rank perturbations of the identity,
with determinants $\det C$ and its conjugate. Under the unitary
$M_{B_0}\colon\HH\to E_0$, the lower middle block represents $H$,
since $U=M_{B_0}M_F$ and $WM_{B_0}=M_{B_0}M_G$.
Multiplicativity and Lemma~\ref{th:div:norm} prove \eqref{th:met:factor}.
No inverse of $C$ is used.
\end{proof}

\begin{proof}[Proof of Theorem~\ref{th:met:main}]
Lemma~\ref{th:met:hankel} gives the limit. The constant unitary mixing
$(F,G)\mapsto(p,q)$ preserves every Gram matrix. At each zero of
$h$ one has $q(a)=\sqrt{1+|c|^2}\,y(a)/Q(a)$.
Apply Lemma~\ref{th:met:remove} to $(p/B_h,q)$, whose spectral factor is
$1$. This gives \eqref{th:met:weight}. The first entry $p/B_h$ is
a unit, so the remaining determinant is positive. The reflected
denominator $z^m\overline{p_h(1/\bar z)}$ of $B_h$ is a polynomial
in $z$ with conjugated coefficients. Thus
$p/B_h=u_h z^m\overline{p_h(1/\bar z)}/(\sqrt{1+|c|^2}Q)$,
with the removable value at zero. This proves real analyticity
through collisions by Lemmas~\ref{th:div:norm} and~\ref{th:met:hankel}.
On overlaps $w_b=|D_c/D_b|^2w_c$ off the divisor. With the
extended transition unit of Theorem~\ref{th:div:geometry}, continuity
gives the same identity everywhere. This is precisely the metric
law for $e_b=(D_c/D_b)e_c$. The leading term of $|D_c|^2$ is the squared modulus
of its leading homogeneous term. Multiplication by $w_c$ preserves
its real degree $2d$.
\end{proof}

\begin{remark}[Order along a holomorphic family]\label{th:met:curves}
The orders in Theorems~\ref{th:div:geometry} and~\ref{th:met:main}
may increase upon restriction. Let $p\in\mathcal Z_r$ and let $P_d$
be the first nonzero homogeneous Taylor term of $D_c$ at $p$.
Suppose a holomorphic curve of Hardy pairs has the expansion
$\lambda(t)=p+t^k v+O(t^{k+1})$ in the Hardy norm, where $k\ge1$
and $v\ne0$. Taylor expansion and homogeneity give
\[
  D_c(\lambda(t))=t^{kd}\big(P_d(v)+O(t)\big).
\]
Indeed the remainder beyond degree $d$ is $O(|t|^{k(d+1)})$.
Thus the order equals $kd$ if $P_d(v)\ne0$ and is larger
otherwise, allowing an identically zero restriction. If the order
is finite, say $j$, write $D_c(\lambda(t))=t^j a(t)$ with
$a(0)\ne0$. The squared norm is
$|t|^{2j}w_c(\lambda(t))|a(t)|^2$. The factor multiplying
$|t|^{2j}$ is real analytic with positive value
$b_0=w_c(p)|a(0)|^2$ at zero. In real coordinates $t=\xi+i\eta$
the first nonzero homogeneous term is
$b_0(\xi^2+\eta^2)^j$. Hence the real order is exactly $2j$.
For example, the Hardy curve $(z/r,z/r+t^k)$ gives the
dilated symbols $x=z$ and $y=z+t^k$.
The common multiplicity at $t=0$ is one but $D_0=t^k$, so every
even positive real order occurs on these curves. Compare the
transversality qualification in \cite[p.~3, after (1.4)]{Bertola}.
\end{remark}

\subsubsection{The holomorphic determinant line}

The loop $K$ involves complex conjugation and the outer
factor $Q$ varies real analytically. To recover the holomorphic
section, start with the block Toeplitz operator before normalization. The identity
$x(-yh)+y(xh)=0$ holds for every $h\in\HH$. Quotienting the
domain by these relations leaves a finite-dimensional kernel,
even when the two entries have shared zeros. The resulting
index-zero family has a local determinant. We construct it by
comparing the family with a nearby invertible map differing only
by finite rank.

\begin{proposition}\label{th:met:quotient}
Let
\[
 V=\binom{-M_y}{M_x},\qquad
 \mathcal X=(\HH\oplus\HH)/V\HH,\qquad
 D\colon\mathcal X\longrightarrow\HH,\qquad
 D[u,v]=xu+yv .
\]
Then $D$ is a holomorphic family of Fredholm maps of index zero,
with kernel and cokernel dimensions $d$. For every admissible $c$
there is a local holomorphic isomorphism $D_{0,c}\colon\mathcal X\to\HH$
differing from $D$ by a finite-rank map, such that
\begin{equation}\label{th:met:section}
 D_c=\fd(D_{0,c}^{-1}D),\qquad
 w_c=\fd(D'_{0,c}D_{0,c}'{}^*),\qquad
 D'_{0,c}=M_{1/Q}D_{0,c}.
\end{equation}
The adjoint uses the quotient Hilbert norm. Thus the local
determinants of this family and their metric are those of
Theorem~\ref{th:met:main}.
\end{proposition}

\begin{proof}
The relation $RV=0$ makes $D$ well defined, and
$V^*V=T(s)\ge(\min_\T s)I$ gives closed range for $V$.
For a chart with $h=x+cy$ and $m=\deg p_h$, the map
\[
 \HH\oplus\mathcal P_m\longrightarrow\HH,\qquad
 (a,b)\longmapsto ha+b
\]
is a bounded isomorphism by the remainder description in
Lemma~\ref{th:div:norm}. Its inverse varies holomorphically by the
Neumann series. In domain coordinates $(u,v-cu)$ the relation is
$(-y,h)^t$. Write $v-cu=ha+b$. Then $(u+ya,b)$ is the unique
representative in $\HH\oplus\mathcal P_m$ in these coordinates,
with inverse $(p,b)\mapsto[p,b+cp]$. This gives holomorphic local
trivializations of the quotient, including points of changing nullity.
Use the same remainder splitting on the target. Since
$xu+yv=h(u+ya)+yb$, the resulting matrix and a local replacement are
\[
 D=\begin{pmatrix}I&Z\\0&Y_h\end{pmatrix},\qquad
 D_{0,c}=\begin{pmatrix}I&Z\\0&I_m\end{pmatrix},
 \qquad Zb=(yb-Y_h b)/h.
\]
Thus $D$ is Fredholm with both defects equal to $d$, and
\[
 D_{0,c}^{-1}D=
 \begin{pmatrix}I&Z(I_m-Y_h)\\0&Y_h\end{pmatrix}.
\]
The perturbation of the identity factors through $\mathcal P_m$.
Restricting to the finite-dimensional invariant subspace
$\ran Z\oplus\mathcal P_m$, which contains the range of this
perturbation, gives $\fd(D_{0,c}^{-1}D)=\det Y_h$.
This proves the first equation in \eqref{th:met:section}. In particular
on overlaps
\[
 D_c=\fd(D_{0,c}^{-1}D_{0,b})D_b .
\]
Here both replacements act from the same quotient $\mathcal X$
to $\HH$. Factor $D_{0,c}^{-1}D$ through $D_{0,b}$ and apply
multiplicativity of the finite-rank determinant. This argument
does not divide by $D_b$ and remains valid at common zeros.
The transition determinant is a holomorphic unit, since the maps
are invertible and their difference factors locally through a fixed
finite-dimensional space. This is the local finite-rank construction
of the determinant section, with the convention that its coordinate
is the determinant of the map.

Let $\pi$ be the Hilbert quotient map. It is a coisometry and
$D\pi=R$. For $D'=M_{1/Q}D$ we therefore have $D'D'^*=H$.
Fix the chart and suppress $c$ from $D_{0,c}$. The difference
$D'_0-D'$ is finite rank, so $D'_0D_0'{}^*-I$ is trace class.
The operator $J=D'D_0'{}^{-1}$ is similar to $D_0^{-1}D$.
From
\[
 H=J(D'_0D_0'{}^*)J^*
\]
we obtain $\E=|D_c|^2\fd(D'_0D_0'{}^*)$ by multiplicativity.
The last determinant is positive since $D'_0$ is invertible.
To check continuity at the divisor, compose with the quotient
map on the right. Equivalently, one can realize the quotient using
the orthogonal projection $I-V(V^*V)^{-1}V^*$.
On the fixed domain $\HH\oplus\HH$, both
$A_0=D'_0\pi$ and $A_1=D'\pi$ depend continuously in operator norm
by the remainder coordinates above. Since $\pi\pi^*=I$,
\[
 K=D'_0D_0'{}^*-H
   =(A_0-A_1)A_0^*+A_1(A_0-A_1)^* .
\]
Here $\rank(A_0-A_1)\le m$ and $\rank K\le2m$. For nearby
parameters $p,q$ in this chart, summing the singular values gives
$\|K(p)-K(q)\|_1\le4m\|K(p)-K(q)\|$, where the subscript $1$
denotes trace norm. Thus $K$ is continuous in trace norm, as is
$H-I$ by Lemma~\ref{th:met:hankel}. Fredholm determinant
continuity now gives agreement of the two weights on the divisor
from their equality on its dense complement.
\end{proof}

There is also a holomorphic local square Toeplitz representative.
On $\T$ put
\[
 L_c=\begin{pmatrix}x&y\\-c/h&1/h\end{pmatrix}\in SL_2(\C).
\]
The block Toeplitz operator $U_c$ defined by the second row of $L_c$ satisfies $U_c V=I$, by analytic
right multiplication. Indeed the product of the second row
with $(-y,x)^t$ is $(cy+x)/h=1$, and the right factor is
analytic, so the intermediate Hardy projection can be omitted.
Thus $(\pi,U_c)$ identifies
$\HH\oplus\HH$ with $\mathcal X\oplus\HH$, since each class has
the unique representative $(I-VU_c)(u,v)^t$ in $\ker U_c$.
In these coordinates $T(L_c)=D\oplus I$. For the unitary loop in
\eqref{th:met:AA}, the block Toeplitz operator defined by its first row is a coisometry whose adjoint range
is $V\HH$, since $Q$ is a unit. The orthogonal splitting therefore
identifies $A$ up to unitaries with $I\oplus D'$. This also explains
the difference between the index-zero representative and the
index $-d$ completion in Proposition~\ref{th:row:index}.

\subsubsection{Changes of variables and the shifted Toeplitz formula}

\begin{remark}[Effect of a change of variables]\label{th:met:invariance}
Multiplying both inputs by any unit $u\in\mathcal A$ preserves $\E$.
Indeed triangular convolution contributes $|u(0)|^{2N}$ to the
numerator and the mean-value property for $\log|u|$ contributes
the same factor to the denominator. Constant unitary mixing also
preserves $\E$. If $\phi$ is a finite Blaschke product of degree
$k>0$, then
\begin{equation}\label{th:met:compose}
 \E(x\circ\phi,y\circ\phi)=\E(x,y)^k .
\end{equation}
The new spectral factor is $Q\circ\phi$ up to phase, by its boundary
modulus and invertibility. Iterating $\HH=K_\phi\oplus\phi\HH$
gives $\HH=\bigoplus_{j\ge0}\phi^j K_\phi$, since a function in
every $\phi^j\HH$ vanishes to infinite order at any zero of $\phi$.
In this decomposition $M_\phi$ is the shift of multiplicity
$\dim K_\phi=k$. Substitution in the convergent Taylor series for
$F,G$ gives $k$ copies of $H$, proving \eqref{th:met:compose}.
To see explicitly why the phase of $\phi$ is unrestricted,
write $\phi=cB$, $|c|=1$. For $x_c(z)=x(cz)$ the finite Taylor
matrix is the conjugate of the original matrix by
$\diag(1,c,\ldots,c^{N-1})$. The same conjugation works for $y$,
so the Gram determinant is unchanged. Rotation preserves the
logarithmic mean as well. Apply the formula for $B$ to $x_c,y_c$.
In particular disk automorphisms preserve the metric value.
\end{remark}

\begin{remark}[What follows from loop theory]\label{th:met:prior}
Pickrell~\cite[Section~6, between (6.2) and (6.3)]{P08} identifies
$\fd(A^*A)$ with the squared norm of the canonical Toeplitz
determinant section. Here it equals $\fd(AA^*)$ by polar
decomposition and index zero. Indeed the polar partial isometry
extends to a unitary by matching $\ker A$ with $\ker A^*$.
This unitary conjugates $A^*A$ to $AA^*$ and transports the
trace-class perturbation of the identity. Equivalently, at each
nonzero eigenvalue the intertwining operators $A$ and $A^*$
inject the respective generalized eigenspaces into each other.
At zero positivity rules out nontrivial Jordan chains, and the
two nullities agree. The determinant comparison thus includes
the case where both determinants vanish.
Compare also the projection metric of
Scott~\cite[(27)]{Scott}, the holomorphic transition laws in
Kaad and Nest~\cite[Proposition~7.3]{KN}, and the Gram block in
Basor and Pickrell~\cite[Lemma~4(a)]{BP}.

Take $k_2=K(zF,G)$. Compress its multiplication operator to
$\HH\oplus z\HH$ and identify this space with two copies of $\HH$
by $\diag(I,M_z)$. The resulting shifted operator is $T(K(F,G))$
by $M_z^*M_z=I$ and commutation of analytic multipliers.

We compute the determinant change directly. Put $S=M_z$,
$P=I-SS^*$ and $J=I-P+M_G P$. Thus $J$ fixes $z\HH$ and
sends the constant $1$ to $G$. In particular $J-I$ has rank
at most one and $\fd J=G(0)$. Since $JS=S$ and $JP=M_G P$,
\[
 M_{zF}M_{zF}^*+M_GM_G^*=J(P+SHS^*)J^* .
\]
On $\mathbb C1\oplus z\HH$ the middle factor is unitarily
equivalent to $1\oplus H$. Lemma~\ref{th:met:hankel} and
multiplicativity of the Fredholm determinant therefore give
\[
             \E(zF,G)=|G(0)|^2\E(F,G)
\]
even when either factor on the right vanishes. This is the
one-column calculation in Lemma~\ref{th:met:remove}. Moving the
zero by an automorphism and iterating gives the finite Blaschke
factor and applies also at singular pairs in \eqref{th:met:section}.

For comparison, if $G(0)\ne0$ and $F,G$ have no common zero,
both compressions are invertible by the zero test and index zero.
The shifted determinant ratio is then
$\E(F,G)/\E(zF,G)=1/|G(0)|^2$. Adjusting the phase of $G$
to make $G(0)>0$ identifies $1/|G(0)|$ with the diagonal
parameter in Pickrell~\cite[Theorem~2.1 and the text preceding (2.2)]{P11}.
For this smooth loop the ratio agrees with the formula of
Basor and Pickrell~\cite[Theorem~2.2 and (2.8)]{BP}.
\end{remark}

\subsubsection{Localization and multiplicativity of determinant lines}
\label{th:met:laws}

Enlarging the disk adds the roots in the intervening annulus.
Replacing one input by a product combines two lists of roots.
With compatible choices of coordinates both operations multiply
the corresponding scalar factors. To compare
the associated lines, take the tensor product of the local frames
and multiply their transition functions. For dual lines the
transition functions are reciprocals. The corresponding squared
lengths multiply under tensor products and invert under duality.
Contraction means pairing a functional in a dual line with a
vector in the original line. To keep track of the radius, write $\sigma_t=D_{c,t}e_{c,t}$
and $\E_t(f,g)=\E(f(t\,\cdot),g(t\,\cdot))$ on $\mathcal U_t$.
Here $e_{c,t}$ is the frame of \S\ref{th:div:sec}. In the original
variable the coordinate is
\begin{equation}\label{th:met:coord}
 D_{c,t}(f,g)=\prod_{\substack{h(a)=0\\ |a|<t}}g(a),
 \qquad h=f+cg,\qquad h\ne0\ \text{on }|z|=t .
\end{equation}
Indeed, the roots of $h(tz)$ in $\D$ are the points $a/t$ with
$h(a)=0$, $|a|<t$, with the same multiplicities. We call such a
choice of $c$ admissible at $t$.

\begin{proposition}[Localization]\label{th:met:localization}
Let $0<r<s<1$. On $\mathcal U_r\cap\mathcal U_s$ there is a unique
holomorphic section $\sigma_{r,s}$ of
$\mathcal L_s\otimes\mathcal L_r^\vee$, where $\mathcal L_r^\vee$
is the holomorphic dual of $\mathcal L_r$, such that under the natural
contraction
\begin{equation}\label{th:met:loc}
 \sigma_s=\sigma_r\otimes\sigma_{r,s},\qquad
 \E_s=\E_r\,\|\sigma_{r,s}\|^2 .
\end{equation}
The norm uses the tensor product and dual metrics. At $p=(f,g)$,
\[
 \ord_p\sigma_{r,s}
 =\sum_{r<|a|<s}\min(\ord_a f,\ord_a g).
\]
In particular the zero set consists of the pairs sharing a zero
in the intervening annulus. For $0<r<s<t<1$ the sections satisfy
$\sigma_{r,t}=\sigma_{r,s}\otimes\sigma_{s,t}$ after contraction
on the common domain.
\end{proposition}

\begin{proof}
Choose one $c$ admissible on both circles. The excluded values on
each lie in countably many smooth arcs, as in the proof of
Theorem~\ref{th:div:geometry}. The choice remains admissible in a
neighborhood of the given pair. Splitting the root list gives
\[
 D_{c,s}=D_{c,r}A_{c;r,s},\qquad
 A_{c;r,s}=\prod_{\substack{h(a)=0\\ r<|a|<s}}g(a).
\]
The annular product is holomorphic in the pair, including at a
collision. To see this, the power sum of degree $j\ge0$ of the
annular roots is
\[
 \frac{1}{2\pi i}
 \left(\int_{|z|=s}-\int_{|z|=r}\right)
 z^j\frac{h'(z)}{h(z)}\,dz ,
\]
where both circles are positively oriented. The count is locally
constant, and Newton's identities give a monic polynomial with
precisely these roots and holomorphic coefficients. By the jet
calculation of Lemma~\ref{th:div:norm}, $A_{c;r,s}$ is the determinant
of $g(C)$ for its companion matrix $C$. The resolvent formula on
$|z|=s$ gives holomorphic dependence, and the empty product equals one.

Define the section locally by
$A_{c;r,s}\,e_{c,s}\otimes e_{c,r}^\vee$. On the set where $\sigma_r$
is nonzero this is the unique map from $\mathcal L_r$ to
$\mathcal L_s$ sending $\sigma_r$ to $\sigma_s$. That set is dense
by Theorem~\ref{th:div:geometry}. The local definitions therefore
agree everywhere on overlaps by continuity, proving existence and
uniqueness. Taking squared norms gives \eqref{th:met:loc}. In particular,
if $w_{c,t}=\|e_{c,t}\|^2$, the expression
\[
  \|\sigma_{r,s}\|^2=\frac{w_{c,s}}{w_{c,r}}\,|A_{c;r,s}|^2
\]
extends $\E_s/\E_r$ real analytically even where both vanish.
Orders add in a product of nonzero holomorphic germs, since the
product of their first nonzero homogeneous terms is nonzero.
Subtracting the orders in Theorem~\ref{th:div:geometry} gives the stated
annular count. Choosing $c$ admissible at all three radii and splitting
the root list once more proves the last assertion.
\end{proof}

Fix $0<r<1$. To state multiplicativity consider the open set
\[
 \mathcal V_r=\{(f_1,f_2,g)\in(\HH)^3:
  |f_1 f_2|+|g|>0\ \text{on } |z|=r\}.
\]
Write $(\mathcal L_i,\sigma_i)$ for the pullback of
$(\mathcal L_r,\sigma_r)$ by $(f_1,f_2,g)\mapsto(f_i,g)$,
$i=1,2$. We also need the line and section for $(f_1f_2,g)$.
Since $\HH$ is not closed under multiplication, choose $r<\rho<1$
and pull back $(\mathcal L_{r/\rho},\sigma_{r/\rho})$ by
\[
 (f_1,f_2,g)\longmapsto
 \big(f_1(\rho\,\cdot)\,f_2(\rho\,\cdot),\,g(\rho\,\cdot)\big).
\]
This is a holomorphic map into $\mathcal U_{r/\rho}$, since dilation
is bounded from $\HH$ to $\Hinf$ and multiplication is continuous
on $\Hinf$. The symbols after the second dilation are exactly
$f_1(r\,\cdot)f_2(r\,\cdot)$ and $g(r\,\cdot)$. Thus the local
coordinates, frame transitions and weights are independent of $\rho$.
In particular at a collision the weight is evaluated on the same
symbols in a common pivot chart. This avoids taking the ratio of
the two vanishing section coordinates.
Denote the resulting line and section by $(\mathcal L_{12},\sigma_{12})$.
When $f_1 f_2$ belongs to $\HH$, this agrees with the original
construction at radius $r$.

\begin{proposition}[Multiplicativity of determinant lines]
\label{th:met:multiplication}
On $\mathcal V_r$ there is a unique holomorphic line bundle
isomorphism
\begin{equation}\label{th:met:tensor}
 \Phi\colon\mathcal L_{12}\longrightarrow
           \mathcal L_1\otimes\mathcal L_2,\qquad
 \Phi(\sigma_{12})=\sigma_1\otimes\sigma_2 .
\end{equation}
The analogous statement holds for a product in the second argument.
\end{proposition}

\begin{proof}
We first prove that in suitable local frames the scalar coordinates
satisfy $D_{12}=uD_1D_2$ with $u$ a holomorphic unit.

Suppose $g$ is not identically zero at the base triple. By compactness
there exists $0<t<r$ sufficiently close to $r$ that $f_1f_2,g$ have
no common zero in $t\le |z|\le r$. As the zeros of $g$ are isolated,
we may also require $g$ to be nonvanishing on $|z|=t$. Both
conditions persist for nearby triples, by uniform convergence on
compact sets. None of the three pairs has a common zero in this
closed annulus. Proposition~\ref{th:met:localization} therefore identifies
each of the three sections at radius $r$ with its section at $t$
tensored with a nowhere vanishing section. For the product pair use
the same auxiliary $\rho$ at both radii. It suffices to compare the
coordinates at $t$ up to holomorphic units.

For $F=f_1,f_2,f_1f_2$ put
\[
 P(F)=\prod_{\substack{g(a)=0\\ |a|<t}}F(a).
\]
This is a local coordinate up to a unit for the pair $(F,g)$.
In fact, choose $c$ with $F+cg$ nonzero on $|z|=t$, and put
$H=(F+cg)(t\,\cdot)$ and $Y=g(t\,\cdot)$. Then
$D_{c,t}(F,g)=\Nm(H;Y)$ and $\Nm(Y;H)=P(F)$.
For $m=\deg p_H$ and $n=\deg p_Y$ the interchange factor of
\S\ref{th:div:swap} gives
\[
 \Nm(H;Y)=(-1)^{mn}
 \frac{\Nm(H;u_Y)}{\Nm(Y;u_H)}\,P(F).
\]
The ratio involves only units, so this identity is valid also at
common roots. Now $P(f_1f_2)=P(f_1)P(f_2)$ term by term.

If $g\equiv0$ at the base triple, both $f_i$ are nonvanishing
on $|z|=r$ throughout a neighborhood. Use $c=0$ there for all three
pairs. The roots of $f_1 f_2$ form the union of the two root lists,
with repetitions, giving $D_{12}=D_1D_2$ directly. This proves the
local identity in both cases.

Write the local frames as $e_{12},e_1,e_2$. The map
$e_{12}\mapsto u^{-1}e_1\otimes e_2$ is a holomorphic isomorphism
with the required action on sections. On the locus where $\sigma_{12}$
is nonzero, this action determines the map uniquely. This locus is
dense in $\mathcal V_r$. Indeed, an arbitrarily small constant shift
can make $g$ nonzero as a function. Its zero set in $|z|\le r$ is
then finite, and small independent constant shifts of the $f_i$
avoid zero at all those points. Consequently the maps agree on
overlaps by continuity and give the unique global isomorphism.

For a product in the second argument, write the pairs as $(g,F)$.
If $g$ is not identically zero at the base triple, the same reduction
to $t$ permits $c=0$ and gives $P(F)$ directly. If $g\equiv0$
there, all three $F$ are nonvanishing on $|z|=r$ nearby. The
interchange calculation above, now applied to $g+cF$ and $F$,
gives the coordinates $\prod_{F(a)=0,\,|a|<r}g(a)$ up to units.
Splitting the roots and applying the same gluing argument proves
the assertion.
\end{proof}

\begin{remark}[Orders and norms under multiplication]\label{th:met:distinguish}
In frames satisfying $\Phi(e_{12})=e_1\otimes e_2$ in
\eqref{th:met:tensor}, one has $D_{12}=D_1D_2$. In arbitrary
frames a unit is needed, even for the same numerical $c$ in all
three pivots. To see this, take the dilated symbols
$x_1=x_2=z$, $y=z+2$ and $c=1/10$. For the two factors the
pivot $(1+c)z+2c$ has its only zero at $-2c/(1+c)$ in $\D$.
The product pivot $p(z)=z^2+cz+2c$ has both roots in $\D$ by
Rouch\'e's theorem since $|cz+2c|\le 3c<1$ on $\T$.
All three pivots are therefore admissible. Yet
\[
 \Nm(x_1+cy;y)\Nm(x_2+cy;y)
    =\left(\frac{2}{1+c}\right)^2,\qquad
 \Nm(x_1x_2+cy;y)=p(-2)=4 .
\]
The last equality uses the two factors $a+2$ at the roots of $p$.

The order of the pulled-back section on triples can exceed the
order on the space of pairs. For $f_1=f_2=g=z$, each $\sigma_i$
has order one on triples by Theorem~\ref{th:div:geometry}, since
$(f_i,g)$ can be varied freely. Thus $\sigma_{12}$ has order two
on triples by \eqref{th:met:tensor}, whereas $\sigma_r$ has order one
at the pair $(z^2,z)$.

The isomorphism in \eqref{th:met:tensor} need not be an isometry.
For $f_1=f_2=1$ and $g=z$, the matrix $G_N(1,rz)$ is diagonal
with first entry $1$ and all remaining entries $1+r^2$.
Thus $\E_r(1,z)=(1+r^2)^{-1}$, which differs from its square.
The multiplicative pairing for inner functions in the next subsection
uses a relative normalization.
\end{remark}

\subsubsection{The ordinary normalized limit on the full disk}

For undilated Hardy data the normalized determinants still have a
limit. Its zero set also depends on boundary regularity.

\begin{proposition}\label{th:met:full}
Let $(f,g)\in(\HH)^2$ be nonzero. Take $Q$ outer with $Q(0)>0$
and $|Q|^2=|f|^2+|g|^2$ a.e.\ on $\T$, and put $F=f/Q$, $G=g/Q$.
The sequence $\det G_N(f,g)/|Q(0)|^{2N}$ is nonincreasing with limit
$\E_\infty(f,g)\in[0,1]$. The limit $\E_\infty(f,g)$ is positive
exactly when $F,G$ have no common nonconstant inner factor and
their Taylor coefficients
satisfy
\begin{equation}\label{th:met:dirichlet}
  \sum_{n\ge1} n\bigl(|F_n|^2+|G_n|^2\bigr)<\infty .
\end{equation}
\end{proposition}
\begin{proof}
The logarithm of $|f|^2+|g|^2$ is integrable. Its positive part is
bounded by $|f|^2+|g|^2$, and a nonzero component controls its
negative part by Hardy factorization \cite{Duren1970}. Thus $Q\in\HH$
exists. Each of $F,G$ is a quotient of a Hardy function by
an outer function and has boundary modulus at most one. For
clarity, the Smirnov maximum principle here follows from
factorization. For each nonzero numerator, its outer part has
logarithmic modulus given by the Poisson integral of its boundary
logarithmic modulus. This is bounded above by the corresponding
integral for $Q$. Its inner part has modulus at most one. Hence
$F,G\in\Hinf$.

Set $H=M_FM_F^*+M_GM_G^*$. Triangular convolution as in
Lemma~\ref{th:met:finite} gives
\[
 |Q(0)|^{-2N}\det G_N(f,g)=\det(P_NH|_{P_N\HH}).
\]
Since $|F|^2+|G|^2=1$ a.e., the missing terms in convolution
give \eqref{th:met:hankels} entrywise, hence $0\le H\le I$.
Interlacing gives monotonicity. Summing the nonnegative diagonal
tails by Tonelli gives
\[
 \tr(I-H)=\sum_{n\ge1}n\bigl(|F_n|^2+|G_n|^2\bigr)
\]
in the extended sense. If this trace is infinite, the determinant
is at most $\exp(-\tr(P_N(I-H)P_N))$, which tends to zero.
Otherwise $I-H$ is trace class and the limit equals $\fd H$.
This Fredholm determinant is positive precisely when $\ker H=0$.
The kernel is the orthogonal complement of $F\HH+G\HH$, so
Proposition~\ref{th:row:closure} gives the assertion.

Positivity at every finite size alone does not suffice. For
$(f,g)=(b_a,0)$ with $0<|a|<1$ we have $Q=1$. Triangularity gives
$\det G_N(b_a,0)=|a|^{2N}>0$ for every $N$, yet
$\E_\infty(b_a,0)=0$.
\end{proof}

\begin{example}[A discontinuity at the boundary]\label{th:met:discontinuity}
The real analyticity in Theorem~\ref{th:met:main} requires its
contour hypothesis. The full-disk limit in
Proposition~\ref{th:met:full} need not even be continuous.
For real $t>0$ take $(f,g)=(1-tz,0)$. The triangular matrix
$T_N(f)$ has diagonal one, so $\det G_N(f,0)=1$.
For $t<1$ the mean of $\log|1-tz|$ on $\T$ is zero by harmonicity.
For $t>1$ the equality $|1-tz|=t|1-z/t|$ on $\T$ gives mean
$\log t$. The mean is zero at $t=1$ by dominated convergence
from below, using $|1-te^{i\theta}|^2=(1-t)^2+
4t\sin^2(\theta/2)$ and integrability of
$|\log|\sin(\theta/2)||$. Thus
\[
 \E_\infty(1-tz,0)=\lim_{N\to\infty}\max(1,t)^{-2N}
 =\begin{cases}1,&0<t\le1,\\0,&t>1.\end{cases}
\]
For any outer factor $Q$ used in the full-disk formula,
$\log|Q(0)|=\int_\T\log|1-tz|\,\dd m$. Hence
$|Q(0)|^{-2N}\det G_N=\max(1,t)^{-2N}$ at every size, including
$t=1$, independently of the phase of $Q$.
The pairs vary continuously in the Hardy norm. At $t=1$ the
block Toeplitz operator misses the target $1$, since its first
input would have to be $(1-z)^{-1}\notin\HH$.
\end{example}

\subsection{Extension to arbitrary inner functions}\label{th:in:section}\running{2.6\quad Arbitrary inner functions}

The ordinary normalization of Proposition~\ref{th:met:full} can lose
all information about the interaction of two inner functions. For
example it vanishes whenever either model space is infinite
dimensional, as we prove in Theorem~\ref{th:in:ratio}. The factor law
in Lemma~\ref{th:met:remove} suggests dividing out the two determinants
obtained by replacing one argument by $1$. We identify the resulting
limit and evaluate it from the canonical factorizations. All Taylor
coefficients in this subsection are undilated. The pairing
extends a determinant formula. A surjective resultant operator can
have zero pairing, as we show below using an infinite Blaschke
product. The distinction between a product of projections and its
positive compression will also matter for the trace formula of a
commuting pair at the end of the subsection.

\subsubsection{The pairing of two model spaces}

For inner $u,v$ recall $K_u=\HH\ominus u\HH$ and
$P_u=I-M_uM_u^*$. Project a unit vector of $K_u$ onto $K_v$.
The squared length of that projection is the quadratic form
of $P_uP_v|_{K_u}$. In finite dimensions the determinant of
$I_{K_u}-P_uP_v|_{K_u}$ multiplies the complementary factors
$1-\lambda$ for all eigenvalues of this positive contraction.
An eigenvalue one means the two spaces share a nonzero vector.
In infinite dimensions the product can also vanish because
infinitely many factors contribute. Define $\Delta(u,v)$
as the nonnegative square root of
\begin{equation}\label{th:in:def}
 \Delta(u,v)^2=
 \begin{cases}
  \fd(I_{K_u}-P_uP_v|_{K_u}),& P_uP_v\in\mathcal S_2,\\
  0,&\text{otherwise}.
 \end{cases}
\end{equation}
The identity $P_uP_vP_u=(P_uP_v)(P_uP_v)^*$ explains the ideal in
the first line. The compressed defect is trace class precisely when
$P_uP_v$ is Hilbert--Schmidt. The coefficient limit below justifies
the second line. For $h\in\Hinf$ put
$A_v(h)=P_vM_h|_{K_v}$. Invariance of $v\HH$ under multipliers
makes $A_v$ a unital homomorphism, and $A_v(h)^*=M_h^*|_{K_v}$.
In particular,
\begin{equation}\label{th:in:defect}
 I-A_v(u)A_v(u)^*=P_vP_u|_{K_v}.
\end{equation}
The compression $A_v(u)$ of the isometry $M_u$ to the orthogonal
complement of the range of $M_v$ is called the fringe operator of
the commuting pair. Equation~\eqref{th:in:defect} is its defect identity \cite[Proposition~1.4(b)]{Yang}.

\begin{proposition}\label{th:in:pairing}
The pairing is symmetric, takes values in $[0,1]$, and is multiplicative
in each argument. It equals $1$ if either argument is constant. Moreover,
\[
 \Delta(u,v)>0
 \quad\Longleftrightarrow\quad
 u\HH+v\HH=\HH\quad\text{and}\quad P_uP_v\in\mathcal S_2 .
\]
Unless both arguments are constant,
$\gamma(u,v)^2=1-\|P_uP_v\|$.
\end{proposition}

\begin{proof}
The defect in \eqref{th:in:defect} is the square of the absolute value of
$P_u|_{K_v}$. Interchanging $u,v$ replaces this map by its adjoint.
This proves symmetry by the singular value formula for the determinant.
The bounds and the constant case follow at once.

The Gram operator $\mathsf T_{u,v}\mathsf T_{u,v}^*$ is $2I-P_u-P_v$. By density of polynomials
its lower bound is $\gamma(u,v)^2$. The addition map
$J\colon K_u\oplus K_v\to\HH$ satisfies $JJ^*=P_u+P_v$, while
$J^*J$ has identity diagonal and off-diagonal entries $P_u|_{K_v}$
and its adjoint. Its off-diagonal part has symmetric spectrum by changing
sign on one summand, and norm $\|P_uP_v\|$. Thus
$\|P_u+P_v\|=\|J^*J\|=1+\|P_uP_v\|$ when the domain of $J$ is
nonzero. Subtracting from two gives the gap formula. When both
arguments are constant, the Gram operator is $2I$ and the squared
gap is two. A positive trace-class contraction
has positive complementary determinant precisely when its norm is less
than $1$, by compactness and summability of its eigenvalues.
Theorem~\ref{th:row:gap} gives the equivalence, including the trivial constant case.

For multiplicativity, let $u=u_1u_2$. The block Toeplitz operator for $u,v$ is onto
exactly when both $\mathsf T_{u_j,v}$ are onto, by the bounded
B\'ezout criterion. If either fails, both sides of the product formula
vanish. Otherwise $X=A_v(u_1)$ and $Y=A_v(u_2)$ are invertible,
since compressing a B\'ezout relation gives an inverse. Now
\[
 I-XY(XY)^*=(I-XX^*)+X(I-YY^*)X^* .
\]
Both summands are positive, so the left side is trace class exactly when
both individual defects are trace class. Indeed a positive summand
is bounded above by the sum, and conjugation by $X^{-1}$ recovers
the second defect from the second summand. In that case the factorization
\[
 XY(XY)^*=(XYY^*X^{-1})(XX^*)
\]
and similarity invariance and multiplicativity of the Fredholm determinant
give $\Delta(u,v)^2=\Delta(u_1,v)^2\Delta(u_2,v)^2$. In the other case
both sides are zero. Symmetry gives the second product law.
\end{proof}

\subsubsection{A quotient of Gram determinants}

\begin{theorem}\label{th:in:ratio}
For all inner functions $u,v$,
\begin{equation}\label{th:in:limit}
 \lim_{N\to\infty}
 \frac{\det G_N(u,v)\det G_N(1,1)}
      {\det G_N(u,1)\det G_N(1,v)}
 =\Delta(u,v)^2.
\end{equation}
Both denominator matrices are bounded below by $I$. If at least one of
$K_u,K_v$ is infinite dimensional, then $2^{-N}\det G_N(u,v)\to0$.
\end{theorem}

\begin{proof}
Let $P_N$ project onto the first $N$ monomials and put
$W_u=P_N|_{K_u}$, viewed as a map into $P_N\HH$. Suppress $N$
also in $W_v$. The compression of the Gram operator gives
\[
 G_N(u,v)=2I-W_u W_u^*-W_v W_v^* .
\]
Replacing $v$ by $1$ removes the last summand and gives the lower
bound. If $K_u$ is infinite dimensional, then
$\tr(W_uW_u^*)=\sum_{j<N}\|P_u z^j\|^2\to\infty$. The inequality
$\det(I-L)\le\exp(-\tr L)$ for $0\le L\le I$, applied to
$L=(W_uW_u^*+W_vW_v^*)/2$, proves the last assertion by symmetry.

Write $C_u=I-W_u^*W_u/2$ and $C_v=I-W_v^*W_v/2$.
By the identity $\det(I-AB)=\det(I-BA)$ for finite-rank products,
$2^{-N}\det G_N(u,v)$ is the Fredholm determinant of
\[
 \begin{pmatrix}
 C_u&-W_u^*W_v/2\\
 -W_v^*W_u/2&C_v
 \end{pmatrix}
 \quad\text{on }K_u\oplus K_v.
\]
The separate normalized determinants are $\fd C_u$ and $\fd C_v$.
Denote the displayed matrix by $M$. The congruence
$M\mapsto DMD$ with $D=\diag(C_u^{-1/2},C_v^{-1/2})$ divides its
determinant by $\fd C_u\,\fd C_v$ and makes both diagonal blocks
identities. Since $G_N(1,1)=2I$, taking a Schur complement now
gives the quotient in \eqref{th:in:limit} as
\[
 \fd(I_{K_v}-X_N^*X_N),\qquad
 X_N=\tfrac12 C_u^{-1/2}W_u^*W_vC_v^{-1/2}.
\]
All these determinant operations reduce to finite dimensions on
$\ran W_u^*\oplus\ran W_v^*$. Positivity gives $\|X_N\|\le1$.

The operators $C_u^{-1/2},C_v^{-1/2}$ converge strongly to
$\sqrt2 I$, by polynomial approximation on $[1/2,1]$.
Thus $X_N\to P_u|_{K_v}$ strongly. For Hilbert--Schmidt convergence
one needs more. With $S=M_z$, coinvariance of the model spaces yields
\[
 P_u(I-P_N)P_v=P_u S^N P_u P_v S^{*N}P_v .
\]
Indeed $P_u S^N=P_u S^N P_u$ and $S^{*N}P_v=P_vS^{*N}P_v$.
Also $P_u S^N\to0$ strongly. For $h\in\HH$, the distance of
$z^Nh$ to $u\HH$ is the $L^2(\T)$-norm of the negative Fourier
part of $z^N\bar u h$, which tends to zero. If $P_uP_v$ is
Hilbert--Schmidt, the displayed product therefore tends to zero in
Hilbert--Schmidt norm, by finite-rank approximation. The same approximation
on both sides, using self-adjointness of the two inverse square roots,
gives $X_N\to L=P_u|_{K_v}$ in that norm. In fact,
\[
 \|X_N^*X_N-L^*L\|_{\mathcal S_1}
 \le(\|X_N\|_{\rm HS}+\|L\|_{\rm HS})\,\|X_N-L\|_{\rm HS}
\]
by subtracting and adding $X_N^*L$ and applying the Schatten
Cauchy--Schwarz inequality. Determinant continuity now proves
\eqref{th:in:limit}.
Otherwise Fatou's lemma on an orthonormal basis gives
$\tr(X_N^*X_N)\to\infty$, and the exponential bound gives the zero limit.
\end{proof}

\subsubsection{Blaschke products and the finite determinant}

For a finite or countable list of points $a_j\in\D$ satisfying
the Blaschke condition $\sum_j(1-|a_j|)<\infty$, a Blaschke
product is the product of the factors $b_{a_j}$ up to phases.
For an infinite product we choose each nonzero root's factor
positive at zero, using $z$ for a zero at the origin, and allow
one overall constant of modulus one. The product converges
locally uniformly and is inner \cite{Duren1970}. Its zeros, with
repetition, are exactly the listed points.

\begin{proposition}\label{th:in:blaschke}
If $B$ is any Blaschke product and $v$ is inner, then
\[
 \Delta(B,v)=\prod_{a\in Z(B)}|v(a)|,
\]
where $Z(B)$ lists zeros with repetitions and the product may vanish.
For finite Blaschke products $B,C$ of degrees $m,n$ with zeros
$a_i,b_j$, respectively,
\begin{equation}\label{th:in:finite}
 \Delta(B,C)^2=2^{m+n}\E(B,C)
 =\prod_{i,j}\left|\frac{a_i-b_j}{1-\bar b_j a_i}\right|^2 .
\end{equation}
\end{proposition}

\begin{proof}
For $b_a=(z-a)/(1-\bar a z)$, the space $K_{b_a}$ is spanned by the
reproducing kernel at $a$, on which $M_v^*$ acts by
$\overline{v(a)}$. Thus \eqref{th:in:defect} and multiplicativity give the finite product. Compare the compression argument for analytic
factors in \cite[(6)--(7)]{Bott}. For finite partial products $B_j$ of $B$,
$P_{B_j}\uparrow P_B$ strongly. Indeed a function in every $B_j\HH$
is divisible by $B$ in $\HH$ by canonical factorization. The defects
$P_{B_j}P_vP_{B_j}$ are compressions of $P_BP_vP_B$. They converge in
trace norm when the latter is trace class, and otherwise their traces
increase to infinity. For the trace assertion use
\[
 \tr(P_{B_j}P_vP_{B_j})=\tr(P_vP_{B_j}P_v),\qquad
 P_vP_{B_j}P_v\uparrow P_vP_BP_v ,
\]
where the two limiting traces agree since they are the squared
Hilbert--Schmidt norms of adjoint operators, possibly infinite.
Determinant continuity and the exponential bound, respectively,
prove the first formula.

For a finite $B$, the operators $C_B$ in the preceding proof tend to
$I/2$ on the $m$-dimensional model space. Consequently
$2^{-N}\det G_N(B,1)\to2^{-m}$. Now use \eqref{th:in:limit} and the fact
that the outer factor for $(B,C)$ is $\sqrt2$.
\end{proof}

The finite product has an exact precedent. Section~\ref{th:fractions}
develops the rational formula for general pairs. On the Riemann sphere the
poles of $B$ are $a_i^*=1/\bar a_i$, with $0^*=\infty$.
For disjoint divisors the meromorphic resultant of Gustafsson and
Tkachev \cite[Definition~1, (23)--(25)]{GustafssonTkachev2009} is
\[
 \mathcal R(B,C)=\prod_i\frac{C(a_i)}{C(a_i^*)}
 =\prod_i |C(a_i)|^2=\Delta(B,C)^2
\]
by reflection. With the two degrees fixed, the right side is a
continuous function of the two root lists in $\D^m\times\D^n$,
by \eqref{th:in:finite}. At a shared zero it therefore gives the
continuous extension with value zero from disjoint lists. Here
$\mathcal R$ itself was defined on disjoint divisors. Thus $\Delta(B,C)$ is the absolute value of the monic
polynomial resultant divided by $\prod_{i,j}|1-\bar b_j a_i|$.
The normalization matters.
$\E(1,z)=1/2$ and $\E(1,0)=1$, so $\E$ fails both the product
law in the first variable and invariance under the shear
$(x,y)\mapsto(x,y+zx)$.

For arbitrary inner $u,v$ and a finite Blaschke product $\phi$ of
degree $k>0$, the same composition law holds for the pairing,
\[
 \Delta(u\circ\phi,v\circ\phi)=\Delta(u,v)^k .
\]
Indeed, in the decomposition $\HH=\bigoplus_{j\ge0}\phi^j K_\phi$,
multiplication by $u\circ\phi$ is a direct sum of $k$ copies of
$M_u$. To see this, choose an orthonormal basis of $K_\phi$.
For any basis vector $e$, the isometry $z^j\mapsto \phi^j e$
sends $h$ to $e(h\circ\phi)$ by continuity of point evaluations,
and hence intertwines the multipliers. The two projections are therefore
simultaneous direct sums, giving the assertion by \eqref{th:in:def}.
The case $k=1$ gives invariance under disk automorphisms.

\begin{example}\label{th:in:twozeros}
Let $B=z$, $C=b_a$, $0<|a|<1$. Their model spaces are spanned
by the unit vectors $1$ and $k_a=(1-|a|^2)^{1/2}/(1-\bar a z)$.
The gap and determinant are
\[
 \gamma(B,C)^2=1-\sqrt{1-|a|^2},\qquad
 2^{2-N}\det G_N(B,C)=|a|^2+|a|^{2N}.
\]
For the latter equality, the two diagonal entries of the block determinant
in Theorem~\ref{th:in:ratio} are $1/2$ and $(1+|a|^{2N})/2$, since
$\|P_N k_a\|^2=1-|a|^{2N}$. The squared modulus of its off-diagonal
entry is $(1-|a|^2)/4$.
\end{example}

\subsubsection{The contribution of the singular measures}

A list of zeros alone cannot describe every inner function.
For example, the exponential in \S\ref{th:row:dilation} has no
zeros and is nonconstant. The missing information is a measure
on the boundary singular with respect to angular measure, meaning
that it is supported on a set of angular measure zero. Write the
canonical factorizations \cite{Duren1970} as
$u=B_u S_\mu,\ v=B_v S_\nu$, absorbing unimodular constants in the
Blaschke factors. Here $\mu,\nu$ are finite positive singular measures
on $\T$, with normalization
\[
 S_\mu(z)=\exp\left(-\int_\T\frac{\eta+z}{\eta-z}\,d\mu(\eta)\right).
\]
Use $\exp(-\infty)=0$ and interpret positive integrals in the extended
sense. For background on derivatives of inner functions see
\cite{AhernClark74}. We prove the radial formula, including the case
of an infinite limit, to fix the boundary normalization.

\begin{lemma}\label{th:in:radial}
For every $\xi\in\T$,
\[
 D_u(\xi):=\lim_{t\uparrow1}\frac{1-|u(t\xi)|^2}{1-t^2}
 =\sum_{a\in Z(u)}\frac{1-|a|^2}{|\xi-a|^2}
    +2\int_\T\frac{d\mu(\eta)}{|\xi-\eta|^2}.
\]
\end{lemma}

\begin{proof}
Set $s=1-t^2$. For the singular factor the quotient is
$(1-e^{-sL_t})/s$, where $L_t=2\int_\T|\eta-t\xi|^{-2}\,d\mu(\eta)$.
Fatou's lemma and $|\eta-t\xi|^2\ge t|\eta-\xi|^2$ give the asserted
limit for $L_t$. The quotient has the same limit, by monotonicity in
$L_t$ and truncation at any finite level if that limit is infinite.
For $b_a$ the quotient is
$(1-|a|^2)/|1-\bar a t\xi|^2$. The product rule
$1-pq=(1-p)+p(1-q)$ gives the result for finitely many factors
times $S_\mu$. Keeping only those factors gives a lower bound for
the full quotient, hence the required lower limit. For the upper limit
use $1-\prod p_i\le\sum(1-p_i)$ for $p_i\in[0,1]$ and
the identity
$|1-\bar a t\xi|^2-t|\xi-a|^2=(1-t)(1-t|a|^2)\ge0$.
The resulting bound is the
right-hand side divided by $t$, which suffices when it is finite.
\end{proof}

\begin{theorem}\label{th:in:energy}
For arbitrary inner functions,
\begin{equation}\label{th:in:singular}
 \Delta(u,v)=
 \left(\prod_{b\in Z(v)}|u(b)|\right)
 \exp\left(-\int_\T D_u(\xi)\,d\nu(\xi)\right).
\end{equation}
In particular,
\[
 \Delta(S_\mu,S_\nu)=
 \exp\left(-2\int_\T\int_\T
       \frac{d\mu(\eta)\,d\nu(\xi)}{|\xi-\eta|^2}\right).
\]
\end{theorem}

\begin{proof}
By multiplicativity and Proposition~\ref{th:in:blaschke} it suffices to
consider $v=S_\nu$. If $u$ is a Blaschke product, then
\[
 -\log\Delta(u,S_\nu)
 =\sum_{a\in Z(u)}\int_\T\frac{1-|a|^2}{|\xi-a|^2}\,d\nu(\xi)
 =\int_\T D_u\,d\nu
\]
by Tonelli's theorem, with $-\log0=\infty$.

We recall the elementary part of Frostman's shift theorem needed here
\cite[p.~287]{MortiniNicolau04}. There are $\alpha\to0$ such that
$u_\alpha=(u-\alpha)/(1-\bar\alpha u)$ is a Blaschke product.
Indeed, for each fixed $0<\rho<1$, average
$-\log |u_\alpha(t\xi)|$ over $\alpha=\rho e^{i\theta}$ with
normalized angular measure. Jensen's formula gives
$-\log\max(\rho,|u(t\xi)|)$, whose mean in $\xi$ tends to zero
by bounded convergence. For any inner function $h=B_h S_\sigma$
the circle mean of $-\log|h(t\xi)|$ is
$\sigma(\T)+\sum_{a\in Z(h)}-\log\max(t,|a|)$, by the same formula
and Tonelli's theorem. Its limit is $\sigma(\T)$ by the Blaschke
condition. Applying Fatou's lemma to the means for $u_\alpha$
along any fixed sequence $t\uparrow1$ shows that the singular
measure is zero for almost every $\theta$ at each fixed $\rho$.
Taking one such angle at each member of a sequence $\rho\downarrow0$
gives the claimed shifts.

To pass to this limit, let $A=A_v(u)$ and $A_\alpha=A_v(u_\alpha)$.
The compression homomorphism gives
$A_\alpha=(A-\alpha I)(I-\bar\alpha A)^{-1}$, whence
\[
 I-A_\alpha A_\alpha^*
 =(1-|\alpha|^2)(I-\bar\alpha A)^{-1}
   (I-AA^*)(I-\alpha A^*)^{-1}.
\]
The defect is trace class exactly when the original one is, and in
that case convergence holds in trace norm. By \eqref{th:in:def} and
\eqref{th:in:defect}, $\Delta(u_\alpha,v)\to\Delta(u,v)$ in either case.
Finally the scalar identity for the same transformation yields
\[
 \frac{1-|\alpha|}{1+|\alpha|}D_u
 \ \le\ D_{u_\alpha}\ \le\
 \frac{1+|\alpha|}{1-|\alpha|}D_u .
\]
The exponential of the negative integral therefore converges even
when the integral is infinite. This proves \eqref{th:in:singular}.
\end{proof}

\begin{example}[Opposite point masses]\label{th:in:atoms}
Write $\delta_\xi$ for the unit point mass at $\xi$.
For $u=S_{s\delta_1}$ and $v=S_{t\delta_{-1}}$ with $s,t>0$,
the pairing is $e^{-st/2}$. Both model spaces are infinite dimensional.
Indeed, factoring $u$ into $n$ identical nonconstant inner factors
and using $K_{hg}=K_h\oplus hK_g$ gives $\dim K_u\ge n$ for every
$n$, and similarly for $v$. Thus the relative determinant in
\eqref{th:in:limit} tends to $e^{-st}$, whereas $2^{-N}\det G_N(u,v)$
tends to zero.
\end{example}

Appendix~\ref{appx:theory} compares the two determinant sequences
at $s=0.6$ and $t=0.8$.

\begin{remark}[Comparison with the Bessel kernel]\label{th:in:bessel}

The Fredholm value in Example~\ref{th:in:atoms} is also a classical
Bessel determinant. We give the identification to distinguish that
special value from the finite-section approximation and the formula
for general singular measures.

Use $w=(1+z)/(1-z)$ in the right half-plane. The transforms
\[
  \mathcal U\phi(w)=\frac{\sqrt2}{1+w}
    \phi\left(\frac{w-1}{w+1}\right),\qquad
  \mathcal L h(w)=\int_0^\infty e^{-wx}h(x)\,dx
\]
identify $\HH(\D)$ and $L^2(0,\infty)$ unitarily with the same
space. Indeed both are injective, the latter by Fourier uniqueness
applied to $e^{-cx}h(x)$ for $c>0$, extended by zero to the real
line. With their transported norms both images have reproducing
kernel $(w+\bar\omega)^{-1}$, by the disk kernel formula and direct
integration, respectively. Their kernel spans are dense.

The multipliers become $e^{-sw}$ and $e^{-t/w}$. The first acts by
translation to the right by $s$ with zero extension, so its model
space corresponds to $L^2(0,s)$. The involution
$H(w)\mapsto w^{-1}H(1/w)$ is unitary because it corresponds to
$\phi(z)\mapsto\phi(-z)$ under $\mathcal U$. Let $\mathcal J$ be
this involution transported by $\mathcal L$ to $L^2(0,\infty)$.
The second model space therefore corresponds to
$\mathcal J L^2(0,t)$. With $\mathrm J_0$ denoting the Bessel
function of order zero,
\[
 \int_0^\infty e^{-wx}\mathrm J_0(2\sqrt{xr})\,dx
    =w^{-1}e^{-r/w}\qquad(\Re w>0,\ r\ge0).
\]
Indeed the series has terms $(-xr)^n/(n!)^2$ and the integrals
of their absolute values with weight $e^{-(\Re w)x}$ sum to
$e^{r/\Re w}/\Re w$. For input supported in $(0,t)$ this bound
justifies integration against the input, which is integrable.
Laplace uniqueness now gives the kernel
$\mathrm J_0(2\sqrt{xr})$ of the restricted transform.

It follows that the compression of $P_uP_vP_u$ to $K_u$ has
kernel $\int_0^t\mathrm J_0(2\sqrt{xr})\mathrm J_0(2\sqrt{yr})\,dr$
on $(0,s)$. Unitary dilation $X=4tx$, $Y=4ty$ gives the kernel
\[
 \frac14\int_0^1\mathrm J_0(\sqrt{Xv})\mathrm J_0(\sqrt{Yv})\,dv
 \qquad(0<X,Y<4st).
\]
This is the order-zero case of \cite[(2.2)]{TW} with parameter one.
The value following (1.22) there gives $\Delta(u,v)^2=e^{-4st/4}$,
in agreement with Theorem~\ref{th:in:energy}.
\end{remark}

\subsubsection{A Hilbert--Schmidt criterion}

\begin{corollary}\label{th:in:hs}
For arbitrary inner $u,v$ with $v=B_vS_\nu$,
\begin{equation}\label{th:in:hstest}
 P_uP_v\in\mathcal S_2
 \quad\Longleftrightarrow\quad
 \sum_{b\in Z(v)}(1-|u(b)|^2)+\int_\T D_u\,d\nu<\infty .
\end{equation}
\end{corollary}

\begin{proof}
Infinitely many distinct shared zeros force divergence on the right
and give an infinite-dimensional intersection of the model spaces,
since kernels at distinct points are linearly independent by polynomial
interpolation. A common nonconstant singular factor $S_\sigma$
likewise gives an infinite-dimensional intersection containing
$K_{S_\sigma}$, as in Example~\ref{th:in:atoms}. It also forces
$\int D_u\,d\nu=\infty$. Indeed $\sigma\le\mu,\nu$, and partitioning
$\T$ into $n$ disjoint arcs $I_j$ of equal length gives
\[
 \iint_{\T^2}\frac{d\sigma(\xi)d\sigma(\eta)}{|\xi-\eta|^2}
 \ \ge\ \frac{n^2}{4\pi^2}\sum_{j=1}^n \sigma(I_j)^2
 \ \ge\ \frac{n}{4\pi^2}\sigma(\T)^2
\]
by Cauchy--Schwarz. In both cases the product of the projections
restricts to the identity on an infinite-dimensional space.

Otherwise remove from $v$ all occurrences of its finitely many
zeros shared with $u$. This leaves the integral unchanged, deletes
finitely many summands and changes $P_v$ by finite rank, since
$K_{hg}=K_h\oplus hK_g$ for inner $h,g$. The remaining pair has
no common nonconstant inner factor. Its block Toeplitz operator has dense range by
Proposition~\ref{th:row:closure}, so $K_u\cap K_v=0$ for the modified
pair. Under the Hilbert--Schmidt condition, norm one for the product
of the projections would give a common unit vector by compactness.
Thus this condition is equivalent to positivity of $\Delta$ by
Proposition~\ref{th:in:pairing}. Apply Theorem~\ref{th:in:energy} and
the infinite product test $\prod t_j>0$ if and only if
$\sum(1-t_j^2)<\infty$ for $0<t_j\le1$. The test follows from
$-\log t\sim(1-t^2)/2$ at $1$, with divergence of both log and
defect sums if the factors fail to tend to $1$.
\end{proof}

For related compactness questions about inner projections see
\cite{ZT}. A sufficient sum for a Blaschke product with distinct
zeros appears in Yang \cite[Theorem~2.1]{Yang}. We estimate
the trace of the positive compression $P_uP_vP_u$ on $K_u$,
distinguishing it from the product $P_uP_v$ on $\HH$. The
positive trace and Hilbert--Schmidt norms below may be infinite.
When finite, the trace is the ordinary operator trace.

\begin{proposition}\label{th:in:trace}
For arbitrary inner $u,v$ with $v=B_v S_\nu$,
\begin{equation}\label{th:in:bound}
 \|[M_u^*,M_v]\|_{\rm HS}^2
  =\|P_uP_v\|_{\rm HS}^2
  =\tr(P_uP_vP_u)
  \le \sum_{b\in Z(v)}(1-|u(b)|^2)+2\int_\T D_u\,d\nu .
\end{equation}
\end{proposition}
\begin{proof}
Put $A=P_uM_v|_{K_u}$. Since $M_u$ is isometric and
$M_u[M_u^*,M_v]=(I-P_u)M_vP_u$, the square of the absolute
value of the commutator equals $I-A^*A$ on $K_u$ and zero on
$u\HH$. The map $Ch=u\bar z\bar h$ on boundary functions is
an isometric antilinear involution on $K_u$. Indeed
$h\in K_u$ means $h\in\HH$ and $\bar u h\in\bar z\overline{\HH}$,
and the two conditions are interchanged by $C$.
The form $\langle Ah,Ck\rangle=\int_\T v h\bar u z k\,dm$
is symmetric in $h,k$ (inner products linear in the first variable).
Thus $CAC=A^*$ and $I-A^*A$ is antiunitarily equivalent to
$I-AA^*=P_uP_v|_{K_u}$. This proves both equalities.

Write $T(v)=\|P_uP_v\|_{\rm HS}^2$. For inner $\alpha,\beta$ use
$K_{\alpha\beta}=K_\alpha\oplus\alpha K_\beta$ and
$P_uM_\alpha=P_uM_\alpha P_u$ to get
\[
  T(\alpha\beta)=T(\alpha)+\|P_uM_\alpha P_\beta\|_{\rm HS}^2
  \le T(\alpha)+T(\beta).
\]
The normalized kernel at $a$ gives $T(b_a)=1-|u(a)|^2$ for the
single Blaschke factor $b_a(z)=(z-a)/(1-\bar a z)$.
Increasing finite partial products give the sum bound for $B_v$
by monotone convergence of the traces of $P_uP_{B_j}P_u$.
If $\int D_u\,d\nu$ is finite, Theorem~\ref{th:in:energy} gives
$\Delta(u,S_\nu)>0$, so $A_0=P_uP_{S_\nu}P_u$ is trace class
of norm less than one. Hence
\[
 T(S_\nu)=\tr A_0\le-\log\fd(I-A_0)=2\int_\T D_u\,d\nu .
\]
This bound is automatic for infinite energy. Subadditivity finishes
the proof.
\end{proof}

The distinction between $P_uP_vP_u$ and $P_uP_v$ is essential.
Throughout this comparison, an ordinary trace means the
basis-independent operator trace on the Schatten class $\mathcal S_1$.
In our notation the hypotheses of \cite[p.~539, Theorem~2.1]{Yang} are
that $u$ is a Blaschke product with distinct zeros $a_n$, $v$ is
inner and $\sum_n(1-|v(a_n)|^2)<\infty$. The asserted
Hilbert--Schmidt property of $[M_u^*,M_v]$ follows from
\eqref{th:in:bound} by symmetry. For the trace-class conclusion in that theorem it matters whether
one considers $[M_u^*,M_u][M_v^*,M_v]=P_uP_v$ on $\HH$ or its
compression to $K_u$. The latter has finite trace by
\eqref{th:in:bound}, in agreement with the defect identity
\cite[Proposition~1.4(b)]{Yang}. The same hypotheses do not imply
$P_uP_v\in\mathcal S_1$ on $\HH$, as the following example shows.
All comparisons with \cite{Yang} below concern the stated
hypotheses and the ordinary trace on the indicated Hilbert space.

\begin{example}[A Hilbert--Schmidt product outside the trace class]
\label{th:in:nottrace}
For $n\ge2$ set $x_n=2^{-n^2}$, $y_n=x_n/n^2$,
$a_n=1-x_n$ and $b_n=1-y_n$. Let $u,v$ be the Blaschke products
with these respective zeros. The two sequences satisfy the Blaschke
condition, since $\sum_n x_n<\infty$ and $0<y_n<x_n$. Also
$x_{n+1}/x_n=2^{-2n-1}<1/n^2$ since $n<2^n$. Thus
$x_{n+1}<y_n<x_n$, proving strict interlacing
$a_n<b_n<a_{n+1}$ and disjointness.
For unit Hardy kernels $k_a$ and $0<x,y<1$,
\[
 |\langle k_{1-x},k_{1-y}\rangle|^2
  =\frac{(2x-x^2)(2y-y^2)}{(x+y-xy)^2}
  \le 4\min(x/y,y/x).
\]
For $m>n$, squared entries in either Gram matrix or the mixed
matrix are bounded by $4m^2 2^{-(m^2-n^2)}$. Their sum off the
diagonal is finite, since $m^2-n^2\ge 2m-1$ and
$\sum_{m\ge3}m^3 2^{1-2m}<\infty$. The two Gram matrices
are therefore the identity plus a Hilbert--Schmidt operator, and
$Ue_n=k_{a_n}$, $Ve_n=k_{b_n}$ define bounded synthesis operators
on $\ell^2(\{2,3,\ldots\})$. The same kernel formula gives
\[
  (2n)^{-1}\le|\langle k_{a_n},k_{b_n}\rangle|\le 2/n .
\]
Thus $U^*V$ is Hilbert--Schmidt. The Blaschke product formula
and $1-\prod_j t_j\le\sum_j(1-t_j)$ for $0\le t_j\le1$ imply
\[
 \sum_n(1-|v(a_n)|^2)
  \le\sum_{n,m}|\langle k_{a_n},k_{b_m}\rangle|^2<\infty .
\]
Proposition~\ref{th:in:trace} with $u,v$ interchanged gives
$P_uP_v\in\mathcal S_2$. Yet $U^*P_uP_v V=U^*V$ has a diagonal
which is not absolutely summable. The diagonal of a trace-class
operator is absolutely summable, by testing against finite diagonal
matrices of phases of norm one. The ideal property thus precludes
$P_uP_v\in\mathcal S_1$.
\end{example}

Finally, surjectivity alone cannot ensure positivity of the
pairing. For an infinite Blaschke product $B$ take
$v=(B-a)/(1-\bar a B)$, $0<|a|<1$. The identity
$B-(1-\bar a B)v=a$ gives surjectivity, while every factor in the
Blaschke formula equals $|a|$ in modulus. Indeed every prefix
of length $n$ gives $|a|^n$, independently of the phases of
its factors. Thus $\Delta(B,v)=0$.

\subsubsection{The fringe index and the ordinary trace}
\label{th:in:fringe-sec}

We now work with two commuting isometries $U,V$ on a general
Hilbert space. Their fringe operator is the compression of $V$
to $(U\mathcal H)^\perp$. Its two defects are the identity minus
the products of the operator and its adjoint in the two possible
orders. These defects will allow us to compare an index with the
trace of an alternating sum. This is the index of the fringe
operator, equivalently the index of the pair via the complex below
\cite[Theorem~1.3]{Yang}. It does not assign a Fredholm index
to the block Toeplitz operator $\mathsf T_{u,v}$.

For four bounded operators put
\[
 \operatorname{Alt}(T_1,T_2,T_3,T_4)
   =\sum_{\pi\in S_4}\operatorname{sgn}(\pi)
       T_{\pi(1)}T_{\pi(2)}T_{\pi(3)}T_{\pi(4)} .
\]
For comparison with Yang \cite[p.~538, Theorem~1.6]{Yang},
consider the ordinary trace of this alternating sum on the full
Hilbert space at $(U^*,U,V^*,V)$ under the two Hilbert--Schmidt
assumptions below. Yang's Corollary~1.5 uses trace class for the
product of the two self-commutators. We use the convention
$\ind F=\dim\ker F-\dim\ker F^*$. Distinguishing the two defects of
$F$ gives the exact extra condition needed to use an ordinary trace.

\begin{proposition}[Trace criterion for commuting isometries]
\label{th:in:fringe}
Let $U,V$ be commuting isometries on a Hilbert space $\mathcal H$.
Set
\[
 P=I-UU^*,\qquad Q=I-VV^*,\qquad C=[U^*,V],\qquad
 F=PV|_{P\mathcal H}.
\]
Write $A=\operatorname{Alt}(U^*,U,V^*,V)$.
If $C,PQ\in\mathcal S_2$, then $F$ is Fredholm and
\begin{equation}\label{th:in:fringe-index}
 \ind F=\|C\|_{\rm HS}^2-\|PQ\|_{\rm HS}^2 .
\end{equation}
Under these hypotheses $A\in\mathcal S_1$ if and only if
$PQ\in\mathcal S_1$, in which case $\tr A=-2\ind F$.
\end{proposition}
\begin{proof}
Commutation gives $PVU=0$ and $C=U^*VP=CP$. On $P\mathcal H$,
with $I_P$ its identity, we have
\[
 \begin{aligned}
 I_P-F^*F&=PV^*(I-P)VP|_{P\mathcal H}
          =C^*C|_{P\mathcal H},\\
 I_P-FF^*&=I_P-PVV^*P|_{P\mathcal H}
          =PQP|_{P\mathcal H}.
 \end{aligned}
\]
The first equality in the second line uses $PV= PVP$.
Both defects are positive trace class, because
$PQP=(PQ)(PQ)^*$. Consequently $\ker F$ and $\ker F^*$ are finite
dimensional. The nonzero spectrum of $F^*F$ can accumulate only
at $1$, so $F$ is bounded below on $(\ker F)^\perp$. Thus $F$ is
Fredholm. The
partial isometry in its polar decomposition identifies $F^*F$ on
$(\ker F)^\perp$ with $FF^*$ on $(\ker F^*)^\perp$. On subtracting
the defect traces only the two kernel dimensions remain. Both
defects extended by zero to $\mathcal H$ have the same traces as on
$P\mathcal H$, proving \eqref{th:in:fringe-index}.

There is an equivalent description by a sequence of maps.
In the following complex, the composition of consecutive maps
vanishes. The middle homology is the kernel of the outgoing map
modulo the range of the incoming map. We use its dimension minus
the dimension of the last cokernel as the pair index $\ind(U,V)$,
since the first map is injective. The complex is
\[
 0\longrightarrow\mathcal H
 \xrightarrow{\,h\mapsto(-Vh,Uh)\,}\mathcal H\oplus\mathcal H
 \xrightarrow{\,(x,y)\mapsto Ux+Vy\,}\mathcal H
 \longrightarrow0 .
\]
We call the pair Fredholm when the ranges are closed and the
homology spaces are finite dimensional. The first map multiplies
norms by $\sqrt2$, so it is injective with closed range.
The last image is
$U\mathcal H\oplus\ran F$, so the last cokernel is $\coker F$.
The map $(x,y)\mapsto Py$ identifies the middle homology with
$\ker F$. Indeed $P(Vy)=F(Py)$, and for $y\in\ker F$ we can solve
$Ux=-Vy$. A cycle with $Py=0$ has $y=Uh$ and then $x=-Vh$.
These identifications of the homology and range use only commutation
and isometry. Thus in general the pair is Fredholm exactly when $F$
is Fredholm, and then the middle homology dimension minus the
cokernel dimension equals $\ind F$.

Write $\{X,Y\}=XY+YX$. Grouping the permutations by their
first and last unordered pairs gives
\[
 \begin{aligned}
 A&=\{[U^*,U],[V^*,V]\}-\{[U^*,V^*],[U,V]\}
       +\{[U^*,V],[U,V^*]\}\\
  &=PQ+QP-CC^*-C^*C .
 \end{aligned}
\]
Here $[U,V^*]=-C^*$. The two terms involving $C$ are trace class.
If $A$ is trace class then $P(PQ+QP)=PQ+PQP$ is trace class,
so $PQ$ is trace class as well. Conversely $PQ\in\mathcal S_1$
implies $QP=(PQ)^*\in\mathcal S_1$, hence $A\in\mathcal S_1$.
In this case cyclicity with one trace-class factor gives
$\tr(PQ)=\tr(PQP)=\tr(QP)$, which yields the asserted formula.
\end{proof}

Under the two Hilbert--Schmidt assumptions, a basis adapted to
$P\mathcal H\oplus (I-P)\mathcal H$ gives a summable diagonal
for $PQ$. Indeed its diagonal blocks are $PQP$ and zero.
This calculation alone leaves the off-diagonal block
$PQ(I-P)$ uncontrolled. The determinant in \eqref{th:in:def}
uses only the positive compression.

\begin{corollary}[Fredholmness and the alternating sum]
\label{th:in:yangquestion}
For commuting isometries, neither Fredholmness of the pair nor
$A\in\mathcal S_1$ implies the other. The failure of the first
implication occurs even for two inner multipliers with
$C,PQ\in\mathcal S_2$ and pair index zero.
\end{corollary}
\begin{proof}
Use the notation of Proposition~\ref{th:in:fringe}.
Take $U=M_u$, $V=M_v$ in Example~\ref{th:in:nottrace}.
Then $P=P_u$, $Q=P_v$, and Proposition~\ref{th:in:trace}
gives $C,PQ\in\mathcal S_2$ with equal Hilbert--Schmidt norms.
Proposition~\ref{th:in:fringe} gives Fredholmness and index zero.
Since $PQ\notin\mathcal S_1$, the same proposition gives
$A\notin\mathcal S_1$. Thus the left side of the formula in
\cite[Theorem~1.6]{Yang} need not exist as an ordinary trace
under the two Hilbert--Schmidt assumptions alone.

Conversely, take $U=V=M_B$ for an infinite Blaschke product $B$
with infinitely many distinct zeros. Then $A=0$ by alternation,
but the final image in the complex is $B\HH$. Its orthogonal
complement contains the linearly independent reproducing kernels
at the zeros of $B$, so the last cokernel is infinite dimensional.
\end{proof}

Thus the equivalence asked about in Yang
\cite[p.~538, Question~1]{Yang} fails when trace class is required
of the alternating sum on the full Hilbert space. Together the two conditions suffice for
the trace formula. In fact one can weaken Fredholmness to the
assumption that the final image is closed of finite codimension.

\begin{theorem}[Ordinary trace formula]
\label{th:in:ordinarytrace}
Let $U,V$ be commuting isometries and retain $P,Q,C,F,A$ from
Proposition~\ref{th:in:fringe}. Assume that
$L=U\mathcal H+V\mathcal H$ is closed of finite codimension and
$A\in\mathcal S_1$. Then $C\in\mathcal S_2$, $PQ\in\mathcal S_1$,
the pair is Fredholm and
\[
  \tr A=-2\ind F=-2\ind(U,V).
\]
In particular this identity holds for every Fredholm pair of
commuting isometries with $A\in\mathcal S_1$.
\end{theorem}
\begin{proof}
The expansion of $A$ in Proposition~\ref{th:in:fringe} is algebraic,
so it holds without ideal hypotheses. Commutation gives
$V^*C=U^*-U^*=0$ and $CU=V-V=0$, hence $C=QCP$. Consequently
\[
 (I-P)A(I-P)=-((I-P)C)((I-P)C)^* .
\]
Since $A$ is trace class, $(I-P)C$ is Hilbert--Schmidt.

For $q\in Q\mathcal H\cap L$ the open mapping theorem applied to
$(a,b)\mapsto Ua+Vb$ onto the Banach space $L$ yields
$q=Ua+Vb$ with $\|a\|\le K\|q\|$ for a fixed $K$.
Since $V^*q=0$ and $Ua\in(I-P)\mathcal H$, we get
\[
 \|q\|^2=|\langle q,Ua\rangle|
 \le K\|(I-P)q\|\,\|q\|.
\]
Let $E$ project orthogonally onto $L^\perp=P\mathcal H\cap Q\mathcal H$.
Then $EC$ has finite rank. The range of $(I-E)C$ lies in
$Q\mathcal H\cap L$ because $C=QC$ and $QE=E$. Applying the
inequality to $(I-E)Ce$ for each vector $e$ of an orthonormal basis
and using $(I-P)E=0$ gives
\[
 \|(I-E)C\|_{\rm HS}^2\le K^2\|(I-P)C\|_{\rm HS}^2<\infty.
\]
Thus $C\in\mathcal S_2$. Now $PQ+QP=A+CC^*+C^*C$ is trace
class. The identity
\[
 P(PQ+QP)Q=(I+PQP)PQ
\]
and bounded invertibility of $I+PQP\ge I$ give $PQ\in\mathcal S_1$.
Since $\mathcal S_1\subset\mathcal S_2$, Proposition~\ref{th:in:fringe}
proves Fredholmness and the trace formula.
\end{proof}

\subsection{Common zeros from the small eigenvalues}\label{th:sp:section}\running{2.7\quad Small eigenvalues}

A determinant combines all eigenvalues into one number. Reading
the eigenvalues separately lets us distinguish two reasons for a
small determinant. A common zero away from the origin in the
open disk gives an exponentially small eigenvalue. A common
zero at the origin gives an exact zero eigenvalue.
A shared boundary zero may also send the least eigenvalue to
zero. We shall see how to distinguish these phenomena by examining
the rate for each fixed position in the ordered list.

Return to an arbitrary pair $f,g\in\HH$, at least one of which is
nonzero. Write $\lambda_{1,N}\le\cdots\le\lambda_{N,N}$ for the
eigenvalues of $G_N(f,g)$, repeated by multiplicity, and $A_N(r)$
for $A_N(f(r\,\cdot),g(r\,\cdot))$. For any analytic germ $w$ at
zero let $T_N(w)$ denote the triangular matrix of its first $N$
Taylor coefficients. This convention includes unbounded Hardy
functions and local reciprocals. We first distinguish convergence
to zero from exponential decay.

\begin{proposition}\label{th:sp:count}
If the maximal block Toeplitz operator has closed range of finite codimension $d$, precisely
the first $d$ ordered eigenvalues of $G_N$ tend to zero and
$\inf_{N>d}\lambda_{d+1,N}>0$. In every other case
$\lambda_{j,N}\to0$ for each fixed $j$. In particular the latter
conclusion holds for a pair holomorphic past $\T$ with a common zero on
$\T$.
\end{proposition}

\begin{proof}
Put $T=\mathsf T_{f,g}$. By the definition of the adjoint, on polynomials of
degree $<N$, the quadratic form of $G_N$ is $\|T^*p\|^2$.
Consequently the limit of $\lambda_{j,N}$ is the infimum, over all
$j$-planes in the domain of $T^*$, of the largest squared norm of
$T^*$ on their unit spheres. Indeed the finite minima decrease by
inclusion. By the core property of Proposition~\ref{th:row:closure}, any
basis of a fixed plane admits simultaneous polynomial
approximation in the graph norm. Both Gram matrices, of the basis and of
its images, then converge, with the former limit positive definite.
Indeed the maximum for Gram matrices $D$ of the basis and $H$ of its
images is $\lambda_{\max}(D^{-1/2}HD^{-1/2})$, continuous for $D>0$.

For closed range the closed range theorem gives a positive lower bound
for $T^*$ on $(\ker T^*)^\perp$ in its domain. The min--max
description proves the first assertion and handles infinite nullity as
well. If the range is not closed there are unit vectors perpendicular to
the kernel with images tending to zero.  A weakly convergent subsequence
has weak limit zero, since the graph of the closed operator is weakly closed. Given $j$,
choose $j$ of these vectors with arbitrarily small images and pairwise
inner products of modulus $<1/(2j)$. Their Gram matrix is bounded below
by $I/2$. If the image norms are at most $\varepsilon$, the maximum
squared quotient on their span is at most $2j\varepsilon^2$ by
Cauchy--Schwarz. Thus the infimum is zero.
Finally, normalized Hardy kernels at points approaching a common
boundary zero converge weakly to zero (test first on polynomials),
and the norms of their adjoint images tend to zero by the evaluation
formula. If $\ker T^*$ were finite dimensional, projections of these
kernels onto it would tend to zero in norm. Subtracting these
projections would contradict the lower bound for closed range.
Thus closed range of finite codimension is impossible.
\end{proof}

Kon's count \cite[Theorem~2]{Kon1986Haifa} concerns the kernel
of the infinite transpose. The bounded inverse test in
\cite{WahlsBochePohl2009} uses the least singular value of a
finite section. For singular-value splitting in the scalar banded case see
\cite[\S9.2]{BG2005}. For a related square finite-section result
see \cite[Theorem~8.3]{RogozhinSilbermann2007}.
Lemma~\ref{th:met:finite} relates our eigenvalues to the squared
singular values of a square section. For special square block Toeplitz matrices with a vanishing Widom
constant, \cite[Section~4]{BDES} treats one pair of exponentially
small \emph{eigenvalues}. The distinction matters for nonnormal sections.

For the rate-distortion problem for nonstationary Gaussian
autoregressive processes see \cite{HashimotoArimoto1980}. The role of
small eigenvalues is discussed in \cite[pp.~2--5]{GrayHashimoto2008}.
For the scalar rational and finite filter estimates see
\cite[Lemmas~7 and A3]{Derpich2021}. We seek the exponential
rate and the precise power of $N$ for each fixed index of a pair of
arbitrary Hardy functions, even when every fixed eigenvalue tends
to zero.

Write $\mu(a)=\min(\ord_a f,\ord_a g)$, with the usual infinite order
for the zero function, and put $s=\mu(0)$. Each common zero of modulus $\rho>0$ contributes an exponential
factor $\rho^{2N}$ and a list of powers of $N$. A simple zero
contributes only the power zero. A double zero contributes the
two powers $-2$ and $2$. To encode the general rule, for each
distinct nonzero common zero $a$ of multiplicity $m=\mu(a)$,
include the $m$ entries
\[
             (|a|,2\ell-m-1),\qquad 1\le\ell\le m,
\]
in a list arranged in increasing lexicographic order, retaining
repetitions. Denote the resulting pairs by $(\rho_j,q_j)$.
Local finiteness of the zero set makes this possible.
The notation $a_N\asymp b_N$ means that the ratio stays between
two strictly positive constants for all sufficiently large $N$.
These constants may depend on the pair and the index $j$.

\begin{theorem}\label{th:sp:rates}
There are exactly $\min(s,N)$ zero eigenvalues of $G_N$.
For each fixed index in the list,
\begin{equation}\label{th:sp:twoscales}
       \lambda_{s+j,N}\asymp \rho_j^{2N}N^{2q_j}
       \qquad(N\to\infty).
\end{equation}
If the list is finite, then at every
fixed index $j$ beyond it, $\lambda_{s+j,N}^{1/(2N)}\to1$.
\end{theorem}

\begin{corollary}\label{th:sp:recover}
The eigenvalues determine the multiplicity at zero and the multiset of
individual common multiplicities on each circle inside the disk.
For the positive branches with exponential rate less than one,
\[
 \rho_j=\lim_{N\to\infty}\lambda_{s+j,N}^{1/(2N)},\qquad
 q_j=\lim_{N\to\infty}
 \frac{\log\lambda_{s+j,N}-2N\log\rho_j}{2\log N}.
\]
For $0<\rho<1$ put $c_k=\#\{j:\rho_j=\rho,\ q_j=k\}$. For $m\ge1$,
\[
 \#\{a:|a|=\rho,\ \mu(a)=m\}=c_{m-1}-c_{m+1}.
\]
\end{corollary}

\begin{proof}
The eventual nullity is $s$, which accounts separately for the
origin. The two limits follow by taking logarithms. A zero of
modulus $\rho>0$ contributes to $c_{m-1}$
precisely when its order belongs to $m,m+2,m+4,\ldots$, in which case
it contributes once. Subtraction gives the formula.
\end{proof}

For the dilated sections keep only the radii $\rho_j<r$ and replace
each by $\rho_j/r$. The exponents $q_j$ are unchanged, by applying
Theorem~\ref{th:sp:rates} to $f(r\,\cdot),g(r\,\cdot)$.

\subsubsection[Proof of the eigenvalue scale theorem]{Proof of Theorem~\ref{th:sp:rates}}

Write $\sigma_j^\uparrow$ for singular values in increasing order,
using the square roots of the eigenvalues of $AA^*$ for a wide matrix $A$.
For a finite Blaschke product $B$ put $D_B=S^*|_{K_B}$, where
$S=M_z$. For the geometric and polynomial scales of singular values
of matrix powers see Gohberg, Kaashoek and Kos~\cite{GKK1996}.
The next lemma derives the Jordan block exponents and a scalar
finite-section identity. Compare
\cite[Corollary~IV.3, p.~1139]{Ludlage2003} for real square inner
systems in minimal balanced form. We give the complex scalar proof
to fix the ordering and the Hilbert space norm.

\begin{lemma}\label{th:sp:blocks}
For a Jordan block $J_m(a)$, $a\ne0$,
\[
 \sigma_j^\uparrow(J_m(a)^N)\asymp |a|^N N^{2j-m-1}
 \quad(1\le j\le m).
\]
For $B(0)\ne0$ of degree $d$, with the list formed from $B$ alone,
\[
 \sigma_j^\uparrow(D_B^N)\asymp\rho_j^N N^{q_j}
 \quad(1\le j\le d).
\]
For $N\ge d$ the first $d$ singular values of $T_N(B)$ equal those
of $D_B^N$, and all remaining singular values equal one.
\end{lemma}

\begin{proof}
With indices starting at zero, the upper triangular entries of
$a^{-N}J_m(a)^N$ are $\binom N{j-i}a^{i-j}$.
The degree of a nonzero minor of size $k$ is bounded by the sum of its
column indices minus the sum of its row indices, hence by $k(m-k)$.
For the first $k$ rows and last $k$ columns the leading coefficient is
\[
 a^{-k(m-k)}
 \det\left[\frac1{(m-k+j-i)!}\right]_{i,j=0}^{k-1}
 =a^{-k(m-k)}\prod_{j=0}^{k-1}\frac{j!}{(m-k+j)!}.
\]
A reciprocal factorial with negative argument means zero.  Multiplying
column $j$ by $(m-k+j)!$ gives the evaluation matrix for the monic
falling factorials at consecutive integers, whose determinant is
Vandermonde's. In fixed dimension the largest absolute minor is
comparable to the norm of the corresponding exterior power, the product
of the largest $k$ singular values. Taking successive quotients gives
the stated powers in reverse order.

For every zero $a$ of order $m$ of $B$ take the vectors
\[
 e_{a,\ell}(n)=
 \begin{cases}
  \binom n\ell\bar a^{\,n-\ell},&n\ge\ell,\\
  0,&n<\ell,
 \end{cases}
 \qquad 0\le\ell<m.
\]
They represent $p\mapsto p^{(\ell)}(a)/\ell!$. Their common annihilator
is $B\HH$ by inner division and they are independent by Hermite
interpolation. They therefore form a basis of $K_B$.
Pascal's identity gives $S^*e_{a,\ell}=\bar a e_{a,\ell}+e_{a,\ell-1}$,
with $e_{a,-1}=0$. Sorting the singular values for the direct sum of
these blocks gives the second estimate, since a fixed similarity changes
them by at most fixed factors.

Let $P_N$ denote Taylor truncation, using zero padding to view its image
in $\HH$, and put $U_N=P_N|_{K_B}$. Compression of
$M_BM_B^*=I-P_B$ and the tail norm identity give
\begin{equation}\label{th:sp:tail}
 T_N(B)T_N(B)^*=I_N-U_NU_N^*,\qquad
 I_{K_B}-U_N^*U_N=(D_B^N)^*D_B^N .
\end{equation}
Here $M_B^*$ preserves polynomials of degree $<N$, so compression
in the first identity is exact. Comparing the nonzero spectra of
$U_NU_N^*$ and $U_N^*U_N$ proves the last assertion.
\end{proof}

\begin{proof}[Proof of Theorem~\ref{th:sp:rates}]
For $N>s$ the first $s$ rows vanish, and the final $s$ input
blocks are unused.  Thus
\[
 G_N(f,g)=0_s\oplus G_{N-s}(f/z^s,g/z^s).
\]
The remaining matrix has full row rank since one constant term
is nonzero. For $N\le s$ the whole matrix vanishes.
The shift from $N$ to $N-s$ preserves the two-sided estimates, so
assume $s=0$.

Choose $0<R<1$ with no common zero of modulus $R$.
Let $B$ be the finite Blaschke product of degree $d$ for all common
zeros in $|z|<R$ with their common multiplicities. Every vector
$v\in K_B$ is orthogonal to the shifts of $f,g$. The entries of
$A_N^*P_Nv$ are therefore negatives of the corresponding discarded
tails. At coefficient $n\ge N$ the vector multiplying $v_n$ has norm
at most $M=(\|f\|_2^2+\|g\|_2^2)^{1/2}$.  Consequently
\begin{equation}\label{th:sp:upper}
 \|A_N^*P_Nv\|
 \le M\sum_{n\ge N}|v_n|
 =M\|D_B^Nv\|_{\ell^1}\le C\|D_B^Nv\|_2 .
\end{equation}
The last comparison follows from the displayed jet basis and finite
dimensionality. Also $\|P_Nv\|\ge\|v\|/2$ there for large $N$.
Min--max applied to the truncations of the $j$ smallest right singular
directions of $D_B^N$ proves the desired upper bound for $1\le j\le d$.

For the reverse inequality put $L_N=\diag(1,R,\ldots,R^{N-1})$.
Since $A_N(R)=L_N A_N(L_N^{-1}\otimes I_2)$, we have
\[
 \sqrt{\lambda_{j,N}}\ge R^{N-1}\sigma_j^\uparrow(A_N(R)).
\]
Write $B_R$ for the Blaschke product with zeros $a/R$ corresponding
to those of $B$. Dividing the dilated pair by $B_R$ leaves two
functions holomorphic past $\T$ without a common zero on the closed
disk. By the finite interpolation argument of
Proposition~\ref{th:row:jets} they admit a bounded analytic B\'ezout
identity. The finite sections of their block Toeplitz operator thus have uniformly bounded right inverses
by triangular convolution. Factoring $T_N(B_R)$ on the left gives
\[
 A_N(R)A_N(R)^*\ge c_R^2 T_N(B_R)T_N(B_R)^*
\]
for a constant $c_R>0$.  Lemma~\ref{th:sp:blocks} now gives the lower
estimate since $R^{N-1}(\rho_j/R)^N=\rho_j^N/R$. It also yields
\begin{equation}\label{th:sp:rest}
 \sqrt{\lambda_{j,N}}\ge c_R R^{N-1}
       \qquad(d<j\le N).
\end{equation}
Every fixed interior zero is covered by some $R$. For an index beyond
a finite list let $R\uparrow1$ after taking $N$-th roots in
\eqref{th:sp:rest}. The upper limit is at most one by interlacing,
since $\lambda_{j,N}\le\lambda_{j,j}$ for $N\ge j$.
\end{proof}

\subsubsection{Spectral projections}

The rates recover radii and multiplicities. They cannot recover
absolute arguments, since rotating both inputs conjugates every
$G_N$ by a diagonal unitary. To obtain the arguments, retain the
span of the eigenvectors with eigenvalues below a given threshold,
called the spectral subspace for that interval. Compressing the
backward shift to this space gives a matrix of fixed size for all
sufficiently large $N$.

\begin{corollary}\label{th:sp:angles}
If $0<t<1$ and there is no common zero of modulus $t$, then for all
sufficiently large $N$,
\begin{equation}\label{th:sp:threshold}
 \#\{j:\lambda_{j,N}<t^{2N}\}=\sum_{|a|<t}\mu(a).
\end{equation}
To recover the arguments, remove the common power $z^s$ and put
$(f_0,g_0)=(f/z^s,g/z^s)$ and $M=N-s>0$. Choose $t<R<1$ with
no common zeros in $t\le |z|\le R$. Let $B$ be the Blaschke
product of the common zeros of $f_0,g_0$ in $|z|<R$, counted with
their common multiplicities, and put $d=\deg B$. The count in
\eqref{th:sp:threshold} is $s+d$. For all sufficiently large $N$,
the reduced matrix $G_M(f_0,g_0)$ has exactly $d$ eigenvalues below
$t^{2M}$.

Suppose $d>0$. Let $E_M\subseteq P_M\HH$ be the spectral subspace
of $G_M(f_0,g_0)$ for $[0,t^{2M})$, and let $\Pi_M$ be the
orthogonal projection onto $E_M$ in $\HH$. Write $\rho_*=\rho_d$ and
let $m_*$ be the largest common multiplicity on that circle. Then
\[
  \|\Pi_M-P_B\|=O\bigl(M^{m_*-1}(\rho_*/R)^M\bigr).
\]
The eigenvalues of $\Pi_MS^*|_{E_M}$ converge as a multiset to
the conjugates of the nonzero common zeros inside $t$, each
repeated according to its common multiplicity.
\end{corollary}

\begin{proof}
By Theorem~\ref{th:sp:rates}, the $2N$-th roots of the ordered
eigenvalues converge at every fixed index, including zero branches.
The limits below $t$ form a finite initial segment and the next
limit is strictly larger than $t$. This proves \eqref{th:sp:threshold}.
The decomposition $G_N(f,g)=0_s\oplus G_M(f_0,g_0)$ gives
\[
  \lambda_{s+j,N}(f,g)=\lambda_{j,M}(f_0,g_0)
  \qquad(1\le j\le M).
\]
Thus $t^{2N}$ selects exactly $d$ eigenvalues of the reduced block
for large $N$. Applying \eqref{th:sp:threshold} to $(f_0,g_0)$ at
size $M$ gives the same count at $t^{2M}$. Since $t^{2N}\le t^{2M}$,
the two cutoffs select nested spectral subspaces of the
reduced block. Both have dimension $d$, so they coincide.

For a unit vector $v\in K_B$, apply \eqref{th:sp:upper} and
\eqref{th:sp:rest} to the pair $f_0,g_0$ at size $M$. The component
of $P_Mv$ perpendicular to $E_M$ has norm at most
$C R^{1-M}\|D_B^M\|$. The omitted tail has norm at most
$\|D_B^M\|$. By Lemma~\ref{th:sp:blocks} this gives the claimed bound on
$\|(I-\Pi_M)P_B\|$. The opposite gap has the same norm, since for
two spaces of the same finite dimension the squared gaps are both one
minus the squared least singular value of the cross Gram matrix of
orthonormal bases. The identity
$\Pi_M-P_B=\Pi_M(I-P_B)-(I-\Pi_M)P_B$ now suffices.
Project an orthonormal basis of $K_B$ onto $E_M$ and orthonormalize.
In these convergent bases the compressed matrices converge to $D_B$.
Continuity of the roots of their characteristic polynomials and the jet
basis calculation finish the proof.
\end{proof}

A projection estimate alone does not guarantee the same rate
for the roots of the characteristic polynomial. For example, adding
$\varepsilon$ to the lower left entry of a size-$m$ nilpotent
Jordan block with ones on the superdiagonal changes its
characteristic polynomial from $w^m$ to $w^m-\varepsilon$
by expansion along the first column. The matrix changes by
$|\varepsilon|$ in norm and each root moves by
$|\varepsilon|^{1/m}$. Corollary~\ref{th:sp:angles} concerns
exact coefficients at a fixed pair. There is no cutoff valid
for all pairs even for the count. At any proposed size $N$,
$(1,1)$ and $(1-(z/b)^N,1-(z/b)^N)$, $0<|b|<t$, have identical
first $N$ coefficients, while their common counts inside $t$
are zero and $N$. Indeed the second pair has precisely the
$N$ distinct roots $b\exp(2\pi i j/N)$, $0\le j<N$.

\subsubsection{Individual asymptotic equivalents on a finite model space}
\label{th:sp:equivalents}

The scale estimate determines $\sqrt{\lambda_{j,N}}$ up to
bounded factors. We now seek an equivalent, a sequence whose
ratio to it tends to one. The examples following the proof
show why that sequence need not be a constant times the scale.

Matrix powers and inner-system truncations supply the model
singular values \cite{GKK1996,Ludlage2003}. The issue for general
Hardy data is to transfer them back to finite sections of the block Toeplitz operator with relative
precision even on its smallest directions. The residual factor
$W$ below retains the contribution of the outer function and
of all remaining common inner data. No bound uniform in the
input pair, the contour or a parameter moving the zeros is claimed.

Fix $0<R<1$ with no common zero on $|z|=R$. As in
Corollary~\ref{th:sp:angles}, put $(f_0,g_0)=(f/z^s,g/z^s)$ and
$M=N-s>0$. Let $B$ be the finite Blaschke product of all common
zeros of $f_0,g_0$ in $|z|<R$, with their common multiplicities.
Then $B(0)\ne0$. Put $d=\deg B$ and write $h=f_0/B$, $k=g_0/B$,
filling in the removable singularities. The pair $h,k$ has no
common zero on $|z|\le R$.

Let $\theta$ be the greatest common inner divisor of $h,k$.
The factors $z^s$, $B$ and $\theta$ have unit boundary modulus.
Thus the outer function $Q$ of Proposition~\ref{th:met:full}
for $(h/\theta,k/\theta)$ satisfies $Q(0)>0$ and
$|Q|^2=|f|^2+|g|^2$ a.e.\ on $\T$. Set
\[
 W=\theta Q,\qquad h=WF,\qquad k=WG .
\]
As in the proof of that proposition, the Smirnov maximum
principle \cite{Duren1970} gives $F,G\in\Hinf$. A zero of $W$
on $|z|\le R$ would be common to $h,k$, so $W$ has none there.
Since $|F|^2+|G|^2=1$ a.e.\ on $\T$, the column
$V:p\mapsto(Fp,Gp)$ is an isometry.

Any common inner divisor of $F,G$ also divides $h/\theta,k/\theta$,
so it is constant. By Proposition~\ref{th:row:closure},
\[
  \overline{F\HH+G\HH}=\HH .
\]
This density will be used in Lemma~\ref{th:sp:invlemma}.
Isometry alone does not imply it. For $R<|a|<1$ the column
$(b_a,0)^t$ is isometric and its entries have no common zero on
$|z|\le R$, yet they generate the proper closed subspace $b_a\HH$.

For analytic $w$ define $w^\sharp$ on finite linear combinations
of the jets $e_{a,\ell}$ by
\[
 w^\sharp e_{a,\ell}=\sum_{j=0}^{\ell}
    \overline{w^{(j)}(a)/j!}\ e_{a,\ell-j}.
\]
Hermite interpolation gives independence of the $e_{a,\ell}$ for
every finite set of distinct pairs $(a,\ell)$, so the definition
is unambiguous. Leibniz's rule gives
$(uv)^\sharp=u^\sharp v^\sharp$. For bounded $w$ this action agrees
with $M_w^*$ on the jets. In particular $W_B^\sharp=W^\sharp|_{K_B}$
is triangular in the jet basis of Lemma~\ref{th:sp:blocks} with nonzero
diagonal entries $\overline{W(a)}$. Put $D=D_B=S^*|_{K_B}$.

\begin{theorem}[Individual small eigenvalues]\label{th:sp:product}
Let $M=N-s$ and form $B,\theta,Q,W$ from the reduced pair
$(f_0,g_0)$ as above. If $d>0$, then as $N\to\infty$,
\begin{equation}\label{th:sp:individual}
 \sqrt{\lambda_{s+j,N}(f,g)}
 =\sqrt{\lambda_{j,M}(f_0,g_0)}
 =(1+o(1))\,\sigma_j^\uparrow\!\left(D^M W_B^\sharp\right),
 \quad 1\le j\le d .
\end{equation}
The relative error is uniform over these $d$ indices for the fixed
pair and radius $R$. The singular values on the right use the
inherited Hardy norm on $K_B$. In particular,
\begin{equation}\label{th:sp:constant}
 \prod_{j=1}^d\lambda_{s+j,N}(f,g)
 \sim |B(0)|^{2M}\prod_{B(a)=0}|\theta(a)Q(a)|^2 ,
\end{equation}
where the roots are repeated by order, and
\begin{equation}\label{th:sp:scalar}
 \frac{\lambda_{s+j,N}(f,g)}{\lambda_{j,M}(BW,0)}\ \longrightarrow\ 1
 \qquad(1\le j\le d).
\end{equation}
For $d=0$ the product identity holds with empty products.
\end{theorem}

The right side of \eqref{th:sp:individual} involves a matrix of fixed
size, whose entries may oscillate with $N$. The jet basis is
generally nonorthogonal. Let $E$ map coefficient vectors to the corresponding
linear combinations of jets. If $D^M W_B^\sharp E=EC$ and
$E^*E=T^*T$ with $T$ invertible, then $ET^{-1}$ is unitary onto
$K_B$. Hence the singular values in \eqref{th:sp:individual} are those
of $TCT^{-1}$ in Euclidean norm.

The Poisson estimate in the next proof will give bounded analytic
quotients in the proof of \eqref{th:sp:syzygies}.
\begin{lemma}[An outer denominator and square-integrable boundary values]\label{th:sp:outerquotient}
Let $A,B\in\HH$,
with $B$ outer. The quotient $t=A/B$ is holomorphic on $\D$
and has boundary values $A/B$ almost everywhere. If these belong
to $L^2(\T,dm)$, then $t\in\HH$.
\end{lemma}
\begin{proof}
Suppose $A\ne0$. Let
$d\omega_z(\zeta)=(1-|z|^2)|\zeta-z|^{-2}\,dm(\zeta)$ be harmonic
measure at $z$. Inner--outer factorization gives
$\log|A(z)|\le\int_\T\log|A|\,d\omega_z$ and equality for $B$,
since the logarithm of the modulus of an outer factor is the
Poisson integral of its boundary logarithm. Subtraction and
Jensen's inequality for the probability measure $\omega_z$ give
\[
 |t(z)|^2\le
 \exp\left(\int_\T\log|t|^2\,d\omega_z\right)
 \le\int_\T |t|^2\,d\omega_z .
\]
Average on $|z|=\rho<1$. The Poisson kernel has average one in
the angular variable of $z$ for each $\zeta$. By Tonelli the radial
square means are bounded by $\int_\T |t|^2\,dm$, as required.
The case $A=0$ is immediate.
\end{proof}

\topic{The inverse on reflected jets}

For $w\in\HH$ and a fixed jet combination $b$ supported at points
of modulus less than $\eta<1$, we have
\begin{equation}\label{th:sp:jeterror}
 \|T_N(w)^*P_Nb-P_N w^\sharp b\|
 \le\|w\|_2\sum_{n\ge N}|b_n|=O(\eta^N).
\end{equation}
Indeed the discarded adjoint sum has one term for each $n\ge N$,
of norm at most $|b_n|\|w\|_2$, by reversal and truncation.
For the normalized jet of order $k$ at $a$, the binomial theorem gives
$\binom nk |a|^{n-k}\le\eta^n/(\eta-|a|)^k$ for $n\ge k$ by
retaining one term of $(|a|+\eta-|a|)^n$. Earlier coefficients
vanish. A finite linear combination and the geometric sum give
the asserted bound.

For the inverse estimate and the proof of
Theorem~\ref{th:sp:product} we work with the reduced pair,
so that $s=0$ and $M=N$. Use grouped input coordinates so that
$H_N=A_N(h,k)=[T_N(h)\ T_N(k)]$. Write $J_N$ for the reversing
conjugation of Lemma~\ref{th:met:finite}. The dagger denotes the
minimum-norm right inverse of a surjective matrix. Both $H_N$ and
$A_N(f,g)$ are surjective since $s=0$.

\begin{lemma}[Right inverses on reflected jets]\label{th:sp:invlemma}
Let $d>0$, $U_N=P_N|_{K_B}$, and $L=(W_B^\sharp)^{-1}$. Then
\begin{equation}\label{th:sp:inverse}
 \|H_N^\dagger J_N U_N b\|=(1+o(1))\|Lb\|
 \qquad (0\ne b\in K_B)
\end{equation}
uniformly in $b$.
\end{lemma}

\begin{proof}
Fix $b\in K_B$. Since $J_N T_N(w) J_N=T_N(w)^*$,
\[
 C_N=J_N H_N(J_N\oplus J_N)
     =[T_N(h)^*\ \ T_N(k)^*]
     =T_N(W)^*[T_N(F)^*\ \ T_N(G)^*].
\]
The last equality uses commutativity of scalar triangular
convolutions. The left side of \eqref{th:sp:inverse} is the least
norm of a solution of $C_Nu=P_Nb$. The bracket is a compression
of the coisometry $V^*$ and is contractive, so each solution has
norm at least $\|(T_N(W)^*)^{-1}P_Nb\|$. As $W$ has no zero on
the closed disk of radius $R$, Cauchy's estimate gives
\[
  \|T_N(W)^{-1}\|=\|T_N(1/W)\|
   \le \max_{|z|=R}|1/W(z)|\,\sum_{n=0}^{N-1}R^{-n}
   =O(R^{-N}).
\]
Here only the Taylor germ of $1/W$ is used. Apply
\eqref{th:sp:jeterror} to $Lb$ with $\rho_d<\eta<R$. Since
$W^\sharp Lb=b$, it follows that
\[
 \|(T_N(W)^*)^{-1}P_Nb-P_NLb\|=O((\eta/R)^N).
\]
Since $P_NLb\to Lb$, the lower limit in \eqref{th:sp:inverse} is at
least $\|Lb\|$.

For the upper limit we first show that for $y=Lb$ there exist
two-component finite jet combinations $u$ at points in $|z|<R$
satisfying
\[
                V^*u=y,\qquad \|u\|\le\|y\|+\varepsilon
\]
for each $\varepsilon>0$. An initial solution $u_0$ of this type,
without the norm estimate, is obtained on each jet block of $K_B$
by inverting $F^\sharp$ or $G^\sharp$, since the two functions
have no common zero.  Further,
\begin{equation}\label{th:sp:syzygies}
 \ker V^*=\overline{\operatorname{span}}\{
     (\overline{G(a)}e_{a,0},-\overline{F(a)}e_{a,0}): |a|<R\}.
\end{equation}
By evaluation and the identity theorem, the indicated vectors
have orthogonal complement $\{(p,q)\in(\HH)^2:Gp=Fq\}$.
This contains $V\HH$. Conversely, for a nonzero pair in this
complement take $w$ outer with $|w|^2=|p|^2+|q|^2$ a.e., as in
Proposition~\ref{th:met:full}. The Poisson estimate in the proof
of Lemma~\ref{th:sp:outerquotient} bounds $A=p/w$ and $C=q/w$
by one on $\D$. Since $GA=FC$, for $x,y\in\HH$ we have
\[
  (A,C)(Fx+Gy)=V(Ax+Cy).
\]
Choose $Fx_n+Gy_n\to w$ in $\HH$ by the density proved above.
The left side tends to $(p,q)$, and $V\HH$ is closed by
isometry. Thus the complement equals $V\HH$, proving
\eqref{th:sp:syzygies}.

Approximate $Vy-u_0\in\ker V^*$ by finite sums
from \eqref{th:sp:syzygies} and add them to $u_0$ to obtain the desired
$u$.

Now $h^\sharp u_1+k^\sharp u_2=W^\sharp y=b$.
Choose $\eta<R$ greater than all the radii occurring in this fixed
$u$. Applying \eqref{th:sp:jeterror} componentwise gives
$\|C_N(P_N\oplus P_N)u-P_Nb\|=O(\eta^N)$.
The pair $h,k$ has no common zero on $|z|\le R$, so
\eqref{th:sp:rest} with $d=0$ gives
$\|C_N^\dagger\|=\|H_N^\dagger\|=O(R^{-N})$.
For the fixed $\varepsilon$ and the corresponding $u,\eta$ we
subtract $C_N^\dagger(C_N(P_N\oplus P_N)u-P_Nb)$ from the
truncated vector. This gives an exact solution at additional norm
cost $O((\eta/R)^N)$. Taking the upper limit in $N$ and then
letting $\varepsilon\downarrow0$ gives pointwise convergence to
$\|Lb\|$.

Finally the squares of the norms in \eqref{th:sp:inverse} are
Hermitian quadratic forms on the fixed space $K_B$, including
the one induced by the antilinear map on the left. Polarization
gives entrywise convergence in a fixed orthonormal basis, hence
uniform convergence on the unit sphere. The limit has positive
minimum there since $L$ is invertible. This proves the uniform
relative estimate.
\end{proof}

\topic{Comparison of individual singular values}

\begin{proof}[Proof of Theorem~\ref{th:sp:product}]
By the exact eigenvalue shift in Corollary~\ref{th:sp:angles}
it suffices to prove the formulas for $s=0$ and $d>0$.
Put $Z_N=T_N(B)$ and $E_N=(D^N)^*D^N$. Then $Z_N$ is invertible,
$A_N=Z_NH_N$ in grouped coordinates, and
$A_N^\dagger=H_N^\dagger Z_N^{-1}$ by minimum-norm solvability.
Equation~\eqref{th:sp:tail} reads
\[
 Z_NZ_N^*=I-U_NU_N^*,\qquad U_N^*U_N=I-E_N .
\]
By Lemma~\ref{th:sp:blocks}, $\|E_N\|\to0$. For large $N$ the
$d$-dimensional space $U_N K_B$ is therefore the left singular
subspace of $Z_N$ for singular values less than one.
Since $J_N Z_N J_N=Z_N^*$, the corresponding right subspace is
$\mathcal W_N=J_NU_NK_B$. All remaining singular values equal one.

For $b\in K_B$ the two identities above give
\begin{align*}
 \|Z_NJ_NU_N b\|^2
  &=\|Z_N^*U_N b\|^2
    =\langle(E_N-E_N^2)b,b\rangle\\
  &=(1+o(1))\|D^N b\|^2 .
\end{align*}
Indeed $0\le E_N^2\le\|E_N\|E_N$, so the relative estimate is
uniform even in directions where $\|D^Nb\|$ is smallest.

Let $\Pi_{\mathcal W_N}$ be orthogonal projection onto $\mathcal W_N$
and put $K_N=H_N^\dagger\Pi_{\mathcal W_N} Z_N^{-1}$. Since
$H_N^\dagger$ is injective and $Z_N$ maps the two orthogonal right
singular subspaces onto the corresponding left subspaces,
\[
 \ker K_N=Z_N(\mathcal W_N^\perp)=(Z_N\mathcal W_N)^\perp .
\]
Parametrize $(\ker K_N)^\perp$ by the antilinear bijection
$b\mapsto x=Z_NJ_NU_N b$. Lemma~\ref{th:sp:invlemma} gives, uniformly
for $b\ne0$,
\begin{equation}\label{th:sp:quotient}
 \frac{\|K_Nx\|}{\|x\|}
  =\frac{\|H_N^\dagger J_N U_N b\|}{\|Z_NJ_NU_N b\|}
  =(1+o(1))\frac{\|c\|}{\|D^N W_B^\sharp c\|},
  \qquad c=Lb .
\end{equation}
The change between $x$ and $c$ preserves dimensions of complex
subspaces. Write $\sigma^\downarrow_j$ for singular values in
decreasing order. Taking the maximum over $j$-dimensional subspaces
of $(\ker K_N)^\perp$ of the minimum of the left quotient, we get
\[
 \sigma^\downarrow_j(K_N)
  =(1+o(1))
    \left(\min_{\substack{\mathcal F\subseteq K_B\\\dim\mathcal F=j}}
       \ \max_{0\ne c\in\mathcal F}
      \frac{\|D^N W_B^\sharp c\|}{\|c\|}\right)^{-1}
  =\frac{1+o(1)}{\sigma^\uparrow_j(D^N W_B^\sharp)} .
\]
In particular $\sigma_d^\downarrow(K_N)$ is bounded below by
a positive constant times $1/\|D^N\|$. On the omitted subspace
$Z_N^{-1}$ is isometric. Consequently
\[
 \frac{\|A_N^\dagger-K_N\|}{\sigma_d^\downarrow(K_N)}
 \le \frac{\|H_N^\dagger\|}{\sigma_d^\downarrow(K_N)}
 =O(R^{-N}\|D^N\|)=o(1)
\]
by \eqref{th:sp:rest} for the residual pair and
Lemma~\ref{th:sp:blocks}, since $\rho_d<R$. Each singular value
changes by at most the norm of the perturbation, by min--max.
The first $d$ decreasing singular values of $A_N^\dagger$ are
$\lambda_{j,N}^{-1/2}$, so inversion proves \eqref{th:sp:individual}.

The jet basis gives $|\det D|=|B(0)|$ and
$|\det W_B^\sharp|=\prod_{B(a)=0}|W(a)|$.
Multiply \eqref{th:sp:individual} over $j$ and square to obtain
\eqref{th:sp:constant}. The scalar pair $(BW,0)$ has the same selected
zeros, the same residual inner factor up to phase and the same
outer factor. Applying \eqref{th:sp:individual} to both pairs proves
\eqref{th:sp:scalar}.
\end{proof}

Thus the primitive column $(F,G)^t$ drops out of all the leading
small eigenvalues at a fixed radius $R$, even if the block Toeplitz operator $[M_F\ M_G]$
has nonclosed range. No uniformity as $R\uparrow1$ is asserted.

\begin{corollary}\label{th:sp:bulk}
Let $x,y$ be holomorphic past $\T$ without a common boundary zero.
Let $B$ be the finite Blaschke product of all common zeros in
$\D$, including those at the origin, with their common
multiplicities, and put $d=\deg B$. Write $X=x/B$ and $Y=y/B$
for the holomorphic quotients obtained by removing the
singularities at the zeros of $B$. With the spectral factor $Q$
of Theorem~\ref{th:met:main} for $(x,y)$,
\[
 \lim_{N\to\infty}
 \frac{\prod_{j=d+1}^N\lambda_{j,N}(x,y)}{|Q(0)|^{2N}}
 =\frac{\E(X,Y)}{\prod_{B(a)=0}|Q(a)|^2}>0 .
\]
Each zero occurs in the denominator according to its multiplicity.
For $|x|^2+|y|^2=1$ on $\T$, the product of the remaining
eigenvalues therefore tends to $\E(X,Y)$.
\end{corollary}

\begin{proof}
The identities $x=BX$ and $y=BY$ hold on a neighborhood of
$\overline{\D}$. The pair $X,Y$ has no common zero there after
shrinking the neighborhood if necessary. Since $|B|=1$ on $\T$,
the pair has the same normalized outer factor $Q$ as $x,y$.
The bounded analytic B\'ezout identity for $X,Y$ in the proof of
Proposition~\ref{th:row:jets} implies that their greatest common
inner divisor is constant.

Write $B=z^s B_0$ with $B_0(0)\ne0$, and put $M=N-s$.
For $N>s$ the decomposition in Corollary~\ref{th:sp:angles}
gives $G_N(x,y)=0_s\oplus G_M(B_0X,B_0Y)$. Triangular convolution gives
\[
 \det G_M(B_0X,B_0Y)=|B_0(0)|^{2M}\det G_M(X,Y).
\]
Choose $R<1$ large enough to enclose all the zeros of $B_0$.
By \eqref{th:sp:constant}, the product of the first $d-s$
eigenvalues of this reduced matrix is asymptotic to
$|B_0(0)|^{2M}\prod_{B_0(a)=0}|Q(a)|^2$, also when $d=s$.
Dividing the determinant by that product and using
$|Q(0)|^{2N}=|Q(0)|^{2M}|Q(0)|^{2s}$ gives the stated limit
by \eqref{th:met:E}. The factor $|Q(0)|^{2s}$ accounts for the
$s$ copies of the origin. Theorem~\ref{th:met:main} gives
$\E(X,Y)>0$. For unit boundary weight $Q=1$.
\end{proof}

Take two cuts enclosing between them exactly one positive common
radius $\rho$, of total multiplicity $h_\rho$. Divide
\eqref{th:sp:constant} at the larger cut by that at the smaller
one, using size $N-s$ after removing a common order $s$ at zero.
The quotient of the two left sides is the product $p_{\rho,N}$
of the selected branches at $\rho$. The two residual inner
functions may differ, but the quotient of their evaluation factors
including $Q$ is a fixed positive number $C$. Here the deflated
symbols and their normalized outer factor are fixed before the
two cuts are made. Only the partition of the common inner factor
changes. Each separated evaluation in the two constants is nonzero
because no radius is split. Thus
\[
 p_{\rho,N}\sim C\rho^{2h_\rho(N-s)},\qquad
 p_{\rho,N+1}/p_{\rho,N}\longrightarrow\rho^{2h_\rho}.
\]
An individual branch has a leading constant if it is the only
one at its radius.

\begin{example}\label{th:sp:ties}
Let $0<\rho<1$, $f=(1-z/\rho)^2(1+z/\rho)$, and
$g=f(1-z)^{-1/4}$, using the branch equal to one at zero.
The binomial coefficients of the last factor are
$q_n=\Gamma(n+1/4)/(\Gamma(1/4)n!)\le(n+1)^{-3/4}$.
Indeed $q_0=1$, $q_{n+1}/q_n=(n+1/4)/(n+1)$, and
$(n+2)^3(n+1/4)^4\le(n+1)^7$ by expansion for $n\ge0$.
Hence $(n+1)^3q_n^4$ is nonincreasing.
Thus $g$ is unbounded and belongs to $\HH$. The distinct orders
two and one on the same circle give the three scales $N^{-1},1,N$
for $\sqrt{\lambda_{j,N}}/\rho^N$, respectively.
\end{example}

\begin{example}\label{th:sp:parity}
Individual constants may fail to exist. Let $0<\rho<1$. For $f=g=z^2-\rho^2$,
permutation by parity gives scalar sections for $z-\rho^2$ of sizes
$\lceil N/2\rceil$ and $\lfloor N/2\rfloor$, with a factor two
in their Gram matrices. For $0<b<1$, the inverse of $T_n(z-b)$
has entries $-b^{j-i-1}$ for $i\ge j$, zero elsewhere.  Filling
the upper triangle by the same formula adds a matrix of norm at most
$1/(1-b)$ by the geometric series and gives a rank-one matrix of norm
$b^{-n}(1-b^{2n})/(1-b^2)$, by summing the squared entries.
The smallest singular value is therefore asymptotic to
$b^n(1-b^2)$. Taking $b=\rho^2$ shows
\[
 \frac{\lambda_{1,N}}{\rho^{2N}}\longrightarrow
 \begin{cases}
  2(1-\rho^4)^2 &\text{along even }N,\\
  2\rho^2(1-\rho^4)^2 &\text{along odd }N.
 \end{cases}
\]
\end{example}

\begin{example}[An exponential branch without a residual gap]
\label{th:sp:nogap}
Fix $0<|a|<1$ and put
\[
 u(z)=\frac{1-z}{2},\qquad
 v(z)=\frac{1+z}{2}\exp\left(-\frac{1+z}{1-z}\right),
 \qquad (f,g)=b_a(u,v).
\]
Then
\[
 \lambda_{1,N}\sim |a|^{2N},\qquad
 \lambda_{j,N}\longrightarrow0,\quad
 \lambda_{j,N}^{1/(2N)}\longrightarrow1
 \quad\text{for each fixed }j\ge2.
\]
\end{example}
\begin{proof}
The first component $u$ is outer since $(1-z)\HH$ is dense.
The exponential in $v$ is inner, so $|u|^2+|v|^2=1$ a.e.
Thus $\mathsf T_{u,v}$ has dense range, and $Q=1$.
Both entries tend to zero along the radius to one, so a bounded
analytic inverse column is impossible by evaluation there.
By Theorem~\ref{th:row:gap} the range is proper, hence nonclosed.
Multiplication by $b_a$ is an isometry onto a closed subspace,
so the range of $\mathsf T_{f,g}$ is also nonclosed.
Proposition~\ref{th:sp:count} gives convergence to zero at every
fixed index. For $|a|<R<1$ one has $B=b_a$ and may take $W=1$.
On the one-dimensional space $K_B$, $D_B$ acts by $\bar a$.
Theorem~\ref{th:sp:product} gives the first equivalent, while
Theorem~\ref{th:sp:rates} gives the remaining root limits.
\end{proof}

The examples in Appendix~\ref{appx:theory} compare the three
individual eigenvalues at a double and a simple root with the
predictions of Theorem~\ref{th:sp:product}. They also illustrate
how zeros outside the chosen disk and an unbounded outer factor
affect the product constant.

\subsection{Synthesis of the range, determinant and eigenvalue tests}\label{th:three-tests}\running{2.8\quad Comparison of the three tests}

We can now compare what the determinant, the least eigenvalue
and the individual small eigenvalues tell us about the same
functions. The first step is to fix a circle. The second is to
decide which conclusions still hold on passing to the full disk.

\subsubsection{Five descriptions of the common multiplicity}

Fix $0<r<1$ and $p=(f,g)\in\mathcal U_r$. Put $x(z)=f(rz)$,
$y(z)=g(rz)$ and write $R_r=\mathsf T^{(r)}_{f,g}$ for the
dilated resultant operator. Let $\mathcal S_r$ be the square
completion in Proposition~\ref{th:row:index}. The determinant section of $R_r$ is
$\sigma_r$ and its squared norm is $\E_r(p)=\E(x,y)$.
By Propositions~\ref{th:row:jets} and~\ref{th:row:index} and
Theorems~\ref{th:div:geometry} and~\ref{th:met:main},
\begin{equation}\label{th:intro:five}
 \boxed{\displaystyle
 \sum_{|a|<r}\min(\ord_a f,\ord_a g)
 =\dim\coker R_r
 =-\ind\mathcal S_r
 =\ord_p\sigma_r
 =\tfrac12\ord^{\R}_p\E_r .}
\end{equation}
The first order is taken in the variable $z$. The last two
orders are taken in the full space of input pairs $p$, first in
holomorphic coordinates and then in real coordinates. Restriction
to a parameter curve can increase these orders, as shown after
the proof of Theorem~\ref{th:met:main}. For the pair
$(z-a,z-b)$ of \S\ref{th:overview}, with $|a|,|b|<r$, we can
use $x$ itself as a pivot. The local equation is $a-b$. At $a=b$
the range misses one dimension, the completion has index $-1$,
and the squared norm vanishes to order two.

There are two ways to obtain the same integer by counting
eigenvalues. For $G_N(x,y)$ it is the number of fixed indices
whose eigenvalues tend to zero, by Propositions~\ref{th:row:jets}
and~\ref{th:sp:count}. For the original $G_N(f,g)$ it is the number
below $r^{2N}$ for all sufficiently large $N$, by
\eqref{th:sp:threshold}. The moving threshold matters. Without it
infinitely many branches may tend to zero even when the disk has no
common zeros. For example, $(1-z,(1-z)^2)$ has a common boundary
zero, so Proposition~\ref{th:sp:count} applies.

\subsubsection{Which information survives on the full disk?}

On the full disk, Theorem~\ref{th:sp:product} shows that each
positive eigenvalue belonging to a fixed group of interior zeros
is asymptotically determined by the common inner factor and the
joint outer function. The bounded factors $F,G$ that remain after removing the
common inner and joint outer factors still matter for
surjectivity, which requires the uniform gap of Theorem~\ref{th:row:gap}.
For example $(1,0)$ and $((1-z)/2,(1+z)/2)$ both have unit
outer function and trivial common inner factor, yet their gaps are
$1$ and $1/\sqrt2$, respectively, by direct calculation of $G_N$.

The same two factors do not even decide whether the gap is
positive. For the residual pair $(u,v)$ in
Example~\ref{th:sp:nogap} both factors are again one, yet its
gap is zero. Multiplying this pair by $b_a$ isolates a single
exponentially small eigenvalue even though the next eigenvalues
also tend to zero.

The ordinary normalized limit on the full disk requires the
summability in \eqref{th:met:dirichlet} for positivity. For inner pairs
the relative limit removes the individual contributions. It is
positive exactly when the block Toeplitz operator is onto and the interaction satisfies
\eqref{th:in:hstest}. Thus local multiplicity, the uniform gap and the
relative determinant answer separate questions about the same
coefficient array.

\subsubsection{Consecutive determinants and the common inner factor}
\label{th:prediction}

There is a second way to extract information from the ordinary
normalization of Proposition~\ref{th:met:full}. Set
\[
 s=|f|^2+|g|^2\ \text{on }\T\text{ a.e.},\quad
 L=\exp\left(\int_\T\log s\,dm\right),\quad
 \E_N(f,g)=\frac{\det G_N(f,g)}{L^N},\quad \E_0=1 .
\]
The next formula uses consecutive sizes of the same pair.
The relative limit \eqref{th:in:limit} compares four pairs
at the same size. In the present formula $s$ alone would miss the effect
of a common inner factor, which leaves $s$ unchanged.

\begin{theorem}[Successive ratios on the full disk]\label{rh:rat}
Let $f,g\in\HH$ with $f(0)\ne0$, and let $\Theta$ be their greatest
common inner divisor, including the singular part. Then
\begin{equation}\label{rh:ratio}
 \frac{\E_N(f,g)}{\E_{N-1}(f,g)}
 \ \nearrow\ |\Theta(0)|^2,\qquad
 \lim_{N\to\infty}\E_N(f,g)^{1/N}=|\Theta(0)|^2 .
\end{equation}
The arrow allows equality. For $g=0$, take $\Theta$ to be the
inner factor of $f$.
\end{theorem}
\begin{proof}[First proof by constrained minimization]
By Proposition~\ref{th:met:full} the logarithm is integrable and
there is an outer $Q$ with $|Q|^2=s$ and $Q(0)=\sqrt L$.
Set $D_N=\det G_N(f,g)$ and $D_0=1$. The hypothesis at zero makes
every $D_N$ positive. For $f=\Theta f_1$, $g=\Theta g_1$,
triangular convolution gives
\[
 G_N(f,g)=T_N(\Theta)G_N(f_1,g_1)T_N(\Theta)^* .
\]
Thus $D_N$ acquires the factor $|\Theta(0)|^{2N}$ and $L$ is
unchanged. It suffices to prove the theorem with relatively prime
inner factors, which we now assume.

The last Schur complement gives
\begin{equation}\label{rh:vari}
 \frac{D_N}{D_{N-1}}=
 \min_{\deg p<N,\ p(0)=1}
 \bigl(\|P_N(pf)\|_2^2+\|P_N(pg)\|_2^2\bigr).
\end{equation}
Indeed it is the minimum of $x^*G_N x$ with last coordinate one.
Reversing and conjugating the $N$ coordinates converts $T_N(h)^*$
into $T_N(h)$ for each symbol $h$ and the constraint into $p(0)=1$.
Equivalently \eqref{rh:vari} is the minimum of
$\|u\|_2^2+\|v\|_2^2$ over $(u,v)\in(\HH)^2$ subject to
\[
 u(0)=f(0),\qquad ug-vf\equiv0\pmod{z^N}.
\]
Only the first $N$ coefficients enter these constraints, so a
minimizer can be truncated there. The class of $f$ in
$\C[z]/(z^N)$ is invertible. Hence $p=u/f$ in this ring has
constant coefficient one and gives $v=pg$ there. Conversely
the truncated outputs in \eqref{rh:vari} satisfy the constraints.
These nested conditions imply monotonicity of the minima.

Every polynomial $p$ with $p(0)=1$ gives the upper bound
$\|pQ\|_2^2$ for every minimum, by truncating the outputs.
The infimum of these bounds equals $L$. Evaluation at zero
gives the lower inequality, and polynomial multiples $p_jQ$
approximate the constant $Q(0)$ by cyclicity of an outer function
\cite{Duren1970}. Since $p_j(0)\to1$, rescaling preserves convergence.

Let the minima tend to $\ell\le L$. Minimizing pairs admit a
weakly convergent subsequence in $(\HH)^2$. Its limit $(u,v)$
satisfies $\|(u,v)\|^2\le\ell$, $u(0)=f(0)$ and $ug=vf$.
Indeed each coefficient of this identity uses finitely many
coordinates, and the corresponding constraint holds eventually.
The inner factor $I_f$ of $f$ divides the inner factor $I_u$
of $u$. For $g\ne0$, both products in $ug=vf$ belong to $H^1$
by Cauchy--Schwarz on every circle. Factorization gives the
divisibility, since zero orders and singular measures
add, the zero sets of $I_f,I_g$ are disjoint, and the measures
of their singular inner factors are mutually singular. For $g=0$
the reduced $f$ is outer.
The outer-factor identities at zero therefore give
\[
 \int_\T\log\frac{|u|}{|f|}\,dm
   =\log\frac{|I_f(0)|}{|I_u(0)|}\ge0 .
\]
As $|u|^2+|v|^2=s|u/f|^2$ a.e., the arithmetic--geometric mean
inequality yields $\ell\ge\|(u,v)\|^2\ge L$. Dividing the ratio
by $L$ and restoring $\Theta$ proves the first assertion. Taking
geometric means gives the second.
\end{proof}

\topic{An alternative proof by successive rotations}

We give a second proof of Theorem~\ref{rh:rat} that also computes
each finite determinant. Two earlier results give useful comparisons.
Alexis, Mnatsakanyan and Thiele
\cite[arXiv version, Theorems~7--9, (6.7), (6.11) and (6.13)]{AMT2024}
give the one-sided nonlinear Fourier recursion and its infinite
product. For the finite matrix, Ni, Sarkar, Ying and Lin
\cite[version~2, \S5.3, (48)--(54)]{NiSYL}
compute the successive pivots of an $LDL^*$ factorization by the
same rotations. We describe the reduction from the original Hardy
pair to these normalized data. We include the arguments for the
finite pivots and the infinite product so that the second proof
can be read independently of the first.

Use $Q$ from Proposition~\ref{th:met:full}, with $Q(0)=\sqrt L$.
Since $f(0)\ne0$, we have $\Theta(0)\ne0$. Fix the phase of
$\Theta$ by requiring $u_0(0)>0$, where
\[
             (f,g)=\Theta Q(u_0,v_0).
\]
Removing $\Theta$ leaves Hardy functions with no common nonconstant
inner divisor. Division by $Q$ gives $u_0,v_0\in\Hinf$ by the
Smirnov maximum principle, with $|u_0|^2+|v_0|^2=1$ a.e.\ on $\T$.
Since $Q$ is outer, these entries still have no common nonconstant
inner divisor. For $n\ge0$ put
\[
 c_n=u_n(0),\qquad \alpha_n=v_n(0)/c_n,\qquad
 \binom{u_{n+1}}{zv_{n+1}}=
 \frac{1}{\sqrt{1+|\alpha_n|^2}}
 \begin{pmatrix}1&\overline{\alpha_n}\\-\alpha_n&1\end{pmatrix}
 \binom{u_n}{v_n}.
\]
The lower entry vanishes at zero. Dividing by $z$ there gives
a bounded analytic function, and the unitary rotation preserves
the boundary sum of squares. Thus
\[
 0<c_n\le c_{n+1}=c_n\sqrt{1+|\alpha_n|^2}\le1 .
\]
This proves inductively that all the steps are defined.
The rotated pairs also remain coprime in the inner sense. A common
inner divisor of $u_{n+1},v_{n+1}$ would divide both entries
after multiplication of the second by $z$ and reversal of the
constant rotation, hence both $u_n,v_n$.

\begin{proposition}[Finite product and second proof of Theorem~\ref{rh:rat}]
\label{th:rat:layers}
For the data of Theorem~\ref{rh:rat} the preceding recursion satisfies
$c_N\nearrow1$ and, for $N\ge1$,
\[
 \boxed{\displaystyle
 \frac{\E_N}{\E_{N-1}}=|\Theta(0)|^2c_N^2,\qquad
 \E_N=|\Theta(0)|^{2N}
       \prod_{k\ge1}(1+|\alpha_k|^2)^{-\min(k,N)} .}
\]
\end{proposition}
\begin{proof}
Write $d_j(u,v)=\det G_j(u,v)$ and $d_0=1$.
A constant unitary mixing of the entries preserves $G_j$.
For $(u_{n+1},zv_{n+1})$ the constant output coefficient uses
only the constant input coefficient of the first component,
with multiplier $c_{n+1}$. In the Gram matrix the first pivot
is therefore $c_{n+1}^2$. The Schur complement subtracts from
the remaining coefficient functionals their projections onto
this one input coordinate. Deleting that coordinate leaves the
coefficients of degrees $1,\ldots,j-1$ of
\[
        u_{n+1}z p+zv_{n+1}q
\]
for arbitrary inputs $p,q$. They use only the first $j-1$
coefficients of each input, and division by $z$ gives precisely
the size $j-1$ problem. It follows that
\[
 d_j(u_n,v_n)=c_{n+1}^2d_{j-1}(u_{n+1},v_{n+1}).
\]
These are the pivots $|a_{0,n+1}|^2$ of \cite[(54)]{NiSYL}.
Multiplication by $\Theta Q$ on the outputs has triangular
matrix with constant diagonal $\Theta(0)Q(0)$. Iterating the
recursion and cancelling $|Q(0)|^{2N}=L^N$ gives
\[
                 \E_N=|\Theta(0)|^{2N}\prod_{j=1}^N c_j^2 .
\]
This proves the ratio formula.

To compute the limit, let $e=(1,0)$ and let $L_N$ consist of the
pairs $(p,q)\in\HH\oplus\HH$ with $v_0p-u_0q\in z^N\HH$.
Write $P_N'$ for the orthogonal projection onto $L_N$.
The first $N$ coefficient functionals of $v_0p-u_0q$ have
Gram matrix $G_N(u_0,v_0)$. Adjoin the functional $p(0)$.
Eliminating the first $N$ functionals leaves the squared norm
of the projection of $e$ onto their common kernel. Eliminating
$p(0)$ first restricts $p$ to $z\HH$, so the remaining Gram
matrix is $G_N(u_0,zv_0)$. Both evaluations of the enlarged
determinant thus give, for $N\ge1$,
\[
 d_N(u_0,v_0)\|P_N'e\|^2
   =d_N(u_0,zv_0)=c_0^2d_{N-1}(u_0,v_0).
\]
The last equality uses the same first pivot as above. All pivots
are positive, hence $\|P_N'e\|^2=c_0^2/c_N^2$.

The $L_N$ decrease to the space of pairs satisfying $v_0p=u_0q$.
By Proposition~\ref{th:row:closure} and inner coprimality,
$u_0\HH+v_0\HH$ is dense. The range argument of
\eqref{th:sp:syzygies} therefore identifies the intersection with
the range of the isometry $Vt=(u_0t,v_0t)$. The projections
$P_N'e$ converge in norm to $VV^*e$. Indeed for $M\ge N$ the
squared distance of the two projections is the difference of
their squared norms, and the limit belongs to every $L_N$ with
residual orthogonal to the intersection. Since $V^*e=c_0\,1$,
we obtain $c_N\to1$. Iteration of the recursion gives
\[
                  c_0=\prod_{k\ge0}(1+|\alpha_k|^2)^{-1/2}.
\]
This is the one-sided product of \cite[\S6]{AMT2024}. In their
notation $a(z)=\overline{u_0(1/\bar z)}$, $b=v_0$,
$(a_n^*,b_n)=(u_n,v_n)$ and $F_n=\alpha_n$. Indeed
$a(\infty)=c_0>0$, the boundary sum of squares is one and
$a^*=u_0$ and $b$ are coprime in the inner sense.

A second argument for $c_N\to1$ uses weak convergence.
Invert the rotations by putting
\[
 M_n(z)=\frac{1}{\sqrt{1+|\alpha_n|^2}}
   \begin{pmatrix}1&-\overline{\alpha_n}z\\ \alpha_n&z\end{pmatrix},
 \qquad
 W_N=M_0\cdots M_{N-1},\qquad
 \binom{p_N}{q_N}=W_N\binom10 .
\]
Then $(u_0,v_0)^t=W_N(u_N,v_N)^t$. Each $M_n$ is unitary
on $\T$ and has determinant $z$. Take determinants in
$[(p_N,q_N)^t\ (u_0,v_0)^t]=W_N
\left(\begin{smallmatrix}1&u_N\\0&v_N\end{smallmatrix}\right)$.
Also $u_0(0)=p_N(0)c_N$ since $W_N(0)$ has zero second
column for $N\ge1$. Thus
\[
 p_N v_0-q_N u_0=z^N v_N,\qquad p_N(0)=c_0/c_N .
\]
The pairs $(p_N,q_N)$ have norm one in $\HH\oplus\HH$.
Take a weakly convergent subsequence with limit $(p,q)$.
For every fixed degree the coefficient of $z^N v_N$ is eventually
zero. Boundedness of the two fixed multipliers gives
$p v_0=q u_0$. The range argument in the proof of
\eqref{th:sp:syzygies} applies to $(F,G)=(u_0,v_0)$.
Indeed the column is isometric by its unit boundary length,
and $\overline{u_0\HH+v_0\HH}=\HH$ by
Proposition~\ref{th:row:closure} and inner coprimality.
Thus $(p,q)=t(u_0,v_0)$ for some $t\in\HH$, including when
$v_0=0$. Writing
$c_\infty=\lim c_N$, we obtain
\[
 1\le 1/c_\infty=|t(0)|\le\|t\|_2
    =\|(p,q)\|_{\HH\oplus\HH}\le1 .
\]
Here $p(0)=c_0/c_\infty$ by weak convergence and the last
inequality is weak lower semicontinuity of the norm.
This proves $c_\infty=1$ without using the determinant limit.

Now $c_j^2=\prod_{k\ge j}(1+|\alpha_k|^2)^{-1}$. Multiplying
for $1\le j\le N$ counts each $k\ge1$ exactly $\min(k,N)$ times.
The logarithms are summable for fixed $N$ since $c_0>0$.
This proves the product formula. The ratios increase to
$|\Theta(0)|^2$ and their geometric means have the same limit,
proving both assertions of Theorem~\ref{rh:rat}.
\end{proof}

\begin{corollary}[Weighted summability of the rotation parameters]
\label{th:rat:weighted}
For the normalized pair $(u_0,v_0)$, write
$u_0(z)=\sum_{j\ge0}a'_jz^j$ and $v_0(z)=\sum_{j\ge0}b'_jz^j$.
Then
\[
 \sum_{j\ge1}j\bigl(|a'_j|^2+|b'_j|^2\bigr)<\infty
 \quad\Longleftrightarrow\quad
 \sum_{k\ge1} k\log(1+|\alpha_k|^2)<\infty .
\]
\end{corollary}
\begin{proof}
For this pair the outer factor and common inner factor are both
one. Taking negative logarithms of the finite product and using
monotone convergence shows that
\[
 \E_\infty(u_0,v_0)
 =\exp\left(-\sum_{k\ge1} k\log(1+|\alpha_k|^2)\right),
\]
with $\exp(-\infty)=0$. Proposition~\ref{th:met:full} equates
positivity of this limit with the condition on the Taylor coefficients.
\end{proof}

\begin{remark}[What a limit of one decides]\label{th:rat:density}
By the maximum modulus principle $|\Theta(0)|=1$ precisely when
$\Theta$ is constant. By Proposition~\ref{th:row:closure}, either
limit in \eqref{rh:ratio} equals one precisely when the range of
$\mathsf T_{f,g}$ is dense. Surjectivity requires the uniform lower
bound in Theorem~\ref{th:row:gap}. For $f=g=1-z$, the scalar
triangular matrix of $1-z$ has determinant one, so
$\det G_N=2^N$. Since $1-z$ is outer with value one at zero,
$L=2$. All ratios equal one although the operator misses $1$
by Example~\ref{th:overview:cost}.
\end{remark}

\begin{example}[Two limiting regimes]\label{th:rat:regimes}
Thus a trivial common inner factor gives ratio limit one even if
$\E_N\to0$. For instance an infinite Blaschke product paired with
$1$ has this behavior by Theorem~\ref{th:in:ratio}. Conversely
a nonconstant common singular factor can force exponential
determinant decay even without a common interior zero. For
$f=g=\exp(-(1+z)/(1-z))$, \eqref{rh:ratio} gives root limit
$e^{-2}$, whereas Theorem~\ref{th:sp:rates} gives
$\lambda_{j,N}^{1/(2N)}\to1$ at every fixed index. The difference
between a product over all $N$ eigenvalues and the rate of each
fixed branch persists in the absence of any interior zeros.
\end{example}

\begin{example}[Reading the tests together]\label{th:rat:comparison}
For clarity, write $R_*=\lim_N\lambda_{1,N}^{1/(2N)}$,
$D_*=\lim_N\E_N^{1/N}$ and $E_*=\lim_N\E_N$. Let
$u_\pm=(1\pm z)/2$, $S(z)=\exp(-(1+z)/(1-z))$ and
$b_a(z)=(z-a)/(1-\bar a z)$ for $0<|a|<1$. Let $B$ be an
infinite Blaschke product. The examples below use the original
undilated sections. All three limits and the gap are for the
same displayed pair. The condition $R_*=1$ means nonvanishing
at every smaller radius. Global nonvanishing is the condition
$\gamma(f,g)>0$ in the last column.
\begin{center}
\begin{tabular}{@{}lcccc@{}}
\toprule
Pair & $R_*$ & $D_*$ & $E_*$ & $\gamma(f,g)$\\
\midrule
$(1,0)$ & $1$ & $1$ & $1$ & $1$\\
$(u_-,u_+)$ & $1$ & $1$ & $1/2$ & $1/\sqrt2$\\
$(u_-,S u_+)$ & $1$ & $1$ & $0$ & $0$\\
$(1,B)$ & $1$ & $1$ & $0$ & $1$\\
$(S,S)$ & $1$ & $e^{-2}$ & $0$ & $0$\\
$(b_a,b_a)$ & $|a|$ & $|a|^2$ & $0$ & $0$\\
\bottomrule
\end{tabular}
\end{center}

The first two columns follow from Theorems~\ref{th:sp:rates}
and~\ref{rh:rat}. For $(u_-,u_+)$ direct multiplication gives
$G_N=\diag(1/2,1,\ldots,1)$. For $(u_-,S u_+)$ the boundary
squared norm is one, so $0\le G_N\le I$ and
$\E_N\le\lambda_{1,N}$. The radial argument above gives zero
gap and hence $E_*=0$. For $(1,B)$ the first component gives
gap at least one, while evaluation of a right inverse at a zero
of $B$ gives the reverse inequality. The ordinary limit vanishes by
Theorem~\ref{th:in:ratio}, although the relative quotient in
\eqref{th:in:limit} is identically one. For the last two rows
with equal inner entries $u$, triangularity gives
$\E_N=|u(0)|^{2N}$ and the common nonconstant inner factor
prevents surjectivity.

In particular the third and fourth rows agree on all three
limits and differ on surjectivity. The last two rows separate
the effects of a singular inner factor and of a common zero
on the least eigenvalue. This distinction will matter for the
spectral tests in Section~\ref{applications}.
\end{example}

\subsubsection{Two limits on the classical analogy}

Table~\ref{th:tab:comparison} distinguishes the laws for an equation
from those for its norm. Two obstructions explain this separation.
Even on $\mathcal U_r$ no single holomorphic function cuts out
the common-zero locus (Proposition~\ref{th:div:obstruction}).
On the full space $(\HH)^2$, pairs sharing an interior zero are dense,
so every continuous scalar vanishing on them vanishes identically
(Remark~\ref{th:row:topology}). Surjectivity makes sense in both
settings. The determinant lines over $\mathcal U_r$ give extra
structure for the dilated problem.

\subsubsection{The determinant and eigenvalue formulas side by side}

The determinant calculations use two different normalizations.
First take the dilated pair $x,y$ of \eqref{th:intro:five} and set
$s=|x|^2+|y|^2$ on $\T$. In the local coordinates given by
$h=x+cy$ nonzero on $\T$, Theorem~\ref{th:met:main} reads
\begin{equation}\label{th:intro:main}
 \lim_{N\to\infty}
 \frac{\det G_N(x,y)}{\exp(N\int_{\T}\log s\,dm)}
 = w_c(x,y)\left|\prod_{h(a)=0,\ a\in\D} y(a)\right|^2 ,
 \qquad w_c>0 .
\end{equation}
The factor $w_c$ stays positive and real analytic even if roots
coalesce. The root product is holomorphic in the original Hardy
data. Changing $c$ multiplies it by a holomorphic unit and changes
$w_c$ by the reciprocal squared modulus of that unit. The
localization and multiplication laws in \S\ref{th:met:laws} apply
to the sections themselves. Their squared norms need not multiply
under products of inputs.

For inner functions $u=B_u S_\mu$ and $v=B_v S_\nu$ on the full
disk, the ordinary normalized determinant can vanish even when
one entry is $1$. The relative normalization removes the separate
contributions. By Theorems~\ref{th:in:ratio} and~\ref{th:in:energy},
\begin{equation}\label{th:intro:relative}
 \begin{aligned}
 \lim_{N\to\infty}
 \frac{\det G_N(u,v)\det G_N(1,1)}
      {\det G_N(u,1)\det G_N(1,v)}
 &=\Delta(u,v)^2\\
 &=\left(\prod_{b\in Z(v)}|u(b)|\right)^2
 \exp\left(-2\int_\T D_u\,d\nu\right).
 \end{aligned}
\end{equation}
For finite Blaschke products the singular measure $\nu$ is zero,
and the remaining product is the square of the product of the
distances $|(a-b)/(1-\bar b a)|$ between the two root lists.
This is the pseudohyperbolic distance on the disk.

For general Hardy data let $s_0$ be the common order at the
origin. Set $(f_0,g_0)=(f/z^{s_0},g/z^{s_0})$ and $M=N-s_0$.
Let $B$ collect the common zeros of $(f_0,g_0)$ inside a fixed
circle free of common zeros and write $d=\deg B$. Form
$W$ and $W_B^\sharp$ for this reduced pair as in
\S\ref{th:sp:equivalents}. Theorem~\ref{th:sp:product} gives
\begin{equation}\label{th:intro:individual}
 \sqrt{\lambda_{s_0+j,N}(f,g)}=\sqrt{\lambda_{j,M}(f_0,g_0)}\sim
 \sigma_j^\uparrow\!\left((S^*|_{K_B})^M W_B^\sharp\right),
 \qquad 1\le j\le d .
\end{equation}
Both lists are increasing. The right side needs only a
$d$-dimensional space, even if the remaining factors generate
a nonclosed range. Multiplying the equivalents gives the leading
constant for a complete group of radii. For data holomorphic
past the unit circle with no common boundary zero,
Corollary~\ref{th:sp:bulk} gives the normalized product left after
these small eigenvalues have been removed.

\subsubsection{Relation to previous work}

We use the classical resultant theory of
\cite[Chapters~3 and~12]{GKZBook}. Analytic resultant operators
go back at least to Gohberg and Lerer \cite{GohbergLerer1978}.
Kon \cite[Theorem~2]{Kon1986Haifa} gives the infinite transpose of
our array and its kernel for symbols individually nonvanishing on
the circle. The bounded finite-section inverse formula appears in
Wahls, Boche and Pohl \cite{WahlsBochePohl2009}.
\S\ref{th:row:section} derives the maximal-domain criterion for
arbitrary holomorphic symbols by pointwise Leech factorization
and separates the bounded and unbounded product laws.

The scalar coordinates $D_c$ are root products and determinants
of compressed multiplication. For the two constructions compare
\cite{Binyamini,Bott}. Locally the
singularities reduce to those of monic polynomial resultants
(Remark~\ref{th:div:submersion}). For a related determinant section
Bertola \cite[p.~3, following (1.4)]{Bertola} discusses the
Malgrange divisor and equality of vanishing order with kernel
dimension under transversality. Here a choice of pivot exhibits a
direction attaining the exact order at every point. We describe
the global line, its obstruction to a scalar equation, and the
localization and tensor laws that follow from its local products.

There are two direct precedents for the determinant comparison.
For rational functions whose divisor supports are separated by a
circle, Gustafsson and Tkachev
\cite[Section~7.1, Corollary~4, Proposition~3 and (54)--(56)]{GustafssonTkachev2009}
identify a meromorphic resultant with a normalized scalar Toeplitz
limit for a quotient symbol and with a Fredholm determinant. Their
meromorphic resultant also gives \eqref{th:intro:relative} for finite
Blaschke products with disjoint divisors. The limit in
\eqref{th:intro:main} is a block Szeg\H{o}--Widom constant
\cite{Widom,CGL}. Pickrell \cite{P08,P11} and Basor and Pickrell
\cite{BP} give a determinant metric and shifted Toeplitz formulas
that already imply the factor contributed by a single zero
(Remark~\ref{th:met:prior}). Our comparison identifies the normalized
Gram limit with the squared norm of the holomorphic section in the
original Hardy variables. It computes the transition factors and
positive analytic weights through collisions, including points
where common zeros force the limit to vanish. The line can
already be detected on a two-parameter polynomial family by
Proposition~\ref{th:div:obstruction}. The comparison through
collisions and this obstruction are the specific geometric
points here.

The other contributions concern the relative finite-section limit
and its singular-measure formula for arbitrary inner pairs, and the
transfer from finite model spaces to individual small eigenvalues for
arbitrary $\HH$ pairs. The matrix-power estimates and the singular
values of finite sections of inner systems have a substantial
literature \cite{GKK1996,Ludlage2003}. The reflected inverse estimate
lets us retain the full residual factor $W$ in
\eqref{th:intro:individual} without assuming closed range. We have
not located the general formulas of Theorems~\ref{th:in:ratio},
\ref{th:in:energy} and~\ref{th:sp:product} in the sources discussed here.
This comparison is provisional.

Theorem~\ref{rh:rat} gives a complementary prediction formula.
Consecutive normalized determinants detect the presence of a
nonconstant common inner factor even when the ordinary limit is
zero. This conclusion can be deduced from the one-sided nonlinear
Fourier transform \cite{AMT2024} and the finite factorization
\cite{NiSYL}, as detailed in Proposition~\ref{th:rat:layers}.
The variational proof uses a nested family of constraints on the
Hardy coefficients. For a comparison of the two discriminants of a function
and its square see Proposition~\ref{th:twodiscriminants}.

For inner functions, Corollary~\ref{th:in:hs} describes the
Hilbert--Schmidt threshold. Here $P_uP_vP_u$ can be trace class on $K_u$
even if $P_uP_v$ is not trace class on $\HH$. For commuting
isometries, Corollary~\ref{th:in:yangquestion} tests both implications
in Yang's question \cite[Question~1]{Yang} for the ordinary trace of
the alternating sum on the full Hilbert space, and
Theorem~\ref{th:in:ordinarytrace} gives sufficient hypotheses
for the trace identity. In the quotient and pole calculations below
we apply the determinant identities of \S\S\ref{th:met:sec}--\ref{th:in:section}
to classical divisor and Hermite matrix formulas.

\subsection{Rational functions and quotients of Hardy functions}\label{th:fractions}
\running{2.9\quad Zeros and poles}

A meromorphic function may have poles inside $\D$, whereas
the symbols of the block Toeplitz operator in \S\ref{th:row:section}
are holomorphic. The distinction is between the function we
study and the functions we use as symbols. On a fixed smaller
disk, clearing the poles and dilating gives bounded analytic
representatives. On the full disk the pairing developed below
requires a single quotient of Hardy functions for each input,
together with a finiteness condition on their inner factors.
In both constructions only holomorphic functions enter the
block Toeplitz operator, even if the original functions have poles.

Each fraction supplies two holomorphic entries after its poles
have been cleared. The four possible pairs of entries distinguish
a common zero, a common pole and the two ways a zero can meet a
pole. A single ratio can lose that information.

We start with the meromorphic resultant of Gustafsson and Tkachev
on the sphere. On a smaller disk the same evaluation can depend
on the order of the two arguments. Park's commutator formula
measures that asymmetry when both signed counts vanish. On the
whole disk we use the relative Gram limit of \S\ref{th:in:section}
to obtain a symmetric pairing that includes singular inner factors.
We give its precise domain in terms of four mutual energies.

\subsubsection{From the sphere to a smaller disk}

We write $\RR(F,G)$ for the Gustafsson--Tkachev resultant
$\RR_{\widehat{\C}}(F,G)$ of Definition~\ref{ap:th:gt:res}.
Here $\ord_a F$ is the signed order, positive at a zero and
negative at a pole, taken in the coordinate $1/z$ at infinity.
The support of the divisor consists of the points of nonzero order.
The pair is admissible when the products $\ord_a F\,\ord_a G$
are all nonnegative or all nonpositive. This prevents a single
evaluation from containing both a zero and an infinite factor.
For the treatment of contacts, the four polynomial resultants
in a coordinate with infinity off both supports, and reciprocity,
see \S\ref{ap:th:gt}, properties~2, 5, 9 and~19, and
Definition~\ref{ap:th:frac:ratquot}. For the equal-degree formula
see also \cite[(29)]{GustafssonTkachev2009}. The choice of infinity matters
when passing to the classical polynomial resultant, which counts
only finite common roots. For the adjustment at infinity see
\cite[Corollary~8]{GustafssonTkachev2009}.

Fix $0<r<1$. Let $F,G$ be nonzero meromorphic functions on a
neighborhood of the closed disk $|w|\le r$ with neither zeros
nor poles on its boundary. We use the notation of
\S\ref{ap:th:eval}. In the original coordinate $w$ the monic
polynomials $Z_F,P_F$ list the actual interior zeros and poles
of $F$, with multiplicity, after cancellation. Thus
$Y_F=P_FF=U_F Z_F$ with $U_F$ a holomorphic unit near the
closed disk. Define $Z_G,P_G,Y_G,U_G$ in the same way.

\paragraph{Which functions enter the Hardy operators?}
The numerator and denominator in
$F(rz)=Y_F(rz)/P_F(rz)$ are holomorphic past $\T$, hence belong
to $\Hinf\subset\HH$. The same holds for $G$. Choose one entry
from each fraction. By Proposition~\ref{th:row:jets} the defect of
the resulting block Toeplitz operator equals the corresponding corank
in the four polynomial tests of \S\ref{ap:th:eval},
properties~\lawref{6}{2}--\lawref{6}{3}. Indeed dilation sends $a$ to $a/r$ without
changing the order, and the units introduce no zeros. Thus each
failed surjectivity test identifies a particular type of contact
and the defect gives its total common multiplicity. Reduction
is essential. For example, representing $1$ by $w/w$ would
give two spurious contacts at zero against $G(w)=w$.

For the multiple-pole test in \S\ref{th:poles} the inputs are
the two polynomials $P_F(rz)$ and $P_F'(rz)$, where the derivative
is taken before dilation. If $a$ is a pole of order $k_a$,
their orders at $z=a/r$ are $k_a$ and
$k_a-1$, respectively, by differentiation of the local factor
$(w-a)^{k_a}$ times a unit. Thus a common zero detects precisely
a multiple pole. If there are no poles the pair is $(1,0)$.
Example~\ref{th:frac:nonblaschke} shows how these local tests can
apply even when no global Hardy quotient exists.

\begin{example}[Simultaneous contacts]\label{th:frac:simultaneous}
The functions $F=z/(z-b)$ and $G=z(z-b)$, $0<|b|<r$, have both a common zero
and an opposite-sign contact. The block Toeplitz operators pairing $Y_G$ with
$Y_F$ and with $P_F$ both fail to be onto after dilation.
Replacing $G$ by $G_t(z)=(z-t)(z-b-ct)$ with fixed $c\ne0$
gives, for small $t\ne0$,
\[
 \frac{G_t(0)}{G_t(b)}
  =-\frac{b+ct}{c(b-t)}\longrightarrow-\frac{1}{c}.
\]
Thus even a limit of the single ratio depends on how the contacts
are approached.
\end{example}

For disjoint interior supports let $\Nm_r(F;G)$ denote the
disk evaluation of Definition~\ref{ap:th:frac:disk}. In the
example just given the varying ratio is precisely this evaluation
for sufficiently small $t\ne0$. Indeed take $|t|<|b|/2$
and $|ct|<\min(|b|/2,r-|b|)$. Then both moving roots lie
inside the disk, neither meets $0$ or $b$, and the two
orders of $F$ are $1,-1$. For holomorphic inputs the
coordinate change $w=rz$ identifies $\Nm_r(X;Y)$ with the norm
$\Nm(X(r\,\cdot);Y(r\,\cdot))$ of \S\ref{th:div:normsec}.
The normalized scalar of Definition~\ref{ap:th:mer:def} uses
a different unit factor, specified in \S\ref{ap:th:mer:normalized},
property~\lawref{4}{5}.

\begin{proposition}[Disk evaluation and Gram determinants]\label{th:frac:gram}
Assume the supports in the smaller disk are disjoint.
Write $F=A/B$ and $G=C/D$ with holomorphic representatives near
the closed disk, reduced there. For instance one can take
$A=Y_F$, $B=P_F$, $C=Y_G$, $D=P_G$. For $X\in\{A,B\}$ and
$Y\in\{C,D\}$ let $E_{XY}$ and $w_{XY}$ denote the normalized
limit and the weight in \eqref{th:met:weight} for the dilated
pair with pivot $X(r\,\cdot)$, that is, $c=0$. Then
\begin{equation}\label{th:frac:E}
 |\Nm_r(F;G)|^2
 =\frac{E_{AC}E_{BD}}{E_{AD}E_{BC}}\,
   \frac{w_{AD}w_{BC}}{w_{AC}w_{BD}} .
\end{equation}
In particular the right side is independent of the reduced
representatives.
\end{proposition}
\begin{proof}
Reduction and the boundary hypotheses ensure that none of
$A,B,C,D$ vanishes on the circle. Disjointness makes all
four cross evaluations nonzero. Apply the quotient rule of
\S\ref{ap:th:eval}, property~\lawref{6}{15}, and take squared moduli.
By Theorem~\ref{th:met:main}, each squared modulus
$|\Nm_r(X;Y)|^2$ equals $E_{XY}/w_{XY}$. Indeed the dilated
entries are holomorphic past $\T$, so one can realize them
as dilations of Hardy functions by choosing any dilation
radius sufficiently close to one. Substitution proves the
formula for every such representation.
\end{proof}

The weights in \eqref{th:frac:E} are essential. For the
canonical representatives of $F=z$, $G=2$, the quotient of
the four $E$'s alone is symmetric upon interchanging the
fractions, whereas the squared evaluations are $4$ and $1$
by \S\ref{ap:th:eval}, property~\lawref{6}{9}.

\begin{remark}[A Toeplitz formula for the failure of symmetry]\label{th:frac:symmetry}
Retain the disjoint-support hypothesis and suppose both signed
counts $\deg Z_F-\deg P_F$ and $\deg Z_G-\deg P_G$ are zero.
Here $T_F,T_G$ denote the two \emph{scalar} Toeplitz operators
with boundary symbols $F(r\,\cdot),G(r\,\cdot)$, respectively.
These boundary symbols need not be analytic inside the circle.
One has
\begin{equation}\label{th:frac:park}
 \fd(T_F T_G T_F^{-1}T_G^{-1})
   =\frac{\mathcal N_r(G;F)}{\mathcal N_r(F;G)} .
\end{equation}
Indeed, by the argument principle the counts are the two winding
numbers. The symbols are smooth, nonvanishing and extend meromorphically
past the closed disk after dilation. Park's theorem
\cite[pp.~1--2 and Corollary~13]{ParkTame} gives
invertibility and the determinant of this multiplicative commutator
as the product of inverse tame symbols. In his convention the symbol
at a point of the first support is $G(a)^{\ord_a F}$ and on the
second it is $F(a)^{-\ord_a G}$. This proves the claimed order of
the ratio. For analytic symbols the Carey--Pincus formula in
\S\ref{th:div:swap} multiplies Park's local symbols themselves
\cite[preprint, (1.2)]{KaadNest}. The commutator determinant
in \eqref{th:frac:park} multiplies their inverses.
For $F=(z-a)/(z-b)$, $|a|,|b|<r$, $a\ne b$, and $G=e^z$,
one has $\Nm_r(F;G)=e^{a-b}$ and $\Nm_r(G;F)=1$ since $G$ has
empty divisor. Thus the determinant is $e^{b-a}$. Even vanishing
winding numbers do not force symmetry.

In this setting the commutator in \eqref{th:frac:park} actually differs
from the identity by a finite-rank operator. Here is a direct proof
of this assertion and of the determinant formula. Use the dilated
coordinate and write $F(rz)=p_A(z)f(z)/p_B(z)$, where $A,B$ list
the zeros and poles with multiplicities, $p_A(z)=\prod_{a\in A}(z-a)$,
and $f$ is a holomorphic unit near the closed disk. Use $C,D,g$
for $G$ in the same way. Write $S$ for the shift and $L_a=I-aS^*$.
Since $|A|=|B|$, the boundary powers of $z$ cancel and
\[
 T_F=\Big(\prod_{a\in A}L_a\Big)
       \Big(\prod_{b\in B}L_b\Big)^{-1}M_f .
\]
Indeed $z-a=z\overline{(1-\bar a z)}$ on $\T$, and compression of
a coanalytic symbol times an analytic symbol gives the product
in that order. All factors are invertible, since $|a|<1$ and
$f$ is a unit.

For a finite-rank perturbation $I+K$ we compute $\fd(I+K)$ on
any finite-dimensional space containing $\operatorname{ran} K$.
Enlarging that space adds an identity block in triangular form,
so comparison in the sum of any two such spaces proves independence.
Indeed $K$ takes both the smaller space and its chosen complement
in the larger one into the smaller space. The diagonal blocks of
$I+K$ are therefore its restriction and the identity, even when
the restriction is singular.

For an invertible multiplier $M_g$ we have
$(L_aM_g-M_gL_a)h=-a h(0)S^*g$ and $(M_g L_a h)(a)=g(a)h(0)$.
Thus $L_aM_gL_a^{-1}M_g^{-1}$ sends $h$ to
$h-a h(a) S^*g/g(a)$, with determinant
$1-a(S^*g)(a)/g(a)=g(0)/g(a)$, also for $a=0$.
For commutators differing from $I$ by finite rank, their determinant
is multiplicative in each argument. Indeed, putting
$[X,Y]=XYX^{-1}Y^{-1}$ gives
$[XY,Z]=X[Y,Z]X^{-1}[X,Z]$ and $[Y,X]=[X,Y]^{-1}$.
The finite-rank determinant is invariant under conjugacy and
multiplicative by restriction to a finite-dimensional subspace
containing the ranges of the perturbations. Consequently all
commutators needed in the two products have this finite-rank
property. Factors of the same type commute. The two balanced
counts cancel the factors at zero, leaving
\[
  \frac{\prod_{c\in C} f(c)}{\prod_{d\in D} f(d)}
  \frac{\prod_{b\in B} g(b)}{\prod_{a\in A} g(a)} .
\]
This is the ratio in \eqref{th:frac:park}, since the contribution
from the monic factors cancels by disjointness and the interchange
sign $(-1)^{(|A|-|B|)(|C|-|D|)}=1$.
\end{remark}

\subsubsection{A symmetric pairing on the full disk}

The complex evaluations need not have a finite limit as $r\uparrow1$.
For an infinite Blaschke product $F$ and $G=2$ they grow as two to
the number of enclosed zeros. A different construction is possible
if one wants a symmetric positive quantity and can discard the outer
factors. It uses the relative Gram limit of \S\ref{th:in:section}.

On the entire disk let $F,G$ be nonzero quotients, each of the
form $f_1/f_2$ with $f_i\in\HH$, $f_2\not\equiv0$.
Although $\HH$ is not a ring, these quotients together with zero
form the field of meromorphic functions of bounded type, that is,
quotients of bounded analytic functions. Indeed take an outer $Q$ with
$|Q|^2=1+|f_1|^2+|f_2|^2$ on the circle. Its logarithmic modulus is
integrable since $\log(1+t)\le t$ for $t\ge0$. The outer formula and
the Smirnov maximum principle used in \S\ref{th:met:sec} give
$f_i/Q\in\Hinf$ with norm at most one. The converse follows from
$\Hinf\subset\HH$. Field operations can now be performed on bounded
representatives.

The remaining condition for the pairing will be positivity
of four inner pairings. Corollary~\ref{th:frac:energy}
expresses this condition as finiteness of an integral.

Choose bounded representatives of $F$. Factor their inner parts
as in \S\ref{th:in:section}. Subtract the denominator's zero
multiplicities and singular measure from those of the numerator.
The positive and negative parts of the resulting signed orders
and signed measure specify two inner functions $I_F^+,I_F^-$
up to phase. Explicitly, the former has the zeros of $F$ and the
positive part of the measure, the latter its poles and the negative
part, taken with positive mass. These data are intrinsic. If
$A/B=A'/B'$, uniqueness of inner factorization in $AB'=A'B$
gives equality of the differences. The product of two outer
factors is outer by the integral formula. Use the same construction
for $G$.

\begin{proposition}[Relative Gram quotient for fractions]\label{th:frac:relative}
Write $\delta_{ij}=\Delta(I_F^i,I_G^j)$ and
$D_{ij,N}=\det G_N(I_F^i,I_G^j)$ for $i,j\in\{+,-\}$.
After extraction of the reduced inner parts, each of the four
Gram matrices is independent of the chosen Hardy or bounded
representatives of $F,G$ at every size $N\ge1$. If all four
$\delta_{ij}$ are positive, the finite quotient below is therefore
well defined and intrinsic for every $N$, and
\begin{equation}\label{th:frac:rel}
 \mathcal P(F,G):=
 \frac{\delta_{++}^2\delta_{--}^2}{\delta_{+-}^2\delta_{-+}^2}
 =\lim_{N\to\infty}
 \frac{D_{++,N}D_{--,N}}{D_{+-,N}D_{-+,N}}.
\end{equation}
This limit is symmetric and multiplicative in either entry on
its domain. For quotients of finite Blaschke products with disjoint
divisor supports it equals $\mathcal R(F,G)$ on the sphere.
\end{proposition}
\begin{proof}
Dividing a Hardy numerator and denominator by the same outer function
as above preserves their inner parts up to phase. Indeed multiplying
the resulting bounded functions by that outer function restores
the originals without introducing an inner factor. For any two
bounded presentations, cross multiplication and uniqueness of
factorization give the same signed orders and signed measure.
Taking their positive and negative parts therefore gives the same
four reduced inner functions up to independent unimodular constants.
For inner $u,v$ and $|\alpha|=|\beta|=1$, \eqref{th:row:gram} gives
\[
 G_N(\alpha u,\beta v)=G_N(u,v),
\]
since every coefficient block is multiplied on the right by
the same unitary $\diag(\alpha,\beta)$. This proves the claimed
independence before passage to the limit. The reduction here is
part of the construction. The argument does not cancel a common
inner multiplier directly from the finite determinants.

Put $D_N(u,v)=\det G_N(u,v)$ and
\[
 Q_N(u,v)=\frac{D_N(u,v)D_N(1,1)}{D_N(u,1)D_N(1,v)},\qquad
 Q_{ij,N}=Q_N(I_F^i,I_G^j).
\]
Since $\delta_{ij}>0$, the corresponding inner pair cannot have
a common zero at the origin by \eqref{th:in:singular}. At least
one of its two triangular Taylor matrices has a nonzero diagonal,
so $D_{ij,N}>0$ for every $N\ge1$. Canceling the one-input factors
gives the exact finite identity
\[
 \frac{D_{++,N}D_{--,N}}{D_{+-,N}D_{-+,N}}
   =\frac{Q_{++,N}Q_{--,N}}{Q_{+-,N}Q_{-+,N}}.
\]
Theorem~\ref{th:in:ratio} gives $Q_{ij,N}\to\delta_{ij}^2$.
This proves \eqref{th:frac:rel} since the limiting denominator
is positive. Setting both negative inner parts equal to $1$
recovers \eqref{th:in:limit} on its positive domain.

Symmetry follows from Proposition~\ref{th:in:pairing}. For a product
$F_1F_2$, multiply the two positive inner factors and the two
negative inner factors separately. Reduction removes the same inner
factor from both. Its pairings with either sign of $G$ cancel by
multiplicativity of $\Delta$. They are nonzero because the original
pairings are positive. This also proves admissibility of the product.
For quotients of finite Blaschke products apply the reflection
formula following \eqref{th:in:finite} to the four pairs. Reflection
interchanges zeros and poles of the individual Blaschke factors and
pairs the origin with infinity, so disjointness of the reduced
supports in the disk gives disjointness on the sphere as well.
Multiplicativity there gives $\RR(F,G)$.
\end{proof}

When the singular measures vanish, writing $\alpha_a=\ord_a F$ and
$\beta_b=\ord_b G$, Proposition~\ref{th:in:blaschke} gives
\[
 \mathcal P(F,G)=\prod_{a,b}
 \left|\frac{a-b}{1-\bar b a}\right|^{2\alpha_a\beta_b}.
\]
Here the four positivity conditions say exactly that the logarithms
are absolutely summable with these multiplicities. Disjoint supports
alone do not suffice. For example the two Blaschke lists
$a_j=1-2^{-j}$ and $b_j=1-\tfrac34\,2^{-j}$, $j\ge1$, are disjoint,
but the factors $|a_j-b_j|/|1-b_ja_j|$ equal
$1/(7-3\cdot2^{-j})$. The lists cannot meet since $3/4$ is
not an integral power of two. Already the diagonal terms of
the negative logarithmic sum tend to $\log7>0$. Thus $\Delta$ vanishes for these two Blaschke
products and their relative quotient $\mathcal P$ is undefined.

\subsubsection{The four energies as a single signed integral}

We can express both the value and the domain of
\eqref{th:frac:rel} without choosing inner representatives.
Write $\alpha_a=\ord_a F$ and let $\sigma_F$ be the difference
of the singular measures of numerator and denominator, in the
normalization of \S\ref{th:in:section}. On the closed disk put
\[
 \nu_F=\sum_{a\in\D}(1-|a|)\alpha_a\delta_a+\sigma_F ,
\]
where $\delta_a$ is unit point mass at $a$. The Blaschke condition
and finiteness of both singular measures give finite total variation.
Define $\nu_G$ in the same way. Combining interior mass weighted
by $1-|a|$ with a boundary measure is standard in potential theory.
Compare the complete measure in
\cite[preprint, \S1.2, (4)--(5)]{Chy}, with the boundary
normalization fixed here by the definition of $S_\mu$.

Use the symmetric kernel $L$ on the closed disk given, off the
diagonal, by
\[
 \begin{aligned}
 L(z,w)&=\frac{\log\left|(1-\bar w z)/(z-w)\right|}
                    {(1-|z|)(1-|w|)} &&(z,w\in\D),\\
 L(z,\xi)&=\frac{1+|z|}{|z-\xi|^2} &&(z\in\D,\ \xi\in\T),\\
 L(\xi,\eta)&=\frac{2}{|\xi-\eta|^2} &&(\xi,\eta\in\T).
 \end{aligned}
\]
Set $L=+\infty$ on the diagonal. To obtain the boundary values,
put $\rho=|(z-w)/(1-\bar w z)|$. Then
\[
 1-\rho^2=\frac{(1-|z|^2)(1-|w|^2)}{|1-\bar w z|^2},
 \qquad
 \lim_{\rho\uparrow1}\frac{-\log\rho}{1-\rho^2}=\frac12 .
\]
This also explains the factor two in the boundary term. For its
relation to the angular derivative of a singular inner function see
\cite[preprint, display before Lemma~4.2]{IN}.

\begin{corollary}[Signed energy of two quotients]\label{th:frac:energy}
The four positivity conditions in Proposition~\ref{th:frac:relative}
are equivalent to
\[
 \iint L(z,w)\,d|\nu_F|(z)\,d|\nu_G|(w)<\infty .
\]
On this domain,
\begin{equation}\label{th:frac:log}
 -\tfrac12\log\mathcal P(F,G)=\iint L(z,w)\,d\nu_F(z)\,d\nu_G(w).
\end{equation}
\end{corollary}

\begin{proof}
Let $\nu_F^+,\nu_F^-$ be the positive and negative parts of $\nu_F$,
both positive measures. The interior and boundary are disjoint,
so $\nu_F^i$ is exactly the measure attached to $I_F^i$ for either
sign $i$. Likewise use $\nu_G^j$ for $I_G^j$. We claim that
\[
 \iint L\,d\nu_F^i\,d\nu_G^j=-\log\Delta(I_F^i,I_G^j)
\]
with $-\log0=+\infty$. Indeed the two interior weights cancel
the denominator in $L$, leaving the negative logarithm of each
Blaschke factor's modulus. In a mixed term the weight $1-|z|$
leaves the Poisson kernel $(1-|z|^2)/|\xi-z|^2$. The
boundary--boundary term is the singular-measure integral in
Theorem~\ref{th:in:energy}. These are exactly the terms obtained
by expanding \eqref{th:in:singular} using Lemma~\ref{th:in:radial}
and the formula for $S_\mu$. Tonelli's theorem applies to each
nonnegative term. Adding the four integrals gives the integral
against the two total variations. It is finite exactly when all
four pairings are positive. On that domain subtraction is legitimate,
and taking logarithms in \eqref{th:frac:rel} proves \eqref{th:frac:log}.
\end{proof}

For rational functions Gustafsson and Tkachev
\cite[(35) and Proposition~3, (56)]{GustafssonTkachev2009} relate
the modulus of their resultant to a mutual energy and, when the
two divisors are separated by the circle as in their formula, give
a normalized scalar Toeplitz determinant. For quotients of finite
Blaschke products with disjoint divisors the reflection identity
above recovers their resultant. The extension to infinite Blaschke
products and singular inner factors in
\eqref{th:frac:rel}--\eqref{th:frac:log} follows from the relative
limit in Theorem~\ref{th:in:ratio} and the interaction formula in
Theorem~\ref{th:in:energy} applied to the four pairs of positive
and negative parts. Only inner data survive.
For example $F=z$ and $G=2$ give $\mathcal P(F,G)=1$ even
though $\mathcal N_r(F;G)=2$.

\begin{example}[Local pole tests without a global Hardy quotient]\label{th:frac:nonblaschke}
On $\D$ set
\[
 A(z)=\sin\!\left(\frac{\pi}{1-z}\right),
 \qquad F(z)=\frac{1}{A(z)^2},\qquad a_n=1-\frac1n
 \quad(n\ge1).
\]
Every circle $|z|=r<1$ avoiding the $a_n$ admits the local
construction for $F$. On the whole disk $F$ cannot be written
as a quotient of two Hardy functions. Moreover, the block Toeplitz
operator with analytic symbol $(A,A)$ fails to have dense domain
in $\HH\oplus\HH$.
\end{example}

\begin{proof}
The equation $A(z)=0$ requires $1/(1-z)$ to be a nonzero
integer. Negative integers give $z>1$, so the zeros in $\D$
are precisely the $a_n$. They are simple since
$A'(a_n)=\pi n^2\cos(n\pi)=\pi n^2(-1)^n\ne0$.
Thus $\ord_{a_n}F=-2$.
For any avoiding radius $0<r<1$, let $N$ be the least
positive integer with $r<N/(N+1)$. It exists since
$N/(N+1)\to1$. Minimality and avoidance give $a_N<r<a_{N+1}$
(also for $N=1$ since $a_1=0$). The local pole polynomial is
\[
 P_F(w)=\prod_{n=1}^N(w-a_n)^2 .
\]
In particular $P_FF$ extends holomorphically past the closed
disk of radius $r$. The pair $P_F(rz),P_F'(rz)$ has precisely
the $N$ common zeros $a_n/r$, each of common multiplicity one.
Thus the local block Toeplitz operator has defect $N$ by Proposition~\ref{th:row:jets}.

On the other hand $\sum_{n\ge1}(1-|a_n|)=\sum_{n\ge1}1/n$
diverges, violating the Blaschke condition for zeros of a
nonzero Hardy function \cite{Duren1970}. Here is a direct proof
for this sequence. If $q\in\HH$ were nonzero and vanished at
all $a_n$, put $h=q/z^{\ord_0 q}$. Then $h\in\HH$, $h(0)\ne0$,
and $h$ vanishes at $a_2,a_3,\ldots$. For $N\ge2$ set
\[
 B_N(z)=\prod_{n=2}^N\frac{z-a_n}{1-a_n z}.
\]
The quotient $h/B_N$ is holomorphic by cancellation and belongs
to $\HH$ since $1/B_N$ is bounded near $\T$. Its norm equals
$\|h\|_2$ because $|B_N|=1$ on $\T$. Evaluation at zero yields
\[
 0<|h(0)|\le |B_N(0)|\,\|h/B_N\|_2
   =\|h\|_2\prod_{n=2}^N\frac{n-1}{n}=\frac{\|h\|_2}{N},
\]
a contradiction. A denominator in any global Hardy representation
of $F$ would have to vanish at every pole, which is impossible.

Finally, if $u,v\in\HH$ and $A(u+v)\in\HH$, the product vanishes
at every $a_n$ and therefore vanishes identically. Since $A$ is
not identically zero, $u+v=0$. Conversely every pair $(u,-u)$
is admissible. Hence the maximal domain is
$\{(u,-u):u\in\HH\}$, a proper closed subspace, being the kernel
of the continuous surjection $(u,v)\mapsto u+v$ onto $\HH$.
\end{proof}

\subsection{Residues and the discriminant of the poles}\label{th:poles}
\running{2.10\quad Residues and pole multiplicities}

\subsubsection{Which residue detects a multiple pole?}

Let $F$ be meromorphic near a pole $a$ of order $k$. Its ordinary
residue $\operatorname{res}_a F$ is the coefficient of $(z-a)^{-1}$
in its Laurent expansion. A simple pole has nonzero residue, but the
converse fails. Both $1/z$ and $1/z^2+1/z$ have residue one at zero.
Writing $F=(z-a)^{-k}u$ with $u(a)\ne0$ gives instead
\begin{equation}\label{th:pole:point}
 -\operatorname{res}_a\frac{F'}{F}=k,\qquad
 (1/F)'(a)=
 \begin{cases}
  1/\operatorname{res}_a F,&k=1,\\
  0,&k>1.
 \end{cases}
\end{equation}
Here $1/F$ denotes the holomorphic extension across the pole,
with value zero at $a$. Indeed $F'/F=-k/(z-a)+u'/u$, and the second formula follows by
differentiating $(z-a)^k/u$. Thus a logarithmic residue gives the
exact order. The derivative of the reciprocal gives a local test
for simplicity.

Fix $0<r<1$ and let $F$ be nonzero and meromorphic near the
closed disk of radius $r$, with no zero or pole on the circle.
Use the reduced lists of \S\ref{th:fractions} in the original
coordinate, and write $A=Z_F$,
$P=P_F$, $m=\deg A$, $d=\deg P$. The \emph{pole discriminant} on
this disk is $\Disc(P)$. It vanishes precisely when at least one
pole is multiple, equivalently when $\mathsf T^{(r)}_{P,P'}$
fails to be onto by \eqref{th:dilated:test}. We recover this
discriminant from logarithmic residues. If only values of $F$
on the contour are available, Proposition~\ref{th:pole:raw}
recovers $P$ from ordinary moments. Neither method requires
ordering the poles.

The algebraic and contour tests below are classical. Our purpose
is to show what the Hardy theory adds. The nullity of the residue
matrix counts the defect of the square completion of
Proposition~\ref{th:row:index}. The residue determinant
gives the normalized Gram limit after taking the squared modulus
and multiplying by a positive analytic weight. We identify the
kernel vectors explicitly and show how the same defect determines
the order of vanishing when the pole polynomial varies.

\subsubsection{Logarithmic residues, the index and the metric}

Let $a_1,\ldots,a_s$ be the distinct poles inside the circle,
with orders $k_1,\ldots,k_s$. Suppose $d=\sum_\ell k_\ell\ge1$.
Define the \emph{excess pole order} $\kappa=d-s$. This is the
number of copies left when one copy of each pole is removed.
For $j\ge0$ put
\[
 t_j=-\sum_{\ell=1}^s\operatorname{res}_{a_\ell}
           \left(z^j\frac{F'}F\right)
     =\sum_{\ell=1}^s k_\ell a_\ell^j,\qquad
 H_{\rm pole}=[t_{i+j}]_{0\le i,j<d}.
\]
Computing these moments by integration requires contours enclosing
only the poles of $F$. Its zeros also contribute to the integral
of $F'/F$ around the entire disk. The matrix is the classical
Hermite matrix of Newton sums of $P$
\cite[Proposition~1, $k=0$]{RoyHermite}. For the relation to the
logarithmic derivative $P'/P$ see
\cite[preprint, \S4.1, (4.2)--(4.4)]{HoltzTyaglov}.

\paragraph{Two square operators for the same pair.}
Take $x(z)=P(rz)$ and $y(z)=P'(rz)$, differentiating
\emph{before} dilation. Let $B_0$ be the Blaschke product of their
common zeros with minimum multiplicities. Use $Q$ from
\eqref{th:row:Q}, so $|Q|^2=|x|^2+|y|^2$ on $\T$ and $Q(0)>0$.
Put $f=x/Q$ and $g=y/Q$. Since $x$ has no boundary zero, both
$Q$ and $1/Q$ are holomorphic past $\T$. We need the two symbols
\[
 \Phi=\begin{pmatrix}x&y\\
          -\overline{g/B_0}&\overline{f/B_0}\end{pmatrix},
 \qquad
 K_{\rm u}=K(f,g)=
   \begin{pmatrix}\bar g&-\bar f\\f&g\end{pmatrix}.
\]
The first gives the completion $\mathcal S_r=T(\Phi)$ of
Proposition~\ref{th:row:index}. The second gives the unitary
loop of \S\ref{th:met:sec}. On $\T$ one has
$\det\Phi=B_0Q$ and $\det K_{\rm u}=1$.
Thus the first winding number counts the common zeros, whereas
the second is zero. We use the first operator to measure the
defect and the second to evaluate the squared norm of the
resultant section.

\begin{proposition}[A residue form of the Hardy discriminant]
In the notation above,\label{th:pole:disc}
\begin{align}
 \det H_{\rm pole}
  &=\Disc(P)=(-1)^{d(d-1)/2}\Res(P,P'),\label{th:pole:H}\\
 \dim\ker H_{\rm pole}
  &=\kappa=\sum_{\ell=1}^s(k_\ell-1)=-\ind\mathcal S_r,\label{th:pole:idx}\\
 \E_r(P,P')&=E_{\rm W}(K_{\rm u})=w_0(P)\,|\det H_{\rm pole}|^2 .
 \label{th:pole:metric}
\end{align}
The weight $w_0(P)$ is strictly positive and real analytic in the
coefficients of the monic polynomial $P$ of fixed degree $d$ with
all roots in $|z|<r$, including at repeated roots.
\end{proposition}

\begin{proof}
With $V_{i\ell}=a_\ell^i$ for $0\le i<d$,
$H_{\rm pole}=V\diag(k_1,\ldots,k_s)V^t$. The first $s$ rows form
an invertible Vandermonde matrix. Hence $V$ is injective, $V^t$
is onto and the product has rank $s$. For $s=d$ the determinant
is the squared Vandermonde. For $s<d$ both the determinant and
the discriminant vanish. This proves \eqref{th:pole:H} by \S\ref{ap:th:cl:case}, property~\lawref{1}{13}.

Since $\ord_{a_\ell} P'=k_\ell-1$, the degree of $B_0$ is
$\kappa$. The block Toeplitz index formula
\cite[pp.~172--173]{TradlerWilsonZeinalian2016} gives
$-\ind\mathcal S_r=\operatorname{wind}(B_0Q)=\kappa$,
as $Q$ is a unit. This proves \eqref{th:pole:idx}. More precisely,
Proposition~\ref{th:row:index} gives injectivity and range
$B_0\HH\oplus\HH$ for $\mathcal S_r$.

By Lemma~\ref{th:met:hankel} and \eqref{th:met:AA},
\[
 E_{\rm W}(K_{\rm u})=\fd\bigl(T(K_{\rm u})T(K_{\rm u})^*\bigr)
   =\fd(M_fM_f^*+M_gM_g^*)=\E_r(P,P').
\]
Set $b_\ell=a_\ell/r$ and let $B_x$ contain \emph{all} the zeros
of $x$, of orders $k_\ell$. At pivot $x$ the local norm is
\[
 \Nm(x;y)=\prod_\ell y(b_\ell)^{k_\ell}
         =\prod_\ell P'(a_\ell)^{k_\ell}=\Res(P,P').
\]
In particular no power of $r$ occurs here.
Theorem~\ref{th:met:main} now gives \eqref{th:pole:metric}, with
\[
 w_0(P)=
 \frac{\E(f/B_x,g)}{\prod_\ell|Q(b_\ell)|^{2k_\ell}} .
\]
Choose the phase of $B_x$ so that
$x/B_x=r^d\prod_\ell(1-\bar b_\ell z)^{k_\ell}$.
This is a unit whose coefficients depend real analytically on
those of $P$ by reflection. Thus $f/B_x$ is a unit as well,
and the numerator is positive. The denominator is
$|\Nm(x;Q)|^2$, nonzero and real analytic by
Lemma~\ref{th:div:norm} and the dependence of $Q$ proved in
Lemma~\ref{th:met:hankel}. This also proves directly why the
weight remains regular through collisions, where taking the ratio
of $\E_r(P,P')$ and $|\Disc(P)|^2$ would give $0/0$.
\end{proof}

For a normalization check take $P(w)=w$. Multiplication by $rz$
has truncated matrix $r$ times the truncated shift. Hence
$G_N(rz,1)=\diag(1,1+r^2,\ldots,1+r^2)$ and
$\E_r(P,P')=1/(1+r^2)$ for the constant boundary sum $1+r^2$.
Since $\Disc(P)=1$, this is $w_0(P)$.

The identity \eqref{th:pole:metric} applies the metric of
\S\ref{th:met:sec} to a classical determinant.
Remark~\ref{th:met:prior} explains how the shifted Toeplitz
determinants of Pickrell and Basor--Pickrell already yield
the factor for insertion of one Blaschke zero.
The choice of completion matters. The operator $\mathcal S_r$
uses division by $B_0$, which changes at a collision. A
norm-continuous Fredholm family cannot have a jumping index.
For $T(K_{\rm u})$ the entries of the loop vary uniformly
on $\T$ because the normalizing weight stays bounded away
from zero locally in parameter space. Compression has norm
at most the supremum norm of the matrix symbol. Thus this
family varies continuously and has index zero throughout.
Its kernel can change dimension, as we show
in Proposition~\ref{th:pole:kernel}.

\begin{remark}[Comparison with triangular Toeplitz operators]\label{th:pole:triangular}
There is a useful precedent for the count in
\eqref{th:pole:idx}. Kon's mixed Toeplitz matrix
\cite[p.~222, Theorem~2]{Kon1986Haifa} is the transpose of the
block Toeplitz operator. Its kernel dimension is the degree of the common
factor. Here $x$ and $y$ are polynomials nonvanishing on $\T$,
by Gauss--Lucas for $y$ when $d>1$, and $y=1$ when $d=1$.
Thus Kon's hypotheses hold, and conjugation identifies this
kernel with the kernel of $\mathsf T_{x,y}^*$ by the coefficient
calculation preceding Remark~\ref{th:row:kon}. This argument
counts complex dimensions, since an antilinear bijection carries
a complex basis to a complex basis.

One can also recognize $H_{\rm pole}$ itself in two earlier
triangular constructions. In the jump of Bertola
\cite[Remark~3.2, pp.~8--9]{Bertola}, take the contour $\T$,
size parameter $d$, and
\[
 \mu(z)=\frac{y(z)}{x(z)},\qquad
 M(z)=\begin{pmatrix}z^d&z^d\mu(z)\\0&z^{-d}\end{pmatrix}.
\]
Writing $\mu_n$ for the $n$th Fourier coefficient, the residue
theorem gives, for $j\ge0$,
\[
 \mu_{-1-j}=\frac{1}{2\pi i}\int_\T z^j\mu(z)\,dz
    =\frac1r\sum_\ell k_\ell b_\ell^j=r^{-1-j}t_j.
\]
Thus Bertola's moment matrix, with each integral divided by $2\pi i$,
is $r^{-1}D H_{\rm pole}D$ for
$D=\diag(1,r^{-1},\dots,r^{1-d})$. Its determinant is
$r^{-d^2}\Disc(P)$.

To see the entire defect, put $S=M_z$. In
\[
 T(M)=\begin{pmatrix}S^d&T(z^d\mu)\\0&(S^*)^d\end{pmatrix}
\]
a kernel vector has second coordinate $v$ of degree $<d$.
The first coordinate exists and is unique exactly when the first
$d$ Taylor coefficients of $T(z^d\mu)v$ vanish. The finite
matrix for this condition is
$C=[(z^d\mu)_{i-j}]_{0\le i,j<d}$. If $J$ reverses the order
of the rows, then
\[
 (JC)_{ij}=\mu_{-1-i-j},\qquad JC=r^{-1}D H_{\rm pole}D,
 \qquad \dim\ker T(M)=d-\rank C=\kappa .
\]
In particular $\det(JC)=r^{-d^2}\Disc(P)$, whereas $\det C$
has the additional sign $(-1)^{d(d-1)/2}$ of the reversal.
Conjugating $M$ by the constant coordinate interchange gives a
lower triangular symbol with diagonal powers $-d,d$. The entries
are analytic on an annulus about $\T$, so their Fourier series
converge absolutely. In the notation of Adukov, Mishuris and
Rogosin \cite[(2.2), (3.13), Theorem~3.5]{AMR}, the scalar symbol
is $z^d\mu$ and the middle index is zero. Their finite Toeplitz
matrix is $C$. Hence the two exponents in the right
Wiener--Hopf factorization, called the right partial indices, are
\[
  (-d+\rank C,d-\rank C)=(-\kappa,\kappa).
\]
Their sum is zero, consistently with $\det M=1$.

Here one can also construct the factors explicitly. Write
$\mu=N/R$ in lowest terms, where $R(z)=\prod_\ell(z-b_\ell)$
runs over the distinct poles. Indeed the residue at $b_\ell$ is
$k_\ell/r\ne0$. Thus $h=\deg R=d-\kappa$. Choose polynomials $U,V$
with $UR+VN=1$ and $\deg V<h$, by reducing $V$ modulo $R$.
Set $L(w)=w^hR(1/w)$ and $W(w)=w^{d+\kappa}V(1/w)$, with the
polynomial extensions at zero. Then
\[
 M(z)\begin{pmatrix}-N&-U\\ R&-V\end{pmatrix}(z)
 =\begin{pmatrix}0&-1/L\\ L&-W\end{pmatrix}(1/z)
   \diag(z^{-\kappa},z^\kappa).
\]
Indeed the two entries in the first row are $0$ and $-z^d/R(z)$.
Both matrix factors have determinant one. Since
$L(w)=\prod_\ell(1-b_\ell w)$ has no zero on the closed disk,
the factors and their inverses are holomorphic in their respective
disk coordinates, including infinity in the exterior chart.

Although this construction gives the same nullity, its
Szeg\H{o}--Widom constant vanishes for \emph{every} $d\ge1$.
In fact $T(M)T(M^{-1})-I$ has rank exactly $d$.
To see this, put $A=T(z^d\mu)$ and $P_d=I-S^d(S^*)^d$.
Constancy of the Toeplitz entries on diagonals gives
$(S^*)^d A S^d=A$. Since the upper right entry of $M^{-1}$
is $-z^d\mu$, block multiplication gives
\[
 T(M)T(M^{-1})-I
 =\begin{pmatrix}-P_d&AS^d-S^d A\\0&0\end{pmatrix}
 =\begin{pmatrix}-P_d&P_d AS^d\\0&0\end{pmatrix}.
\]
Its range is exactly $P_d\HH\oplus\{0\}$, on which the product
$T(M)T(M^{-1})$ vanishes. The Fredholm determinant therefore
reduces to the determinant of the zero operator on a space of
dimension $d$, giving $\fd(T(M)T(M^{-1}))=0$.
For squarefree $P$ the constant in \eqref{th:pole:metric}
is strictly positive. This explains the role of the unitary
symbol $K_{\rm u}$ in that formula.
\end{remark}

\subsubsection{Counting zeros and poles together}

One contour suffices if both lists are of interest. For
$j\ge0$ put
\[
 s_j=\frac{1}{2\pi i}\int_{|z|=r} z^j\frac{F'(z)}{F(z)}\,dz ,
 \qquad H_{\pm}=[s_{i+j}]_{0\le i,j<m+d},
\]
using positive orientation throughout. Kravanja, Van Barel and
Haegemans \cite[author manuscript, (1.1), Theorems~1--2]{KVH}
give the signed moment functional, a rank formula and a pencil
for the distinct nodes. See also Chen
\cite[preprint, \S2, (1)--(8), Theorems~1--2]{Chen}.
\begin{remark}[Rank and determinant for signed moments]\label{th:pole:signedrank}
For the block of size $m+d$ the determinant follows directly
from the signed factorization,
\begin{equation}\label{th:pole:signed}
 \boxed{\det H_{\pm}=(-1)^d
   \Disc(A)\Disc(P)\Res(A,P)^2.}
\end{equation}
Indeed, write $F=UA/P$ with $U$ a holomorphic unit near the
closed disk. On the contour the logarithmic derivative is the
sum of $U'/U$ and the simple fractions from $A$ less those from
$P$. The unit contributes zero by Cauchy's theorem. Cauchy's
formula applied to $z^j$ gives, with repetitions in both lists,
\[
 s_j=\sum_{A(a)=0}a^j-\sum_{P(b)=0}b^j .
\]
This includes $j=0$ and a node at zero, with the constant
polynomial taking value one. For the square Vandermonde matrix
$W$ on the concatenated list,
$H_{\pm}=W\diag(I_m,-I_d)W^t$. Taking determinants gives
$(-1)^d\Disc(AP)$, and \eqref{ap:th:cl:disc} yields \eqref{th:pole:signed}.
After grouping repeated points the rank is the number of distinct
zeros and poles, by the same rank argument as in
Proposition~\ref{th:pole:disc}. Reduction is essential since
opposite signs at the same point would cancel.
\end{remark}

\begin{remark}[Relation to the rational discriminant]\label{th:pole:rational}
Suppose $m=d$ and consider the rational function $A/P$ with
these monic coprime polynomials. Its divisor has no point at
infinity. This comparison concerns the rational model $A/P$,
even if the original $F$ has an additional holomorphic unit.
Write $\operatorname{Dis}_{\rm GT}$ for
$\operatorname{Dis}_{{\rm GT},z}$ in Definition~\ref{ap:th:gt:disc}.
Combining that formula with \eqref{th:pole:signed} gives
\[
 \det H_{\pm}=\operatorname{Dis}_{\rm GT}(A/P)\,\Res(A,P)^4 .
\]
For example, let one simple zero and one simple pole approach
the same limit while the other pairwise distances tend to positive
finite limits. More generally, allow several simultaneous
zero--pole collisions at fixed degree. Suppose the two lists
remain disjoint before the limit, all distances within each
list tend to positive finite limits, and all cross distances
have finite limits, at least one of which is zero. Then
$|\det H_\pm|$ tends to zero and
$|\operatorname{Dis}_{\rm GT}(A/P)|$ tends to infinity.
Indeed $|\Disc(A)\Disc(P)|$ tends to a positive finite number,
whereas $|\Res(A,P)|$, the product of the cross distances,
tends to zero. By \eqref{th:pole:signed} and the preceding
identity, the two magnitudes are obtained by multiplying and
dividing the absolute discriminant product by $|\Res(A,P)|^2$,
respectively.
After cancellation the reduced degrees and the size of the
moment matrix change.
\end{remark}

\paragraph{Ordinary and logarithmic moments.}
Proposition~\ref{th:pole:raw} gives a matrix pencil whose
characteristic roots are the poles of $F$ with their orders.
Its ordinary moment matrix stays invertible even at a multiple
pole. The logarithmic matrix $H_{\rm pole}$
loses rank there, exactly by the cokernel dimension of the square completion of the block Toeplitz operator. Example~\ref{th:pole:example} compares the two
matrices as two simple poles coalesce.

For a different use of residues in discriminants see Piorkowski
\cite[Proposition~6.2, (6.6)]{Piorkowski}. For the meromorphic
linear systems treated there the discriminant of the \emph{zeros}
is obtained, up to scale, by dividing a derivative resultant by
the product of the leading polar coefficients in chosen coordinates.
At simple poles those coefficients are residues. Our calculation
concerns the \emph{poles} of a reduced fraction. The algebraic
determinant and pencil identities are classical. We now use
the logarithmic residues to identify the kernel of the metric
operator and the order of vanishing of the normalized Gram limit.

\subsubsection{The kernel and the order of vanishing}

The two operators in Proposition~\ref{th:pole:disc} record
$\kappa$ in different ways. The completion $\mathcal S_r$
has cokernel dimension $\kappa$ and trivial kernel.
We first identify the kernel of $T(K_{\rm u})$ directly from
the logarithmic residues. In the proof of his Theorem~2.1,
Pickrell \cite[preprint, pp.~7--8]{P11} writes a kernel vector
as a scalar multiple of a vector annihilated by the block Toeplitz operator with analytic symbol, and exhibits the effect of a common zero. For the derivative
pair, polynomial division identifies all the allowed scalar
multipliers, including those from repeated zeros.

\begin{proposition}[From residue relations to Toeplitz kernel vectors]
\label{th:pole:kernel}
Identify $(p_0,\dots,p_{d-1})^t$ with
$p(w)=\sum_{j=0}^{d-1}p_jw^j$. The linear map
\begin{equation}\label{th:pole:map}
 p\longmapsto
 \begin{pmatrix}-g(z)\\ f(z)\end{pmatrix}\frac{p(rz)}{x(z)}
\end{equation}
on the circle is an isomorphism from $\ker H_{\rm pole}$ onto
$\ker T(K_{\rm u})$. In particular the kernel and cokernel
of $T(K_{\rm u})$ both have dimension $\kappa$.
\end{proposition}

\begin{proof}
The factorization of $H_{\rm pole}$ in the proof of
Proposition~\ref{th:pole:disc} gives
\[
 p\in\ker H_{\rm pole}
 \ \Longleftrightarrow\ V^t p=0
 \ \Longleftrightarrow\ p(a_\ell)=0\ \text{for all }\ell
 \ \Longleftrightarrow\ P\mid P'p .
\]
The last equivalence uses $\ord_{a_\ell} P'=k_\ell-1$.
After dilation this is $x(z)\mid y(z)p(rz)$.

Let $\Pi_+$ denote projection in $L^2(\T)$ onto $\HH$.
For $p$ in this kernel, $h(z)=p(rz)/x(z)$ has only strictly
negative Fourier modes on $\T$. Indeed all its poles lie inside
$\T$ and it vanishes at infinity, so its exterior Laurent series
converges on the circle. Both $fh=p(rz)/Q$ and
$gh=y(z)p(rz)/(Qx)$ extend holomorphically past the closed disk
by divisibility. On the boundary
\[
 K_{\rm u}\binom{-gh}{fh}=\binom{-h}{0},
\]
so projection onto $\HH\oplus\HH$ gives zero.
The second component $p(rz)/Q$ determines $p$ uniquely.

Conversely, let $(u,v)^t\in\ker T(K_{\rm u})$. The lower
component $fu+gv$ already belongs to $\HH$, so it vanishes.
The upper component gives
\[
 h=-\bar g u+\bar f v\in L^2(\T),\qquad \Pi_+h=0.
\]
Unitarity gives $(u,v)=(-gh,fh)$ on $\T$. Hence $xh=Qv$
and $yh=-Qu$ belong to $\HH$. Multiplication by the polynomial
$x$ of degree $d$ sends the strictly negative frequencies of $h$
to frequencies at most $d-1$. Thus $xh=p(rz)$ for a unique
polynomial $p$ of degree $<d$. The boundary identity
$y(z)p(rz)=-x(z)Q(z)u(z)$ holds in $\HH$ and hence throughout
the disk. Since all the zeros of $x$ are inside the disk, the
polynomial on the left vanishes at each of them to at least its
multiplicity in $x$. This gives the required polynomial divisibility
and proves surjectivity of \eqref{th:pole:map}. Finally,
$\ind T(K_{\rm u})=0$ by $\det K_{\rm u}=1$, so its cokernel
has the same dimension as its kernel.
\end{proof}

For example, take $P(w)=w^d$, $d\ge2$. Only the entry in the
upper left corner of $H_{\rm pole}$ is nonzero, and it equals $d$.
The kernel basis $p(w)=w^j$, $1\le j<d$, gives the following
basis of $\ker T(K_{\rm u})$ under \eqref{th:pole:map}.
\[
 \frac{1}{Q}\binom{-d r^{j-1}z^{j-1}}{r^j z^j},
 \qquad 1\le j<d,\qquad
 Q=\sqrt{r^{2d}+d^2r^{2d-2}} .
\]
Indeed $P'/P=d/w$ makes the first numerator $-dp(w)/w$,
and $|P(rz)|^2+|P'(rz)|^2$ is constant on $\T$, so its
positive square root gives the stated outer factor.
Thus a pole of order $d$ contributes $d-1$ independent vectors.

We next measure the index of $\mathcal S_r=T(\Phi)$ by varying
the coefficients of $P$.
Theorem~\ref{th:met:main} gives a vanishing order when the two
inputs vary independently. Restricting them to a polynomial and
its derivative can increase an order of vanishing. We therefore
need a perturbation within this family that attains the lower bound.

\begin{theorem}[The completion index and the order of the squared norm]
\label{th:pole:order}
Fix $0<r<1$ and $d\ge1$. On the open set of monic polynomials
$R$ of degree $d$ with all roots in $|z|<r$, put
$\mathcal D_r(R)=\E_r(R,R')$. At $P$ the real order, defined
as the least total degree of a nonzero Taylor term in the real
and imaginary parts of the coefficients, is
\begin{equation}\label{th:pole:orderformula}
 \operatorname{ord}^{\rm real}_P\mathcal D_r
       =2\kappa=-2\ind\mathcal S_r .
\end{equation}
More precisely, the constant perturbation $P_t=P+t$ satisfies
\begin{equation}\label{th:pole:asymptotic}
 \lim_{t\to0}\frac{\E_r(P+t,P')}{|t|^{2\kappa}}
    = w_0(P)d^{2d}
       \prod_{\substack{P'(c)=0\\ P(c)\ne0}} |P(c)|^2>0 .
\end{equation}
Critical points in this product are repeated with their
multiplicities as roots of $P'$. An empty product equals one.
\end{theorem}

\begin{proof}
For $R(z)=z^d+c_{d-1}z^{d-1}+\cdots+c_0$, the root condition
is equivalent to nonvanishing of the reciprocal polynomial
$1+c_{d-1}w+\cdots+c_0w^d$ on $|w|\le 1/r$. Indeed its value
at zero is one and its nonzero roots are the reciprocals of
the nonzero roots of $R$. On this compact disk its modulus
therefore has a positive minimum for each admissible $R$.
Small coefficient changes perturb the reciprocal polynomial
uniformly on the disk, so the set is open. Write
$H(R)$ for the Hermite matrix of $R$ as in
\eqref{th:pole:H}, so $H(P)=H_{\rm pole}$. Newton's identities
make each entry polynomial in the $d$ free coefficients of $R$.
Expand $\det H(R)$ by multilinearity in the columns of
$H(P)+(H(R)-H(P))$. Any term with fewer than $\kappa$ columns
from the difference contains more than $d-\kappa$ columns of
$H(P)$, hence vanishes by rank. All remaining terms vanish to
order at least $\kappa$ in the coefficient increments. Thus the
holomorphic order of $\Disc(R)$ at $P$ is at least $\kappa$.

For small complex $t$ all the roots of $P+t$ remain inside the
circle and $(P+t)'=P'$. Interchanging the two arguments of the
resultant contributes sign $(-1)^{d(d-1)}=1$. Evaluating at
the roots of $P'$ with leading coefficient $d$ gives
\[
 \begin{aligned}
 \Disc(P+t)
 &=(-1)^{d(d-1)/2}\Res(P',P+t)\\
 &=(-1)^{d(d-1)/2}d^d t^\kappa
        \prod_{\substack{P'(c)=0\\P(c)\ne0}}(P(c)+t).
 \end{aligned}
\]
Indeed the roots of $P'$ over the value zero of $P$ are the
$a_\ell$ with multiplicities $k_\ell-1$ whenever $k_\ell>1$.
They contribute exactly $\kappa$ factors of $t$. For $d=1$
the derivative is the constant one and the formula still holds.
The remaining product is nonzero at $t=0$, so the lower bound
is attained in this one coefficient direction.

By \eqref{th:pole:metric},
$\mathcal D_r(R)=w_0(R)|\Disc(R)|^2$. The squared modulus of
the first nonzero homogeneous term of the discriminant is a
nonzero real homogeneous polynomial of degree $2\kappa$.
Multiplication by the positive real-analytic weight preserves
this degree. This proves \eqref{th:pole:orderformula} using
\eqref{th:pole:idx}. Substituting the displayed product and
using $w_0(P+t)\to w_0(P)$ proves \eqref{th:pole:asymptotic}.
\end{proof}

The order $2\kappa$ is the ambient real order of the squared
norm in the space of monic degree-$d$ polynomials. In
Example~\ref{th:pole:example} the paths $z^2-t$ and $z^2-t^2$
passing through $z^2$ have discriminants $4t$ and $4t^2$, respectively.
The squared norm therefore has orders two and four along these
paths. In both cases it is a positive analytic weight times the
fourth power of the distance between the two roots. A cancellation
that changes the degree of the reduced pole polynomial lies outside
this fixed-degree statement. The scattering application in
Theorem~\ref{app:clusterlaw} studies the size of normalized
residues as poles approach one another.

\subsection{Calculation rules for fractions and discriminants}\label{th:arith}
\running{2.11\quad Calculation rules for fractions}

A double pole can become simple either by multiplication or by
addition. For instance $z^{-2}z=z^{-1}$ and
$z^{-2}+(-z^{-2}+z^{-1})=z^{-1}$. In the first example it suffices
to know the orders. In the second one needs the leading Laurent
coefficients as well. This distinction governs the extensions of
properties~\lawref{1}{7}--\lawref{1}{14} of \S\ref{ap:th:cl:case}.

For reduced pole polynomials see Proposition~\ref{th:arith:reduction}.
For inner denominators on the full disk see
Proposition~\ref{th:arith:exceptional}. Here we apply the Gram
quotient, the index of $\mathcal S_r$ in \eqref{th:pole:idx} and
the metric to the surviving factors.
Appendix~\ref{th:arith:signed} treats the signed Blaschke
discriminant and its relation to the relative Gram quotient.

\subsubsection{Rules for the two divisor evaluations}

We use $\RR(F,G)$ on the sphere and $\Nm_r(F;G)$ on the smaller
disk under the hypotheses of \S\ref{th:fractions}. In each region
$X$ we restrict to nonzero meromorphic functions with disjoint
divisor supports in $X$. On the smaller disk
they must extend meromorphically past the circle with neither zeros
nor poles on it. Write $S_F$ for the support of the divisor of $F$
in $X$.
For products, scaling, shears and quotients use properties
7, 8, 10 and 15 of \S\ref{ap:th:gt} and \S\ref{ap:th:eval}
on this disjoint domain
\cite[Definition~1 and (23)--(25)]{GustafssonTkachev2009}.

For a sum $G+tH$ the evaluation uses the separate values of $G$
and $H$ at $S_F$ when both are regular there. On the sphere see
\S\ref{ap:th:gt}, property~\lawref{5}{20}. On the disk,
Definition~\ref{ap:th:frac:disk} gives the rational expression
\[
 \Nm_r(F;G+tH)=\prod_{a\in S_F}(G(a)+tH(a))^{\ord_a F}
\]
at admissible parameters. Even for a shear $G+FH$ with $FH$ vanishing on $S_F$, the circle condition
needs a separate check. For $F=z$, $G=1$ and $H=-1/r$, the new input
$1-z/r$ vanishes at $z=r$.

Even for holomorphic functions, knowing the two evaluations
against $F$ does not determine the evaluation of a sum. For
$r=9/10$, $F=z(z-1/2)$ and $G=1$, the choices $H=1$ and
$H=2-3z$ both give $\Nm_r(F;H)=1$. They give $4$ and $9/2$,
respectively, for $\Nm_r(F;G+H)$. In fact $2-3z$ takes
the values $2,1/2$ at the two roots, while adding one
changes them to $3,3/2$.

\subsubsection{Calculation with the relative Gram quotient}

Recall that $\mathcal P(F,G)$ in \eqref{th:frac:rel} is defined
when all four inner pairings are positive. On this domain,
Proposition~\ref{th:frac:relative} implies
\[
 \mathcal P(FG,H)=\mathcal P(F,H)\mathcal P(G,H),\qquad
 \mathcal P(F/G,H)=\mathcal P(F,H)/\mathcal P(G,H)
\]
when the two pairs on the right are admissible. Inversion interchanges
the two signs. Every common inner factor removed during reduction has
positive pairings with either sign of $H$, so its contributions cancel.
These rules ignore outer factors.

This last feature prevents unrestricted shears. For $1/2<r<1$,
$\Nm_r(z;1)=\Nm_r(z;1+2z)=1$. However the inner part of $1+2z$
is $b_{-1/2}$ up to phase, whence Proposition~\ref{th:in:blaschke}
gives $\mathcal P(z,1)=1$ and $\mathcal P(z,1+2z)=1/4$.
There is a useful sufficient condition for inner quotients.

\begin{proposition}[A congruence for inner quotients]\label{th:arith:congruence}
Let $F$ be a nonzero quotient of Hardy functions and let
$V=A/B$ and $W=C/D$ be quotients of inner functions.
Take $u_+=J I_F^+$ and $u_-=J I_F^-$ with $J$ any inner function.
The displayed factors need not be reduced. Suppose that
\[
 \Delta(u,X)>0\qquad
 (u\in\{u_+,u_-\},\ X\in\{A,B,C,D\}).
\]
Then both pairs $(F,V)$ and $(F,W)$ are admissible and
\[
 AD-CB\in (u_+u_-)\Hinf\quad\Longrightarrow\quad
 \mathcal P(F,V)=\mathcal P(F,W).
\]
In particular, for $J=1$ and reduced presentations of $V,W$,
the positivity hypothesis is precisely admissibility of both pairs.
\end{proposition}
\begin{proof}
First factor out $J$ and the greatest common inner divisors of
$A,B$ and of $C,D$. By Proposition~\ref{th:in:pairing},
multiplicativity of $\Delta$ splits each given positive pairing
into positive factors. Thus both reduced pairs are admissible.
Moreover,
\[
 \mathcal P(F,V)
 =\left(\frac{\Delta(u_+,A)\Delta(u_-,B)}
             {\Delta(u_+,B)\Delta(u_-,A)}\right)^2 .
\]
Indeed every contribution of a common divisor cancels in this
ratio, leaving \eqref{th:frac:rel}. The same formula holds for
$W$ with $C,D$ in place of $A,B$.

For either $u=u_+$ or $u=u_-$ the congruence implies that the
difference of the multipliers with symbols $AD,CB$ has range in
$u\HH$. Hence their compressions $A_u(AD),A_u(CB)$ on $K_u$
agree. This is the analytic case of the null-symbol criterion for
truncated Toeplitz operators \cite[Theorem~3.1]{Sar07}.
By \eqref{th:in:defect} their defect operators coincide.
These determine both the trace-class condition and the determinant
in \eqref{th:in:def}, so $\Delta(u,AD)=\Delta(u,CB)$.
By Proposition~\ref{th:in:pairing},
\[
 \Delta(u,A)\Delta(u,D)=\Delta(u,C)\Delta(u,B).
\]
All four numbers are positive. Thus the ratios for $A,B$ and
$C,D$ agree for each $u$. Dividing the ratio for $u_+$ by the
one for $u_-$ and squaring gives the assertion.
\end{proof}

The congruence is only sufficient. For $F=z$, $V=1$ and $W=-1$
both pairings are one, but $1-(-1)$ does not belong to $z\Hinf$.

\begin{proposition}[Simultaneous pullback]\label{th:arith:pullback}
Let $\phi$ be a finite Blaschke product of degree $k\ge1$. For
two nonzero Hardy quotients the pairs $(F,G)$ and
$(F\circ\phi,G\circ\phi)$ are admissible for \eqref{th:frac:rel}
simultaneously. In that case
\[
 \mathcal P(F\circ\phi,G\circ\phi)=\mathcal P(F,G)^k .
\]
\end{proposition}
\begin{proof}
The unitary decomposition following
Proposition~\ref{th:in:blaschke} identifies $M_{h\circ\phi}$
with $k$ copies of $M_h$ for each $h\in\Hinf$, using the same
unitary for all $h$. In particular the isometry and dense range
conditions for inner and outer functions, respectively, are
preserved. Two inner functions $u,v$ are coprime exactly when
$u\HH+v\HH$ is dense. Indeed the closure is invariant under
the shift, and the inner generator given by Beurling's theorem
divides both functions and is divisible by every common inner
divisor. Density of the sum is preserved by the same direct
sum decomposition. Thus the reduced factors $I_F^\pm$ and
$I_G^\pm$ compose without further cancellation. Each of the
four $\Delta$ factors in \eqref{th:frac:rel} is raised to the
$k$th power, even if it is zero. This preserves positivity in
both directions and proves the formula on the common domain.
\end{proof}

\subsubsection{Product rules for the two discriminants}

\begin{remark}[The index and the metric for a product]\label{th:arith:union}
For a monic polynomial $P$ with all its roots in $|z|<r$
put $\kappa(P)=\deg P-\#\{a:P(a)=0\}$. Recall that
$\mathcal D_r(P)=\E_r(P,P')$ uses $P(rz)$ and $P'(rz)$
with differentiation before dilation. For $P,Q$ of positive
degree the rules are
\begin{align}
 \kappa(PQ)&=\kappa(P)+\kappa(Q)
       +\#\{a:P(a)=Q(a)=0\},\label{th:arith:count}\\
 \mathcal D_r(PQ)&=
 \frac{w_0(PQ)}{w_0(P)w_0(Q)}
 \mathcal D_r(P)\mathcal D_r(Q)|\Res(P,Q)|^4 .
 \label{th:arith:metric}
\end{align}
The first identity counts the union of two sets of distinct roots.
It is an addition rule for the negative index of the square
completion $\mathcal S_r$ in \eqref{th:pole:idx}.
The second follows from \eqref{th:pole:metric} and the classical
identity \eqref{ap:th:cl:disc}, also given in \cite[Theorem~3.10]{Janson}.
Only positive weights are divided out. Thus the formula includes
collisions. For $P=z-a$, $Q=z-b$ the cross factor is $|a-b|^4$.

For a product of fractions use the two surviving factors
of \eqref{th:arith:cancel}. If $F$ and $G$ have disjoint pole
sets, the pole list of $F+tG$ is their union for $t\ne0$ and
$F+tG\not\equiv0$, since at each pole only one summand has a
nonzero principal part. More explicitly, at a pole of order
$e$ of $F$, multiplication by $(z-a)^e$ leaves a nonzero
constant term from $F$ and zero from $tG$. At a pole of $G$
the surviving constant is multiplied by $t\ne0$.
Thus $P_{F+tG}=P_FP_G$ by \eqref{th:arith:sum}.
This identity of pole lists does not
guarantee the circle condition of \S\ref{th:fractions} for the
sum. For example $F=z$, $G=1$ and $t=-r$ give no poles and
a zero at $z=r$. Apply the evaluation on $|z|\le r$
only for parameters satisfying its boundary and support conditions.
An empty list contributes no roots and its polynomial discriminant
is one. When the lists overlap, first
compute the reduced denominator $L/K_t$ of
Proposition~\ref{th:arith:reduction}. Indeed, if $L$ has order
$e$ at $a$ and $L(F+tG)$ has order $h$, exactly $\min(e,h)$
factors cancel, with $h=\infty$ for an identically zero sum.
Thus the product of the cancelled factor and the residual pole
polynomial is $L$. Apply the pole test to the latter. Dividing
two vanishing discriminants would lose the cancellation information.
\end{remark}

\begin{remark}[Rational functions on the sphere]\label{th:arith:sphere}
The Gustafsson--Tkachev discriminant of \S\ref{th:poles} includes
both zeros and poles. Use reduced monic fractions $F=A/B$, $G=C/D$
with $\deg A=\deg B=m$ and $\deg C=\deg D$, normalized to be one
at infinity. For disjoint divisor supports we apply the
polarization formula of Gustafsson and Tkachev
\cite[\S5.2, (37) and the following polarization identity]{GustafssonTkachev2009}
in \S\ref{ap:th:gt}, property~\lawref{5}{14}. Applying it to
$F,1/G$ gives the quotient version with cross factor
$\RR(F,G)^{-2}$, since inversion interchanges the lists in
Definition~\ref{ap:th:gt:disc} and reciprocates the pairing
by property~\lawref{5}{15}.

For $m\ge1$, $t\ne-1$, normalize $F+t$ to $(F+t)/(1+t)$
and put $A_t=(A+tB)/(1+t)$. Then
\[
 \operatorname{Dis}_{\rm GT}\bigl((F+t)/(1+t)\bigr)
   =(-1)^m(1+t)^{2m}\frac{\Disc A_t\,\Disc B}{\Res(A,B)^2}.
\]
Indeed $A_t$ is monic of degree $m$, so it splits into $m$
linear factors with repetitions. At every root $b$ of $B$,
$A_t(b)=A(b)/(1+t)\ne0$. Thus the translated fraction is reduced
and $\Res(A_t,B)=(1+t)^{-m}\Res(A,B)$ by evaluation at the
roots of $B$ and interchange. At $t=-1$ the value at infinity
vanishes for $F-1$, and the normalized fraction in the display
is undefined. For nonconstant $F$, choose a finite $b$ with
$0<|F(b)-1|<\infty$ and use
$(F(b+1/w)-1)/(F(b)-1)$. This rational function has value one
at $w=\infty$, so after reduction its numerator and denominator
can both be made monic of the same degree.
\end{remark}

\subsection{A quotient determinant for products of evaluations}
\label{th:moving:outersec}
\running{\thesubsection\quad A quotient determinant for evaluations}

Fix a list $L=(a_1,\ldots,a_m)$ in $\D$, with $m\ge1$ and
repetitions allowed. How large can the product of values of a
Hardy function on $L$ be? Write
\[
 M(L)=\sup_{\|u\|_2\le1,\ u\in\HH}\prod_{a\in L}|u(a)|,\qquad
 q_L(\zeta)=\frac1m\sum_{a\in L}P_a(\zeta),\qquad
 P_a(\zeta)=\frac{1-|a|^2}{|\zeta-a|^2}\quad(\zeta\in\T).
\]
With normalized arc measure $\dd\sigma$ put
$D(q_L)=\int_\T q_L\log q_L\,\dd\sigma$.
Lemma~\ref{th:moving:fixed} proves $M(L)^2=\exp(mD(q_L))$
by inner--outer factorization. We compute this same quantity
from a finite quotient of the block Toeplitz operator associated
with a finite Blaschke product and the outer factor of its
derivative. The computation also applies pointwise to the moving
lists in \S\ref{th:moving}.

For this list define
\[
 B(z)=\prod_{a\in L}b_a(z),\qquad
 b_a(z)=\frac{z-a}{1-\bar a z}.
\]
Let $\mathcal C(B)$ list the zeros of $B'$ in $\D$ with
multiplicities. Set
\[
 I(z)=\prod_{c\in\mathcal C(B)}b_c(z),\qquad O(z)=\frac{B'(z)}{I(z)}
\]
with removable singularities filled in. Empty products equal one.
We use the algebraic norm $\Nm(B;O)$ from \S\ref{th:div:normsec}
and reserve $\|\cdot\|_2$ for the Hardy norm.

To see the role of the block Toeplitz operator, identify $\HH/B\HH$ with
$K_B=\HH\ominus B\HH$ and let $P_B$ project onto $K_B$.
After passage to this quotient, the output of
$\mathsf T_{B,O}(u,v)=Bu+Ov$ depends only on the class of $v$.
The induced map is $P_BM_O|_{K_B}$, since multiplication by $O$
preserves $B\HH$. Its determinant is the local determinant of
Lemma~\ref{th:div:norm}.

For $a,b\in\D$ write $\rho(a,b)=|b_b(a)|$.
For a list of distinct points let $h(L)$ be the Gram determinant
of the normalized kernels $\sqrt{1-|a|^2}/(1-\bar a z)$.
The signed discriminant of Definition~\ref{th:arith:blaschke:def}
takes the value $\mathfrak D_\rho(B)=\prod_{i<j}\rho(a_i,a_j)^4$
on this list of zeros. The kernel Gram matrix is indexed by
points, whereas $G_N$ is indexed by Taylor coefficients.

The following two facts give context for the choice of $O$.
The extremal argument below does not require the classification
of all functions with a prescribed modulus. On $\T$ we have
$\bar\zeta B(\zeta)q_L(\zeta)=B'(\zeta)/m$, as verified below.
For the Toeplitz kernel $K_B=\HH\ominus B\HH$,
Dyakonov's prescribed-modulus theorem
\cite[preprint, Theorem~1.1 and the discussion following it, p.~4]{DyaExt}
therefore describes all its elements with squared boundary modulus
$q_L$. They are the outer function of modulus $\sqrt{q_L}$ times
an inner divisor of $I$, up to phase. A nonconstant inner divisor
decreases the modulus at every interior point.
The determinant of a compressed analytic multiplier is the product
of its values at the zeros of $B$, including multiplicities
\cite[preprint, \S2, (6)--(8)]{Bott}.
We first use the extremal argument of Lemma~\ref{th:moving:fixed}
to identify the modulus for optimization over the entire unit ball.
A second proof projects onto the line spanned by each evaluation
kernel. The squared projection errors give an exact identity
that characterizes all extremizers. Both proofs allow repeated points.

\begin{theorem}[A quotient determinant for the optimal constant]
\label{th:moving:outer}
The function $O$ is a holomorphic unit near the closed disk.
Either holomorphic square root of $O/m$ is a norm-one extremizer
for $L$. In particular,
\begin{equation}\label{th:moving:outereq}
 \boxed{\displaystyle
 M(L)^2=m^{-m}|\Nm(B;O)|
       =m^{-m}\left|\det(P_BM_O|_{K_B})\right| .}
\end{equation}
For a simple list the formula becomes
\begin{equation}\label{th:moving:simpleeq}
 M(L)^2=
 \frac{h(L)}
 {m^m\displaystyle\prod_{a\in L}(1-|a|^2)
      \displaystyle\prod_{c\in\mathcal C(B)}|B(c)|},
 \qquad h(L)=\mathfrak D_\rho(B)^{1/2},
\end{equation}
where $h(L)$ is the Gram determinant of normalized Szeg\H{o}
kernels from Proposition~\ref{th:arith:blaschke:gram}.
For an arbitrary list let $a_1,\dots,a_d$ be the distinct
points with multiplicities $n_1,\dots,n_d$, and put
$J=I/\prod_{i=1}^d b_{a_i}^{n_i-1}$. Then $J(a_i)\ne0$ and
\begin{equation}\label{th:moving:multipleeq}
 M(L)^2=
 \prod_{i=1}^d
 \left(\frac{n_i}{m(1-|a_i|^2)|J(a_i)|}\right)^{n_i}
 \prod_{1\le i<j\le d}\rho(a_i,a_j)^{n_i+n_j}.
\end{equation}
Moreover, fix either square root $u$ of $O/m$. The extremizers
are exactly the functions $\lambda u$ with $|\lambda|=1$.
For $\kappa_a(z)=(1-\bar a z)^{-1}$ and every $w\in\HH$ one has
the exact identity
\begin{equation}\label{th:moving:kerneldefect}
 m\|uw\|_2^2
 =\sum_{a\in L}|w(a)|^2
  +\sum_{a\in L}(1-|a|^2)\|\kappa_a(w-w(a))\|_2^2 .
\end{equation}
Both sums count repetitions.
\end{theorem}

\begin{proof}
For $\zeta\in\T$ the logarithmic derivative of one factor
satisfies $\zeta b_a'(\zeta)/b_a(\zeta)=P_a(\zeta)$. Summing
over the factors and using $|B(\zeta)|=1$ gives
\[
 |B'(\zeta)|=\frac{\zeta B'(\zeta)}{B(\zeta)}
             =\sum_{a\in L}P_a(\zeta)=m q_L(\zeta)>0 .
\]
The middle expression is positive real. Thus the rational
function $B'$ has no zero on the circle. Its interior zeros
are precisely those removed by $I$, with the correct orders.
It follows that $O$ is holomorphic and zero-free on a slightly
larger disk. A branch $u$ of $(O/m)^{1/2}$ exists there.
It is outer since $\log|u|$ is harmonic past the closed disk
and equals the Poisson extension of its boundary values. Since
$|I|=1$ on $\T$, we have $|u|^2=q_L$ there, so $\|u\|_2=1$.

To prove optimality, take any $v\in\HH$ with $\|v\|_2=1$ and no zero on the
list. The inner--outer factorization bound on $\log|v(a)|$
and Jensen's inequality give
\[
 2\sum_{a\in L}\log |v(a)|
 \le m\int_\T q_L\log|v|^2\dd\sigma
 \le m\int_\T q_L\log q_L\dd\sigma .
\]
Here the first integral uses the boundary values of $v$.
In the second inequality apply concavity of $\log$ to
$|v|^2/q_L$, whose mean under the probability measure
$q_L\dd\sigma$ is one. The logarithms are integrable since
$v$ is nonzero in $\HH$ and $q_L$ is continuous and strictly
positive. An input vanishing at a listed point has zero product,
and homogeneity reduces the other nonzero inputs to norm one.
For $u$ the first inequality is an equality by harmonicity of
$\log|u|$, and the second is an equality since $|u|^2/q_L=1$
on $\T$. Thus
\[
 M(L)^2=\prod_{a\in L}|u(a)|^2
       =m^{-m}\prod_{a\in L}|O(a)|.
\]
This product is $m^{-m}$ times the modulus of the local determinant.
The model-space determinant is Lemma~\ref{th:div:norm} applied
to the pivot $B$ and multiplier $O$. Since $1/O\in\Hinf$,
$\mathsf T_{B,O}$ is always onto, with solution $(0,h/O)$
for target $h$. The numerical information about $M(L)$ comes
from the determinant on the quotient.

If the roots are simple, no element of $\mathcal C(B)$ is a root of $B$.
Differentiation at $a$ and symmetry of $\rho$ give
\[
 |B'(a)|=\frac{\prod_{b\in L,\ b\ne a}\rho(a,b)}{1-|a|^2},
 \qquad
 \prod_{a\in L}|I(a)|=\prod_{c\in\mathcal C(B)}|B(c)|=\Delta(B,I).
\]
The last equality follows from Proposition~\ref{th:in:blaschke}.
In the product of the derivatives each unordered pair contributes
$\rho(a,b)^2$. Their product is $h(L)$ by the Cauchy determinant
calculation in Proposition~\ref{th:arith:blaschke:gram} and equals
$\mathfrak D_\rho(B)^{1/2}$ by
Definition~\ref{th:arith:blaschke:def}. This proves
\eqref{th:moving:simpleeq}.

At a root of order $n_i$, $B'$ has order exactly $n_i-1$.
Consequently $J$ is a finite Blaschke product up to phase with
$J(a_i)\ne0$. To avoid dividing two vanishing quantities,
differentiate $B=\prod_i b_{a_i}^{n_i}$ and cancel the common
factor $\prod_i b_{a_i}^{n_i-1}$ first. This yields
\[
 O=\frac{1}{J}\sum_{i=1}^d n_i b_{a_i}'\prod_{j\ne i}b_{a_j}
\]
where $J$ is nonzero. At $a_i$ only the $i$th term survives.
Then $|b_{a_i}'(a_i)|=(1-|a_i|^2)^{-1}$ gives
\[
 |O(a_i)|=\frac{n_i}{(1-|a_i|^2)|J(a_i)|}
                 \prod_{j\ne i}\rho(a_i,a_j).
\]
Raising these values to their respective multiplicities and using
\eqref{th:moving:outereq} gives \eqref{th:moving:multipleeq}.
\end{proof}

\begin{proof}[Proof of \eqref{th:moving:kerneldefect} and alternative proof of extremality]
Write $t_a=1-|a|^2$. The boundary identity for $B'$ proved above
gives $m|u|^2=\sum_{a\in L}t_a|\kappa_a|^2$ on $\T$.
Multiplying by the squared modulus of the boundary values of $w$
and integrating gives
\[
 m\|uw\|_2^2=\sum_{a\in L}t_a\|\kappa_a w\|_2^2,
\]
since $u$ and each $\kappa_a$ are bounded analytic multipliers.
The Szeg\H{o} kernel $\kappa_a$ represents evaluation at $a$ and
$\|\kappa_a\|_2^2=1/t_a$. Thus $\kappa_a(w-w(a))$ is orthogonal to
$\kappa_a$, as it vanishes at $a$. Applying Pythagoras to
$\kappa_a w=w(a)\kappa_a+\kappa_a(w-w(a))$ in each summand proves
\eqref{th:moving:kerneldefect}.

Taking $w=1$ gives $\|u\|_2=1$. For any $v\in\HH$ with
$\|v\|_2\le1$, we have $w=v/u\in\HH$ since $1/u\in\Hinf$.
The arithmetic--geometric mean inequality and
\eqref{th:moving:kerneldefect} give
\[
 \left(\prod_{a\in L}\frac{|v(a)|}{|u(a)|}\right)^{2/m}
 \le \frac1m\sum_{a\in L}|w(a)|^2
 \le \|v\|_2^2 \le 1 .
\]
This proves optimality. Equality throughout forces every squared
remainder in \eqref{th:moving:kerneldefect} to vanish.
Since the list is nonempty and $\kappa_a$ is zero-free, $w$ is constant.
Its modulus is one by $\|v\|_2=\|u\|_2=1$.
Conversely, every unimodular multiple of $u$ attains equality.
\end{proof}

If all $m$ entries are equal to $a$ then $B'=m b_a^{m-1}b_a'$
and $b_a'$ has no zero on the closed disk, so $J=1$.
Formula~\eqref{th:moving:multipleeq} reduces to
$M(L)^2=(1-|a|^2)^{-m}$, also obtained by raising the norm
of point evaluation to the power $2m$.

\begin{remark}[A trace interpretation]\label{th:moving:outertrace}
For a bounded boundary symbol $\phi$ let $T_B(\phi)$ be the
compression to $K_B$ of multiplication by $\phi$ on $L^2(\T)$.
Miheisi and O'Loughlin
\cite[preprint, \S2.1 and (3.1), pp.~3 and~6]{MO}
give the measure $|B'|\dd\sigma/m$ and the finite trace formula
$\tr T_B(\phi)=\int_\T \phi |B'|\dd\sigma$.
Choose a holomorphic logarithm $\ell=\log(O/m)$ on a slightly
larger disk. Then
\[
 \log M(L)^2=mD(q_L)=\tr T_B(\log q_L)
       =\re\tr T_B(\ell)=\log|\det T_B(O/m)|.
\]
Indeed $\re\ell=\log q_L$ on $\T$, and taking adjoints conjugates
the symbol. The analytic compression represents multiplication
on $\HH/B\HH$ as in Lemma~\ref{th:div:norm}. Thus
$T_B(\ell^j)=T_B(\ell)^j$ for all $j\ge0$. The exponential
series converges in multiplier norm, and compression is continuous,
so $T_B(e^\ell)=\exp T_B(\ell)$.
The distinction between the two symbols matters. For $L=(a)$,
the normalized kernel spans $K_B$, so
$\det T_B(q_L)=\int_\T P_a^2\dd\sigma=(1+|a|^2)/(1-|a|^2)$
by the Fourier series of $P_a$, whereas $M(L)^2=(1-|a|^2)^{-1}$.
\end{remark}

\begin{remark}[Critical values and Lyapunov exponents]\label{th:moving:lyapunov}
For $a\in L$ put $\dd\omega_a=P_a\dd\sigma$,
$\tau_a(t)=(a+t)/(1+\bar a t)$ and $F_a=\tau_a\circ B$.
Then $F_a(a)=a$ and $\omega_a$ is invariant under $F_a$ on $\T$.
Indeed, for a continuous boundary function with harmonic extension
$U$, the composed extension $U\circ F_a$ is harmonic and has
value $U(a)$ at $a$. The Lyapunov exponent is
$\chi(\omega_a,F_a)=\int_\T\log|F_a'|\dd\omega_a$.
Specializing the change-of-base-point formula of Ivrii and Nicolau
\cite[preprint, p.~6, formula preceding Corollary~1.2]{INArea} gives
\[
 \chi(\omega_a,F_a)=\log\big((1-|a|^2)|O(a)|\big).
\]
In fact on $\T$ the chain rule gives the sum of $\log|O|$
and $\log|\tau_a'\circ B|$ for the integrand. Both extend
harmonically across the closed disk, so the Poisson integral
evaluates them at $a$, where $B(a)=0$.
Summing with multiplicities gives
\[
 \sum_{a\in L}\chi(\omega_a,F_a)
 =\log\left(m^m M(L)^2\prod_{a\in L}(1-|a|^2)\right).
\]
For simple roots this is $\log(h(L)/\prod_{c\in\mathcal C(B)}|B(c)|)$
by \eqref{th:moving:simpleeq}. Each summand is nonnegative by
Dyakonov's reverse Schwarz--Pick inequality
\cite[preprint, Corollary~2.1, (2.1)]{DyaRev}, applied at $B(a)=0$.
There is also a direct proof in this finite setting. On $\T$ one has
$|O|=|B'|=\sum_{b\in L}P_b\ge P_a$. Hence the holomorphic function
$(1-|a|^2)/((1-\bar a z)^2 O(z))$ has modulus at most one on
the circle. The maximum principle at $a$ gives
$(1-|a|^2)|O(a)|\ge1$.
In particular $\prod_c|B(c)|\le h(L)$ in the simple case.
\end{remark}

\clearpage
\subsection[Twenty laws for the block Toeplitz operator, winding number and Gram limit]{Twenty laws for the block Toeplitz operator, winding number and Gram limit}\label{th:bridge}
\running{2.13\quad Twenty laws for the Hardy resultant}

Which laws of Appendix~\ref{ap:theory} hold for the operator itself?
For example, the polynomial formula for $\Res(xh,y)$ combines three
statements. It gives a test for vanishing, a rule for the order
of a product of equations and a numerical value. For the Hardy
resultant these questions have different answers. We compare
the twenty laws using Definition~\ref{th:resultant:def}. The
block Toeplitz operator gives the range. A finite quotient supplies
a holomorphic determinant. A specified square completion gives
the winding number, and the Gram limit gives a squared norm.

Work first with $x,y\in\mathcal A$, analytic near $\overline\D$.
This includes dilations by $0<r<1$ of holomorphic functions on $\D$.
Call the pair regular when $|x|+|y|>0$ on $\T$. For regular pairs write
\[
 R=\mathsf T_{x,y},\quad
 \kappa(x,y)=\operatorname{wind}(\det\Phi,0)
             =-\ind T(\Phi)=\dim\coker R,\quad
 \E(x,y)=\lim_{N\to\infty}\E_N(x,y),
\]
where $T(\Phi)$ is the square completion in
Proposition~\ref{th:row:index} and $\E_N=\det G_N/L^N$ is the
normalized determinant in
\eqref{th:met:E}. The block Toeplitz operator itself has infinite-dimensional
kernel since it kills $(-yv,xv)$ for every $v\in\HH$.
For regular pairs, $R$ is onto exactly when $\kappa=0$, or equivalently
$\E>0$. The table concerns regular data, with each pivot used for
a quotient nonzero on the circle. Its numbers link to the polynomial
laws of \S\ref{ap:th:cl:case}. We treat boundary zeros under law~19
and distinguish what holds on the full Hardy space.
The location of a root matters in law~2. The two entries $x=y=z-2$
have a common polynomial root, yet $1/x\in\Hinf$ gives a bounded
inverse column $(1/x,0)^t$.

\begin{center}
\begingroup\small
\setlength{\tabcolsep}{3.5pt}\renewcommand{\arraystretch}{1.10}
\begin{tabular}{@{}L{.242\linewidth}L{.374\linewidth}L{.344\linewidth}@{}}
\toprule
\textbf{Law} & \textbf{Block Toeplitz operator and winding number} & \textbf{Normalized Gram limit}\\
\midrule
\lawref{1}{1}. Determinant & Pass to a finite quotient. & Squared modulus with a weight.\\
\lawref{1}{2}. Common roots & A shared interior root obstructs surjectivity. & Vanishes exactly at contact.\\
\lawref{1}{3}. Rank & $\kappa$ counts the missing jets. & Real order $2\kappa$ in pair space.\\
\lawref{1}{4}. B\'ezout & Onto iff a bounded column solves for $1$. & Positivity tests solvability.\\
\lawref{1}{5}. Root product & The quotient supplies the product. & The weight depends on both inputs.\\
\lawref{1}{6}. Irreducibility & A property of the failure locus. & Same locus on regular data.\\
\lawref{1}{7}. Products & Onto iff both factor tests pass. Correct for overlap. & A positive factor corrects multiplication.\\
\lawref{1}{8}. Scaling & Nonzero scalars preserve range. & No separate bidegree.\\
\lawref{1}{9}. Interchange & Same range and winding. & Same value, with no sign.\\
\lawref{1}{10}. Shears & Preserve the range. & Preserve the zero set.\\
\lawref{1}{11}. Mixing & Invertible changes preserve range. & Constant unitary changes preserve value.\\
\lawref{1}{12}. Substitution & A degree-$k$ Blaschke substitution multiplies $\kappa$ by $k$. & Raises the limit to power $k$.\\
\lawref{1}{13}. Derivative & Counts excess multiplicity. & Detects repeated roots.\\
\lawref{1}{14}. Discriminant of a product & Add the distinct shared roots. & Weighted identity below.\\
\lawref{1}{15}. Division & Remove a coprime factor. & Divide after correcting the weight.\\
\lawref{1}{16}. Cancellation & A shared factor shifts the defect. & A unit scaling both entries cancels. Quotients need weights.\\
\lawref{1}{17}. Elimination & A quotient gives the next symbol. & Zero iff some tested fiber fails.\\
\lawref{1}{18}. Associativity & The solvability tests agree. & Final values can differ.\\
\lawref{1}{19}. Degree changes & Count roots crossing the circle. & The decay rate records crossings.\\
\lawref{1}{20}. Three inputs & A generic pencil gives the defect. & Finitely many tests suffice locally.\\
\bottomrule
\end{tabular}
\endgroup
\end{center}

\subsubsection{Which determinant gives the laws of Appendix~\ref{ap:theory}?}
\label{th:bridge:pivot}
\paragraph{Laws 1--6.}
Suppose $x$ has no zero on $\T$. The first column of $R$
generates $x\HH$. On the finite quotient $\HH/x\HH$ the second
column induces the multiplier $L_x(y)$.
On the summand at an order-$j$ zero $a$ of $x$ this is multiplication
by the jet of $y$ modulo $(z-a)^j$. Its triangular matrix has
diagonal $y(a)$ and nullity $\min(j,\ord_a y)$.
By Lemma~\ref{th:div:norm} and Proposition~\ref{th:row:jets},
\begin{equation}\label{th:bridge:dictionary}
 \det L_x(y)=\Nm_1(x;y)=\prod_{x(a)=0,\ |a|<1}y(a),\qquad
 \dim\ker L_x(y)=\kappa(x,y)
                =\sum_{a\in\D}\min(\ord_a x,\ord_a y).
\end{equation}
The product includes repetitions. This is the holomorphic
extension in Definition~\ref{ap:th:frac:disk}, valid also when
$y\equiv0$ with the empty product equal to one. An invertible quotient
multiplier gives a solution for $1$ by interpolating $1/y$ at the
zeros of $x$. Dividing the remaining numerator by $x$ gives the
other entry of a bounded analytic solution. Conversely such a
column solves for every target by multiplication.

If only joint regularity is known, choose a pivot $x+cy$ as in
\S\ref{th:div:sec}. This changes neither the range nor the common
orders. Theorems~\ref{th:div:geometry} and~\ref{th:met:main}
identify the irreducible analytic hypersurface of failure in
$\mathcal U_r$ and give real order $2\kappa$ for the Gram limit there.
Here order is taken in the space of pairs, before restricting to
any parameter curve. Irreducibility likewise concerns the ambient
hypersurface. Its inverse image under a holomorphic map can be
reducible. For instance $x=z$ and $y=st$ have common zeros
exactly on the union of the two axes in the $(s,t)$-plane.
Proposition~\ref{th:div:obstruction} rules out a single global
holomorphic equation on $\mathcal U_r$.

\begin{proposition}[The scalar coordinate and its weight]\label{th:bridge:weight}
Let $x$ be nonzero on $\T$, let $B_x$ be its finite Blaschke
factor and let $Q_{x,y}$ be the invertible factor of
\eqref{th:row:Q}, with $|Q_{x,y}|^2=|x|^2+|y|^2$ on $\T$.
Then for every $y\in\mathcal A$,
\begin{equation}\label{th:bridge:w}
 w_x(y):=\frac{\E(x/B_x,y)}{|\Nm_1(x;Q_{x,y})|^2}>0,\qquad
 \boxed{\quad\E(x,y)=w_x(y)|\Nm_1(x;y)|^2.\quad}
\end{equation}
If $y$ also has no boundary zero, write $x=U_xZ_x$,
$y=U_yZ_y$ as in Definition~\ref{ap:th:resultant:value}, and put
$m=\deg Z_x$, $n=\deg Z_y$. Then
\[
 \Nm_1(x;y)=\frac{\Nm_1(x;U_y)}{U_x(0)^n U_y(0)^m}\,\Res^{\mathrm{norm}}_1(x,y).
\]
\end{proposition}
\begin{proof}
The first entry $x/B_x$ is a unit. Thus its pair with $y$ is
onto and the numerator of $w_x(y)$ is positive. The denominator
is a product of squared moduli of nonzero values.
Apply \eqref{th:met:factor} to insert $B_x$. The boundary
sum of squares and hence $Q_{x,y}$ stay the same. This gives
\eqref{th:bridge:w}, even when the evaluation vanishes.
The last formula follows from $y=U_yZ_y$ in the root product
and the leading coefficients in $\Res^{\mathrm{norm}}_1$.
\end{proof}

For nonzero polynomials $x,y$ with all roots of $x$ inside,
the resultant $\Res(x,y)$ of \S\ref{ap:th:cl:case} is $\Nm_1(x;y)$
times the leading coefficient of $x$ raised to $\deg y$.
The disk normalization in \S\ref{ap:th:normalized} also allows zeros
outside the circle. The rational and meromorphic quotients of
\S\S\ref{ap:th:rat} and~\ref{ap:th:mer:normalized} require separate
numerator and denominator evaluations. More explicitly, on the
disjoint domain of \S\ref{ap:th:eval} take $F=p/q$, $G=u/v$
with all four factors analytic and nonzero on the circle,
reduced on the disk. Then
\begin{equation}\label{th:bridge:four}
 |\Nm_1(F;G)|^2=
 \frac{\E(p,u)\E(q,v)}{\E(p,v)\E(q,u)}
 \frac{w_p(v)w_q(u)}{w_p(u)w_q(v)} .
\end{equation}
Indeed, positive and negative orders split the evaluation into
the quotient of four products, to each of which \eqref{th:bridge:w}
applies. Disjointness guarantees that no zero is divided out.
The sphere pairing in \S\ref{ap:th:gt} also sees divisor points
outside this disk, including infinity. A single disk test cannot
detect all such contacts. For example $x=y=z-2$ generates the
whole Hardy space despite the shared zero at $2$.

\subsubsection{Products, quotients and cancellation (laws 7, 15 and 16)}
Write $\mathcal C(x,y)=\HH/(x\HH+y\HH)$ for bounded symbols.
We first compute what happens to the missing directions of the
block Toeplitz operator, then to the cost of solving and finally to the metric.

\begin{theorem}[Product rule for the cokernel]\label{th:bridge:product}
Let $x,h,y\in\mathcal A$ and suppose $(xh,y)$ is regular.
Let $B$ be the common finite Blaschke divisor of $x,y$ with the
orders in Proposition~\ref{th:row:jets}. There is an exact sequence
\begin{equation}\label{th:bridge:sequence}
 0\longrightarrow\mathcal C(h,y/B)
 \xrightarrow{\ [v]\mapsto[xv]\ }\mathcal C(xh,y)
 \xrightarrow{\ [v]\mapsto[v]\ }\mathcal C(x,y)
 \longrightarrow0 .
\end{equation}
In particular
\begin{align}
 \kappa(xh,y)&=\kappa(x,y)+\kappa(h,y/B),\label{th:bridge:prodwind}\\
 \max\{\kappa(x,y),\kappa(h,y)\}
   &\le\kappa(xh,y)\le\kappa(x,y)+\kappa(h,y).\notag
\end{align}
If $\mathsf T_{h,y}$ is onto, then
$\ran\mathsf T_{xh,y}=\ran\mathsf T_{x,y}$.
\end{theorem}
\begin{proof}
Regularity of $(xh,y)$ gives regularity of $(x,y)$ and $(h,y)$.
Since $B$ has no boundary zero, $(h,y/B)$ is regular as well.
Since $x(y/B)=y(x/B)$ the first map is well defined.
Put $X=x/B$ and $Y=y/B$. If $xv=xha+yb$ with $a,b\in\HH$,
then $X(v-ha)=Yb$. Choose bounded $U,V$ with $UX+VY=1$
by Proposition~\ref{th:row:jets}. It follows that
$v-ha=Y(Ub+V(v-ha))$, proving injectivity.
The last map is onto by inclusion of the ranges. Its kernel is
exactly the image of $x\HH$ in the middle space. Taking dimensions
proves \eqref{th:bridge:prodwind}. The lower bound follows also by
interchanging $x,h$, and the upper bound follows from
$y\HH\subset(y/B)\HH$. If $(h,y)$ is onto then the first
cokernel vanishes, proving the range equality.
\end{proof}

At a point where $x,h,y$ have finite orders $p,q,s$,
respectively, the dimension formula reads
\[
 \min(p+q,s)=\min(p,s)+\min(q,s-\min(p,s)).
\]
Indeed the second term uses the order of $y/B$ after removing
the multiplicity already counted. The exact sequence also covers
an identically zero entry under the regularity hypothesis.
Thus one can divide out a factor coprime to the other entry.
In particular $\mathsf T_{xh,y}$ is onto if and only if both
$\mathsf T_{x,y}$ and $\mathsf T_{h,y}$ are onto. The uncorrected
additive rule fails for $x=h=y=z$, since the three determinants of
the corresponding completion symbols $\Phi$ all have winding one.
A common factor in \emph{both} slots behaves differently.
For $u\in\mathcal A$ nonzero on $\T$ and $(x,y)$ regular,
\[
 \mathsf T_{ux,uy}=M_u\mathsf T_{x,y},\qquad
 \kappa(ux,uy)=\# Z(u)+\kappa(x,y),
\]
where $\# Z(u)$ counts interior zeros with multiplicity.
This follows by adding $\ord_a u$ to both orders in
\eqref{th:bridge:dictionary}. A unit $u$ preserves every
$\E_N$ by triangular multiplication and the mean-value property
of $\log|u|$.

\begin{proposition}[Quantitative product rule on the full disk]\label{th:bridge:gap}
For $x,h,y\in\Hinf$ set
$K=\max\{1,\sup_{\D}(|x|^2+|h|^2+|y|^2)^{1/2}\}$.
The gap of \eqref{th:row:gram} satisfies
\[
 \frac{\gamma(x,y)\gamma(h,y)}{K}
 \ \le\ \gamma(xh,y)\ \le\
 \min\left\{\begin{aligned}
 &\max(1,\|h\|_\infty)\gamma(x,y),\\[-2pt]
 &\max(1,\|x\|_\infty)\gamma(h,y)
 \end{aligned}\right\}.
\]
\end{proposition}
\begin{proof}
If both factor gaps are positive, choose optimal analytic inverse
columns $(a,b)^t,(c,d)^t$ for the two block Toeplitz operators by
Theorem~\ref{th:row:gap}. Their tensor product has supremum
norm at most $1/(\gamma(x,y)\gamma(h,y))$. Since
\[
 [xh\ \ y]\begin{pmatrix}1&0&0&0\\0&x&h&y\end{pmatrix}
       (ac,ad,bc,bd)^t=(xa+yb)(hc+yd)=1,
\]
and the matrix has norm at most $K$, the lower bound follows.
If either factor gap is zero it is automatic. Conversely an
inverse column $(p,q)^t$ for $(xh,y)$ gives $(hp,q)^t$ for
$(x,y)$ and $(xp,q)^t$ for $(h,y)$. Use the optimal column when
the product gap is positive. For zero product gap the upper
bound is immediate.
\end{proof}

\begin{example}[A product with an unbounded factor]\label{th:bridge:unbounded}
The boundedness qualification matters even when all products under
discussion belong to $\HH$. Take $x=(1-z)^{1/4}$, $h=1/x$ with
the branch positive at zero, and $y=1-z$. Both entries $x,h$
belong to $\HH$. Indeed the squared modulus of $h(se^{it})$ for
$s\ge1/2$ is bounded by a constant times $|\sin(t/2)|^{-1/2}$.
The block Toeplitz operator $\mathsf T_{xh,y}$ is onto since $xh=1$. Yet $(x,y)$ fails the
joint lower bound along the radius to one.
\end{example}

\begin{remark}[The numerical product rule]\label{th:bridge:prodmetricrule}
When $y$ has no zero on $\T$, interchange and \eqref{th:bridge:w}
give
\begin{equation}\label{th:bridge:prodmetric}
 \E(xh,y)=
 \frac{w_y(xh)}{w_y(x)w_y(h)}\E(x,y)\E(h,y).
\end{equation}
Indeed, $L_y(xh)=L_y(x)L_y(h)$. Only positive weights have
been divided out. Thus $\E(xh,y)=0$ exactly when one of the
factor limits vanishes. When $\E(h,y)>0$ we can solve for
$\E(x,y)$. In particular, if also $\E(b,y)>0$, then
\[
 \frac{\E(xh,y)}{\E(bh,y)}
 =\frac{w_y(xh)w_y(b)}{w_y(bh)w_y(x)}
    \frac{\E(x,y)}{\E(b,y)} .
\]
An uncorrected quotient generally fails. For $c,d\ne0$ the diagonal
entries of $G_N(cz,d)$ are $|d|^2$ followed by $N-1$ copies of
$|c|^2+|d|^2$. The matrix is diagonal, so
\begin{equation}\label{th:bridge:linear}
 \E(cz,d)=\frac{|d|^2}{|c|^2+|d|^2},\qquad \E(c,d)=1 .
\end{equation}
For example, $\E(2z,1)=1/5$ while $\E(2,1)\E(z,1)=1/2$.
Cancelling $z$ in $\E(z,1)/\E(2z,1)$ would change $5/2$ to one.
\end{remark}

\subsubsection{Changes of generators and variables (laws 8--12)}
If $F=[x\ y]$ and $A\in GL_2(\Hinf)$ then
$\mathsf T_{FA}=\mathsf T_F M_A$, where $M_A$ is multiplication
by $A$ on the two inputs. Even for $F\in(\HH)^2$,
$\operatorname{Dom}\mathsf T_{FA}
=M_A^{-1}(\operatorname{Dom}\mathsf T_F)$.
Thus the ranges coincide. For regular local data and
$A\in GL_2(\mathcal A)$ the winding numbers also agree.
This proves invariance under nonzero separate scalings,
interchange, shears and invertible mixing.

Constant unitary changes preserve $G_N$ and the boundary sum of
squares, hence all $\E_N$. Interchange gives equality without
a sign. General invertible mixing preserves positivity of $\E$
on regular pairs but can change the value. Equation~\eqref{th:bridge:linear}
precludes a separate power law for scalings. The determinant-one
matrix $\diag(2,1/2)$ preserves the limit for constant pairs
and changes it from $1/2$ to $1/17$ for $(z,1)$. The shear
$(1,1)\mapsto(1,1+(z-1)1)=(1,z)$ changes one to $1/2$.
Thus the scalar shear law for the quotient determinant does not
extend to its squared norm with varying weight.

For a finite Blaschke product $\phi$ of degree $k>0$ the formulas are
\[
 \kappa(x\circ\phi,y\circ\phi)=k\kappa(x,y),\qquad
 \E(x\circ\phi,y\circ\phi)=\E(x,y)^k .
\]
Indeed each common order is multiplied by the local degree and
the sum of local degrees above each interior value is $k$ by
Rouch\'e's theorem on $\T$. The second identity is
\eqref{th:met:compose}. Both preserve surjectivity in both
directions. One can also obtain the first formula directly from the
operator. Write $K_\phi=\HH\ominus\phi\HH$ and take an orthonormal
basis $e_1,\ldots,e_k$ of $K_\phi$. In the shift decomposition
$\HH=\bigoplus_{j=1}^k e_j(\HH\circ\phi)$ the maps
$V_j u=e_j(u\circ\phi)$ are isometries with mutually orthogonal
ranges. Since $M_{x\circ\phi}V_j=V_j M_x$ and likewise for $y$,
the range of the new block Toeplitz operator is the orthogonal sum
of $V_j\ran\mathsf T_{x,y}$. Thus its cokernel is isomorphic to
$k$ copies of the original cokernel, which gives the defect identity
even when both metrics vanish. A substitution moving the contour
requires a new count, as in law~19 below.

\subsubsection{The block Toeplitz operator for a derivative pair (laws 13 and 14)}
For $x\in\mathcal A$ nonzero on $\T$ let $Z^*(x)$ denote its
set of distinct interior zeros. We can apply the following
calculation to $x(z)=f(rz)$ without assuming $f'\in\HH$.
The derivative $x'(z)=rf'(rz)$ includes a factor $r$.
This has no effect on the range or winding, but matters for
the metric.

\begin{proposition}[Discriminant laws for the block Toeplitz operator and its metric]\label{th:bridge:disc}
Suppose $x,h\in\mathcal A$ are nonzero on $\T$. Then
\begin{align}
 \kappa(x,x')&=\sum_{a\in Z^*(x)}(\ord_a x-1),\notag\\
 \kappa(xh,(xh)')&=\kappa(x,x')+\kappa(h,h')
                         +\#(Z^*(x)\cap Z^*(h)).\label{th:bridge:discwind}
\end{align}
In particular $\mathsf T_{xh,(xh)'}$ is onto exactly when the three
block Toeplitz operators for $(x,x')$, $(h,h')$ and $(x,h)$ are onto. With the
positive weights in \eqref{th:bridge:w},
\begin{equation}\label{th:bridge:discmetric}
 \frac{\E(xh,(xh)')}{w_{xh}((xh)')}=
 \frac{\E(x,x')}{w_x(x')}
 \frac{\E(h,h')}{w_h(h')}
 \frac{\E(x,h)}{w_x(h)}
 \frac{\E(h,x)}{w_h(x)} .
\end{equation}
\end{proposition}
\begin{proof}
At a root of order $p>0$, differentiation lowers the order by one.
For integers $p,q\ge0$, with $s_+=\max(s,0)$,
\[
 (p+q-1)_+-(p-1)_+-(q-1)_+
       =\mathbf1_{\{p>0,\ q>0\}} .
\]
Summing proves \eqref{th:bridge:discwind} and the assertion about
the ranges. This extends the count in \eqref{th:arith:count}.
The root lists of $x$ and $h$ concatenate. Modulo $x$ the
derivative of their product equals $x'h$, and modulo $h$ it
equals $xh'$. Multiplying the evaluations gives
\[
 \Nm_1(xh;(xh)')=
 \Nm_1(x;x')\Nm_1(h;h')\Nm_1(x;h)\Nm_1(h;x).
\]
There is no cancellation at common roots. Take squared moduli
and apply \eqref{th:bridge:w} to all five pairs.
\end{proof}

The distinct-point term in \eqref{th:bridge:discwind} need not
equal $\kappa(x,h)$, as $x=h=z^2$ shows. Neither does the
uncorrected polynomial discriminant identity hold for $\E$.
For $x=z$ and $h=2$, the left side without its weight is
$\E(2z,2)=1/2$, whereas
$\E(z,1)\E(2,0)\E(z,2)^2=8/25$.

\begin{remark}[From the block Toeplitz operator to the Blaschke discriminant]\label{th:bridge:blaschkerule}
The left side of
$\E(x,x')/w_x(x')=|\Disc^{\mathrm{ev}}_1(x)|^2$
is obtained from the block Toeplitz operator, and the equality follows from
Definition~\ref{ap:th:eval:disc}. Write $x=B_x u$ with $u$ a unit,
and let $a_1,\ldots,a_m$ be the root list. A second expression,
using the positive list of Definition~\ref{th:arith:blaschke:def}, is
\begin{equation}\label{th:bridge:blaschke}
 \boxed{\quad
 \frac{\E(x,x')}{w_x(x')}=
 \mathfrak D_\rho(B_x)\prod_{i=1}^{m}
             \frac{|u(a_i)|^2}{(1-|a_i|^2)^2}.\quad}
\end{equation}
Indeed, for simple roots,
$|x'(a_i)|=|u(a_i)|(1-|a_i|^2)^{-1}
            \prod_{j\ne i}\rho(a_i,a_j)$.
On multiplying the squares each unordered pair contributes
power four. A repetition makes both sides zero, and an empty
list gives one on both sides.

For finite Blaschke products $B,C$ of degrees $m,n$ with
disjoint root sets, even the negative signs in
\S\ref{th:arith:signed} have a direct interpretation. By
\eqref{th:in:finite} the cross distances give
\[
 \mathfrak D_\rho(B/C)=
 \frac{\mathfrak D_\rho(B)\mathfrak D_\rho(C)}
      {(2^{m+n}\E(B,C))^2}.
\]
Indeed each cross pair has exponent $-4$ and the denominator
is positive. Repetitions within either list make the numerator
and the signed discriminant vanish. A common factor must be
cancelled before applying the formula.
\end{remark}

\subsubsection{Elimination in stages (laws 17 and 18)}
Consider $f(z,w),g(z,w)$ holomorphic near the closed bidisk,
with $f(z,w)\ne0$ for $|z|=1$, $|w|\le1$. For each $w$ take
the determinant of the multiplier induced by the second entry
modulo the first, giving
\[
 D(w)=\Nm_{z,1}(f;g)(w).
\]
This is holomorphic near the closed $w$-disk by
\S\ref{ap:th:eval}, law~\lawref{6}{17}, including when roots
coalesce. For nonempty moving lists the determinant is the
one whose norm is studied in \S\ref{th:moving}.
For $h\in\mathcal A$ nonzero on the $w$-circle, apply
\eqref{th:bridge:dictionary} first to $(h,D)$ and then to the
fibers. For fixed $b\in\D$, $D(b)=0$ exactly when the fiber
operator $R_b=\mathsf T_{f(\cdot,b),g(\cdot,b)}$ fails to be onto.
Hence
\[
 \begin{aligned}
 \E(h,D)=0
  &\ \Longleftrightarrow\ \mathsf T_{h,D}\text{ fails to be onto}\\
  &\ \Longleftrightarrow\ \text{some }b\in\D
            \text{ satisfies } h(b)=D(b)=0\\
  &\ \Longleftrightarrow\ R_b\text{ fails to be onto for some }
                          b\in\D\text{ with }h(b)=0 .
 \end{aligned}
\]
Thus one failing fiber suffices. For example $f=z$, $g=w$ and
$h=w(w-1/2)$ give $D(w)=w$, so $R_0$ fails to be onto while
$R_{1/2}$ is onto. Theorem~\ref{th:nest:tower} identifies
the final determinant on a single finite quotient.

It matters that the intermediate input here is holomorphic.
For $(z,w)$ the quotient determinant as a function of $w$ is $w$,
whereas $\kappa(z,w)=\mathbf1_{\{w=0\}}$ and
$\E(z,w)=|w|^2/(1+|w|^2)$ by \eqref{th:bridge:linear} and
the common-root test at zero. Neither of the latter two
functions is a holomorphic input to the next block Toeplitz operator.

\begin{proposition}[The two orders of elimination]\label{th:bridge:chain}
Let $p(y)$ be nonzero on $|y|=1$ and let $q(y,z)$ be nonzero
for $|y|\le1$, $|z|=1$. Assume $p,q,h(z)$ are holomorphic
near their respective closed disks or bidisk. Put
\[
 A(z)=\Nm_{y,1}(p;q)(z),\qquad B(y)=\Nm_{z,1}(q;h)(y).
\]
Then $\mathsf T_{A,h}$ is onto exactly when $\mathsf T_{p,B}$ is onto.
The winding numbers of $\det\Phi$ for the two square completions
can differ, and even positive Gram limits can differ.
\end{proposition}
\begin{proof}
The pivot $A$ is a product of functions $q(a,z)$ over the
roots of $p$ and so is nonzero on the $z$-circle.
The two determinants $\Nm_1(A;h)$ and $\Nm_1(p;B)$ agree by
\S\ref{ap:th:eval}, law~\lawref{6}{18}. Each is the product
of $h(b)$ over the chains $p(a)=q(a,b)=0$ inside, with each
chain counted $\ord_a p\cdot\ord_b q(a,\cdot)$ times.
This proves the assertion about surjectivity.

Take $p=y^2$, $q=z-y^2/2$, $h=z$. Then $A=z^2$ and $B=y^2/2$.
The winding numbers are one and two. Next take $p=y$, $q=z^2$,
$h=1$. This gives $A=z^2$, $B=1$. The Gram matrix for
$(z^j,1)$ has its first $\min(j,N)$ diagonal entries equal to one
and the remainder equal to two, with no off-diagonal entries.
Thus $\E(z^2,1)=1/4$ and $\E(y,1)=1/2$, although both scalar
determinants equal one.
\end{proof}

\subsubsection{Changing the selected disk (law 19)}
A change in a polynomial's nominal degree has no direct analogue
for a block Toeplitz operator. The corresponding change in the finite
quotient is caused by roots crossing the contour. We can read
the common-root count from the dependence on the radius of a
determinant decay rate. We first need bounds valid even on the
crossing circle.

\begin{proposition}[Finite determinant bounds including boundary zeros]\label{th:bridge:rate}
Let $x,y\in\mathcal A$ have no common zero at the origin.
Allow common boundary zeros. For
$\nu_a=\min(\ord_a x,\ord_a y)$ put
\[
 P(z)=\prod_{\substack{|a|\le1\\\nu_a>0}}(z-a)^{\nu_a},
 \quad (u,w)=(x/P,y/P),\quad
 J=\sum_{\substack{|a|<1\\\nu_a>0}}\nu_a\log(1/|a|).
\]
Choose the invertible factor $Q_o$ from \eqref{th:row:Q} for
$u,w$, and put $(U,V)=(u,w)/Q_o$. Choose any bounded analytic column
solving $U\alpha+V\beta=1$. Put
$K=\sup_{z\in\D}(|\alpha(z)|^2+|\beta(z)|^2)^{1/2}$ and
$S=\sum_{j\ge1}j(|U_j|^2+|V_j|^2)$, using Taylor coefficients.
Such a column exists and $S<\infty$. With normalized arc measure
$m$ define $\E_N(x,y)=\det G_N(x,y)
\exp(-N\int_\T\log(|x|^2+|y|^2)\dd m)$. Then
\begin{equation}\label{th:bridge:bound}
 \E_N(x,y)=e^{-2NJ}\E_N(u,w),\qquad
 e^{-SK^2}\le\E_N(u,w)\le1\qquad(N\ge1).
\end{equation}
More precisely, put
\[
 \tau_N=\sum_{j\ge1}\min(j,N)(|U_j|^2+|V_j|^2),\qquad
 C(K)=
 \begin{cases}
  \dfrac{\log K^2}{1-K^{-2}},&K>1,\\
  1,&K=1 .
 \end{cases}
\]
Then $K\ge1$ and, for every $N\ge1$,
\[
 \E_N(u,w)\ge \exp(-C(K)\tau_N),\qquad
 0\le -\frac{\log\E_N(x,y)}{2N}-J
 \le \frac{C(K)\tau_N}{2N}\le \frac{SK^2}{2N}.
\]
\end{proposition}
\begin{proof}
The logarithm has at most integrable logarithmic singularities.
Taylor truncation gives
$G_N(x,y)=T_N(P)G_N(u,w)T_N(P)^*$ and
$\det T_N(P)=P(0)^N$. Every monic factor of $P$ has
logarithmic mean zero, by Jensen inside the disk and by
radial convergence at the boundary. For the latter, after rotation
use $|1-se^{it}|^2=(1-s)^2+4s\sin^2(t/2)$ for $1/2\le s<1$.
The absolute logarithm is bounded by a constant plus
$|\log|\sin(t/2)||$. Thus the determinant multiplier after
normalization is $|P(0)|^{2N}=e^{-2NJ}$.

The residual entries have no common zero on $\overline\D$.
The same is true of $U,V$, so Proposition~\ref{th:row:jets}
supplies the column. Analyticity past the circle gives $S<\infty$.
Removing the common unit $Q_o$ preserves the normalization and
$|U|^2+|V|^2=1$ on $\T$. Hence $\E_N(u,w)=\det H_N$ where
$H_N=G_N(U,V)$. The block Toeplitz operator is contractive by integration on the
circle and its truncation has a right inverse of norm at most $K$
by truncating the column. Thus $K^{-2}I\le H_N\le I$ and
$K\ge1$. By \eqref{th:row:gram} and Parseval,
\[
 \tr(I-H_N)=\sum_{j\ge1}\min(j,N)(|U_j|^2+|V_j|^2)=\tau_N\le S.
\]
Indeed the $i$th diagonal deficit, starting at $i=0$, is the
sum of $|U_j|^2+|V_j|^2$ over $j>i$. If $K>1$, convexity bounds
$-\log t$ on $[K^{-2},1]$ by the chord joining its endpoint values.
Consequently
\[
 0\le-\log t\le C(K)(1-t)\le K^2(1-t),
\]
where $\log K^2\le K^2-1$ gives the last inequality. Summing
over the eigenvalues yields
$0\le-\log\det H_N\le C(K)\tau_N\le K^2S$.
For $K=1$ the matrix is the identity and $\tau_N=0$.
This proves all bounds using the exact factor already obtained.
\end{proof}

For fixed $K>1$ the coefficient $C(K)$ is optimal in
the bound using $\tau_N$. Take $x=K^{-1}$ and
$y=(1-K^{-2})^{1/2}z^j$ with $j\ge1$. Then $P=Q_o=1$ and the
column $(K,0)^t$ is optimal by evaluation at zero. The Gram
matrix is diagonal with $\min(j,N)$ entries $K^{-2}$ followed by
ones. Hence $-\log\E_N(x,y)=\min(j,N)\log K^2=C(K)\tau_N$.
The bound is for each fixed pair. Its use for varying radii
requires separate control of the inverse column and the coefficient
sum.

\begin{corollary}[The winding number from the determinant decay rate]\label{th:bridge:slope}
Let $f,g$ be holomorphic on $\D$, not both identically zero.
Remove their common order $l$ at the origin by writing
$(f,g)=z^l(f_0,g_0)$. For $t<0$ set
\[
 J(t)=-\lim_{N\to\infty}\frac1{2N}
       \log\E_N(f_0(e^t\,\cdot),g_0(e^t\,\cdot)).
\]
Write $\kappa_r^-,\kappa_r^+$ for the limits of the winding
numbers of $\det\Phi$ from Proposition~\ref{th:row:index}
for the original dilated pair through regular radii below and
above $r=e^t$. Then
\begin{equation}\label{th:bridge:slopes}
      \kappa_r^-=l+J'_-(t),\qquad
      \kappa_r^+=l+J'_+(t).
\end{equation}
At a regular radius the two sides give a single winding number.
At a crossing their difference counts the common orders on the circle.
\end{corollary}
\begin{proof}
Put $\nu_b=\min(\ord_b f,\ord_b g)$. By \eqref{th:bridge:bound},
\[
 J(t)=\sum_{\substack{0<|b|<1\\\nu_b>0}}
                  \nu_b(t-\log|b|)_+ .
\]
The sum is locally finite, so the two derivatives count strict
and closed inequalities respectively. Adding $l$ and using
Proposition~\ref{th:row:index} on nearby regular circles
proves \eqref{th:bridge:slopes}. We differentiate the resulting
finite sum locally. There is no interchange of differentiation
with the determinant limit.
\end{proof}

Thus at regular endpoints $r<s$ the change in winding is the sum
of the common orders in $r<|b|<s$. At an exceptional radius the
right limit still tests surjectivity by \eqref{th:dilated:test}.
\begin{example}[A crossing at a simple common zero]\label{th:bridge:linearjump}
For $f=g=z-b$, $0<|b|<1$, the normalized finite determinant equals
$(|b|/\max(r,|b|))^{2N}$ by \eqref{th:bridge:bound}, since the
residual pair consists either of proportional units or of constants.
At $r=|b|$ the limit is one although the block Toeplitz operator misses $1$.
The two one-sided counts refer to nearby regular circles. No
Fredholm index of the square completion $T(\Phi)$ is assigned
at the exceptional radius itself.
\end{example}

\subsubsection{Three inputs and a sharp pencil test (law 20)}
\begin{theorem}[A finite pencil of block Toeplitz operators]\label{th:bridge:pencil}
Let $x,y,h\in\mathcal A$ and suppose $x$ is nonzero on $\T$.
Let $d=\#Z^*(x)$, counting distinct roots. For \emph{any}
$d+1$ distinct complex numbers $t_0,\ldots,t_d$,
\begin{equation}\label{th:bridge:generic}
 \begin{aligned}
 \dim\frac{\HH}{x\HH+y\HH+h\HH}
 &=\sum_{a\in Z^*(x)}\min(\ord_a x,\ord_a y,\ord_a h)\\
 &=\min_{0\le i\le d}\kappa(x,y+t_i h).
 \end{aligned}
\end{equation}
In particular the block Toeplitz operator with three inputs is onto exactly when some
tested pair is onto, equivalently some $\E(x,y+t_i h)>0$.
Fix the pivot $x$ and any finite list of parameters in advance,
allowing repetitions. A decision rule may depend on $x$ and this list.
Its only data about $y,h$ are the ordered pairs
$(\kappa(x,y+th),\E(x,y+th))$ at the listed parameters.
If $d>0$, a rule that decides surjectivity correctly for all
$y,h\in\mathcal A$ exists if and only if the list contains at least
$d+1$ distinct parameters. If $d=0$, no tests are needed.
\end{theorem}
\begin{proof}
Modulo $x\HH$ use the jet decomposition in \eqref{th:row:quotient}.
In each truncated power series ring the ideal generated by $y,h$
is generated by the smaller power of the local variable, capped
at $\ord_a x$. This proves the first equality.

At a fixed root $a$, if both entries vanish to order at least
$\ord_a x$, every parameter gives the right contribution.
Otherwise take the first order at which their Taylor coefficients
are not both zero. Its coefficient in $y+th$ is a nonzero
polynomial of degree at most one in $t$. At most one parameter
at $a$ increases the common order. There are at most $d$ such
exceptions in all, and no parameter reduces any contribution.
This proves the second equality and the tests for surjectivity.

For $d=0$ the first entry is a unit. For $d>0$ the formula
already proves sufficiency. To prove necessity keep $x$ fixed.
If the list uses at most $d$ distinct parameters, assign distinct
labels $t_a$ to $a\in Z^*(x)$ so that every listed parameter occurs
among the labels. Put
\[
 L_a(z)=\prod_{\substack{b\in Z^*(x)\\b\ne a}}\frac{z-b}{a-b},
 \qquad
 y(z)=\sum_{a\in Z^*(x)}L_a(z)^2
 \bigl[-t_a+(1+2t_aL'_a(a))(z-a)\bigr].
\]
At $a$ all other summands vanish to order at least two.
The remaining term gives $y(a)=-t_a$ and $y'(a)=1$.
With $h=1$ the triple is onto. Each tested pencil $y+t_a h$
meets the zero set of $x$ only at $a$, and its zero there is
simple even when the zero of $x$ is multiple. Every test
therefore returns $(1,0)$. Now take $Y(z)=z-b$ and $H=0$
for some $b\in Z^*(x)$. All outputs of the triple $(x,Y,H)$
vanish at $b$, yet every test again returns $(1,0)$.
The complete lists of observations coincide, so no decision rule
using those data can distinguish the two triples.
\end{proof}

The restriction on the data matters. Given the full block
Toeplitz operators for two distinct parameters, one can recover
the symbols by applying the operators to the constant coordinate
vectors and solving for $y,h$ by subtraction.

The scalar test in Proposition~\ref{th:nest:pencil} uses the length
of the list including repetitions. The test using block Toeplitz operators uses only distinct
points and also returns the common multiplicity. On the full disk
even testing all constant parameters may fail.

\begin{example}[Failure of the pencil test for bounded symbols]\label{th:bridge:global}
There are bounded $x,y,h$ for which the block Toeplitz operator with three inputs is onto
while $\mathsf T_{x,y+th}$ fails to be onto for every $t\in\C$.
\end{example}
\begin{proof}
With the principal logarithm put
\[
 x(z)=\exp\left(-\frac{1+z}{1-z}\right),\qquad
 y(z)=\sin(\log(1-z)),\qquad h=y^2-1 .
\]
They are bounded since the Cayley transform has positive real
part and $|\operatorname{Im}\log(1-z)|<\pi/2$.
The identity $y\,y-h=1$ gives surjectivity of the triple.
For fixed $t$, choose a root $w$ of $w+t(w^2-1)=0$ with
$|w|\le1$. For $t=0$ take zero, and otherwise use that the
product of the two roots is $-1$. Solve $\sin u=w$ by solving
the quadratic for $e^{iu}$, whose roots are nonzero.
Since $|\sin u|^2=\sin^2(\re u)+\sinh^2(\operatorname{Im}u)$,
one has $|\operatorname{Im}u|\le\operatorname{arsinh}(1)<\pi/2$.
Thus $z_n=1-\exp(u-2\pi n)$ belongs to $\D$ for large $n$ and
$y(z_n)=w$. The second entry vanishes at those points, while
\[
 \re\frac{1+z_n}{1-z_n}
       =2e^{2\pi n-\re u}\cos(\operatorname{Im}u)-1\longrightarrow\infty .
\]
So $x(z_n)\to0$ and Corollary~\ref{th:row:corona} excludes
surjectivity for this parameter.
\end{proof}

\subsection{Finite Gram determinants, winding numbers and surjectivity}
\label{th:dettest}
\running{2.14\quad Finite determinants and surjectivity}

Can one certify surjectivity on a given disk with just one finite
Gram determinant? We use a normalized determinant on a slightly
larger disk. This makes a common zero on the original circle
detectable.

\subsubsection{A test using two radii}

Let $f,g$ be holomorphic on $\D$, not both identically zero.
For $0<s<1$ put $f_s(z)=f(sz)$ and $g_s(z)=g(sz)$. With
normalized arc measure $m$ set
\[
 \E_{N,s}=\E_N(f_s,g_s)=\det G_N(f_s,g_s)
 \exp\left(-N\int_\T\log(|f_s|^2+|g_s|^2)\dd m\right).
\]
The mean is finite even on a circle containing common zeros,
by local factorization. Put $\nu_b=\min(\ord_b f,\ord_b g)$,
with order $+\infty$ for an identically zero component.
Write $\kappa_r^+=\sum_{|b|\le r}\nu_b$ for the right limit of the
winding numbers in Corollary~\ref{th:bridge:slope}. At a regular
radius this is $-\ind T(\Phi_r)$ for the square completion of
Proposition~\ref{th:row:index}. At an exceptional radius we use
only the count, with no index assigned on the singular contour.

\begin{theorem}[A finite determinant criterion for surjectivity]
\label{th:onefinite}
Suppose $(f(0),g(0))\ne(0,0)$. Write
\[
 J_s=-\lim_{N\to\infty}\frac{\log\E_{N,s}}{2N}
     =\sum_{0<|b|<s}\nu_b\log\frac{s}{|b|}.
\]
Then for every $0<r<s<1$ and every $N\ge1$,
\begin{equation}\label{th:two-radius}
 0\le\kappa_r^+\le\frac{J_s}{\log(s/r)}
       \le\frac{-\log\E_{N,s}}{2N\log(s/r)} .
\end{equation}
For every $0<r<1$, whether or not the entries vanish together at
the origin,
\begin{equation}\label{th:onefinite:test}
 \boxed{\quad
 \mathsf T^{(r)}_{f,g}\text{ is onto}
 \quad\Longleftrightarrow\quad
 \E_{N,s}>(r/s)^{2N}
 \ \text{for some }r<s<1\text{ and }N\ge1 .\quad}
\end{equation}
The strict threshold is sharp.
\end{theorem}
\begin{proof}
First suppose the entries do not vanish together at zero.
One triangular block then has nonzero diagonal, so $\E_{N,s}>0$.
Apply Proposition~\ref{th:bridge:rate} to $(f_s,g_s)$. Its
common zeros on the closed unit disk are $b/s$ with $|b|\le s$,
with orders $\nu_b$. Let $K_s,S_s$ be the constants of that
proposition at $s$. For the normalized residual pair $(U,V)$
its proof gives $K_s^{-2}I\le H_N=G_N(U,V)\le I$ and
$\tr(I-H_N)\le S_s$. Thus \eqref{th:bridge:bound} gives,
with $c_s=\exp(-K_s^2 S_s)>0$,
\[
 c_s e^{-2NJ_s}\le \E_{N,s}\le e^{-2NJ_s},
 \qquad J_s=\sum_{0<|b|<s}\nu_b\log(s/|b|).
\]
Taking logarithms proves the asserted limit and the last
inequality of \eqref{th:two-radius}. Each zero in $|b|\le r$
contributes at least $\nu_b\log(s/r)$ to $J_s$. This proves the
first bound, including zeros on $|b|=r$.

If the strict test holds, \eqref{th:two-radius} gives
$0\le\kappa_r^+<1$. This integer must be zero, so the operator
is onto by \eqref{th:dilated:test}. Conversely, surjectivity
excludes common zeros on $|b|\le r$. The common zero set is
finite on every slightly larger compact disk, so we can fix
$s>r$ below one with no common zero on $|b|\le s$. Then
$J_s=0$ and $\E_{N,s}\ge c_s$ for all $N$. Every $N$ with
$2N\log(s/r)>K_s^2 S_s$ gives $(r/s)^{2N}<c_s$.

If both functions vanish at zero, every output vanishes there
and the first row of each $A_N(f_s,g_s)$ is zero. Both sides of
\eqref{th:onefinite:test} are false. Finally take $f=g=z-b$
with $|b|=r$. Example~\ref{th:bridge:linearjump}
gives $\E_{N,s}=(r/s)^{2N}$ for every $s>r$ and every $N$,
although the operator at $r$ fails to be onto.
\end{proof}

\begin{remark}[What a finite determinant certifies]\label{th:onefinite:bound}
The conclusion concerns the smaller closed disk. For example,
$f=g=z-b$ with $r<|b|<s$ gives $\E_{N,s}=(|b|/s)^{2N}$,
which passes the test even though there is a common zero in
the annulus. If $B_s$ is a certified upper bound for the
logarithmic mean in $\E_{N,s}$, the stronger inequality
$\det G_N(f_s,g_s)e^{-NB_s}>(r/s)^{2N}$ is sufficient, since
its left side is at most $\E_{N,s}$.
\end{remark}

\begin{example}[Equal determinants at a fixed larger radius]\label{th:onefinite:equal}
Fix $0<r<s<1$, $|a|=r$ and $|b|=\sqrt{rs}$. The pairs
\[
  (z-a,z-a),\qquad \big((z-b)^2,(z-b)^2\big)
\]
have identical normalized determinants at $s$ for every $N$,
although only the second operator is onto at $r$.
Indeed, for equal polynomial entries $h$ triangular multiplication
gives $\det G_N(h_s,h_s)=2^N|h(0)|^{2N}$.
Jensen's formula gives normalized values $(|a|/s)^{2N}$ and
$(|b|/s)^{4N}$, both equal to $(r/s)^{2N}$.
The first pair has a common boundary zero at radius $r$.
The second has no common zero in $|z|\le r$, since $|b|>r$.
Thus \eqref{th:dilated:test} distinguishes the two pairs.
For any $s'$ with $r<s'<|b|$ their normalized determinants
are $(r/s')^{2N}$ and $1$, respectively. This explains why
\eqref{th:onefinite:test} allows the larger radius to vary.
\end{example}

\begin{example}[No uniform matrix size]\label{th:onefinite:size}
There is no uniform bound on the matrix size even if $s$ may
be chosen freely. Fix $r$ and an integer $M\ge1$. Take $f=1$,
$g=cz^M$ with $|c|\ge r^{-M-1}$. The first component makes the
operator onto. For every $N\le M$ and $r<s<1$, however,
\[
 G_N(f_s,g_s)=I_N,\qquad
 \E_{N,s}=(1+|c|^2s^{2M})^{-N}\le(r/s)^{2N},
\]
since $|c|^2s^{2M}\ge(s/r)^2$. The pair $(1,0)$ has the same
matrices at these sizes and normalized determinant one.
The boundary mean therefore supplies additional information.
Even surjectivity itself cannot be decided from any prescribed
Taylor segment. For $0<|b|\le r$, the pairs $(1,1)$ and
$(1-(z/b)^M,1-(z/b)^M)$ agree through degree $M-1$,
but the second pair has a common zero at $b$.
\end{example}

\begin{remark}[Open and closed disks]\label{th:onefinite:contact}
If there is no common zero at the origin, the distinction between
one radius and two is also expressed by
\[
 \inf_N\E_{N,r}>0\ \Longleftrightarrow\
 \sum_{|b|<r}\nu_b=0,\qquad
 \mathsf T^{(r)}_{f,g}\text{ onto}\ \Longleftrightarrow\
 \sum_{|b|\le r}\nu_b=0 .
\]
The first equivalence follows from the determinant bounds in the proof of
Theorem~\ref{th:onefinite} at radius $r$, and the second from \eqref{th:dilated:test}.
\end{remark}

\subsubsection{Multipliers and the error in the exponential rate}

\begin{lemma}[A common multiplier]\label{th:onefinite:factor}
For $h$ holomorphic near $\overline\D$ with $h(0)\ne0$, set
$J_{\D}(h)=\int_\T\log|h|\dd m-\log|h(0)|$.
For any $x,y$ holomorphic near $\overline\D$, not both identically zero,
\begin{equation}\label{rh:factor}
 \E_N(hx,hy)=\exp(-2N J_{\D}(h))\,\E_N(x,y).
\end{equation}
\end{lemma}
\begin{proof}
Truncated multiplication gives
$T_N(hx)=T_N(h)T_N(x)$ and the same identity for $y$.
The Gram matrix changes by congruence with $T_N(h)$, whose
determinant is $h(0)^N$. The logarithmic mean in the
normalization increases by $2\int_\T\log|h|\dd m$.
The calculation also applies to bounded holomorphic symbols with
almost everywhere radial limits and finite logarithmic means.
Use any representatives of the traces. Off a null set both
$|h|$ and $|x|^2+|y|^2$ are positive. Thus the logarithm of the
new weight equals $2\log|h|+\log(|x|^2+|y|^2)$ there. Both terms
are integrable. The finite convolution identity only uses the
three Taylor series near zero, so no continuation across $\T$
is needed.
\end{proof}

\begin{lemma}[Exponential remainder for a fixed pair]\label{rh:lem:rate}
Let $x,y$ be holomorphic near $\overline\D$ without a common
zero at zero. Allow common boundary zeros. Write
$d_b=\min(\ord_b x,\ord_b y)$ and
$J=\sum_{0<|b|<1}d_b\log(1/|b|)$.
For the normalized residual pair $(U,V)$ of
Proposition~\ref{th:bridge:rate} put $a_j=|U_j|^2+|V_j|^2$.
There are constants $C,B>0$ and $0<q<1$, depending only on the
pair, such that for every $N\ge1$,
\[
 \E_N(x,y)=e^{-2NJ}(C+e_N),\qquad
 0\le e_N\le S-\tau_N=\sum_{j>N}(j-N)a_j\le Bq^N ,
\]
where $S=\sum_{j\ge1}j a_j$ and $\tau_N=\sum_{j\ge1}\min(j,N)a_j$.
Writing $D_N=e^{2NJ}\E_N(x,y)$, we have the two monotone limits
\[
  D_N\downarrow C,\qquad D_N+\tau_N\uparrow C+S.
\]
In particular, $\E_N(x,y)=e^{-2NJ}(C+O(q^N))$.
\end{lemma}
\begin{proof}
Proposition~\ref{th:bridge:rate} removes the common divisor on the
closed disk. Its boundary zeros contribute zero to $J$.
Thus $D_N:=e^{2NJ}\E_N(x,y)=\det H_N$ for
$H_N=G_N(U,V)$, with $0\le H_N\le I$ and
$D_N\ge\exp(-SK^2)>0$ for a fixed inverse column of norm $K$.

By \eqref{th:row:gram}, $H_N$ is the leading block of $H_{N+1}$.
Write $H_{N+1}=W\diag(\lambda_i)W^*$ with $W$ unitary and
put $b_i=\prod_{k\ne i}\lambda_k$.
The last diagonal cofactor of $H_{N+1}$ is $D_N$.
Since the adjugate is $W\diag(b_i)W^*$ and
$\lambda_i b_i=D_{N+1}$, the last row of $W$, indexed from zero, gives
\[
 0\le D_N-D_{N+1}
   =\sum_i |W_{Ni}|^2 b_i(1-\lambda_i)
   \le 1-(H_{N+1})_{NN}=\sum_{j>N}a_j .
\]
Here $0\le b_i\le1$, and the last equality uses Parseval.
Hence $D_N$ has a positive limit $C$. Also,
\[
 \tau_{N+1}-\tau_N=\sum_{j>N}a_j\ge D_N-D_{N+1}.
\]
Thus $D_N+\tau_N$ is nondecreasing. By monotone convergence
$\tau_N\uparrow S$, where $S$ is finite by analyticity past the
circle. Consequently
\[
 D_N\downarrow C,\qquad D_N+\tau_N\uparrow C+S.
\]
Bounding each sequence by its limit from the appropriate side gives
\[
 0\le e_N:=D_N-C\le S-\tau_N=\sum_{j>N}(j-N)a_j .
\]
Analyticity past the circle gives $a_j\le A q^j$ for some
$A>0$ and $0<q<1$, so $B=Aq/(1-q)^2$ suffices.

One can also obtain the geometric rate from the Schur complement.
Write $H_{N+1}$ with last column $(k^t,1-\delta_N)^t$,
where $\delta_N=\sum_{j>N}a_j$. The last diagonal entry of
$(I-H_{N+1})^2\le I-H_{N+1}$ gives
$\|k\|^2+\delta_N^2\le\delta_N$. For $N\ge1$ the positive
matrix $H_N$ is invertible, with $0\le H_N^{-1}\le K^2I$.
Elimination of the first $N$ coordinates multiplies $\det H_N$
by $1-\delta_N-k^*H_N^{-1}k$. Consequently
\[
 0\le 1-D_{N+1}/D_N
 =\delta_N+k^*H_N^{-1}k\le(1+K^2)\delta_N .
\]
This gives a summable geometric bound on the drops because $D_N\le1$.
The cofactor argument removes the factor $1+K^2$.
\end{proof}

\subsubsection{A function and its square}

For a nonzero holomorphic function $H$ on $\D$, denote by
$\kappa_H^+(r)$ the closed-disk common order of $H,H'$.
The derivative here is taken before dilation. At a regular
radius this count gives the winding number for that pair.
The following difference recovers the zeros missed by the
discriminant of $H$.

\begin{proposition}[Two discriminants and a zero count]\label{th:twodiscriminants}
For every $0<r<1$,
\begin{equation}\label{th:squarecount}
 \kappa_{H^2}^+(r)-\kappa_H^+(r)
     =\sum_{\substack{H(b)=0\\|b|\le r}}\ord_b H=:n_H(r),
 \qquad n_H(r)\le\kappa_{H^2}^+(r)\le2n_H(r).
\end{equation}
More precisely, if $m_H(r)$ counts the distinct zeros of $H$ in
$|z|\le r$, then
\[
 \kappa_H^+(r)=n_H(r)-m_H(r),\qquad
 \kappa_{H^2}^+(r)=2n_H(r)-m_H(r).
\]
Thus $\mathsf T^{(r)}_{H^2,(H^2)'}$ is onto exactly when the two
common orders agree. If $H(0)\ne0$ and $X(z)=H(rz)$, then for every $N\ge1$,
\begin{equation}\label{th:squareidentity}
 \frac{\E_N(X^2,(X^2)')}{\E_N(X,2X')}=
       \exp\bigl(-2N J_{\D}(X)\bigr).
\end{equation}
In \eqref{th:squareidentity} both derivatives are taken after dilation.
\end{proposition}
\begin{proof}
At a zero of order $j\ge1$, the common orders for the two
discriminants are $j-1$ and $2j-1$. Their difference is $j$,
and $j\le2j-1\le 2j$. Summing over the distinct zeros and using
\eqref{th:dilated:test}
prove the first assertions. The denominator in
\eqref{th:squareidentity} is positive because $T_N(X)$ is invertible.
Apply \eqref{rh:factor} to $(X,2X')$ with multiplier $X$.
\end{proof}

\subsubsection{Changing the two input functions}

An invertible change of the two inputs preserves surjectivity.
For comparing a bound on the smallest eigenvalue of one Gram
matrix with a normalized determinant of another, the norms of
the change of variables matter.

\begin{proposition}[Quantitative comparison under a change of inputs]
\label{th:detgapchange}
Let $f,g$ be holomorphic near $\overline\D$ with no common
boundary zero. Let $M$ be a $2$ by $2$ matrix holomorphic there
and not identically zero. Put $[x\ \ y]=[f\ \ g]M$ and take
the outer factor $Q$ of \eqref{th:row:Q} for $(f,g)$.
With $(U,V)=(f,g)/Q$ set
\[
 \begin{aligned}
 a_j&=|U_j|^2+|V_j|^2,&
 S&=\sum_{j\ge1}j a_j,&
 \tau_N&=\sum_{j\ge1}\min(j,N)a_j,\\
 \mu_N&=\lambda_{\min}G_N(x,y),&
 d_N&=\mu_N/\|QM\|_\infty^2,&
 \delta&=\inf_{N\ge1}\mu_N .
 \end{aligned}
\]
The matrix norm is the supremum of the operator norm on $\D$.

\emph{(i) Forward estimates.} No inverse of $M$ is required. At each
size $N\ge1$ with $d_N>0$ we have $d_N\le1$ and
\[
 \E_N(f,g)\ge\exp\bigl(-\chi(d_N)\tau_N\bigr)\ge\exp(-S/d_N),
 \qquad
 \chi(t)=
 \begin{cases}
 -\log(t)/(1-t), &0<t<1,\\
 1, &t=1 .
 \end{cases}
\]
This holds even if $\delta=0$. If $\delta>0$, then
$d=\delta/\|QM\|_\infty^2>0$ and
$\E_N(f,g)\ge\exp(-S/d)$ for every $N\ge1$.

\emph{(ii) Reverse estimate.} If in addition $M^{-1}$ is holomorphic
near $\overline\D$, then for every $N\ge1$,
\[
 \mu_N\ge\E_N(f,g)/\|(QM)^{-1}\|_\infty^2 .
\]
Under this additional hypothesis $\delta>0$ if and only if
$\inf_{N\ge1}\E_N(f,g)>0$.
\end{proposition}
\begin{proof}
Both $Q$ and $1/Q$ are holomorphic near the closed disk, so
$J_{\D}(Q)=0$, $S<\infty$ and $\|QM\|_\infty>0$.
By \eqref{rh:factor}, $\E_N(f,g)=\det H_N$ for
$H_N=G_N(U,V)$. Since $|U|^2+|V|^2=1$ on $\T$, multiplication
by $[U\ \ V]$ is contractive, so $0\le H_N\le I$.
Truncation modulo $z^N$ gives
\[
 A_N(x,y)=A_N(U,V)T_N(QM).
\]
Here $T_N(QM)$ acts on the two-component coefficient blocks.
Its norm is at most $\|QM\|_\infty$ by compression. Taking
squared norms of the adjoint product on each vector yields
\[
 \mu_N I\le G_N(x,y)\le\|QM\|_\infty^2 H_N .
\]
Thus $d_N I\le H_N\le I$. By \eqref{th:row:gram} and Parseval,
\[
 \tr(I-H_N)=\sum_{k=0}^{N-1}\sum_{j>k}a_j=\tau_N\le S .
\]
For $0<d_N<1$ convexity bounds $-\log t$ on $[d_N,1]$ by
its chord $\chi(d_N)(1-t)$. Also $\chi(d_N)\le 1/d_N$
by $\log(1/d_N)\le 1/d_N-1$. Summing over the eigenvalues
gives $-\log\det H_N\le\chi(d_N)\tau_N\le S/d_N$.
At $d_N=1$ we have $H_N=I$ and $\tau_N=0$.
For the uniform assertion, if $\delta>0$ then
$\mu_N\ge\delta$ gives $0<d\le d_N$ at every size. As $S\ge0$,
\[
 \E_N(f,g)\ge\exp(-S/d_N)\ge\exp(-S/d).
\]
Only the forward factorization has been used so far.

Now assume the inverse hypothesis. Truncating the reverse product
gives $A_N(U,V)=A_N(x,y)T_N((QM)^{-1})$. As above,
\[
 H_N\le\|(QM)^{-1}\|_\infty^2G_N(x,y).
\]
Since all eigenvalues of $H_N$ lie in $[0,1]$,
$\det H_N\le\lambda_{\min}H_N\le\|(QM)^{-1}\|_\infty^2\mu_N$.
Taking infima and using the forward bound proves the equivalence.
\end{proof}

\clearpage
\section{Applications in diverse fields}\label{applications}
\running{Applications}

\subsection{Overview}\label{app:intro}
\running{3.1\quad Applications}

Consider two independent oscillators with the same frequency.
Now let one drive the other at that frequency. Can we tell
from the characteristic equation whether a solution grows?
For a simple model, write the oscillations in complex coordinates
and compare the matrices
\[
 A_0=\begin{pmatrix}i&0\\0&i\end{pmatrix},\qquad
 A_1=\begin{pmatrix}i&1\\0&i\end{pmatrix}.
\]
Both matrices have characteristic polynomial $D(\lambda)=(\lambda-i)^2$.
The solutions of $\dot x=A_0x$ are bounded, whereas
$\dot x=A_1x$ has the unbounded solution
$x(t)=e^{it}\binom{t}{1}$.
The common zero of $D$ and its derivative detects the repeated
frequency. To infer growth we need an additional measurement.

Throughout this section we first identify which two functions to
compare. Their common zeros can represent a repeated eigenvalue,
a mode missed by a sensor, or a pole canceled by a numerator.
In a spectral disk, the defect counts common orders. This
count alone leaves open how the Gram eigenvalues approach
zero and how the associated subspaces interact. Retaining those data allows us to estimate spectral
separations and the cost of observing or controlling a system.
We distinguish applications of known tests from new quantitative
estimates and alternative proofs in \S\ref{app:review}.

\begin{center}\small
\renewcommand{\arraystretch}{1.27}
\begin{tabular}{@{}L{.208\linewidth}L{.318\linewidth}L{.415\linewidth}@{}}
\toprule
Field & Question & Conclusion\\ \midrule
Stability \S\ref{app:stability} &
Can a repeated frequency cause growth? &
Generic probes on a disk isolating one frequency recover the
Jordan chain lengths from successive defects.\\
Spectral theory \S\ref{app:spectral} &
How does a pair of eigenvalues merge? &
At an isolated double collision under the range hypothesis,
the limiting Gram bound is of fourth order in the separation
(Theorem~\ref{app:quartic}). Theorem~\ref{app:multi} treats
simultaneous splittings.\\
Differential equations \S\ref{app:pde} &
What can one test for an entire string or with a single heat sensor? &
A global operator detects repeated string modes.
For heat, compressed Gram operators give the leading cost
at a positive unattained minimum time.\\
Scattering \S\ref{app:scattering} &
What can we infer from poles that approach one another? &
On a shared leading lattice we test for eventual coincidence.
At a collision the normalized residues and denominator data
control the small Gram eigenvalues.\\
Inverse spectra \S\ref{app:inverse-field} &
Which gap data come from a sensor? &
At known coupling we characterize the gap sequences of visible
sensors with bounded coefficients and recover the optimal cost.\\
Control \S\ref{app:control-field} &
How robust can feedback be at fixed determinant modulus? &
For complex finite Blaschke data with fixed degrees and weights
we bound the margin. We prescribe singular values at a fixed
denominator.\\
Number theory \S\ref{riemann} &
What does the Hardy discriminant recover for the zeta function? &
Hardy resultant theory rederives the known finite-radius Jensen
criterion for the Riemann hypothesis \cite{Jensen}.\\
\bottomrule
\end{tabular}
\end{center}

In the spectral applications we isolate part of a spectrum in
a disk and form a pair of analytic functions there. A test on
the entire spectrum requires an additional argument at infinity,
as the string and scattering examples will show.
For the collision estimates we first let the matrix size tend
to infinity at fixed symbols and only then let the roots meet.

\subsubsection{A discriminant for spectral multiplicity}\label{app:cert}

Fix a closed disk $\Omega=c+R\overline\D$, $R>0$.
For a closed operator $A$ on a complex Hilbert space $\Hh$, assume
that the spectrum in $\Omega$ consists entirely of isolated points
in the interior, each with a finite-rank Riesz projection.
Explicitly, around each such point $\lambda$ take a small positively
oriented circle $C_\lambda$ enclosing no other point of the spectrum.
Write
\[
 P_\lambda=\frac{1}{2\pi i}\int_{C_\lambda}(\zeta I-A)^{-1}\dd\zeta,
 \qquad m_\lambda=\rank P_\lambda<\infty .
\]
This rank is the \emph{algebraic multiplicity}. The spectral points
in the disk are finite in number by compactness. In
\S\ref{app:jordan} we justify the identification of $\ran P_\lambda$
with the space of generalized eigenvectors under this hypothesis.

A \emph{characteristic function} $D$ is holomorphic near $\Omega$,
has precisely the specified eigenvalues as its zeros there and
satisfies $\ord_\lambda D=m_\lambda$. For a finite matrix
one may take the characteristic polynomial. For a differential
operator one must verify the multiplicities separately. For
example, an Evans function matches bases of solutions decaying
at opposite ends of the line. Under the hypotheses of
\cite[Theorem 4.1]{Sandstede}, its zeros have the required orders.

\begin{definition}[The local discriminant and the defect]\label{app:disclocal}
Transport the disk to unit coordinates by writing $\lambda=c+Rz$.
To test simplicity, pair the characteristic function with its
derivative in the new coordinate. Put
\[
 f(z)=D(c+Rz),\qquad g(z)=f'(z)=R D'(c+Rz).
\]
For bounded analytic $f,g$ on $\D$ we write $\diagrow fg$ for the
Hardy-space resultant operator of Definition~\ref{th:resultant:def}.
It acts by $\diagrow fg(u,v)=fu+gv$ on $H^2(\D)\oplus H^2(\D)$.
When $f'$ also belongs to $H^\infty$, we call the resultant for
$(f,f')$ the \emph{Hardy discriminant} of $f$. In the local test
this boundedness follows from extension across the circle.
The discriminant vanishes precisely when $\diagrow f{f'}$ fails to be
surjective. In increasing monomial order the block Toeplitz
matrix of $\diagrow fg$ has constant blocks $(f_j,g_j)$
on the $j$th lower diagonal, where $f_j,g_j$ are the Taylor
coefficients. Denote by
\[
 \nf(f,g)=\codim\overline{\ran\diagrow fg}
          =\dim(\ran\diagrow fg)^\perp
\]
its \emph{defect}, with values in $\mathbb N\cup\{\infty\}$.
This counts the independent directions in $H^2$ orthogonal to
every attainable function. Passing to the closure preserves the
orthogonal complement by continuity of the inner product.
For a closed range the quotient is isomorphic to that complement
by orthogonal projection. Thus defect zero then means surjectivity,
and in finite codimension the definition agrees with the quotient
dimension used for regular pairs. For $f=g=0$ the defect is infinite.
\end{definition}

\textbf{We now apply the theory of Hardy resultants to count repeated
eigenvalues.} By Proposition~\ref{th:row:jets}, a zero of order $m$
in $f$ contributes the smaller of $m$ and $m-1$ to the defect of
$(f,f')$. This gives the following local test.

\begin{proposition}\label{app:loc}
In the spectral disk above, the block Toeplitz operator has closed range and
\begin{equation}\label{app:disc}
 \nf(f,f')=\sum_{\substack{\lambda\in\Omega\\D(\lambda)=0}}(m_\lambda-1).
\end{equation}
Surjectivity is equivalent to algebraic simplicity throughout
the disk. If the total count with multiplicity is $M$, then
$M-\nf(f,f')$ is the number of distinct eigenvalues.
\end{proposition}
\begin{proof}
The affine map $z\mapsto c+Rz$ preserves orders since $R\ne0$.
In particular $f'(z)=R D'(c+Rz)$, and $f$ does not vanish
on the boundary. We first identify the range for a general pair.
For any pair analytic across the circle and with no simultaneous
boundary zero, take the finite Blaschke product $B$ of its
common zeros with minimum orders. The quotients $p=f/B,q=g/B$
have no simultaneous zero on $\overline\D$. For $p\not\equiv0$
choose a polynomial $v$ matching the jets of $1/q$ at every
closed-disk zero of $p$ through one less than its order.
Then $u=(1-vq)/p$ is bounded analytic and $up+vq=1$.
If $p=0$, use $v=1/q$. Thus the range is $BH^2$. The
quotient by this range consists of the Taylor jets at the zeros
of $B$, since polynomial interpolation is onto and division
by an inner factor preserves the Hardy norm when the zeros cancel.
The range is closed because multiplication by $B$ is an isometry.
For $g=f'$ a zero of order $m_\lambda$ contributes exactly
$m_\lambda-1$ jets. Summing these dimensions proves
\eqref{app:disc}. Subtracting the sum from $\sum_\lambda m_\lambda$
counts the distinct eigenvalues, including the case of an empty disk.
\end{proof}

Multiplication of $D$ by a holomorphic unit, a function with no
zeros near the disk, preserves these
orders. The derivative acquires an extra multiple of $D$, which
leaves the generated ideal unchanged. Explicitly, multiplication
by a unit $u$ acts on $(D,D')^t$ by the lower
triangular matrix with diagonal $u,u$ and lower entry $u'$.
Its determinant $u^2$ is a unit. Numerical bounds depend
on the chosen normalization. A zero value of the defect also
allows an empty disk. Existence of a simple eigenvalue can be
certified by pairing this test with a positive argument-principle
count of $D$.

\begin{remark}[The Gram lower bound and right inverses]\label{app:gramlocal}
For quantitative estimates we also use the \emph{Gram lower bound}.
This is the largest constant $\Gamma$ such that the Gram operator
$\diagrow fg\diagrow fg^*$ is at least $\Gamma I$. In the notation
of Section~\ref{theory}, for $f,g\in H^\infty$ it satisfies
\[
 \Gamma(f,g)=\inf_{\|h\|=1}\|\diagrow fg^* h\|^2
             =\lim_{N\to\infty}\lambda_{\min}(G_N)=\gamma(f,g)^2.
\]
Here $\diagrow fg^*$ means the adjoint of the block Toeplitz operator, and $\gamma$
is the gap in \eqref{th:row:gram}. Write $R=\diagrow fg$.
The quadratic form of $G_N$ is $\|R^*h\|^2$ on the first $N$
monomials because the adjoints preserve their span. Extending a
coefficient vector by zero leaves this form and its norm unchanged.
Thus the minima over the finite unit spheres decrease. The union
of these spheres is dense in the full unit sphere by normalized
polynomial approximation. Continuity gives the stated limit.

Consequently $\Gamma>0$ exactly when $R$ is onto, equivalently
when the Hardy-space resultant is nonvanishing. In that case put
$P=(RR^*)^{-1}$ and $X_0=R^*P$. Then $RX_0=I$,
$\ran X_0\perp\ker R$ and $X_0^*X_0=P$. For every bounded right
inverse $X$ and every $h$, $R(X-X_0)h=h-h=0$.
Hence $\langle X_0h,(X-X_0)h\rangle=\langle Ph,R(X-X_0)h\rangle=0$ and
$\|Xh\|^2=\|X_0h\|^2+\|(X-X_0)h\|^2$.
Hence $\min_{RX=I}\|X\|=\|X_0\|=\sqrt{\|P\|}=1/\sqrt\Gamma$,
where the last equality uses the optimal lower bound for $RR^*$.
For the two matrices above and any
disk containing $i$ in its interior, the block Toeplitz operator for the discriminant has
defect one and $\Gamma=0$ in both cases.
\end{remark}

\subsection{Stability theory}\label{app:stability}
\running{3.2\quad Stability theory}

We show how to recover the powers of time that can occur in a
solution at a repeated frequency by comparing the original system
with a sequence of finite-rank perturbations.

\subsubsection{Distinguishing a crossing from a Jordan block}\label{app:jordan}

Take $A,\Omega,D$ as in \S\ref{app:cert}. On the finite-dimensional
spectral subspace $\ran P_\lambda$ a Jordan
chain $v_1,\ldots,v_k$ satisfies $(A-\lambda I)v_j=v_{j-1}$
with $v_0=0$ and $v_1\ne0$. For $\re\lambda=0$ the solution from $v_k$ is
\[
 u(t)=e^{\lambda t}\sum_{j=0}^{k-1}\frac{t^j}{j!}v_{k-j},
 \qquad
 \lim_{t\to\infty}\frac{\|u(t)\|}{t^{k-1}}
      =\frac{\|v_1\|}{(k-1)!}>0 .
\]
Indeed, differentiation and the chain relations give $u'=Au$
on the spectral subspace. After division by $t^{k-1}$ all lower
powers vanish in the limit, and the exponential has modulus one.
An eigenvalue is \emph{semisimple} when all its chains have length
one and \emph{defective} otherwise. The number of blocks is the
geometric multiplicity, the dimension of the eigenspace.

Write $\kappa_1(\lambda)\ge\kappa_2(\lambda)\ge\cdots$ for
the block lengths in a Jordan basis, padded by zeros. To measure
them we choose $p$ inputs through a bounded map $U:\C^p\to\Hh$
and $p$ outputs through a bounded map $V:\Hh\to\C^p$. We call
this pair a probe. Write $\mathcal R(\zeta)=(\zeta I-A)^{-1}$.
For $p\ge1$ define the first function below initially off the spectrum
and use its holomorphic extension, proved in Theorem~\ref{app:blocks},
in the definition of $d_p$.
\begin{equation}\label{app:probe}
 D_p(\zeta)=D(\zeta)\det\big(I_p+V\mathcal R(\zeta)U\big),
 \qquad d_p=\nf(f,D_p(c+R\,\cdot)).
\end{equation}
Set $d_0=\sum_{\lambda\in\Omega\cap\sigma(A)}m_\lambda$. Generic
removal of the longest chains by low-rank perturbations is classical
\cite{Moro}.

\textbf{We now apply the theory of Hardy resultants to the original and
perturbed characteristic functions.} The defect $d_p$ counts how much
of the original multiplicity survives a generic $p$-channel probe.
On a disk containing one eigenvalue, the drop from $d_{p-1}$ to
$d_p$ gives the length of its $p$th longest Jordan block.

\begin{theorem}\label{app:blocks}
Suppose $\partial\Omega$ lies in the resolvent set of $A$ and all
spectral points in $\Omega$ are isolated with finite-rank Riesz
projections. Let $D$ be a characteristic function as above. For
every bounded probe $(U,V)$ the function $D_p$ in \eqref{app:probe}
extends holomorphically to a neighborhood of $\Omega$.
For generic probes with $p$ channels, simultaneously for
$\lambda\in\Omega\cap\sigma(A)$,
\[
 \ord_\lambda D_p=\sum_{i>p}\kappa_i(\lambda),\qquad
 d_p=\sum_{\lambda\in\Omega\cap\sigma(A)}\sum_{i>p}\kappa_i(\lambda).
\]
For generic probes with $p-1$ and $p$ channels, using $d_0$ when $p=1$,
\[
 d_{p-1}-d_p=\sum_{\lambda\in\Omega\cap\sigma(A)}\kappa_p(\lambda).
\]
Here generic means outside a finite union of zero sets of nonzero
continuous polynomials in the two probe maps, varied over the full
spaces of bounded operators between the indicated spaces.
\end{theorem}
\begin{proof}
\emph{Spectral reduction.}
Fix $\lambda$ and put $P=P_\lambda$. The resolvent maps into
the domain with its graph norm, since
$A\mathcal R(\xi)=\xi\mathcal R(\xi)-I$. Thus $P$ maps into the
domain, commutes with $A$ there and commutes with the resolvents.
For $\zeta$ inside $C_\lambda$ and $\zeta\ne\lambda$ the resolvent
identity gives
\[
 (I-P)\mathcal R(\zeta)=
 \frac{1}{2\pi i}\int_{C_\lambda}
             \frac{\mathcal R(\xi)}{\xi-\zeta}\dd\xi .
\]
The right side is holomorphic throughout the interior, also in
the graph norm. Integrating over a smaller circle about $\lambda$
gives $(I-P)P=0$. On $\ker P$ the extension at $\lambda$ is the
inverse of $\lambda I-A$ on that subspace, by taking limits in
the two inverse identities. Thus every generalized eigenvector
at $\lambda$ belongs to $\ran P$. The restriction of $A$ to
$\ran P$ is a finite matrix whose only possible eigenvalue is
$\lambda$. Indeed on an eigenvector with eigenvalue $\mu$ the
integrand for $P$ acts by $(\xi-\mu)^{-1}$, whose integral divided
by $2\pi i$ is zero for $\mu$ outside the circle. Also $P\ne0$,
since otherwise the complementary inverse would exist on all
of $\Hh$. By Cayley--Hamilton the restriction of $A-\lambda I$
to $\ran P$ is nilpotent. This proves the claimed identification
and $\sum_i\kappa_i(\lambda)=m_\lambda$.

The disk coordinates preserve these lengths. Write
$\widetilde A=(A-cI)/R$ and $\lambda=c+Rz$. The change of variable
in the contour integral preserves the Riesz projection.
If $(\widetilde A-zI)e_j=e_{j+1}$ for $0\le j<k$, with $e_k=0$,
then $(A-\lambda I)R^je_j=R^{j+1}e_{j+1}$.
These nonzero rescalings of the basis vectors preserve the basis,
including for a closed operator with a proper domain.

\emph{Pole orders.}
Put $w=\zeta-\lambda$. On a Jordan block of length $k$, the matrix
$wI-J_k(0)$ has determinant $w^k$ and a minor of size $k-1$
equal to $\pm1$ (use the first $k-1$ rows and last $k-1$ columns).
For $k>1$ move that minor to the upper left and eliminate the
last row and column using its holomorphic inverse. The remaining
scalar is a unit times $w^k$ by the determinant formula. For $k=1$
the entry is already $w$. Thus, up to left and right multiplication
by holomorphically invertible matrices, the block is
$\diag(1,\ldots,1,w^k)$. After inversion and composition with
the probe maps, we obtain
\[
 I_p+V\mathcal R(\lambda+w)U
 =H(w)+\sum_{i=1}^{b}w^{-\kappa_i(\lambda)}a_i(w)b_i(w),
\]
where $b$ is the number of blocks, $H$ is holomorphic and
$a_i,b_i$ are holomorphic columns and rows, respectively.
In the multilinear expansion of the determinant, selecting the
same summand in two columns gives proportional columns. Hence
the pole order is at most
$K_p=\sum_{i=1}^p\kappa_i(\lambda)\le m_\lambda$.
Multiplication by $D$ cancels every pole. This proves the
extension, since the boundary is compact and in the resolvent set.

\emph{Generic equality.}
For each of the longest $\min(p,b)$ chains send a separate input
basis vector to its last vector and read its first coordinate
with the corresponding output. Extend the coordinate functionals
by composing with $P$ and set all unused channels to zero.
The first coordinate of the resolvent applied to the last vector
of a chain of length $k$ is $w^{-k}$ by the finite geometric
series. Thus the determinant for this probe is
$\prod_{i=1}^{\min(p,b)}(1+w^{-\kappa_i(\lambda)})$.
Thus the coefficient of $w^{-K_p}$ is nonzero for this probe.
For arbitrary probes, expand by columns as above. Choose a set
$I$ of columns and an injection $\sigma\colon I\to\{1,\ldots,b\}$
with $\sum_{j\in I}\kappa_{\sigma(j)}(\lambda)=K_p$.
Form the matrix $C_{I,\sigma}$ with column $a_{\sigma(j)}(0)$
for $j\in I$ and column $H(0)_j$ otherwise. The coefficient is
\[
 \sum_{I,\sigma}\det C_{I,\sigma}
        \prod_{j\in I}(b_{\sigma(j)}(0))_j .
\]
Indeed smaller pole orders cannot contribute, and at maximal
order only constant Taylor coefficients enter. Each $a_i(0)$
depends linearly on $V$, each $b_i(0)$ linearly on $U$, and
$H(0)=I_p+V R_0 U$ for a fixed bounded regular part $R_0$.
All these dependences are continuous, so the sum is a continuous
polynomial in the probes. Its nonvanishing set is open and dense,
since on the line to the explicit probe only finitely many
parameter values can be roots. Intersect these open dense sets
over the finitely many $\lambda$. For such probes the order
of $D_p$ is exactly $m_\lambda-K_p$ at each eigenvalue.

\emph{Passage to the Hardy defect.}
Since $D$ is nonzero on the boundary, the two symbols in
\eqref{app:probe} have no common boundary zero. By
Proposition~\ref{th:row:jets}, their defect is the sum of the
minimum orders at the zeros of $D$. The order of $D_p$ just
found is at most $m_\lambda$ and is unchanged by the invertible
affine substitution. This gives the asserted $d_p$ and, by
subtraction, its successive differences.
\end{proof}

\begin{example}[Why the finite-rank hypothesis is needed]\label{app:volterraprobe}
Finite dimension of the space of generalized eigenvectors alone
does not suffice. Let $A=0\oplus J$ on $\C\oplus L^2(0,1)$, where
$(Jh)(x)=\int_0^x h(y)\dd y$. For $j\ge1$ the kernel of $J^j$ is
$(x-y)^{j-1}/(j-1)!$ on $0<y<x<1$ and zero elsewhere. Convolution
gives $\|J^j\|\le1/j!$. Thus $\sigma(A)=\{0\}$, and the Riesz
projection is $I$, by integrating the resolvent series on a large
circle. But $J$ is injective, so $\ker A^j=\C\oplus0$ for all $j$.
Using only that dimension would allow $D(\zeta)=\zeta$. For
$Uu=(0,u\mathbf1)$ and $V(c,h)=\int_0^1h(x)\dd x$ we have
$((\zeta I-J)^{-1}\mathbf1)(x)=\zeta^{-1}e^{x/\zeta}$ by the
same series. Formula~\eqref{app:probe} would give
$D_1(\zeta)=\zeta e^{1/\zeta}$, with an essential singularity.
\end{example}

\begin{remark}[A semisimplicity test for neutral modes]\label{app:neutral}
For generic probes, Proposition~\ref{app:loc} and Theorem~\ref{app:blocks}
give
\begin{equation}\label{app:jcount}
 \nf(f,f')-d_1=\sum_{\lambda\in\Omega\cap\sigma(A)}(\kappa_1(\lambda)-1).
\end{equation}
It vanishes exactly when every eigenvalue in the disk is
semisimple. Even for a fixed nongeneric probe, a strictly
positive left side proves a defect, because cancellation
can only increase $d_1$. A zero difference in that situation
is inconclusive. The smallest channel count $p$ generically giving a
surjective block Toeplitz operator in \eqref{app:probe} equals the largest geometric
multiplicity in a nonempty disk. By localization to disks
containing one spectral point, the successive differences
recover every Jordan block there.
\end{remark}

In finite dimensions the identity
$D_p=\det(\zeta I-A+UV)$ holds for $D=\det(\zeta I-A)$ by
the matrix determinant lemma. Indeed off the spectrum one
factors out $\zeta I-A$ and interchanges the two rectangular
factors in $\det(I+XY)=\det(I+YX)$. Analytic continuation
then gives the identity through the eigenvalues.
The generic removal of the
largest blocks is classical \cite{Moro}. The point of
\eqref{app:probe} is to read this information from scalar Hardy
pairs and to use finite-dimensional probes for closed operators.
Restricting to physically prescribed sensors or forces may
destroy genericity.

\begin{example}[Two identical scalar discriminants]\label{app:exj}
On $(0,\pi)$ take two-component Dirichlet data and
\[
 u_t=u_{xx}+(I+N)u,\qquad
 N=0\quad\text{or}\quad N=\begin{pmatrix}0&1\\0&0\end{pmatrix}.
\]
In $|\lambda|\le1$ only the first sine mode occurs. Its
characteristic function is $D(\lambda)=\lambda^2$ in both
problems. The scalar defect $\nf(D,D')$ is one. On this mode
choose $U=e_2$ and $V=(1,1)$, with $V$ zero on higher modes.
Then
\[
 D_1(\lambda)=\lambda^2+\lambda+N_{12}.
\]
The two values of $d_1$ are one and zero. The first evolution
is bounded. In the second the neutral mode evolves by $I+tN$
and grows linearly for some initial data. All higher modes
carry the additional factor $e^{-(n^2-1)t}$ and decay uniformly.
\end{example}

Thus a neutral spectral cluster can be tested for polynomial
growth once its location has been established. For a general
PDE, conclusions about the whole evolution also require
information about the complementary semigroup. Neither the
sign of the spectral abscissa nor a bound for transient growth
is supplied by the scalar discriminant alone.

\subsubsection{A travelling front and its translation mode}

\begin{example}[The linearization of a travelling front]\label{app:front}
Translating a travelling wave changes its position while
preserving its shape. Differentiating the family of translates
therefore gives a neutral mode. We ask whether it is the only one.
Consider $u_t=u_{xx}+u-u^3-u_x$ on the line. In the coordinate
$\xi=x-t$ the front $U(\xi)=\tanh(\xi/\sqrt2)$ is stationary
by substitution. Its linearization on $L^2(\R)$ with domain
the Sobolev space $H^2(\R)$ is the self-adjoint operator
\[
 L=\partial_\xi^2-2+3\operatorname{sech}^2(\xi/\sqrt2).
\]
The decaying potential is relatively compact by local Rellich
compactness and smallness of its tail in sup norm. Thus the
essential spectrum is $(-\infty,-2]$ by Weyl's theorem. For
the classical spectrum in the opposite sign convention see
\cite{Kink}. We compute the decaying-solution determinant in
the spirit of \cite{Sandstede}.

Set $y=\xi/\sqrt2$, $\kappa=\sqrt{4+2\lambda}$ with
$\re\kappa>0$. The equation is
$V''+(6\operatorname{sech}^2 y-\kappa^2)V=0$.
Direct differentiation using $(\tanh y)'=1-\tanh^2 y$
gives a right decaying solution
\[
 V_+(y)=e^{-\kappa y}
 \frac{\kappa^2+3\kappa\tanh y+3\tanh^2 y-1}
      {(\kappa+1)(\kappa+2)},\qquad V_-(y)=V_+(-y).
\]
Here the decaying space at an end means the space of solutions
square integrable at that end. The displayed solution decays
exponentially there. Each spans the corresponding space, since two square integrable
solutions at one end have zero Wronskian there by the equation
and local derivative estimates. The Wronskian
$V_-V_+'-V_-'V_+$ at zero divided by $-2\kappa$ is
\[
 D=\frac{(\kappa-1)(\kappa-2)}{(\kappa+1)(\kappa+2)}
   =z\,\frac{3z-1}{3-z},\qquad \kappa=\frac{1+z}{1-z}.
\]
It vanishes exactly at $\lambda=-3/2,0$, simply. The modes
are simple also by self-adjointness and the one-dimensional
decay spaces. The zero mode is $U'$ by differentiation.
The spectral theorem gives decay at rate $3/2$ on $(U')^\perp$.

\textbf{The Hardy discriminant gives a quantitative simplicity test
for the front.}
Removing the analytic unit gives $p=z(z-1/3)$. Since
$(p')^2-4p=1/9$, the column $9(-4,p')^t$ is a right inverse
of the block Toeplitz operator. Consequently
$\Gamma(p,p')\ge[81(16+49/9)]^{-1}$.
This quantitative certificate uses the polynomial normalization.
The stability conclusion here concerns the linearized equation.
\end{example}

\subsection{Spectral theory}\label{app:spectral}
\running{3.3\quad Spectral theory}

The preceding example used the zeros of an explicit formula.
Often one can compute a few Taylor coefficients accurately
without locating any zeros. We give a finite certificate of simplicity and compute the leading
coefficient in the fourth-power decay of the Gram lower bound when
two eigenvalues coalesce. For several simultaneous collisions,
Theorem~\ref{app:multi} gives relative bounds on the individual small
eigenvalues, including ones too small to resolve by a common additive
error estimate.

\subsubsection{A finite simplicity certificate}\label{app:finite-test}

Write $T_N(h)=(h_{i-j})_{0\le i,j<N}$ with negative coefficients
set to zero. Set
\[
 R_N=[T_N(f)\ T_N(g)],\quad G_N=R_N R_N^*,\qquad
 s_N=\sqrt{\lambda_{\min}(G_N)}.
\]
Here $s_N$ is the smallest of the $N$ singular values of the
$N$ by $2N$ matrix $R_N$, equivalently the minimum of $\|R_N^*x\|$
over unit output vectors $x$. The column order differs from the
block order by a permutation.
The finite-section relation with analytic right inverses is
studied in \cite{WahlsBochePohl2009,WB}.

\textbf{We now apply the theory of Hardy resultants to a finite
Taylor expansion.} For $(f,f')$, a positive least singular value
of a finite section of the block Toeplitz operator cannot certify simplicity. We subtract an
explicit bound for the omitted coefficients. When the resulting bound is positive, it
excludes every multiple zero in the chosen subdisk.

\begin{theorem}\label{app:finite}
Let $f,g\in H^2$, not both zero, and let
$M_2\ge0$ satisfy $M_2^2\ge\|f\|_2^2+\|g\|_2^2$. For $0<r<1$, put
\[
 \delta_N=s_N-\frac{K_N(r) M_2 r^N}{\sqrt{1-r^{2N}}},
 \qquad K_N(r)=\sqrt{\min\{N,(1+r)/(1-r)\}}.
\]
Then $(|f(z)|^2+|g(z)|^2)^{1/2}\ge\delta_N$ for $|z|\le r$.
There is no common zero in this closed subdisk if and only if
$\delta_N>0$ for some $N$, in which case this holds for all
sufficiently large $N$.

For inexact data either of the following quantities may replace
$s_N$ in the pointwise lower bound, with $x_+=\max(x,0)$ and
errors measured in operator norm.
\begin{align*}
 \big(s_{\min}(\widehat R_N)-\varepsilon_N\big)_+
 &\quad\text{if }\|\widehat R_N-R_N\|\le\varepsilon_N,\\
 \sqrt{\big(\lambda_{\min}(\widehat G_N)-\eta_N\big)_+}
 &\quad\text{if }\widehat G_N=\widehat G_N^*,\quad
                 \|\widehat G_N-G_N\|\le\eta_N .
\end{align*}
In either case $M_2$ must still bound the joint norm of the
true symbols.
\end{theorem}
\begin{proof}
Apply $R_N^*$ to $k=(1,\bar z,\ldots,\bar z^{N-1})^t$.
Its two outputs differ from $\overline{f(z)}k,\overline{g(z)}k$ by tails. Up to complex
conjugation and reversing the entries, the error from $f$
is $z^N A_z(f_j)_{j\ge1}$, where
$(A_z u)_k=\sum_{j\ge k}u_j z^{j-k}$ for $1\le k\le N$.
The entries of $A_z A_z^*$ have moduli
$|z|^{|k-l|}/(1-|z|^2)$, so the row sum bound gives
$\|A_z\|^2\le K_N(r)^2/(1-|z|^2)$. Combine both tails
and divide by $\|k\|$. The nonconstant coefficients alone
suffice in this norm bound. For every unit $x$ we have
$\|R_N^*x\|\ge\|\widehat R_N^*x\|-\varepsilon_N$ in the first
case and
$\ip{G_Nx}{x}\ge\ip{\widehat G_N x}{x}-\eta_N$ in the second.
Taking infima bounds $s_N$ and $s_N^2$, respectively.
Both are nonnegative, so the positive parts and square root
give the asserted substitutes.

Conversely, if there is no common zero for $|z|\le r$, there
is a slightly larger closed disk of radius $\rho<1$ with
the same property. The interpolation argument of
Proposition~\ref{app:loc} gives $uf+vg=1$ there with $u,v$
analytic past that disk. Their coefficients are $O(\rho^{-j})$.
The column of $T_N(u),T_N(v)$ is an exact right inverse of
$R_N$ by truncated convolution. Its norm is $O(\rho^{-N})$ by
summing the shifted diagonals. Thus $s_N\ge C\rho^N$ for some
$C>0$, which dominates the subtracted term.
\end{proof}

\begin{remark}[Accuracy and separation in the finite test]\label{app:finiteaccuracy}
Eventual detection in Theorem~\ref{app:finite} concerns exact
data. For example, take $f(z)=z-b$ with $r<b<1$ and $g=0$.
There is no common zero in the prescribed disk, yet testing
$R_N^*$ on $(1,b,\ldots,b^{N-1})^t$ gives $s_N\le b^N$.
Even for computed matrices equal to the exact ones, a fixed
positive error allowance in either test then makes its lower
estimate of $s_N$ zero for all sufficiently large $N$.

For $g=f'\in H^2$, the coefficients through $f_N$ suffice given
the norm bound, since $g_j=(j+1)f_{j+1}$. In the chart
$f(z)=D(c+Rz)$, $R>0$, each zero with $|z|\le r$ satisfies
$R|D'(c+Rz)|=|f'(z)|\ge\delta_N$, even if it is the only zero there. If $L>0$ bounds $|f''|$ there, any two distinct eigenvalues
in the subdisk are separated by at least $2R\delta_N/L$.
Taylor's formula along the segment between their zeros gives
this bound. A failed finite test alone proves no collision.
\end{remark}

\topic{A reproducible example with complex Robin data}

The following example illustrates how to use the same coefficient
calculation for a family of boundary conditions. At the unperturbed
parameter the two roots can also be found explicitly.

Consider $-u''=36z u$ on $(0,1)$, $u(0)=0$,
$u'(1)+\alpha u(1)=0$, with $|\alpha|\le1/100$ and
$\alpha\in\C$. The solution with $u'(0)=1$ gives the entire
characteristic function
\[
 f_\alpha(z)=f(z)+\alpha p(z),\qquad f(z)=\cos(6\sqrt z),
 \quad p(z)=\frac{\sin(6\sqrt z)}{6\sqrt z}.
\]
The eigenvalues in the $z$ variable are the zeros with their
orders. Indeed the resolvent correction for a solution $w$
with zero initial data is the normalized initial solution times
$-(w'(1)+\alpha w(1))/f_\alpha(z)$. At a zero the numerator
can be made nonzero by prescribing $w=x^2$ and using its
inhomogeneous forcing there. The resolvent thus has the full
pole order and the eigenspace is one-dimensional.

\begin{proposition}\label{app:robin}
There are exactly two eigenvalues in $|z|\le2/3$ for all these
boundary parameters. They are simple and separated by more
than $1/3$ in the $z$ variable. The finite certificate alone
gives separation greater than $7/9025$.
\end{proposition}
\begin{proof}[Finite certificate and root count]
With $w=6\sqrt z$ on the boundary, $|w|=\sqrt{24}$.
Writing $d$ for the distance of $\re w$ to the nearest
real cosine zero, one has
\[
 |\cos w|^2=\sin^2 d+\sinh^2(\operatorname{Im}w)
   \ge (2/\pi)^2(d^2+(\operatorname{Im}w)^2).
\]
The distance to the nearest zero is at least
$\sqrt{24}-3\pi/2$, so $|\cos w|>1/10$. Since
$|\sin w|^2\le1+|\cos w|^2$, Rouch\'e's theorem gives the
count for $f_\alpha$ from the two unperturbed zeros
$(\pi/12)^2,(3\pi/12)^2$.

To prove simplicity first take $\alpha=0$, $N=24$ and
$f_j=(-36)^j/(2j)!$, $p_j=f_j/(2j+1)$. The exact calculation
on page~\pageref{appx:robin} of Appendix~\ref{appx:applications}
gives positive leading principal
minors for $25G_{24}(f,f')-16I$. By Sylvester's criterion,
$s_{24}>4/5$. The absolute Taylor sums bounded there give
$M_2=650$ and a tail in Theorem~\ref{app:finite} below $9/100$, since $K_{24}(2/3)^2=5$.
On $|z|\le2/3$ the same sums bound the norm of $(p,p')$ by
$43$ and $|f_\alpha''|$ by $722$.
Hence the joint norm for $f_\alpha,f_\alpha'$ exceeds
$4/5-9/100-43/100=28/100$. Apply the separation estimate.
\end{proof}

\begin{proof}[Second proof and sharper separation]
Put $w^2=36z$. At $z=0$ the linear solution cannot satisfy
the two boundary conditions unless it vanishes. For $w\ne0$
use $u(t)=\sin(wt)$ and put
\[
  D(w)=w\cos w+\alpha\sin w .
\]
The two signs of $w$ give the same eigenvalue. We choose
$\re w\ge0$. Every nonzero root has $|w|>1/2$. Indeed for
$|w|\le1$ the exponential series gives
$|\sin w|\le 2|w|$ and $|\cos w-1|\le |w|^2$, which exclude
$0<|w|\le1/2$. Hence at a root
\[
 |\cos w|\le|\sin w|/50,\qquad
 |\sin w|^2\le 1+|\cos w|^2,\qquad |\cos w|<1/40.
\]
If $|w|\le\sqrt{24}$ we may choose $a=\pi/2$ or $3\pi/2$ with
$|\re w-a|\le\pi/2$. Put $h=w-a$. Since
$|\sin h|^2=\sin^2(\re h)+\sinh^2(\operatorname{Im} h)$,
we have $|\re h|\le\pi/80$ and $|\operatorname{Im} h|\le1/40$.
In particular $|h|\le9/100$.

Conversely, for either center the equation is equivalent on
$|h|\le1/10$ to the fixed point equation
\[
 h=\Phi_a(h):=h-\sin h+\alpha\frac{\cos h}{a+h}.
\]
There $|a+h|\ge1$, $|\sin h|\le1/5$ and $|\cos h|\le2$.
Thus $|\Phi_a'|\le 1/100+(1/5+2)/100<1/2$.
Since $|\Phi_a(0)|\le1/100$, the closed disk maps into itself.
Its unique fixed point satisfies $|h|\le9/100$ by the same
sine estimate. Both frequencies lie in $|w|<\sqrt{24}$,
as $14/5<\pi<16/5$ and $3\pi/2+9/100<\sqrt{24}$.
The two disks have positive real part and are disjoint.
The reverse triangle inequality gives
\[
 |z_2-z_1|\ge
 \frac{(3\pi/2-9/100)^2-(\pi/2+9/100)^2}{36}>\frac13.
\]
A common zero of $D,D'$ with $w\ne0$ would satisfy
$w^2=-\alpha(1+\alpha)$, contradicting $|w|>1/2$.
Since $D(w)=w f_\alpha(w^2/36)$, both roots in $z$ are simple.

One can also rule out associated vectors directly.
For a nonzero eigenfunction $u(t)=v_0\sin(wt)/w$, suppose
$y''+w^2y=-36u$ with the same boundary conditions.
Then $w^2y(t)-18v_0t\cos(wt)$ solves the homogeneous equation
and vanishes at zero. It must satisfy the right boundary
condition, being a multiple of $\sin(wt)$. Its right boundary
value is $-18v_0D'(w)\ne0$, a contradiction.
\end{proof}

\subsubsection{A fourth-power law at a collision}\label{app:fourth}

For a fixed-degree polynomial with a single double root and all
other roots simple, the discriminant has a squared separation
factor. The Sylvester matrix for the polynomial and its derivative
has nullity one at this collision, so the product of its other
singular values tends to a positive constant under continuous
perturbation of fixed degree. Squaring the least singular value
therefore gives a fourth power.

\textbf{We use the Hardy Gram lower bound to measure the separation
of the two zeros.} For the block Toeplitz operator the closed range equality
below excludes other interior and boundary obstructions. The leading coefficient then depends on the entire
boundary norm, as Theorem~\ref{app:leading} shows.

We use $X_t\asymp Y_t$ when each nonnegative quantity is
bounded above by a fixed positive multiple of the other for
all sufficiently small $t$. We write $X_t\sim Y_t$ when the
ratio tends to one along the specified parameters.

\begin{theorem}\label{app:quartic}
Let $f_t,g_t$ vary continuously in $H^\infty$ near $t=0$.
Near $b\in\D$ suppose $g_t=w_t f_t'$ with $w_t$ analytic,
continuous in the local uniform topology and $w_0(b)\ne0$.
Assume $f_0$ has a double zero at $b$ and
\[
 \ran\diagrow{f_0}{g_0}=B_bH^2,\qquad B_b(z)=(z-b)/(1-\bar b z).
\]
Let $z_\pm(t)$ be the two nearby zeros counted with multiplicity.
Then
\begin{equation}\label{app:four}
 \Gamma(f_t,g_t)\asymp |z_+(t)-z_-(t)|^4 .
\end{equation}
The comparison constants are positive and independent of small $t$.
The conclusion still holds if the local assumption on $g_t$ is
replaced by $g_0'(b)\ne0$ and the single equality
$g_t(a_t)=w_t(a_t)f_t'(a_t)$ at $a_t=(z_+(t)+z_-(t))/2$,
where the scalars $w_t(a_t)$ have a finite limit.
\end{theorem}
\begin{proof}
Every sufficiently small circle centered at $b$ avoids the zeros
of $f_0$ and encloses just its double zero. Uniform convergence
and Rouch\'e's theorem give two zeros inside, counted with
multiplicity. Shrinking the circle shows that both tend to $b$,
in either labeling.
Write $\delta_t=(z_+(t)-z_-(t))^2$. The stated local relation
implies the weaker conditions since $g_0'(b)=w_0(b)f_0''(b)$.
For $x\in H^2$ put $D_a x=(x-x(a))/(z-a)$. In terms of the
backward shift $S^*$ we have $D_a=(I-aS^*)^{-1}S^*$ by
multiplication by $I-aS^*$. Hence $D_a$ depends continuously
on $a$ in operator norm for $|a|<1$. Factoring the two zeros gives
\[
 f_t(z)=((z-a_t)^2-\delta_t/4)U_t(z),\qquad
 U_t=D_{z_-(t)}D_{z_+(t)} f_t \longrightarrow D_b^2 f_0
 \quad\text{in }H^2 .
\]
This holds also for coincident roots by the multiplicity
assumption. Values and derivatives converge locally uniformly
by bounded evaluation and Cauchy's formula. Thus
\[
 f_t(a_t)=\delta_t c_t,\quad g_t(a_t)=\delta_t d_t,\qquad
 c_t=-U_t(a_t)/4,\quad d_t=-w_t(a_t)U_t'(a_t)/4 .
\]
Both coefficients converge and $c_0=-f_0''(b)/8\ne0$.
Testing the adjoint on the unit kernel at $a_t$ gives the upper
bound $(|c_t|^2+|d_t|^2)|\delta_t|^2$.

Put $P_t=D_{a_t}f_t$, $Q_t=D_{a_t}g_t$ and
$u_t=c_tQ_t-d_tP_t$. Then $u_t\to u_0$ in $H^2$ and
$u_0(b)=c_0g_0'(b)\ne0$. Let $R_t=\diagrow{f_t}{g_t}$.
The map $(X,s)\mapsto R_0X+s u_0$ from
$(H^2\oplus H^2)\oplus\C$ to $H^2$ is surjective by the
range hypothesis. Its adjoint is bounded below. Norm continuity
preserves a uniform lower bound for small $t$, so
\[
 \|x\|\le C\big(\|R_t^*x\|+|\ip{x}{u_t}|\big).
\]
Since $R_t(Q_t,-P_t)=\delta_t u_t$ and $(Q_t,-P_t)$ stays
bounded in $H^2\oplus H^2$, multiplication by $|\delta_t|$
gives $|\delta_t|\|x\|\le C'\|R_t^*x\|$. Squaring and taking
the infimum proves the lower bound without dividing by the
root separation.
\end{proof}

\begin{example}[An exact constant]\label{app:exact}
For $f_t=z^2-t$, $g_t=2z$, $|t|<1$, let $S$ be the shift
and $P_{\C z}$ the orthogonal projection onto $\C z$. Then
\[
 \diagrow{f_t}{g_t}\diagrow{f_t}{g_t}^*
 =\tfrac45|t|^2 I+5(S^2-tI/5)(S^2-tI/5)^*+4P_{\C z}.
\]
Expand and use $SS^*-S^2 S^{*2}=P_{\C z}$. The last two terms
annihilate $\sum_{j\ge0}(\bar t/5)^j z^{2j}$, so
$\Gamma=\tfrac45|t|^2=|z_+-z_-|^4/20$.
\end{example}

\begin{center}
\begin{tikzpicture}[x=1cm,y=1cm,>=stealth]
\foreach \x/\lab in {0/{$t<0$},4.75/{$t=0$},9.5/{$t>0$}}{
\begin{scope}[shift={(\x,0)}]
\draw[navy!35,->] (-1.68,0)--(1.7,0);
\draw[navy!35,->] (0,-1.2)--(0,1.22);
\node[navy] at (0,-1.55) {\lab};
\end{scope}}
\fill[teal] (0,.82) circle (3pt) (0,-.82) circle (3pt);
\draw[rust,thick] (4.75,0) circle (5pt);
\fill[rust] (4.75,0) circle (2.1pt);
\fill[teal] (8.68,0) circle (3pt) (10.32,0) circle (3pt);
\node[above right,rust,font=\small] at (4.9,.05) {double};
\end{tikzpicture}

\small The two zeros of $z^2-t$ for real $t$. The sign of the
discriminant $4t$ distinguishes the two sides. The Gram lower
bound measures proximity to the collision and loses that sign.
\end{center}

\begin{example}[Why a global assumption is needed]\label{app:boundarypair}
For $f_t=(z^2-t)(1-z)^2$ and $g_t=f_t'$ the double root at
zero splits. Yet the normalized kernels at $r\uparrow1$
give $\Gamma(f_t,g_t)\le |f_t(r)|^2+|g_t(r)|^2\to0$.
For small $t>0$ there is no interior multiple root. Every
dilated block Toeplitz operator is then onto, yet the full-disk Hardy discriminant
vanishes because of the common boundary zero at $1$.
Replacing $1-z$ by $a-z$, $0<a<1$, gives a persistent second
collision even with positive joint boundary modulus.
The range assumption excludes both obstructions.
\end{example}

\topic{Exact coefficient and simultaneous collisions}
Write $e_b(z)=(1-|b|^2)^{1/2}/(1-\bar b z)$ for a unit
reproducing kernel. The coefficient below depends on the whole
boundary norm. Thus it records the normalization of the two
functions as well as their local jets.

\begin{theorem}\label{app:leading}
Under the hypotheses of Theorem~\ref{app:quartic} with the
local identity $g_t=w_t f_t'$ throughout a neighborhood of $b$,
let $Q$ be the outer function
positive at zero with $|Q|^2=|f_0|^2+|g_0|^2$ on the circle.
Along split roots,
\begin{equation}\label{app:leadingvalue}
 \lim_{t\to0}\frac{\Gamma(f_t,g_t)}{|z_+(t)-z_-(t)|^4}
  =\frac{|f_0''(b)|^2}{64}
       \left|\frac{(1-|b|^2)g_0'(b)}{Q(b)}\right|^2.
\end{equation}
In particular the range hypothesis $\ran\diagrow{f_0}{g_0}=B_bH^2$
is retained. No differentiability in $t$ is required.
\end{theorem}
We prove the formula together with a version for distinct
simultaneous collisions. Denote the increasing eigenvalues
at the bottom of the spectrum of the Gramian of the block Toeplitz operator
by $\gamma_j(t)$, counting zero eigenvalues too. In particular,
when the bottom is an eigenvalue,
\[
 \gamma_1(t)=\Gamma(f_t,g_t)=\gamma(f_t,g_t)^2
\]
with $\gamma$ as in \eqref{th:row:gram}. For a positive
definite matrix $K$, the generalized eigenvalues of $(A,K)$
are the eigenvalues of $K^{-1/2}AK^{-1/2}$. The matrix $K$
below is positive definite since the kernels at distinct
points are independent by polynomial interpolation.

\begin{theorem}\label{app:multi}
Let $f_t,g_t$ be norm continuous in $H^\infty$ at $0$.
Assume $\ran\diagrow{f_0}{g_0}=B_0H^2$ where
$B_0=\prod_{i=1}^d B_{b_i}$ with the $b_i$ distinct.
Suppose $g_0$ vanishes simply at each $b_i$. Let $b_i(t)$ be
the unique nearby zeros of $g_t$ and put
\[
 p_0=f_0/B_0,\quad q_0=g_0/B_0,\quad C_t=\diag(f_t(b_i(t))),\quad
 W=\diag(q_0(b_i)/Q(b_i)),\quad K=E_0^*E_0,
\]
where $E_t:\C^d\to H^2$ has columns $e_{b_i(t)}$ and $Q$
is outer, positive at zero, with the modulus above. For small $t$ there
are exactly $d$ eigenvalues below a fixed positive threshold.
If $\mu_j(t)$ are the increasing generalized eigenvalues of
\[
 \big(C_t W K W^* C_t^*,\,K\big),
\]
then $(1-o(1))\mu_j(t)\le\gamma_j(t)\le(1+o(1))\mu_j(t)$.
In particular
\begin{equation}\label{app:product}
 \prod_{j=1}^d\gamma_j(t)
  =(1+o(1))\prod_{i=1}^d|f_t(b_i(t))q_0(b_i)/Q(b_i)|^2 .
\end{equation}
The bounds allow different splitting rates and exact unsplit
zeros. The assertions concern the infinite operator at each $t$.
\end{theorem}

\begin{proof}[Proof of Theorems~\ref{app:leading} and~\ref{app:multi}]
Take $B_t=\prod_i B_{b_i(t)}$, fixing this phase convention
also at $0$. Put $R_t=\diagrow{f_t}{g_t}$ and
$L_t=R_t^* M_{B_t}$. Then $L_0=S_0^*$ where
$S_0=\diagrow{p_0}{q_0}$, $p_0=f_0/B_0$. Since $S_0$
is onto, $L_t$ is uniformly bounded below for small $t$.
Both $L_t^\dagger=(L_t^*L_t)^{-1}L_t^*$ and
$P_t=I-L_t L_t^\dagger$ are norm continuous at zero.
Here $P_t$ projects onto $(\ran L_t)^\perp$.

The kernels in $E_t$ form a basis of $H^2\ominus B_tH^2$
by interpolation and division. With $J_t v=(E_t v,0)$,
\[
 R_t^*(E_t v+B_t h)=J_t C_t^*v+L_t h.
\]
Replace $h$ by $h-L_t^\dagger J_t C_t^* v$. The output
norm squared becomes the orthogonal sum
\[
 v^* C_t J_t^*P_tJ_t C_t^*v+\|L_t h\|^2.
\]
Write $K_t=E_t^*E_t$. In the input the two summands
are orthogonal before and after the change of variable.
Since $K_t\to K>0$ and $L_t^\dagger J_t$ stays bounded, the norm
of the change is at most $O(\|C_t\|)$ times the original norm.
Thus the squared input norm differs from $v^*K_t v+\|h\|^2$
by a relative $O(\|C_t\|)$. For the fixed form $v^*Kv+\|h\|^2$
the relative error is $O(\|C_t\|+\|K_t-K\|)=o(1)$.
As $C_t\to0$, this is a uniformly small change of norm.

The corona lower bound for $p_0,q_0$ implies
$Q,1/Q\in H^\infty$. The column $Y=(q_0,-p_0)^t/Q$
acts isometrically onto $\ker S_0$ by its boundary norm and
the corona identity. In fact if $up_0+vq_0=1$ and
$p_0x+q_0 y=0$, then $(x,y)=(q_0,-p_0)(vx-uy)$.
Hence $M_Y^*J_0=E_0 W^*$ and
$J_t^*P_tJ_t\to W K W^*>0$. For any fixed $\epsilon\in(0,1)$,
positivity of the limit gives, for small $t$,
\[
 (1-\epsilon)W K W^*\le J_t^*P_tJ_t\le (1+\epsilon)W K W^*.
\]
Only now do we multiply on the left by $C_t$ and on the
right by $C_t^*$. This congruence preserves both inequalities
even when $C_t$ is singular or its nonzero singular values
have widely separated orders. The same relative estimate
applies to $E_t^*E_t\to K$. The min--max principle gives the
claimed bounds, since the
$h$-block has a fixed lower bound. Equivalently, the finite
cluster persists by norm continuity of the spectral projection
at the isolated zero eigenvalue. Taking determinants gives
\eqref{app:product}.

For $d=1$, $q_0(b)=(1-|b|^2)g_0'(b)$ and $b_t$ is the
nearby critical point of $f_t$. Use $U_t,a_t,\delta_t$ from
Theorem~\ref{app:quartic}. Differentiating the factorization at
$b_t$ and using $f_t'(b_t)=0$ yields the exact identity
\[
 f_t(b_t)\big(U_t(b_t)+(b_t-a_t)U_t'(b_t)/2\big)
       =-\delta_t U_t(b_t)^2/4 .
\]
The parenthesis tends to $f_0''(b)/2\ne0$, so along split roots
$f_t(b_t)/\delta_t\to-f_0''(b)/8$. This proves
\eqref{app:leadingvalue}.
\end{proof}

\topic{A ratio for the normalized determinant}

The lower Gram bound is an extremal quantity. The metric in
Theorem~\ref{th:met:main} instead uses all the singular values of a
normalized operator. Their leading factors can be compared.

\begin{corollary}\label{app:metricratio}
Assume the hypotheses of Theorem~\ref{app:multi} and uniform
convergence of both symbols on a fixed larger closed disk of
holomorphy. Let $\mathcal E(f,g)$ denote the normalized limit
\[
 \lim_{N\to\infty}
 \frac{\det G_N(f,g)}
 {\exp(N\int_{\T}\log(|f|^2+|g|^2)\dd m)}
\]
with normalized arc measure $m$. Along parameters where all
$d$ eigenvalues are positive,
\[
 \frac{\mathcal E(f_t,g_t)}{\prod_{j=1}^d\gamma_j(t)}
 \ \longrightarrow\
 \mathcal E(p_0,q_0)\prod_{i=1}^d |Q(b_i)|^{-2}.
\]
\end{corollary}
\begin{proof}
Let $Q_t$ be the corresponding outer factors, $Q_0=Q$. On
a common thin annulus the functions
$f_t(z)\overline{f_t(1/\bar z)}+g_t(z)\overline{g_t(1/\bar z)}$
have positive real part for small $t$, by positivity on the
circle at $0$ and compactness. Their logarithms converge
uniformly on a smaller closed annulus. Taking the positive
Laurent part and half the constant, then exponentiating,
gives $Q_t$ and convergence with their inverses past the
closed disk.

Put $A_t=M_{1/Q_t}R_t$, $H_t=A_t A_t^*$. Then $I-H_t$
is trace class and continuous in trace norm. Indeed it is
the sum of two Hankel squares for the normalized entries,
whose coefficients have a common exponential bound. For an
entry $a$ the corresponding Hankel array has entries
$a_{i+j+1}$, $i,j\ge0$, with squared Hilbert--Schmidt norm
$\sum k|a_k|^2$. The identity follows by completing the Gram
sums using boundary norm one. The triangular finite sections
of $1/Q_t$ give $\mathcal E(f_t,g_t)=\det_F H_t$ by
trace-norm approximation. At zero $H_0$ splits as zero on
$H^2\ominus B_0H^2$ and the residual normalized operator on
$B_0H^2$ up to unitary identification. For the normalized cluster $\tilde\gamma_j$ with projection $\widetilde P_t$, invertibility of $M_{1/Q_t}$ preserves positivity. Thus
\[
 \frac{\det_F H_t}{\prod_j\tilde\gamma_j}=
 \frac{\det_F(H_t+\widetilde P_t)}{\prod_j(1+\tilde\gamma_j)}
 \to\mathcal E(p_0,q_0).
\]
Finally \eqref{app:product} for the normalized pair replaces
$C_t$ by $\diag(1/Q_t(b_i(t)))C_t$ and leaves $W$ unchanged.
Dividing the two products proves the formula.
\end{proof}

\begin{remark}[Order of the limits]\label{app:jointlimit}
The eigenvalues $\gamma_j(t)$ above are those of the infinite
Gram operator. In $\mathcal E$ one first takes $N\to\infty$ at
fixed $t$, and only then lets $t\to0$. Uniformity in a joint
limit would require a further estimate. For instance, for
$f_t=(z-b)^2-t$, $g_t=f_t'$ and $0<|b|<1$, the range at zero
is $B_bH^2$ since $g_0/B_b$ is a unit. Yet $T_N(f_0)$ has
nonzero diagonal $b^2$ for every $N$. Thus the least eigenvalue
at fixed $N$ tends to a positive value as $t\to0$, while the
infinite Gram lower bound tends to zero. In fact one can choose
$t_N\to0$ with the ratio of these two quantities tending to
infinity, by continuity at each $N$ and \eqref{app:four}.
\end{remark}

\subsubsection{Periodic spectra and gap opening}\label{app:hill}

For a real bounded Lebesgue measurable potential $V$ of period
$l>0$, fix a bounded periodic representative and let
$M(\lambda)$ send the initial data $(y(0),y'(0))$ for
$-y''+Vy=\lambda y$ to the data at $l$. This \emph{monodromy
matrix} has determinant one by constancy of the Wronskian.
Periodic solutions return to the same data, antiperiodic ones
to their negatives. Write $\Delta=\tr M$ and for $s=\pm1$ set
$D_s=\det(M-sI)=2-s\Delta$. We call $\Delta$ the Hill discriminant.
The whole-line operator on $H^2(\mathbb R)$ in $L^2(\mathbb R)$
has spectrum $\{\lambda\in\mathbb R:|\Delta(\lambda)|\le2\}$
\cite[arXiv version, Hypothesis~2.1, (2.8) and Theorem~2.2(ii)]{GesztesyTkachenkoHill}.
Indeed, putting $x=lt/\pi$ scales energy and potential by
$(l/\pi)^2$ and conjugates the monodromy matrix by
$\operatorname{diag}(1,l/\pi)$. The trace is unchanged and the
cited discriminant is half our trace. The bounded potential is
locally square integrable. For the band description in the continuous
case see also \cite[Theorems~1.12 and 1.14(3),(5)]{Kuchment}.
To see the domain identification directly, map $u$ to the sequence
$u_j(t)=u(jl+t)$, $0<t<l$, $j\in\mathbb Z$. The cells partition
the line up to their endpoints, so this is a unitary map from
$L^2(\mathbb R)$ onto $\ell^2(\mathbb Z;L^2(0,l))$, with inverse
given by pasting. It carries $H^2(\mathbb R)$ onto the sequences
with square-summable $H^2$ norms and matching traces
$u_j^{(r)}(l)=u_{j+1}^{(r)}(0)$ for $r=0,1$. Indeed the locally
absolutely continuous representatives of $u,u'$ restrict to
such traces. Conversely the traces paste these representatives
across the finitely many interfaces in any compact interval.
The two pasted derivatives are square integrable by summation.
Periodicity now identifies the operator on each cell with the
same differential expression on this coupled domain.
A closed gap occurs where two adjacent band edges coincide.

\textbf{We apply the Hardy discriminant to the band edges.}
Pairing $D_s$ with its derivative selects the closed gaps among
the periodic or antiperiodic eigenvalues.

\begin{proposition}\label{app:hilldefect}
On a disk with no boundary zeros of $D_s$, the defect of
$(D_s,D_s')$ after rescaling counts the points with $M=sI$.
These are closed periodic or antiperiodic gaps. Each counts once.
\end{proposition}
\begin{proof}
All zeros are real by integration by parts with boundary
data $(y(l),y'(l))=s(y(0),y'(0))$. At a zero take a real
eigenvector $v$ of $M$ with eigenvalue $s$ and the solution
$y_v$ with that fixed initial vector. Differentiating in
$\lambda$ and integrating the Wronskian derivative gives
\[
  \det(sv,M'v)=-\int_0^l y_v(x)^2\dd x<0 .
\]
If $M\ne sI$, choose a vector $w$ with $\det(v,w)=1$.
Then $(M-sI)w=\alpha v$ with $\alpha\ne0$, since the
characteristic polynomial is $(t-s)^2$. Differentiating the
determinant in this basis gives
$\det(M'v,\alpha v)\ne0$. If $M=sI$ the identity holds
for every real nonzero $v$, so $M'$ is invertible. Expansion
of $D_s$ gives a double zero. Furthermore $sJM'$ is negative
definite for $J=\left(\begin{smallmatrix}0&1\\-1&0\end{smallmatrix}\right)$.
It is symmetric by differentiation of $M^tJM=J$. Hence
$\det M'>0$ and $2-s\Delta>0$ immediately to both sides.
Thus $|\Delta|<2$ on both punctured real sides of the
crossing. At a nonscalar zero, $D_s$ has a simple real zero
and changes sign, so one side has $|\Delta|>2$. Consequently
the scalar zeros are precisely the contacts of two adjacent
components of $\{|\Delta|<2\}$ at trace $2s$. The whole-line
spectral characterization above identifies these contacts as
closed gaps. Under $\lambda=c+Rz$, $R>0$, differentiation
multiplies $D_s'$ by $R$, preserving the orders.
Proposition~\ref{app:loc} counts one for each double zero and
zero for each simple one.
\end{proof}

A small perturbation opening one isolated closed gap into
two edges therefore has local Gram lower bound comparable
to the fourth power of the gap width, by Theorem~\ref{app:quartic}
in a fixed chart centered at the contact, for perturbations
continuous in $L^\infty$. Indeed the first-order integral system
on $[0,l]$ has a Volterra operator whose change in supremum
operator norm is bounded by $l\|\delta V\|_\infty$. Its resolvent
at one exists by successive integration. Continuity of inversion
and compactness give uniform convergence of the fundamental
matrices on a slightly larger parameter disk. Hence the
characteristic functions converge uniformly there, and Cauchy's
estimate gives uniform convergence of their first derivatives
on the original disk. The fixed radius rescales the edge
separation by a constant. Here the double eigenvalue is semisimple,
whereas the damped string in \S\ref{app:crit} has a defective eigenvalue.

\begin{example}[Opening the first Mathieu gap]\label{app:mathieugap}
Take $l=\pi$ and $V(x)=2\varepsilon\cos 2x$ with real
$\varepsilon$. On the antiperiodic space at $\varepsilon=0$
the first double eigenvalue is $1$. Set
\[
 f_\varepsilon(z)=2+\Delta_\varepsilon(1+z),\qquad
 g_\varepsilon=f_\varepsilon'.
\]
Here $f_0=2+2\cos(\pi\sqrt{1+z})$ is entire, with only
the double zero $0$ in the closed disk. In particular
$f_0''(0)=\pi^2/2$. Relative to the normalized eigenfunctions
$\sqrt{2/\pi}\cos x,\sqrt{2/\pi}\sin x$, multiplication by $2\cos 2x$ compresses
to $\diag(1,-1)$ by trigonometric orthogonality. In the
odd Fourier coefficient system, eliminating the other modes as in
the proof below of Proposition~\ref{app:CO} gives
\[
 -z I+\varepsilon\diag(1,-1)+O(\varepsilon^2)
\]
uniformly near zero, since their unperturbed eigenvalues start at $9$.
For an antiperiodic solution $u$, let $c_n,s_n$ be its integrals
against $\cos((2n+1)x)$ and $\sin((2n+1)x)$ on $[0,\pi]$.
Integrating by parts twice gives the corresponding moments of
$u''$ as $-(2n+1)^2c_n$ and $-(2n+1)^2s_n$. The boundary
terms cancel by antiperiodicity of the functions and their first
derivatives. Thus $|c_n|,|s_n|\le\|u''\|_1/(2n+1)^2$ and both
tails are square summable. For either sequence $a=c,s$ the
product-to-sum identities give
\[
 ((2n+1)^2-1-z)a_n+\varepsilon(a_{n-1}+a_{n+1})=0\quad(n\ge1).
\]
The two initial equations are
$(\varepsilon-z)c_0+\varepsilon c_1=0$ and
$(-\varepsilon-z)s_0+\varepsilon s_1=0$.
On the tail the inverse free diagonal has norm at most $1/8$.
For $|z|,|\varepsilon|\le1$ the remaining operator has norm at most
$|z|+2|\varepsilon|\le3$. The Neumann series therefore determines
each tail uniquely and bounds its norm by $|\varepsilon a_0|/5$.
Substitution gives the stated error in the two diagonal entries.

Conversely, suppose the two initial equations and both tail
recurrences hold with square-summable tails. Write $\omega_n=2n+1$.
Each sequence $a=c,s$ is bounded, so the recurrence gives
$a_n=O(\omega_n^{-2})$. Hence $a\in\ell^1$. Applying the recurrence
once more gives $\sum_n\omega_n^2|a_n|<\infty$, since the two
shifted sequences are also summable. Define
\[
 u(x)=\frac{2}{\pi}\sum_{n\ge0}
       \bigl(c_n\cos(\omega_n x)+s_n\sin(\omega_n x)\bigr).
\]
The series and its first two termwise derivatives converge
absolutely and uniformly. Thus $u$ is $C^2$, and $u,u'$ satisfy
the antiperiodic endpoint conditions. Multiplying by $2\cos 2x$
shifts each frequency by $\pm2$. At frequency $-1$ the cosine
retains its sign and the sine changes sign. The initial equations
therefore supply exactly the two exceptional terms, and reindexing
the series gives $-u''+2\varepsilon\cos(2x)u=(1+z)u$.

Orthogonality on $[0,\pi]$ recovers precisely the prescribed
integrals $c_n,s_n$. They determine a continuous antiperiodic
function uniquely. Indeed, for the difference $v$ of two such
functions the periodic function $e^{-ix}v(x)$ on the circle of
length $\pi$ has every Fourier coefficient zero. Fourier uniqueness
gives $v=0$. Since the tails are uniquely determined by $c_0,s_0$,
a nonzero solution exists exactly when the two reduced equations
admit $(c_0,s_0)\ne(0,0)$.

The independent differential equation calculation below also
gives the first-order splitting. The two edges lie at
$1\pm\varepsilon+O(\varepsilon^2)$.
For higher orders see \cite[Eqs.~28.6.2--3]{DLMF}.

For small nonzero $\varepsilon$ the function is negative
between the real simple zeros since its local quadratic unit is
positive. Thus $\Delta_\varepsilon<-2$ there and the interval
is a gap. Let $Q$ have the normalization in
Theorem~\ref{app:leading} for this pair at zero. Then
\[
 \Gamma(f_\varepsilon,g_\varepsilon)
     \sim \frac{\pi^8}{64|Q(0)|^2}|\varepsilon|^4 .
\]
Indeed the width is $2|\varepsilon|(1+o(1))$. The factor
$|Q(0)|$ is computable by taking the exponential of the
circle mean of $\tfrac12\log(|f_0|^2+|f_0'|^2)$.
For the monic quadratic formed from the same two roots,
Theorem~\ref{app:leading} gives $4|\varepsilon|^4/5$ instead.

Here is a direct error estimate for the gap edges. Put $z=\varepsilon x$
with $|x|\le2$, and write $s$ for the spatial variable.
For $y''+y=F$ with zero initial data, differentiation of
$y(s)\cos(w-s)+y'(s)\sin(w-s)$ gives $F(s)\sin(w-s)$.
Choosing $w=t,t+\pi/2$ bounds each of $|y(t)|,|y'(t)|$
by $4\|F\|_\infty$ on $[0,\pi]$.
For either fundamental solution $u$, put $a=\cos$ or $\sin$
according to the initial data and $m(s)=2\cos(2s)-x$.
Then $u''+u=\varepsilon m u$. For $|\varepsilon|\le1/32$
the preceding bound applied to $u-a$ gives
$\|u-a\|_\infty\le16|\varepsilon|\|u\|_\infty$,
hence $\|u\|_\infty\le2$. The solutions of
$y''+y=ma$ with zero initial data are, respectively,
\[
 \frac{\cos s-\cos(3s)}8+\frac{1-x}2s\sin s,\qquad
 \frac{3\sin s-\sin(3s)}8+\frac{1+x}2(s\cos s-\sin s).
\]
This follows by differentiation. Applying the same bound to
$u-a-\varepsilon y$ with forcing $\varepsilon m(u-a)$ gives
an error of at most $512\varepsilon^2$ in each endpoint entry.
Consequently
\[
 M_\varepsilon(1+\varepsilon x)+I=
 \varepsilon\frac\pi2
 \begin{pmatrix}0&-1-x\\x-1&0\end{pmatrix}+R,
 \qquad \max_{i,j}|R_{ij}|\le512\varepsilon^2.
\]
To compare with the compression, multiply on the left by
$(2/\pi)\left(\begin{smallmatrix}0&-1\\1&0\end{smallmatrix}\right)$.
The determinant acquires the nonzero factor $4/\pi^2$.
The resulting matrix is $-zI+\varepsilon\diag(1,-1)$ up to
an error at most $1024\varepsilon^2/\pi$ in each entry.
Returning to the original matrix, for $|\varepsilon|\le1/512$
the linear coefficients are bounded
by $6$ and the entries by $7|\varepsilon|$. The error in each
product of two entries is at most $512(7+6)|\varepsilon|^3$.
Thus
\[
 \left|f_\varepsilon(\varepsilon x)
   -\varepsilon^2\frac{\pi^2}4(x^2-1)\right|
    \le13312|\varepsilon|^3.
\]
For $0<|\varepsilon|<1/13312$ the signs at $x=-2,0,2$
are $+,-,+$. The endpoints in $x$ of the negative component
containing zero therefore lie in $(-2,0)$ and $(0,2)$.
At either endpoint $\big||x|-1\big|\le |x^2-1|
\le13312|\varepsilon|$. This gives the edge estimates directly
and locates an interval where $\Delta_\varepsilon<-2$.
\end{example}

This example separates two meanings of a double spectral
point. The closed gap comes from two independent solutions
of a self-adjoint boundary problem. The critical string has
only one eigenfunction. Both yield the fourth power when
expressed in the separation of the roots.

\subsection{Partial differential equations}\label{app:pde}
\running{3.4\quad Partial differential equations}

For the wave equation we ask whether any two temporal
eigenvalues coincide. For the heat equation we ask whether
the signal recorded at a single point bounds the entire
temperature profile at a later time. We count all excess
multiplicities of the string with one block Toeplitz operator. For the heat
equation, finite determinants recover the time threshold.
Compressed Gramians of the block Toeplitz operators give the optimal observation cost.
When the threshold is positive and finite and observation fails
there, we also obtain the leading constant as time decreases
to the threshold.

\subsubsection{One block Toeplitz operator for a damped string}\label{app:wave}

Consider the Dirichlet problem
\begin{equation}\label{app:string}
 u_{tt}+2c(x)u_t-u_{xx}=0,\qquad 0<x<\pi ,
\end{equation}
where $c$ is real and essentially bounded and $u$ vanishes
at both endpoints. Write $v=u_t$. On the energy space
$H^1_0(0,\pi)\oplus L^2(0,\pi)$ take
\[
 A_c(u,v)=(v,u''-2cv),\qquad
 \mathcal D(A_c)=(H^2\cap H^1_0)\oplus H^1_0 .
\]
Here $H^j$ denotes the Sobolev space of functions with
square-integrable weak derivatives through order $j$ on the
interval, and the subscript $0$ in $H^1_0$ imposes zero
endpoint values. Use the norm squared
$\|u'\|_2^2+\|v\|_2^2$. The undamped generator is skew-adjoint
by its Fourier sine blocks. The damping is a bounded perturbation.
The inverse at zero is compact by solving the Dirichlet equation
and using compact Sobolev embeddings.

A separated solution $e^{\lambda t}y(x)$ gives
$y''=(\lambda^2+2\lambda c)y$. Fix $y(0)=0$, $y'(0)=1$, so
the remaining boundary condition is $y(\pi,\lambda)=0$.
Here the prime denotes a position derivative. Set
$c_-=\max(-c,0)$. The energy inner product gives
$\re\lambda\le2\|c_-\|_\infty$ at every eigenvalue by taking
real parts. We can therefore put the whole spectrum in the
image of the disk under $L$ below. We use the normalized
boundary value $H$ and the change of variable $L$ given by
\[
 H(\lambda)=2\lambda e^{\pi\lambda}y(\pi,\lambda),\qquad
 L(z)=\beta-\frac{1+z}{1-z},\qquad \beta>2\|c_-\|_\infty .
\]
This normalization adds a simple zero at $\lambda=0$ because
$y(\pi,0)=\pi$. Thus it creates no common zero of $H$ and its
derivative. Use
\begin{equation}\label{app:weight}
 F=H\circ L,\qquad G=H'\circ L=-\tfrac12(1-z)^2F'(z).
\end{equation}
The derivative of $H$ is now spectral. This weight matters
at the point of the circle corresponding to infinity.
High-mode isolation and eventual simplicity have precedents in
\cite{CZ,Pronska}.

\textbf{We now apply the theory of Hardy resultants to the entire
string spectrum.} At each eigenvalue the weighted pair has common
order $m_\lambda-1$. The key step is to control the symbol of the block Toeplitz operator at $z=1$,
so that these orders account for its entire defect. With a variation
bound, Proposition~\ref{app:cut} reduces the test to finite data.

\begin{theorem}[Global simplicity test]\label{app:global}
Both functions in \eqref{app:weight} belong to $H^\infty(\D)$.
The range of $\diagrow FG$ is closed, with
\[
 \nf(F,G)=\sum_{\lambda\in\spec(A_c)}(m_\lambda-1)<\infty .
\]
Every repeated eigenvalue is defective. The following three
statements are equivalent.
\begin{enumerate}
\item All eigenvalues of $A_c$ are algebraically simple.
\item The block Toeplitz operator $\diagrow FG$ is surjective.
\item $\inf_{N\ge1}\lambda_{\min}G_N(F,G)>0$.
\end{enumerate}
\end{theorem}

This conclusion includes sign-changing damping. It does not
assert stability for such damping. Fourier representations
and eventual simplicity follow from Pronska's more general
pencil analysis \cite[journal version, (16), p.~45 and Theorem~2,
arXiv version, (5.1), ensuing simplicity argument and Theorem~5.1,
pp.~11--12]{Pronska}.
We give the argument for the block Toeplitz operator, including its behavior at infinity.

\begin{proof}
\emph{The characteristic function.}
The Dirichlet eigenspace is one-dimensional at a zero of
$y(\pi,\lambda)$ by uniqueness of the initial value problem.
For $(\lambda-A_c)(u,v)=(f,g)$ one has
\[
 v=\lambda u-f,\qquad
 P(\lambda)u=g+(\lambda+2c)f,\qquad
 P(\lambda)=-\partial_x^2+\lambda^2+2\lambda c .
\]
Let $w$ solve the inhomogeneous equation with both initial
values zero. Then
\[
 u=w-y\,w(\pi,\lambda)/y(\pi,\lambda).
\]
The initial value solutions are entire in
$\lambda$ by iterating the integral equation on the finite
interval. On compact parameter sets the successive kernels of
the first-order system are bounded by $C^n\pi^n/n!$ after
integration, also for the solution map from the forcing.
At any eigenvalue $\lambda_0$ take $f=0$ and use the fixed
forcing $g=P(\lambda_0)x^2$ in the differential expression.
Then $w(x,\lambda_0)=x^2$ and $w(\pi,\lambda_0)\ne0$.
Thus the pole order of the resolvent equals the zero order.
There is just one Jordan block on the Riesz space, so this
is the algebraic multiplicity.

\emph{High frequencies.}
Write $h(x,\lambda)=2\lambda e^{\lambda x}y(x,\lambda)$.
Variation of constants gives
\[
 h(x,\lambda)=e^{2\lambda x}-1+
 \int_0^x(e^{2\lambda(x-s)}-1)c(s)h(s,\lambda)\dd s .
\]
With $M=\int_0^\pi c(s)\dd s$ we claim
\begin{equation}\label{app:laplace}
 H(\lambda)= e^M e^{2\pi\lambda}-e^{-M}
                  +\int_0^\pi e^{2\lambda s}k(s)\dd s,\qquad k\in L^1.
\end{equation}
At iteration order $n$ integrate over $0<s_1<\cdots<s_n<\pi$,
putting $s_0=0,s_{n+1}=\pi$. The integrand is
$\prod_{i=1}^n c(s_i)$ times the product of $n+1$ factors
$e^{2\lambda(s_{i+1}-s_i)}-1$ for $0\le i\le n$.
The all-exponential and all-constant choices give precisely
the two displayed terms after summation. For a mixed choice
the selected gap sum $S$ lies in $[0,\pi]$ and has coefficient
$\pm1$ at some $s_i$. Integrate first in that coordinate
using $S$ as variable. Fubini gives an $L^1$ density of norm
at most $\|c\|_1^n/n!$ for each choice. The sum converges
in $L^1$ since there are at most $2^{n+1}$ choices.

The transforms of $k$ and $2sk$ are bounded on
$\re\lambda\le\beta$ and tend there to zero uniformly as
$|\lambda|\to\infty$. Approximate either density in $L^1$
by step functions, use the common exponential bound
$e^{2\pi\beta}$ and integrate each step explicitly. Therefore
$H,H'$ are bounded on this half-plane and
\begin{equation}\label{app:limit}
 H(\lambda)-H'(\lambda)/(2\pi)\ \longrightarrow\ -e^{-M}.
\end{equation}

\emph{The range.}
The function $J=F-G/(2\pi)$ extends continuously at $z=1$
with nonzero value by \eqref{app:limit}, and analytically across
the rest of $\T$. Hence $J$ has only finitely many closed-disk
zeros. There is no common boundary zero away from $1$ because
the spectral boundary is in the resolvent and $\beta>0$.
Let $B$ be the finite Blaschke product of the common interior
zeros of $F,G$ with minimum orders. The pair $J/B,G/B$
has no common zero at the closed-disk zeros of $J/B$.
Interpolate $1/(G/B)$ there with all necessary jets.
Dividing the remaining numerator by $J/B$ gives a bounded
analytic function, since near $1$ its denominator stays away
from zero. This proves $\ran\diagrow FG=BH^2$ without a
boundary regularity assumption on $F$ at $1$.

The minimum order at an eigenvalue is $m_\lambda-1$ since
$L'\ne0$. Finally a bounded block Toeplitz operator is onto exactly when its
adjoint is bounded below. The compression identity in
the last paragraph of \S\ref{app:cert} proves the last equivalence.
\end{proof}

\textbf{The defect can be read from finite Gram matrices.}
Proposition~\ref{th:sp:count} applies because the global block Toeplitz operator has
closed range of finite codimension.

\begin{corollary}[Counting the small eigenvalues]\label{app:small}
For $d=\nf(F,G)$, exactly the first $d$ eigenvalues of $G_N$
in increasing order converge to zero. The $(d+1)$st is
bounded below uniformly for $N>d$.
\end{corollary}
\begin{proof}
The Gramian of the block Toeplitz operator has kernel $H^2\ominus BH^2$ of
dimension $d$ and is bounded below by a positive constant
on its orthogonal complement by closed range. Every
$(d+1)$-dimensional test space contains a nonzero vector
in that complement. Conversely, orthogonal projections
onto the first $N$ monomials converge uniformly to the
identity on the unit sphere of the finite-dimensional kernel.
The min--max principle on its projected copies gives the claim.
\end{proof}

The matrix entries of the global block Toeplitz operator are Taylor coefficients
of a single initial value solution and its weighted derivative.
The equivalence is an infinite-section assertion. Positivity
of one finite section does not imply the uniform lower bound.

\subsubsection{Reducing the global test to finite coefficients}\label{app:effective}

We give an explicit, conservative bound that makes the preceding
criterion effective for damping of bounded variation. Put
$C=\|c\|_\infty$, $M_1=\|c\|_1$ and let $V_c$ denote the total
variation of a bounded-variation representative with one-sided
traces. We use its right limits on $[0,\pi)$ and the left limit
at $\pi$, so the pointwise bound $C$ also bounds every trace.
Equivalently, for the estimate one can replace any BV representative
$c$ by $\max\{-C,\min\{c,C\}\}$. This changes $c$ only on a null
set and leaves the integral equation and its characteristic function
unchanged. The clipping map is $1$-Lipschitz, so each partition
sum of absolute increments can only decrease. The original variation
therefore still gives a valid upper bound.
Define
\[
 R_* = 2(2C+V_c)\exp(2M_1),\qquad
 r_*^2=1-\frac{4(\beta-2\|c_-\|_\infty)}{(\beta+1+R_*)^2}.
\]
\begin{proposition}\label{app:cut}
Every repeated eigenvalue satisfies $|\lambda|\le R_*$, and
its inverse image under $L$ has modulus at most $r_*<1$.
Consequently the spectrum is entirely simple if and only if the
strict inequality of Theorem~\ref{app:finite} holds for some $N$
with the pair $F,G$ of \eqref{app:weight}, $r=\max(r_*,1/2)$ and
\[
 M_2=2e^{2\pi\beta+2M_1}\sqrt{1+4\pi^2}.
\]
\end{proposition}
\begin{proof}
\emph{The cutoff.}
Fix a repeated eigenvalue $\lambda$. Write $y=y(\cdot,\lambda)$
and put
\[
 U=y'+\lambda y,\qquad V=y'-\lambda y,\qquad P=UV.
\]
Both components are absolutely continuous. They agree at both
endpoints, and $U(0)=V(0)=1$. We first prove
\[
 \int_0^\pi P(x)\dd x=0.
\]
Indeed the boundary function $D(z)=y(\pi,z)$ satisfies
$D(\lambda)=D'(\lambda)=0$ by Theorem~\ref{app:global}
and its multiplicity calculation. The Wronskian identity gives
\[
 -y'(\pi,\lambda)D(z)=(z-\lambda)
 \int_0^\pi (z+\lambda+2c)y(x,\lambda)y(x,z)\dd x .
\]
Divide by $z-\lambda$ and pass to the limit. The initial-value
solutions depend continuously on $z$ in the uniform norm, so
$\int_0^\pi(\lambda+c)y^2\dd x=0$. Integration by parts now yields
$\int_0^\pi P\dd x=-2\lambda\int_0^\pi(\lambda+c)y^2\dd x$.

Set $K=\max_{[0,\pi]}|P|\ge1$. Almost everywhere,
\[
 U'=\lambda U+c(U-V),\qquad V'=-\lambda V+c(U-V).
\]
Choose $s\in\{1,-1\}$ with $s\re\lambda\le0$. Since
$|U||V|\le K$, we have
\[
 s(|U|^2)'\le 2|c|(|U|^2+K),\qquad
 -s(|V|^2)'\le 2|c|(|V|^2+K).
\]
For $s=1$, integrate the logarithmic inequality for $|U|^2+K$
from the left endpoint and that for $|V|^2+K$ from the right.
For $s=-1$, interchange the endpoints. Both initial bounds are
$2K$ because the components agree at either endpoint. Thus
\[
 |U-V|^2\le |U|^2+|V|^2+2K\le4Ke^{2M_1}.
\]
As $2\lambda P'=c((U-V)^2)'$, integration by parts for BV
functions on any subinterval gives
\[
 2|\lambda|\,|P(x)-P(t)|\le (2C+V_c)\,4Ke^{2M_1}.
\]
Here the two trace terms cost at most $2C$ times the supremum
of $|U-V|^2$, and the Stieltjes integral costs at most $V_c$
times that supremum. Choose $x$ with $|P(x)|=K$ and average
over $t$. The zero integral of $P$ gives the asserted bound.

\emph{The finite test.}
Since $1-|L^{-1}(\lambda)|^2=4(\beta-\re\lambda)/
|\beta+1-\lambda|^2$, the spectral bound gives the stated localization.
The full expansion, with absolute values, bounds $H$ by
$2e^{2\pi\beta+2M_1}$ and $H'$ by $2\pi$ times that bound.
This proves the claimed Hardy norm estimate. The result now
follows from Theorems~\ref{app:finite} and~\ref{app:global}.
\end{proof}

\emph{Comparison with the expansion in Theorem~\ref{app:global}.}
With $M=\int_0^\pi c(t)\dd t$, one can also obtain the weaker bound
$2(3C+V_c)\exp(2M_1+|M|)$ directly from the mixed terms.
First suppose $\re\lambda\le0$. In $H-H'/(2\pi)$ the all-exponential term cancels, leaving
$-e^{-M}$ and mixed terms with weight $1-S/\pi$. In the
coordinate $s_i$ from the proof of \eqref{app:laplace}, the
product $c(s_i)(1-S/\pi)$ has variation at most $V_c+C$
and supremum at most $C$. Integration by parts for functions
of bounded variation, including both endpoints, bounds the
absolute value of the inner integral by
$(3C+V_c)/(2|\lambda|)$ for $\lambda\ne0$.
The remaining simplex contributes at most
$M_1^{n-1}/(n-1)!$. Summing over the at most $2^{n+1}$ choices
for each $n\ge1$ gives
\[
 |H-H'/(2\pi)+e^{-M}|
 \le 2(3C+V_c)e^{2M_1}/|\lambda|.
\]
At a common zero the left side is $e^{-M}$.
For $\re\lambda\ge0$ use $e^{-2\pi\lambda}H'/(2\pi)$ instead.
Its constant term is $e^M$, and the mixed terms have amplitude
$S/\pi$ and exponential $e^{-2\lambda(\pi-S)}$ of modulus at
most one. The same variation bound controls their sum by the
same right side. At a common zero this gives the bound with
$e^M$ on the left. Combining the two cases gives this alternative bound.

To obtain a terminating test in the simple case, one needs
certified bounds for the localization and the joint Hardy norm,
as well as exact Taylor data or refinable enclosures. One may
use a larger certified radius strictly below one and a larger
finite norm bound. At stage $j$ test all $N\le j$ with certified
absolute error at most $2^{-j}$ in the lower bound. This is possible
with refinable data by the two perturbation estimates in
Theorem~\ref{app:finite} and continuity of the formula at fixed $N$.
If a fixed size $N$ has positive margin $d$, take $j\ge N$
with $2\cdot2^{-j}<d$. Even the lower endpoint obtained by
subtracting the certified error from the computed value then
certifies strict positivity.
An equality at a smaller $N$ cannot stall the search.
The bound $R_*$ can be very large. An exact multiple zero
requires a separate existence argument. We give one next.

\subsubsection{A collision inside an exponentially stable family}\label{app:crit}

With constant damping $a$ the first sine mode has characteristic
equation $\lambda^2+2a\lambda+1=0$. At $a=1$ the two roots
coincide at $-1$. This is critical damping, the transition from
oscillation to two real decay rates. We perturb the damping
to $c(x)=a+\varepsilon q(x)$ with $q$ real and bounded and
$a,\varepsilon$ real. Write $h=|\varepsilon|\|q\|_\infty$ and
$\delta=|a-1|+h$. Cox and Overton \cite{Cox} analyze this
splitting and the spectral abscissa, the supremum of the real
parts of the spectrum, under bounded perturbations.
Here we locate the transition as $a$ varies and relate it to
the lower Gram bound. The transition is defined by a double
eigenvalue. We distinguish spectral splitting from energy decay.

\paragraph{Eliminating a Toeplitz column.}
\textbf{We use the quotient of the block Toeplitz operator to locate the transition
before computing either eigenvalue.}
\begin{remark}[The one-dimensional quotient and the Gram bound]\label{app:scalarquot}
Write $H^2(r\D)$ for the space with norm $\|f(r\,\cdot)\|_2$,
and transport all block Toeplitz operators and gaps by the same change of scale.
In local coordinate $x$ put $Df=(f-f(0))/x$, so $\|D\|=1/r$.
For symbols $A,Y$ holomorphic near the closed disk, suppose
$\|A-\kappa x\|_\infty<|\kappa|r$ with $\kappa\ne0$.
Then $DM_A$ is invertible by a Neumann series. Define
\begin{equation}\label{app:elimination}
 E_A=(DM_A)^{-1}D,\qquad \Pi_A=I-M_A E_A,\qquad
 \xi_A=\Pi_A x,\qquad \sigma_A(Y)=\Pi_A Y .
\end{equation}
We identify constants with scalars. Indeed $D\Pi_A=0$,
$E_A M_A=I$ and $\Pi_A1=1$, so $\Pi_A$ projects onto constants
along $AH^2$. Multiplication by any bounded analytic function
preserves this kernel. Thus
\[
 \Pi_A(Yv)=\sigma_A(Y)\Pi_A v,\qquad
 \Pi_A\diagrow AY(u,v)=\sigma_A(Y)\Pi_A v .
\]
This is the one-dimensional quotient multiplier of
Lemma~\ref{th:div:norm}. By Proposition~\ref{th:row:jets}
applied to $(A,0)$, $A$ has one simple zero in the disk and
$\Pi_A$ is evaluation there. In particular that zero is $\xi_A$.
Formula~\eqref{app:elimination} computes both numbers from
Toeplitz coefficients and makes them holomorphic in the symbols.

If $\sigma=\sigma_A(Y)=0$ the range is $AH^2$ of codimension one.
Otherwise the target $y$ has the solution
\[
 v=(\Pi_A y)/\sigma,\qquad u=E_A(y-Yv).
\]
In fact $y-Yv\in AH^2$ and $M_A E_A$ is the identity there.
For a fixed disk and uniformly bounded $M_A,M_Y,E_A$, this
right inverse has norm at most $C/|\sigma|$, since $|\sigma|$
is bounded. Conversely the adjoint of the displayed quotient
identity, tested on the unit vector proportional to $\Pi_A^*1$,
gives the upper bound in
\begin{equation}\label{app:obstruction}
 C^{-2}|\sigma|^2\le\Gamma(A,Y)\le|\sigma|^2 .
\end{equation}
The lower bound follows by taking adjoints of the right inverse
identity. Both bounds also hold at $\sigma=0$.
\end{remark}

\paragraph{The local block Toeplitz operator for the discriminant.}
For $\delta<1/42$ we fix the following normalization.
Use $x=\lambda+1$, $|x|\le1/3$, writing $y$ for space.
Set $e=a-1+\varepsilon q$, $\phi_1(y)=\sqrt{2/\pi}\sin y$,
$Q=I-\ip{\cdot}{\phi_1}\phi_1$, $w=Qe\phi_1$ and
$m=\int e\phi_1^2$. The Dirichlet pencil and its complementary
inverse are
\[
 P_{a,\varepsilon}(\lambda)=-\partial_y^2-1+x^2+2\lambda e,
 \qquad R=(QP_{a,\varepsilon}(\lambda)Q)^{-1}
                  \quad\text{on }Q L^2.
\]
A Neumann series gives $\|R\|\le(3-1/9-8\delta/3)^{-1}<1/2$.
Differentiating the inverse gives
$\|R_x\|\le(2/3+2\delta)/4<1/4$. The scalar Schur complement
of the complementary block is
\[
 S=x^2+2\lambda m-4\lambda^2 K,\qquad K=\int w Rw .
\]
The integral is bilinear. We use $S_x=\partial S/\partial x$
and form $\diagrow{S_x}{S}$ on $H^2(\tfrac13\D)$, with the
rescaling specified above.

\begin{theorem}\label{app:transition}
Assume $h<1/84$ and restrict $a$ to $\delta<1/42$. There is
exactly one $a_c(\varepsilon)\in[1-h,1+h]$ at which a multiple
eigenvalue occurs. It is a real double eigenvalue in
$|\lambda+1|<1/3$ with one eigenvector up to scale.
The two eigenvalues in that disk are a nonreal conjugate pair
below $a_c$ and distinct real eigenvalues above $a_c$.
All other eigenvalues are simple throughout. The local block Toeplitz operator
$\diagrow{S_x}{S}$ is onto precisely for $a\ne a_c$ and has
one-dimensional cokernel at $a_c$. Its squared gap satisfies
\[
  \left(\frac{|a-a_c|}{92}\right)^2\le\Gamma(S_x,S)
       \le 16|a-a_c|^2 .
\]
The following energy estimate holds even for $\delta<1/24$,
without the separate restriction on $h$.
\[
 \|e^{tA_c}\|\le3e^{-(1/2-6\delta)t}\qquad(t\ge0).
\]
\end{theorem}
\begin{proof}
In the orthonormal sine basis, with coordinates $(n u_n,v_n)$,
the reference generator has blocks
\[
 M_n=\begin{pmatrix}0&n\\-n&-2\end{pmatrix}=-I+N_n,
 \quad N_n^2=-(n^2-1)I,\quad \|N_n\|\le n+1.
\]
The centers $-1$ and $-1\pm i\sqrt{n^2-1}$, $n\ge2$, are
separated by more than one, as follows also by differentiating
$\sqrt{x^2-1}$. Outside their open disks of radius $1/3$,
the first-block resolvent norm is at most $3+2\cdot9=21$
by nilpotence. For $n\ge2$ the projections
$(I\pm N_n/(i\sqrt{n^2-1}))/2$ give the bound
$3(1+(n+1)/\sqrt{n^2-1})<9$. The damping perturbation has norm
at most $2\delta$. A Neumann series on the exterior and continuity
of Riesz projections along the straight perturbation show that
the first disk contains two eigenvalues counted with multiplicity
and every other disk one. This argument applies separately to
every circle with the same resolvent bound.

The spectral isolation alone holds under the weaker restriction
$\delta<1/24$. To see this, write $\mu_{n,\pm}=-1\pm i\sqrt{n^2-1}$
for $n\ge1$. Outside the disks put
$A=|\lambda-\mu_{n,+}|$, $B=|\lambda-\mu_{n,-}|$. Then
$A,B\ge1/3$ and
\[
 |\lambda|\le1+(A+B)/2\le12AB
   =12|n^2+\lambda^2+2\lambda|.
\]
For an eigenfunction $y$ the sine expansion would give
\[
 |\lambda|\|y\|_2/12\le
 \|-y''+(\lambda^2+2\lambda)y\|_2
 \le 2\delta|\lambda|\|y\|_2 ,
\]
which is impossible since zero is in the resolvent. This argument
applies along the whole straight perturbation.

\textbf{We apply the block Toeplitz index formula to count the
eigenvalues in each disk.} Fix a center $\mu$ and let $y_\tau$
denote the normalized initial-value solution for the damping
$1+\tau(c-1)$, $0\le\tau\le1$. Put
$f_\tau(z)=y_\tau(\pi,\mu+z/3)$. The preceding estimate excludes
boundary zeros throughout the homotopy. By
Proposition~\ref{th:row:index}, the defect of
$\diagrow{f_\tau}{0}$ equals the negative index of its square
completion. This is the number of zeros of $f_\tau$ in the disk,
counting their orders, since the common order with the zero
function is the order of $f_\tau$. Equivalently, it is the winding
number of $f_\tau$ on the unit circle. The initial-value solution
depends continuously on $(\tau,z)$ by the Volterra equation,
so this integer is constant. At $\tau=0$ the sine blocks give
count two at $-1$ and one at each higher center. The multiplicity
calculation in Theorem~\ref{app:global} transfers these counts to
the generator at $\tau=1$.

In particular, for $\delta<1/24$ the global block Toeplitz operator
$\diagrow FG$ of \eqref{app:weight} is onto if and only if the
first disk contains two distinct eigenvalues. Indeed, all higher
eigenvalues are simple. In the first disk conjugation preserves the
spectrum, so two distinct points are either real or a nonreal
conjugate pair. A single point must be real and have algebraic
multiplicity two. Its eigenspace has dimension one by uniqueness
for the initial-value problem. The defect formula in
Theorem~\ref{app:global} now gives codimension one in this case
and zero otherwise. In the double case precisely one eigenvalue
of the finite Gram matrices tends to zero and the second smallest
stays bounded away from zero.

\emph{The full energy space.}
The reference blocks define a strongly continuous semigroup
on $H^1_0(0,\pi)\times L^2(0,\pi)$ by the uniform bounds below
and density of finite sine sums. Its generator acts blockwise
on the maximal domain, since differentiation on each coordinate
is necessary and integration of the block equations proves
sufficiency. In these coordinates the domain condition is
$(n^2u_n),(nv_n)\in\ell^2$. The bounded perturbation
$(u,v)\mapsto(0,-2ev)$ therefore gives the damped generator
on the same domain.
The semigroup of the first block is bounded by $e^{-t}(1+2t)$
and the higher blocks by $(1+\sqrt3)e^{-t}$, hence the reference
semigroup is bounded by $3e^{-t/2}$. Variation of constants and
Gronwall's inequality give the asserted estimate.

Equivalently, on the generator domain put
$X=\|u_y\|_2^2+\|v\|_2^2$ and $Y=\|u_y\|_2^2+\|u+v\|_2^2$.
Poincar\'e's inequality gives $X/3\le Y\le3X$.
Using $u_t=v$ and integrating by parts gives
\[
 Y'+Y=-\|u_y\|_2^2+\|u\|_2^2-\|v\|_2^2
        -4\operatorname{Re}\ip{u+v}{ev}\le 12\delta Y ,
\]
since $\|v\|_2\le\sqrt{3Y}$ and $\|e\|_\infty\le\delta$.
Integration and density now give the bound for all energy data.

\emph{The signed obstruction on the first disk.}
We return to $\delta<1/42$.
The eigenvalues there are exactly the zeros of $S$. Indeed
a kernel vector of the pencil must have nonzero
first coordinate, and with that coordinate one its complementary
component is $-2\lambda Rw$. Also
$\|S-x^2\|_\infty\le 8\delta/3+32\delta^2/9<1/9$.
Thus $S$ has two zeros counting orders by Rouch\'e's theorem.
If they are distinct, each eigenvalue has algebraic multiplicity
one because the total Riesz rank is two. If there is a single
zero, its eigenvalue has algebraic multiplicity two by that
same rank count.

Use the block Toeplitz operator for the discriminant in the order $\diagrow{S_x}{S}$.
Since $\|S_x-2x\|_\infty\le 2\delta+8\delta^2<1/16$,
\eqref{app:elimination} applies with uniform bounds. Its
one-dimensional quotient gives $\xi=\Pi_{S_x}x$ and
$\sigma(a)=\Pi_{S_x}S$. The unique simple zero $\xi$ of $S_x$
is real by conjugation symmetry. Since $S_x$ is negative at
$-1/3$ and positive at $1/3$, the minimum of $S$ on this real
interval is $\sigma(a)=S(\xi)$. The estimate on $S-x^2$
gives positive values at both endpoints.

We can follow the sign of the quotient without tracking the
eigenvalues. The term from differentiating $\xi$ vanishes since
$S_x(\xi)=0$. The vector $w$ is independent of $a$, since
$Q\phi_1=0$. At the real point $\lambda=\xi-1$ the inverse $R$
is self-adjoint and $R_a=-2\lambda R^2$. Thus
\[
 \sigma'(a)=2\lambda\bigl(1+4\lambda^2\|Rw\|_2^2\bigr)
             \le -4/3 .
\]
There is also a direct comparison that avoids differentiating the
minimizer. At fixed real $|x|\le1/3$ write
$g_a=\phi_1-2\lambda R(a)w$, where here $R(a)$
denotes the complementary inverse at parameter $a$.
For clarity write $S(a,x)$ for the scalar complement.
The equation $P_{a,\varepsilon}g_a=S(a,x)\phi_1$ and
self-adjointness give, for $a\le b$ in the allowed range,
\[
 S(a,x)-S(b,x)=2(1-x)(b-a)\operatorname{Re}\ip{g_a}{g_b}.
\]
Indeed, pair the two pencil equations with the opposite vectors
and subtract. As $\|g_a-\phi_1\|_2\le4\delta/3<1/30$
and both corrections are orthogonal to $\phi_1$, the real
inner product lies between $3/4$ and $3/2$. Taking minima yields
\[
 b-a\le \sigma(a)-\sigma(b)\le4(b-a).
\]
Both $1-h$ and $1+h$ lie in the allowed range since $2h<1/42$.
For $a=1-h$ the pencil on the real interval satisfies
$P_{a,\varepsilon}\ge x^2 I$ since $e\le0$. Evaluating its form
on $\phi_1-2\lambda Rw$ gives $S\ge0$. At $a=1+h$ we have
$m\ge0$ and $S(0)=-2m-4K(0)\le0$ by positivity of $R$
there. Consequently $\sigma$ vanishes at exactly one
$a_c\in[1-h,1+h]$, including the case $h=0$.

By \eqref{app:elimination} the block Toeplitz operator fails to be onto just at
$a_c$, where its range is $S_xH^2(\tfrac13\D)$ of codimension
one. Proposition~\ref{th:row:jets} counts the common order of
$S_x,S$ there. Since $S_x$ has a simple zero at $\xi$, the
zero of $S$ is double. The rank count above gives algebraic
multiplicity two, while the formula for the complementary
component leaves just one independent eigenvector.

For $a<a_c$ the positive minimum excludes real zeros in the
disk, so the pair is nonreal and conjugate. For $a>a_c$ the
negative minimum and positive endpoint values give one real
zero on either side of $\xi$. The comparison of minima gives
$|a-a_c|\le|\sigma(a)|\le4|a-a_c|$.
To quantify \eqref{app:obstruction}, set $A=S_x$, $Y=S$.
On the rescaled unit disk $\|M_A\|,\|M_Y\|\le2$ and
$\|E_A\|\le(2/3-1/16)^{-1}<2$ by the backward shift
formula in \eqref{app:elimination}. Thus $\|\Pi_A\|\le5$.
For $\sigma\ne0$ and $\|y\|\le1$, the solution above satisfies
$|\sigma|\|v\|\le5$ and
$|\sigma|\|u\|\le2(|\sigma|+10)$, with $|\sigma|\le2$
by evaluation. In particular $C=92$ is admissible in
\eqref{app:obstruction}. This proves the claimed bounds, also
at the crossing where the gap vanishes.
The sign of $\sigma$ distinguishes the two regimes, while
the gap measures distance to the transition.
\end{proof}

\textbf{The global block Toeplitz operator detects the same transition.}
By Theorem~\ref{app:global}, $\diagrow FG$ in \eqref{app:weight}
is onto on both sides and has a one-dimensional cokernel on
the curve. The decay estimate follows independently from the
semigroup bound. A Jordan
term $t e^{\lambda_c t}$ at the double root decays since
$\lambda_c<0$. This explains the coexistence of coalescence
and exponential stability.

\begin{remark}[The critical curve for variable damping]\label{app:curveseries}
Let $\phi_n=(2/\pi)^{1/2}\sin(nx)$,
$q_{n1}=\int_0^\pi q\phi_1\phi_n\dd x$ and let $Q$ denote
orthogonal projection off $\phi_1$. Put
\[
 C_q=\sum_{n\ge2}\frac{|q_{n1}|^2}{n^2-1}.
\]
Near $(\lambda,a,\varepsilon)=(-1,1,0)$ the complementary
block $QP_{a,\varepsilon}(\lambda)Q$ on $QL^2$ is invertible.
With $w=Qq\phi_1$ the scalar Schur complement is
\begin{align*}
 S&=1+\lambda^2+2\lambda(a+\varepsilon q_{11})
                         -4\varepsilon^2\lambda^2 K,\\
 K&=\int_0^\pi w(x)
     [(QP_{a,\varepsilon}(\lambda)Q)^{-1}w](x)\dd x .
\end{align*}
The fixed real $w$ in the first factor makes this expression
analytic in the parameters. At the reference point $K=C_q$,
$K_\lambda=0$ since $P_\lambda=0$. The equations
$S=S_\lambda=0$ have invertible Jacobian in $(a,\lambda)$
with rows $(-2,0),(2,2)$. The implicit function theorem
therefore gives an analytic curve locally. The coefficients below also
follow from the one-parameter splitting data in
\cite[\S3]{Cox}, as discussed in \S\ref{app:review}. Substituting
$a=1+a_1\varepsilon+a_2\varepsilon^2+\cdots$ and
$\lambda=-1+l_1\varepsilon+l_2\varepsilon^2+\cdots$
gives $a_1=-q_{11}$, $l_1=0$,
$-2a_2-4C_q=0$ and $2l_2+2a_2+8C_q=0$. Hence
\[
 a_c=1-\varepsilon q_{11}-2C_q\varepsilon^2+O(\varepsilon^3),
 \qquad
 \lambda_c=-1-2C_q\varepsilon^2+O(\varepsilon^3).
\]
For $q=\cos x$, $q\phi_1=\phi_2/2$ and $C_q=1/12$.
Reflection $x\mapsto\pi-x$ changes $\varepsilon$ to
$-\varepsilon$, improving both errors to $O(\varepsilon^4)$.
In particular
\begin{equation}\label{app:cosine}
 a_c=1-\varepsilon^2/6+O(\varepsilon^4),\qquad
 \lambda_c=-1-\varepsilon^2/6+O(\varepsilon^4).
\end{equation}
At $a=1$ the roots are $-1\pm\varepsilon/\sqrt3+O(\varepsilon^2)$
by substituting $\lambda=-1+\varepsilon v$ into $S$ and solving
the divided equation with leading term $v^2-1/3$.

Use one fixed $\beta$ for all nearby dampings in \eqref{app:weight}.
In fact both symbols are Lipschitz continuous in the $L^1$
distance on each bounded set of dampings in $L^\infty$.
For $\|c\|_\infty,\|\widetilde c\|_\infty\le K$ put
$B=1+e^{2(\beta+1)\pi}$. Then
\[
 \max\{\|F_c-F_{\widetilde c}\|_\infty,\|G_c-G_{\widetilde c}\|_\infty\}
 \le B^2 e^{2BK\pi}\|c-\widetilde c\|_1 .
\]
Indeed, for $\re\lambda\le\beta+1$ the integral equation for
$h$ in the proof of Theorem~\ref{app:global} has kernel bounded
by $B$ before multiplication by the damping. Gronwall's
inequality gives $|h_c(x,\lambda)|\le Be^{BK\pi}$. Subtract
the two integral equations. The forcing term in the difference
has modulus at most $B^2e^{BK\pi}\|c-\widetilde c\|_1$.
A second application of Gronwall's inequality gives the stated
bound for $H_c-H_{\widetilde c}$ throughout that half-plane.
Cauchy's estimate on the unit circle about $L(z)$ gives the same
bound for the spectral derivative at $L(z)$. The inverse chart has nonzero derivative
at $-1$. Theorems~\ref{app:quartic} and~\ref{app:transition} now give
$\Gamma(F,G)\asymp\varepsilon^4$ at $a=1$.
Thus the Gram bound detects the order of splitting.
\end{remark}

\topic{A Toeplitz quotient proof of the Cox--Overton formulas}

The following calculation works in any dimension. We compute
the displacement and splitting of the critical pair from the
two scalars in \eqref{app:elimination}, without choosing either
eigenvalue branch. This gives another derivation of the formulas
of Cox and Overton \cite{Cox}. We also check the coefficients
by a scalar contour calculation. The monic quadratic records
the sign of the splitting, while the Gram lower bound measures
the separation.

Let $A$ be the positive Dirichlet Laplacian on a bounded connected
domain, with eigenvalues $\Lambda_1=\omega^2<\Lambda_2\le\cdots$
and real orthonormal eigenfunctions $\phi_j$, $\phi_1>0$ inside.
Use the form realization, with compact resolvent. The self-adjoint
realization and its orthonormal eigenbasis
are the spectral input. In these coordinates the graph relation
$Au=v$ is equivalent to $v_j=\Lambda_j u_j$ for every $j$.
Necessity follows by testing against $\phi_j$. Conversely, if
$u,v\in L^2$ satisfy these equations, then for every $w\in
\operatorname{dom} A$ the forward implication and Parseval give
$\langle v,w\rangle=\langle u,Aw\rangle$. Self-adjointness
gives the claimed graph relation. For a real bounded perturbation
$h$ of the constant damping $\omega$, put
\[
 m(h)=\int h\phi_1^2,\qquad
 C(h)=\sum_{j\ge2}\frac{|\int h\phi_1\phi_j|^2}
                                  {\Lambda_j-\Lambda_1}.
\]
The temporal eigenvalues are the parameters $\lambda$ for which
$(A+\lambda^2+2\lambda(\omega+h))u=0$ has a nonzero solution.
Write the two near $-\omega$ as $-\omega+x_\pm$. Set
$d=(x_++x_-)/2$ and $\rho=(x_+-x_-)^2/4$, retaining the sign
of the square.

\begin{proposition}[Trace and discriminant]\label{app:CO}
As $\eta=\|h\|_\infty\to0$, uniformly in direction,
\begin{align}
 d&=-m(h)-4\omega C(h)+O(\eta^3),\label{app:COmean}\\
 \rho&=2\omega m(h)+m(h)^2+4\omega^2 C(h)+O(\eta^3).
 \label{app:COdisc}
\end{align}
For the monic local polynomial $p=(x-d)^2-\rho$, the
determinant of multiplication by $p'$ on the two-dimensional
local Hardy quotient is $\Res(p,p')=-4\rho$. By
Definition~\ref{ap:th:poly:def} the signed discriminant is
$\Disc(p)=4\rho$. These identities recover the perturbation formulas of
\cite[Proposition 3.1 and Eqs.~(3.5)--(3.7)]{Cox} with the
index clarification below. The same formulas hold for a bounded
self-adjoint perturbation $B$ of the damping, with $\eta=\|B\|$,
$m=\langle B\phi_1,\phi_1\rangle$ and the mixed matrix elements
$\langle B\phi_1,\phi_j\rangle$ in the sum defining $C$.
The inner product is linear in its first argument.
\end{proposition}
\begin{proof}
Use $x=\lambda+\omega$ and project the spatial pencil
$A-\omega^2+x^2+2(x-\omega)h$ off $\phi_1$ by $Q$. Fix a
small disk $|x|\le r$ with $r^2<\Lambda_2-\Lambda_1$.
The compressed unperturbed inverse is
$R(x)=(Q(A-\omega^2+x^2)Q)^{-1}$ on the complement. It is
bounded and analytic in $x^2$. The perturbed inverse there is
$R(x)+O(\eta)$ uniformly by a Neumann series. Indeed its
perturbing term has norm at most $2(\omega+r)\eta$ also for
operator damping. In that case the two off-diagonal blocks of
$B$ are $v=QB\phi_1$ and $v^*$. Their contribution uses
$v^*R(x)v$, analytic in $x^2$, with value $C$ at zero by
the spectral expansion. All subsequent scalar estimates use
only $\|v\|,|m|\le\eta$ and the fixed gap.

Writing $v=Qh\phi_1$ and $m=m(h)$, the scalar Schur
complement is therefore
\[
 S(x)=x^2+2(x-\omega)m-4(x-\omega)^2 k(x)+O(\eta^3),
 \qquad k(x)=\int v R(x)v=C(h)+O(\eta^2 x^2).
\]
Here and below the estimates are uniform on the fixed circle,
and $k$ is even. By Rouch\'e's theorem $S$ has two zeros.
Block inversion gives the same eigenvalues as the pencil.
The unperturbed generator is a direct sum of two-dimensional
wave blocks in the Laplacian basis, with just the critical block
in this disk. Its resolvent is bounded on the circle, so the
Riesz rank stays two under the bounded damping perturbation.
This proves the agreement of multiplicities too.

\textbf{We now apply the block Toeplitz operator for the Hardy discriminant to compute both
coefficients.}
Take $A_1=S_x$, $\Pi=\Pi_{A_1}$, $\xi=\Pi x$ and $\sigma=\Pi S$
in \eqref{app:elimination}. The estimates hold on a slightly
larger disk, chosen with squared radius below
$\Lambda_2-\Lambda_1$, so Cauchy's estimate preserves the
$O(\eta^3)$ remainder after one derivative on the chosen disk.
Since $A_1=2x+O(\eta)$, the projections are uniformly bounded
and $\xi=O(\eta)$ by the Neumann series at $h=0$.
The identity $\Pi A_1=0$ and multiplicativity now give
\[
 0=2\xi+2m-8(\xi-\omega)\Pi k-4(\xi-\omega)^2\Pi k'
            +O(\eta^3).
\]
Here $\Pi k=C(h)+O(\eta^2|\xi|^2)$ and
$\Pi k'=O(\eta^2|\xi|)$ by evenness and the uniform analytic
bounds. Applying the same projection to the second column gives
\begin{align*}
 \xi&=-m-4\omega C(h)+O(\eta^3),\\
 \sigma&=\xi^2+2(\xi-\omega)m-4(\xi-\omega)^2\Pi k+O(\eta^3)\\
       &=-2\omega m-m^2-4\omega^2 C(h)+O(\eta^3).
\end{align*}

To convert the data from the block Toeplitz operator to the physical pair, use
Lemma~\ref{th:div:norm} on the two-dimensional quotient by
$S$. Its monic polynomial is $p=(x-d)^2-\rho$ and $S=Up$,
with $p,U$ analytic in the perturbation. For complex $h$
we continue the bilinear formula for the pencil, replacing
the modulus squares in $C(h)$ by squares of the linear
coefficients. The two formulas coincide for real $h$.
For the operator extension the analytic expression is
$\langle B Q R(x) Q B\phi_1,\phi_1\rangle$,
with $R(x)$ extended by zero on $\phi_1$. It is quadratic
in $B$ and agrees with $v^*R(x)v$ for self-adjoint $B$.
At zero $p=x^2$, $U=1$. The first variation of $S$
is a polynomial of degree at most one, as is that of $p$.
Their difference is $x^2$ times the first variation of $U$,
so this last variation vanishes. Hence $U=1+O(\eta^2)$
uniformly and $U'(\xi)=O(\eta^2)$ by Cauchy's estimate.
Since $p(\xi)=\sigma/U(\xi)=O(\eta)$, projecting the identity
$S'=U'p+Up'$ gives
\[
 2(\xi-d)=-p(\xi)U'(\xi)/U(\xi)=O(\eta^3),
 \qquad \rho=(\xi-d)^2-\sigma/U(\xi)=-\sigma+O(\eta^3).
\]
This proves \eqref{app:COmean}--\eqref{app:COdisc} from the block Toeplitz operator.

\emph{Independent check of the two coefficients.}

With the branch of the logarithm near one on the circle, let
$[x^{-j}]$ denote a Laurent coefficient on a surrounding
annulus. For $j=1,2$ the argument principle followed by
integration by parts gives
\[
 x_+^j+x_-^j=-j[x^{-j}]\log(S(x)/x^2).
\]
Indeed, integrate $x^j(S'/S-2/x)$ around the circle and use
the single-valued logarithm there. Up to $O(\eta^3)$ the log is
\[
 \frac{2(x-\omega)m}{x^2}
 -\frac{4(x-\omega)^2 k(x)}{x^2}
 -\frac{2(x-\omega)^2m^2}{x^4}.
\]
The coefficients of $x^{-1},x^{-2}$ are respectively
$2m+8\omega C(h)$ and
$-2\omega m-4\omega^2 C(h)-2m^2$ to this precision.
Use $\rho=(x_+^2+x_-^2)/2-d^2$ to obtain
\eqref{app:COmean}--\eqref{app:COdisc}.

The contour calculation recovers the coefficients
independently. To identify the signed determinant, use the
basis $1,x-d$ on $H^2(r\D)/pH^2(r\D)$, valid also at a
double zero by jet interpolation. Multiplication by $p'$
has matrix $\left(\begin{smallmatrix}0&2\rho\\2&0\end{smallmatrix}\right)$
and determinant $-4\rho$. Since $S'=U'p+Up'$, the corresponding
determinant for $S'$ has the extra factor $U(x_+)U(x_-)$.
At coincidence the two jets give the same factor $U(d)^2$
by triangularity. The monic convention removes it. In particular,
if $X$ is multiplication by $x$ on the quotient, the branches
are exactly
\[
 -\omega+\tfrac12\tr X\ \pm\
       \tfrac12\sqrt{-\det p'(X)}.
\]
The two contour moments above are $\tr X$ and $\tr X^2$,
since the matrix of $X$ has characteristic polynomial $p$.
\end{proof}

\topic{The two branches and the direction of motion}

\begin{remark}[Splitting along a fixed line]\label{app:branchmotion}
Take $h=\varepsilon q$, $q\ne0$, $\varepsilon>0$ tending to
zero. Write $m=m(q)$ and $C=C(q)$. The average eigenvalue
is $-\omega-\varepsilon m-4\omega C\varepsilon^2+
O(\varepsilon^3)$, precisely \cite[Proposition~3.1, p.~1358]{Cox}.
If $m\ne0$, taking the square root of \eqref{app:COdisc} yields
\begin{align*}
 \lambda_\pm={}&-\omega\pm\sqrt{2\omega m}\,\varepsilon^{1/2}
 -m\varepsilon
 \ \pm\frac{m^2+4\omega^2 C}{2\sqrt{2\omega m}}\,
             \varepsilon^{3/2}
 -4\omega C\varepsilon^2+O(\varepsilon^{5/2}).
\end{align*}
The signs are paired. For $m<0$ take the square root with
positive imaginary part. This gives the half-power coefficient
and the linear correction in \cite[Eqs.~(3.5)--(3.6), p.~1360]{Cox}.
If $m=0$, completeness and positivity of $\phi_1$ give $C>0$.
Then \eqref{app:COdisc} gives the tangent splitting, using the
mixed coefficient explained below,
\[
 \lambda_\pm=-\omega\pm2\omega\sqrt C\,\varepsilon
                  +O(\varepsilon^2).
\]
Indeed $d,\rho$ are analytic in $\varepsilon$ by the contour
formula, and $\rho/\varepsilon^2$ is a unit in the tangent case.

More precisely, let $\alpha_q(t)$ be the supremum of real
parts of the temporal eigenvalues for damping $\omega+tq$.
It is finite near zero. In fact, even for a bounded operator perturbation $B$
without a self-adjointness assumption, every temporal eigenvalue
has negative real part if $\|B\|<\omega$. Indeed $\lambda=0$
is excluded by positivity of the Laplacian. For a normalized
eigenvector $u$, pair the pencil equation with $u$, multiply
by $\overline\lambda$ and take real parts. This gives
\[
 (\ip{Au}{u}+|\lambda|^2)\re\lambda
   =-2|\lambda|^2(\omega+\re\ip{Bu}{u})<0 .
\] At zero they all equal $-\omega$. There are
$c_q,r_q>0$ such that
\[
  \alpha_q(t)\ge-\omega+c_q|t|\qquad (|t|<r_q).
\]
Indeed, for $t>0$ and $m>0$ the right branch gains
$\sqrt{2\omega m}\sqrt t+O(t)$. For $m<0$ the mean real
part gains $-mt+O(t^2)$, and for $m=0$ the right branch gains
$2\omega\sqrt C\,t+O(t^2)$. Each gain exceeds a positive
multiple of $t$ near zero. Apply the same argument to $-q$
and take the smaller constants. This proves strict local
minimality on each fixed nonzero line. Strict monotonicity
between two positive parameters is a separate question.
\end{remark}

\paragraph{A check on the printed formula.}
On p.~1361 of Cox and Overton, both (3.7) and the preceding
sum print $(q\phi_n,\phi_n)^2$ in our notation. The trace
calculation on p.~1359 and Proposition 3.1 use
$(q\phi_1,\phi_n)^2$, as does the Schur complement here.
The difference is testable. On $(0,\pi)$ take $q=\cos x$.
Reflection makes every diagonal element zero, while
$q\phi_1=\phi_2/2$ gives $C=1/12$ and a nonzero splitting
$\pm\varepsilon/\sqrt3$. We therefore read the repeated
subscript $n$ on p.~1361 as an apparent typographical error.

\begin{remark}[The fourth-power law for the damped wave]\label{app:wavegram}
In the chart $x=rz$ take $f=S(rz)$ and $g=f'$. At $h=0$,
$f=r^2z^2$ and $g=2r^2z$. Theorem~\ref{app:leading} gives
$\Gamma(f,g)\sim4|\rho|^2/5$ along split roots. Thus on a
fixed ray its leading term is
$16\omega^2 m^2\varepsilon^2/5$ if $m\ne0$ and
$64\omega^4 C^2\varepsilon^4/5$ if $m=0$.
For real perturbations the monic resultant
$\Res(p,p')=-\Disc(p)=-4\rho$ in the convention of
Definition~\ref{ap:th:poly:def} is negative for two distinct real
roots and positive for a nonreal conjugate pair. The Gram
bound measures their separation.
\end{remark}

\begin{corollary}[Monotonicity on a fixed line for the string]\label{app:linemon}
On $(0,\pi)$ take any fixed nonzero real $q\in L^\infty$.
For damping $1+tq$ the spectral abscissa is strictly increasing
in $t$ on some interval $[0,t_q]$ with $t_q>0$.
\end{corollary}
\begin{proof}
Write $\alpha(t)$ for the supremum of real parts of spectral
points plus one. It is zero at $t=0$. We first bound the
variation of all higher modes simultaneously.

\textbf{Apply the one-dimensional Toeplitz quotient
\eqref{app:elimination} on every higher spectral disk.}
Allow $e=tq$ to be complex with $\delta=|t|\|q\|_\infty<1/42$.
The disjoint disks in Theorem~\ref{app:transition} still
isolate the spectrum by the same norm estimate. For $j\ge2$,
write $\lambda_j=-1\pm i\sqrt{j^2-1}$, $\lambda=\lambda_j+x$,
$|x|\le1/3$ and $\ell=2(\lambda_j+1)$. Off $\phi_j$ the
unperturbed pencil has entries $k^2-j^2+x(\ell+x)$.
Its perturbation has norm at most $2(j+1/3)\delta$.
The inverse $R_j$ of the compressed perturbed pencil therefore
has norm at most $2/j$, since
\[
 2j-1-2j/3-1/9-2(j+1/3)\delta>j/2 .
\]
With $m_j=\int e\phi_j^2$ and $w_j=e\phi_j-m_j\phi_j$,
divide the Schur complement by $\ell+x$ to obtain
\[
 F_j=x+\frac{2\lambda m_j-4\lambda^2\int w_j R_jw_j}{\ell+x}.
\]
The integrals are bilinear. Since $|\ell+x|\ge j$ and
$|\lambda|\le 7j/6$, we have
$\|F_j-x\|_\infty\le 7\delta/3+98\delta^2/9<1/12$.
Hence $\|DM_{F_j}-I\|<1/4$ on every such disk. The block Toeplitz operator
$\diagrow{F_j}{x-u}$ fails to be onto exactly for
$u=\Pi_{F_j}x$. Thus \eqref{app:elimination} gives the
eigenvalue displacement as a holomorphic function of $t$,
written $x_j(t)$ for either choice of sign. Put
$R=1/(126(1+\|q\|_\infty))$. On $|t|\le3R$ one has
$\delta<1/42$, so $|x_j(t)|<1/3$. Substitution in the
bound for $F_j-x$ gives $|x_j(t)|\le3\delta$.
Cauchy's estimate on circles of radius $R$ first gives
$|x_j'|\le1/(3R)$ on $|t|\le2R$ and then
$|x_j''|\le1/(3R^2)$ on $|t|\le R$, uniformly in both
the mode and the sign. For the first pair we use the quotient expansions
\eqref{app:COmean}--\eqref{app:COdisc}.

For $m(q)>0$ the larger real branch in the first disk is
strictly increasing for small $t>0$ by its convergent series
in $\sqrt t$. It dominates the remaining roots, whose real
displacements outside the disk are uniformly $O(t)$. For
$m(q)<0$ the real parts in the first disk coincide and are
given by the analytic mean displacement $d$. For $m(q)=0$
both roots there are analytic in $t$. In both latter cases
the real displacements $f_j(t)$ of all roots, including these
two, consequently satisfy
\[
 f_j(0)=0,\qquad |f_j''(t)|\le H,\qquad
 \alpha(t)=\sup_j f_j(t)\ge c t
\]
for fixed $c>0$, finite $H$, and sufficiently small positive
$t$, by the first pair expansions. Choose $t_q$ small enough
that $2Ht_q<c/2$. For $0<s<t\le t_q$ take a sequence of
indices with $f_j(s)\to\alpha(s)$. Eventually $f_j(s)/s>c/2$.
The mean value theorem gives $f_j'(v)>c/2$ for some $v\in(0,s)$,
so $f_j'>c/4$ on $[s,t]$. Passing to the supremum gives
$\alpha(t)\ge\alpha(s)+(c/4)(t-s)$. The case $s=0$ follows
from the positive lower bound.
\end{proof}

For a fixed nonzero bounded real direction this proves the string case
of \cite[Proposition~3.2, p.~1361]{Cox} with explicit control of the supremum over higher modes.
The quotient locates one simple root in each higher disk.
One could also use Rouch\'e's theorem and the implicit
function theorem there. The monotonicity argument uses
the uniform derivative bounds and the passage to the supremum.
The uniform separation is specific to the interval. No radius
uniform in the perturbation direction is asserted.

\topic{Higher contact with the critical curve}

The cosine profile connects the damped string to a classical
Mathieu characteristic value. This permits an explicit test of
the Gram law along a path tangent to the collision set.
We use the convention $Y''+(A-2p\cos 2s)Y=0$.

\begin{proposition}\label{app:tuned}
For $q=\cos x$ the critical curve satisfies
\begin{align*}
 a_c&=1-\varepsilon^2/6-\varepsilon^4/432+O(\varepsilon^6),\\
 \lambda_c&=-1-\varepsilon^2/6-\varepsilon^4/144+O(\varepsilon^6).
\end{align*}
On $a=1-\varepsilon^2/6$, for all small nonzero real
$\varepsilon$, the two roots are simple and real and
\[
  \lambda_+-\lambda_-=\frac{2}{\sqrt{216}}\varepsilon^2
             +O(\varepsilon^4),\qquad
  \Gamma(F,G)\sim C_{\rm str}\varepsilon^8
\]
for a fixed chart, with $C_{\rm str}>0$ as given below.
\end{proposition}
\begin{proof}
Set $s=x/2$. The first Dirichlet spatial eigenvalue on
$(0,\pi/2)$ for $-\partial_s^2+2p\cos 2s$ is $b_2(p)$ near
$p=0$, since the odd $\pi$-periodic solution restricts to
the Dirichlet mode $\sin 2s$ at zero. The relevant eigenvalue
is simple there and remains isolated. The local spectral
equation is
\[
 P=\lambda^2+2a\lambda+b_2(4\lambda\varepsilon)/4=0 .
\]
This factor has the spectral zero orders by taking the
resolvent on that analytic rank-one projection. By
\cite[Eqs.~28.4.4 and 28.6.5]{DLMF}, $b_2(p)=4-p^2/12+5p^4/13824+
O(p^6)$. Write $t=\varepsilon^2$. Thus
\[
 P=1+2a\lambda+(1-t/3)\lambda^2+
                  (5/216)\lambda^4 t^2+O(t^3).
\]
Put $a=1-t/6+A t^2$, $\lambda=-1-t/6+B t^2$.
The $t^2$ coefficients of $P,P_\lambda$ are
$-2A-1/216$ and $2(A+B)+1/54$, giving the displayed
curve. With $A=0$, $\lambda=-1-t/6+tv$ gives
$P/t^2=v^2-1/216+O(t)$. The simple roots in $v$ give
the splitting. If $b=L^{-1}(-1)$ and $C_b$ is the right side
of \eqref{app:leadingvalue} for the unperturbed block Toeplitz operator, then
$C_{\rm str}=C_b(2/(\sqrt{216}|L'(b)|))^4$ by
Theorems~\ref{app:leading} and~\ref{app:transition}.
\end{proof}

\paragraph{A check directly in the sine basis.}
Write $d=1+\lambda^2+2a\lambda$, $w=\lambda\varepsilon$.
The pencil has diagonal $d+n^2-1$ and adjacent entries $w$.
Eliminating modes $n\ge2$ near $d=w=0$ gives
\[
 d=\frac{w^2}{3+d-w^2/(8+d+O(w^2))}.
\]
Indeed the restriction to $n\ge4$ has a uniformly bounded
analytic inverse, and couples to mode three through $w$ only.
The implicit solution $d(w)$ is even by reflection. Substituting
$d=w^2/3+O(w^4)$ gives
$d=w^2/3-5w^4/216+O(w^6)$, recovering both coefficients of
the Mathieu reduction independently.

\subsubsection{A point sensor for the heat equation}\label{app:heat}

Let $u_t=u_{xx}$ on $(0,1)$ with zero endpoint values and
initial data in $L^2(0,1)$. Write $c_n$ for the initial
coefficients in the orthonormal basis $\sqrt2\sin(\pi nx)$
and $\lambda_n=\pi^2n^2$ for the decay rates. At a sensor
placed at $0<a<1$ the recorded signal is
\[
 u(t,a)=\sqrt2\sum_{n\ge1} c_n\sin(\pi na)e^{-\lambda_nt}.
\]
The signal is defined for $t>0$. Point evaluation at $t=0$ does
not define a bounded functional on $L^2(0,1)$, as is seen by
taking continuous triangular peaks of height one supported on
intervals shrinking to $a$. By contrast, the signal belongs to
$L^2(0,\infty)$ since the squared $L^2$ norms of the functions
$\sqrt2\sin(\pi na)e^{-\lambda_nt}$ sum to at most
$\sum_n 1/\lambda_n<\infty$ and the $c_n$ are square summable.
If $\sin(\pi na)=0$, the $n$th mode is invisible. Even if
every mode is visible, very small coefficients can make it
difficult to recover the state. For $T>0$ we say the final
state is \emph{observable} in time $T$ if some finite $C_T$
satisfies
\begin{equation}\label{app:obs}
 \|u(T,\cdot)\|_2^2\le C_T\int_0^T |u(t,a)|^2\dd t
\end{equation}
for all initial data. Write $T_*(a)$ for the infimum of such
positive times, with empty infimum $+\infty$.
Dolecki's theorem \cite{Dolecki,Letrouit} identifies this time
through the small values of $\sin(\pi n a)$. We derive an
equivalent description by finite determinants and a separate
test at $T=T_*(a)$ when $0<T_*(a)<\infty$. The principal
quantitative result, Theorem~\ref{app:cost}, determines the
leading cost when observation fails at this positive threshold. For the general relationship between
model-space interpolation and control see \cite{JPP}.

\topic{Two inner functions}
To compare the decay rates with the zeros of the sensor weight,
use a complex variable $s$ whose positive real values represent
decay rates. We use $H^2$ of the right half-plane in the
normalization given by the unitary change of variables
\[
  f\in H^2(\D)\longmapsto
  \frac{\sqrt2}{1+s}f\left(\frac{s-1}{s+1}\right).
\]
Indeed, at $s=iy$ the boundary measure is $\dd y/(2\pi)$,
since the angular Jacobian has modulus $2/(1+y^2)$.
This map intertwines analytic multipliers, so Section~\ref{theory}
applies with symbols transported to $\D$ by $s=(1+z)/(1-z)$.
In this normalization the unit kernel at $\lambda_n$ is
$k_n(s)=\sqrt{2\lambda_n}/(s+\lambda_n)$, as follows by
transporting the unit disk kernel. For $l>0$ put
\[
 U_l(s)=\frac{\sin(l\sqrt s)}{\sinh(l\sqrt s)}
     =\prod_{n=1}^\infty
       \frac{\lambda_n/l^2-s}{\lambda_n/l^2+s},\qquad
 B_N(s)=\prod_{n=1}^N\frac{\lambda_n-s}{\lambda_n+s}.
\]
The ratio is independent of the square-root choice. Euler's
products give the equality and convergence on compact subsets.
These are pure Blaschke products since their zeros $\alpha$
satisfy $\sum_\alpha \re\alpha/(1+|\alpha|^2)<\infty$.
In particular $U_1$ vanishes at every $\lambda_n$ and $U_a$
vanishes there precisely when the $n$th sine mode is invisible
at $a$. The denominator $\sinh(l\sqrt s)$ keeps the quotient
bounded and contributes a known factor to the determinant.

\textbf{We now apply the theory of Hardy resultants to the heat
sensor.} The common zeros of $U_1$ and $U_a$ detect invisible modes.
To measure a weak but nonzero response we must also retain the
modulus of each successive model-space determinant.
\begin{remark}[Dense range and failure of surjectivity]\label{app:heatclosure}
The block Toeplitz operator for $(U_1,U_a)$ has dense range exactly for irrational
$a$, by the description of the range closure in
Proposition~\ref{th:row:closure}. It is never onto, since at $\lambda_n$ its
symbol norm is at most $1/\sinh(\pi a n)$ and the adjoint of a surjective block Toeplitz operator
would be uniformly bounded below on normalized reproducing
kernels. Thus the Hardy-space resultant of $U_1,U_a$ vanishes for
every sensor position $a$. For irrational $a$, unique recovery from a time
interval follows also by analytic continuation of the signal
and extraction of its successive exponentials as $t\to\infty$.
This qualitative uniqueness leaves the size of $C_T$ undecided.
\end{remark}

For $K_{B_N}=H^2\ominus B_NH^2$, let $P_{B_N}$ be its
orthogonal projection. Use the compression of \S\ref{th:in:section}
and put
\[
 A_{B_N}(U_a)=P_{B_N}M_{U_a}|_{K_{B_N}},\qquad
 r_N=|\det A_{B_N}(U_a)|,\qquad r_0=1 .
\]
Thus $r_N$ is the modulus of the finite model-space resultant.
The square compression acts on the model space of the first $N$
spectral zeros. It differs from the rectangular monomial section
$A_N$ in \eqref{th:row:gram}.
Here $r_N>0$ exactly when the block Toeplitz operator for $(B_N,U_a)$ is onto.
Indeed, its range contains $B_N H^2$ and projects onto
$A_{B_N}(U_a)K_{B_N}$ since $U_a B_N H^2\subset B_N H^2$.

Write $s_{\min}(A_{B_N}(U_a))$ for the least singular value of
this compression.
The determinant multiplies all the singular values together.
By Proposition~\ref{th:in:blaschke}, the modulus $r_N$ is the product
of the sensor factors $|U_a(\lambda_n)|$ for $n\le N$. The two
matrix quantities recover the same time threshold with different
normalizations.

\begin{theorem}[Observation time from a determinant]\label{app:heattime}
For every $a\in(0,1)$ one has
\begin{align}
 r_N&=\prod_{n=1}^N
       \frac{|\sin(\pi n a)|}{\sinh(\pi n a)},\label{app:detformula}\\
 T_*(a)&=\limsup_{N\to\infty}\frac{-\log r_N}{\pi^2N^2}
                      -\frac{a}{2\pi}\label{app:timeformula}\\
 &=\limsup_{N\to\infty}
       \frac{-\log s_{\min}(A_{B_N}(U_a))}{\pi^2N^2}.\label{app:singtime}
\end{align}
Use $-\log0=+\infty$. If $a$ is irrational, $r_N>0$ at
every finite stage. In every case $r_N\to0$.
\end{theorem}
\begin{proof}
The normalized reproducing kernels $k_n$ at the $\lambda_n$,
$1\le n\le N$, span $K_{B_N}$ by evaluation and Blaschke
division. They diagonalize $A_{B_N}(U_a)^*$ with eigenvalues
$\overline{U_a(\lambda_n)}$, proving \eqref{app:detformula}.
A rational $a$ gives an invisible mode, so all three assertions
follow in that case. For irrational $a$ put
$L_n=-\log|\sin(\pi n a)|\ge0$. We use
\begin{equation}\label{app:dolecki}
 T_*(a)=\limsup_{n\to\infty}\frac{L_n}{\pi^2n^2}
\end{equation}
from \cite[Corollary~1, (5), p.~292]{Dolecki}. \S\ref{app:endpt} proves it independently.
Since $\log\sinh(\pi n a)=\pi n a-\log2+\log(1-e^{-2\pi n a})$,
the sum of these logarithms is $\pi aN^2/2+O_a(N)$.
In particular $r_N$ tends to zero.

To prove \eqref{app:timeformula} it remains to show
\begin{equation}\label{app:sud}
 \limsup_N N^{-2}\sum_{n\le N}L_n=\limsup_n n^{-2} L_n .
\end{equation}
The inequality $\ge$ uses nonnegativity. Put
$\delta_n=\operatorname{dist}(na,\mathbb Z)$ and choose $q\le N$
minimizing $\delta_q$. Then $q\to\infty$ by the pigeonhole
principle and irrationality. If $\delta_q\ge1/(2N)$, the sum is
at most $N\log N$ by $|\sin(\pi n a)|\ge2\delta_n$.
Otherwise, the closest integer $p$ to $qa$ is coprime to $q$
by minimality. For $q\nmid n$ we have
$\delta_n\ge1/q-n\delta_q/q\ge1/(2q)$.
For multiples use $\delta_n\ge\delta_q$. Hence
\[
 \sum_{n\le N}L_n\le N\log N+(N/q)\log(1/\delta_q).
\]
Divide by $N^2$ and use $N\ge q$ and
$\log(1/\delta_q)\le L_q+\log\pi$. This proves \eqref{app:sud}.

For \eqref{app:singtime} the kernel vectors have Gram matrix
\[
 C_{nm}=\frac{2\sqrt{\lambda_n\lambda_m}}{\lambda_n+\lambda_m}
       =\frac{2nm}{n^2+m^2}.
\]
Write $C_N=(C_{nm})_{n,m=1}^N$. Let $S_N:\C^N\to K_{B_N}$ map
the standard coordinate vectors to these normalized kernels.
The distance from the $n$th normalized kernel to the span
of the other kernels is
\begin{equation}\label{app:dist}
 P_{n,N}=\prod_{j\ne n,\ j\le N}
    \left|\frac{j^2-n^2}{j^2+n^2}\right|
 \ \ge\ P_{n,\infty}=\frac{\pi n}{\sinh(\pi n)}.
\end{equation}
Indeed, the orthogonal complement of the other kernels in
$H^2$ is the product of their Blaschke factors times $H^2$.
The norm of the restricted evaluation functional is the
modulus of that product at $\lambda_n$ times the original
evaluation norm. For the infinite product use
$\prod_{j\ne n}|1-n^2/j^2|=1/2$ from differentiating
$\sin(\pi x)/(\pi x)$ at $n$, and
$\prod_{j\ne n}(1+n^2/j^2)=\sinh(\pi n)/(2\pi n)$.

Thus $\|S_N\|\le\sqrt N$ and
$\|S_N^{-1}\|\le\sqrt N\max_{n\le N}P_{n,N}^{-1}$ by the
norms of the coordinate functionals. With
$m_N=\min_{n\le N}|U_a(\lambda_n)|$, diagonalization yields
\[
 m_N/(\|S_N\|\|S_N^{-1}\|)
            \le s_{\min}(A_{B_N}(U_a))\le m_N.
\]
It follows that $-\log s_{\min}(A_{B_N}(U_a))=\max_{n\le N}L_n+O_a(N)$.
The limsup of the running maximum divided by $N^2$ agrees
with the individual limsup, by taking a tail bound
$L_n\le C n^2$ for every $C$ above the latter when finite.
The reverse inequality is immediate. This proves \eqref{app:singtime}.
\end{proof}

\paragraph{What the subtraction removes.}
The term $a/(2\pi)$ in \eqref{app:timeformula} is the contribution
of the denominator used to make the sensor symbol inner.
The remaining factor is a product of sines, related to
Sudler products \cite{Sudler}. Formula \eqref{app:sud} concerns
the quadratic logarithmic scale only. If one uses the Gram
determinant $\det(A_{B_N}(U_a)^*A_{B_N}(U_a))=r_N^2$, the denominator in
\eqref{app:timeformula} becomes $2\pi^2N^2$. The limiting
determinant by itself cannot distinguish a rational sensor
from an irrational one.

\subsubsection{Testing the critical observation time}\label{app:endpt}

The limsup in Theorem~\ref{app:heattime} does not decide what
happens at equality. Even a single weakly observed mode can
prevent observation. To find the cost of recovering that mode
we must distinguish it from all the others on the available time
interval. We shall compute both effects using block Toeplitz operators.

\paragraph{The spectral model and the individual modes.}
\textbf{We now apply the Gramian of the block Toeplitz operator and the inner pairing of
\S\ref{th:in:section} to the heat signal.}
We give the reduction for any bounded sensor sequence
$\beta_n\ne0$, so that it will also apply to
\S\ref{app:inverse-field}. The point sensor has
$\beta_n=\sqrt2\sin(\pi n a)$ with $a$ irrational. Denote by
$K_\beta(T)$ the best constant in
\[
 \left(\sum_n |c_n|^2 e^{-2\lambda_nT}\right)^{1/2}
 \le K_\beta(T)\left\|\sum_n\beta_n c_n e^{-\lambda_nt}
                                      \right\|_{L^2(0,T)} .
\]
Use $+\infty$ when the inequality fails. The signal map to
$L^2(0,\infty)$ is bounded since
$\sum_n|\beta_n|^2/(2\lambda_n)<\infty$ bounds the square of
its norm. It suffices to test finitely supported $c$.

Use the half-plane normalization and unit kernels $k_n$ from
\S\ref{app:heat}. Set
\[
 B=U_1,\qquad b_n(s)=\frac{\lambda_n-s}{\lambda_n+s},\qquad
 B^{(n)}=B/b_n .
\]
The closed span of the $k_n$ is $K_B$ since a Hardy function vanishing
at every $\lambda_n$ belongs to $BH^2$ by Blaschke division.
The correspondence
$h_n(t)=\sqrt{2\lambda_n}e^{-\lambda_n t}\mapsto k_n$
identifies their closed time span isometrically with $K_B$.
Indeed, direct integration gives the same Gram matrix
$C_{nm}=2nm/(n^2+m^2)$ as in the proof of Theorem~\ref{app:heattime}.

For inner $V$ put
\[
 \mathcal G_B(V)=P_B\diagrow BV\diagrow BV^*|_{K_B}
     =I_{K_B}-P_BP_V|_{K_B}.
\]
Here $P_V$ projects onto $K_V$. The equality is
\eqref{th:in:defect}, since $M_B^*$ annihilates $K_B$.
Set $H_n=\mathcal G_B(B^{(n)})$. The decomposition
$K_B=K_{B^{(n)}}\oplus B^{(n)}K_{b_n}$ gives
\[
 H_n v=\ip{v}{v_n}v_n,\qquad v_n=B^{(n)}k_n,\qquad \|v_n\|=1.
\]
The two symbols of the block Toeplitz operator $\diagrow{B}{B^{(n)}}$ share the nonconstant
factor $B^{(n)}$, so the operator cannot be onto. Its compressed
Gramian nevertheless isolates the $n$th coefficient. Indeed,
$H_n k_j=0$ for $j\ne n$ and $H_n k_n=\ip{k_n}{v_n}v_n$.
The image is along $v_n$, which need not equal $k_n$.
To find its norm we use a different block Toeplitz operator, $\diagrow{b_n}{B^{(n)}}$.
By Propositions~\ref{th:in:pairing} and~\ref{th:in:blaschke},
with $g_n=\gamma(b_n,B^{(n)})$,
\begin{equation}\label{app:modegap}
 \tau_n^2:=\Delta(b_n,B^{(n)})^2
   =g_n^2(2-g_n^2)=|B^{(n)}(\lambda_n)|^2
   =\left(\frac{\pi n}{\sinh(\pi n)}\right)^2 .
\end{equation}
Indeed $K_{b_n}$ is one dimensional, so the determinant in
\eqref{th:in:def} is $1-\|P_{b_n}P_{B^{(n)}}\|^2$.
The product was evaluated in \eqref{app:dist}.
Reproduction gives $\ip{k_j}{v_n}=0$ for $j\ne n$ and
$|\ip{k_n}{v_n}|=\tau_n$. Also on the boundary
$v_n=B\overline{k_n}$, since $b_n\overline{k_n}=k_n$ there.
Consequently the $v_n$ have the same real Gram matrix $C$
as the $k_n$.

\paragraph{The finite observation interval.}
Use the singular inner function $E_T(s)=e^{-Ts}$ and put
\[
 D_T=\mathcal G_B(E_T),\qquad J_T=I_{K_B}-D_T .
\]
On $K_B$ the adjoint $M_{E_T}^*$ corresponds to left translation
$L_T h(t)=h(t+T)$, since each $k_n$ is an eigenvector with
eigenvalue $e^{-\lambda_nT}$. In particular $D_T=L_T^*L_T$
under the identification above, and $\ip{J_T v}{v}$ is the
squared norm of the corresponding time signal on $(0,T)$.

\begin{remark}[Compact translation and invertibility on a finite interval]\label{app:heatcompact}
For $T>0$, $D_T$ is compact and $\|D_T\|<1$. Indeed the
coefficient functionals
$\ell_n(v)=\ip{v}{v_n}/\ip{k_n}{v_n}$ have norm $1/\tau_n$.
The series
\[
 L_T v=\sum_n e^{-\lambda_nT}\ell_n(v) k_n
\]
agrees with translation on finite sums and converges in
operator norm by \eqref{app:modegap}. The time series
$\sum_n\ell_n(v)h_n(t)$ similarly converges locally uniformly
for $\re t>0$ and agrees with the time signal almost everywhere
after each positive shift. Taking countably many shifts
decreasing to zero gives a single analytic representative
on the positive axis. If $\|L_T\|=1$, compactness would
give a nonzero norm-attaining vector whose time signal vanishes
on $(0,T)$, contradicting analyticity. Thus $J_T$ is boundedly
invertible, and $0<J_{T_0}\le J_T\le I$ for $T\ge T_0>0$.
\end{remark}

\begin{remark}[An exact formula for the optimal cost]\label{app:heatoptimal}
Set
\[
 W_n(T)=\frac{\sqrt{2\lambda_n}\,e^{-\lambda_n T}}
                    {|\beta_n|\tau_n},\qquad
 S_\beta(T)=\sum_{n\ge1}W_n(T)^2 H_n .
\]
We use positive forms, with inequalities understood for all
finite partial sums and the norm equal to the supremum of
their norms, possibly infinite. We use $S_\beta(T)^{1/2}$
only once a common bound for these sums has been proved.
For a finite signal
$v=\sum_n\beta_n c_n k_n/\sqrt{2\lambda_n}$ the formula for
$H_n$ gives
$\ip{S_\beta(T)v}{v}=\sum_n |c_n|^2e^{-2\lambda_n T}$.
All finite kernel combinations occur. By continuity of each
partial sum, a bound on this dense subspace extends to $K_B$.
Conversely a common bound for the partial sums gives the
observation inequality. We have proved
\begin{equation}\label{app:rowcost}
 \begin{aligned}
 K_\beta(T)^2
 &=\inf\{L\ge0:S_\beta(T)\le L J_T\}\\
 &=\big\|J_T^{-1/2}S_\beta(T)J_T^{-1/2}\big\|.
 \end{aligned}
\end{equation}
To verify the last equality also for infinite cost, put
$B=J_T^{-1/2}$ and let $S_I$ denote a partial sum over a finite
set $I$. Substitution of $v=Bx$ gives
$S_I\le LJ_T$ if and only if $BS_IB\le L\,\mathrm{Id}$. The latter inequality
means $\|BS_IB\|\le L$, since $BS_IB$ is positive. More explicitly
the analysis map with coefficients of $Bx$ along $h_n$ weighted by $W_n(T)$, $n\in I$, where
$H_n$ projects onto the unit vector $h_n$, has squared norm
$\|BS_IB\|$. Thus the infimum of all finite simultaneous bounds is
the supremum of the norms $\|BS_IB\|$, with both sides infinite if the
bounds form the empty set.
In particular
\begin{equation}\label{app:rowcomparison}
 \sup_n W_n(T)^2\le\|S_\beta(T)\|\le K_\beta(T)^2
             \le\|J_T^{-1}\|\,\|S_\beta(T)\| .
\end{equation}
The first inequality uses the unit vector in the range of
each $H_n$. The exact cost also depends on the relative
directions of these projections and on $J_T$.
\end{remark}

\begin{remark}[Near orthogonality from the normalized Gram determinant]\label{app:heatpartition}
We need a bound uniform over arbitrary finite groups of
exceptional modes. Let $E$ be a set of indices such that
\[
 \epsilon_J=\sum_{\substack{n<m,\ n,m\in E\\ n\ge J}} C_{nm}^2
 \longrightarrow0 .
\]
For a finite subset of $E\cap[J,\infty)$ take any partition
$F\sqcup G$ and set $B_F=\prod_{n\in F}b_n$ and similarly
for $B_G$, using $1$ for an empty product.
Proposition~\ref{th:in:blaschke} gives the finite product
\[
 \Delta(B_F,B_G)^2
 =\prod_{n\in F,\,m\in G}(1-C_{nm}^2)\ge1-\epsilon_J .
\]
Indeed $1-C_{nm}^2=((\lambda_n-\lambda_m)/
(\lambda_n+\lambda_m))^2$. Each unordered pair occurs at
most once, and $\prod_i(1-t_i)\ge1-\sum_i t_i$ for
$0\le t_i\le1$. In the determinant \eqref{th:in:def},
the factor for the largest eigenvalue of
$P_{B_G}P_{B_F}|_{K_{B_G}}$ is $1-\|P_{B_F}P_{B_G}\|^2$
when both groups are nonempty. The other factors are at most
one. Thus the projection norm is at most
$d_J=\sqrt{\epsilon_J}$, also for an empty group.
For $d_J<1$ every such nontrivial block Toeplitz operator is onto with squared
gap at least $1-d_J$ by Proposition~\ref{th:in:pairing}.

Fix $J$ large enough that $d_J<1$.
For $x_F=\sum_{n\in F} a_n v_n$ and $x_G$ defined similarly,
$|\ip{x_F}{x_G}|\le d_J\|x_F\|\|x_G\|$. Indeed the corresponding
kernel sums with conjugate coefficients belong to $K_{B_F}$
and $K_{B_G}$, and boundary conjugation followed by multiplication
by $B$ preserves angles. Hence
\[
 \|x_F+x_G\|^2\le\frac{1+d_J}{1-d_J}\|x_F-x_G\|^2 .
\]
Average over all assignments of independent signs to the indices,
with $F$ carrying the plus signs. The left side is fixed,
while all mixed terms on the right average to zero.
Thus the map $(a_n)\mapsto\sum_n a_n v_n$ on each finite
subset has squared norm at most $(1+d_J)/(1-d_J)$. Applying
the adjoint bound and taking the supremum over finite subsets
gives, for $d_J<1$ and arbitrary nonnegative weights $w_n$,
\begin{equation}\label{app:cutbound}
 \left\|\sum_{\substack{n\in E\\ n\ge J}}w_n^2H_n\right\|
 \le\frac{1+d_J}{1-d_J}\sup_{\substack{n\in E\\ n\ge J}} w_n^2 .
\end{equation}
The empty sum and its corresponding supremum are taken as zero.
Theorem~\ref{th:in:ratio} identifies $\Delta(B_F,B_G)^2$
with the limit of normalized Taylor Gram determinants in
\eqref{th:in:limit}. The estimate uses only the finite product
and the projection identity. It requires neither an asymptotic
estimate for the determinants nor an index formula.

There is also a direct check of the asymptotic bound. For
each finite $I\subset E\cap[J,\infty)$ the Gram matrix
$C_I=(C_{nm})_{n,m\in I}$ of the $v_n$ satisfies
\[
 \|C_I-\mathrm{Id}\|^2
 \le \|C_I-\mathrm{Id}\|_{\mathrm{HS}}^2
 =2\sum_{\substack{n<m\\ n,m\in I}}C_{nm}^2\le2\epsilon_J .
\]
The synthesis map has squared norm $\|C_I\|$, so this proves
\eqref{app:cutbound} with $1+\sqrt{2\epsilon_J}$ in place
of $(1+d_J)/(1-d_J)$. Both factors tend to one. The partition
argument also controls the gap of every block Toeplitz operator
$\diagrow{B_F}{B_G}$ across such a partition.
\end{remark}

\paragraph{The arithmetic of a point sensor.}
Here $r_n$ is the determinant modulus in
\eqref{app:detformula}, distinct from the pairings of
partitions above. For irrational $a$ all $r_n>0$ and
$r_n/r_{n-1}=|U_a(\lambda_n)|=|\sin(\pi n a)|/\sinh(\pi n a)$.
With $\beta_n=\sqrt2\sin(\pi n a)$, this identity and
\eqref{app:modegap} give the two expressions for
$w_n=W_n(T)$ below. For rational $a$ an invisible mode
precludes observation at every time. For irrational $a$ the
next test includes the endpoint when $0<T_*(a)<\infty$.

\begin{theorem}\label{app:endpoint}
For irrational $a\in(0,1)$ and $T>0$, final-state observation
\eqref{app:obs} holds exactly when
\begin{equation}\label{app:inc}
 \sup_{n\ge1}
 \underbrace{e^{-\lambda_nT}
 \frac{\sinh(\pi n)}{\sinh(\pi n a)}
 \frac{r_{n-1}}{r_n}}_{w_n}
  =\sup_{n\ge1}\frac{e^{-\lambda_nT}\sinh(\pi n)}
                        {|\sin(\pi n a)|}<\infty .
\end{equation}
\end{theorem}
\begin{proof}
Necessity follows from \eqref{app:rowcomparison}. To prove
sufficiency we establish a slightly more general separation
estimate for use also in the cost asymptotic. For $t>0$ put
\[
 E(t)=\{n:|\sin(\pi n a)|<e^{-\lambda_n t/2}\}.
\]
Suppose $\sup_n w_n(s)<\infty$ for some $0<s<2t$.
For $n\in E(t)$ let $p_n$ be the nearest integer to $na$.
Then $|a-p_n/n|\le e^{-\lambda_n t/2}/(2n)$.
For all large such $n$, $p_n/n$ is reduced. In fact if
it reduced to denominator $q\le n/2$, then
\[
 |\sin(\pi q a)|\le(\pi/2)e^{-\lambda_n t/2},\qquad
 w_q(s)\ge(2/\pi)\sinh(\pi)e^{\lambda_n(t/2-s/4)},
\]
a contradiction. Thus for large $n<m$ in $E(t)$,
\[
 \frac1{nm}\le\left|\frac{p_n}n-\frac{p_m}m\right|
       \le\frac{e^{-\lambda_n t/2}}{n},\qquad
 m\ge e^{\lambda_n t/2}.
\]
Since $C_{nm}\le2n/m$, the sum defining $\epsilon_J$ for
$E=E(t)$ satisfies, for all sufficiently large $J$,
\[
 \epsilon_J\le 4\sum_{n\ge J}n^2
       \sum_{m\ge \exp(\lambda_n t/2)}m^{-2}
    =O\left(\sum_{n\ge J}n^2e^{-\lambda_n t/2}\right)\to0 .
\]
Off $E(t)$, for every $T\ge t$,
$w_n(T)^2\le\sinh^2(\pi n)e^{-\lambda_n t}$, a summable
majorant. Consequently the sum of the corresponding weighted
rank-one Gramians is bounded uniformly in $T\ge t$.

Now suppose $\sup_n w_n(T)<\infty$. Take $s=t=T$ above.
The tail over $E(T)$ is bounded by \eqref{app:cutbound},
and the omitted finite sum is bounded as well. This gives
$\|S_\beta(T)\|<\infty$, hence observation by
\eqref{app:rowcost}.
\end{proof}

\begin{remark}[Finite matrix check]\label{app:heatfinite}
For a finite list of modes replace $B$ by $B_N$. The same
compressed block Toeplitz operators give the vectors biorthogonal to the $k_n$ by
dividing $v_n$ by $B_N^{(n)}(\lambda_n)$, a nonzero real number
of modulus $P_{n,N}$, where $B_N^{(n)}=B_N/b_n$. Here $v_n$
is formed with $B_N$ as well. The Gram matrix of the dual basis
is $C_N^{-1}$, since its synthesis map is $(S_N^*)^{-1}$.
The boundary identity for $v_n$ therefore recovers
\begin{equation}\label{app:cauchy}
 |(C_N^{-1})_{nm}|=\frac{C_{nm}}{P_{n,N}P_{m,N}} .
\end{equation}
This shows how the individual projections from the block Toeplitz operators encode the
finite inverse even though the proof above uses the infinite
model space.
\end{remark}

Taking logarithms of $w_n$ immediately gives \eqref{app:dolecki}.
If $T$ is above the limsup then $w_n\to0$, and if it is below
then $w_n$ is unbounded on a subsequence. At equality the
following examples show why the ratios matter.

\begin{example}[Same quadratic rate after normalization, different endpoints]\label{app:endpointEx}
Fix $T_0>0$ and a real constant $c$. Construct
$a=[0;a_1,a_2,\ldots]$ so its convergent denominators satisfy
\[
 q_{k+1}\sim\exp(\pi^2T_0 q_k^2-cq_k).
\]
Use any positive initial partial quotient and successively take
$a_{k+1}$ to be the integer part of this target divided by
$q_k$, with minimum one. The recurrence
$q_{k+1}=a_{k+1}q_k+q_{k-1}$ gives the asymptotic since
$q_k\to\infty$ and the rounding error in $q_{k+1}$ is $O(q_k)$.
In particular $q_{k+1}/q_k\to\infty$.
For $q_k\le n<q_{k+1}$ comparison with the
reduced convergent $p_{k+1}/q_{k+1}$ gives
\[
 \operatorname{dist}(na,\mathbb Z)\ge
       1/q_{k+1}-1/q_{k+2}.
\]
Here we used $|a-p_j/q_j|<1/(q_jq_{j+1})$, since $a$ lies
between successive convergents whose cross determinant has
modulus one. At $n=q_k$ the corresponding upper bound is
$1/q_{k+1}$. Thus $T_*(a)=T_0$ and at $T=T_0$,
$w_{q_k}\asymp e^{(\pi-c)q_k}$. The function
$e^{-\pi^2T_0x^2+\pi x}$ eventually decreases, so the same
expression bounds $w_n$ from above up to a constant throughout
the block. Observation at $T_0$ holds precisely for $c\ge\pi$.
\end{example}

\subsubsection{The cost near a positive minimum time}

For the point sensor write $K(T)=K_\beta(T)=\sqrt{\inf C_T}$
with $C_T$ as in \eqref{app:obs}. The normalization is important.
Define $M(T)=\sup_n w_n(T)$
with $w_n(T)$ as in \eqref{app:inc}. Lissy \cite{Lissy}
gives upper bounds and examples of rapid growth.
Here we seek the leading constant for each individual
sensor with positive finite unattained minimum time.

\begin{theorem}\label{app:cost}
Suppose $0<T_0=T_*(a)<\infty$ and observation fails at $T_0$.
Then
\begin{equation}\label{app:sharpCost}
 K(T)\sim M(T)=\sup_{n\ge1}e^{-\lambda_nT}
 \frac{\sinh(\pi n)}{\sinh(\pi n a)}\frac{r_{n-1}}{r_n}
 \qquad(T\downarrow T_0).
\end{equation}
For $\beta_n=\sqrt2\sin(\pi n a)$ one also has
$\|S_\beta(T)\|^{1/2}\sim M(T)$. In particular both
equivalences have leading constant one for the normalized
Dirichlet basis and the point signal in \eqref{app:obs}.
No assertion is made at minimum time zero.
\end{theorem}
\begin{proof}
\textbf{We apply the partition bound \eqref{app:cutbound}
to the compressed Gramians of the block Toeplitz operators for the weak modes.}
The point $a$ is irrational since $T_0<\infty$.
Observation at one time implies observation at every later
time by contraction of the heat semigroup and inclusion of
the observation intervals. Hence it holds for all $T>T_0$.
Write $S_T=S_\beta(T)$. By Theorem~\ref{app:endpoint},
$M(T)$ is finite for $T>T_0$, whereas the endpoint weights
are unbounded. For any prescribed bound, one fixed mode
exceeds it at $T_0$ and hence for all $T$ sufficiently close
to $T_0$ from above. Thus $M(T)\to\infty$.

In the separation estimate of that theorem take $t=T_0$
and $s=3T_0/2$. Only the weights at $s>T_0$ need to be
bounded. We obtain one fixed set $E=E(T_0)$ with
$d_J\to0$, independent of the observation time $T>T_0$.

By \eqref{app:rowcomparison} and \eqref{app:cutbound}, for
each sufficiently large fixed $J$,
\[
 M(T)^2\le\|S_T\|\le
   \frac{1+d_J}{1-d_J}M(T)^2+O_J(1).
\]
The bounded remainder consists of the summable part off $E$
and the finite part of $E$ below $J$, each bounded already
at $T_0$. Divide by $M(T)^2$, first let $T\downarrow T_0$
and then let $J\to\infty$. This proves
$\|S_T\|/M(T)^2\to1$. In particular $S_T$ is bounded
for each $T>T_0$ and $\|S_T^{1/2}\|/M(T)\to1$.

It is important to preserve this constant on the finite
time interval. Put $R_0=J_{T_0}^{-1/2}$. Since $D_{T_0}$ is
compact of norm less than one, the convergent binomial series
gives $R_0-I$ compact. In \eqref{app:rowcost} take the
supremum of $\|S_T^{1/2}v\|^2/\ip{J_Tv}{v}$ over $v\ne0$.
Replacing $J_T$ by $I$ decreases the quotient. Replacing it
by $J_{T_0}$ increases it, and then writing $v=R_0 u$ gives
\[
 \|S_T^{1/2}\|\le K(T)\le\|S_T^{1/2}R_0\|.
\]
This comparison requires no commutation of the operators.

In fact $S_T^{1/2}/M(T)$ converges strongly to zero. On every
finite kernel combination its squared output norm is a finite
sum of bounded terms divided by $M(T)^2$, because $H_n k_j=0$
for $n\ne j$. The norm bound just proved extends convergence
to all of $K_B$ by density. A uniformly bounded family converging
strongly to zero converges uniformly on compact sets by finite
nets. Hence $\|S_T^{1/2}(R_0-I)\|=o(M(T))$, proving
\eqref{app:sharpCost}.
\end{proof}

\paragraph{Interpretation.}
Although the moment system is highly nonorthogonal, the
coordinates with the largest normalized losses become isolated
at positive critical time. Their interactions and the finite
observation interval both contribute a relative error tending
to zero. This explains why the maximum of individual normalized
losses gives the leading constant. The conclusion is specific
to the arithmetic of a point sensor. It need not follow from a
general Carleson bound on a block of modes.

\begin{corollary}[A sharp cost equivalent and two logarithmic limits]\label{app:limits}
In Example~\ref{app:endpointEx} let $c<\pi$ and $a$ be the
constructed sensor position. Write $b=\pi-c>0$. With the
normalization of Theorem~\ref{app:cost},
\begin{equation}\label{app:envelopecost}
 K(T_0+\delta)\sim\frac{1}{2\pi}
     \sup_{k\ge1}\exp\big(bq_k-\pi^2\delta q_k^2\big)
           \qquad(\delta\downarrow0).
\end{equation}
In particular,
\[
 \limsup_{\delta\downarrow0}\delta\log K(T_0+\delta)
   =\frac{(\pi-c)^2}{4\pi^2},\qquad
 \liminf_{\delta\downarrow0}\delta\log K(T_0+\delta)=0.
\]
\end{corollary}
\begin{proof}
\textbf{We apply the block Toeplitz estimate \eqref{app:sharpCost}
to the successive blocks of convergent denominators.}
Set $T=T_0+\delta$ and $E_k(\delta)=\exp(bq_k-\pi^2\delta q_k^2)$.
By Example~\ref{app:endpointEx},
\[
 \frac{1}{q_{k+1}}-\frac{1}{q_{k+2}}
 \le\operatorname{dist}(q_k a,\mathbb Z)\le\frac{1}{q_{k+1}} .
\]
Since $q_{k+1}/q_{k+2}\to0$, we have
$|\sin(\pi q_k a)|\sim\pi/q_{k+1}$. Using
$\sinh(\pi q_k)\sim e^{\pi q_k}/2$ in \eqref{app:inc} gives
\[
 w_{q_k}(T)=(1+o_k(1))\frac{E_k(\delta)}{2\pi}.
\]
The relative error is independent of $\delta$, since
$e^{-\pi^2\delta q_k^2}$ occurs on both sides.

For $q_k<n<q_{k+1}$ the same lower distance bound holds
by Example~\ref{app:endpointEx}. The inequality
$|\sin(\pi x)|\ge 2\operatorname{dist}(x,\mathbb Z)$ bounds
the ratio $|\sin(\pi q_k a)|/|\sin(\pi na)|$ uniformly for
large $k$. Consequently, with one constant $C$ and every $T\ge T_0$,
\[
 \frac{w_n(T)}{w_{q_k}(T)}
 \le C\exp\!\left((n-q_k)\big[\pi-\pi^2 T_0(n+q_k)\big]\right)
 \le C\exp\!\left(\pi-\pi^2 T_0(2q_k+1)\right)
\]
for all sufficiently large $k$. The last bound tends to zero.
Thus the first index maximizes each sufficiently late block.

For fixed $\delta>0$ the supremum of $E_k(\delta)$ is finite
since the exponent tends to $-\infty$. As $\delta\downarrow0$
this supremum tends to infinity by testing successively larger
fixed $k$ and using $b>0$. We also have $M(T)\to\infty$ by
Theorem~\ref{app:cost} and its proof. Removing a fixed initial
segment from either supremum therefore changes neither for small
enough $\delta$. Given $0<\epsilon<1$, choose the tail so that
the block maximum is at $q_k$ and the relative error there is
at most $\epsilon$. Taking suprema on that tail bounds the ratio
$2\pi M(T)/\sup_k E_k(\delta)$ between $1-\epsilon$ and
$1+\epsilon$. Now \eqref{app:sharpCost} proves
\eqref{app:envelopecost}.

Maximizing the quadratic over all real arguments gives the
upper bound on the limsup. Choosing
$\delta=b/(2\pi^2 q_k)$ attains it in the limit.
For $\delta=1/\sqrt{q_k q_{k+1}}$ the quadratic is negative
from $q_{k+1}$ onward for large $k$, and is at most $b q_k$
at earlier denominators. Since $\delta q_k\to0$, this gives
the stated liminf. The cost tends to infinity, so its
logarithm is eventually positive.
\end{proof}

\begin{remark}[Two-sided bounds for the logarithmic limits]\label{app:twosidedcost}
A two-sided comparison already suffices for those limits.
Indeed \eqref{app:rowcost} tested on $v_{q_k}$ gives
$K(T)\ge w_{q_k}(T)$ since $H_{q_k}v_{q_k}=v_{q_k}$ and
$J_T\le I$. In the proof of Theorem~\ref{app:cost} fix $J$ with
$d_J\le1/2$. By \eqref{app:cutbound}, the exceptional tail contributes
at most $3M(T)^2$ to the norm of $S_T$. The remainder is uniformly
bounded and $J_T\ge J_{T_0}$ with $J_{T_0}^{-1}$ bounded.
With $E_k(\delta)$ as in the proof of Corollary~\ref{app:limits},
the block estimates therefore give
$K(T_0+\delta)\asymp 1+\sup_k E_k(\delta)$ for small $\delta>0$,
without the compactness argument for the leading constant.
\end{remark}

\begin{example}[Two sensor positions with the same minimum time]\label{app:heatpoints}
Take $T_0=1/10$ and $a_1=2$ in the continued fraction
construction. Taking $c=0$ gives logarithmic limits $1/4$
and $0$ and failure at $T_0$. Taking $c=\pi$ instead gives
observation at $T_0$ and the same minimum time. The two
positions are specified by recurrences, without truncating
either to a rational sensor position. Every rational
truncation would make some modes invisible.
\end{example}

\paragraph{Relation to cost estimates.}
Lissy \cite{Lissy} studies the growth of the null-control
cost above a minimum time, including constructions with
prescribed rapid growth and upper bounds. The observable
here is the actual point value, with its fixed normalization.
Equation \eqref{app:sharpCost} identifies the leading cost for
each such point having an unattained positive minimum time.
The two limits demonstrate that a single exponential scale
need not describe all approaches to the threshold.

\subsection{Scattering theory}\label{app:scattering}
\running{3.5\quad Scattering theory}

In one dimension a wave incident on a potential produces a
reflected wave. The ratio of their amplitudes, reflected over
incident, is a function of the wave number $k$. We continue
this ratio from real $k$ to complex $k$ and call its poles in
$\operatorname{Im} k<0$ \emph{resonances}. A pole on the
negative imaginary axis is often called a virtual pole. We
first follow two poles through a collision, then ask whether
one can test all poles at once. For two different potentials
there is an additional question. Can distinct poles of the
two systems become arbitrarily close as $|k|\to\infty$?

We give a global test for multiple resonance poles, characterize
when two resonance sequences approach one another at infinity and
relate the small Gram eigenvalues of a finite cluster to its
normalized pole residues. The first two questions concern the
locations and multiplicities of the zeros of Jost functions.
The Gram eigenvalues also depend on the analytic denominator
and the spectral chart. The global test uses the finite certificate of
Theorem~\ref{app:finite} and the high-frequency argument in
the proof of Theorem~\ref{app:global}. For the collision
estimates we use Theorem~\ref{app:quartic} and the normalization
in the proof of Corollary~\ref{app:metricratio}.

\subsubsection{A collision of even square-well resonances}\label{app:scatter}\label{app:evenwell}

Let $-u''-v\mathbf1_{[-1,1]}u=k^2u$ on the line, $v>0$.
Restrict to the even solutions, so $u'(0)=0$. This is the
even channel of the well. Put $q^2=k^2+v$ and use the interior
solution $\cos(qx)$. Matching the logarithmic derivative to
the outgoing wave $e^{ikx}$ at $1$ yields the entire determinant
\[
 D(k,v)=q\sin q+ik\cos q .
\]
Both terms are even in $q$, so there is no square-root ambiguity.
At $x\ge1$ write the wave as $e^{-ikx}+S e^{ikx}$, with
unit incoming amplitude and outgoing amplitude $S$. Matching
value and derivative at $1$ gives
$S=-e^{-2ik}D(-k,v)/D(k,v)$ by elimination.
Thus a zero of $D$ gives a pole of that order wherever the
numerator is nonzero. We use continuation in $k$ away from
zero. This is the familiar square-well pole collision, see
\cite[Fig.~5]{Well}.

\begin{example}[A double virtual pole]\label{app:virtualwell}
Let $q_*\in(\pi/2,\pi)$ solve $q_*\tan q_*=-1$.
There is exactly one solution by the endpoint limits and
$(q\tan q)'=(q+\sin q\cos q)/\cos^2 q>0$.
Set $k_*=-i$ and $v_*=q_*^2+1$. Then $D(k_*,v_*)=0$
and $D(-k_*,v_*)=-2\cos q_*\ne0$. Differentiation gives
\[
 D_k=(k+i)(\cos q-ik\sin q/q),\qquad
 D_{kk}|_*=\cos q_*(1+q_*^{-2}),\quad D_v|_*=\cos q_*/2.
\]
Thus the pole has order exactly two. With $\delta=v-v_*$
the two local zeros satisfy
\[
 (k_+-k_-)^2=-4\delta/(1+q_*^{-2})+O(\delta^2).
\]
Indeed set $k=k_*+\sqrt\delta\,w$, divide $D$ by $\delta$
and use the simple roots of $D_v|_*+D_{kk}|_*w^2/2$.
Changing the square-root sign exchanges the branches, so the
squared difference is analytic. Symmetry under $k\mapsto-\bar k$
gives two imaginary poles for $\delta>0$ and an off-axis pair
for $\delta<0$, locally.
\end{example}

\textbf{We now apply the theory of Hardy resultants to the colliding
poles.}
Fix $r>0$ so small that the closed disk $|k-k_*|\le r$ excludes
$0$, contains no zero of $D(\cdot,v_*)$ except $k_*$ and contains
no zero of $D(-\,\cdot,v_*)$. Such a disk exists by isolation
and the numerator calculation. For nearby depths the denominator
still has exactly two zeros inside, counted with multiplicity,
and none on the circle, by Rouch\'e's theorem. The numerator
remains nonzero throughout by compactness. For
$f(z)=D(k_*+rz,v)$ the defect of $(f,f')$ therefore drops
from one to zero upon splitting, and \eqref{app:leadingvalue}
gives $\Gamma\sim16 C_*\delta^2/[r^4(1+q_*^{-2})^2]$,
where $C_*$ is the positive right side of \eqref{app:leadingvalue}.
The pole lies on the continued sheet.

\subsubsection{A global resonance test on the half-line}

Now impose a Dirichlet condition at the left endpoint. Fix
$R>0$ and consider $-u''+Vu=k^2u$ on $x>0$ with $u(0)=0$
and a real potential zero for $x>R$. Assume $V$ has integrable
weak derivatives through order $p$ on $(0,R)$, that is,
$V\in W^{p,1}(0,R)$ for an integer $p\ge2$, and
\[
 V^{(j)}(R-)=0\quad(0\le j<p-2),\qquad
 A=(-1)^{p-2}V^{(p-2)}(R-)\ne0.
\]
We use the one-dimensional representative description of this
Sobolev space. For $0\le j<p$ the representative $V_j$ is
absolutely continuous on $[0,R]$ and
$V_j(y)-V_j(x)=\int_x^y V_{j+1}(s)\,\dd s$, with $V_0=V$
almost everywhere and $V_p\in L^1(0,R)$.
Here and below $V$ denotes the continuous representative. To
justify the description, write $I=(0,R)$ and let $f,g\in L^1(I)$
satisfy $\int_I f\varphi'=-\int_I g\varphi$ for every $\varphi\in
C^\infty_c(I)$. For $G(x)=\int_0^x g$ the same identity follows by
Fubini, so $h=f-G$ has zero distributional derivative. Fix $\eta\in
C^\infty_c(I)$ with integral one. For each test $\psi$, the
primitive starting at zero of $\psi-\eta\int_I\psi$ is again a
compactly supported smooth test. Thus $\int_I(h-c)\psi=0$ with
$c=\int_I h\eta$, giving $f=c+G$ almost everywhere. This
representative is absolutely continuous since the sum of its
absolute increments over disjoint intervals is at most the integral
of $|g|$ over their union, which tends uniformly to zero with the
total length. Applying the construction to successive weak
derivatives gives the stated tower, as changes on null sets
preserve all the integrals. Conversely each primitive identity
yields the weak derivative by the same Fubini calculation. The
continuous representatives are unique on $[0,R]$ by density, so
their values at $R$ equal the essential left limits of the
corresponding weak derivatives, independently of representatives.
Only the left traces enter. A step at the cutoff is allowed
when $p=2$. Let $u(x,k)=e^{ikx}$ beyond $R$ denote the
outgoing solution, continued to $0$ without imposing the
left boundary condition. Put $z=2ik$. The \emph{Jost
function} $J(z)=u(0,k)$ vanishes exactly when the outgoing
solution satisfies the left boundary condition. For the half-line convention compare \cite[\S1, Case~2]{Kor}.
For real $k\ne0$ with $J(z)\ne0$, imposing the left Dirichlet
condition on $u(x,-k)+s(k)u(x,k)$ gives $s(k)=-J(-z)/J(z)$.
Changing the sign convention for the reflected wave reverses this sign.
The resonance half-plane is $\re z>0$. Negative real $z$
correspond to exponentially decaying outgoing waves, and
$z=0$ is called the threshold.

The test will pair $J$ with a modified derivative. At each
zero, adding a multiple of $J$ to its derivative preserves
the common zero order. We exploit this freedom to cancel
growth at high frequency. The following recursion extracts
the coefficients needed for that cancellation. Put $a_0=1$
and define
\[
 a_{j+1}'=Va_j-a_j'',\qquad a_{j+1}(R)=0
                   \quad (0\le j<p).
\]
Here primes in the recursion refer to $x$. Define the Laurent
polynomial $P$ and ordinary polynomials $Z,T$ by
\[
 P(z)=\sum_{j=0}^p a_j(0)z^{-j}-Az^{-p},\qquad
 Z(z)=(z+2)^p,\qquad T=[ZP'/P]_+ .
\]
The last operation keeps the nonnegative powers in the expansion
at infinity. From now on primes on spectral functions mean
complex derivatives. We have $\deg T\le p-2$.

\textbf{We apply a weighted Hardy discriminant to the Jost function on a
half-plane.} The adjustment $ZJ'-TJ$ preserves the common orders
with $J$. Its purpose is to keep the normalized derivative bounded
away from zero at high frequencies, so that a failure of surjectivity
detects an actual multiple pole.

\begin{theorem}[One block Toeplitz operator for the resonance divisor]\label{app:Jtest}
On $\re z>-1$ form
\begin{equation}\label{app:jpair}
 F=e^{-Rz}J,\qquad G=e^{-Rz}(ZJ'-TJ).
\end{equation}
Transport both entries to $\D$ by $z=2w/(1-w)$. They belong
to $H^\infty$ and their block Toeplitz operator has closed range of codimension
\[
 \sum_{\re z>0,\ J(z)=0}(\ord_z J-1)<\infty .
\]
In particular the block Toeplitz operator is onto exactly when every resonance
pole is simple. Proposition~\ref{app:Jbound} gives a finite
certificate of this property when it holds.
\end{theorem}

\begin{proof}
\emph{The high-frequency estimate.}
Write $m=e^{-ikx}u$, so $m''+zm'=Vm$, $m(R)=1$,
$m'(R)=0$. Thus $m=1+\mathcal V_z m$, where
\[
 \mathcal V_z h(x)=\int_x^R\frac{e^{z(t-x)}-1}{z}V(t)h(t)\dd t .
\]
At zero use the removable value. With $Q_1=\|V\|_1$ and
$\sigma=\max(0,\re z)$ the kernel before $V$ is bounded
by $R e^{\sigma(t-x)}$. Iteration on ordered simplexes gives
entireness and $|J(z)|\le e^{R\sigma+RQ_1}$.

Inductively $a_j\in W^{p+2-j,1}$ for $1\le j\le p$.
In $a_j'$ the highest derivative of $V$ is
$(-1)^{j-1}V^{(j-1)}$. Every other term contains a factor
$V^{(i)}$, $i\le j-2$, by expanding the recursion down
to $a_1'=V$. Thus $a'_j(R)=0$ for $j<p-1$
and $a'_{p-1}(R)=A$. Put $a=\sum_{j=0}^p a_j z^{-j}$,
$r=Va_p-a_p''$ and $B=|a_p'(R)|+\|r\|_1$. For $e=m-a$,
integration of $e''+ze'=Ve+z^{-p}r$ with its terminal data gives
\[
 e(x)=\frac{a'(R)}{z}(e^{z(R-x)}-1)
   +z^{-p-1}\int_x^R(e^{z(t-x)}-1)r(t)\dd t+\mathcal V_z e(x).
\]
In the norm $\sup_x e^{-\sigma(R-x)}|h(x)|$ the operator
has norm at most $2Q_1/|z|$. For $|z|\ge L_0=\max(1,4Q_1)$
the source norm is at most $2(|A|+B)|z|^{-p}$. Applying
the inverse bound two, and evaluating at zero, gives
\begin{equation}\label{app:jas}
 J(z)=P(z)+Ae^{Rz}z^{-p}+E(z),\qquad
 |E(z)|\le C e^{R\sigma}|z|^{-p-1},
\end{equation}
where $C=2B+8Q_1(|A|+B)$. On $\re z\ge-1$ and
$|z|\ge2L_0$, the unit circle Cauchy estimate gives
\[
 |e^{-Rz} E'(z)|\le 2^{p+1}e^{2R}C|z|^{-p-1}.
\]

\emph{Cancellation and the low spectrum.}
The Laurent polynomial $U=ZP'-TP$ has only negative powers.
Substitution of \eqref{app:jas} yields
\begin{equation}\label{app:Jtail}
 G=e^{-Rz}U+
 A\big[(R-p/z)Z-T\big]z^{-p}+e^{-Rz}(ZE'-TE)
       \ \longrightarrow\ RA
\end{equation}
uniformly on $\re z\ge-1$. This proves boundedness of the
two symbols. Multiplication by $Z$ compensates for the
power $z^{-p}$ in the reflected term. Subtracting $TJ$
cancels the polynomial part that multiplication would otherwise
produce at large imaginary frequencies.

The Wronskian $u(x,k)u_x(x,-k)-u_x(x,k)u(x,-k)$ equals
$-2ik$ on the free interval and hence everywhere. Thus
$J(z),J(-z)$ have no common nonzero root, and there are no
nonzero real-$k$ roots by reality. At $k=0$ a zero has
order one, since order at least two would contradict the same
Wronskian identity at $x=0$.

A finite-interval argument treats the whole region $\re z\le0$,
including the threshold. Write $u_z(x)=u(x,z/(2i))$. Suppose
$J(z)=0$ and set $I(z,w)=\int_0^R\overline{u_z}u_w\,\dd x$.
Integrating the derivative of
$\overline{u_z}u_w'-\overline{u_z'}u_w$ and using
$u_w'(R)=wu_w(R)/2$ gives
\[
 \frac{w-\bar z}{2}\overline{u_z(R)}u_w(R)
 +\overline{u_z'(0)}J(w)=\frac{w^2-\bar z^2}{4}I(z,w).
\]
At $w=z$ this forces $z=\bar z$, since
$|u_z(R)|^2-(\re z)I(z,z)>0$. Now divide by $w-z$ and let
$w\to z$. The Volterra series converges locally uniformly in
$w$, uniformly for $0\le x\le R$, so $I(z,w)\to I(z,z)$.
Consequently
\[
 2\overline{u_z'(0)}J'(z)=zI(z,z)-|u_z(R)|^2<0.
\]
Thus every such zero is simple. In the bound-state case
$k=i\kappa$, $\kappa>0$, inserting the free tail in this formula
also gives $u_x(0,k)\,\partial_k u(0,k)
=-2k\int_0^\infty u(x,k)^2\dd x$.

Since $Z$ has no zero on the closed half-plane in use, the
common order of \eqref{app:jpair} at a zero of $J$ is its order
minus one. On the boundary line all zeros of $J$ are simple.
By \eqref{app:Jtail}, $G$ is bounded away from zero at infinity
and has only finitely many closed-half-plane zeros. After
division by the common finite Blaschke factor, interpolate
the reciprocal of the first entry at all remaining zeros of
the second with the required jets, including finite boundary
points. Indeed, the entries extend across each such point,
and Hermite interpolation in $w=z/(z+2)$ gives a bounded
polynomial in the disk coordinate. If $\widetilde F,\widetilde G$
are the reduced entries and $U_1$ this polynomial, then
$(1-U_1\widetilde F)/\widetilde G$ is bounded near the
interpolation points by the jet conditions and at infinity
by the lower bound on $|G|$. Compactness bounds it elsewhere.
As in Theorem~\ref{app:global} this gives a bounded analytic
B\'ezout identity for the reduced pair, proving the closed
range and the count without continuation across $w=1$.
\end{proof}

\begin{proposition}[Computable exclusion radius]\label{app:Jbound}
Keep the constants and Laurent polynomials from the proof of
Theorem~\ref{app:Jtest}. In particular $Q_1=\|V\|_1$,
$L_0=\max(1,4Q_1)$, $C$ bounds the error in \eqref{app:jas}
and $U=ZP'-TP$. Let $|L|_1$ denote the sum of absolute
coefficients of a Laurent polynomial. Set
\begin{align*}
 C_G={}& e^R |U|_1+
 |A|\big[R(3^p-1)+p3^p+|T|_1\big]\\
 &\quad +3^p2^{p+1} e^{2R} C+|T|_1 e^R C,\\
 L={}&\max\{2L_0,2C_G/(R|A|)\},\qquad
 r_0=\sqrt{1-4/(L+2)^2},\\
 M={}& e^{R+RQ_1},\qquad
 M_G=\max\{2R|A|,\,
 M[e^R(L+2)^p+|T|_1 L^{p-2}]\}.
\end{align*}
Every repeated resonance has $|z|<L$. Simplicity of all
resonances is equivalent to the strict inequality of
Theorem~\ref{app:finite} for some $N$, with the transported
pair \eqref{app:jpair}, $r=r_0$ and $M_2=\sqrt{M^2+M_G^2}$.
\end{proposition}
\begin{proof}
For $|z|\ge2L_0$, $\re z\ge-1$, use
$|Z/z^p-1|\le(3^p-1)/|z|$,
$|U(z)|\le |U|_1/|z|$ and
$|T(z)|\le |T|_1 |z|^{p-2}$ in \eqref{app:Jtail}.
Together with \eqref{app:jas} and its derivative estimate this
gives $|G-RA|\le C_G/|z|$. In particular $G\ne0$ for
$|z|\ge L$. The inverse disk chart gives
\[
 1-|w|^2=\frac{4(1+\re z)}{|z+2|^2}\ge\frac4{(L+2)^2}
\]
at every possible common zero. Globally $|F|\le M$ by the
Volterra bound, and the same bound on unit circles gives
$|e^{-Rz}J'|\le e^R M$. Using these inside the cutoff and
the tail estimate outside proves $|G|\le M_G$.
Theorem~\ref{app:finite} now applies in both directions.
\end{proof}

The constants favor verifiability over size. With certified
input bounds one may enlarge $L,M,M_G$. A failed strict
test at a finite $N$ leaves the question open. No uniformity
as the edge coefficient $A$ tends to zero is implied.

\begin{example}[Size of a sufficient certificate]\label{app:witnesscost}
Consider $R=1$, $V=-1$ on $(0,1)$, $p=2$. All its
resonances are simple by Proposition~\ref{app:wellglobal}. We
evaluate the sufficient test with exactly the constants of
Proposition~\ref{app:Jbound}. Here
\[
 a_1=1-x,\quad a_2=(1-x)^2/2,\quad A=-1,\quad
 B=7/6,\quad C=59/3 .
\]
Indeed $r=-a_2-1$ and $a_2'(1)=0$. Consequently
\[
 P=1+z^{-1}+\tfrac32z^{-2},\qquad T=-1,\qquad
 U=-6z^{-1}-\tfrac{29}2 z^{-2}-12z^{-3}.
\]
Thus $C_G=32.5e+27+(72e^2+e)59/3$, giving
\[
 L\simeq21263.41,\qquad r_0\simeq0.99999999557735,\qquad
 M_2\simeq9.08\cdot10^9.
\]
At $z=0$, the explicit Jost function on
page~\pageref{app:wellglobal} gives
\[
 s_N\le s_1=\sqrt{\cos^2 1+(3\cos1-2\sin1)^2}<0.545 .
\]
Here the inequality uses the first coordinate in the adjoint
test. The strict certificate therefore requires
\[
 N>\frac{\log(K_N(r_0)M_2/s_1)}{-\log r_0}.
\]
For explicit bounds use $2.71828<e<2.71829$ and the
alternating Taylor estimates for sine and cosine through
orders $9$ and $10$ with their alternating error bounds. These give $21260<L<21270$,
$M_2>9\cdot10^9$ and
$-\log r_0\le 2/((L+2)^2-4)<4.43\cdot10^{-9}$.
First $K_N\ge1$ forces $N>5\cdot10^9$. This exceeds
$(1+r_0)/(1-r_0)<(L+2)^2$, so now
$K_N=(1+r_0)(L+2)/2>21260$. Reapplying the inequality gives
$N>7.5\cdot10^9$.

This lower bound concerns only the stated choice of test
and constants. It illustrates the cost of using a uniform
high-frequency estimate to reach almost the entire disk.
The explicit square-well analysis below decides this example
without a large matrix.
\end{example}

\subsubsection{Two scattering systems and a polynomial resultant at infinity}

For a single potential we adjusted the derivative so that
the block Toeplitz operator retained a lower bound far from the origin. To compare
two different potentials we instead change the spectral
coordinate. In \eqref{app:jas} the two leading terms of $J$
can balance only where $e^{R\re z}|z|^{-p}$ has order one.
Thus large zeros lie near $\re z=(p/R)\log |z|$. This suggests
bending the boundary of the half-plane to follow the same
curve.

Let $\Pi=\{w:\re w>0\}$, and for $b\ge0$, $D>0$ use
\[
 \Psi_b(w)=w+b\log(1+w)-D,\qquad
 H_b(w)=e^{-Rw}J(\Psi_b(w)).
\]
Use the principal logarithm. Transport block Toeplitz operators on $\Pi$
to the disk by a Cayley map. Derivatives below refer to $w$
before transport. Write $\beta=p/R$.

\begin{lemma}[Choice of slope]\label{app:slope}
For each given potential one can choose $D$ sufficiently
large so that the image of $\Pi$ contains all Jost zeros
simultaneously for $0\le b\le\beta$. Fix any such $b$ and $D$. The functions $H_b$
and $H_b'$ are bounded on $\Pi$. The block Toeplitz operator for $(H_b,H_b')$
has closed range of finite codimension precisely for
$b=\beta$ within this interval. For $b>\beta$, all sufficiently
large Jost zeros lie outside the chart.
\end{lemma}
\begin{proof}
We first give quantitative estimates for the chart. If
$\re u,\re v\ge0$, then
\[
 |u-v|\le|\Psi_b(u)-\Psi_b(v)|\le(1+2b)|u-v|.
\]
Indeed $G(w)=w-\log(1+w)$ is nonexpanding on this half-plane,
by integration on segments since $|G'(w)|=|w/(1+w)|\le1$.
Apply the triangle inequalities to
$\Psi_b(w)=(1+b)w-bG(w)-D$. In particular the chart is
injective, and $\re\Psi_b'(w)\ge1$ there.

Here is a sufficient condition for coverage, with an explicit
inverse construction. We claim that
\[
 \re z+D>b\log(1+|z|+b\pi)\quad\Longrightarrow\quad
 z\in\Psi_b(\Pi).
\]
Write $P_+$ for orthogonal projection onto the closed right
half-plane. The map
\[
 w\longmapsto\frac{z+D+bG(P_+w)}{1+b}
\]
is a contraction of the plane with Lipschitz constant at most
$b/(1+b)$. Let $w$ be its fixed point. If $\re w\le0$, then
$P_+w=it$, $t=\operatorname{Im}w$, and comparison of the
imaginary parts gives $|t|\le |z|+b\pi$. The real parts give
$\re z+D\le b\log|1+it|\le b\log(1+|z|+b\pi)$, a contradiction.
Hence $P_+w=w$ and $\Psi_b(w)=z$.

Equation \eqref{app:jas} excludes high zeros for $\re z\le0$
and at all remaining large zeros gives
\begin{equation}\label{app:jslope}
 \re z=\beta\log|z|-R^{-1}\log|A|+o(1).
\end{equation}
Indeed move the exponential term to one side and absorb the
error relative to it. Then $|\operatorname{Im}z|\sim |z|$.
Choose $B\ge0$ so that $R\re z\ge p\log\max(1,|z|)-B$
at every zero, using \eqref{app:jslope} and boundedness on
the remaining compact set. Since
$1+|z|+b\pi\le(2+\beta\pi)\max(1,|z|)$, taking
$D>(B+p\log(2+\beta\pi))/R$ gives simultaneous
coverage, and injectivity on the closed half-plane excludes
boundary zeros. Conversely, $|\Psi_b(w)|\le D+(1+2b)|w|$
for $\re w\ge0$, while $\re\Psi_b(w)+D\ge b\log|1+w|$.
Since $|1+w|\ge|w|$, any unbounded sequence of Jost zeros in
the image must have $b\le\beta$ by \eqref{app:jslope}.

For the rest of the proof fix $0\le b\le\beta=p/R$.
Put $z=\Psi_b(w)$. Uniformly as $|w|\to\infty$ in $\re w\ge-1/2$,
we have $z=w+O(\log|w|)$, so $P(z)=1+O(|w|^{-1})$ and
\[
  \left(\frac{1+w}{z}\right)^p
     =1+O\left(\frac{\log|w|}{|w|}\right).
\]
Since $bR\le p$, the factor $(1+w)^{bR-p}$ is bounded there.
Moreover, \eqref{app:jas} gives
\[
  |e^{-Rw}E(z)|
  \le C |z|^{-p-1}
       \max\{e^{-R\re w},e^{-RD}|1+w|^{bR}\}
  =O(|w|^{-1}).
\]
Thus, including the case $b=0$,
\begin{equation}\label{app:jsymbol}
 H_b(w)=e^{-Rw}+A e^{-RD}(1+w)^{bR-p}
          +O\left(\frac{\log|w|}{|w|}\right).
\end{equation}
Cauchy's formula on circles of radius $1/2$ gives the same
error bound for the derivative of the remainder on $\re w\ge0$.
Both leading terms and their derivatives are bounded there.
Together with analyticity on the bounded part this gives
$H_b,H_b'\in H^\infty(\Pi)$. At $b=\beta$,
$H_b+H_b'/R\to Ae^{-RD}\ne0$.
Interpolation as in Theorem~\ref{app:global} proves closed range
and the same defect as Theorem~\ref{app:Jtest}. Indeed
$\Psi_\beta$ is injective with nonzero derivative and the
exponential factor is a unit. Each Jost zero of order $m$
therefore gives one zero of $H_\beta$ of order $m$, and its
derivative has order $m-1$. There are no other common zeros.
The finite quotient is the direct sum of these jet spaces.

For $D$ large the solutions of $e^{-Rw}=-Ae^{-RD}$ lie
on a vertical line strictly in $\Pi$. Fixed small disjoint
circles centered at these solutions have a common positive
lower bound for the limiting binomial in modulus, by periodicity.
Rouch\'e's theorem and \eqref{app:jsymbol} at $b=\beta$ give
infinitely many distinct Jost zeros. For $b<\beta$, their
preimages satisfy $\re w=(\beta-b)\log|w|+O(1)\to\infty$
by \eqref{app:jslope}. At these points the derivative of any
bounded analytic function on $\Pi$ tends to zero by the
Cauchy estimate on disks of radius $\re w/2$.
Normalized kernels there tend weakly to zero, as one sees
on disk monomials after Cayley transport. Their images by
the adjoint of the block Toeplitz operator tend to zero in norm. For a closed range with
finite codimension this is impossible, since the kernels have
vanishing projections on the finite-dimensional null space
of the adjoint, which is bounded below on its complement.
\end{proof}

The obstruction for $b<\beta$ applies to every bounded analytic
normalization $U$ retaining these zeros and every bounded analytic
multiplier $V$ for which $VU'$ is also bounded. Indeed, at the
chosen zeros $w_j$, $|V(w_j)U'(w_j)|\le
2\|V\|_\infty\|U\|_\infty/\re w_j\to0$. Boundedness of $VU'$
is needed to have a bounded block Toeplitz operator.
The operator with symbol \eqref{app:jpair} lies outside that class. It uses
both an unbounded leading coefficient and a zeroth-order term.
The logarithmic slope of the resonances has classical precedents
\cite{Newton,Salamon}. The statement here concerns the slope
needed for the block Toeplitz operator of the discriminant to
have closed range \emph{of finite codimension} while the
chart still covers the high zeros. The weak convergence
argument alone leaves open closed range of infinite codimension.

We now use the same coordinate for both systems. When their
logarithmic slopes agree, the asymptotic expressions for both
functions become binomials in the same variable. Their ordinary
polynomial resultant tests whether the two expressions can
vanish together at leading order.

\textbf{We apply the Hardy-space resultant operator to two different Jost functions.}
The block Toeplitz operator measures both shared zeros and possible loss of a uniform
lower bound at infinity. At equal slopes the ordinary polynomial
resultant decides the second issue. The Hardy defect then counts
the shared zeros whenever that obstruction is absent.

\begin{theorem}[A classical resultant at infinity]\label{app:inftyres}
Take two real potentials of the preceding class, with data
$R_j,p_j,A_j,J_j$ and $\beta_j=p_j/R_j$. Use the common
chart with $b=\min_j\beta_j$ and $D$ sufficiently large. Put
$H_j=e^{-R_j w}J_j(\Psi_b(w))$. Then the block Toeplitz operator for $(H_1,H_2)$
has closed range of finite codimension if and only if either
\begin{enumerate}
\item $\beta_1\ne\beta_2$, or
\item $\beta_1=\beta_2$ and the ordinary polynomial resultant
of $X^{p_1}+A_1$ and $X^{p_2}+A_2$ is nonzero.
\end{enumerate}
When this holds its codimension is the sum of the common
orders $\min(\ord_z J_1,\ord_z J_2)$ over all shared Jost
zeros, including bound states and any shared threshold zero.
Failure occurs precisely when $\beta_1=\beta_2$ and
$(-A_1)^{p_2/d}=(-A_2)^{p_1/d}$, $d=\gcd(p_1,p_2)$.
Equivalently, failure occurs precisely when there exist
sequences of Jost zeros, possibly coincident, with
\begin{equation}\label{app:approach}
 |z_{j,n}|\to\infty,\quad J_j(z_{j,n})=0\quad(j=1,2),\qquad
 |z_{1,n}-z_{2,n}|\to0 .
\end{equation}
\end{theorem}
\begin{proof}
If, say, $\beta_1<\beta_2$, then along any escaping sequence
on which $H_2\to0$, \eqref{app:jsymbol} forces $\re w\to\infty$.
Consequently $H_1\to A_1 e^{-R_1D}\ne0$. For equal slopes,
put $X=e^{(D-w)/b}$. Then
\[
 H_j=e^{-R_jD}(X^{p_j}+A_j)+o(1).
\]
Here $|X|\le e^{D/b}$. If the binomials have no common
root, compactness gives a simultaneous lower bound at infinity.
In either case there are only finitely many common zeros.
Divide by the finite common Blaschke factor. Compactness on
the rest of the closed half-plane and the boundary exclusion
of Lemma~\ref{app:slope} give a corona bound. Apply \cite{Carleson1962}.

Conversely, for a common root $X_*$ choose $D$ so large
that $|X_*|<e^{D/b}$. Its infinitely many preimages in $\Pi$
give a weakly null kernel sequence contradicting closed range
of finite codimension as above. Finally write $p_j=d r_j$.
Necessity of the exceptional equality is immediate. If it holds
and $a r_1+c r_2=1$, the number $(-A_1)^a(-A_2)^c$ has
$r_j$th powers $-A_j$. Any $d$th root solves both binomials.

\emph{The original coordinate.}
In the exceptional case let $X_*$ be a common binomial root
and choose successive preimages $w_n$ of $X_*$ with imaginary
parts tending to infinity. They lie on an interior vertical
line. The two limiting functions
\[
 h_j(w)=e^{-R_j w}+A_j e^{-R_j D}
\]
have simple zeros at $w_n$. On sufficiently small circles
of any fixed radius about $w_n$, each $|h_j|$ has a common
positive lower bound independent of $n$ by periodicity.
Choose the circles inside $\Pi$, with no other zeros of
either $h_j$ in their closures. By \eqref{app:jsymbol} and
Rouch\'e's theorem each circle contains a unique zero
$w_{j,n}$ of $H_j$ for large $n$. Applying the argument
to arbitrarily small fixed radii shows $w_{j,n}=w_n+o(1)$.
Since $|\Psi_b'|\le 1+b$, the images $z_{j,n}$ satisfy
\eqref{app:approach} and escape.

Conversely, the preimages of any zeros in \eqref{app:approach}
lie in $\Pi$ by Lemma~\ref{app:slope} and escape by continuity on
bounded closed sets. Integration along a segment gives
\[
 \left|\Psi_b(u)-\Psi_b(v)\right|\ge |u-v|,
 \qquad u,v\in\Pi,
\]
because $\re\Psi_b'\ge1$. Thus $|w_{1,n}-w_{2,n}|\to0$.
Boundedness of $H_2'$ gives $H_2(w_{1,n})\to0$, violating
the joint lower bound at infinity proved in the
nonexceptional case.
\end{proof}

\begin{remark}[Closed range with infinite codimension]\label{app:rangefailure}
Failure means that the two conditions of closed range and
finite codimension cannot both hold. For identical potentials
at the critical slope, $|H(it)|$ has a positive infimum.
Indeed $|A|e^{-RD}<1$ for large $D$, and the boundary has
no zeros. Boundary integration shows that $M_H$ is bounded
below. Thus $(H,H)$ has closed range. Infinitely many Jost
zeros give infinite codimension. The next example gives
a different outcome. Theorem~\ref{app:closedtail} below
characterizes closed range alone throughout the exceptional case.

In the successful case full range requires absence of any
shared Jost zero. A shared threshold zero counts in this test
even when the two scattering ratios are removable there.
\end{remark}

\begin{example}[A failure caused only by infinity]\label{app:tailonly}
Fix any potential $V_1$ as in Theorem~\ref{app:Jtest}.
There is a real $C^\infty$ function $h$ supported strictly
inside $(0,R)$ and a countable set $E\subset\R$ such that
for every $\tau\in\R\setminus E$ the potential
$V_2=V_1+\tau h$ has the same edge data and the two Jost
functions have no common zero. Their block Toeplitz operator
in the common critical chart has dense, nonclosed range for
all sufficiently large $D$.
\end{example}
\begin{proof}
Write $u_z$ for the original outgoing solution at $z=2ik$.
Choose a real smooth bump $B$ supported in $(0,R)$ and positive
on a nonempty interval. For each zero $z$ of $J_1$, form
\[
 L_z(s)=\int_0^R e^{sx}B(x)u_z(x)^2\,\dd x .
\]
This entire function is nonzero as a function of $s$.
Indeed, otherwise its restriction to the imaginary axis would
give a vanishing Fourier transform of $Bu_z^2$ extended by zero.
Uniqueness would force $u_z$ to vanish on the interval, contrary
to uniqueness of the initial value problem and $u_z(R)\ne0$.
There are only countably many zeros $z$ of $J_1$, so some real
$s$ avoids all the zero sets of $L_z$. Fix $h(x)=e^{sx}B(x)$.

For $V_1+\tau h$ denote the solution by $u_{z,\tau}$ and its
value at zero by $J(z;\tau)$. Thus $J(z;0)=J_1(z)$. The Volterra series gives analytic
dependence on $\tau$ and uniform convergence on $[0,R]$
as $\tau\to0$. For $J_1(z)=0$ the mixed Wronskian gives
\[
 u_z'(0)J(z;\tau)=
 \tau\int_0^R h(x)u_z(x)u_{z,\tau}(x)\,\dd x .
\]
Indeed the derivative of $u_z u_{z,\tau}'-u_z' u_{z,\tau}$
is the integrand times $\tau$, and the terminal data agree.
At $\tau=0$ the integral is $L_z(s)\ne0$. Thus $J(z;\tau)$
does not vanish identically in $\tau$. The corresponding
first variation follows by division by $\tau$ and passage to
the limit. Compare \cite[Lemma~3.2(i), Eq.~(3.5)]{KorV}.
Take $E$ to be the union of the real zero sets of these analytic
functions of $\tau$. This set is countable. The support of $h$
preserves all edge traces.

Fix $\tau\notin E$. Let $\theta$ be a common inner divisor
of $H_1,H_2$ in the half-plane, so $H_j=\theta X_j$ with
$X_j$ bounded analytic. There are no common zeros, hence
$\theta$ is zero-free. On the high-frequency circles used
in Theorem~\ref{app:inftyres} the modulus of $H_1$ has a
uniform positive lower bound. The same holds for $|\theta|$
there, and hence inside by the maximum principle for
$1/\theta$. Outside these disks the common leading binomial
is bounded away from zero at large frequencies, by periodicity
and its nonzero limit as $\re w\to\infty$.
On the remaining compact part of the closed half-plane
$|H_1|+|H_2|$ has positive minimum by continuity and absence
of common zeros. Since
$|H_1|+|H_2|\le(\|X_1\|_\infty+\|X_2\|_\infty)|\theta|$,
we obtain a global bound for $1/\theta$.
The range-closure theorem of Section~2 therefore gives density.
The identical binomials exclude surjectivity by
Theorem~\ref{app:inftyres}, so the range cannot be closed.
\end{proof}

This example distinguishes absence of a common pole from
a positive global Gram bound. The classical resultant of the
two leading binomials tests precisely the missing condition
at infinity for this normalization.

\begin{example}[Dependence on the spectral domain]\label{app:chartdepend}
The statement \eqref{app:approach} concerns distances in the
original $z=2ik$ coordinate. The operator interpretation uses
the specified logarithmically curved domain. The following
calculation distinguishes these assertions.

Take $R_1=R_2=1$ and distinct positive constant potentials
$A_1,A_2$ on $(0,1)$, zero beyond. Both have $p_j=2$.
The binomials $X^2+A_j$ have no common root, so
Theorem~\ref{app:inftyres} gives closed range of finite
codimension in the critical chart $b=2$. Applying the circle
argument separately to the two limiting functions locates
zeros of the original Jost functions at
\[
 z_{j,n}=\Psi_2\big(D-\log A_j+i(2n+1)\pi+o(1)\big).
\]
Write $w_{j,n}=\Psi_2^{-1}(z_{j,n})$. Since $(1+w_{j,n})/n\to2\pi i$, the chart formula gives
$\re z_{j,n}-2\log n\to2\log(2\pi)-\log A_j$. The two principal logarithms differ by $o(1)$,
so $z_{1,n}-z_{2,n}\to\log(A_2/A_1)\ne0$. Thus in the straight half-plane $\re z>0$,
\[
 \left|\frac{z_{1,n}-z_{2,n}}{z_{1,n}+\bar z_{2,n}}\right|
                       \longrightarrow0 .
\]
Let $F_j$ be any bounded analytic functions on that half-plane
retaining these respective zeros, for example $e^{-z}J_j(z)$.
Schwarz--Pick, applied after scaling to the unit ball, gives
\[
 |F_2(z_{1,n})|\le\|F_2\|_\infty
 \left|\frac{z_{1,n}-z_{2,n}}{z_{1,n}+\bar z_{2,n}}\right|.
\]
Together with $F_1(z_{1,n})=0$ this again gives weakly null
normalized kernels whose images under the adjoint of the block Toeplitz operator tend
to zero. Hence the block Toeplitz operator on the straight half-plane cannot have closed
range of finite codimension.

In the critical domain the transported pseudohyperbolic distance has a positive limit.
Indeed the leading imaginary terms cancel in $w_{1,n}+\bar w_{2,n}$, giving \[
 \left|\frac{w_{1,n}-w_{2,n}}{w_{1,n}+\bar w_{2,n}}\right|\longrightarrow
 \frac{|\log(A_2/A_1)|}{2D-\log A_1-\log A_2}>0 .\]
Changing the domain therefore changes the test. A conformal reparametrization of a fixed domain preserves it. Indeed a transition map between disk coordinates and its inverse send compact subsets to compact subsets.
A positive lower bound outside a compact subdisk thus transfers to a collar in either coordinate system.
\end{example}

\subsubsection{Normalized pole residues and small Gram eigenvalues}

Section~\ref{th:poles} used contour moments to test whether a pole
is multiple. Here we ask how large individual residues become as
simple poles approach a collision. At
a simple pole $\alpha$ of $S=N/f$, the residue is the coefficient
of $(z-\alpha)^{-1}$ in the Laurent expansion,
$\Res_\alpha S=N(\alpha)/f'(\alpha)$. Thus the normalized residue
$\Res_\alpha S/N(\alpha)$ measures the reciprocal derivative.
To relate these values to small Gram eigenvalues we estimate
the inverse Gram operator. The following construction will
also be used for feedback systems in \S\ref{app:control-field}.

Write $P_-$ for the orthogonal projection onto the negative
Fourier modes $H^2_-=L^2(\T)\ominus H^2$. For a bounded
boundary function $a$ its Hankel operator is $H_a y=P_-(ay)$
on $H^2$. For a finite Blaschke product $B$ put
$K_B=H^2\ominus BH^2$ and $T_B(W)=P_{K_B}M_W|_{K_B}$, the
compression to $K_B$ of boundary multiplication by $W$.
Write $s_j$ for approximation numbers in decreasing order,
the distances to operators of rank less than $j$. For a
compact operator these are its singular values.

\begin{lemma}[A finite part of the inverse]\label{app:invlem}
Let $f=B\phi$, $\phi,1/\phi,g\in H^\infty$, and suppose
$g$ is nonzero at every zero of $B$. Let $Q$ be outer with
$Q(0)>0$, $|Q|^2=|f|^2+|g|^2$ on the circle. Take any
$W\in H^\infty$ agreeing with $Q/(g\phi)$ at every zero of
$B$ through derivatives of order one less than the zero
multiplicity. Set
\[
 h=\frac{\bar g}{\phi\bar Q},\qquad
 \mathcal L=H_{\bar B(W-h)},\qquad R_0=\diagrow fg .
\]
Then the block Toeplitz operator is onto and
\begin{equation}\label{app:invgram}
 (R_0R_0^*)^{-1}= M_{1/Q}^* M_{1/Q}+\mathcal L^*\mathcal L .
\end{equation}
For every $j\ge1$,
\begin{equation}\label{app:additive}
 \left|s_j(R_0^\dagger)-s_j(T_B(W))\right|
 \le \|1/\phi\|_\infty,
\end{equation}
where $R_0^\dagger$ is the minimum-norm right inverse.
\end{lemma}
\begin{proof}
Both $Q$ and $1/Q$ are bounded analytic by the boundary bounds
and outerness. To solve $fu+gv=y$, take $v=\phi W y/Q$.
The bounded analytic function $1-g\phi W/Q$ vanishes at each
zero of $B$ to at least its multiplicity. Finite inner division
therefore gives $(1-g\phi W/Q)/B\in H^\infty$, so
$u=(y-gv)/f\in H^2$ and the block Toeplitz operator is onto. On the boundary every solution has the
orthogonal decomposition
\[
 \binom uv=\binom{\bar f}{\bar g}\frac{y}{|Q|^2}
                   +\binom{g}{-f}\frac{w}{Q},\qquad
 w=\bar B\,(h y-Q v/\phi).
\]

Changing $v$ by $B\phi\,a/Q$ with $a\in H^2$ parametrizes
all solutions by inner division and changes $w$ by $-a$.
The least squared norm is therefore
$\|y/Q\|_2^2+\|\mathcal L y\|_2^2$. Polarization and
$R_0^\dagger=R_0^*(R_0R_0^*)^{-1}$ prove \eqref{app:invgram}.

The operator $H_{\bar B W}$ kills $BH^2$ and is multiplication
by $\bar B$ after $T_B(W)$ on $K_B$, since $\bar B K_B\subset
H^2_-$. Compare the two columns $(M_{1/Q},\mathcal L)^t$
and $(0,H_{\bar B W})^t$ by the Lipschitz property of
approximation numbers. The Gramian of the first column equals $(R_0R_0^*)^{-1}$ by \eqref{app:invgram}.
On input $y$ the squared norm of the column difference
is at most
$\int_{\T}(|1/Q|^2+|h|^2)|y|^2\dd m
=\|y/\phi\|_2^2$. To see explicitly why this proves
\eqref{app:additive} at every index, use
\[
  s_j(A)=\inf_{\operatorname{codim} E<j}\|A|_E\|
\]
over closed subspaces of the domain. Indeed, the kernel of any
rank-$<j$ approximant gives one inequality, and $A P_{E^\perp}$
gives the other. The first column thus has the same approximation
numbers as $R_0^\dagger$, by equality of the pointwise norms.
Extending the compression by zero preserves its approximation
numbers, since restricting and projecting approximants back to
$K_B$ cannot increase their error. The column bound proves the
claim, also when $j>\deg B$ and $s_j(T_B(W))=0$.
\end{proof}

The finite inverse B\'ezoutian congruence in \cite{FD,HR}
accounts for the inverse squared derivatives in the matrix
below. The issue here is the error for each divergent singular
value of the Moore--Penrose inverse of the full block Toeplitz operator and its effect on the cluster
product, including configurations with widely different gaps.

\textbf{We use the Gram operator of the Hardy discriminant to resolve
a cluster of poles.} For a fixed choice of $N_t,f_t$ and chart, divide
each residue by the numerator value at its pole. These ratios
and a boundary factor for the chosen denominator give a
finite-rank matrix whose large singular values determine
the small Gram eigenvalues individually. Multiplying both
entries of the fraction by $a\ne0$ preserves the scattering
amplitude but scales the Gram eigenvalues by $|a|^2$.

\begin{theorem}[Residue matrix and coalescing poles]\label{app:clusterlaw}
Fix a disk chart and a representation $S_t=N_t/f_t$ where $N_t,f_t$
converge uniformly on a larger closed disk of holomorphy
as $t\to0$. Assume $f_0=(z-b)^m U(z)$, $m\ge2$,
$b\in\D$, $U$ a unit on $\overline\D$, $N_0(b)\ne0$.
For all sufficiently small $t$, including $t=0$, put $g_t=f_t'$
and let $Q_t$ be the outer function specified by
\[
  Q_t(0)>0,\qquad |Q_t|^2=|f_t|^2+|g_t|^2\quad\text{on }\T .
\]
Consider parameters for which the nearby poles
$\alpha_1,\ldots,\alpha_m$ are simple. Put
$r_i=\Res_{\alpha_i} S_t$ in the chart variable and define
the rank-$m$ Hankel matrix
\begin{equation}\label{app:rhank}
 \mathcal A_{jk}=\sum_{i=1}^m
       \frac{Q_t(\alpha_i)r_i^2}{N_t(\alpha_i)^2}\,
                   \alpha_i^{j+k},\qquad j,k\ge0 .
\end{equation}
The squares here are complex squares. The rank-one summands use
the ordinary transpose. Taking absolute values before summation
would discard relative phases.
Exactly $m-1$ bottom eigenvalues $\gamma_1\le\cdots\le
\gamma_{m-1}$ of the Gramian of $\diagrow{f_t}{f_t'}$ tend
to zero. Their product satisfies
\begin{equation}\label{app:prodcluster}
 \prod_{j=1}^{m-1}\gamma_j
 \ \sim\
 \frac{(1-|b|^2)^{2(m-1)^2}}{m^2}
 \left|\frac{U(b)^2}{Q_0(b)}\right|^{2(m-1)}
 \prod_{i<j}|\alpha_i-\alpha_j|^4 .
\end{equation}
For each $1\le j<m$ and every sufficiently small parameter
giving simple poles we have
\begin{equation}\label{app:clustererror}
 \big|\gamma_j^{-1/2}-s_j(\mathcal A)\big|
   \le \frac{1}{\min_{\zeta\in\T}|f_t(\zeta)|}
   \le \frac{2}{\min_{\zeta\in\T}|f_0(\zeta)|}.
\end{equation}
The estimate also holds for every $j\ge1$ if $\gamma_j$ denotes
the lower variational level
\[
  \gamma_j=\inf_{\dim L=j}\sup_{0\ne y\in L}
   \frac{\|R_t^*y\|^2}{\|y\|^2},\qquad R_t=\diagrow{f_t}{g_t}.
\]
Beyond the discrete spectrum
these levels need not be eigenvalues. No lower bound on ratios
of mutual distances is required.
The analytic denominator and its boundary normalization
enter the coefficient. Pole positions and residues alone
do not determine it (see Remark~\ref{app:bezfinite} and the discussion that follows).
\end{theorem}

\begin{proof}
On $\T$ the minimum of $|f_0|$ is positive. Thus $|f_t|$ is
bounded below there uniformly for small $t$. Cauchy's formula
gives convergence of $g_t$ on a slightly smaller disk still
containing $\overline\D$ in its interior. Formula~\eqref{th:row:Q}
therefore defines $Q_t$ even at $t=0$. The annulus argument in
the proof of Corollary~\ref{app:metricratio} yields uniform
convergence of $Q_t,1/Q_t$ to $Q_0,1/Q_0$ on $\overline\D$.

By Rouch\'e's theorem $f_t$ has exactly $m$ zeros in $\D$
counting multiplicities, all tending to $b$. Indeed the same
count holds on any fixed sufficiently small circle about $b$
for all sufficiently small parameters. This counts zeros of
the denominator before any choice of root labels. Since $N_0(b)\ne0$,
none can cancel with $N_t$ for small $t$. Put
$R_t=\diagrow{f_t}{g_t}$. At $t=0$ its range is
$B_b^{m-1}H^2$ by Proposition~\ref{th:row:jets}. Hence zero is
an isolated eigenvalue of $R_0R_0^*$ of multiplicity $m-1$.
Norm convergence of the Gramians gives convergence of the spectral
projections for a small circle around zero, so precisely $m-1$
eigenvalues tend to zero.

Only for the split configurations do we apply Lemma~\ref{app:invlem}.
Take $B=\prod_i B_{\alpha_i}$ with the convention of
\S\ref{app:fourth}, and $\phi=f_t/B$. On $\T$ we have
$\phi(z)\to U(z)(1-\bar b z)^m$ uniformly. This limit is a unit.
Thus $\phi$ and its inverse converge uniformly on $\overline\D$
by the maximum principle. Since $g_t(\alpha_i)\ne0$ for every $i$,
the lemma gives surjectivity of $R_t$. The identity
$(R_t^\dagger)^*R_t^\dagger=(R_tR_t^*)^{-1}$
and the spectral theorem give $s_j(R_t^\dagger)=\gamma_j^{-1/2}$
for $1\le j\le m-1$.

The operator $H_{\bar B W}$ has matrix \eqref{app:rhank} in the
bases $1,z,\ldots$ and $z^{-1},z^{-2},\ldots$. Indeed the
principal parts of $W/B$ have coefficients
\[
 a_i=\frac{W(\alpha_i)}{B'(\alpha_i)}
   =\frac{Q_t(\alpha_i)}{f_t'(\alpha_i)^2}
   =\frac{Q_t(\alpha_i)r_i^2}{N_t(\alpha_i)^2}.
\]
Expanding $(z-\alpha_i)^{-1}$ on the circle proves the
assertion. The nonzero singular values of $H_{\bar B W}$
are those of $T_B(W)$ by the isometry in the proof of
Lemma~\ref{app:invlem}. Since $1/\phi$ is holomorphic past
the closed disk and $|B|=1$ on $\T$, its norm equals
$1/\min_{\T}|f_t|$ by the maximum principle. Equation
\eqref{app:additive} and uniform convergence on the circle
now give \eqref{app:clustererror}. In particular
$\gamma_j^{-1/2}\sim s_j(\mathcal A)$ for $1\le j<m$ even
when the mutual distances vanish at different rates.

\emph{Direct proof of the estimate at all variational levels.}
Fix a split configuration and suppress $t$. Write $P=\phi/Q$,
$T=g/Q$, $D=1/\phi$, and $K=\|D\|_\infty$. Substituting
$v=P\eta$ converts $fu+gv=y$ into $Bu+T\eta=Dy$.
Here $P$ is invertible, and multiplication by the column
$(P,T)^t$ is isometric. Thus every solution satisfies
\[
 \left|\|(u,v)\|-\|\eta\|\right|\le K\|y\|,
\]
by comparing $(Dy-T\eta,P\eta)$ with $(-T\eta,P\eta)$.
Inner division shows that $u$ exists precisely when
$\eta(\alpha_i)=a_iB'(\alpha_i)y(\alpha_i)$ for all $i$.
The least-norm interpolant is
\[
 k_y=\sum_i a_i y(\alpha_i)V_i,\qquad V_i(z)=B(z)/(z-\alpha_i).
\]
Indeed $V_i$ has the required diagonal value and vanishes at
the other nodes. It is orthogonal to $BH^2$, since
$\bar B V_i$ has only negative Fourier modes. All interpolants
differ by $BH^2$. Multiplying by $\bar B$ also identifies the
negative Fourier coefficients of $k_y$ with $\mathcal A y$,
so $\|k_y\|=\|\mathcal A y\|$.

For clarity, let $G=RR^*$ and $s_j=s_j(\mathcal A)$.
On a $j$-dimensional space where $\|R^*y\|\le d\|y\|$,
choose the solution with $\eta=k_y$. Cauchy--Schwarz gives
$\|y\|^2\le d\|y\|(\|\mathcal A y\|+K\|y\|)$, whence
$s_j\ge d^{-1}-K$. Conversely, on a $j$-dimensional space
where $\|\mathcal A y\|\ge s\|y\|$ with $s>K$, put $w=G^{-1}y$.
This inverse exists by surjectivity. Applying the lower estimate
to $R^*w$ gives
\[
 (s-K)\|y\|\le\|R^*w\|,\qquad
 \|R^*w\|^2\le\|w\|\|y\|.
\]
Thus $\|R^*w\|\le\|w\|/(s-K)$ on a space of dimension $j$.
Taking the variational extrema proves \eqref{app:clustererror}
at every level, with the upper estimate immediate if $s_j\le K$.

Let $E$ have columns $(1,\alpha_i,\alpha_i^2,\ldots)^t$.
Then $\mathcal A=E\diag(a_i)E^t$ with ordinary transpose.
Orthonormalizing the columns shows
\[
 \prod_{j=1}^m s_j(\mathcal A)
   =\prod_i|a_i|\,\det(E^*E),\qquad
 \det(E^*E)=\frac{\prod_{i<j}|\alpha_i-\alpha_j|^2}
 {\prod_{i,j}(1-\bar\alpha_i\alpha_j)} .
\]
The second equality is the Cauchy determinant. Put
$D_t=\prod_{i<j}|\alpha_i-\alpha_j|$ and $l=1-|b|^2$.
Writing $f_t=U_t\prod_i(z-\alpha_i)$ gives $U_t\to U$ by
division on the boundary. The last product of singular values
is therefore asymptotic to
$|Q_0(b)/U(b)^2|^m l^{-m^2}D_t^{-2}$.

It remains to remove the last singular value. The minimal
norm Lagrange vectors in $K_B$ are
\[
 L_i(z)=\frac{B(z)}{(z-\alpha_i)B'(\alpha_i)} .
\]
Indeed they interpolate the coordinate data, and multiplication
by $\bar B$ gives only negative powers. Identify vectors with
their Taylor columns, and write $L$ for their synthesis matrix.
Since $E^t L=I$ and $\ran L=\ran\bar E$, the Moore--Penrose
inverse satisfies
\[
 \mathcal A^\dagger=L\diag(a_i^{-1}) L^t
 =\sum_i\frac{\phi(\alpha_i)^2}{Q_t(\alpha_i)}
       V_i V_i^t,\qquad V_i(z)=\frac{B(z)}{z-\alpha_i}.
\]
The first formula follows by multiplication on both sides,
giving the orthogonal projections onto $\ran E$ and
$\ran\bar E$. Each $V_i$ converges in $H^2$ to
$B_b^{m-1}/(1-\bar b z)$ of squared norm $l^{-1}$.
Since $\phi(\alpha_i)\to U(b) l^m$,
\[
 s_m(\mathcal A)^{-1}=\|\mathcal A^\dagger\|
      \longrightarrow m|U(b)^2/Q_0(b)|\,l^{2m-1}.
\]
Multiplying by the preceding full product and taking the
inverse square proves \eqref{app:prodcluster}.

\emph{An inverse on the model space.}
There is also a direct way to obtain both singular-value
calculations from the interpolants above. The map $y\mapsto k_y$
vanishes on $BH^2$ and has range $K_B$. Indeed the $m$ vectors
$V_i$ are independent by evaluation, and inner division gives
codimension $m$. In their basis the restriction to $K_B$ is
diagonal with entries $a_iB'(\alpha_i)$. Thus
$\prod_{j=1}^m s_j(\mathcal A)=\prod_i|a_iB'(\alpha_i)|$.
This determinant argument requires no orthogonality of the basis.

Put $d_i=1/(a_i B'(\alpha_i)^2)=\phi(\alpha_i)^2/Q(\alpha_i)$.
Replacing $a_i$ by $d_i$ gives the inverse on $K_B$, extended
by zero on $BH^2$. Its norm therefore equals $s_m(\mathcal A)^{-1}$.
The same isometry onto negative Fourier modes identifies this
norm with that of the matrix
$(\sum_i d_i\alpha_i^{j+k})_{j,k\ge0}$. Testing it on the
Hardy kernel at $b$ and evaluating the output at $\bar b$ gives
\[
 l\left|\sum_i\frac{d_i}{(1-\bar b\alpha_i)^2}\right|
 \le s_m(\mathcal A)^{-1}
 \le\sum_i\frac{|d_i|}{1-|\alpha_i|^2}.
\]
The right inequality follows from the rank-one norms. Both
bounds tend to $m|U(b)^2/Q_0(b)|l^{2m-1}$, since
$d_i\to U(b)^2l^{2m}/Q_0(b)$ for each $i$.
\end{proof}

\begin{corollary}[Residue blow-up at a double pole]\label{app:resdouble}
For $m=2$, each residue in the chart satisfies
\[
 \Gamma(f_t,f_t')\, |r_i|^4
   \longrightarrow \frac{(1-|b|^2)^2 |N_0(b)|^4}
                         {4|Q_0(b)|^2}.
\]
\end{corollary}
\begin{proof}
Use $r_i=N_t(\alpha_i)/(U_t(\alpha_i)(\alpha_i-\alpha_j))$
for $i\ne j$ in \eqref{app:prodcluster}.
\end{proof}
For the even square well on page~\pageref{app:evenwell}, $b=0$,
$|N_0(0)|=2 e^{-2}|\cos q_*|$. In the physical variable $k$
the residue is $r$ times the chart residue. Thus the limit
for the physical residues is $4r^4 e^{-8}\cos^4(q_*)/|Q_0(0)|^2$.
The chart and normalization are part of this statement.

\topic{A compression proof of the cluster product}\label{app:otherproof}
The following second proof separates the product constant
from the individual residue asymptotics. It works directly with
the specified analytic denominator. Write
\[
 P_t=\prod_i(z-\alpha_i),\quad f_t=U_tP_t=B_t\phi_t,\quad
 \ell=1-|b|^2,\quad c=|U(b)^2/Q_0(b)|,\quad
 \Delta_t=\prod_{i<j}|\alpha_i-\alpha_j| .
\]
Here $B_t=\prod_iB_{\alpha_i}$. Invariance of $B_t H^2$
under analytic multiplication gives multiplicativity of
analytic compression. Thus, for the interpolant $W$ of
Lemma~\ref{app:invlem},
\[
 D_t=T_{B_t}(f_t'\phi_t/Q_t),\qquad T_{B_t}(W)=D_t^{-1}.
\]
Indeed the product of the symbols agrees with one at all
the nodes. The determinant of $D_t$ is the product of the
values of its symbol there. Since
$\phi_t(\alpha_i)\to U(b)\ell^m$ and
$\prod_i|P_t'(\alpha_i)|=\Delta_t^2$,
\[
                 |\det D_t|\sim(c\ell^m)^m\Delta_t^2.
\]

Extend $D_t$ by zero on $B_tH^2$. In the notation above its action is
\[
  D_t y=\sum_i d_i\, y(\alpha_i)V_i .
\]
Indeed, both sides lie in $K_{B_t}$ and agree at the simple nodes,
since $f_t'(\alpha_i)=B_t'(\alpha_i)\phi_t(\alpha_i)$.
Their difference belongs to $B_tH^2$ by inner division.
The evaluation kernels converge in norm to the kernel at $b$,
the $V_i$ converge in norm as above and the $d_i$ have the same
nonzero limit. This proves operator-norm convergence of the
extensions, including when the nodes approach at different rates.
Since $\phi_0=U(1-\bar b z)^m$, the limiting symbol
modulo $B_b^mH^\infty$ is
\[
        \frac{mU(b)^2\ell^{2m-1}}{Q_0(b)}B_b^{m-1}.
\]
In the orthonormal basis $e_bB_b^j$, $0\le j<m$, obtained
by repeated inner division, compression of $B_b^{m-1}$ maps
the first basis vector to the last and kills the others.
Thus $s_1(D_t)\to mc\ell^{2m-1}$, and the remaining $m-1$
singular values tend to zero. Equation~\eqref{app:additive}
applied to the inverse gives relative equivalence for
their reciprocals. Hence
\[
 \prod_{j=1}^{m-1}\gamma_j
 \sim\left(\frac{|\det D_t|}{mc\ell^{2m-1}}\right)^2
 \sim m^{-2}c^{2(m-1)}\ell^{2(m-1)^2}\Delta_t^4.
\]
Only the rank of the limiting compression and the exact
determinant enter this calculation.

\begin{remark}[The finite B\'ezoutian and the normalization]\label{app:bezfinite}
The leading $m$ by $m$ block of \eqref{app:rhank} is an inverse
B\'ezoutian. This relates the residue matrix to classical
polynomial elimination. Put $P=P_t$ and let $v$, of degree
below $m$, interpolate
\[
                  v(\alpha_i)=U_t(\alpha_i)^2P'(\alpha_i)/Q_t(\alpha_i).
\]
Use the coefficient matrix $\mathcal B$ in increasing powers,
defined by
\[
 \frac{P(x)v(y)-v(x)P(y)}{x-y}
     =\sum_{j,k=0}^{m-1}\mathcal B_{jk}x^j y^k .
\]
With $V_{ij}=\alpha_i^j$, $1\le i\le m$, $0\le j<m$,
evaluation off the diagonal gives zero and on the diagonal
gives $P'(\alpha_i)v(\alpha_i)$. Thus the classical congruence
\cite{FD,HR} yields
\[
 V\mathcal B V^t=\diag(P'(\alpha_i)v(\alpha_i)),\qquad
 \mathcal B^{-1}
 =V^t\diag\left(\frac{Q_t(\alpha_i)}{f_t'(\alpha_i)^2}\right)V .
\]
The right-hand side is the stated block. In particular
inverse squared derivatives already occur for $v=P'$.
The whole Hankel operator in \eqref{app:rhank} incorporates the
Hardy norms of the evaluation vectors. Truncation can
change the leading constant. For example take
$f_h=(z-b)^2-h^2$ with $|b|<1$ and complex $h\to0$, $0<|h|<1-|b|$.
Put $v_a=(1,a,a^2,\ldots)^t$. Then in operator norm
\[
 2h^2\mathcal A=\tfrac12\sum_{\pm} Q_h(b\pm h)
 v_{b\pm h}v_{b\pm h}^t\ \longrightarrow\ Q_0(b)v_bv_b^t ,
\]
by norm continuity of $v_a$ on the disk. Since
$\|v_bv_b^t\|=\|v_b\|^2=(1-|b|^2)^{-1}$, the ratio
of the leading two-by-two block norm to the full operator norm
tends to $(1+|b|^2)(1-|b|^2)=1-|b|^4$.
\end{remark}

\paragraph{What can be inferred from pole data?}
The identity $r_i^2/N_t(\alpha_i)^2=1/f_t'(\alpha_i)^2$
eliminates the numerator entirely. The square is complex
and carries phase information. The factor $Q_t$ depends on
the symbol of the block Toeplitz operator on the entire boundary. For any fixed nonzero constant
$a$, replacing $(N_t,f_t)$ by $(aN_t,af_t)$ preserves the
entire scattering amplitude and all its residues, yet
multiplies the Gramian of $(f_t,f_t')$ by $|a|^2$.
Thus Theorem~\ref{app:clusterlaw} concerns a specified analytic
normalization. A measurement of positions and residues alone
does not determine its leading constant. The following
examples fix a monic denominator.

\subsubsection{The same pole scale can give different Gram exponents}

Consider a lossless rational one-channel scattering amplitude
\[
 S(z)=\prod_{i=1}^3\frac{1-\bar\alpha_i z}{z-\alpha_i}.
\]
Assume $|\alpha_i|<1$. For each factor,
\[
 |z-\alpha|^2-|1-\bar\alpha z|^2=(1-|\alpha|^2)(|z|^2-1).
\]
This gives unit boundary modulus and contractivity outside the
disk. Since $|k+i|^2-|k-i|^2=4\operatorname{Im} k$, the map
$z=(k+i)/(k-i)$ takes the lower half-plane into the disk.
In the upper half-plane each factor extends holomorphically as
\[
 \frac{k-i-\bar\alpha(k+i)}{k+i-\alpha(k-i)}.
\]
Indeed $|k+i|>|\alpha(k-i)|$ there, and at $k=i$ its value is
$-\bar\alpha$. The extended product is therefore contractive.
Use the monic
denominator $f=\prod_i(z-\alpha_i)$. This rational model
imposes no compact-support potential realization.

\begin{example}[Two triple collisions]\label{app:triple}
For $0<t<1/2$, compare
\[
 f^{(1)}=z^3-t^3,\qquad
 f^{(2)}=z(z^2-t^2).
\]
In both cases use the lossless amplitude above with
$N_t(z)=\prod_i(1-\bar\alpha_i z)$ and $S_t=N_t/f_t$.
The $\alpha_i$ are $t$ times three distinct fixed numbers, so
$N_t\to1$ uniformly on every compact set, the separations
are of order $t$, and $|f_t'(\alpha_i)|\asymp t^2$.
Hence $|\Res_{\alpha_i} S_t|\asymp t^{-2}$. The same order
holds for $1/f_t$, or any numerator converging locally
uniformly to a unit at zero. Replacing $1/f_t$ by $t/f_t$
would change the residue orders while preserving the Gramian.
For the block Toeplitz operators for $(f_t,f_t')$ the bottom eigenvalues in increasing
order obey
\[
 \begin{array}{c|cc}
     &\gamma_1&\gamma_2\\\hline
 f^{(1)}&\tfrac9{10}t^6&\tfrac9{10}t^6\\
 f^{(2)}&\sim \tfrac{2}{45}t^8&\tfrac25 t^4
 \end{array}
\]
For the second family, the equality for $\gamma_2$ and the bound
$|\gamma_1-2t^8/45|\le t^{12}$ hold for all sufficiently small $t>0$.
\end{example}
\begin{proof}
For the first block Toeplitz operator write $S_0$ for the shift and $a=t^3$.
Direct expansion gives the Gramian
\[
 \tfrac9{10}a^2 I+
 10(S_0^3-aI/10)(S_0^3-aI/10)^*+9P_{\C z^2}.
\]
The last two terms kill $z^j/(1-az^3/10)$ for $j=0,1$.
Indeed the backward shift cubed acts on each vector by $a/10$,
and their $z^2$ coefficients vanish. Their supports are disjoint.
They thus span an eigenplane at the lower bound furnished by
the positive remainder.
For the second block Toeplitz operator, $Q_0=\sqrt{10}$. By \eqref{app:rhank},
$t^4\mathcal A$ converges in norm to a matrix with sole
nonzero entry $(1+1/4+1/4)\sqrt{10}$ at $(0,0)$,
since $f'(0)=-t^2$ and $f'(\pm t)=2t^2$. Thus
$\gamma_1\sim 2t^8/45$. Formula \eqref{app:prodcluster} gives
$\gamma_1\gamma_2\sim16t^{12}/900$, giving the leading term
of the other entry. We prove the exact equality and the error
bound in the tridiagonal calculation below.
\end{proof}
For the residue assertion, write $f_t(z)=z^{3-j}(z^j-t^j)$
with $j=3,2$, respectively. Reflection gives $N_t(z)=1-(tz)^j$.
For any simple root $\xi$ of $f_1$ and any analytic numerator $N$,
\[
 t^2\Res_{t\xi}\frac{N}{f_t}=\frac{N(t\xi)}{f_1'(\xi)}.
\]
This follows from $f_t(tz)=t^3f_1(z)$ and explains the change
of order for the numerator $t$. If $N_t\to N_0$ locally uniformly,
then $N_t(t\xi)\to N_0(0)$ by uniform convergence on a fixed closed
disk about zero and continuity of $N_0$. The scaled residue therefore
has a nonzero limit whenever $N_0(0)\ne0$.

The complex squares in \eqref{app:rhank} retain cancellations
among the normalized terms that their absolute values discard.

\topic{Independent check using the infinite Gramian}

The second example admits an independent calculation that
retains the infinite tail. Set $a=t^2$ and let $G$ denote
the Gramian of the block Toeplitz operator for $z^3-az,\,3z^2-a$. It preserves the closed spans of the even and odd monomials
separately. In increasing order within
each parity its tridiagonal blocks start as follows, with
$d=10+2a^2$,
\[
 G_{\rm even}=
 \begin{pmatrix}
 a^2&-3a&0&\cdots\\
 -3a&d-1&-4a&\cdots\\
 0&-4a&d&\ddots\\
 \vdots&\vdots&\ddots&\ddots
 \end{pmatrix},\qquad
 G_{\rm odd}=
 \begin{pmatrix}
 2a^2&-4a&0&\cdots\\
 -4a&d&-4a&\cdots\\
 0&-4a&d&\ddots\\
 \vdots&\vdots&\ddots&\ddots
 \end{pmatrix}.
\]
Indeed expansion with the shift gives a diagonal and offsets
$\pm2$ only. The offset from degree zero has no contribution
from $S_0^3 S_0^*$, which explains the first $-3a$.

In the odd block the geometric vector with ratio $2a/5$
has eigenvalue $2a^2/5$ exactly. In the even block eliminate
the constant tail starting at the third entry. Its first
diagonal resolvent entry $g$ at spectral parameter $\lambda$
satisfies $g^{-1}=d-\lambda-16a^2g$ by eliminating one
coordinate. For small $a,\lambda$ the inverse exists by the
Neumann series. Continuity at $a=0$ selects the root
\[
 g=\frac{2}{d-\lambda+\sqrt{(d-\lambda)^2-64a^2}} .
\]
For a direct verification, write $D=d-\lambda$, $B=4a$ and
denote the unilateral shift on the tail by $S$. For real $D>2B\ge0$
the displayed value of $g$ satisfies $Bg<1$ and $Dg=1+B^2g^2$.
Since $S^*S=I$, the tail operator $J=D I-B(S+S^*)$ satisfies
\[
 gJ=(I-Bg S^*)(I-Bg S).
\]
Both factors are invertible by Neumann series and $S^*e_0=0$.
Consequently $J^{-1}e_0=g(I-Bg S)^{-1}e_0$ has first coordinate
$g$. This also fixes the branch at $(a,\lambda)=(0,0)$.
The remaining Schur equation is
\[
 \lambda=a^2-\frac{9a^2}{9+2a^2-\lambda-16a^2g}.
\]
The analytic solution near zero exists by the implicit
function theorem. It is $O(a^4)$ by substitution and
$g=1/10+O(a^2)$. Substituting once more gives
$\lambda=2a^4/45+O(a^6)$. Each block has exactly one
eigenvalue near zero by the isolated simple zero at $a=0$.
This verifies the two leading constants independently of
the residue formula.

For an explicit error bound, keep $0<a=t^2<1/4$. Choose
$\rho\in[3/10,2/5]$ satisfying
\[
 (4-10\rho)(4-\rho)=4a^2\rho(1-\rho)^2 .
\]
The left side minus the right side is positive at $3/10$
and negative at $2/5$. This parameter also gives a direct analytic
construction of the Schur branch. The function
$(4-10\rho)(4-\rho)/(4\rho(1-\rho)^2)$ has a simple zero
at $2/5$. Its local inverse at $a^2$ gives $\rho=2/5+O(a^2)$.
Substitution of $\lambda=a^2(4-10\rho)/(4-\rho)$ yields
$(d-\lambda)\rho/4=1+a^2\rho^2$. Thus $g=\rho/4$ on the
chosen branch, and the Schur equation follows since its
denominator is $(4-\rho)/\rho$.

With $c=a\rho$ and
$B=3a\rho/(4-\rho)$, the even vector
$(1,B,Bc,Bc^2,\ldots)$ belongs to $\ell^2$. Its eigenvalue is
\[
 \lambda=a^2\frac{4-10\rho}{4-\rho}
        =a^4\frac{4\rho(1-\rho)^2}{(4-\rho)^2}.
\]
Indeed the first row gives $\lambda=a^2-3aB$.
The equation for $\rho$ gives
$(d-\lambda)c=4a(1+c^2)$, which is the tail recurrence.
Hence $(d-1-\lambda-4ac)B=3a$, as required by the second row.

The defining equation gives $0\le 2/5-\rho\le a^2$.
On the stated interval,
\[
 \frac{4\rho(1-\rho)^2}{(4-\rho)^2}-\frac{2}{45}
 =\frac{(\rho-2/5)(180\rho^2-290\rho+80)}{45(4-\rho)^2}.
\]
The quadratic factor has modulus at most $45(4-\rho)^2$,
so $|\lambda-2a^4/45|\le a^6$.
Also $0<\lambda<2a^2/5$. The two eigenvectors have distinct
parities and both eigenvalues tend to zero. The two-dimensional
low spectral subspace from the cluster count in
Theorem~\ref{app:clusterlaw} therefore contains exactly these
two levels for sufficiently small $t$. This proves the claimed
error bound and the exact second level.

\subsubsection{The half-line square well across all frequencies}

To link the local law to the global criterion let
$V=-v$ on $(0,R)$ with $v>0$. This Dirichlet problem
corresponds to the odd channel of a symmetric well.
Let $q^2=k^2+v$. The Jost function in \eqref{app:jpair} is
\[
 J(2ik)=e^{ikR}\big(\cos(qR)-ik\sin(qR)/q\big).
\]
Free propagation from the two outgoing terminal data gives
this formula, which extends through $q=0$.

\begin{proposition}\label{app:wellglobal}
The global block Toeplitz operator fails to be onto exactly at depths
$v_*=(1+x^2)/R^2$, where $x$ runs over the positive nonzero
solutions of $\tan x=x$. Its defect there is one. The pole
is double at $k_*=-i/R$. Locally
\[
 (k_+-k_-)^2=-4\frac{x^2}{1+x^2}(v-v_*)+O((v-v_*)^2).
\]
\end{proposition}
\begin{proof}
At a zero with $q\ne0$, $\sin(qR)\ne0$. Use the unit-equivalent
denominator $D=q\cot(qR)-ik$. At such a zero
\[
 D_k=-v(i+kR)/q^2
\]
by differentiation and $\cot(qR)=ik/q$. Hence a repeated
zero requires $k=-i/R$ and $qR\cot(qR)=1$. A nonzero
imaginary $qR=iy$ cannot occur since $y\coth y>1$.
At $q=0$ the outgoing solution is affine in $x$.
If $J(z)=0$, it must equal $x u_z(R)/R$ and $zR=2$.
The finite-interval Green identity used above applies at
any real zero. It gives
\[
 2\overline{u_z'(0)}J'(z)
 =z\int_0^R |u_z(x)|^2\,\dd x-|u_z(R)|^2
 =-\tfrac13|u_z(R)|^2\ne0 .
\]
Thus the removable wave-number singularity gives only a
simple zero.

At any listed point $D_{kk}=-v_*R/q^2\ne0$ and $D_v=-R/2$.
For the second derivative one may differentiate the displayed
formula for $D_k$ at the double zero because its error off
the zero set is an analytic multiple of $D$, by substituting
$\cot(qR)=(D+ik)/q$ before simplification.
For a direct computation let $y=qR$, $H(y)=y\cot y$ and set
\[
 v(y)=\frac{y^2+H(y)^2}{R^2},\qquad k(y)=-\frac{iH(y)}R.
\]
These functions parametrize the zeros near the collision.
At $x$, $H(x)=1$, $H'(x)=-x$ and $H''(x)=0$.
Consequently $v'(x)=0$, $v''(x)=2(1+x^2)/R^2$ and
$k'(x)=ix/R$. There is an analytic local coordinate
$s=(y-x)\sqrt{(v(y)-v_*)/(y-x)^2}$ with nonzero derivative.
Inverting, $k(y(s))-k(y(-s))$ is odd with linear coefficient
$2k'(x)/s'(x)$. Squaring and using $s^2=v-v_*$
gives the claimed coefficient and the quadratic remainder.
The same calculation with $H(y)=-y\tan y$ and $R=1$
applies to the even channel on page~\pageref{app:evenwell}.
Theorem~\ref{app:Jtest} gives the defect.
\end{proof}
Nussenzveig \cite{Nuss} studied the motion of the poles for a radial
rectangular well or barrier at zero angular momentum. For a depiction
of a collision see \cite[Fig.~5]{Well}. The global
block Toeplitz operator permits a quantitative statement about the residues.

\begin{corollary}[Global bound and physical residue]\label{app:globalres}
At any of the depths in Proposition~\ref{app:wellglobal}, put
$z_*=2/R$, $b=z_*/(z_*+2)$ and let $Q_*$ be the outer
factor for the transported symbol \eqref{app:jpair} there, with
$Q_*(0)>0$. In the physical variable $k$ use
$S(k)=J(-2ik)/J(2ik)=-s(k)$, with $s$ the earlier
Dirichlet reflection amplitude. This sign leaves the absolute
residues unchanged. For the specific pair \eqref{app:jpair},
\[
 \lim_{v\to v_*}\Gamma(F,G)\,|\Res_{k_\pm} S|^4
 =
 \frac{e^{-4R z_*}|Z(z_*)|^2(1+z_*)^2|J_*(-z_*)|^4}
      {16|Q_*(b)|^2}.
\]
In particular $\Gamma(F,G)\sim C_*|v-v_*|^2$ with
$0<C_*<\infty$.
\end{corollary}
\begin{proof}
Here $p=2$, $A=-v$, $a_1(x)=v(R-x)$ and
$a_2(x)=v^2(R-x)^2/2$. In particular
\[
 P(z)=1+\frac{vR}{z}+\frac{(vR)^2/2+v}{z^2},\qquad T=-vR .
\]
The last source is $-v^3(R-x)^2/2-v^2$. Its $L^1$ norm
and the absolute coefficient sums in Proposition~\ref{app:Jbound}
are bounded on each compact interval of positive depths.
Hence the estimates in \eqref{app:jas} and \eqref{app:Jtail}
give $F=e^{-Rz}+O(1/|z|)$ and $G=-Rv+O(1/|z|)$ uniformly
on $\re z\ge-1$ there. First choose a common large radius
to control both remainders. On the remaining compact set use
joint continuity of $J,J'$ from the Volterra series. Since the
constant $-Rv$ is continuous in $v$, the two transported
entries vary in $H^\infty$ norm.

Write $z=z(w)$ for the chart. Locally $G=\alpha F_w+\eta F$
with $\alpha=Z/z'$ nonvanishing and $\eta=RZ-T$.
Theorem~\ref{app:multi} for one zero still applies since $G_*$
vanishes simply at $b$. Its moving zero differs from the
midpoint of the two $w$-roots by $O(|w_+-w_-|^2)$.
Indeed in the factorization in Theorem~\ref{app:quartic} the
logarithmic derivative $U_t'/U_t$ is simply replaced by
$U_t'/U_t+\eta/\alpha$. At this moving zero $w_c$,
$F(w_c)/(w_+-w_-)^2\to-F_*''(b)/8$. Hence the one-zero
formula of Theorem~\ref{app:multi} gives \eqref{app:leadingvalue}.
There $F_*''=e^{-Rz_*}(z')^2 J_*''$ and
$G_*'=e^{-Rz_*}Z z' J_*''$ at $b$, with Jost derivatives in $z$.

Finally
$|\Res_{k_\pm} S|\sim|J_*(-z_*)|/(|J_*''(z_*)|\,|z_+-z_-|)$
by division at the split roots and $\dd z/\dd k=2i$.
The numerator is nonzero by the Wronskian. Substitution and
$(1-|b|^2)|z'(b)|=2(1+z_*)$ give the limit.
The gap formula in Proposition~\ref{app:wellglobal} gives the
last assertion.
\end{proof}

\subsubsection{Closed range at the exceptional slope}

The obstruction in Theorem~\ref{app:inftyres} concerns a finite
codimension as well as closed range. We now distinguish these
properties. Keep the notation of that theorem in the exceptional
case $\beta_1=\beta_2=b$ with a common binomial root. Let
\[
  h_j(w)=e^{-R_jw}+A_j e^{-R_jD},\qquad
  \mathcal Z=\{u\in\Pi:h_1(u)=h_2(u)=0\}.
\]
The two functions have common period $2\pi bi$, since $bR_j=p_j$
are positive integers. Choose $D$ sufficiently large as in
Lemma~\ref{app:slope}, also requiring $|A_j|e^{-R_jD}<1$.
Then all zeros of both $h_j$ lie on vertical lines strictly inside
$\Pi$. Their union consists of finitely many translates of
$2\pi bi\mathbb Z$. Fix $r>0$ so small that the closed disks
of radius $r$ around distinct points of this union are disjoint
and contained in $\Pi$. Write $U_u=\{w:|w-u|<r\}$.

\begin{theorem}[Exact coincidence at infinity]\label{app:closedtail}
For all $u\in\mathcal Z$ with $|\operatorname{Im}u|$ sufficiently
large, each $H_j$ has a unique simple zero $a_j(u)$ in $U_u$.
In this exceptional case the block Toeplitz operator for $(H_1,H_2)$ has closed range
if and only if $a_1(u)=a_2(u)$ for all but finitely many
of these $u$. For some $c>0$ independent of $u$ and $j$,
$|H_j(w)|\ge c|w-a_j(u)|$ on $\overline{U_u}$ for all sufficiently
high centers. For every $\varepsilon>0$, whether or not the range
is closed, the number of eigenvalues below $\varepsilon$ of the
finite Gram matrix $G_N$ of the disk pair tends to infinity as
$N\to\infty$. When the range is closed its codimension is infinite.
\end{theorem}
\begin{proof}
The zeros of $h_j$ are simple. By periodicity the minimum of
both $|h_j|$ on all the circles $\partial U_u$ for
$u\in\mathcal Z$ is positive. Equation~\eqref{app:jsymbol}
gives $H_j-h_j=o(1)$ uniformly there at infinity. Rouch\'e's
theorem gives the stated simple zeros. The same argument for
every smaller fixed radius yields $a_j(u)-u=o(1)$ as
$|\operatorname{Im}u|\to\infty$ in $\mathcal Z$. On each
boundary circle $|H_j|$ is therefore bounded below by a common
positive constant $c_0$ for large $|\operatorname{Im}u|$.
The function $(w-a_j(u))/H_j(w)$ extends holomorphically
across the unique simple zero. The maximum principle bounds
its modulus by $2r/c_0$ throughout the disk.

\textbf{We apply the Hardy range test after removing the shared
zeros.} Use Cayley transport and let $B$ be the greatest common inner
divisor of the two symbols. Write $H_j=B F_j$ with $F_j\in H^\infty$.
Multiplication by $B$ is isometric and the reduced block Toeplitz operator has dense
range by Proposition~\ref{th:row:closure}. Hence the original block Toeplitz operator
has closed range precisely when the reduced block Toeplitz operator is onto. By
Corollary~\ref{th:row:corona} this is equivalent to
\[
                    \inf_{w\in\Pi}(|F_1(w)|+|F_2(w)|)>0.
\]

If the zeros differ for infinitely many such $u$, choose a
sequence with $|\operatorname{Im}u|\to\infty$ along which they
differ. Neither zero is shared, so $F_j(a_j(u))=0$. The real
parts of the centers are bounded below by a positive constant.
Schwarz--Pick on $\Pi$ gives
\[
 |F_2(a_1(u))|\le \|F_2\|_\infty
       \frac{|a_1(u)-a_2(u)|}{|a_1(u)+\overline{a_2(u)}|}
       \longrightarrow0.
\]
This violates the lower bound.

Conversely, suppose the zeros eventually coincide. In each
sufficiently high disk in either direction the common simple
zero is removed by $B$, and neither $F_j$ has any remaining
zero in the closed disk. On its boundary
$|F_j|\ge|H_j|$ since $|B|\le1$. The preceding circle estimates
bound both moduli below there uniformly. The minimum modulus
principle gives the same bounds throughout the disks.

Outside the union of the disks about $\mathcal Z$, the sum
$|h_1|+|h_2|$ has a positive infimum on $\re w\ge0$. Indeed,
as $\re w\to\infty$ both limiting constants are nonzero, and on
a bounded real strip the assertion follows by periodicity and
compactness after deletion of the open disks. Thus
\eqref{app:jsymbol} gives a joint lower bound for $H_1,H_2$,
and hence for $F_1,F_2$, on this complement at infinity.
It remains to consider a bounded part of the closed half-plane.
Near its imaginary-axis boundary we can use $|F_j|\ge|H_j|$
again, since the original functions extend across the axis
and have no zeros there by Lemma~\ref{app:slope}. In the
remaining compact interior the reduced functions have no
common zero. This proves the lower bound. Finally, infinitely
many common zeros give arbitrarily many independent evaluation
conditions on the range, by polynomial interpolation in the
disk coordinate. Its codimension is therefore infinite.

For the assertion about $G_N$, choose $u_n\in\mathcal Z$ with
$|\operatorname{Im}u_n|\to\infty$. Both $H_j(u_n)$ tend to zero
by \eqref{app:jsymbol}, since $h_j(u_n)=0$. More generally, any
such simultaneous decay along a sequence escaping to infinity
rules out closed range of finite codimension for bounded analytic
symbols. Indeed the inverse Cayley images approach the unit circle
in modulus, and the normalized kernels there are weakly null.
Their images under the adjoint have norms
$(|H_1(u_n)|^2+|H_2(u_n)|^2)^{1/2}\to0$. As in
Lemma~\ref{app:slope}, this contradicts the lower bound on
the orthogonal complement of a finite-dimensional adjoint kernel
that closed range of finite codimension would give.
Proposition~\ref{th:sp:count} now yields $\lambda_{j,N}\to0$
for every fixed $j$. Thus for any prescribed $j$ at least $j$
eigenvalues lie below $\varepsilon$ for all sufficiently large $N$.
\end{proof}

\subsection{Inverse spectral theory}\label{app:inverse-field}
\running{3.6\quad Inverse spectral theory}

Suppose a heat sensor is available but its responses to
individual sine modes are unknown. We can measure the spectrum
of the original rod and the spectrum after a perturbation
that couples through the sensor. An invisible mode survives
unchanged. If all modes are visible, their frequency shifts
measure the strength of the coupling. For related rank-one inverse problems see \cite{DH,Wu}.
For disjoint spectra we first compute the observation cost
from the two spectra and the known coupling strength. We then
replace the perturbed spectrum by a sequence of gaps of block
Toeplitz operators, keeping the original frequencies and
strength fixed. We characterize exactly which gap sequences
arise from bounded sensor coefficients. For a point barrier
we also recover the minimum time from quotient
determinants of the two characteristic functions. The observation
inequality is \eqref{app:obs} in \S\ref{app:heat}. For general
sensor coefficients we use the cost formula \eqref{app:rowcost}
from \S\ref{app:endpt}.

\subsubsection{Recovering observation from two spectra}\label{app:inverse}

Keep the Dirichlet heat eigenvalues $\lambda_n=\pi^2n^2$ of
\S\ref{app:heat}. Use a sensor with bounded coefficients
$\beta_n\in\C$ in the orthonormal sine basis. Its signal for
initial coefficients $c_n$ is
$\sum_n\beta_n c_n e^{-\lambda_nt}$. It belongs to
$L^2(0,\infty)$ by $\sum|\beta_n|^2/\lambda_n<\infty$.
For known $\theta>0$ measure the eigenvalues $\mu_n$, listed in
nondecreasing order with multiplicities, of the form on $H^1_0(0,1)$
\[
 \sum_n\lambda_n |u_n|^2+\theta\left|\sum_n\beta_n u_n\right|^2.
\]
By Cauchy--Schwarz the sensor is bounded in the unperturbed
form norm. The new form norm is equivalent to it, so the form
is closed with compact form embedding. Point evaluation is
allowed. Write $\Delta_n=\mu_n-\lambda_n$.
With $I_j=\{n:2^j\le n<2^{j+1}\}$, $j\ge0$, we group shifts
whose indices agree to within a factor of two. Observation
means \eqref{app:obs} with the signal just defined replacing
$u(t,a)$.

\textbf{We apply the Hardy resultant to the two measured spectra.}
Keep $B,b_n,B^{(n)}$ from \S\ref{app:endpt} and put
\[
 V(s)=\prod_{k\ge1}\frac{\mu_k-s}{\mu_k+s},\qquad
 g_n=\gamma(b_n,B^{(n)}),\qquad e_n=\gamma(b_n,V).
\]
Count the $\mu_k$ in nondecreasing order with multiplicities,
including any modes invisible to the sensor. The compact form
embedding gives this enumeration. The span of the first $k$
perturbed eigenvectors contains a nonzero vector orthogonal to
the first $k-1$ unperturbed modes. Its perturbed Rayleigh quotient
is at most $\mu_k$ and, by positivity of the added term, at least
$\lambda_k$. Thus $\sum_k1/\mu_k\le\sum_k1/\lambda_k<\infty$,
so $V$ is a convergent half-plane Blaschke product. The first gap measures
the separation of $\lambda_n$ from the other original modes.
The second measures its separation from all perturbed modes. For
disjoint spectra we obtain each observation weight from these
two gaps and a normalizing factor. The spectral product gives
that factor directly. In the second calculation only the
sequence $(e_n)$ is additional data. Indeed
\eqref{app:modegap} gives $\tau_n$ from the original
frequencies, and $g_n$ follows uniquely since
$u\mapsto u\sqrt{2-u^2}$ increases strictly on $[0,1]$.
Its square is $1-(1-u^2)^2$.

\begin{theorem}\label{app:twospec}
The spectra meet precisely at the invisible modes
$\lambda_n$ with $\beta_n=0$. Any such mode prevents observation
at every time. For disjoint spectra the following assertions hold.

\emph{Two spectra.} For $T>0$, final-state observation holds exactly when
\begin{equation}\label{app:dyads}
 \sup_{j\ge0}\sum_{2^j\le n<2^{j+1}}
       \frac{e^{-2\lambda_n T}\sinh^2(\pi n)}{\Delta_n}<\infty.
\end{equation}
In this case of disjoint spectra the infimum of observation
times is $\limsup_n(-\log\Delta_n)/(2\lambda_n)$. Moreover,
for known $\theta$ the two spectra determine the optimal
cost $K_\beta(T)$ at each $T>0$ through
\eqref{app:rowcost} and \eqref{app:twogaps}.

\emph{Gaps of block Toeplitz operators.} Given the original
frequencies and $\theta$, the full exact sequence $(e_n)$
arising from a sensor in this class determines all $|\beta_n|$,
all $W_n(T)$ and hence $K_\beta(T)$, including the value
$+\infty$. The phases of the sensor coefficients are arbitrary.

\emph{One frequency.} Even with the original frequencies and
$\theta$ fixed, the pair $(g_n,e_n)$ at a single index $n$
does not in general determine $W_n(T)$.
\end{theorem}
\begin{proof}
With $l=\sum\beta_k u_k$ the eigenvalue equations are
$(\lambda_k-\mu)u_k=-\theta\bar\beta_k l$.
At $\mu=\lambda_n$, $\beta_n\ne0$ forces $l=0$ and then
$u=0$. For $\beta_n=0$ the $n$th basis vector survives and gives a
nonzero solution with identically zero signal. This assertion
does not require the surviving eigenvalue to have the same
index in the perturbed ordering.
If all coefficients are nonzero, the equation away from the
poles is
\[
 1+\theta\sum_{k\ge1}\frac{|\beta_k|^2}{\lambda_k-\mu}=0 .
\]
The corresponding sequence belongs to the form domain since
$\sum 1/\lambda_k<\infty$. The left side increases strictly
between consecutive poles from $-\infty$ to $+\infty$ and is
positive below the first. Since $l$ determines $u$, each eigenspace is one-dimensional. Thus $\lambda_n<\mu_n<\lambda_{n+1}$.

Put $w_k=\theta|\beta_k|^2$, $M=\sup_k|\beta_k|$ and
$A=\theta M^2$. We give a relative bound uniform in the size
of the individual coefficient. Write
\[
 E_n=\frac{A(1+\log n)}{\pi^2 n}.
\]
Suppose $2A\le\pi^2 n$ and $E_n<1/2$. For $0\le d\le 2A$
split the sum $S_n(d)=\sum_{k\ne n}w_k/(\lambda_k-\lambda_n-d)$
at $n$. The part below $n$ lies in $[-E_n,0]$, since
$\lambda_n-\lambda_{n-j}\ge\pi^2 n j$ for $1\le j<n$.
Above $n$ we have
$\lambda_{n+j}-\lambda_n-d\ge\pi^2j(n+j)$ for $j\ge1$.
Thus the positive part is at most
\[
 \frac{A}{\pi^2}\sum_{j\ge1}\frac{1}{j(n+j)}
 =\frac{A}{\pi^2 n}\sum_{j=1}^n\frac1j\le E_n,
\]
by partial fractions and integral comparison.
In particular $|S_n(d)|\le E_n$. The secular function at
$\lambda_n+2A$ is at least $1/2-E_n>0$. Hence
$0<\Delta_n<2A$. All these estimates hold for every truncation
retaining the $n$th pole.

\emph{The two spectral products.} We verify the normalization
needed to recover the weights. Off the original spectrum,
\begin{equation}\label{app:secularproduct}
 R(s):=1+\theta\sum_{k\ge1}\frac{|\beta_k|^2}{\lambda_k-s}
     =\prod_{k\ge1}\frac{\mu_k-s}{\lambda_k-s}.
\end{equation}
Indeed, truncate the sum after $N$. The rational function
has one zero $\mu_{k,N}$ in each of the first $N-1$ gaps
and one above $\lambda_N$, and tends to one at infinity.
This proves the finite factorization. The estimate above bounds
$\mu_{k,N}-\lambda_k$ by $2A$ for all large $k$ and $N\ge k$,
including $k=N$.
For the remaining finitely many $k$ use interlacing when $N>k$
and the finite value for $N=k$. Each fixed zero tends to
$\mu_k$ by local uniform convergence of the sums and strict
crossing. The tails of the products converge uniformly on
compact sets off the poles by comparison with $\sum 1/\lambda_k$.
This proves \eqref{app:secularproduct}.

The products give $V/B=R(s)/R(-s)$ meromorphically on the
right half-plane, where $\operatorname{Re}R(-s)\ge1$ term by term. By the one-dimensional case of
Propositions~\ref{th:in:pairing} and~\ref{th:in:blaschke},
\[
 \tau_n=g_n\sqrt{2-g_n^2}=|B^{(n)}(\lambda_n)|,\qquad
 \upsilon_n=\Delta(b_n,V)=e_n\sqrt{2-e_n^2}=|V(\lambda_n)|.
\]
Both values are positive for disjoint spectra, so both block Toeplitz operators
are onto. The residue of $R$ at $\lambda_n$ is $-w_n$, so
$V(\lambda_n)=-w_nB'(\lambda_n)/R(-\lambda_n)$.
Since $|B'(\lambda_n)|=\tau_n/(2\lambda_n)$,
taking absolute values gives
\[
 \frac{2\lambda_n\upsilon_n}{\tau_n}
     =\frac{\theta|\beta_n|^2}{R(-\lambda_n)}.
\]
Substitution into the weights of \eqref{app:rowcost} gives
\begin{equation}\label{app:twogaps}
 W_n(T)^2=\frac{\theta e^{-2\lambda_nT}}
                 {\tau_n\upsilon_n R(-\lambda_n)} .
\end{equation}
From the two spectra one evaluates $R(-\lambda_n)$ by
\eqref{app:secularproduct}. The operators $H_n,J_T$ in
\eqref{app:rowcost} use only the original frequencies and $T$.
The phases of the sensor coefficients can be absorbed into the
initial coefficients by a diagonal unitary.

\emph{The relative error in the shifts.}
Separating the $n$th factor gives
\[
 \frac{\upsilon_n}{\tau_n}
 =\frac{\Delta_n}{2\lambda_n+\Delta_n}
   \prod_{k\ne n}
    \frac{1+\Delta_k/(\lambda_k-\lambda_n)}
         {1+\Delta_k/(\lambda_k+\lambda_n)}
  =\frac{\Delta_n}{2\lambda_n}\bigl(1+O((\log n)/n)\bigr).
\]
The factors are positive by interlacing. For a quantitative proof of the last equality,
$2(k^2+n^2)\ge(k+n-1)(k+n)$ gives the telescoping bound
\[
 0\le R(-\lambda_n)-1\le\frac{2A}{\pi^2}
 \sum_{k\ge1}\frac{1}{(k+n-1)(k+n)}=\frac{2A}{\pi^2n}.
\]
Under the two cutoff inequalities above, the secular equation gives
$w_n/\Delta_n=1+S_n(\Delta_n)$ with $|S_n(\Delta_n)|\le E_n$. Hence
\[
 \left|\frac{2\lambda_n\upsilon_n}{\tau_n\Delta_n}-1\right|
 =\left|\frac{1+S_n(\Delta_n)}{R(-\lambda_n)}-1\right|\le E_n+\frac{2A}{\pi^2n},
 \qquad \left|\frac{\Delta_n}{w_n}-1\right|\le\frac{E_n}{1-E_n}\le 2E_n .
\]
In particular, even for arbitrarily small shifts,
\begin{equation}\label{app:shift}
 \Delta_n=\theta|\beta_n|^2(1+O_{\theta,M}((\log n)/n)).
\end{equation}
By \eqref{app:modegap} and the definition in Remark~\ref{app:heatoptimal}, the ratio of $W_n(T)^2$ to
$2\theta e^{-2\lambda_nT}\sinh^2(\pi n)/\Delta_n$ is exactly $\Delta_n/w_n$, so it tends to one uniformly in $T>0$.

\emph{The block test.} By \eqref{app:rowcomparison}, for each
$T>0$ we need exactly boundedness of the positive sums
$\sum W_n(T)^2 H_n$. For a finite set the sum is $XX^*$,
where the columns of $X$ are $W_n v_n$. Hence its norm equals
the norm of $X^*X=(W_n C_{nm}W_m)$ on that set. On $I_j$
all $C_{nm}\ge4/5$. Put $H=\sup_j\sum_{n\in I_j}W_n^2$.
Testing on $(W_n)_{n\in I_j}$ gives a Rayleigh quotient at
least $(4/5)\sum_{n\in I_j} W_n^2$, hence a lower bound
$4H/5$ for the supremum of the finite norms.
Conversely $C_{nm}\le4\cdot2^{-|j-k|}$ on $I_j\times I_k$.
Cauchy--Schwarz bounds the block norm by $4H\,2^{-|j-k|}$.
For finite $H$, summing the geometric kernel on block norms
gives the upper bound $12H$ since $\sum_{l\in\mathbb Z}2^{-|l|}=3$.
The weight equivalent above now gives \eqref{app:dyads}.
For $T$ strictly above
the stated limsup the summands decay at least like
$e^{-c n^2}$ for some $c>0$. Below it individual terms are
unbounded on a subsequence. This proves the time formula.
At a positive finite threshold the block condition itself
decides observation.

\emph{Recovery from the full gap sequence.}
Suppose now that only $(\lambda_n)$, $\theta$ and $(e_n)$
are supplied, with the data known to arise from a sensor with
bounded coefficients and disjoint spectra. Use \eqref{app:modegap}
for $\tau_n$ and set $\upsilon_n=e_n\sqrt{2-e_n^2}$.
Define the numbers $a_m$ and the matrix $A$ by
\[
 a_m=\frac{2\lambda_m\upsilon_m}{\tau_m},\qquad
 (Ax)_n=\sum_{m\ge1}\frac{a_m x_m}{\lambda_m+\lambda_n}.
\]
We claim that the missing factors $z_n=R(-\lambda_n)$ satisfy
\begin{equation}\label{app:recoverz}
 z=\sum_{j=0}^{\infty} A^j\mathbf 1\quad\text{in }\ell^\infty,
 \qquad |\beta_n|^2=\frac{a_n z_n}{\theta},
\end{equation}
where $\mathbf 1$ denotes the constant sequence of ones.

Indeed, for the sensor producing the data, the residue identity
gives $a_m z_m=\theta|\beta_m|^2$. The sum defining $R$ gives
\[
 1\le z_n\le C:=1+\theta M^2\sum_{m\ge1}\lambda_m^{-1}<\infty,
 \qquad z=\mathbf 1+Az .
\]
Thus $0<a_m\le\theta M^2$, so $A$ is a bounded positive
operator on $\ell^\infty$. In the equivalent norm
$\|x\|_z=\sup_n |x_n|/z_n$ we have
\[
 |(Ax)_n|\le \|x\|_z(Az)_n=\|x\|_z(z_n-1),\qquad
 \|A\|_z\le 1-1/C<1 .
\]
The Neumann series gives the unique bounded solution of
$(I-A)z=\mathbf 1$, proving \eqref{app:recoverz}. The actual
sensor supplies the bound proving convergence. Computing the
series uses only $(e_n)$ and the original frequencies.
Substitution in \eqref{app:twogaps} and \eqref{app:rowcost}
now gives the cost. This is an exact reconstruction for data
in the stated class.

\emph{Why one pair of gap values is insufficient.}
Fix $n$. In the equation for $z_n$ the term with $m=n$ is
$a_nz_n/(2\lambda_n)$, so $0<a_n<2\lambda_n$. Isolating
that term gives
\[
 |\beta_n|^2=
 \frac{a_n}{\theta(1-a_n/(2\lambda_n))}
 \left(1+\theta\sum_{m\ne n}
        \frac{|\beta_m|^2}{\lambda_m+\lambda_n}\right).
\]
Starting with any bounded sensor with no zero coefficient,
change one modulus $|\beta_m|$, $m\ne n$, to a different
positive value. Keep $a_n$ fixed and choose the new modulus
at $n$ by this formula. All other coefficients stay fixed.
The new sensor is bounded and still has no invisible mode.
The displayed identity ensures that the new ratio
$\theta|\beta_n|^2/R(-\lambda_n)$ equals the original $a_n$.
Thus $\upsilon_n$ is unchanged, as is $e_n$ because
$u\mapsto u\sqrt{2-u^2}$ is strictly increasing on $[0,1]$.
The original spectrum fixes $g_n$. Yet $|\beta_n|$ and
therefore $W_n(T)$ have changed.
\end{proof}

\paragraph{Which gap sequences arise?}
The previous reconstruction used an existing sensor to prove
convergence. The following criterion also covers proposed
data for which no sensor is initially given. We take
the spectral radius $r(A)$ on the complex Banach space
$\ell^\infty$, that is, the supremum of $|\lambda|$ over
$\lambda$ in the spectrum of $A$.

\begin{corollary}[Range of the gap data]\label{app:gaprange}
Fix $\lambda_n=\pi^2n^2$ and $\theta>0$. Given a sequence
$0<e_n\le1$, put
\[
 \tau_n=\frac{\pi n}{\sinh(\pi n)},\qquad
 \upsilon_n=e_n\sqrt{2-e_n^2}.
\]
Define the coefficients and matrix by
\begin{equation}\label{app:gapmatrix}
 a_m=\frac{2\lambda_m\upsilon_m}{\tau_m},\qquad
 (Ax)_n=\sum_{m\ge1}\frac{a_m x_m}{\lambda_m+\lambda_n}.
\end{equation}
There exists a
sensor with bounded coefficients $\beta_n\ne0$ whose perturbed
spectrum gives exactly the gaps $e_n=\gamma(b_n,V)$ if and
only if
\begin{equation}\label{app:gapconditions}
                 \sup_n a_n<\infty,\qquad r(A)<1.
\end{equation}
The first condition makes $A$ a bounded operator on
$\ell^\infty$. For such data satisfying both conditions,
\eqref{app:recoverz} gives the unique coefficient moduli.
Every choice of phases realizes the same data and cost.
\end{corollary}
\begin{proof}
If $a_*=\sup_n a_n<\infty$, then
$\|A\|\le a_*\sum_m\lambda_m^{-1}$ and $A$ preserves
nonnegative sequences. For data from a sensor,
Theorem~\ref{app:twospec} and its proof give
$a_*\le\theta M^2$ and $\|A\|_z\le1-1/C<1$ in a norm
equivalent to the supremum norm. Invertibility with bounded
inverse is unchanged by equivalent norms. Thus
$r(A)\le\|A\|_z<1$.

Conversely, assume \eqref{app:gapconditions}. The series
$\sum_{j\ge0} A^j$ converges in operator norm. Indeed,
choose $\rho>1$ with $\rho r(A)<1$. The inverse
$(I-\zeta A)^{-1}$ exists on $|\zeta|\le\rho$ and is
holomorphic in a neighborhood by local Neumann expansion.
Its Taylor coefficients at zero are $A^j$, so Cauchy's
estimate bounds their norms by
$\rho^{-j}\max_{|\zeta|=\rho}\|(I-\zeta A)^{-1}\|$.
Consequently $z=\sum_{j\ge0}A^j\mathbf 1$ is bounded,
$z\ge\mathbf 1$ and $z=\mathbf 1+Az$. Choose coefficients
of arbitrary phases with $|\beta_n|^2=a_nz_n/\theta$.
They are all nonzero and bounded. The form constructed above
therefore gives a disjoint perturbed spectrum.

Let $\widehat R,\widehat V,\widehat e_n$ be the secular
function, Blaschke product and gaps of this sensor. Then
\[
 \widehat R(-\lambda_n)=
 1+\sum_{m\ge1}\frac{a_mz_m}{\lambda_m+\lambda_n}
 =z_n.
\]
The residue identity in the proof of Theorem~\ref{app:twospec}
now gives
\[
 \frac{2\lambda_n}{\tau_n}\widehat e_n\sqrt{2-\widehat e_n^2}
 =\frac{\theta|\beta_n|^2}{\widehat R(-\lambda_n)}
 =a_n=\frac{2\lambda_n}{\tau_n}e_n\sqrt{2-e_n^2}.
\]
Strict monotonicity on $[0,1]$ proves $\widehat e_n=e_n$.
Every realization must solve the same invertible linear
system for $z$, proving uniqueness of the moduli. The
secular equation depends only on these moduli, and the
diagonal unitary in the proof of Theorem~\ref{app:twospec}
preserves the cost.
\end{proof}

This is an exact range criterion for an infinite sequence.
It gives no uniform stability estimate as $r(A)$ approaches
one or the separations $\tau_n$ become small.

\begin{remark}[Recovering observation data from determinant limits]\label{app:obslimits}
Assume again that the two spectra are disjoint.
With both spectra in hand, taking the residue directly in
\eqref{app:secularproduct} also gives
\[
 \theta|\beta_n|^2=\Delta_n\prod_{k\ne n}
          \left(1+\frac{\Delta_k}{\lambda_k-\lambda_n}\right).
\]
The product converges by boundedness of the shifts.
This residue calculation uses only rank-one perturbation theory.
The block Toeplitz operators give a different set of data.
With the original spectrum fixed, \eqref{app:recoverz}
recovers the normalizing factors from $(e_n)$ without first
reconstructing the perturbed eigenvalues. By
Theorem~\ref{th:in:ratio}, the normalized Gram determinant
limits \eqref{th:in:limit} for the disk transforms of
$(b_n,B^{(n)})$ and $(b_n,V)$ give $\tau_n^2$ and $\upsilon_n^2$,
respectively. With the original spectrum fixed one can thus
use the latter limits alone. For proposed values $0<L_n\le1$,
put $\upsilon_n=\sqrt{L_n}$ in \eqref{app:gapmatrix}.
Corollary~\ref{app:gaprange} applies since
$e_n=\sqrt{1-\sqrt{1-L_n}}$ inverts the gap formula.
Each determinant limit is taken at fixed $n$.

The known strength sets the scale. Even without disjointness,
for $c>0$ the replacements
$\beta\mapsto c\beta$ and $\theta\mapsto\theta/c^2$
preserve both spectra and all the gaps while dividing any
finite observation cost by $c$.
\end{remark}

\begin{example}[A point barrier as the second experiment]\label{app:pointbarrier}
Take $\beta_n=\sqrt2\sin(\pi n a)$ for an interior point $a$.
The new form adds $\theta|u(a)|^2$. Its eigenfunctions are
continuous with derivative jump
$u'(a+)-u'(a-)=\theta u(a)$ by integration by parts.
For complex spectral variable $s$ the endpoint values of the
solutions with initial data $(0,1)$ are
\[
 D_0(s)=\frac{\sin\sqrt{s}}{\sqrt{s}},\qquad
 D_\theta(s)=D_0(s)+
  \theta\frac{\sin(a\sqrt{s})\sin((1-a)\sqrt{s})}{s}.
\]
Both are entire by their series. Indeed propagate the solution
with initial derivative one and zero value to $a$ and add
$\theta u(a)\sin((x-a)\sqrt{s})/\sqrt{s}$ to the free solution
on the remaining interval. This gives $D_\theta$ at $1$.
For real $s$, its vanishing is equivalent to the existence of a
nonzero eigenfunction, by uniqueness for the two initial value
problems and the jump condition.

In fact all zeros of $D_\theta$ are positive and simple.
For a zero $s$ let $u$ be the solution just constructed.
Given $q\in\C$ with $\re q\ge0$ and $\re(qs)<0$, put
$F=\re(q\overline u u')$. On either interval,
\[
 F'=(\re q)|u'|^2-\re(qs)|u|^2\ge0,\qquad
 F(a+)-F(a-)=\theta(\re q)|u(a)|^2\ge0 .
\]
Since $F(0)=F(1)=0$, this forces $u=0$ on $(0,a)$, contrary
to $u'(0)=1$. Taking $q=i\operatorname{Im}s$ excludes nonreal
zeros, and $q=1$ excludes negative ones. Also
$D_\theta(0)=1+\theta a(1-a)>0$.

Write $s=x^2$ with $x>0$, $P=\sin(ax)$ and $Q=\sin((1-a)x)$.
A multiple zero would give $E(x)=E'(x)=0$ for
$E(x)=x^2D_\theta(x^2)=x\sin x+\theta PQ$.
By the addition formulas,
\[
  (PQ+x(PQ)')E-xPQ E'
    =\theta P^2Q^2+x^2\bigl(aQ^2+(1-a)P^2\bigr).
\]
Thus $P=Q=0$, so $\sin x=0$ and $E'(x)=x\cos x\ne0$.
This also gives the correct multiplicities for the self-adjoint
problem, since the initial slope determines the eigenfunction.

The determinant below needs the zeros of $D_0$ and the values
of $D_\theta$ there. Every common complex zero is a simple zero
$\lambda_n=(\pi n)^2$ of $D_0$, with $n\ge1$.
At such a point $\sin(\pi n a)=0$ by the explicit formula,
so $\sin(\pi n(1-a))=0$ as well. Both factors in the correction
vanish, hence $D_\theta'(\lambda_n)=D_0'(\lambda_n)\ne0$.

\textbf{We now apply the theory of Hardy resultants to the two
spectra.} Lemma~\ref{th:div:norm} turns the product of the perturbed
endpoint values at the original eigenvalues into a single
determinant. This is the step specific to the point barrier.
On a disk $|s|<R$ with $\lambda_N<R<\lambda_{N+1}$, the
determinant of multiplication by $D_\theta$ modulo $D_0$
is the product of its evaluations, by interpolation at the
simple zeros. In the notation of Definition~\ref{ap:th:frac:disk}
its absolute value is
\[
 \begin{aligned}
 P_N^{\rm obs}
   &=\big|\Nm_1(D_0(R\,\cdot)\,;\,D_\theta(R\,\cdot))\big|\\
   &=\prod_{n=1}^N |D_\theta(\lambda_n)|
     =\prod_{n=1}^N\frac{\theta\sin^2(\pi n a)}{\lambda_n}.
 \end{aligned}
\]
The right side is independent of the choice of $R$ in this interval.
By Proposition~\ref{th:row:jets}, $P_N^{\rm obs}>0$ precisely when the
block Toeplitz operator for $(D_0(R\,\cdot),D_\theta(R\,\cdot))$ is onto.
To obtain the time one needs the size of the product. For an
irrational point,
\[
 -\log P_N^{\rm obs}=
  2\sum_{n=1}^N -\log|\sin(\pi n a)|+O(N\log N)
\]
since $\sum_{n\le N}\log(\lambda_n/\theta)=O(N\log N)$.
The sine-product estimate \eqref{app:sud} therefore gives
$T_*(a)=\limsup_N(-\log P_N^{\rm obs})/(2\lambda_N)$.
The positivity test alone gives no such quantitative information.
For a rational point the product eventually vanishes, giving
infinite time with the extended logarithm convention.

For disjoint spectra, \eqref{app:shift} and Theorem~\ref{app:endpoint}
reduce \eqref{app:dyads} to the single supremum condition
\[
 J(T)=\sup_n e^{-\lambda_nT}\sinh(\pi n)/\sqrt{\Delta_n}<\infty .
\]
If $0<T_*(a)<\infty$ and the endpoint fails, then
\[
 K(T)\sim\sqrt{2\theta}\,J(T)\qquad(T\downarrow T_*(a)).
\]
Indeed the two sequences inside $M(T)$ and
$\sqrt{2\theta}\,J(T)$ have ratio tending to one uniformly in
$T$ as $n\to\infty$. Each fixed prefix stays bounded while
the supremum diverges. Apply Theorem~\ref{app:cost}. This is
an exact-data statement. Tiny shifts may be lost at any fixed
measurement precision.
\end{example}

\subsection{Control theory}\label{app:control-field}
\running{3.7\quad Control theory}

A linear input-output system is called a \emph{plant}. With
zero initial data its transfer function is the ratio of
the Laplace transform of the output to that of the input.
Feedback uses the output to select the input. If the numerator
and denominator of the transfer function vanish together, a
growing internal motion may disappear from the measured
output. We determine how fast the best feedback margin deteriorates near
cancellation and, for complex plants of constant boundary gain, which margins
and singular values are attainable at a prescribed determinant modulus.

\subsubsection{A hidden unstable mode in a delay equation}\label{app:control}

\begin{example}[Cancellation of a growing mode]\label{app:delaymode}
Write $x$ for the state, $u$ for the input and $y$ for the
output. Consider histories $x|_{[-1,0]}$ that are continuous
and the delay equation
\[
 \dot x(t)=-x(t)+b x(t-1)+u(t),\qquad
 y(t)=x(t)-\gamma x(t-1)
\]
where $s_*=\log 2$, $b=2(1+s_*)$. The zero-history transfer
function is $N_\gamma/D$ with
\[
 D=s+1-b e^{-s},\qquad N_\gamma=1-\gamma e^{-s}.
\]
For zero history let the input be continuous on $[0,\infty)$ and
satisfy $|u(t)|\le M e^{at}$, with $M\ge0$. Begin with $x_0=0$ and,
for $t\ge0$, set
\[
  x_{j+1}(t)=e^{-t}\int_0^t e^v\big(bx_j(v-1)+u(v)\big)\,dv ,
\]
extending each iterate by zero to the left. Consecutive iterates
agree through time $j$ by induction. The stabilized function is
continuous and satisfies the same integral identity with $x$ on
both sides, hence the differential equation for $t>0$. The
integrating factor $e^t$ applied to the difference gives uniqueness
on each successive unit interval.

Choose $\alpha\ge a$ with $\alpha>s_*$. Then
$1+\alpha-be^{-\alpha}>0$ since $be^{-s_*}=1+s_*$. Put
$K=M/(1+\alpha-be^{-\alpha})$. Starting from zero, the bound
$|x_j(v)|\le Ke^{\alpha v}$ propagates because the integrand is
bounded by $K(1+\alpha)e^{(1+\alpha)v}$. Thus $|x(t)|\le Ke^{\alpha
t}$ and $|y(t)|\le K(1+|\gamma|e^{-\alpha})e^{\alpha t}$. For $\re
s>\max(a,s_*)$, choose $\alpha$ with $\max(a,s_*)<\alpha<\re s$.
The three Laplace integrals converge absolutely. With zero history,
integration by parts gives $D(s)X(s)=U(s)$ and translation gives
$Y(s)=N_\gamma(s)X(s)$. Here $D(s)\ne0$ since $|s+1|\ge1+\re
s>be^{-\re s}$.
This proves the transfer formula throughout the stated half-plane.
See \cite{Delay} for inner and outer factorization in delay
control. This example tests internal visibility.

The only root of $D$ in $\re s\ge0$ is $s_*$, and it is simple.
Indeed writing $s=x+iv$ gives $|v|\le b<3.4$ and
$v+\arctan(v/(1+x))\in2\pi\mathbb Z$. Its modulus is less
than $2\pi$, forcing $v=0$. On the real line $D$ is strictly
increasing with positive derivative and vanishes at $s_*$.

\textbf{We now apply the theory of Hardy resultants to detect the
hidden unstable mode.} We keep the original numerator and denominator
so that a common zero remains visible even if it cancels in the
transfer function.
Use $F=D/(s+1)$, $G_\gamma=N_\gamma/(s+1)$ in the right
half-plane. Both are bounded analytic and $F$ tends uniformly
to one at infinity. For $B=(s-s_*)/(s+s_*)$ the quotient
$F/B$ and its inverse are bounded by cancellation, continuity
on compact sets of the closed half-plane and the limit.
The block Toeplitz operator therefore has range $BH^2$ at $\gamma=2$ and full
range otherwise. Indeed
$G_\gamma=G_\gamma(s_*)+B h_\gamma$ with $h_\gamma$
bounded uniformly near $2$ by inner division. This identity
supplies a right inverse with norm $O(|\gamma-2|^{-1})$ as
$\gamma\to2$, since $G_\gamma(s_*)=(1-\gamma/2)/(1+s_*)$.
Testing the kernel at $s_*$ gives the matching upper bound,
so $\Gamma(F,G_\gamma)\asymp|\gamma-2|^2$ locally.

At $\gamma=2$ the transfer extends boundedly across the
unstable pole. Nevertheless $x(t)=2^t$ with its own initial
history is a growing solution for every static feedback
$u=K y$, even for $K\in\C$ on the complex state space.
Indeed $2^t-2\cdot2^{t-1}=0$ and $-1+b/2=s_*$, so the input
vanishes and the state equation holds for every $K$. At $\gamma=4$ the choice $K=b/4$
cancels the delay and gives $\dot x=(-1+b/4)x$, exponentially
stable since $b<4$. Surjectivity of the block Toeplitz operator alone would not have
proved this stabilization. Here the feedback is explicit.
\end{example}

\subsubsection{Which stability margin does the block Toeplitz operator measure?}

Use the disk or a Cayley image of the right half-plane.
Consider a scalar plant $P=n/d$ with $n,d\in H^\infty$,
$d\not\equiv0$, normalized and coprime in the sense that
\[
 |d|^2+|n|^2=1\quad\text{a.e. on the boundary},\qquad
 d X-nY=1\quad\text{for some }X,Y\in H^\infty.
\]
Here coprimeness means that the displayed B\'ezout equation
is solvable. Use positive feedback $u=K y$, with the controller
$K$ a quotient of two $H^\infty$ functions. For external
disturbances $e_1,e_2$, the equations $y=e_1+P u$ and
$u=K y+e_2$ give $(y,Ky)^t=\mathcal C(P,K)(e_1,e_2)^t$.
We allow $K$ with $1-PK\not\equiv0$ for which the matrix
\[
 \mathcal C(P,K)=
 \binom{1}{K}(1-PK)^{-1}\begin{pmatrix}1&P\end{pmatrix}
\]
has bounded analytic entries after removal of singularities.
This is transfer-function internal stability. Real-rational
implementation, restrictions on controller order and stability
of the controller itself are separate requirements. Define the
optimal normalized coprime stability margin in this class by
$b_*(P)=1/\inf_K\|\mathcal C(P,K)\|_\infty$, using the
Euclidean operator norm. We use the classical connection
between robustness and the corona problem \cite{GM,GS,Fuhr}.

\textbf{The block Toeplitz operator gives the optimal stability margin.}
Theorem~\ref{th:row:gap} turns the least norm of a stabilizing
B\'ezout column into the square root of the Gram lower bound once the
plant factors have been normalized.

\begin{proposition}[Classical margin identity]\label{app:margin}
In this class,
\[
 b_*(P)=\sqrt{\Gamma(d,n)}
       =\left(\inf_{dX-nY=1}
                \left\|\binom{X}{Y}\right\|_\infty\right)^{-1}.
\]
\end{proposition}
\begin{proof}
Put $X=(d-nK)^{-1}$ and $Y=KX$. Then
$\mathcal C=[X,Y]^t[d,n]$. Multiplication by a bounded
analytic right inverse of $[d,n]$ gives $X,Y\in H^\infty$.
Boundary normalization identifies the norms. Conversely every
such solution with $X\not\equiv0$ gives $K=Y/X$.
The case $X\equiv0$ is approximated by adding small multiples
of $(n,d)$. Finally Theorem~\ref{th:row:gap}, using Leech's
theorem \cite[Theorem 2.2]{HW}, gives a column of norm at most $c$ solving the equation
precisely when $R_0 R_0^*\ge c^{-2}I$ for $R_0=\diagrow dn$.
Changing the sign of one column does not affect the Gramian.
\end{proof}

\subsubsection{A finite matrix with an explicit error}

To estimate the margin we use the inverse identity of
Lemma~\ref{app:invlem}. Recall that $K_B=H^2\ominus BH^2$,
$T_B(W)$ compresses multiplication by $W$ to $K_B$, and
$H_a$ retains the negative Fourier modes after multiplication
by $a$. A finite compression can measure the largest singular
values of this last operator when they dominate the error
from the remaining directions.

Assume $d=B u$ with $B$ a finite Blaschke product of degree
$m\ge1$ and $u,1/u\in H^\infty$. The unstable poles are the
zeros of $B$. Suppose $n$ is nonzero at these points. A
polynomial $W$ in the disk coordinate matching $1/(nu)$ there, including derivatives
up to one less than the multiplicity at each pole, exists
by Hermite interpolation. Indeed $Y=-uW$ and $X=(1-nuW)/(Bu)$ belong to
$H^\infty$ by cancellation of the prescribed jets, and
$dX-nY=1$. Define
\begin{equation}\label{app:Dcorr}
 h=\bar n/u,\quad M=\|h\|_\infty,\qquad
 D=T_B(W-h),\quad L=T_B(W).
\end{equation}
The matrices are independent of all choices of interpolant,
since differences are multiples of $B$. Set $R_0=\diagrow dn$.
With $\mathcal L=H_{\bar B(W-h)}$ the normalized case of
\eqref{app:invgram} gives $(R_0 R_0^*)^{-1}=I+\mathcal L^*\mathcal L$.
Thus $b_*=(1+\|\mathcal L\|^2)^{-1/2}$.
This Hankel characterization has classical precedents
\cite{GM,Fuhr}. We focus on estimating it by the finite
compression, including the boundary term in $D$.

\begin{theorem}[Corrected compression]\label{app:corr}
For $j\le m$ write $\sigma_j=s_j(D)$,
$\tau_j=s_j(\mathcal L)$. For every such $j$, including
$\sigma_j\le M$, we have
\[
  \sigma_j\le\tau_j\le
  \frac{\sigma_j+M+\sqrt{(\sigma_j-M)^2+4M^2}}{2}.
\]
We also have
\begin{align}
 |\tau_j-s_j(L)|&\le M,\qquad \tau_{m+1}\le M,\label{app:rough}\\
 \sigma_j\le\tau_j&\le
 \sigma_j+\frac{M^2}{\sigma_j-M}
                  \quad\text{if }\sigma_j>M.\label{app:sharp}
\end{align}
In particular, for $\sigma_1>M$,
\[
 \frac{1}{\sqrt{1+(\sigma_1+M^2/(\sigma_1-M))^2}}
       \le b_*(P)\le\frac{1}{\sqrt{1+\sigma_1^2}} .
\]
For $\sigma_1>2M$ we have the explicit bound
$0\le (1+\sigma_1^2)^{-1/2}-b_*(P)\le 2M^2/\sigma_1^3$.
For every $\tau_j>M$ the corresponding $j$th bottom Gram
eigenvalue is $(1+\tau_j^2)^{-1}$.
\end{theorem}

\begin{proof}
Multiplication by $\bar B$ is an isometry from $K_B$ into
$H^2_-$. Decompose the domain as $K_B\oplus BH^2$ and the
target as $\bar B K_B\oplus\bar B H^2_-$, identifying its
first space with $K_B$. Indeed multiplication by $B$ takes
$H^2_-$ onto $L^2\ominus BH^2$.
The upper left block of $\mathcal L$ is $D$, by taking
inner products against $\bar B K_B$. The Hankel operator
$H_{\bar B W}$ has only its upper left block $L$ nonzero.
The remainder has norm at most $M$, giving \eqref{app:rough}.
All three other blocks of $\mathcal L$ consequently have
norm at most $M$.

Compression gives $\sigma_j\le\tau_j$. Exclude the first
$j-1$ right singular vectors of $D$ in $K_B$. This leaves a
subspace of codimension $j-1$ in the full domain. There the pair
of output norms is bounded componentwise by the following matrix
applied to the pair of input norms,
\[
 \begin{pmatrix}\sigma_j&M\\ M&M\end{pmatrix}.
\]
The matrix is symmetric with nonnegative trace. Its larger
eigenvalue dominates the modulus of the other, giving the norm
$\tfrac12(\sigma_j+M+\sqrt{(\sigma_j-M)^2+4M^2})$.
The min--max principle gives the first bound. For $\sigma_j>M$, use
$\sqrt{x^2+4M^2}\le x+2M^2/x$ at $x=\sigma_j-M$ to obtain \eqref{app:sharp}.
By \eqref{app:rough}, singular values above $M$ are isolated with finite
multiplicity. The inverse identity gives the eigenvalue assertion.
For $r(s)=(1+s^2)^{-1/2}$ we have $b_*(P)=r(\tau_1)$.
Monotonicity gives the margin bounds. If $\sigma_1>2M$, set
$s=\sigma_1$, $t=\tau_1$, $A=\sqrt{1+s^2}$ and $B=\sqrt{1+t^2}$.
Since $0<s\le t$, we have $AB\ge s^2$ and $A+B\ge s+t$.
Rationalizing the difference and using \eqref{app:sharp} gives
\[
  0\le r(s)-r(t)
  =\frac{(t-s)(t+s)}{AB(A+B)}
  \le \frac{t-s}{s^2}
  \le \frac{M^2}{s^2(s-M)}
  \le \frac{2M^2}{s^3}.
\]
\end{proof}

\begin{remark}[Computation from pole jets]\label{app:polejets}
For distinct poles $a_i$, set $v_i=1/(n(a_i)u(a_i))$, $V=\diag(v_i)$,
$C_{ij}=1/(1-a_i\bar a_j)$. Then
$\|L\|^2=\lambda_{\max}(VCV^*,C)$, the largest generalized eigenvalue.
Indeed $L^*$ multiplies each kernel at $a_i$ by $\bar v_i$. The kernels have
Gram matrix $C$ in column notation. For half-plane poles use
$C_{ij}=1/(p_i+\bar p_j)$ instead. Thus $L$ uses only pole jets,
whereas $T_B(h)$ requires boundary integrals against the same basis.
For $\ell=\|L\|>M$ we have
$\big|b_*(P)\ell-1\big|\le (1+M)/(\ell-M)$.
Indeed $r=\sqrt{1+\tau_1^2}$ satisfies $\tau_1\le r\le\tau_1+1$.
By \eqref{app:rough}, $|\ell-r|\le M+1$ and $r\ge\ell-M$.
Divide by $r$ and use $b_*(P)=1/r$. Thus $b_*(P)\sim1/\ell$ as
$\ell\to\infty$ for bounded $M$, even for moving poles and ill-conditioned
kernel bases. Numerical precision is a separate issue.
\end{remark}

\subsubsection{Returning to the delay equation}

Take the family on page~\pageref{app:control} for $\gamma$ near
$2$ and write $p=s_*$. The following estimates also hold for
complex $\gamma$. The proof uses $|\gamma-2|$ to bound the
perturbation, and the factors in the integral retain their
full complex values. Let $Q_\gamma$ be the invertible
outer factor, positive at $p$, of the boundary norm of
$(F,G_\gamma)$. Set
\[
 d=F/Q_\gamma,\qquad n=G_\gamma/Q_\gamma,\qquad
 u=d/B,\qquad B(s)=(s-p)/(s+p).
\]
The outer values at the pole admit a quantitative comparison.
Put $U=F/B$ and $H(s)=e^{-s}/(s+1)$. For any two parameters
$\gamma,\eta$, the triangle inequality for the boundary columns gives
\[
 |Q_\gamma|\le |Q_\eta|+|\gamma-\eta|\,|H|
 \le \bigl(1+|\gamma-\eta|\,\|H/U\|_\infty\bigr)|Q_\eta|
 \qquad\text{a.e.}
\]
Indeed $G_\gamma-G_\eta=(\eta-\gamma)H$ and
$|Q_\eta|\ge |F|=|U|$ there. The function $U$ is invertible
by Example~\ref{app:delaymode}. Thus the boundary norm is bounded
above and away from zero locally uniformly in the parameter.
Outer factorization gives uniform bounds for $Q_\gamma$ and
$1/Q_\gamma$, hence for $u$ and $1/u$.
The maximum principle for the bounded analytic quotient gives
\[
 \frac{Q_\gamma(p)}{Q_\eta(p)}
 \le 1+|\gamma-\eta|\,\|H/U\|_\infty .
\]
Interchanging the parameters proves local Lipschitz continuity
at the pole. In particular $Q_\gamma(p)\to Q_2(p)$.

\begin{corollary}[Cost of nearly hiding the delay mode]\label{app:delaycost}
For $\gamma\in\C$ with $\gamma\to2$ and $\gamma\ne2$,
\[
 b_*(N_\gamma/D)\sim
 \frac{p(2+p)}{(1+p)^2|Q_2(p)|^2}\,|\gamma-2|.
\]
More precisely let $\omega_p$ be harmonic measure at $p$ and
\[
 S_\gamma=\left|
 \frac{1}{n(p)u(p)}-\int_{i\R}\frac{\bar n}{u}\dd\omega_p
 \right|,\qquad
 \dd\omega_p(i y)=\frac{p\dd y}{\pi(p^2+y^2)}.
\]
Then $b_*=(1+S_\gamma^2)^{-1/2}+O(|\gamma-2|^3)$.
\end{corollary}
\begin{proof}
The one-dimensional model space is spanned by the normalized
kernel at $p$. Its squared boundary modulus against the
Hardy measure is $\dd\omega_p$. Thus $\sigma_1=S_\gamma$
and $\|L\|=1/|n(p)u(p)|$. Direct differentiation gives
\[
 u(p)=\frac{2p(2+p)}{(1+p)Q_\gamma(p)},\qquad
 n(p)=\frac{2-\gamma}{2(1+p)Q_\gamma(p)} .
\]
Since the harmonic-measure integral is bounded by $M=O(1)$,
$S_\gamma\sim1/|n(p)u(p)|$. Theorem~\ref{app:corr} gives
the stated cubic error for the expression retaining this
integral, since $S_\gamma^{-1}=O(|\gamma-2|)$. Replacing
$Q_\gamma(p)$ by its limit gives the leading linear equivalent
without a cubic remainder claim for that equivalent.
\end{proof}
At $\gamma=2$ the given factors cease to be coprime. The
canceled transfer function is bounded analytic and has its
own positive margin. It omits the unstable internal mode, so
the limiting estimate concerns the punctured family.

\subsubsection{Optimal robustness at a prescribed determinant modulus}

We now allow the numerator to vary in the complex class while
holding the denominator fixed. Real symmetry can restrict this
range, as Example~\ref{app:realcase} shows.
Even if the product of the singular values stays fixed,
the least one can vary. The next result gives its exact effect
on the optimal feedback margin.

Let $D,N$ be complex finite Blaschke products of degrees $1\le m\le n$
with disjoint zeros, using $n$ now as a degree. For fixed
$a,c>0$ with $a^2+c^2=1$ consider
\[
 P=\frac{cN}{aD},\qquad
 \rho=|\det T_D(N)|=\prod_{D(\alpha)=0}|N(\alpha)| .
\]
Zeros are counted with multiplicity. These are scaled all-pass
plants because the boundary gain is constant. The number
$\rho$ is the modulus of the model-space resultant. It lies
in $(0,1)$ and is symmetric in $D,N$. Indeed it is the product
over the two zero lists of the pseudohyperbolic distances
$|(\alpha-\beta)/(1-\bar\beta\alpha)|$ between their entries.
The range $DH^2+NH^2$ contains $DH^2$ and its projection onto
$K_D=H^2\ominus DH^2$ is $T_D(N)K_D$ since $NDH^2\subset DH^2$.
Thus $\rho>0$ is equivalent to surjectivity of the resultant
operator for $(D,N)$. The value of $\rho$ gives additional
quantitative information.

\textbf{We now fix the determinant modulus $\rho$ and vary the feedback margin.}
The determinant fixes the product of the singular values of $T_D(N)$.
The margin depends on the smallest one. The issue is which extremes
can be realized with the prescribed denominator.

\begin{theorem}[Sharp range at fixed data]\label{app:fixedres}
Define $\Phi(s)=\sqrt{(1-\sqrt{1-4a^2c^2s^2})/2}$.
For fixed $D,n,a,c$ and $0<\rho<1$, varying $N$ over
complex finite Blaschke products of exact degree $n$ gives
\begin{equation}\label{app:envelope}
 \Phi(\rho)\le b_*(P)\le \Phi(\rho^{1/m}).
\end{equation}
The right bound is attained exactly for
\begin{equation}\label{app:extform}
 N=\frac{\xi+D V}{1+\bar\xi D V},\qquad
 |\xi|=\rho^{1/m},
\end{equation}
where $V$ is any Blaschke product of degree $n-m$, allowing
a unimodular constant. The left bound is the infimum, attained
only when $m=1$. For $m>1$ the full range is
$(\Phi(\rho),\Phi(\rho^{1/m})]$. The normalized determinant of
Corollary~\ref{app:metricratio} is
\begin{equation}\label{app:metricallpass}
 \mathcal E(aD,cN)=a^{2n}c^{2m}\rho^2 .
\end{equation}
Thus the same sharp bounds hold at a prescribed value of this
metric with the degrees and weights fixed.
\end{theorem}

This asks an extremal question over zero locations, with the
controller already optimized for each plant. In particular,
a single determinant value gives two different possible scales
for the optimal margin if $m>1$. For small $\rho$, the
ratio of the sharp upper and lower bounds is asymptotic to
$\rho^{1/m-1}$.

\begin{proof}
\emph{The two projections.}
Let $E,F$ project onto $K_D,K_N$ respectively. For the normalized block Toeplitz operator the
Gramian is
\[
 I-a^2 E-c^2 F,\qquad
 T_D(N)T_D(N)^*=I_{K_D}-EFE|_{K_D}.
\]
The second equation follows from invariance of $K_D$ under
$M_N^*$. Interpolation in the quotient by $D$ gives a triangular
matrix with diagonal $N(\alpha)$ on jets, proving the product
formula. Thus $s_j=s_j(T_D(N))$ belong to $(0,1]$.
In fact no $s_j$ is one, since $K_D\cap NH^2=0$.
Every element of $K_D$ has the form
$p(z)/\prod_{D(\alpha)=0}(1-\bar\alpha z)$ with $\deg p<m$,
by kernel derivatives or iterating
$K_{AB}=K_A\oplus A K_B$. It cannot vanish on all $n$
zeros of $N$ with multiplicities unless it is zero.

Take orthonormal eigenvectors $e_j$ of $EFE$ on $K_D$
with eigenvalues $\eta_j^2=1-s_j^2$. The vectors
$v_j=F e_j/\eta_j$ are orthonormal, with $Ev_j=\eta_j e_j$.
Thus the planes $\operatorname{span}(e_j,v_j)$ are mutually
orthogonal and reduce the two projections. On each plane
the Gramian of the block Toeplitz operator has trace one and determinant $a^2c^2 s_j^2$,
as is seen in the orthonormal basis
$e_j,(v_j-\eta_j e_j)/s_j$. The two eigenvalues are
\[
 \Phi(s_j)^2,\quad 1-\Phi(s_j)^2.
\]
There are $n-m$ additional eigenvalues $a^2$ on the remaining
part of $K_N$ and the Gramian equals the identity on the
orthogonal complement of the sum. Since $\Phi(1)^2\le a^2$,
Proposition~\ref{app:margin} gives
$b_*=\Phi(s_{\min}(T_D(N)))$.

The perturbation of the identity is finite rank, so the
monomial compressions converge in determinant by trace-norm
convergence of the compressed perturbations. The boundary
normalization is already one. Multiplying the displayed pairs
and the additional eigenvalues proves \eqref{app:metricallpass}.

\emph{Extremizers.}
The singular values have product $\rho$ and are at most one.
Consequently $\rho\le s_{\min}\le\rho^{1/m}$.
For equality on the right, $T_D(N)$ must be a scalar multiple
of a unitary. Its adjoint has the kernel at each distinct zero
$\alpha$ of $D$ as eigenvector with eigenvalue
$\overline{N(\alpha)}$. These kernels are pairwise nonorthogonal.
Normality forces all these eigenvalues to coincide. Even for
repeated zeros the jet description gives the whole spectrum,
so the matrix is $\xi I$. Conversely this matrix realizes equality.

The scalar condition is equivalent to $N-\xi\in D H^\infty$.
Indeed apply the compression to the projection of $1$ on $K_D$
and use invariance of $D H^2$ under multiplication. Division
by the finite inner factor preserves boundedness. The converse
is immediate. The inner function $(N-\xi)/(1-\bar\xi N)$
then contains $D$ as a factor. It has degree $n$ by
Rouch\'e's theorem on the circle. Dividing by $D$ gives
exactly \eqref{app:extform}, whose converse also has degree $n$
and no zero in common with $D$.

\emph{The lower endpoint.}
For $m>1$ all singular values are strictly below one, giving
$\rho<s_{\min}$. When $m=1$ both bounds coincide.
To see that no intervening value is omitted, we will
first construct a strictly contractive analytic multiplier
and then realize its compression at the required degree.
Only this last step uses interpolation. The argument
applies without any simplicity assumption on $D$.

\phantomsection\label{app:schurlift}\emph{Lifting strict data to exact degree.}
We give the multipoint Schur argument (compare \cite[p.~57]{VT}), also needed
in \S\ref{app:realization}. Given any $f\in H^\infty$ with
$\|f\|_\infty<1$ there is a finite Blaschke product $N$ of
each degree $n\ge m$ such that $N-f\in DH^\infty$. List all
$m$ zeros $\alpha_i$ of $D$ with repetitions. Set $f_0=f$ and
\[
 c_i=f_{i-1}(\alpha_i),\qquad
 f_i=\frac{f_{i-1}-c_i}{1-\bar c_i f_{i-1}}\,\frac1{B_{\alpha_i}},
              \qquad 1\le i\le m.
\]
At each step a disk automorphism maps a compact subdisk into
the open disk. Division by the canceled inner factor preserves
the boundary sup norm. Thus every $f_i$ is strictly contractive.
Replace $f_m$ by any Blaschke product of degree $n-m$,
allowing a constant of modulus one. Undo the steps with
\[
 \mathcal S_i(h)=\frac{c_i+B_{\alpha_i}h}
                       {1+\bar c_i B_{\alpha_i}h}.
\]
Each inversion adds exactly one degree by Rouch\'e's theorem.
Furthermore
\[
 \mathcal S_i(h)-\mathcal S_i(k)
 =\frac{(1-|c_i|^2)B_{\alpha_i}(h-k)}
        {(1+\bar c_i B_{\alpha_i}h)(1+\bar c_i B_{\alpha_i}k)} .
\]
Both denominator factors are units for Schur class inputs.
Thus the final difference belongs to $DH^\infty$, including
all repeated jets. In particular $T_D(N)=T_D(f)$.

\emph{All intermediate values.}
For $m>1$ and $\rho<s<\rho^{1/m}$ put
$\lambda=(\rho/s)^{1/(m-1)}$. Then $s<\lambda<1$.
Choose $u\in\D$ with $|D(u)|=s/\lambda$ by continuity along
a path from a zero of $D$ to the circle. Since $K_{B_u}$ has
dimension one, $I-T_D(B_u)T_D(B_u)^*$ has rank at most one.
The product of singular values is $|D(u)|$ by symmetry.
Consequently $T_D(\lambda B_u)$ has $m-1$ singular values
$\lambda$ and one equal to $s$. Lift $f=\lambda B_u$ to
degree $n$ as above. Its compression has determinant modulus
$\lambda^{m-1}s=\rho$, so the zeros are disjoint, and the
margin is exactly $\Phi(s)$. Strictness at the lower end
and the already established upper equality cases complete
the proof.
\end{proof}

\begin{example}[A limitation for real-rational plants]\label{app:realcase}
We show that the infimum in Theorem~\ref{app:fixedres} can
increase when the numerator is required to satisfy
$N(\bar z)=\overline{N(z)}$. Even the denominator in this
example has real coefficients. Keep the controller class of
Proposition~\ref{app:margin} unchanged.

Let $m=n=2$, $0<s<1$, and take
\[
 D(z)=\frac{z^2+s^2}{1+s^2 z^2},\qquad 0<\rho<s^4 .
\]
For real $x$ in the disk,
\[
       D(x)-s^2=\frac{(1-s^4)x^2}{1+s^2 x^2}\ge0 .
\]
By the symmetric formula for $\rho$, a real-symmetric $N$
of degree two with this value of $\rho$ cannot have two real
zeros. Its zeros must be $u,\bar u$, where
$|D(u)|=\sqrt\rho$. This level set is compact inside the disk
since $D$ has unit boundary modulus. It contains no real point
and is nonempty. For instance \eqref{app:extform} with
$\xi=\sqrt\rho$, $V=1$ produces an admissible numerator.

Up to a real sign these products are $B_u B_{\bar u}$,
depending continuously in $H^\infty$ on $u$ in the compact
level set. The map $N\mapsto \Phi(s_{\min}(T_D(N)))$ is
continuous. It therefore takes a minimum in this family.
By strictness in Theorem~\ref{app:fixedres} that minimum satisfies
\[
       \min_{\substack{N\ \text{real-symmetric}\\
              \deg N=2,\ |\det T_D(N)|=\rho}}
              b_*(cN/(aD))>\Phi(\rho).
\]
Thus the complex design space matters even before imposing
reality or implementation conditions on the controller.
\end{example}

\paragraph{Consequences for the inverse problem.}
For a complex numerator of prescribed degree the preceding
proof prescribes the smallest singular value and the product
and chooses the other $m-1$ values equal. Theorem~\ref{app:fullinv}
allows an arbitrary list including multiplicities.
In particular even this degree-two real example prevents
an unrestricted transfer of that theorem to real-symmetric
data. The obstruction is compactness at fixed product.

\subsubsection{Resolving individual losses at a multiple cancellation}

Next let a zero of multiplicity $n$ approach a pole of
multiplicity $m$. We ask how the different small Gram
eigenvalues share the resulting loss of stability margin.
Allow nonconstant invertible factors. Write
$B_t(z)=(z-t)/(1-\bar t z)$ and let
\[
 d_t=z^m u_t,\qquad n_t=B_t^n v_t,\qquad m,n\ge1 .
\]
Put $P_t=n_t/d_t$.

Assume the factors are normalized as before, and $u_t,v_t$
converge in $H^\infty$ to invertible functions $u_0,v_0$.
The origin represents an interior unstable point after a fixed
Cayley change of coordinates. The distance $|t|$ is the
pseudohyperbolic separation. Put $r=\min(m,n)$,
$D_0=1$, and for $1\le j\le r$ define
\[
 D_j=\det\left[h_{m-j+i-k}\right]_{i,k=0}^{j-1},\qquad
 h_l=\begin{cases}\binom{n+l-1}{l},&l\ge0,\\0,&l<0.\end{cases}
\]

\textbf{We use the Hardy Gram spectrum to separate the losses at a
multiple cancellation.} Each vanishing eigenvalue has its own rate.
The smallest one determines the feedback margin.

\begin{theorem}[The complete set of vanishing rates]\label{app:orders}
Let $\gamma_1(t)\le\cdots\le\gamma_r(t)$ denote the vanishing
eigenvalues of the Gramian of the block Toeplitz operator.
Thus $\sqrt{\gamma_1(t)}=\gamma(d_t,n_t)$.
All $D_j$ are positive. As
$t\to0$, $t\ne0$,
\begin{equation}\label{app:orderchain}
 \sqrt{\gamma_j(t)}\sim
  |u_0(0)v_0(0)|\,\frac{D_{j-1}}{D_j}\, |t|^{m+n-2j+1}.
\end{equation}
In particular the optimal margin satisfies
\[
 b_*(P_t)\sim
 \frac{|u_0(0)v_0(0)|}{\binom{m+n-2}{m-1}}\, |t|^{m+n-1}.
\]
\end{theorem}
\begin{proof}
The limiting block Toeplitz operator has range $z^r H^2$ by
invertibility. We first bound every variational level
$\gamma_j(t)$ with $j>r$ away from zero. At each parameter,
\[
 \gamma_j(t)\ \ge\
 \begin{cases}
  \|u_t^{-1}\|_\infty^{-2} & \text{if }j>m,\\
  \|v_t^{-1}\|_\infty^{-2} & \text{if }n<j\le m .
 \end{cases}
\]
In fact the second bound holds whenever $j>n$ as well.
To prove either bound write the corresponding symbol as $Ih$,
where $I$ is inner of degree less than $j$ and $h$ is invertible.
Every $j$-dimensional test space contains a unit vector
$x\in IH^2$, since $\dim K_I<j$. Thus $\|M_I^*x\|=1$ and
\[
 \|\mathsf T_{d_t,n_t}^*x\|\ge\|M_h^*M_I^*x\|
               \ge \|h^{-1}\|_\infty^{-1}.
\]
Taking the infimum of the test-space maxima proves the bounds.
The inverse norms stay bounded by convergence to invertible
limits. It remains to identify the first $r$ levels.

Here $K_B$ in \eqref{app:Dcorr} consists of polynomials of degree
below $m$.
The matrix $L$ is the lower triangular Taylor matrix of
$1/(u_t v_t B_t^n)$ through degree $m-1$. For a fixed
$l\ge0$ in this range the coefficient is
\[
 (-t)^{-n}t^{-l}
 \left(\frac{h_l}{u_0(0)v_0(0)}+o(1)\right),
\]
by expanding $(1-\bar t z)^n(1-z/t)^{-n}/(u_t v_t)$.

A $j$-minor with zero-based row indices $I$ and column indices
$J$ has growth at most $O(|t|^{-nj-\sum I+\sum J})$ by
factoring the powers from rows and columns. The unique largest
possible exponent $j(m+n-j)$ occurs on the last $j$ rows
and first $j$ columns. Its leading absolute coefficient is
$D_j |u_0(0)v_0(0)|^{-j}$ once positivity is established.

Let $S$ be the truncated lower shift of size $m$. The matrix
of the $h_l$ is $(I-S)^{-n}$. The matrix $A=(I-S)^{-1}$
has ones on and below the diagonal. Every minor is zero or one.
Indeed for increasing column indices $c_i$ and row indices
$b_i$ the selected rows are prefixes of ones. Independence
requires their lengths to be $1,\ldots,j$ in order, or
$c_i\le b_i<c_{i+1}$ with the last upper bound omitted.
For the corner minor of $A^n$, Cauchy--Binet gives only
nonnegative terms. Start with the first $j$ indices and move
the last index to $m-1$, then the next to $m-2$, continuing
right to left. At each step the indicated minor is one.
Use unchanged sets for any remaining steps since $n\ge j$.
Hence $D_j>0$. See also \eqref{app:cornerval} below for the
classical closed form.

The norm of the $j$th exterior power of $L$ equals the
product of its first $j$ singular values by singular value
decomposition. Its matrix consists of these minors. Since
a unique entry dominates, this norm is asymptotic to
\[
 D_j |u_0(0)v_0(0)|^{-j}|t|^{-j(m+n-j)} .
\]
Divide successive formulas. Each resulting singular value
diverges for $j\le r$ and $M$ in \eqref{app:rough} stays bounded.
Applying Theorem~\ref{app:corr} proves \eqref{app:orderchain}.
Proposition~\ref{app:margin} gives the last assertion.
\end{proof}

For $m=n=2$, $u_t=v_t=1/\sqrt2$, the two square roots
are asymptotic to $|t|^3/4$ and $|t|$. Thus the squared
margin has order six while the normalized determinant has
order eight by \eqref{app:metricallpass}. The same multiplicities
enter these two quantities in different ways.

\subsubsection{Two simple poles can already force a cubic loss}

The single-pole obstruction $b_*\le |n(p)|$ at a pole $p$
follows by evaluating the B\'ezout equation, as in
\cite{CF}. Its order need not be sharp even if every pole
and every zero is simple.

\begin{example}[A joint interpolation constraint]\label{app:cub}
Fix $a,c>0$ with $a^2+c^2=1$ and take $0<t<1/2$. Let
\[
 D_t(z)=\frac{z^2-t^2}{1-t^2z^2},\qquad
 N_t(z)=z\frac{z-2t}{1-2tz},\qquad
 P_t=\frac{cN_t}{aD_t}.
\]
All four cross distances between poles and zeros are of order
$t$. Each individual evaluation bound has order $t^2$.
Yet the optimal margin satisfies
\[
 b_*(P_t)\sim \tfrac32 ac\,t^3.
\]
\end{example}
\begin{proof}
The pseudohyperbolic distances from $t,-t$ to $0$ both equal $t$.
Their distances to $2t$ are $t/(1-2t^2)$ and $3t/(1+2t^2)$,
respectively. Multiplying the distances for each pole gives
$|N_t(t)|$ and $|N_t(-t)|$, with leading terms $t^2$ and $3t^2$.
For the matrix $L$ in \eqref{app:Dcorr} the interpolant at the
two poles has values
\[
 W(t)=-\frac{1-2t^2}{ac\,t^2},\qquad
 W(-t)=\frac{1+2t^2}{3ac\,t^2}.
\]
Thus we can choose $W=A+Bz$ with $A=O(t^{-2})$ and
$B=-2(1-t^2)/(3ac\,t^3)$. The model space $K_{D_t}$ has
orthonormal basis proportional to $1/(1-t^2z^2)$ and
$z/(1-t^2z^2)$ with equal normalizing constants. These are
the sum and scaled difference of the two kernels and are
orthogonal by parity. The compressed shift sends the first
unit vector to the second, so it has norm one.
Consequently $|\|L\|-|B||\le|A|$. Theorem~\ref{app:corr}
gives the claimed asymptotic.
\end{proof}

Here $\rho=3t^4/(1-4t^4)$. For fixed positive weights,
$\Phi(s)/s\to ac$ as $s\downarrow0$ by its defining formula.
Apply this at $s=\sqrt{\rho}\sim\sqrt3\,t^2$ and at
$s=\rho\sim3t^4$. Keeping this value of $\rho$ and
the same $D_t$, the maximizing numerator in \eqref{app:extform}
has margin asymptotic to $ac\sqrt3\,t^2$. The sharp infimum
over the same class is asymptotic to $3ac\,t^4$. Thus even
the exponent of the best feedback margin can vary with the
geometry of the zeros along families with identical determinants
at each $t$.

Appendix~\ref{appx:applications} compares the two cubic rates
for repeated and for simple poles with equal boundary weights.

\subsubsection{An inverse singular-value theorem}\label{app:realization}
The product in Theorem~\ref{app:fixedres} controls the extremes
of the feedback margin. We now ask whether fixing one of the
two inner functions imposes any further constraint on the
\emph{whole} singular list. Write $K_A=H^2\ominus AH^2$ and
$T_A(f)=P_{K_A}M_f|_{K_A}$. All functions in this inverse problem
may have complex coefficients. Exchange and interpolation
\cite{VT,Sarason} allow one to build such factors in succession.
Here the initial zero divisor is given in advance. The
simultaneous equations below accommodate this extra condition.
Compare the ordinary eigenvalue problem with prescribed pole bounds
\cite{Abak} and the systems synthesis results
\cite{MS07,MK10,MS13} discussed in \S\ref{app:invlit}.

\textbf{We now prescribe every singular value of the finite
compression $T_D(N)$.} The Hardy determinant fixes their
product when its modulus is prescribed. The projection formula
in Theorem~\ref{app:fixedres} converts each singular value
into a pair of eigenvalues of the Gram operator of Section~2.
For sufficiency with $D$ fixed we solve simultaneous
interpolation conditions by a real degree argument.

\begin{theorem}[Prescribed singular values at a fixed denominator]\label{app:fullinv}
Fix a finite Blaschke product $D$ of degree $m\ge1$ and an
integer $n\ge m$. Work over $\C$ without any real symmetry
requirement. The possible ordered singular values of
$T_D(N)$ as $N$ ranges over finite Blaschke products of
degree exactly $n$ with zeros disjoint from $D$ are precisely
\begin{equation}\label{app:targetlist}
                     1>s_1\ge\cdots\ge s_m>0 .
\end{equation}
The zeros of $D$ can have arbitrary multiplicities.
Fixing the model-space resultant modulus $\rho$ adds exactly
the constraint $\prod_j s_j=\rho$.
\end{theorem}

The condition $n\ge m$ is necessary for strictly contractive
lists. The following elementary relation explains this and
will be applied repeatedly.

\begin{lemma}[Exchange of the inner factors]\label{app:exchange}
For finite Blaschke products $A,B$ of degrees $p\ge d$,
the singular values of $T_A(B)$ are those of $T_B(A)$
with $p-d$ additional ones. Common zeros are allowed.
\end{lemma}
\begin{proof}
Put $X=P_{K_A}|_{K_B}$. Since $M_B^*$ leaves $K_A$
invariant, the identity $M_B M_B^*=I-P_{K_B}$ gives
\[
 T_A(B)T_A(B)^*=I_{K_A}-XX^*,\qquad
 T_B(A)T_B(A)^*=I_{K_B}-X^*X .
\]
The nonzero spectra of $XX^*$ and $X^*X$ agree with
multiplicity. The difference in the nullities is $p-d$.
This also covers constant $B$, for which $K_B=\{0\}$.
\end{proof}

This exchange and the recursive removal of the largest
singular value have a direct precedent in Vasyunin and
Treil' \cite[Lemma~1 and p.~57]{VT}. See also
\cite[Lemma~5.2]{Glover} and \cite{ACV}. We keep the entire
initial divisor fixed. This requires solving the successive
interpolation constraints simultaneously. \S\ref{app:invlit}
compares the two constructions.

\topic{Reduction to simultaneous divisibility}
\begin{proof}[Proof of Theorem~\ref{app:fullinv}]
We give two continuation arguments. The first also computes a
degree in coefficient coordinates. The second, starting on
page~\pageref{app:orderedproof}, suffices for existence and treats
repeated roots directly.
Necessity follows from the compression argument in
Theorem~\ref{app:fixedres}. To prove sufficiency, write the
distinct entries of \eqref{app:targetlist} as
$1>w_1>\cdots>w_k>0$, with multiplicities $\ell_i$. Put
\[
 d_0=m,\qquad d_i=m-\sum_{h=1}^i\ell_h,\qquad
 q_i=w_{i+1}/w_i\quad(1\le i<k).
\]
Thus $d_k=0$. Remove the constant phase of $D$, which leaves
$K_D$ unchanged. Put $V_0=D$, $V_k=1$. We will construct
finite Blaschke products $V_i$ of degrees $d_i$ such that
\begin{equation}\label{app:chain}
 V_{i-1}-q_i V_{i+1}\in V_iH^\infty,\qquad 1\le i<k .
\end{equation}
There are no equations if $k=1$.

Assuming \eqref{app:chain}, use Lemma~\ref{app:exchange} on
$V_{i-1},V_i$. The list for $T_{V_{i-1}}(V_i)$ has $\ell_i$
extra ones, with remaining list that of
\[
 T_{V_i}(V_{i-1})=q_iT_{V_i}(V_{i+1}).
\]
The equality follows because compression kills the ideal
$V_iH^\infty$. Start with $T_{V_{k-1}}(1)=I$ of size
$\ell_k$ and descend. Since $q_i\cdots q_{j-1}=w_j/w_i$,
$T_D(w_1V_1)$ has precisely the target singular values.

Now $\|w_1V_1\|_\infty=w_1<1$. The Schur construction on
page~\pageref{app:schurlift} gives $N$ of degree exactly $n$
with $T_D(N)=T_D(w_1V_1)$. The strictly positive product
of the singular values guarantees disjoint zeros by the jet
determinant identity. This also proves the assertion about
$\rho$.

For $k=2$ the construction of $V_1$ is particularly simple.
The function $(D-q_1)/(1-q_1D)$ is a Blaschke product of
degree $m$. Take any inner divisor of degree $d_1$, using
multiplicities. For $k>2$ the inner functions occur in
neighboring equations, so we solve them together.

\emph{The simultaneous equations.}
For a monic polynomial $P_i$ of degree $d_i$ with roots in
$\D$, put
\[
 P_i^\#(z)=z^{d_i}\overline{P_i(1/\bar z)},\qquad
 V_i=P_i/P_i^\# .
\]
The reflected expression is continued polynomially at zero.
Choose $P_0$ from the zeros of $D$ and $P_k=1$. The variables
are the lower coefficients of the intermediate monic
polynomials, in $\C^L$ with $L=\sum_{i=1}^{k-1}d_i$.
We may suppose $k>1$.

Choose $0<R_0<1$ strictly enclosing all roots of $P_0$
and successively $R_{i-1}<R_i<1$ so that
\begin{equation}\label{app:innerbound}
 \left(\frac{R_i-R_{i-1}}{1-R_iR_{i-1}}\right)^{d_{i-1}}>q_i,
                      \qquad 1\le i<k .
\end{equation}
This is possible since the ratio tends to one as $R_i\uparrow1$.
Let $\Omega\subset\C^L$ consist of tuples with all roots of
$P_i$ strictly inside $|z|<R_i$. This set is open. Indeed, if
coefficient vectors outside it converge, pass to a subsequence
with the same offending block. Cauchy's root bound gives a
bounded sequence of offending roots, and a limiting root has
modulus at least $R_i$. Conversely, the image of the product
of the closed root disks under the elementary symmetric maps
is compact and contains $\Omega$. Thus $\overline\Omega$
is compact and its roots satisfy the weak bounds. In particular
all reflected polynomials are units in $H^\infty$ there.

For $0\le t\le1$ let the $i$th component of $F_t$ be the
coefficient vector of the remainder
\begin{equation}\label{app:homot}
 \big(P_{i-1}P_{i+1}^\#-tq_iP_{i+1}P_{i-1}^\#\big)
                                     \pmod {P_i}.
\end{equation}
Monic division gives a continuous real polynomial map of
coefficients and $t$ into $\C^L$, including at multiple roots.
Since the reflected factors have no zeros on $\overline\D$,
$F_1=0$ is equivalent to \eqref{app:chain} with all multiplicities.

No $F_t$ has a zero on $\partial\Omega$. Otherwise some
$P_i$ has a root $\zeta$ of modulus $R_i$ and \eqref{app:homot}
gives $|V_{i-1}(\zeta)|=tq_i|V_{i+1}(\zeta)|\le q_i$.
For $|a|\le R_{i-1}$ the minimum of
$|(\zeta-a)/(1-\bar a\zeta)|$ is attained when $a$ lies on
the same ray at radius $R_{i-1}$, by squaring the ratio.
Multiplication over the $d_{i-1}$ roots contradicts
\eqref{app:innerbound}.

\emph{Computing the degree at $t=0$.}
We use the real Brouwer degree on $\C^L=\R^{2L}$, with the
same block and coefficient order in the two spaces. We need
its signed regular-value formula, homotopy invariance in the
absence of boundary zeros and the existence property for
nonzero degree \cite[Theorems~3.9, 3.11 and 3.15]{Degree}.

At $t=0$ the equations reduce to $P_i\mid P_{i-1}$, since
$P_{i+1}^\#$ is relatively prime to $P_i$. Suppose first
that $P_0$ has simple roots. Each solution is a chain of
nested subsets of these roots. All lie in $\Omega$, and
their number is
\[
                    \prod_{i=1}^{k-1}\binom{d_{i-1}}{d_i}
                          =\frac{m!}{\ell_1!\cdots\ell_k!}.
\]
At a chain the derivative of the $i$th remainder, in
directions of degree below the respective $d_i$, is
\[
 \left(\delta P_{i-1}
       -\frac{P_{i-1}}{P_i}\delta P_i\right)P_{i+1}^\#
                                                 \pmod{P_i}.
\]
Indeed differentiate the identity of dividend with quotient
times divisor plus remainder, then reduce modulo $P_i$.
The term containing $\delta P_{i+1}^\#$ vanishes because
$P_i\mid P_{i-1}$. Thus even though the homotopy uses complex
conjugation, this derivative is complex linear and block
lower triangular, with $\delta P_0=0$.
Its $i$th diagonal block is multiplication modulo $P_i$ by
$-(P_{i-1}/P_i)P_{i+1}^\#$. This is invertible since the roots
of $P_{i-1}$ are simple and $P_{i+1}^\#$ is a unit.
To compare this local computation with the global coefficient
map, identify each lower coefficient vector with its polynomial
of degree $<d_i$ modulo the \emph{fixed} polynomial $P_i$ at
the chain. Write $J$ for the product of these linear isomorphisms
and $p$ for the coefficient tuple of the chain. The local map
is exactly $v\mapsto JF_0(p+J^{-1}v)$, since each output is
already the remainder of degree $<d_i$. Its derivative is
conjugate to $DF_0(p)$ over $\R$. The real determinant is
therefore the squared modulus of a nonzero complex determinant.
Every solution contributes $+1$. Complex linearity is needed
only at these solutions. For instance, with $P_0=z^3-c$,
$0<|c|<1$, $P_1=z^2$ and $P_2=z-b$, the first remainder at
$t=0$ is $-c+c\bar b z$.

\emph{Continuing the degree in coefficient space.}
Here is a direct verification for this smooth real homotopy.
For any smooth real test function $\beta$ supported in a
sufficiently small ball about zero in $\R^{2L}$, put
\[
 I_t(\beta)=\int_\Omega \beta(F_t(x))\det_{\R}DF_t(x)\,\dd x .
\]
At $t=0$ take disjoint inverse-function neighborhoods of the
finitely many zeros, with positive Jacobian. Their images
contain a common ball about zero. The compact complement of
the neighborhoods in $\overline\Omega$ maps away from a
possibly smaller ball. By change of variables on each neighborhood,
\[
 I_0(\beta)=\frac{m!}{\ell_1!\cdots\ell_k!}
                 \int_{\R^{2L}}\beta(y)\,\dd y .
\]
This is the signed regular-value formula for the Brouwer degree
with its usual normalization.

Shrink the ball further so that it misses the compact image
of $[0,1]\times\partial\Omega$. Let $\tau$ be a smooth transition
from zero to one on $[0,1]$, constant outside this interval.
Put $G(s,x)=F_{\tau(s)}(x)$ and
$\chi(s)=\tau(s+2)-\tau(s-2)$. The function
\[
 u(s,x)=\chi(s)\,\mathbf{1}_{\Omega}(x)\,\beta(G(s,x))
\]
is smooth with compact support, since it vanishes near the
lateral boundary. Write $G_j$ for the real components of $G$.
The integral of the real Jacobian determinant of $(u,G)$ over
$\R^{1+2L}$ is zero by Stokes' theorem applied to
$u\,\dd G_1\wedge\cdots\wedge\dd G_{2L}$.
Inside $\Omega$ the terms differentiating $\beta(G)$ drop out
of the determinant because their first row is a combination
of the remaining rows. The integrand there is
$\chi'(s)\beta(G(s,x))\det_{\R}D_xG(s,x)$.
The two transitions of $\chi$ have total changes $+1$ and
$-1$, where $G$ equals $F_0$ and $F_1$, respectively.
Fubini's theorem gives $I_0(\beta)=I_1(\beta)$. If $F_1$
had no zero on $\overline\Omega$, a nonnegative test function
of integral one supported sufficiently close to zero would
give $I_1(\beta)=0$, a contradiction.

Consequently $\deg(F_1,\Omega,0)=\deg(F_0,\Omega,0)>0$,
which gives a solution at $t=1$. For repeated roots of $P_0$,
move the roots by arbitrarily small amounts to distinct points
strictly inside $R_0$. This is possible successively by avoiding
a finite set at each choice. The monic polynomials converge in
coefficients by the elementary symmetric formulas. The same
radii and $\Omega$ work throughout. Choose solutions at $t=1$,
pass to a convergent subsequence in the compact closure and
use continuity of the remainders. Boundary exclusion holds
also for the limiting $P_0$, so the limit belongs to $\Omega$.
This proves \eqref{app:chain} and completes the construction.
\end{proof}

The degree counts the initial labeled groups of roots with
positive orientation. We make no assertion about the number
or uniqueness of solutions at the other end of the homotopy.
The argument proves existence and gives no conditioning
estimate for the simultaneous equations.

\begin{proof}[Alternative continuation argument for Theorem~\ref{app:fullinv}]\phantomsection\label{app:orderedproof}
One can treat repeated roots directly. Use ordered arrays of roots
as variables, allowing coincidences. The open set is now a product
of disks of radii $R_i$. In the $i$th remainder in
\eqref{app:homot}, replace $P_{i+1}$ and its reflection by the monic
polynomial with roots $t\alpha$ for $\alpha$ a root of $P_{i+1}$
and its reflection, respectively. Call the resulting map $H_t$.
The same boundary estimate applies since the modified Blaschke
product still has modulus at most one in the disk. At $t=1$
the equations are unchanged. At $t=0$ each reflected factor
in the first term is one, so the equations are the coefficients
of $P_{i-1}\bmod P_i$. In particular $H_0$ is holomorphic in
the ordered roots. Taking nested prefixes gives a zero $a$.

Suppose $H_1$ has no zero on the closed product. For small
$\lambda\in\C$ the maps $G_t(x)=H_t(x)-\lambda(x-a)$ still
avoid zero on the boundary and $G_1$ avoids zero on the entire
closed product, by compactness. Choose such a $\lambda$ outside
the finite spectrum of $H_0'(a)$. Then $a$ is a regular zero
of $G_0$. Choose a smooth nonnegative top form $\omega$ on
$\R^{2L}$, positive at zero and supported in a ball about zero
disjoint from all these boundary images and the final image.
Stokes' theorem on the product cylinder gives
\[
 \int_\Omega G_0^*\omega=\int_\Omega G_1^*\omega=0 ,
\]
where $\Omega$ here denotes the product of disks. Indeed
$\omega$ is closed and the lateral boundary contributes zero.
The real Jacobian of $G_0$ is the squared modulus of its
complex Jacobian, hence nonnegative everywhere and positive
near $a$. This contradicts the displayed equality. Thus the
terminal system has a solution. This argument uses only the
sign of the initial degree and gives no count of ordered solutions.
\end{proof}

\subsubsection{Which spectra can be prescribed?}

The feasible margins, principal angles and Hankel operators
with a prescribed kernel below are consequences of the same
existence theorem, Theorem~\ref{app:fullinv}. In each case
the entire zero divisor of $D$ stays fixed.

\paragraph{From a prescribed product to every admissible margin.}
For $n\ge m$ and $0<\rho<1$, Theorem~\ref{app:fullinv}
identifies all attainable lists with the ordered part of a
simplex in the coordinates $x_i=-\log s_i$,
\[
  0<x_1\le\cdots\le x_m,\qquad
               \sum_{i=1}^m x_i=-\log\rho .
\]
Indeed, exponentiation gives a strictly contractive positive
list with exactly the required product, and conversely every
such list maps into this set. For $m\ge2$ its last singular
value runs through
\[
                     \rho<s_m\le\rho^{1/m}.
\]
The lower endpoint is excluded because every other entry is
strictly below one. The upper bound follows from $s_m^m\le\rho$.
Given $s$ in this interval set $s_m=s$ and
$s_1=\cdots=s_{m-1}=(\rho/s)^{1/(m-1)}$. These entries are
at least $s$ and strictly below one, giving sufficiency.
For $m=1$ the only choice is $s_1=\rho$. Applying the increasing
map $\Phi$ gives another proof of the range in
Theorem~\ref{app:fixedres}, whose projection argument also
characterizes all extremizing numerators.

\textbf{The inverse theorem now gives the entire Gram spectrum below
one at fixed $\rho$.}

\begin{corollary}[Gram spectrum at a fixed determinant modulus]\label{app:fullgram}
In the notation of Theorem~\ref{app:fixedres}, prescribe $D,n,a,c$
and $0<\rho<1$. The complete possible Gram spectra below one
are the multisets
\[
 \bigcup_{j=1}^m\{\Phi(s_j)^2,\,1-\Phi(s_j)^2\}
           \ \cup\ \{a^2\text{ repeated } n-m \text{ times}\},
 \qquad 1>s_1\ge\cdots\ge s_m>0,\quad\prod_j s_j=\rho ,
\]
where unions count multiplicities. Equivalently, for the
principal angles $\theta_j$ between $K_D$ and $K_N$ one can
prescribe all $m$ angles in $(0,\pi/2)$ subject only to
$\prod_j\sin\theta_j=\rho$.
\end{corollary}
\begin{proof}
The projection planes in Theorem~\ref{app:fixedres} give these
pairs and $n-m$ additional values. They exhaust the spectrum
below one because the Gram operator preserves the finite-dimensional
space $K_D+K_N$ and equals the identity on its orthogonal complement.
The cosines of the
principal angles are the singular values of $P_{K_N}|_{K_D}$,
so the sines are the singular values of $T_D(N)$ as a
multiset. Theorem~\ref{app:fullinv} gives the converse with both
degrees and $D$ fixed.
\end{proof}

\begin{example}[Even the margin and determinant together can miss a loss]\label{app:marginloss}
Fix any $D$ of degree three and $n\ge3$. The lists
\[
 \left(\tfrac12,\tfrac12,\tfrac18\right)
 \quad\text{and}\quad
 \left(\tfrac34,\tfrac13,\tfrac18\right)
\]
have equal product $1/32$ and equal minimum $1/8$.
Both occur for this same $D$ and $n$. Thus the normalized
Gram determinant and the best feedback margin agree, while
the other principal angles and the associated Gram pairs
differ. The normalized determinant is
$a^{2n}c^6/1024$ and the margin is $\Phi(1/8)$.
\end{example}

For two prescribed levels $w_1>w_2$ with multiplicities
$\ell_1,\ell_2$, a direct realization uses the divisor
of degree $\ell_2$ of the shifted product on
page~\pageref{app:chain} followed by the strict Schur lift.
For more levels the homotopy proves existence. It supplies
no conditioning bound for numerical continuation.

\subsubsection{A Hankel operator with prescribed kernel}
\begin{corollary}\label{app:kerinv}
Let $D$ be a finite Blaschke product of degree $m\ge1$.
Given $\sigma_1\ge\cdots\ge\sigma_m>0$, there is a bounded
Hankel operator from $H^2$ to $H^2_-$ with kernel exactly
$DH^2$ and nonzero singular values $\sigma_j$. For any
$C>\sigma_1$ and any $n\ge m$ it can be taken to be
$H_{C\bar D N}$ with $\deg N=n$. The strictly negative part of the symbol has exactly the
prescribed pole divisor.
\end{corollary}
\begin{proof}
Apply Theorem~\ref{app:fullinv} to $s_j=\sigma_j/C$. The Hankel
operator kills $DH^2$. On $K_D$ its action is
$C\bar D\,T_D(N)$, since $\bar D K_D\subset H^2_-$.
This has trivial kernel. On the circle $\bar D N=N/D$.
Its principal parts in $\D$ have precisely the prescribed
poles and orders since $D,N$ are disjoint. The analytic
remainder contributes nothing to the Hankel operator.
\end{proof}

\begin{remark}[The converse reduction]\label{app:conversehankel}
For clarity, let $H$ be a bounded Hankel operator killing
$DH^2$. Write $h=H1\in H^2_-$. The Hankel relation gives
$Hy=P_-(hy)$ on polynomials and on rational functions
analytic past the closed disk by uniform approximation.
Thus $Dh$ is analytic and $f=Dh\in K_D$, since
$\langle Dh,Dv\rangle=\langle h,v\rangle=0$ for $v\in H^2$.
The finite model space consists of bounded rational functions.
Hence $H=H_{\bar D f}$ on all inputs by density and the
compression has norm $\|H\|$. If $\ker H=DH^2$, its compression
is invertible. This identifies the pole data without ambiguity.
Indeed a missing pole order in $f/D$ would give a strictly
smaller Blaschke divisor whose ideal is also killed.

For $\|H\|<1$ the possible degrees of finite Blaschke products
$N$ satisfying $H=H_{\bar D N}$ are \emph{exactly} $n\ge m$,
where $m=\deg D$. This assertion requires only $H(DH^2)=0$.
Indeed Sarason's interpolation theorem \cite[Theorem~1]{Sarason}
gives an analytic symbol of norm $\|T_D(f)\|=\|H\|$ with the
same compression. The Schur lift gives $N$ of each degree
$n\ge m$ with $T_D(N)=T_D(f)$. Both Hankel operators kill
$DH^2$, and on $K_D$ their common action is multiplication
by $\bar D$ after this compression. Conversely, if $n<m$,
Lemma~\ref{app:exchange} forces a singular value one for
$T_D(N)$, contradicting $\|H\|<1$. Equality of the kernel
with $DH^2$ is needed for disjoint zeros. Thus the
prescribed-kernel and strictly contractive positive-list
problems are equivalent after scaling and interpolation.
\end{remark}

\subsubsection{Two concrete realizations}\label{app:concrete}

\begin{example}[A coupled example with three different target values]\label{app:threevalues}
Take $D=z(z^2+7/8)/(1+7z^2/8)$ and prescribe
$(3/4,1/2,1/4)$. Here $(q_1,q_2)=(2/3,1/2)$.
A solution of \eqref{app:chain} is
\[
 V_2=z,\qquad V_1=\frac{z^2+1/2}{1+z^2/2},\qquad
 D=z\,\frac{2/3+V_1}{1+(2/3)V_1}.
\]
Indeed $V_1(0)=1/2$ and $D-(2/3)z$ is divisible by $V_1$.
For a completely explicit inner lift set
\[
 L=\frac{88z^2+38z+49}{88+38z+49z^2},\qquad
 N=\frac{3/8+z L}{1+(3/8)zL}.
\]
The two roots of the numerator of $L$ are conjugate of
modulus $\sqrt{49/88}$, so $N$ has degree three. At zero
$N=3/8$. Where $z^2=-7/8$ one has $L=16z/19$, and hence
$N=-1/2$. These are exactly the values of $(3/4)V_1$ at
the three simple zeros of $D$. Thus $T_D(N)$ has the
specified singular list and determinant modulus $3/32$.
An independent verification appears in
Appendix~\ref{appx:applications}.
\end{example}

\begin{example}[The triangular Toeplitz case]\label{app:triangular}
For $D=z^m$ the compression is the lower triangular Toeplitz
matrix of the first $m$ Taylor coefficients of $N$. After
scaling, Theorem~\ref{app:fullinv} therefore realizes every
positive list by such a complex matrix. Reversing the rows
gives a Hankel matrix with a zero triangle and the same
singular values. For instance with $m=3$ lift $f=(1+z)/3$.
The compression is $(I+S)/3$ for the truncated lower shift
$S$, and its singular values are $2\cos(j\pi/7)/3$,
$j=1,2,3$. Indeed $(I+S)^*(I+S)$ has diagonal $2,2,1$
and off-diagonal ones. Substitution of
$x_l=\sin(2lj\pi/7)$ gives the three eigenvalues
$2+2\cos(2j\pi/7)$ using $x_0=0$ and $x_4=-x_3$.
Every unimodular constant used as the final Schur remainder
gives degree three. Indeed the three Schur parameters are
strictly inside the disk since the compression has norm at most
$2/3$. Each inverse step multiplies by $z$ and then applies a
disk automorphism, so it increases the degree by one, irrespective
of the terminal phase.
\end{example}

\subsubsection{Arbitrary degrees and a prescribed common divisor}

The endpoints $0$ and $1$ in the singular list have separate
meanings. A common zero imposes a kernel condition, whereas
a shortage of numerator zeros forces isometric directions.

\begin{theorem}[All singular lists with a prescribed gcd]\label{app:closedlist}
Fix a finite Blaschke product $D$ of degree $m\ge1$, an integer
$n\ge0$ and an inner divisor $B$ of $D$ of degree
$r\le\min(m,n)$. Constants of modulus one have degree zero.
Put $k_0=\min(m,n)-r$. As $N$ ranges over finite Blaschke
products of degree exactly $n$ whose greatest common inner
divisor with $D$ is $B$ up to a constant phase, the possible
singular lists of $T_D(N)$ are exactly
\[
 \big(\underbrace{1,\ldots,1}_{\max(m-n,0)},\,
          s_1,\ldots,s_{k_0},\,
       \underbrace{0,\ldots,0}_{r}\big).
\]
Omit any group of length zero. If $k_0>0$, one may prescribe
arbitrarily $1>s_1\ge\cdots\ge s_{k_0}>0$.
\end{theorem}
\begin{proof}
First suppose the zeros are disjoint. The case $n\ge m$ is
Theorem~\ref{app:fullinv}. If $n=0$, a unimodular constant
gives only ones. If $0<n<m$, exchange of the inner factors
in Lemma~\ref{app:exchange} gives $m-n$ ones together with the
list of $T_N(D)$. The latter list has $n$ entries strictly
between zero and one by the necessity part of
Theorem~\ref{app:fullinv} with the roles reversed. This
proves necessity. To prove sufficiency we must keep $D$ fixed
while choosing the lower-degree factor.

Prescribe $m-n$ initial ones followed by any $n$ positive
entries strictly below one. Write the distinct levels as
$1=w_1>w_2>\cdots>w_k>0$ with multiplicities $\ell_i$, so
$\ell_1=m-n$ and $k\ge2$. Put
$d_i=m-\sum_{h=1}^i\ell_h$ for $1\le i\le k$ and
$q_i=w_{i+1}/w_i$ for $1\le i<k$.
Each $q_i$ lies strictly between zero and one. The simultaneous
divisibility construction \eqref{app:chain}--\eqref{app:homot}
in the proof of Theorem~\ref{app:fullinv} uses only these
strict ratio inequalities, the prescribed $V_0=D$ up to
phase and the decreasing degrees $m>d_1>\cdots>d_k=0$.
In particular the radius inequalities, exclusion of boundary
zeros and positive degree at the initial map hold unchanged,
including the approximation for repeated roots. We thus obtain
$V_i$ of degrees $d_i$ satisfying \eqref{app:chain}.

Starting at $T_{V_{k-1}}(1)=I$, exchange at each preceding
level appends $\ell_i$ ones to the list of
$q_i T_{V_i}(V_{i+1})$. Hence $T_D(V_1)$ has singular values
$w_j/w_1=w_j$ with multiplicities $\ell_j$. Take $N=V_1$
directly, since $d_1=n$. No interpolation at a norm-one
target is required. The determinant is nonzero, so the jet
product implies disjointness.

Finally write $D=BD_0$ and $N=BN_0$. The gcd condition is
exactly disjointness of $D_0,N_0$. Equivalently, the block
Toeplitz operator for $(D,N)$ has range $BH^2$. Indeed,
the numerator polynomials of disjoint residual factors are
coprime. Absorbing the denominator polynomials into the
coefficients of their B\'ezout identity gives a bounded right
inverse for the residual pair, as in Theorem~\ref{th:row:gap}.
If both residual factors vanish at a point of the disk, their
range misses the constant one, and the original range misses $B$. Under the orthogonal
decompositions
\[
 K_D=K_B\oplus B K_{D_0},\qquad K_N=K_B\oplus B K_{N_0},
\]
the compression of $P_{K_N}$ to $K_D$ is the identity on
$K_B$ and, after identification by multiplication by $B$,
the compression of $P_{K_{N_0}}$ to $K_{D_0}$ on the other
summand. This follows by orthogonality to $K_B$ and the
isometry of multiplication by $B$. Therefore
\[
 T_D(N)T_D(N)^*\simeq
  0_{K_B}\oplus T_{D_0}(N_0)T_{D_0}(N_0)^*
\]
by the projection identity of Lemma~\ref{app:exchange}.
The disjoint result for degrees $m-r,n-r$ proves both
directions, adding exactly $r$ zeros. If $m=r$, the reduced
space is zero and any $N_0$ of degree $n-r$ works.
\end{proof}

\begin{example}[One forced zero and one forced unit singular value]\label{app:gcdlist}
Take $D=z^3$, $n=2$ and prescribe $B=z$.
For any $0<s<1$, the choice $N=z(z-\sqrt{s})/(1-\sqrt{s}\,z)$
gives the list $(1,s,0)$. Indeed division by $z$ accounts
for one zero, and exchange for the reduced factors accounts
for one unit singular value. The remaining compression acts
on the one-dimensional space spanned by the kernel at
$\sqrt{s}$, so its singular value is $|(\sqrt{s})^2|=s$.
\end{example}

\clearpage
\subsection{Number theory}\label{riemann}
\running{3.8\quad Number theory}

Suppose the Riemann hypothesis (RH) is false. By the functional
equation, $\zeta$ has a zero to the right of the critical line.
We transfer that zero to the unit disk by a change of variable.
Squaring the resulting function $F_a$ makes even a simple zero
a multiple zero of $W=F_a^2$. The Hardy discriminant of $W$
then vanishes on every closed disk $|z|\le r<1$ containing that zero.

To obtain a contradiction it would suffice to prove that the
discriminant is nonvanishing along radii tending to one.
We show that this condition is equivalent to RH and express it
in two ways, by a finite Gram determinant and by a Toeplitz index.

Both criteria also admit proofs independent of the Hardy
resultant theory of Section~\ref{theory}. The Gram test follows
from Jensen's formula and a finite matrix estimate. The winding
test follows from the argument principle. Section~\ref{theory}
explains why both tests detect the same failure of surjectivity.

\subsubsection{The function \texorpdfstring{$W$}{W} and its Hardy discriminant}
Fix $a>1/2$ and set $s_0=\tfrac12+a$. The map
$s(z)=\tfrac12+a(1+z)/(1-z)$ takes $\D$ bijectively onto
$\re s>1/2$. With $H(s)=(s-1)\zeta(s)$ and $H(1)=1$, define
\[
 Z_a(z)=\frac{H(s(z))}{s(z)},\qquad
 F_a(z)=(1-z)^4 Z_a(z),\qquad
 W(z)=F_a(z)^2=(1-z)^8\frac{H(s(z))^2}{s(z)^2}.
\]
For $0<r<1$ put $W_r(z)=W(rz)$ and $W'_r(z)=W'(rz)$.
Both functions extend holomorphically past $\T$. By
Definitions~\ref{th:resultant:def} and~\ref{app:disclocal},
the \emph{Hardy discriminant of $W$ at radius $r$} is nonvanishing
precisely when the block Toeplitz operator
\[
 \mathsf T^{(r)}_{W,W'}:(\HH)^2\longrightarrow\HH,\qquad
 (u,v)\longmapsto W_ru+W'_rv
\]
is onto. This is equivalent to nonvanishing of the Hardy
discriminant of $W_r$, since $(W_r)'=rW'_r$ and the change
$v\mapsto rv$ is invertible. We use $W'_r$ in the Gram matrices.

\begin{proposition}[RH and the Hardy discriminant of $W$]\label{rh:Wsurjectivity}
The following are equivalent.
\begin{enumerate}
\item[(i)] The Riemann hypothesis holds.
\item[(ii)] The Hardy discriminant of $W$ is nonvanishing at every $0<r<1$.
\item[(iii)] $\mathsf T^{(r)}_{W,W'}$ is onto for every $0<r<1$.
\end{enumerate}
In (ii) and (iii) it suffices to test some sequence $r_j\uparrow1$.
\end{proposition}
\begin{proof}
A zero $\rho$ of $\zeta$ of order $m$ with $\re\rho>1/2$ gives a
zero of $F_a$ of the same order at
$b_\rho=s^{-1}(\rho)=(\rho-s_0)/(\rho-\tfrac12+a)$.
These are all the zeros of $F_a$ in $\D$, since $H(1)=1$ and
$(1-z)^4/s(z)$ never vanishes there.

Write $n_{F_a}(r)$ and $m_{F_a}(r)$ for the numbers of zeros of
$F_a$ in $|z|\le r$ counted with and without multiplicity,
respectively. Proposition~\ref{th:twodiscriminants} applied to
$F_a$ gives the closed-disk common orders
\begin{equation}\label{rh:Wcounts}
 \kappa_W^+(r)-\kappa_{F_a}^+(r)=n_{F_a}(r),\qquad
 \kappa_W^+(r)=2n_{F_a}(r)-m_{F_a}(r).
\end{equation}
Indeed, $W$ and $W'$ have orders $2m$ and $2m-1$ at $b_\rho$.
Thus $\kappa_W^+(r)=0$ exactly when $n_{F_a}(r)=0$.
By \eqref{th:dilated:test} the operator is onto exactly when
this count is zero. The count includes zeros on the circle.
Any sequence $r_j\uparrow1$ detects every interior zero.
The functional equation now gives the equivalence with (i).
\end{proof}

\subsubsection{The Gram determinant criterion}
Both tests use the logarithmic derivative
\begin{equation}\label{rh:Wlog}
 D_a(z):=\frac{W'(z)}{W(z)}
 =-\frac{8}{1-z}+\frac{4a}{(1-z)^2}
 \left(\frac{\zeta'(s)}{\zeta(s)}+\frac1{s-1}-\frac1s\right)_{s=s(z)} .
\end{equation}
The first two terms in parentheses combine to $H'/H$, regular
at $s=1$. Since $s_0>1$, $W(0)=(H(s_0)/s_0)^2\ne0$.
Expanding $s(z)-s_0=2az/(1-z)$ gives the Taylor coefficients
$c_k=[z^k]D_a(z)$ at zero,
\[
 c_k=-8+4a\sum_{j=0}^k\binom{k+1}{j+1}\frac{(2a)^j}{j!}
 \left[\frac{\mathrm d^j}{\mathrm ds^j}
    \left(\frac{H'(s)}{H(s)}-\frac1s\right)\right]_{s=s_0}.
\]
For $0<t<1$ and $N\ge1$ let $L_{N,t}$ be the lower triangular
matrix with entries $t^{i-j}c_{i-j}$ for $0\le j\le i<N$.
With normalized arc measure $m_{\T}$ define
\[
 I_a(t)=\int_{\T}\log\left(
  \left|\frac{H(s(t\xi))}{H(s_0)}\right|^4
  \bigl(1+|D_a(t\xi)|^2\bigr)\right)\dd m_{\T}(\xi).
\]
The integral is unchanged if the integrand is assigned any
finite value at each of its finitely many singular points on
the circle. Locally the logarithm of the squared norm is a
multiple of $\log|\theta-\theta_0|$ plus a bounded term,
by factoring out the common vanishing order.
For the pair $W_t,W'_t$ we shall use the explicit normalization
\begin{equation}\label{rh:Wgram}
 E_N(t):=e^{-NI_a(t)}\det(I_N+L_{N,t}L_{N,t}^*).
\end{equation}

\begin{theorem}[Gram determinant criterion]\label{rh:joined:finite}
RH holds if and only if for every $0<r<1$ there exist
$t\in(r,1)$ and an integer $N\ge1$ such that
\begin{equation}\label{rh:joined:threshold}
 \frac1N\log\det(I_N+L_{N,t}L_{N,t}^*)>
             I_a(t)-2\log(t/r).
\end{equation}
\end{theorem}
\begin{proof}[Proof via the Hardy discriminant]
Since $W'_t(z)=W_t(z)D_a(tz)$ near zero, truncated multiplication
in \eqref{th:row:gram} gives, even if $D_a$ has poles inside $|z|<t$,
\[
 G_N(W_t,W'_t)=T_N(W_t)(I_N+L_{N,t}L_{N,t}^*)T_N(W_t)^* .
\]
The triangular factors contribute $|W(0)|^{2N}$ to the determinant.
Almost everywhere on $\T$,
\[
 \frac{|W_t(\xi)|^2+|W'_t(\xi)|^2}{|W(0)|^2}
 =|1-t\xi|^{16}\left|\frac{s_0}{s(t\xi)}\right|^4
  \left|\frac{H(s(t\xi))}{H(s_0)}\right|^4
  (1+|D_a(t\xi)|^2).
\]
The first two factors have logarithmic mean zero by harmonicity.
If $F_a$ has a zero at $t\xi_0=te^{i\theta_0}$ of multiplicity
$m$, then $te^{i\theta}-t\xi_0$ has a simple zero at $\theta_0$.
The two squared moduli on the left have respective orders $4m$
and $4m-2$ there. After factoring out
$|\theta-\theta_0|^{4m-2}$ the remaining continuous factor
is positive at $\theta_0$. Thus the logarithm is integrable.
Equivalently, one can integrate the logarithm of the left side
directly and use the identity almost everywhere. The normalization in
Proposition~\ref{th:bridge:rate} cancels $|W(0)|^{2N}$ and gives
$\EE_N(W_t,W'_t)=E_N(t)$. The stated inequality is precisely
$E_N(t)>(r/t)^{2N}$. By Theorem~\ref{th:onefinite}, such $t,N$
exist exactly when the Hardy discriminant of $W$ is nonvanishing
at $r$. Proposition~\ref{rh:Wsurjectivity} concludes the proof.
\end{proof}

Matiyasevich \cite[\S\S12--14]{Matiyasevich2007} uses limits of
ratios of consecutive shifted Toeplitz determinants. Bagchi
\cite[Theorem~1 and p.~146]{Bagchi2006} expresses a squared
approximation distance as a ratio of Gram determinants and
requires this distance to tend to zero. Theorem~\ref{rh:joined:finite}
tests each prescribed disk $|z|\le r$ by a single finite determinant
and the boundary integral $I_a(t)$ at some larger radius $t<1$.
All three criteria are equivalent to RH.

\begin{proof}[Alternative proof of Theorem~\ref{rh:joined:finite} via Jensen's formula]
Fix $0<r<1$. We prove directly that \eqref{rh:joined:threshold}
holds for some $t\in(r,1)$ and $N\ge1$ exactly when $F_a$ has
no zero in $|z|\le r$. For $0<t<1$ put
\[
 \begin{aligned}
 J_a(t)&=\int_\T\log\left|\frac{Z_a(t\xi)}{Z_a(0)}\right|\dd m_\T(\xi)
       =\sum_{|b_\rho|<t}(\ord_\rho\zeta)\log\frac t{|b_\rho|},\\
 B_N(t)&=I_a(t)-\frac1N\log\det(I_N+L_{N,t}L_{N,t}^*).
 \end{aligned}
\]
The sum runs over the distinct zeros to the right of the critical
line with $|b_\rho|<t$. Jensen's formula gives the equality, also
when a zero lies on the circle, since its contribution is zero.
Replacing $Z_a$ by $F_a$ leaves $J_a(t)$ unchanged because
$\log|1-t\xi|$ has mean zero. We shall prove
\[
 B_N(t)\ge 2J_a(t)\quad(N\ge1),\qquad
 B_N(t)\longrightarrow0\quad\text{if $F_a$ has no zero in $|z|\le t$}.
\]

\emph{Scalar normalization.}
Put $X(z)=F_a(tz)$, $U(z)=F_a'(tz)$ and $S=|X|^2+4|U|^2$ on $\T$.
Then $D_a(tz)=2U(z)/X(z)$ near zero and
$S=|X|^2(1+|D_a(t\,\cdot)|^2)$ almost everywhere on $\T$.
The mean of $\log|s(t\xi)/s_0|$ is zero by harmonicity. Hence
\[
 I_a(t)=2J_a(t)+\int_\T\log S\dd m_\T-2\log|X(0)|.
\]
For $\varepsilon>0$ choose a holomorphic zero-free $q$ with
$|q|^2=S+\varepsilon$ on $\T$. Explicitly, extend
$\tfrac12\log(S+\varepsilon)$ harmonically to $\D$, add $i$ times
a harmonic conjugate and exponentiate. The boundary data are smooth,
and $2\log|q(0)|=\int_\T\log(S+\varepsilon)\dd m_\T$.

Set $u=X/q$, $v=2U/q$. Write $T_N(h)$ for multiplication by
the Taylor series of $h$ modulo $z^N$ in the monomial basis.
For $A=T_N(u)$ and $C=T_N(v)$ we have $C=AL_{N,t}$, since
$v=uD_a(t\,\cdot)$ near zero. Thus
\[
 G=AA^*+CC^*=A(I_N+L_{N,t}L_{N,t}^*)A^*,\qquad \det A=u(0)^N .
\]
Taking determinants and using the mean value at zero gives
\[
 B_N(t)=2J_a(t)+\int_\T\log\frac{S}{S+\varepsilon}\dd m_\T
                  -\frac1N\log\det G .
\]

\emph{Lower bound.}
For polynomials $p,h$ of degree below $N$, Parseval's identity
and $|u|^2+|v|^2\le1$ give
\[
 \sum_{j=0}^{N-1}|[z^j](up+vh)|^2
 \le\int_\T |up+vh|^2\dd m_\T
 \le\int_\T(|p|^2+|h|^2)\dd m_\T .
\]
Hence $[A\ C]$ is a contraction. Since $A$ is invertible,
$0<G\le I_N$ and $-\log\det G\ge0$. Drop this nonnegative
term and let $\varepsilon\downarrow0$. The integral tends to
zero by dominated convergence, since $\log S$ is integrable
even at the isolated boundary zeros of finite order.
This proves $B_N(t)\ge 2J_a(t)$.

\emph{Zero-free case.}
If $X$ has no zero on $\overline\D$, take $\varepsilon=0$
throughout. Then $J_a(t)=0$ and $|u|^2+|v|^2=1$ on $\T$.
Since $A^{-1}=T_N(1/u)$ has norm at most $\|1/u\|_\infty$,
we have $cI_N\le AA^*\le G\le I_N$ with
$c=\|1/u\|_\infty^{-2}>0$ independent of $N$. Summing the
squared entries along the diagonals gives
\[
 \frac{\tr G}{N}=\sum_{k=0}^{N-1}(1-k/N)(|u_k|^2+|v_k|^2)
 \longrightarrow 1
\]
by Parseval and dominated convergence, where $u_k,v_k$ are
the Taylor coefficients. Applying $-\log x\le(1-x)/c$ on
$[c,1]$ to the eigenvalues of $G$ yields
\[
 0\le B_N(t)=-\frac1N\log\det G
 \le\frac{1-\tr G/N}{c}\longrightarrow0 .
\]

A zero in $|z|\le r$ contributes at least $\log(t/r)$ to
$J_a(t)$ for every $t>r$, even if it lies on $|z|=r$.
This rules out the strict inequality $B_N(t)<2\log(t/r)$
in \eqref{rh:joined:threshold}. Conversely, if $F_a$ has no
zero in $|z|\le r$, choose $t>r$ close enough that it remains
zero-free in $|z|\le t$. Then $B_N(t)\to0<2\log(t/r)$,
so \eqref{rh:joined:threshold} holds for all sufficiently large $N$.
Thus the test at $r$ is equivalent to $J_a(t)=0$ for some
$t\in(r,1)$. Requiring it for every $r$ excludes precisely the
zeros of $\zeta$ in $\re s>1/2$, which is equivalent to RH by
the functional equation.
\end{proof}

The factor $2J_a(t)$ in the lower bound also has a direct
interpretation in Section~\ref{theory}. In the notation of the
alternative proof, $(W_t,W'_t)=X(X,2U)$. Applying \eqref{rh:factor}
as in Proposition~\ref{th:twodiscriminants}, with differentiation
before dilation, gives
\[
 E_N(t)=e^{-2N J_a(t)}\,\E_N(X,2U).
\]

\subsubsection{The Toeplitz index criterion}
Completing the square in $|s-s_0|<r|s-\tfrac12+a|$ gives
\[
 \Omega_r=s(r\D)=\{s:|s-v_r|<R_r\},\qquad
 v_r=\tfrac12+a\frac{1+r^2}{1-r^2},\quad R_r=\frac{2ar}{1-r^2}.
\]
Call $r$ regular if $H$ has no zero on $\partial\Omega_r$.
At such a radius let $T(\Phi_r)$ be the square completion of
$\mathsf T^{(r)}_{W,W'}$ from Proposition~\ref{th:row:index}.
The block Toeplitz index theorem (Theorem~\ref{th:row:blockindex}) gives
\begin{equation}\label{plan:wind}
 \kappa_W(r):=\operatorname{wind}(\det\Phi_r,0)=-\ind T(\Phi_r).
\end{equation}
With positive orientation put
\[
 M_j(r)=\frac1{4\pi i}\int_{|z|=r} z^jD_a(z)\dd z\qquad(j\ge0).
\]

\begin{theorem}[Toeplitz index criterion]\label{rh:new:index}
RH holds if and only if the winding number $\kappa_W(r)$
vanishes at every regular radius $r$. In terms of $\zeta$, this condition is
\begin{equation}\label{rh:Wcontour}
 \frac1{2\pi i}\int_{|s-v_r|=R_r}
    \left(\frac{\zeta'(s)}{\zeta(s)}+\frac1{s-1}\right)\dd s=0
    \qquad\text{for every regular }r .
\end{equation}
\end{theorem}
\begin{proof}
On a regular circle Corollary~\ref{th:row:windtest} identifies
$\kappa_W(r)$ with $\kappa_W^+(r)$ and likewise for $F_a$.
Changing variables in $M_0(r)$ using \eqref{rh:Wlog} gives
\[
 M_0(r)=\frac1{2\pi i}\int_{\partial\Omega_r}\frac{H'(s)}{H(s)}\dd s
       =n_{F_a}(r)=\kappa_W(r)-\kappa_{F_a}(r).
\]
Here $1-z$ and $s(z)$ have zero winding. The second equality is
the argument principle and the last is \eqref{rh:Wcounts}.
At $s=1$ the integrand in \eqref{rh:Wcontour} is understood by
continuation. Thus the integral counts a zero of order $m$ with
weight $m$, whereas $\kappa_W(r)$ counts it with weight $2m-1$.

More explicitly, put $n=M_0(r)$. Taking residues at the distinct
zeros $\rho$ in $\Omega_r$ gives
\[
 M_j(r)=\sum_\rho(\ord_\rho\zeta)b_\rho^j,\qquad
 \kappa_W(r)=2n-\rank[M_{j+k}(r)]_{0\le j,k<n}.
\]
Indeed, the matrix factors as $V\diag(\ord_\rho\zeta)V^t$ with
$V_{j\rho}=b_\rho^j$. The Vandermonde matrix has full column
rank, so the rank of the product is $m_{F_a}(r)$. For $n=0$
the rank is zero. Now apply \eqref{rh:Wcounts}.

In particular, $n\le\kappa_W(r)\le2n$. Hence \eqref{rh:Wcontour}
is equivalent to nonvanishing of the Hardy discriminant at every
regular radius. The zeros of $F_a$ are isolated, so regular radii
tending to one exist. Proposition~\ref{rh:Wsurjectivity} proves
both implications.
\end{proof}

\begin{proof}[Alternative proof of Theorem~\ref{rh:new:index} by the argument principle]
Fix a regular radius $r$. The integrand in \eqref{rh:Wcontour}
is $H'/H$, regular at $1$. Thus the integral counts the zeros of
$F_a$ in $|z|<r$ with multiplicity. We can check the winding
number directly from the symbol, without using a theorem about
Hardy resultants.

Write $x=W_r$, $y=W'_r$. For each distinct zero $b$ of $F_a$
in $|z|<r$ put $m_b=\ord_b F_a$. At $b/r$ the orders of $x$ and $y$
are $2m_b$ and $2m_b-1$, respectively. Form the finite Blaschke product
\[
 B(z)=\prod_{|b|<r}
 \left(\frac{z-b/r}{1-\overline{b/r}\,z}\right)^{2m_b-1},
 \qquad P=x/B,\quad R=y/B .
\]
Choose $Q$ holomorphic and zero-free on the closed disk with
$|Q|^2=|x|^2+|y|^2$ on $\T$ and $Q(0)>0$, by the harmonic
extension used above. The boundary data are positive and real
analytic. The symbol in \eqref{plan:wind} satisfies
\[
 \Phi_r=\begin{bmatrix}x&y\\
            -\overline{R/Q}&\overline{P/Q}\end{bmatrix},
 \qquad
 \det\Phi_r=B\,\frac{|P|^2+|R|^2}{\overline Q}=BQ
 \quad\text{on }\T .
\]
The argument principle gives
$\kappa_W(r)=\sum_{|b|<r}(2m_b-1)$, whereas the contour integral
is $\sum_{|b|<r}m_b$. Both vanish exactly when the disk has
no zero of $F_a$. Since the exceptional radii form a locally
finite set in $(0,1)$, we can take regular radii tending to one.
Thus vanishing at all regular radii excludes precisely the zeros
of $\zeta$ in $\re s>1/2$. The functional equation proves the
equivalence with RH.
\end{proof}

\subsubsection{Relation to the finite-radius Jensen criterion}
Theorem~\ref{rh:new:index} gives no new criterion for RH.
The Toeplitz index test recovers the author's Jensen criterion
\cite[Theorems~3.2 and~5.3]{Jensen}. For $1/2<a<5/2$ the function
$J_a$ in the alternative proof of Theorem~\ref{rh:joined:finite}
is precisely the defect $D_a$ in \cite[(5.2), (5.9) and (6.5)]{Jensen}.
There $G_a=Z_a$ and $\varphi_a=1-s$, so $1-\rho$ has coordinate
$b_\rho$. Reflection preserves the multiplicity because the
functional equation relates the two germs by a holomorphic
nonvanishing factor at a nontrivial zero, and $s\mapsto1-s$
has derivative $-1$. For the vanishing test alone only
correspondence of the zero sets is needed. At regular radii,
differentiation of the Jensen sum gives the counting formula
of \cite[Corollary~3.3 and Remark~5.4]{Jensen},
\[
 M_0(r)=rJ_a'(r),\qquad
 \kappa_W(r)=0\iff M_0(r)=0\iff J_a(r)=0.
\]
The last equivalence uses positivity of each term in the sum.
The Gram test also follows from this finite-radius approach
once one proves the matrix estimates above. Neither derivation
establishes that the required condition holds for all radii.

\clearpage

\subsection{Literature and attribution}\label{app:review}
\running{\thesubsection\quad Literature and attribution}

Three distinctions matter for the scope of our conclusions.
A common zero is a qualitative obstruction. A positive Gram
lower bound is a uniform assertion, sensitive to infinity.
An inverse theorem imposes additional constraints on what
may be held fixed while varying that bound.

For each field we separate the classical input from the conclusion
obtained here by applying the block Toeplitz operator, its Gram operator or a
compressed multiplication determinant.

\begin{center}\small
\renewcommand{\arraystretch}{1.22}
\begin{tabular}{@{}L{.235\linewidth}L{.32\linewidth}L{.37\linewidth}@{}}
\toprule
Topic & Precedent or direct consequence & Specific result examined here\\
\midrule
Block Toeplitz operator and finite sections &
Toeplitz corona bounds and monotone finite approximations &
The explicit $H^2$ tail test on a prescribed subdisk,
Theorem~\ref{app:finite}\\
Jordan structure &
Generic removal of long blocks by low-rank perturbations &
Successive defects recover the block lengths at an isolated
eigenvalue for unrestricted generic probes\\
Root collisions &
Fourth power from squaring the classical discriminant &
Outer-factor coefficient \eqref{app:leadingvalue}, relative
bounds at unequal rates in Theorem~\ref{app:multi}, metric ratio in
Corollary~\ref{app:metricratio}\\
Damped wave &
Multiplicity, eventual simplicity, critical splitting,
Mathieu shifts &
Global block Toeplitz operator, finite simplicity test, quotient proof of
splitting and Gram laws\\
Heat equation &
Minimum observation time, interpolation criteria and
Cauchy inverses &
Leading constant in \eqref{app:sharpCost}, individual
endpoint test \eqref{app:inc} and explicit cost
\eqref{app:envelopecost}\\
Inverse experiment &
Interlacing and rank-one perturbations &
Range of the gap data and exact cost recovery at known
coupling, \eqref{app:recoverz} and Corollary~\ref{app:gaprange}\\
Scattering &
Logarithmic strings, multiple poles and inverse B\'ezoutians &
Edge-data test, eventual coincidence in Theorem~\ref{app:closedtail},
normalized bounds \eqref{app:prodcluster}--\eqref{app:clustererror}\\
Control &
Corona and Hankel characterizations, angle identities &
Sharp complex range at fixed determinant modulus and individual
cancellation constants\\
Inverse singular values &
Exchange, interpolation and partial fixed-pole synthesis &
Fixed kernel divisor, Theorem~\ref{app:fullinv}, and all
degrees with fixed gcd, Theorem~\ref{app:closedlist}\\
Riemann hypothesis &
Finite-radius Jensen criterion \cite{Jensen} &
Derivation from the Hardy discriminant of a squared zeta function
in \S\ref{riemann}\\
\bottomrule
\end{tabular}
\end{center}

We distinguish alternative proofs from statements for which
we found no direct match. Of special interest are the relative
cluster estimates, the heat-cost equivalent and the simultaneous
divisibility problem of \S\ref{app:realization}. The following
comparisons delimit those claims. Absence of a match in the
sources examined cannot establish priority.

\subsubsection{Local estimates and the damped wave equation}
\paragraph{Fourth powers and constants.}
Let $p=c\prod_{i=1}^n(z-a_i)$, $c\ne0$, $n\ge2$.
Use the coefficient matrix $S$ of $(v,u)\mapsto vp'+up$,
where $\deg v<n$, $\deg u<n-1$, with increasing powers in
each block. Writing $p=gP$, $p'=gQ$ for the monic greatest
common divisor $g$ gives the kernel
$(v,u)=(hP,-hQ)$, $\deg h<\deg g$, by coprimality. Thus the
nullity is $\deg g$. For distinct roots, replace the first
$n$ output coordinates by evaluations at the roots, retaining
the high coefficients. The change has Vandermonde determinant.
The new matrix is block lower triangular with upper left block
$\diag(p'(a_i))$ times the same Vandermonde matrix. The lower
right block is triangular with diagonal $c$. Cancelling the
Vandermonde determinant gives
\[
 |\det S|=|c|^{n-1}\prod_i |p'(a_i)|
         =|c|^{2n-1}\prod_{i<j}|a_j-a_i|^2 .
\]

Suppose $c\to c_0\ne0$ and the labelled roots converge from
distinct configurations to $a_i^0$, with just one pair $r<s$
coinciding in the limit. Write $S_0$ for the limiting matrix
and $\delta=|a_s-a_r|$. The limiting nullity is one, so
$\operatorname{adj} S_0\ne0$ by the minor criterion.
Since $\sigma_{\min}(S)=1/\|S^{-1}\|$ in Euclidean operator norm,
continuity of the entries and of the adjugate gives
\[
 \frac{\sigma_{\min}(S)}{\delta^2}\longrightarrow
 \frac{|c_0|^{2n-1}}{\|\operatorname{adj} S_0\|}
 \prod_{\substack{i<j\\(i,j)\ne(r,s)}}|a_j^0-a_i^0|^2>0.
\]
Squaring gives the fourth-power law with the square of this
constant for the finite Sylvester matrix. This argument
does not determine the constant for the infinite
block Toeplitz operator or justify exchanging the collision and finite-section
limits. Compare the polynomial B\'ezout bounds of
\cite[Theorem 1.5]{FHRT1} and \cite[Theorems 2.10 and 6.3]{FHRT2}.
Projection methods in singular-value perturbation theory are
classical \cite[Result 4.2]{Soderstrom}. The Hardy kernel
column in Theorem~\ref{app:multi} evaluates the projection by the
outer factor. The relative form comparison survives unequal
rates and exact unsplit zeros. Corollary~\ref{app:metricratio}
adds the determinant ratio for analytic continuation past
the circle.

\paragraph{Finite sections and Jordan probes.}
Wahls, Boche and Pohl \cite[Theorem 7]{WahlsBochePohl2009} and Wahls and
Boche \cite[Theorem 2]{WB} relate finite Toeplitz singular
values to bounded analytic right inverses. Theorem~\ref{app:finite}
uses only a coefficient norm bound and one strict inequality
on a compact subdisk. The independent localization in
Proposition~\ref{app:cut} is essential for the string. At an eigenvalue with $g$ Jordan blocks, a generic matrix
perturbation of rank $p\le g$ leaves the $g-p$ smallest blocks there
\cite[Theorem~3.1 and Concluding Theorem, pp.~504--505]{Moro}.
Theorem~\ref{app:blocks} uses Riesz projections and recovers the block
lengths by comparing Hardy defects. The generic selection of long
chains is the classical input. Our formulation uses two scalar
functions for each probe and applies to closed operators with
finite-rank spectral localization.

\paragraph{The characteristic function.}
Cox and Zuazua \cite[Theorems~3.1(ii) and 5.3]{CZ} identify algebraic multiplicity
with the vanishing order and isolate the high modes for damping of
bounded variation. For Pronska's pencil
\cite[journal version, (16), p.~45 and Theorem~2,
arXiv version, (5.1), ensuing simplicity argument and Theorem~5.1,
pp.~11--12]{Pronska} put
$x=\pi t$, $v(t)=y(\pi t)/\pi$, $\zeta=-i\pi\lambda$ and
$p(t)=i\pi c(\pi t)$. Then
\[
 -v''+2\zeta p v=\zeta^2 v,\qquad
 \zeta v(1)=-i\lambda y(\pi,\lambda).
\]
Indeed the absolutely continuous representatives of $y,y'$
give $v'(t)=y'(\pi t)$ and $v''(t)=\pi y''(\pi t)$ almost
everywhere by the chain rule. The exceptional sets remain null
under the linear change of variables. Substitution of
$y''=(\lambda^2+2\lambda c)y$
gives the first identity. The endpoint formula follows by evaluation.
Here $\zeta v(1)$ is the Dirac characteristic entry.
The original pencil uses the quotient by $\zeta$. Multiplication
of the Dirac entry by $2i e^{\pi\lambda}$ gives $H$, including
the auxiliary zero. For a separate criterion relating separation of entire-function
zeros to lower bounds on the first nonvanishing derivatives, under
strip and growth hypotheses, see \cite[Theorem~3, pp.~969--970]{XG}. We use
the resulting high-frequency structure to construct a
weighted block Toeplitz operator and an explicit finite test.

\paragraph{Critical damping.}
Cox and Overton \cite[pp.~1358--1361]{Cox} use traces of
the spectral projection and reduced resolvent, then vector
Puiseux series. In Theorem~\ref{app:transition} the signed
quotient detects the side of the transition and the squared
gap of the block Toeplitz operator measures its distance in the damping parameter.
Proposition~\ref{app:CO} uses the quotient by $S_x$ for the
critical point and the quotient by $S$ for the monic quadratic.
The quotient calculation and the independent contour calculation
are alternative proofs of the perturbation formulas of Cox and
Overton, with the mixed index in the tangent case. We read the
index in the printed (3.7) as an apparent typographical error,
as explained by the cosine test following Proposition~\ref{app:CO}. The second-order curve follows from
their data by canceling $4C_q\varepsilon^2$ with the first
order effect of a constant damping shift. Fourth-order tuning uses classical Mathieu series \cite[\S\S28.4, 28.6]{DLMF}. Neither this
calculation nor the fixed-line minimum settles optimization
over all damping profiles.

\subsubsection{Heat observation and two spectra}
\paragraph{Threshold and endpoint.}
The time threshold comes from Dolecki \cite[Theorem~1 and Corollary~1, p.~292]{Dolecki} and
is equivalently expressed by the strict-time series test
in \cite[Theorem~4, p.~5]{Letrouit}. Hardy and Littlewood \cite[p.~86, (2.1)--(2.3)]{HL} use the following
series identity to compare radii of convergence. See also the survey
\cite{Lub}. We use it formally to compare quadratic growth rates
in \eqref{app:sud}, even when the radii vanish. For irrational $a$, set $q=e^{2\pi i a}$.
Both sides of
\[
 1+\sum_{n\ge1}\frac{z^n}{\prod_{j=1}^n(1-q^j)}
   =\exp\left(\sum_{n\ge1}\frac{z^n}{n(1-q^n)}\right)
\]
have constant term one and satisfy $F(qz)=(1-z)F(z)$.
Here is a coefficient proof that also controls growth without
assuming convergence. Write $F_n$ for the left coefficients
and $B_n=1/(n(1-q^n))$ for $n>0$, $B_0=0$.
The formal identity $F=\exp B$ is characterized by $F_0=1$
and $F'=B'F$, or equivalently
\[
 nF_n=\sum_{i=0}^{n-1}\frac{F_i}{1-q^{n-i}} .
\]
Indeed $(1-q^n)F_n=F_{n-1}$ for $n>0$.
To pass from $n$ to $n+1$, multiply the proposed right side
by $1-q^{n+1}$ and split this factor as
$(1-q^i)+q^i(1-q^{n+1-i})$. The two sums become $nF_n$ by
induction and $\sum_{i=0}^n q^i F_i=F_n$ by telescoping.
This proves the recurrence from the empty sum at $n=0$, since
$1-q^{n+1}\ne0$.

For $A>0$ and $L\ge0$, a bound $A^n e^{Ln^2}$ in positive
degrees for either sequence transfers to the other with $2A$
in place of $A$. In the forward direction divide the coefficient
equation by $n$ and use $(n-i)/n\le1$. In the reverse direction
isolate the term $B_n$ and use the same inequality.
In both cases the majorant at degree $n$ is bounded inductively
by $A^n e^{Ln^2}\sum_{i=0}^{n-1}2^i$, since
$i^2+(n-i)^2\le n^2$.

Now $|1-q^n|=2|\sin(\pi n a)|$. In particular these factors
are nonzero for irrational $a$. Taking absolute values before
taking logarithms yields the exact identities
$\log|F_n|=\sum_{j=1}^n L_j-n\log2$ and
$|B_n|=e^{L_n}/(2n)$. The inequality $\ge$ in \eqref{app:sud}
uses $L_j\ge0$ and settles the infinite case. For a finite
right-hand limsup take $L$ strictly above it. The bound for
$B_n$ holds after enlarging $A$ to cover the initial terms.
The forward bound for $F_n$ gives a left-hand limsup at most
$L$. Let $L$ decrease to the right-hand limsup.

Ben Belgacem and Kaber \cite{BBK1} use Cauchy inversion and obtain
the hyperbolic factor. For an $L^2$ observation profile they compare the finite and infinite
time Gramians and invert the Cauchy matrix explicitly
\cite[author manuscript, Lemma~2.4 and (8)--(10)]{BBK2}.
Their Theorem~3.2 concerns times strictly above a threshold.
The point sensor and the critical time require separate arguments.
For interval norm equivalence on exponential spans under spectral
hypotheses see \cite[Propositions~2.9--2.10, p.~739]{BBM}.

Jacob and Partington \cite[author manuscript, proof of Theorem~2.1]{JP}
express diagonal null controllability as weighted interpolation
after the Laplace transform. For the finite-time model-space
formulation see \cite{JPP}.
The following calculation compares measures. We prove the
finite-time point observation inequality separately in
\S\ref{app:endpt}, since point evaluation at time zero is
unbounded on the state space. For example, take continuous
triangular peaks of height one supported within distance
$\varepsilon$ of $a$. Their squared $L^2$ norms are at most
$2\varepsilon$ while their values at $a$ are one.
For the comparison of measures take $a$ irrational so that every
sensor coefficient is nonzero. Use $\xi=1$, $s=0$, eigenvalues
$-\lambda_n$ and $|b_n|=\sqrt2\,|\sin(\pi n a)|$ in the measure of
\cite[Theorem~3.14]{HJPP}. Then $c_n(T)=e^{-\lambda_nT}$ and
$\epsilon_n=P_{n,\infty}$ by \eqref{app:dist}. After reflection
to the positive axis the mass at $\lambda_n$ is
\[
  \frac{\lambda_n^2 e^{-2\lambda_nT}}{|b_n|^2 P_{n,\infty}^2}
  =\tfrac12\lambda_n w_n^2.
\]
A Carleson square of side $R$ meets the positive axis in an interval
from the origin to $R$ or misses it, according as its base
contains height zero or misses it. Including the endpoint $R$
does not change the supremum, since an open square of side
$R+\varepsilon$ includes that endpoint and we can let
$\varepsilon\downarrow0$. Work with twice the
measure, so the bound is
$C=\sup_{R>0}R^{-1}\sum_{\lambda_n\le R}\lambda_n w_n^2<\infty$.
For $\lambda_n=\pi^2n^2$ this is equivalent to bounded squared
weight sums on dyadic blocks. Indeed, take $R=\pi^2 4^{j+1}$
to bound $\sum_{2^j\le n<2^{j+1}}w_n^2$ by $4C$.
Conversely, if each block sum is at most $H$ and
$\pi^2 4^J\le R<\pi^2 4^{J+1}$, twice the mass up to $R$ is at most
$H\pi^2\sum_{j=0}^J4^{j+1}\le(16/3)HR$. Smaller squares
contain no mass.
For the point sensor the separation of exceptionally weak modes
allows us to replace block sums by a supremum in
Theorem~\ref{app:endpoint}. The passage from determinants
to a uniform bound for all partitions in \eqref{app:cutbound}
uses the inner pairing of Section~\ref{th:in:section}.
The Hilbert--Schmidt estimate following \eqref{app:cutbound}
gives an independent bound sufficient for the cost asymptotic.

\paragraph{Sharp cost.}
Lissy \cite[Theorems 1.1--1.2]{Lissy} treats the growth of
control costs near a minimum time. Theorem~1.1 constructs control profiles in $H^{-1}$ with arbitrarily
fast growth of the cost. Theorem~1.2 imposes condition (7) on the
profile for its upper bound. Theorem~\ref{app:cost} gives an equivalence with
constant one for every irrational point
with positive finite unattained minimum. It controls the
relative error even between peaks of the maximizing index.
We found no matching equivalence in the cited results.
Three steps are needed for the constant. The compressed
Gram operators give the exact cost comparison \eqref{app:rowcost}.
Arithmetic separation of the exceptional modes in
Theorem~\ref{app:endpoint} makes the tail in
\eqref{app:cutbound} asymptotically orthogonal. Finally the
compact correction $J_{T_0}^{-1/2}-I$ contributes a relative
error tending to zero. A bounded comparison of norms alone
would lose the constant. Corollary~\ref{app:limits} gives
the equivalent \eqref{app:envelopecost} for the constructed
continued fractions. Its two different logarithmic limits
also follow from the weaker two-sided comparison.

\paragraph{A second spectrum.}
Rank-one inverse problems are classical. Dobosevych and
Hryniv \cite{DH} treat Hilbert space perturbation vectors.
For a point interaction Wu \cite[Lemma~1 and Theorem~2, pp.~2--3]{Wu}
relates the characteristic functions. His uniqueness theorem for the
potential assumes disjoint spectra and also uses counts of eigenfunction
zeros to the left of the interaction. Zhao, Qi and Chen \cite{ZQC}
use varying point data in
inverse Sturm--Liouville theory. The task here is to recover
the heat observation inequality from two fixed spectra or
from a sequence of gaps of block Toeplitz operators. A bounded
sequence of sensor coefficients need not belong to $\ell^2$,
so the perturbation is made on the form domain. The residue
formula for two spectra follows directly from the secular
product. The dyadic condition agrees with the weighted
interpolation criterion discussed above. The additional step
is the inversion of the complete gap sequence $(e_n)$ at
fixed original frequencies in \eqref{app:recoverz}, together
with the range characterization in Corollary~\ref{app:gaprange}.
For known coupling strength, \eqref{app:twogaps} and
\eqref{app:rowcost} then give the full cost from exact data,
including a possible infinite value. For a point barrier the
sharp asymptotic follows from Theorem~\ref{app:cost}.

\subsubsection{Scattering literature and the global tests}

\paragraph{Jost data.}
For the Dirichlet half-line problem, Korotyaev
\cite[\S1, Case 2 and Theorems 1.1--1.2]{Kor} uses Jost
zeros with multiplicities to formulate counting and global
resonance estimates. The Wronskian arguments in
Theorem~\ref{app:Jtest} and the separation of bound states,
threshold and resonances use standard one-dimensional
scattering theory. In particular a zero of a characteristic
denominator gives the pole order only after excluding
numerator cancellation. This is automatic away from zero
for our two opposite Jost solutions.

\paragraph{High frequencies.}
For zero angular momentum, Salamon et al.\
\cite[p.~13, Eqs.~(19)--(21)]{Salamon} reproduce Newton's
formulas \cite[pp.~361--362, Eqs.~(12.98) and (12.102), as cited there]{Newton}
for the starting points of resonance trajectories. Their edge
exponent is positive. For $p>2$ set $\sigma=p-2$ so that the coefficient
$(\sigma+2)/(2R)$ in $-\operatorname{Im} k$ corresponds
to $p/R$ in $\re z$ here. The geometry is classical.
Borthwick, Boussa\"id and Daud\'e \cite[Lemma 14 and
Theorem 2]{BBD} obtain a related two-term expansion and
logarithmic strings for a half-line problem with an
exponential background. Christiansen and Cunningham
\cite[Theorem 1.2]{CC} treat the full line, where both
ends can influence the leading behavior. The problem and
normalizations in those papers differ from ours.

\paragraph{Scope of the global test.}
The block Toeplitz operator for the characteristic functions uses the explicit edge expansion
and its differentiated remainder to construct the correction
$T=[ZP'/P]_+$, giving a nonzero limiting second entry.
Combined with localization this yields a finite certificate
for simple spectra. Example~\ref{app:witnesscost} quantifies its potentially
prohibitive size even on elementary data.

\subsubsection{Two scattering systems and local collisions}
\paragraph{The point at infinity.}
Suppose the test in Theorem~\ref{app:inftyres} passes and the two
Jost functions have no shared zero. We construct a B\'ezout solution
in the algebra $A_0+AP_+$ of Frentz and Sasane
\cite[Theorems 1.2 and 3.2]{FS} using the disk result of
Corollary~\ref{th:row:corona}. In fact each coefficient is a
finite sum of exponentials $c e^{-tw}$, $t\ge0$, plus a function
in $A_0$, continuous on the closed right half-plane, holomorphic
inside and vanishing at infinity.

Write $E_j=e^{-R_j w}$ and set $a_j=A_j e^{-R_jD}$ if
$bR_j=p_j$, and $a_j=0$ otherwise. By \eqref{app:jsymbol},
$H_j=E_j+a_j+o(1)$ uniformly on $\re w\ge-1/2$.
First choose finite exponential sums $X_1,X_2$ with
$\sum_j(E_j+a_j)X_j=1$. Indeed, for equal slopes put
$m=p_2/d$, $n=p_1/d$ with $d=\gcd(p_1,p_2)$. Then
$E_1^m=E_2^n$ and $(-a_1)^m\ne(-a_2)^n$ by the test.
Subtracting the two differences of powers
$E_1^m-(-a_1)^m$ and $E_2^n-(-a_2)^n$ gives a nonzero constant.
For unequal slopes order the systems so that $a_1\ne0$, $a_2=0$.
Choose an integer $m$ with $mR_1>R_2$. Now
$E_1^m=E_2 e^{-(mR_1-R_2)w}$, so subtracting $E_1^m$ from
$E_1^m-(-a_1)^m$ again gives the required constant.

The error $L=1-\sum_j H_jX_j$ tends uniformly to zero at infinity
on this larger half-plane. Since the $X_j$ are bounded there,
$|H_1|+|H_2|$ is bounded below away from zero outside a disk.
On the compact part of $\re w\ge0$ the same holds by the absence
of shared zeros. By continuity the bound persists, possibly
reduced, on $\re w>-\delta$ for some $0<\delta<1/2$.
After a Cayley map, Corollary~\ref{th:row:corona} and
Theorem~\ref{th:row:gap} give bounded holomorphic $U_j$ on
this enlarged half-plane with $\sum_j H_jU_j=1$. Hence
\[
  \sum_{j=1}^2 H_j(X_j+LU_j)=1,\qquad LU_j\in A_0 .
\]
Enlarging the half-plane ensures continuity of the correction
on the original boundary.

Christiansen and Cunningham \cite[Appendix A, Lemmas A.1--A.2]{CC}
use a logarithmic balance, Rouch\'e localization and an
ordinary polynomial for commensurate leading exponentials.
They study a single zero set. Theorem~\ref{app:inftyres} asks for
two sets simultaneously. The same edge data characterize
both a failure of closed range of finite codimension in
the critical chart and the existence of escaping pairs at
distance $o(1)$ in the physical spectral coordinate.
Example~\ref{app:chartdepend} shows why the choice of domain
matters. In the exceptional case Theorem~\ref{app:closedtail}
separates exact coincidence of the two zero sets near the
common limiting centers from mere convergence of distances to
zero. In Example~\ref{app:tailonly} only the interior changes.
The first variation used there is also obtained from
\cite[Lemma~3.2(i)]{KorV} after scaling the support.

\paragraph{Multiple poles.}
Square-well trajectories are classical \cite{Nuss,Well}.
Hern\'andez, J\'auregui and Mondrag\'on \cite{HJM} connect
double poles with Jordan chains. Fuchs et al.\
\cite[pp.~8--13]{Fuchs} analyze divergence of individual
amplitudes and stable higher-pole coefficients. Wiersig
\cite{Wiersig} studies phase rigidities and Petermann factors.
For a related inverse spectral problem for rank-one dissipative
matrices see \cite[Theorem 5.1]{AT}.

\paragraph{The normalized operator.}
Finite-rank Hankel factorizations have a large literature
\cite{BT}. For the direct B\'ezoutian congruence at simple roots see
\cite[Theorem~2.1, (32)--(33)]{FD} and
\cite[Proposition~9.1, (9.3)--(9.4)]{HR}.
We write the evaluation vectors as rows of $V$ and invert the
congruence to obtain the finite block in Remark~\ref{app:bezfinite}. The inverse squared derivatives themselves are classical. The candidate refinement
is the bounded additive error for the divergent singular values
of the Moore--Penrose inverse of the full block Toeplitz operator and the explicit coefficient of
\eqref{app:prodcluster} at arbitrarily different splitting scales.
Both require the spectral chart and the denominator with
its chosen boundary normalization. The quantitative error
in \eqref{app:clustererror} uses just the boundary minimum
of this denominator. The absolute residue orders alone
even miss the individual exponents in
Example~\ref{app:triple}.

\subsubsection{Control literature and the finite compression}

\paragraph{What the standard theory supplies.}
Glover and McFarlane \cite[Lemma 3.1, Theorems 4.1--4.2]{GM}
give optimal normalized coprime robustness in terms of a
Nehari problem and Hankel norm. Georgiou and Smith \cite{GS}
connect the gap metric, normalized robust control and a matrix
corona problem. Proposition~\ref{app:margin} expresses this connection
for scalar symbols via a block Toeplitz operator and Leech's theorem.
Curtain \cite{Curtain} treats perturbations of normalized left
coprime factors for infinite-dimensional systems.
Our definition specifies the transfer-function problem for
which the proof applies. No assertion about every state-space
realization follows from transfer stability in the presence
of hidden modes.

\paragraph{The characteristic Hankel operator.}
For the signs of Proposition~\ref{app:margin}, a solution gives
the boundary expression $\bar n X+\bar d Y$.
Take $Y=-uW$ so $X=(1+nY)/d$. Normalization gives
\[
 \bar n X+\bar d Y=-\bar B(W-\bar n/u).
\]
Indeed multiplying by $d=Bu$ turns the left side into
$\bar n+ (|n|^2+|d|^2)Y=\bar n-uW$. The right side
has the same product with $d$ since $|B|=1$ on the circle.
Thus $\mathcal L$ is, up to sign, the characteristic Hankel
operator of the B\'ezout solution. Fuhrmann
\cite[Lemma 4.3, Theorem 5.2 and Corollary 5.1]{Fuhr}
develops this theory in the rational setting. Its independence
of the solution is also immediate here since another
interpolant differs by an element of $BH^\infty$. After
multiplication by $\overline B$ that difference is analytic,
so its negative Fourier projection vanishes on every Hardy
input. This proves equality of the full Hankel operators. The
matrix in \eqref{app:Dcorr} retains the finite compression of
the boundary term, which the uncorrected interpolation
matrix omits.

\paragraph{Point evaluations versus a joint estimate.}
Christian and Freudenberg \cite[Theorems 3.1 and 4.1]{CF}
obtain robustness restrictions by evaluating normalized
factors at unstable poles and nonminimum-phase zeros.
The loss near cancellation therefore has direct precedent.
The quantitative refinement here is the finite two-sided estimate
\eqref{app:sharp} for each large singular value, with its cubic
absolute error for the margin. The proof uses an elementary
block norm estimate after identifying the finite compression.
The delay constant in Corollary~\ref{app:delaycost} and the cubic
example on page~\pageref{app:cub} show what this calculation adds
to separate evaluation bounds. The latter example already
follows from the uncorrected joint estimate.

\subsubsection{Complex all-pass plants and cancellation}
\paragraph{Principal angles.}
Andruchow, Chiumiento and Varela
\cite[Lemmas 4.12--4.13 and Corollary 4.14]{ACV}
connect the singular values of model-space projection products
with those of compressed Blaschke multipliers and use the
diagonal values at the other zero set. Compare the rational
Hankel majorization in Antoulas, Sorensen and Zhou
\cite[Theorem 4.1]{ASZ}. The product identity and bounds by
the product and geometric mean have clear precedents.
Theorem~\ref{app:fixedres} addresses feasibility and equality
cases with one factor and both degrees fixed. It gives the
whole interval in the complex class. Example~\ref{app:realcase} shows how real symmetry limits its scope.

\paragraph{Multiple cancellation.}
The integer list $m+n-1,m+n-3,\ldots,|m-n|+1$ occurs in
characteristic-zero Jordan tensor products \cite[\S1]{GPX}.
For example the substitution $t=z-y$ carries
$\C[z,t]/(z^m,(z-t)^n)$ isomorphically to
$\C[z,y]/(z^m,y^n)$. Its inverse sends $y$ to $z-t$ in the
corresponding coordinates. Multiplication by $t$ becomes
the difference of the two commuting shifts on the monomials
$z^i y^k$ with $0\le i<m$, $0\le k<n$. The shifts vanish
upon reaching the respective degree bounds.
Even the determinants $D_j$ of
Theorem~\ref{app:orders} occur in this theory. In the notation
used here, \cite[Eq.~(4)]{GPX} gives
\begin{equation}\label{app:cornerval}
 D_j=\prod_{k=0}^{j-1}
 \frac{(m+n-2j+k)!\,k!}{(m-j+k)!\,(n-j+k)!}.
\end{equation}
Indeed the $(i,k)$ entry of the corner matrix defining $D_j$ is
\[
 [x^{n-1}](1+x)^{m+n-2j}(1+x)^i(1+x)^{j-1-k},
 \qquad 0\le i,k<j ,
\]
including the zero entries. Expanding the last two factors
gives the factorization $C=LBR$ of the corner matrix with
\[
 L_{ir}=\binom{i}{r},\qquad B_{rq}=\binom{m+n-2j}{n-j+q-r},
 \qquad R_{qk}=\binom{j-1-k}{j-1-q},
\]
where out-of-range binomial coefficients are zero.
Both $L$ and $R$ are lower triangular with diagonal one.
Thus $\det C=\det B$. Interchanging $m,n$ transposes $B$
by binomial symmetry. This gives the matrix in that reference.

There is also a direct elimination proof. Write $d=m-j$ and
$C(d,n,j)=(h_{d+i-k})_{0\le i,k<j}$, where $h_s$ is the
coefficient of $x^s$ in $(1-x)^{-n}$, zero for $s<0$.
For $j\ge2$ replace row $i$, in decreasing order from $j-1$
to $1$, by $(d+i)$ times that row minus $(n+d+i-1)$ times
row $i-1$. With $s=d+i-k$, the new entry equals
$k[x^s](1-x)^{-(n-1)}$ by the binomial recurrence, also for
$s\le0$. Expanding in the first column and extracting $k$
from each remaining column gives
\[
 \det C(d,n,j)=
 \frac{(n+d-1)!\,(j-1)!}{(d+j-1)!\,(n-1)!}
 \det C(d,n-1,j-1).
\]
The same formula for $j=1$ uses the empty determinant $1$.
Iteration yields \eqref{app:cornerval}.

Compare also the inverse growth in the polynomial B\'ezout
example \cite[Example~9.1, p.~24]{FHRT2}. The contribution proposed
in Theorem~\ref{app:orders} is the individual normalized Hardy
asymptotic with the factor $|u_0(0)v_0(0)|D_{j-1}/D_j$.
The list of powers and the determinant evaluation both
predate this application.

\subsubsection{Inverse singular values with prescribed kernel}\label{app:invlit}

\paragraph{The distinction between two inverse problems.}
Given a finite list of positive numbers, one can ask for
a Hankel operator having those nonzero singular values.
One can also specify in advance the invariant subspace
$DH^2$ on which the operator vanishes and require equality
with its kernel. The second requirement fixes the pole
locations and multiplicities of the strictly negative part of
the symbol. The nonzero singular values and even the
codimension of the kernel do not specify this subspace.
For example $H_{\bar B_a}$ has kernel $B_aH^2$.
On $K_{B_a}$ multiplication by $\bar B_a$ is isometric and
has only negative Fourier modes by orthogonality to $B_aH^2$.
Thus the unique nonzero singular value is one, with multiplicity
one. For $b\ne a$, the function $B_a$ belongs to the first
kernel and is nonzero at $b$, so the kernels differ.

\paragraph{The closest operator-theoretic precedent.}
Peller and Khrushchev \cite[Theorem 1.19]{PK} give a general
exchange for a unimodular symbol with dense Toeplitz range,
removing the isometric singular subspace. Vasyunin and Treil'
\cite[Lemma 1, pp.~56--57 in the original]{VT} give the
finite Blaschke exchange underlying Lemma~\ref{app:exchange}.
Their ensuing finite-rank induction uses interpolation modulo
a Blaschke product and states the exact-degree interpolation
step for strict Schur data. In particular these ingredients
and the idea of removing one singular level at a time
predate the present argument.

The order of construction is crucial. Starting with an inner
factor $V_i$ and suitable smaller data, interpolation gives
a predecessor $V_{i-1}$.
Repeating this operation leaves its final zero set to be
determined. The discussion after Lemma~1 of \cite{VT}
addresses this lack of control over the zeros. Their main
result describes a modulus up to unitary equivalence.
For earlier discrete-spectrum results see Treil' \cite{Treil1985}.
Ober \cite{Ober} also treats prescribed singular sequences
by balanced realizations. Unitary equivalence preserves
kernel dimension, but an arbitrary conjugating unitary need
not preserve the Hardy shift or a prescribed invariant subspace.

In \eqref{app:chain} the product $V_0=D$ is input. The successive
choices are coupled in both directions. The positive degree
of the simultaneous remainder map \eqref{app:homot} handles
this constraint. The final choice of the degree of $N$ uses
the classical interpolation step, after the fixed-divisor
problem has been solved. See also the converse reduction
following Corollary~\ref{app:kerinv} and \cite{Sarason}.

\topic{Ordinary eigenvalues and nonlinear spectral data}
\paragraph{Prescribed poles with ordinary eigenvalues.}
Abakumov \cite[Theorem~2 and the definition of the symbol class,
original p.~7]{Abak} fixes allowed disk poles and upper bounds on
their orders and prescribes the eigenvalues with
algebraic multiplicity of the corresponding finite-dimensional
part of a linear Hankel operator. This gives an analogue for ordinary eigenvalues with a prescribed
bounding divisor. The distinction can be seen with
kernel $z^2 H^2$. Identify negative and nonnegative Fourier
coordinates in increasing Hankel index. The block
\[
 A=\begin{pmatrix}2&i\\i&0\end{pmatrix}
\]
extends by zero on the remaining coefficients. Explicitly it
maps $x$ to $(2x_0+ix_1,ix_0,0,\ldots)$, a bounded operator
whose entries depend only on the sum of the two indices.
The determinant of the displayed block
is one, so its kernel on the full space is exactly $z^2 H^2$.
The block has characteristic polynomial $(\lambda-1)^2$.
Direct multiplication gives
\[
 A^*A=\begin{pmatrix}5&2i\\-2i&1\end{pmatrix},
 \qquad \det(\lambda I-A^*A)=\lambda^2-6\lambda+1 .
\]
The two roots are $(\sqrt2\pm1)^2$, so the singular values
are $\sqrt2+1$ and $\sqrt2-1$. Thus assigning an eigenvalue
list cannot by itself prove Theorem~\ref{app:fullinv}. In our
remainder map the reflected polynomials introduce conjugation.
The use of a real degree and the computation of its orientation
at $t=0$ address precisely that feature.

\paragraph{The Hankel and shifted Hankel pair.}
G\'erard and Grellier \cite[Theorem 2]{GG},
\cite[Theorem 5]{GGbook} give inverse coordinates involving
the interlacing dominant data of a Hankel operator and its
shifted Hankel operator, with Blaschke factors attached to
Schmidt subspaces. G\'erard and Pushnitski
\cite[Theorem 1.4]{GPdisc} allow arbitrary inner functions
in the finite-spectrum setting. On the line their construction \cite[Theorems~1.4 and 6.2]{GPline} uses distinct positive
levels, local inner data, phases and half-plane parameters.

These inverse descriptions give much finer information
about individual Schmidt spaces. Their local inner functions
play a different role from the single global $D$ in
$\ker H=DH^2$. Even in finite rank the dimensions of the
Schmidt spaces fix only the degree of this global inner
function. Prescribing it requires control of all of its
zeros. We found no statement in these results asserting
surjectivity onto arbitrary singular lists within each such
fixed-kernel family. Conversely our construction makes no
attempt to control the shifted singular list or the Schmidt
vectors.

\topic{Fixed characteristic polynomials in systems theory}
\paragraph{Two levels.}
Mironovskii and Shintyakov \cite[pp.~39--40, Eqs.~(8)--(9)]{MS07}
treat a real stable characteristic polynomial $A$ and two
different Hankel singular values with prescribed multiplicities.
They factor a combination
\[
               \epsilon_1\sigma_1 A(p)+
               \epsilon_2\sigma_2 A(-p),\qquad \epsilon_i=\pm1 ,
\]
into real factors of the required degrees, reflecting one
group to obtain the numerator. The real factorization need
not exist for a given sign choice and grouping. Mironovskii \cite[Russian original, \S5.1, Algorithm~5.1 and
Remark~1, pp.~69--70]{Mir09} gives the two-level construction
and describes the restriction on real factorization. Selecting a group of zeros of
a shifted all-pass factor is closely related to our $k=2$
construction after reflection and a Cayley change of variable.
We therefore assign little independent novelty to the
two-level mechanism.

\paragraph{Three levels.}
Mironovskii and Kurmaev \cite[pp.~82--85, Eqs.~(11)--(14)]{MK10}
give an all-pass expansion of the form
\[
      W=d+c_1Y+c_2YX+c_3XE ,
\]
where $E=A(-p)/A(p)$ and $Y,X$ come from two intermediate
polynomials. Their fixed-polynomial synthesis treats a cubic
$A$, takes signed Hankel data, and uses remainders and
resultants. The cancellation conditions anticipate
\eqref{app:chain}. To make the cancellation explicit, write
$Y=B^\#/B$, $X=C^\#/C$, $E=A^\#/A$ with $P^\#(p)=P(-p)$.
Assume $A,B,C$ are pairwise coprime and strictly stable,
$c_j\ne0$, and $W-d=V/A$ with $V$ polynomial. Clearing
denominators gives
\[
 VBC=c_1 B^\# C A+c_2 B^\# C^\# A+c_3 C^\# A^\# B.
\]
Strict stability separates the roots of each denominator
from its reflection. Reducing modulo $B$ and cancelling
$B^\# A$ gives $B\mid c_1C+c_2C^\#$. Reducing modulo $C$
and cancelling $C^\#$ gives $C\mid c_2B^\# A+c_3BA^\#$.
Reflection preserves divisibility, including multiplicities.
Indeed the substitution $p\mapsto-p$ carries a factor
$(p-\alpha)^j$ to $(-1)^j(p+\alpha)^j$. At the reflected
zeros, strict stability and pairwise coprimality ensure that
the factors used as denominators are local units. Dividing by
these units at the zeros of $Y$ and $X$, respectively,
gives
\[
 X\equiv-c_2/c_1\pmod{Y},\qquad
 E\equiv-(c_3/c_2)Y\pmod{X}.
\]
The congruences denote equality of local jets. The calculation
explains the common structure without identifying the signed
real data with the complex design problem.

Mironovskii and Solov'eva \cite[\S\S1, 9]{MS13} discuss joint
pole and singular-value assignment in connection with modally
balanced systems, including proportional data. We found no
unconditional solution for all complex divisors and all
multiplicities in these synthesis results.

\topic{Structured matrices, scope and priority}
\paragraph{The zero divisor concentrated at the origin.}
Flores Becerra \cite[\S5.1, Eq.~(5.2), p.~110]{Flores} explicitly
formulates the lower triangular Toeplitz inverse singular-value
problem and studies numerical methods. This is the matrix
structure obtained when $D=z^m$. Indeed $1,z,\ldots,z^{m-1}$
form an orthonormal basis of $K_D$, and multiplying the $j$th
monomial by $N$ and dropping powers of degree at least $m$
leaves the Taylor coefficient $N_{i-j}$ in position $(i,j)$
for $i\ge j$, with zeros above the diagonal. Bai, Jin and Vong
\cite[author manuscript, Proposition~2.4 and
Theorem~3.1, (4)]{BJV} realize a singular list ending in zero by a
Toeplitz-plus-Hankel matrix. Their Toeplitz construction doubles
every entry of that list, including zero. These structures and restrictions
differ from prescribing every positive value with a fixed
model space. The complex theorem need not produce a real
matrix. Requiring a real solution adds constraints, as Example~\ref{app:realcase} illustrates for a
nonmonomial $D$.

\begin{center}\small
\renewcommand{\arraystretch}{1.2}
\begin{tabular}{@{}L{.27\linewidth}L{.30\linewidth}L{.36\linewidth}@{}}
\toprule
Comparison & Data prescribed & Remaining distinction\\ \midrule
Vasyunin and Treil' \cite{VT}, Ober \cite{Ober} &
Modulus up to equivalence or singular sequence &
The specific subspace $DH^2$ is additional data.\\
Abakumov \cite{Abak} & Pole bounds and ordinary eigenvalues &
Singular values depend on the adjoint.\\
G\'erard and collaborators \cite{GGbook,GPdisc,GPline} &
Local spectral data for Hankel operators &
A global divisor constraint couples the local data.\\
Systems synthesis \cite{MS07,MK10,MS13} &
Fixed polynomial in special cases, signs or real structure &
Here complex existence holds for every degree and multiplicity pattern.\\
Theorem~\ref{app:fullinv} &
Fixed $D$, full list, exact degree $n\ge m$ &
No uniqueness, real symmetry or prescribed shifted list.\\
\bottomrule
\end{tabular}
\end{center}

\paragraph{Assessment.}
We searched journal and author texts, arXiv, Math-Net.Ru,
systems journals and thesis records under inverse Hankel
problems, fixed poles, model-space angles, structured singular
values and balanced synthesis. The strongest candidate for
a distinct result is simultaneous solvability of
\eqref{app:chain} for an arbitrary fixed complex divisor and
every list with multiplicities. The recursive exchange and
degree lift are established tools. The angle and kernel
statements in Corollaries~\ref{app:fullgram} and~\ref{app:kerinv}
express two consequences of this fixed-divisor construction.
The comparisons are
limited to the texts and versions examined. Priority remains
open.

\paragraph{Disclosure of AI assistance.}
The author conceived the project of extending the polynomial
resultant to pairs of Hardy-space functions using a block Toeplitz
operator and a surjectivity criterion. He also proposed applying a
resultant to a Hardy-space version of the Riemann zeta function
and its derivative to investigate the Riemann hypothesis.
OpenAI's ChatGPT contributed to the formulation and refinement
of results, the development and checking of proofs, literature
searches, numerical computations and the drafting of the manuscript.
The author takes responsibility for the mathematical statements, arguments, citations, and final contents of the manuscript.

\clearpage
\appendix
\addtocontents{toc}{\protect\clearpage}
\section{Scalar resultants and discriminants}\label{ap:theory}
\running{A\quad Scalar resultants and discriminants}

The polynomial case sets out twenty laws. Each subsequent
subsection asks the same twenty questions in the same order.
The opening sentence of each paragraph states whether the law
holds as written, needs extra hypotheses or fails. Throughout,
a zero value and an undefined expression have different meanings. For their effects on the block Toeplitz operator, winding
number and Gram limit see \S\ref{th:bridge}. Sections~\ref{ap:th:cl:case}--\ref{ap:th:eval}
treat six scalar constructions. Section~\ref{th:arith:signed}
pairs the relative Gram quotient with the signed Blaschke
discriminant. Section~\ref{th:moving} studies disk evaluation
when the roots move. The last two lists of laws begin in
\S\S\ref{ap:blaschke:laws} and~\ref{ap:moving:laws}.

Three choices affect the answer even for rational functions.
One must specify which divisor entries to retain, how to treat
the unit left after removing them, and whether to specialize
before or after cancellation. For example, the affine quotient
in \S\ref{ap:th:rat} is the reduced resultant at infinity of
Gustafsson and Tkachev. Their pairing on the entire sphere in
\S\ref{ap:th:gt} includes the order at infinity. In
\S\S\ref{ap:th:gt}--\ref{ap:th:eval} we distinguish the value
of a meromorphic continuation from an evaluation on one reduced
slice. This distinction matters for successive eliminations.

\subsection{Polynomial resultants and discriminants}\label{ap:th:cl:case}
\running{\thesubsection\quad Polynomials}

Let $p=A\prod_{i=1}^{m}(z-a_i)$ and $q=B\prod_{j=1}^{n}(z-b_j)$
be nonzero polynomials in $\C[z]$. Roots occur according to
multiplicity. Write $\mathcal P_k=\C[z]_{<k}$ with $\mathcal P_0=0$.
Empty products and determinants are one.

\begin{resultantdefinition}[Polynomial resultant and discriminant]\label{ap:th:poly:def}
Let $S=S(p,q)$ be the matrix, in descending powers, of
\[
 \mathcal P_n\oplus\mathcal P_m\longrightarrow\mathcal P_{m+n},
 \qquad(u,v)\longmapsto pu+qv.
\]
Define
\[
 \boxed{\Res(p,q)=\det S},\qquad
 \boxed{\Disc(p)=A^{2m-2}\prod_{i<j}(a_i-a_j)^2}.
\]
\end{resultantdefinition}

For a constant $A\ne0$ this extends the usual positive-degree definition
by $\Disc(A)=A^{-2}$ so that property~14 includes constant factors.
Write $R(p,q)=\Res(p,q)$. A nominal degree is the bound used to size
$S$ before specialization. Unless specified, we use actual degrees.
For the polynomial identities see \cite[Chapter~12]{GKZBook},
\cite[Section~4.1]{Sturmfels} and \cite[Sections~1 and~3]{Janson}.

\paragraph{1. Determinant.}\label{ap:law:1:1}
\textbf{Yes. The Sylvester determinant also has a smaller quotient-space formula.}
Let $C_p$ be multiplication by $z$ on $\C[z]/(p)$.
Then $\det S=A^n\det q(C_p)$. Indeed, use $(u,b)\mapsto pu+b$,
$b\in\mathcal P_m$, as target coordinates. This triangular change
has determinant $A^n$. In the new coordinates $S$ is block triangular
with diagonal $I_n,q(C_p)$, since the second output is the remainder
of $qv$ modulo $p$.

\paragraph{2. Common roots.}\label{ap:law:1:2}
\textbf{Yes. The resultant vanishes exactly when the two polynomials share a root.}
By the Chinese
remainder theorem, a root $a$ of $p$ of order $k$ gives the summand
$\C[w]/(w^k)$, $w=z-a$. Multiplication by $q$ is triangular there
with diagonal $q(a)$. Thus it is singular precisely if $q(a)=0$.

\paragraph{3. Multiplicity and rank.}\label{ap:law:1:3}
\textbf{Yes. The rank loss counts shared multiplicities.}
Writing $\ord_a$ for order of vanishing, one has
\[
 \operatorname{corank} S=\deg\gcd(p,q)
 =\sum_{a\in\{z:p(z)=0\}}\min(\ord_a p,\ord_a q).
\]
In each summand above, multiplication by a unit is invertible
and multiplication by $w^\ell$ has nullity $\min(k,\ell)$.
Thus both $S$ and $q(C_p)$ have this total nullity. For
$1\le j\le\min(m,n)$ it is at least $j$ exactly when all
minors of size $m+n-j+1$ of $S$ vanish, equivalently all minors
of size $m-j+1$ of $q(C_p)$, by the rank criterion.

\paragraph{4. B\'ezout identities.}\label{ap:law:1:4}
\textbf{Yes. Nonvanishing is equivalent to a polynomial B\'ezout identity.}
$R(p,q)\ne0$ if and only if $pu+qv=1$ has a polynomial solution,
by property~2 and the Euclidean algorithm. If $m+n>0$, applying
$\operatorname{adj}S$ to the coefficient vector of $1$ gives
$pu+qv=R(p,q)$ with $\deg u<n,\ \deg v<m$ and coefficients
polynomial in the data. For two constants $R=1$ and one can divide by $p$.

\paragraph{5. Product over roots.}\label{ap:law:1:5}
\textbf{Yes. Evaluation at the roots gives the resultant with a leading-coefficient factor.}
Multiplying the diagonal entries in property~2 gives
\begin{equation}\label{ap:th:cl:product}
 R(p,q)=A^n\prod_i q(a_i)=A^nB^m\prod_{i,j}(a_i-b_j).
\end{equation}
The first equality also holds for a fixed nominal bound $n\ge\deg q$,
including $q=0$, since the quotient calculation in law~1 uses only
that bound. Another way to handle repeated roots is to replace $a_j$
by $a_j+jt$ for $j=1,\ldots,m$. For all sufficiently small
nonzero $t$ the roots are distinct, since any pair can coincide at
at most one parameter. Evaluation at these roots gives a Vandermonde
basis change on the quotient. Both the determinant and the product
are continuous in $t$, so the equality persists at $t=0$.

\paragraph{6. Irreducibility.}\label{ap:law:1:6}
\textbf{Yes. The determinant is irreducible over $\C$ in the independent coefficients for positive nominal degrees.}
On $AB\ne0$ its
zero locus is the image of
$(a,p_1,q_1)\mapsto((z-a)p_1,(z-a)q_1)$
with exact degrees $m-1,n-1$ for $p_1,q_1$. The parameter space
is a nonempty Zariski open subset of affine space, hence irreducible.
At a pair with all roots of $p$ simple and just one common root,
varying $q$ by a constant gives a simple zero by property~5.
Thus in the coefficient ring localized at $AB$ there is exactly
one irreducible factor of exponent one, by the Nullstellensatz.
Neither $A$ nor $B$ divides the determinant, since $(1,z^n)$
and $(z^m,1)$ at nominal degrees $m,n$ give permutation matrices.

An elementary proof uses the coefficients directly. Write the generic
determinant as $FG$. Substitute $p-p(a)$ and $q-q(a)$ for the two inputs,
with $a$ an additional indeterminate. Evaluation at $a$ annihilates
every column, so the substituted determinant is zero. The target
polynomial ring is a domain. Hence one factor, say $F$, vanishes after
substitution and therefore at every pair with a common finite root.
The determinant itself is nonzero and is not a unit.

Replace $p$ by $1+t(p-1)$, keeping its nominal degree $m$.
Only $n$ columns vary, each affinely in $t$. The degree in $t$ of
the determinant is thus at most $n$. Specialize to $p=1-z$ and
choose $q$ monic with $n$ distinct nonzero roots $b_j$.
Then $F$ vanishes at all $t=1/b_j$, while the determinant at $t=0$
is nonzero by law~5 for $(q,1)$ after the column blocks are exchanged.
Thus even before specialization $F$ has degree at least $n$ in $t$.
It follows that $G$ is constant along this line. Setting $t=0,1$
gives $G(p,q)=G(1,q)$. Interchanging the roles of the blocks gives
$G(p,q)=G(p,1)$, so $G$ is a nonzero constant.

\paragraph{7. Multiplicativity.}\label{ap:law:1:7}
\textbf{Yes, in either argument.}
Splitting the roots in \eqref{ap:th:cl:product} gives
$\Res(p_1p_2,q)=\Res(p_1,q)\Res(p_2,q)$.
The same rule holds in the second argument.

\paragraph{8. Bihomogeneity.}\label{ap:law:1:8}
\textbf{Yes. Each input scales with the degree of the other.}
Scaling $p,q$ by $\lambda,\mu$ multiplies $R(p,q)$ by
$\lambda^n\mu^m$, which is the meaning of bidegree $(n,m)$.

\paragraph{9. Interchange.}\label{ap:law:1:9}
\textbf{Yes. Swapping the inputs changes at most the sign.}
Exchanging $p$ and $q$ reverses $mn$ differences and contributes
the sign $(-1)^{mn}$, so $R(q,p)=(-1)^{mn}R(p,q)$.

\paragraph{10. Shears.}\label{ap:law:1:10}
\textbf{Yes, for shears that respect the nominal degree bound.}
A shear adds a multiple of one polynomial to the other.
Evaluation at the roots of $p$ gives $\Res(p,q+hp)=R(p,q)$ for
$\deg h\le n-m$ at fixed nominal degrees, even across leading
cancellation, by the nominal formula in law~5. If instead $q+hp$ has actual degree
$n-j$ and we resize $S$, the new value is $A^{-j}R(p,q)$
by property~5.

\paragraph{11. Linear combinations.}\label{ap:law:1:11}
\textbf{Yes, for equal nominal degrees.}
For nominal degrees $m=n=d$ and $(P,Q)^t=M(p,q)^t$,
$M\in\C^{2\times2}$, even singular, one has $R(P,Q)=(\det M)^dR(p,q)$.
Indeed on the Sylvester source the change acts by $M^t$
on each of the $d$ coefficient pairs.

\paragraph{12. Changes of variables.}\label{ap:law:1:12}
\textbf{Yes. A linear substitution in the homogeneous variables contributes a determinant power.}
Factor two binary forms (homogeneous polynomials in two variables)
of positive degrees into linear forms, absorbing the leading scalars.
By \eqref{ap:th:cl:product} the resultant is the product of determinants
of the cross pairs of coefficient rows, first for finite roots and
then by continuity. This includes common roots at infinity. Linear
substitution by a matrix $A_0$ in the variables contributes $(\det A_0)^{mn}$, hence
$r^{mn}$ for $z\mapsto rz$. Constants are covered by
\eqref{ap:th:cl:product}.

\paragraph{13. Derivative and discriminant.}\label{ap:law:1:13}
\textbf{Yes, for positive degree.}
For $m>0$, set $\nu_m=m(m-1)/2$. Then
$\Disc(p)=(-1)^{\nu_m}A^{-1}R(p,p')$.
Indeed $p'(a_i)=A\prod_{j\ne i}(a_i-a_j)$ for distinct roots.
Pair opposite differences and use law~5. At a repeated root
both sides are zero. Thus the discriminant detects precisely
the occurrence of a multiple root.

\paragraph{14. Discriminant of a product.}\label{ap:law:1:14}
\textbf{Yes. The cross term is the square of the resultant.}
For nonzero polynomials one has
\begin{equation}\label{ap:th:cl:disc}
 \Disc(pq)=\Disc(p)\Disc(q)\Res(p,q)^2 .
\end{equation}
Separate the pairs of roots of $pq$ into pairs within each
list and pairs across lists. The extra powers of the leading
coefficients are $A^{2n}B^{2m}$, exactly those in $R(p,q)^2$.

\paragraph{15. Division and quotients.}\label{ap:law:1:15}
\textbf{Yes, for exact division with nonzero resultant in the denominator.}
If $p=dh$ and $R(d,q)\ne0$, then
$R(h,q)=R(p,q)/R(d,q)$ by law~7. The same rule holds in the
second slot. \S\ref{ap:th:rat} removes the exact-divisibility
assumption by passing to fractions.

\paragraph{16. Cancellation.}\label{ap:law:1:16}
\textbf{Yes, wherever the original ratio is defined.}
For nonzero $a,b,h$,
$R(ha,q)/R(hb,q)=R(a,q)/R(b,q)$ when the left denominator
is nonzero, again by law~7. The reduced ratio may exist when
the unreduced one reads $0/0$. With $h=q=z$, $a=2$, $b=1$,
the reduced value is $2$. No division by a vanishing factor
is justified.

\paragraph{17. Successive elimination.}\label{ap:law:1:17}
\textbf{Yes. Monic elimination evaluates over successive root lists.}
Let $f(z,w)$ be monic of degree $m>0$ in $z$, let $h(w)$ be
monic of degree $n>0$, and let $g(z,w)$ be a polynomial.
For $E(w)=\Res_z(f,g)$, two uses of law~5 give
\[
 \Res_w(h,E)=\prod_{h(b)=0}\ \prod_{f(a,b)=0} g(a,b).
\]
Here and below the determinant of multiplication by the zero
element on a positive-dimensional quotient is zero, including
when $E\equiv0$. The product detects a simultaneous solution
of $f=g=h=0$. Reversing the outer order for $E\ne0$ contributes
$(-1)^{n\deg E}$.

\paragraph{18. Associativity along a chain.}\label{ap:law:1:18}
\textbf{Yes, for monic chains of fixed degrees.}
For $F(x,y),G(y,z),H(z,u)$ monic of fixed positive degrees in
their second variables, respectively,
\[
 \Res_z\bigl(\Res_y(F,G),H\bigr)
 =\Res_y\bigl(F,\Res_z(G,H)\bigr).
\]
Each side is the product of $H(b,u)$ over $F(x,a)=0$ and
$G(a,b)=0$. Monicity ensures that the intermediate polynomial
in $z$ has exactly the concatenated root list. For scalar
parameters this gives equality pointwise. Over $\C$, fix $u$
and compare coefficients in $x$ by polynomial uniqueness.
Each such coefficient agrees for every $u$, hence also as a
polynomial in $u$.

\paragraph{19. Degree changes.}\label{ap:law:1:19}
\textbf{A correction is needed when intermediate degrees drop.}
For nonzero $p(y),q(y,z),h(z)$ of degrees $k,(l,n),m$,
respectively, set $U=\Res_y(p,q)$, $V=\Res_z(q,h)$ and assume
initially $UV\ne0$. Let $a,c$ be the leading coefficients of $p,h$ and
$d=kn-\deg U$, $e=lm-\deg V$. Then
\[
 c^d\Res_z(U,h)=(-1)^{md}a^e\Res_y(p,V).
\]
Put $\alpha=\deg U$, $\beta=\deg V$ and
$T=\prod_{\lambda,\mu}q(\lambda,\mu)$, with the roots of $p$ and $h$
repeated according to multiplicity. By laws~5 and~9,
\[
 U(z)=a^l\prod_\lambda q(\lambda,z),\qquad
 V(y)=(-1)^{mn}c^n\prod_\mu q(y,\mu).
\]
In particular $\alpha\le kn$ and $\beta\le lm$. Evaluating once
more, this time with the actual degrees, gives
\[
 \Res_z(U,h)=(-1)^{m\alpha}c^\alpha a^{lm}T,\qquad
 \Res_y(p,V)=(-1)^{mkn}a^\beta c^{kn}T .
\]
Thus both corrected expressions in the assertion equal
$(-1)^{m(kn-d)}c^{kn}a^{lm}T$, since $m(kn+d)$ and $m(kn-d)$
have the same parity. This computation includes $T=0$. It extends to a zero intermediate
polynomial if we use nominal degree zero for that input when resizing,
as explained below.

\paragraph{20. A common root of three inputs.}\label{ap:law:1:20}
\textbf{Yes. Identical vanishing of the pencil detects a common root of all three inputs.}
For $\deg p=m>0$ one has
\[
 \exists a:\ p(a)=g(a)=h(a)=0
 \quad\Longleftrightarrow\quad
 \Res_z(p,g+th)\equiv0\quad\text{in }t .
\]
Use the nominal bound $N=\max(\deg g,\deg h)$ on the pencil,
taking bound zero for the zero pencil. The determinant equals
$A^N\prod_i(g(a_i)+th(a_i))$ by specialization of law~5.
The polynomial ring in $t$ has no zero divisors, so the product
is identically zero exactly when one factor is identically zero. Separate pairwise tests could
select different roots.

\subsubsection{The correction when intermediate degrees drop}
\label{ap:degree:drop}
For a scalar identity it matters whether Sylvester matrices are
formed with nominal degrees or resized after each elimination.
We apply the classical product and degree formulas
\cite[Theorem~1.10, (1.4)--(1.5), and Theorem~1.13, (1.11)--(1.12)]{Janson}
to compare the two bracketings. The calculation also applies with
further indeterminates in the coefficient field.

\begin{proposition}[Nominal degrees over an arbitrary field]\label{th:nest:degrees}
The correction of \S\ref{ap:th:cl:case}, property~\lawref{1}{19}, holds
over every field. More precisely, for $p(y),q(y,z),r(z)$ of
degrees $k,(l,n),m$ and leading coefficients $a,c$ of $p,r$,
put $A(z)=\Res_y(p,q)$ and $B(y)=\Res_z(q,r)$, using
the actual degrees for the outer determinants. For a zero intermediate
polynomial use nominal degree zero instead. Denote the resulting sizes
of $A,B$ by $\alpha,\beta$, respectively. Put $d=kn-\alpha$
and $e=lm-\beta$. With superscripts indicating nominal degrees,
\begin{equation}\label{th:nest:correction}
 \begin{aligned}
 (-1)^{md}c^d\,\Res_z(A,r)&=\Res_z^{kn,m}(A,r)\\
 &=\Res_y^{k,lm}(p,B)=a^e\,\Res_y(p,B).
 \end{aligned}
\end{equation}
\end{proposition}

\begin{proof}
The first Sylvester matrices give $\deg A\le kn$ and
$\deg B\le lm$, since their determinants have $k$ and $m$
columns, respectively, from $q$. The middle equality is an
identity of polynomials with integer coefficients in the
coefficients of the inputs. To verify it, first work over
$\C$ on the open set where $A,B$ have degrees $kn,lm$.
This set is nonempty, as seen by taking $q=y^l z^n$ and
$p,r$ with nonzero constant terms and the indicated degrees.
Property~19 gives the identity there, so all coefficients
of the difference vanish in $\mathbb Z$. Specializing proves the
identity in any characteristic.

For the last equality, the first $e$ rows of the nominal
Sylvester matrix in descending powers are zero outside the
first $e$ columns and form there a triangular block with
diagonal $a$. Deleting these rows and columns gives the
resized matrix. For $B=0$ and $\beta=0$ this leaves only the
multiples of the zero polynomial in the second block. To obtain the first
equality, interchange
the two column blocks, apply the same argument with $c,d$,
and interchange back at the reduced degrees, again allowing a zero
intermediate polynomial with $\alpha=0$. The two signs
multiply to $(-1)^{m(kn+\alpha)}=(-1)^{md}$.
\end{proof}

When $p$ and $q$ are monic in $y$ and $z$, respectively, $a=1$
and $A$ is monic of degree $kn$. This explains the exact scalar
law even if $\beta<lm$.

\begin{example}[Adjacent variables alone do not control the degrees]\label{ap:degreeexample}
Over $\mathbb Q$ take
\[
 p=2y-1,\qquad q=z^2+y^2(z-1)+y,\qquad r=z-1 .
\]
Then $A=4q(1/2,z)=4z^2+z+1$ and $B=q(y,1)=y+1$.
Consequently $\Res_z(A,r)=6$ while $\Res_y(p,B)=3$.
Here $B$ has degree one despite the bound $lm=2$.
The two inputs involving $y$ are adjacent, as are the two
involving $z$. For the role of variable occurrences in
associativity see \cite{Wolfram}. Here the occurrences alone
cannot prevent degree loss under actual-degree evaluation.
The two terms $y^2z$ and $-y^2$ cancel at $z=1$. A nominal degree-two
slot for $B$ restores the missing factor two.

The sign in \eqref{th:nest:correction} matters even for monic
outer polynomials. Take $p=y(y-1)$, $q=yz+1$, $r=z+2$.
Then $A=z+1$, $B=2y-1$, $d=1$, $e=0$. The two actual-degree
resultants are $\Res_z(A,r)=1$ and $\Res_y(p,B)=-1$.
Restoring the nominal degree two of $A$ changes the first sign.
Here $T=q(0,-2)q(1,-2)=-1$. With the correction sign on the
right as in law~19 the common value is $1$. With that sign on
the left as in \eqref{th:nest:correction} it is $-1$.
\end{example}

\clearpage
\subsection{Rational resultants and discriminants}\label{ap:th:rat}\running{\thesubsection\quad Rational functions}

\begin{resultantdefinition}[Resultant of two rational functions]\label{ap:th:frac:ratquot}
Fix the affine coordinate $z$. For $F=f/g$ and $G=h/k$, with
$f,g,h,k$ nonzero polynomials, set
\[
 \boxed{\displaystyle
 \Res_{\rm rat}(F,G)
   =\frac{\Res(f,h)\Res(g,k)}{\Res(f,k)\Res(g,h)} .}
\]
A presentation is admissible if the denominator is nonzero.
The pair is in the domain if it has an admissible presentation.
Only finite zeros and poles enter this definition. For $k=1$ the
formula gives $\Res_{\rm rat}(f/g,h)=\Res(f,h)/\Res(g,h)$.
\end{resultantdefinition}

This quotient is the finite-valued part of the reduced
resultant of Gustafsson and Tkachev at infinity for the coordinate
$1/z$ \cite[preprint, \S9, Definition~4 and (78)]{GustafssonTkachev2009}.
We first justify the quotient on its own domain and then verify
the identification, including pairs with value zero.

\begin{proposition}[Independence of the rational presentations]\label{ap:rat:welldefined}
The value in Definition~\ref{ap:th:frac:ratquot} is independent of the
admissible presentations. Such presentations exist precisely when
no finite zero of either input is a pole of the other.
\end{proposition}
\begin{proof}
Reduce the two fractions to $p/q$ and $u/v$ with monic denominators.
These representatives are unique by coprimality. From $fq=gp$ we
obtain $q\mid g$, so $(f,g)=a(p,q)$ for a nonzero polynomial $a$.
Likewise $(h,k)=b(u,v)$. Multiplicativity of the polynomial resultant
gives
\[
 \begin{aligned}
 \Res(f,h)\Res(g,k)&=M\Res(p,u)\Res(q,v),\\
 \Res(f,k)\Res(g,h)&=M\Res(p,v)\Res(q,u),\\
 M&=\Res(a,b)^2\Res(a,u)\Res(a,v)\Res(p,b)\Res(q,b).
 \end{aligned}
\]
Admissibility implies $M\ne0$. Cancelling it proves independence,
even when the numerator is zero. It also shows that a pair is in the
domain precisely when no finite zero of either function is a pole
of the other. Indeed the reduced presentation itself then works.
\end{proof}

Write the reduced functions as
\[
 F=A\frac{P}{Q}=A\prod_{i=1}^{L}(z-a_i)^{\epsilon_i},\qquad
 G=B\frac{U}{V}=B\prod_{j=1}^{J}(z-b_j)^{\eta_j},
\]
where $P,Q,U,V$ are monic, $A,B\in\C^\times$, and each occurrence
of a zero has sign $+1$ and each occurrence of a pole sign $-1$.
For instance $p=AP$ and $q=Q$. Put
$s=\sum_i\epsilon_i=\deg P-\deg Q$ and $t=\sum_j\eta_j$.
We call $s$ the signed degree of $F$. It is the exponent in
$F(z)\sim Az^s$ at infinity, so signed degrees add under products
even after cancellation.

\begin{proposition}[The reduced resultant at infinity]\label{ap:rat:reduced}
Let $\sigma=1/z$. On the domain of Definition~\ref{ap:th:frac:ratquot},
\[
 \RR_{\sigma}(F,G)
 = A^t \prod_{i=1}^{L}G^{\epsilon_i}(a_i)
 = \Res_{\rm rat}(F,G),
\]
where $\RR_\sigma$ denotes the reduced resultant in
\cite[(78)]{GustafssonTkachev2009}. Its finite-valued domain
is precisely the domain of the affine quotient.
\end{proposition}

\begin{proof}
For a meromorphic germ $u$ at infinity write $\nu(u)$ for its order
in $\sigma$, with poles counted negatively. The local symbol is
\[
 \tau(u,v)=(-1)^{\nu(u)\nu(v)}
        \lim_{\sigma\to0}\frac{u^{\nu(v)}}{v^{\nu(u)}} .
\]
The powers cancel all orders, so this is a nonzero finite number.
The reduced prescription omits infinity from the evaluation
product and supplies the local factor
$\tau(\sigma,G)^{\nu(F)}/\tau(F,G)$. Here
$F=A\sigma^{-s}(1+O(\sigma))$ and
$G=B\sigma^{-t}(1+O(\sigma))$. Consequently
\[
 \tau(\sigma,G)=(-1)^t/B,\qquad
 \tau(F,G)=(-1)^{st}A^{-t}B^s,\qquad
 \frac{\tau(\sigma,G)^{-s}}{\tau(F,G)}=A^t.
\]
At a finite pole of $F$ evaluate $1/G$ instead of $G$.
A zero and a pole of opposite inputs at the same finite point
would give an infinite factor, either forcing infinity or making
the product inadmissible in the presence of a zero factor.
In their absence all factors are finite. This proves the
domain assertion and the first equality. More explicitly, in reduced
coordinates the two tests are $\Res(P,V)\ne0$ and $\Res(Q,U)\ne0$.
They exclude exactly the opposite-sign contacts. A same-sign
contact is allowed and gives value zero. If any presentation is
admissible, cancellation preserves the two nonvanishing tests,
since each reduced denominator resultant divides the original
one up to a nonzero constant. Conversely the reduced presentation
itself witnesses admissibility. Thus undefined products remain
distinct from finite products of value zero.

For the second, apply the polynomial root formula to
$\Res(AP,BU)/\Res(AP,V)$ and $\Res(Q,V)/\Res(Q,BU)$.
The first ratio contributes $A^{\deg U-\deg V}$ times the
values of $G$ on the zeros of $P$. The second contributes the
values of $1/G$ on the zeros of $Q$. Their product is the
affine quotient, without division by any zero value.
\end{proof}

The ordinary pairing on the compact sphere in
\S\ref{ap:th:gt} treats infinity as a divisor point. Two
nonconstant coprime polynomials illustrate the difference.
They share a pole at infinity, so that pairing vanishes,
whereas the reduced resultant is their nonzero polynomial
resultant.

\begin{resultantdefinition}[Affine rational discriminant]\label{ap:th:rat:disc}
For this reduced list put
\[
 \boxed{\displaystyle
 \Disc_{\rm rat}(F)=A^{2s-2}
        \prod_{i<j}(a_i-a_j)^{2\epsilon_i\epsilon_j}
       =A^{2s-2}\frac{\Disc(P)\Disc(Q)}{\Res(P,Q)^2}.}
\]
\end{resultantdefinition}
The second expression follows by separating the pairs of zeros,
pairs of poles and mixed pairs. Reduction ensures that its denominator
is nonzero. Even exponents remove dependence on the ordering. The
normalization recovers the polynomial discriminant, including
$\Disc_{\rm rat}(A)=A^{-2}$ for constants, and gives the exact
product law below. For $A=1$ and $\deg P=\deg Q=d$, the convention
of Gustafsson and Tkachev for the rational self-resultant gives
$\operatorname{Dis}_{{\rm GT},z}(P/Q)=(-1)^d\Disc_{\rm rat}(P/Q)$
by their formula \cite[\S5.2, (37)]{GustafssonTkachev2009}.

Write $R=\Res_{\rm rat}$. All statements about values of $R$
presuppose admissibility unless a domain is being determined.

\paragraph{1. Determinant.}\label{ap:law:2:1}
\textbf{Yes, as a ratio of two Sylvester block determinants.}
Let $S$ denote the polynomial Sylvester matrix. Form the block sums
\[
 S_+=S(p,u)\oplus S(q,v),\qquad
 S_-=S(p,v)\oplus S(q,u).
\]
Then $R(F,G)=\det S_+/\det S_-=\det(S_-^{-1}S_+)$.
The two sizes coincide because both sum the four degrees. The
entries generally have denominators. Indeed $R(z-a,1/(z-b))=1/(a-b)$
cannot be a determinant with entries polynomial in $a,b$.

\paragraph{2. Common roots.}\label{ap:law:2:2}
\textbf{No. A common finite pole also gives zero.}
The two numerator factors show that the value is zero exactly at
a common finite zero or a common finite pole. A test solely for common
zeros would fail already for $F=G=1/z$.

\paragraph{3. Multiplicity and rank.}\label{ap:law:2:3}
\textbf{Yes, counting shared finite zeros and shared finite poles together.}
The corank of $S_-^{-1}S_+$ equals
$\deg\gcd(P,U)+\deg\gcd(Q,V)$ by the direct sum and the polynomial
rank formula. For a matrix of size $N$ this is at least $j$,
$1\le j\le N$, precisely when all minors of size $N-j+1$ vanish.

\paragraph{4. B\'ezout identities.}\label{ap:law:2:4}
\textbf{Yes, with separate identities for the two numerators and the two denominators.}
The criterion for $R(F,G)\ne0$ is simultaneous polynomial solvability
of $pX+uY=1$ and $qZ+vW=1$. Both statements are exactly coprimality
of the respective pairs. Multiplying the polynomial identities with
right sides $\Res(p,u)$ and $\Res(q,v)$ by the complementary
numerator factor divided by $\det S_-$ gives two identities with
right side $R(F,G)$. Constant pairs allow the same conclusion by
division by a nonzero constant. Unrestricted rational coefficients
in $FX+GY=1$ give no test since $X=1/F$, $Y=0$ always work.

\paragraph{5. Product over roots.}\label{ap:law:2:5}
\textbf{Yes, using signed orders at finite points.}
Apply the polynomial formula to the four factors. The leading
coefficients contribute the differences of the two degrees, and
the opposite signs put a difference in the denominator. Thus
\begin{equation}\label{ap:th:rat:product}
 R(F,G)=A^t B^s\prod_{i,j}(a_i-b_j)^{\epsilon_i\eta_j}
       =A^t\prod_i G^{\epsilon_i}(a_i).
\end{equation}
Here $G^{-1}(a)$ means evaluation of the reciprocal, which is zero
at a pole of $G$. No infinite values enter the final product.

\paragraph{6. Irreducibility.}\label{ap:law:2:6}
\textbf{No. Shared zeros and shared poles can give distinct components.}
For $F=(z-a)/(z-b)$ and $G=(z-c)/(z-d)$ the numerator is
$(a-c)(b-d)$. On the open set where the fractions are reduced and
the denominator $(a-d)(b-c)$ is nonzero, either factor can vanish
alone. Hence irreducibility fails in general.

\paragraph{7. Multiplicativity.}\label{ap:law:2:7}
\textbf{Yes, for admissible pairs.}
If $(F_1,G)$ and $(F_2,G)$ are admissible, so is $(F_1F_2,G)$,
and $R(F_1F_2,G)=R(F_1,G)R(F_2,G)$. In the root formula the
lists concatenate. At a cancellation point between $F_1$ and
$F_2$, $G$ is finite and nonzero by the two domain assumptions,
so the factors there cancel exactly. The same proof applies to the
second argument.

\paragraph{8. Bihomogeneity.}\label{ap:law:2:8}
\textbf{Yes, with signed degrees in place of polynomial degrees.}
Replacing $A,B$ by $\lambda A,\mu B$ gives
$R(\lambda F,\mu G)=\lambda^t\mu^s R(F,G)$ for nonzero scalars.
These exponents can be negative.

\paragraph{9. Interchange.}\label{ap:law:2:9}
\textbf{Yes. Signed degrees determine the sign.}
Reversing the differences multiplies the product by
$(-1)^{\sum_{i,j}\epsilon_i\eta_j}=(-1)^{st}$.

\paragraph{10. Shears.}\label{ap:law:2:10}
\textbf{No in general. Even a degree-preserving shear can create a common pole.}
For $\widetilde G=G+HF$, the value is unchanged if the signed degree
of $G$ is preserved and $HF$ vanishes at every finite zero and pole
of $F$. Indeed all the evaluations in \eqref{ap:th:rat:product}
are unchanged, including reciprocal values at poles. The degree
condition alone is insufficient. Take $F=1/z$, $G=1/(z-1)$ and
$H=1$. Both $G$ and $G+F$ have signed degree $-1$, yet
$R(F,G)=-1$ and $R(F,G+F)=0$ because the sum has a pole at zero.

\paragraph{11. Linear combinations.}\label{ap:law:2:11}
\textbf{No. A determinant-one shear already gives a counterexample.}
The same shear has determinant one and both inputs have equal
signed degree. It disproves a general determinant-power rule for
mixing. Diagonal matrices and interchanges still obey laws~8 and~9.

\paragraph{12. Changes of variables.}\label{ap:law:2:12}
\textbf{Yes for affine maps. Moving infinity can change the rule.}
For $T(z)=\alpha z+\beta$, $\alpha\ne0$, the leading scalars
become $A\alpha^s,B\alpha^t$ and each difference is divided by
$\alpha$. Hence $R(F\circ T,G\circ T)=\alpha^{st}R(F,G)$.
A M\"obius map can bring infinity into the finite plane.
For $F=z$, $G=z-1$ the original value is $G(0)=-1$.
After $T=1/z$ the value is zero because $1/z$ and $(1-z)/z$
share a finite pole at zero. Thus no
nonzero determinant factor suffices in general.

\paragraph{13. Derivative and discriminant.}\label{ap:law:2:13}
\textbf{Yes, if one differentiates the reciprocal at each pole.}
Differentiating the function that vanishes at each point gives
\[
 \Disc_{\rm rat}(F)=(-1)^{L(L-1)/2} A^{s-2}
          \prod_{i=1}^L (F^{\epsilon_i})'(a_i).
\]
For simple entries each derivative is
$A^{\epsilon_i}\prod_{j\ne i}(a_i-a_j)^{\epsilon_i\epsilon_j}$.
Pairing opposite differences gives one minus sign per pair.
At a multiple zero or pole the corresponding derivative vanishes,
as does the discriminant. In particular this detects precisely
repetitions of either sign. A direct substitution of $F'$ as the
second input of $R$ fails, since even $1/z$ and its derivative
share a pole.

\paragraph{14. Discriminant of a product.}\label{ap:law:2:14}
\textbf{Yes, when the two factors form an admissible pair.}
For an admissible pair no cancellation occurs in $FG$. Separating
within-list and cross-list differences and using
$(AB)^{2(s+t)-2}=A^{2s-2}B^{2t-2}(A^tB^s)^2$ gives
\[
 \Disc_{\rm rat}(FG)=
 \Disc_{\rm rat}(F)\Disc_{\rm rat}(G) R(F,G)^2 .
\]
Common zeros and common poles are allowed.

\paragraph{15. Division and quotients.}\label{ap:law:2:15}
\textbf{Yes, provided the four pairings exist and both denominator factors are nonzero.}
For four rational functions one obtains
\[
 R(F/H,G/K)=\frac{R(F,G)R(H,K)}{R(F,K)R(H,G)}
\]
if all four values exist and the denominator is nonzero. Indeed
inversion reverses every sign and inverts the leading scalar.
Inverting both arguments preserves the value, and inverting one
reciprocates a nonzero value. Law~7 now applies to the four pairs.

\paragraph{16. Cancellation.}\label{ap:law:2:16}
\textbf{Yes. Reduce the fractions before testing admissibility.}
The proof of independence permits cancellation in either fraction
before applying the test. For $F=z/z$, $G=z$ this changes a formal
$0/0$ to $R(1,z)=1$. By contrast $F=z$, $G=1/z$ still have an
opposite-sign contact after reduction. No admissible presentation
exists. Thus cancellation can enlarge the domain of a displayed
formula but cannot remove a contact of the reduced functions.

\paragraph{17. Successive elimination.}\label{ap:law:2:17}
\textbf{Yes, if specialization at the outer roots preserves the degrees, reduced fractions and nonzero denominator.}
Compute $E(w)=R_z(F(z,w),G(z,w))$ over $\C(w)$ using reduced
representatives with coefficients rational in $w$. Suppose
$E\not\equiv0$ and let $H(w)$ be a nonconstant polynomial.
At each root $b$ of $H$, assume that all four polynomials in $z$
specialize without poles of their coefficients or loss of degree,
that both presentations remain reduced, and that the denominator
of the quotient formula stays nonzero. Then
\[
 R_w(H,E)=0
 \quad\Longleftrightarrow\quad
 \text{at some } b \text{ with } H(b)=0,\
 F(\cdot,b),G(\cdot,b)\text{ share a finite zero or pole}.
\]
Indeed the four determinants specialize entry by entry. Hence $E$
is regular at each $b$ with value the specialized resultant, and
law~2 applies twice. When $E\equiv0$, each such specialization
has a contact but a second rational resultant with zero as input
is outside our definition.

\paragraph{18. Associativity along a chain.}\label{ap:law:2:18}
\textbf{Yes, for well-defined grid values and the expected signed degrees.}
Take nonzero rational functions $F(y),G(y,z),H(z)$. Denote the
signed degrees of $F,H$ by $k,m$, their leading scalars by $a,c$,
and their signed lists by $(\lambda_i,\epsilon_i)$ and
$(\mu_j,\eta_j)$. Let $\ell,n$ be the signed degrees of $G$ in
$y,z$, each computed over the field of the other variable.
Assume the first eliminations in both orders exist and give
nonzero rational functions
\[
 U(z)=R_y(F,G),\qquad V(y)=R_z(G,H).
\]
At each grid point $(\lambda_i,\mu_j)$ require that the reduced
bivariate polynomial numerator and denominator of $G$ do not vanish together
and that $G^{\epsilon_i\eta_j}$ has finite value there. Put
$T=\prod_{i,j}G^{\epsilon_i\eta_j}(\lambda_i,\mu_j)$.
If the signed degrees of $U,V$ are $kn,\ell m$, respectively, then
\[
 R_z(U,H)=R_y(F,V)=(-1)^{kmn}a^{\ell m}c^{kn}T .
\]
The degree conditions follow in particular if all the specialized
functions $G(\lambda_i,z)$ and $G(y,\mu_j)$ retain their respective
signed degrees $n,\ell$, since signed degrees add under products.
The following calculation proves the assertion and specifies the
correction in general.

\paragraph{19. Degree changes.}\label{ap:law:2:19}
\textbf{A correction is needed when the signed degrees change.}
Write $\alpha,\beta$ for the actual signed degrees of $U,V$ and
put $d=kn-\alpha$, $e=\ell m-\beta$, which may have either sign.
Laws~5 and~9 give
\[
 U(z)=a^\ell\prod_i G^{\epsilon_i}(\lambda_i,z),\qquad
 V(y)=(-1)^{nm}c^n\prod_j G^{\eta_j}(y,\mu_j).
\]
Thus $U^{\eta_j}$ is regular at $\mu_j$ and $V^{\epsilon_i}$
at $\lambda_i$ by the grid hypothesis. Applying the same laws
again gives
\[
 R_z(U,H)=(-1)^{m\alpha}c^\alpha a^{\ell m}T,\qquad
 R_y(F,V)=(-1)^{kmn}a^\beta c^{kn}T .
\]
Consequently $c^d R_z(U,H)=(-1)^{md}a^e R_y(F,V)$, even when
$T=0$. For instance take $F=2y-1$, $G=(z^2+y^2(z-1)+y)/(z+1)$
and $H=z-1$. Then $U=(4z^2+z+1)/(z+1)$ and $V=-(y+1)/2$.
The two values are $-3$ and $-3/2$, with $d=0$ and $e=1$.

\paragraph{20. A common root of three inputs.}\label{ap:law:2:20}
\textbf{Yes, provided the pencil is regular on the finite support and never vanishes identically at a pole.}
Let $F,G,H$ be nonzero rational functions of $z$. Suppose $G,H$
are regular at every finite zero and pole of $F$ and do not vanish
together at any pole of $F$. Use an indeterminate $x$ and let
$j$ be the signed degree in $z$ of $G+xH$ over $\C(x)$. By law~5,
\[
 R_z(F,G+xH)
 =A^j\,
 \frac{\prod_{\epsilon_i=1}(G(a_i)+xH(a_i))}
      {\prod_{\epsilon_i=-1}(G(a_i)+xH(a_i))}.
\]
The denominator is a nonzero polynomial in $x$. A product of
linear polynomials vanishes identically exactly when one factor
does. Thus the rational function of $x$ vanishes identically
exactly when the three functions have a common finite zero.
Applying the same argument to the three reciprocals under the
corresponding hypotheses tests for a common finite pole.

\clearpage
\subsection{Normalized scalar resultant and discriminant for holomorphic functions}\label{ap:th:normalized}
\running{\thesubsection\quad Holomorphic functions}

Fix $r>0$ and write $D_r=\{z:|z|<r\}$. An admissible input $F$ is
holomorphic on a neighborhood of $\overline D_r$ and nonzero on
$|z|=r$. In particular, if $F$ is holomorphic on the unit disk, we
can take any $0<r<1$ avoiding its zeros on the circle. Put
\[
 Z_F(z)=\prod_{a\in D_r,\,F(a)=0}(z-a),\qquad
 U_F=F/Z_F,\qquad c_F=U_F(0),\qquad \Pi_F=c_FZ_F .
\]
The root list is finite by compactness, with repetitions according
to order. Thus $U_F$ extends across the zeros and is a unit, that is,
holomorphic and nowhere zero near $\overline D_r$. The polynomial
$\Pi_F$ has the same first nonzero Taylor term at zero as $F$.
Indeed if $Z_F=z^k V$ with $V(0)\ne0$, their leading
coefficient is $U_F(0)V(0)$ in both cases. All four symbols
depend on the radius.

\begin{resultantdefinition}[Holomorphic inputs on a disk]\label{ap:th:resultant:value}
For two such inputs of interior zero counts $m,n$ put
\[
 \boxed{\quad \Res^{\mathrm{norm}}_r(F,G)
   :=\Res(\Pi_F,\Pi_G)=c_F^n c_G^m\Res(Z_F,Z_G).\quad}
\]
The corresponding normalized discriminant is
\[
 \Disc^{\mathrm{norm}}_r(F):=\Disc(\Pi_F)
     =c_F^{2m-2}\Disc(Z_F).
\]
In particular $\Disc^{\mathrm{norm}}_r(F)=c_F^{-2}$ for $m=0$ under
the constant convention of the polynomial case.
\end{resultantdefinition}

\begin{remark}[Polynomial values and holomorphic dependence]\label{ap:hol:dependence}
For polynomials with all roots inside the contour, these are exactly
the classical values.

Both normalized values depend holomorphically on the inputs by the polynomial determinant and derivative identities once the model coefficients are holomorphic. Indeed,
the counts are locally constant by the argument principle, and the
power sums of the interior roots are
\[
 \frac{1}{2\pi i}\int_{|z|=r} z^j\frac{F'(z)}{F(z)}\,\dd z .
\]
Newton's identities give the coefficients of $Z_F$ holomorphically.
Cauchy's formula applied to $F/Z_F$ on the same circle gives $c_F$,
including at a zero of $F$ at the origin. The integrals are holomorphic in
families since the denominator stays bounded away from zero
on the compact contour locally in the parameters.
For continuity in the compact-open topology fix $r<s<R$.
Cauchy's estimate bounds the change in $F'$ on the contour
by $\sup_{|z|\le s}|\Delta F(z)|/(s-r)$, where $\Delta F$
denotes the change in $F$. For a sufficiently small change,
$|F+\Delta F|$ there is at least half the old minimum. Hence
the power sums vary continuously. Newton's identities give
coefficientwise continuity of $Z_F$, which also has positive
minimum modulus on the contour. The integral for $c_F$ is
therefore continuous. The same proof applies to $G$, and taking
polynomial determinants preserves continuity.
\end{remark}

\paragraph{1. Determinant.}\label{ap:law:3:1}
\textbf{Yes. Use the Sylvester matrix of the two disk models.}
By definition $\Res^{\mathrm{norm}}_r(F,G)$ is the determinant of the Sylvester matrix
of $\Pi_F,\Pi_G$, of size $m+n$. Its entries depend on the selected zeros
and units.

\paragraph{2. Common roots.}\label{ap:law:3:2}
\textbf{Yes, for common zeros inside the chosen disk.}
The model polynomials have precisely the prescribed interior roots.
Hence $\Res^{\mathrm{norm}}_r(F,G)=0$ exactly when the functions share a zero in $D_r$.
For example, when $r<2$, $F=G=z-2$ gives $\Res^{\mathrm{norm}}_r(F,G)=1$ despite the common root at $2$.

\paragraph{3. Multiplicity and rank.}\label{ap:law:3:3}
\textbf{Yes. The model matrix counts shared interior multiplicities.}
The model preserves all interior orders. By the polynomial rank law,
the corank is $\sum_{a\in D_r}\min(\ord_a F,\ord_a G)$.
For $1\le j\le\min(m,n)$ this sum is at least $j$ exactly when all minors of size $m+n-j+1$ vanish.

\paragraph{4. B\'ezout identities.}\label{ap:law:3:4}
\textbf{Yes. The coefficients can be chosen holomorphic near the closed disk.}
For $m+n>0$ take $\Pi_Fu+\Pi_Gv=\Res^{\mathrm{norm}}_r(F,G)$ from the polynomial adjugate.
Then $F(c_Fu/U_F)+G(c_Gv/U_G)=\Res^{\mathrm{norm}}_r(F,G)$ near the closed disk.
For $m=n=0$ use $F/F=1$. Thus a holomorphic B\'ezout identity
with right side $1$ exists there precisely when $\Res^{\mathrm{norm}}_r(F,G)\ne0$,
since a common zero precludes it.

\paragraph{5. Product over roots.}\label{ap:law:3:5}
\textbf{Yes, with a correction for the zero-free factors.}
For the interior root lists $(a_i),(b_j)$, the polynomial formula gives
\begin{equation}\label{ap:th:norm:unitproduct}
 \Res^{\mathrm{norm}}_r(F,G)=c_F^nc_G^m\prod_{i,j}(a_i-b_j)
   =C_r(F,G)\prod_i G(a_i),\qquad
 C_r(F,G)=\frac{c_F^nc_G^m}{\prod_i U_G(a_i)} .
\end{equation}
The correction is a unit, even at common zeros. This follows by
substitution of $G=Z_GU_G$, with no division by a root difference.

\paragraph{6. Irreducibility.}\label{ap:law:3:6}
\textbf{Yes, up to holomorphic units on a domain with fixed positive zero counts.}
Fix $R>r$. In the space of pairs holomorphic on $D_R$, with the
topology of uniform convergence on compact sets, take the open
set of admissible pairs with fixed counts $m,n>0$. There $\Res^{\mathrm{norm}}_r$ is
irreducible up to holomorphic units. Here holomorphic dependence
means continuity and holomorphy on complex lines. The contour
formulas above have these properties and also apply to holomorphic
families. Every pair of germs near $\overline D_r$ has representatives
on some such $D_R$.

Let $\mathcal U$ be the set of holomorphic functions on $D_R$
without zeros on $\overline D_r$. It is open and path connected,
since $U(tz)$ for $0\le t\le1$ joins $U$ continuously to $U(0)$,
and $\C^\times$ is path connected. Map
$D_r^m\times D_r^n\times\mathcal U^2$ onto the pair domain by
multiplying the monic root polynomials by the two units. This map
is polynomial in its parameters. If $\Res^{\mathrm{norm}}_r=AB$ is a holomorphic
factorization, the pullbacks are holomorphic along each line
in the parameters. Indeed each such line maps into a finite-dimensional
polynomial family, where the usual holomorphic calculus applies.

On the connected slice $a_1=b_1$ the product vanishes. If $A$
does not vanish identically there, it is nonzero on some open
subset, so $B$ vanishes there and hence on the entire slice.
After relabeling the factors, assume $A$ vanishes on the slice. Here the identity
principle follows by restricting to lines in convex neighborhoods
and continuing along a path. Permuting labels makes the same
factor vanish on each $a_i=b_j$. Fix the units and divide that
factor successively by the linear factors $a_i-b_j$, using Taylor
expansion across each hyperplane. Each remaining vanishing holds
off the previous hyperplanes and then everywhere on its slice by
continuity. After cancellation in \eqref{ap:th:norm:unitproduct},
the quotient times the pullback of $B$ equals $c_F^nc_G^m$
everywhere by continuity. Hence $B$ has no zero. Surjectivity
of the parametrization proves the claim. If either count is zero,
the resultant is already a unit.

\paragraph{7. Multiplicativity.}\label{ap:law:3:7}
\textbf{Yes, in either argument.}
The identities $Z_{FH}=Z_FZ_H$ and $U_{FH}=U_FU_H$ imply
$\Pi_{FH}=\Pi_F\Pi_H$. Thus $\Res^{\mathrm{norm}}_r(FH,G)=\Res^{\mathrm{norm}}_r(F,G)\Res^{\mathrm{norm}}_r(H,G)$ and likewise
in the second entry. Products need only be holomorphic near the disk.

\paragraph{8. Bihomogeneity.}\label{ap:law:3:8}
\textbf{Yes. The two interior zero counts give the exponents.}
For nonzero scalars $\lambda,\mu$, the identities
$\Pi_{\lambda F}=\lambda \Pi_F$ and $\Pi_{\mu G}=\mu\Pi_G$ imply
\[
 \Res^{\mathrm{norm}}_r(\lambda F,\mu G)
 =\lambda^n\mu^m\Res^{\mathrm{norm}}_r(F,G).
\]

\paragraph{9. Interchange.}\label{ap:law:3:9}
\textbf{Yes. The sign depends on the interior zero counts.}
Reversing the $mn$ differences in \eqref{ap:th:norm:unitproduct}
gives
\[
 \Res^{\mathrm{norm}}_r(G,F)=(-1)^{mn}\Res^{\mathrm{norm}}_r(F,G).
\]

\paragraph{10. Shears.}\label{ap:law:3:10}
\textbf{No. A shear can change the normalization even if it preserves both counts.}
Replacing $G$ by $G+HF$ with $H$ holomorphic preserves the values
at the $a_i$. For admissible inputs the multiplier is therefore
$C_r(F,G+HF)/C_r(F,G)$. It need not be one, even for constant $H$
and equal counts. Let $F=z-a$, $G=e^z(z-b)$ with $0<a<b<r$.
For small $t$, $G+tF$ has one interior root $b_t$, with
$b_0=b$ and $b'_0=(a-b)e^{-b}$ by implicit differentiation.
Since $c_{G+tF}=(b+ta)/b_t$,
\[
 \left.\frac{\dd}{\dd t} \Res^{\mathrm{norm}}_r(F,G+tF)\right|_{t=0}
 =\left.\frac{\dd}{\dd t}\left((b+ta)\frac{a-b_t}{b_t}\right)
   \right|_{t=0}
 =\frac{a(a-b)}{b}(1-e^{-b})\ne0 .
\]

\paragraph{11. Linear combinations.}\label{ap:law:3:11}
\textbf{Only the common zeros and their shared orders are invariant in general.}
An invertible constant mixing preserves the simultaneous zero set
by applying its inverse, and preserves the smaller order at each zero
by the same argument after division by the common power. Thus the
vanishing and corank tests survive whenever both outputs are admissible.
The example in law~10 has determinant-one mixing, so the classical
equal-degree multiplier fails for the scalar.

\paragraph{12. Changes of variables.}\label{ap:law:3:12}
\textbf{Yes for dilations with the radius adjusted. Disk automorphisms can require extra unit factors.}
For $\lambda\ne0$ and admissible radii,
$\Res^{\mathrm{norm}}_r(F(\lambda\,\cdot),G(\lambda\,\cdot))
=\lambda^{mn}\Res^{\mathrm{norm}}_{|\lambda|r}(F,G)$, with counts on the latter disk.
Indeed the models transform by the same substitution. More generally
let $\phi(z)=(\alpha z+\beta)/(\gamma z+1)$ be an automorphism of
$D_r$. These coordinates cover all automorphisms. Indeed,
conjugate by dilation to the unit disk, send the image of zero
to zero by a disk factor and apply Schwarz's lemma to the map
and its inverse. The resulting rotation gives a fractional
linear formula whose denominator can be normalized at zero.
The polynomial $(\gamma z+1)^m Z_F(\phi(z))$ has all $m$
roots inside, and its remaining factor in $F\circ\phi$ takes the
value $U_F(\beta)$ at zero. Thus its product with $U_F(\beta)$
is the new model. Applying the polynomial substitution law gives
\[
 \Res^{\mathrm{norm}}_r(F\circ\phi,G\circ\phi)
 =(\alpha-\beta\gamma)^{mn}
 \left(\frac{U_F(\beta)}{c_F}\right)^n
 \left(\frac{U_G(\beta)}{c_G}\right)^m \Res^{\mathrm{norm}}_r(F,G).
\]
For $F=ze^z$, $G=z-b$, $0<b<r$, the extra multiplier is $e^\beta$.

\paragraph{13. Derivative and discriminant.}\label{ap:law:3:13}
\textbf{Yes for the derivative of the model. The original derivative need not give the same scalar.}
For $m>0$,
\[
 \Disc^{\mathrm{norm}}_r(F)
 =(-1)^{m(m-1)/2}c_F^{-1}\Res^{\mathrm{norm}}_r(F,\Pi_F').
\]
Indeed $\Pi_F'$ has all its roots in $D_r$ since for $|z|\ge r$ the real
part of $z\Pi_F'(z)/\Pi_F(z)=\sum_i(1-a_i/z)^{-1}$ is positive.
Hence its model is itself and the classical identity applies.
The value vanishes precisely at a multiple interior zero. Using $F'$
in place of $\Pi_F'$ preserves this test when $F'$ is admissible,
but can change the scalar. For $F=e^z(z-a)$,
$0<a<\min(r,1-r)$, the derivative has no interior or contour zero,
so $\Res^{\mathrm{norm}}_r(F,F')=1-a$ while $\Disc^{\mathrm{norm}}_r(F)=1$.

\paragraph{14. Discriminant of a product.}\label{ap:law:3:14}
\textbf{Yes. The square of the normalized resultant gives the cross term.}
Applying the polynomial law to $\Pi_{FG}=\Pi_F\Pi_G$ gives
\[
 \Disc^{\mathrm{norm}}_r(FG)
 =\Disc^{\mathrm{norm}}_r(F)\Disc^{\mathrm{norm}}_r(G)\Res^{\mathrm{norm}}_r(F,G)^2 .
\]

\paragraph{15. Division and quotients.}\label{ap:law:3:15}
\textbf{Yes, when the quotient is holomorphic near the closed disk and the divisor in the formula is nonzero.}
Suppose $F,H,G$ are admissible and $F/H$ extends holomorphically
across the closed disk. This holds precisely when every interior
zero of $H$ is a zero of $F$ of at least the same order, by local
factorization. The extended quotient is nonzero on the circle.
Applying property~7 to $F=(F/H)H$ gives
\[
 \Res^{\mathrm{norm}}_r(F/H,G)=\frac{\Res^{\mathrm{norm}}_r(F,G)}{\Res^{\mathrm{norm}}_r(H,G)}
 \qquad\text{if } \Res^{\mathrm{norm}}_r(H,G)\ne0.
\]
The same proof in the second slot gives the other division rule.

\paragraph{16. Cancellation.}\label{ap:law:3:16}
\textbf{Yes, for defined ratios with nonzero denominator.}
For admissible $A,B,H,G$ one has
\[
 \frac{\Res^{\mathrm{norm}}_r(AH,G)}{\Res^{\mathrm{norm}}_r(BH,G)}
 =\frac{\Res^{\mathrm{norm}}_r(A,G)}{\Res^{\mathrm{norm}}_r(B,G)}
 \qquad\text{if }\Res^{\mathrm{norm}}_r(BH,G)\ne0 .
\]
The denominator is $\Res^{\mathrm{norm}}_r(B,G)\Res^{\mathrm{norm}}_r(H,G)$, so both factors are
nonzero and property~7 permits cancellation. The same argument
works in the second slot. If $H=G=z$, $A=2$ and $B=1$, the
unreduced ratio reads $0/0$, whereas the reduced ratio is $2$.

\paragraph{17. Successive elimination.}\label{ap:law:3:17}
\textbf{Yes for detecting a common point on admissible disks. The scalar can acquire a unit factor.}
Let $F(z,w),G(z,w)$ be holomorphic near
$\overline D_r\times\overline D_s$, neither vanishing for
$|z|=r$, $|w|\le s$. Set $E(w)=\Res^{\mathrm{norm}}_r(F(\cdot,w),G(\cdot,w))$.
The contour argument above proves holomorphy near $\overline D_s$.
If $E$ and $H(w)$ are admissible on this second disk, then
$\Res^{\mathrm{norm}}_s(H,E)=0$ exactly when $F(z,w)=G(z,w)=H(w)=0$ somewhere
in $D_r\times D_s$, by two applications of law~2. For $H=w-b$ with $|b|<s$,
law~5 gives $\Res^{\mathrm{norm}}_s(H,E)=E(b)c_E/U_E(b)$, so even one last root
can introduce a unit.

\paragraph{18. Associativity along a chain.}\label{ap:law:3:18}
\textbf{Yes on the full closed disks. Continuing locally defined inner results can break the equality.}
Consider the chain $p(y),Q(y,z),h(z)$ on disks $D_r,D_s$, with
inputs holomorphic near the corresponding closed sets. Suppose
$p,h$ are admissible with counts $k,m$, respectively. For both
inner results
\[
 A(z)=\Res^{\mathrm{norm}}_r(p,Q(\cdot,z)),\qquad B(y)=\Res^{\mathrm{norm}}_s(Q(y,\cdot),h)
\]
to be defined pointwise on the opposite closed disks, $Q$ must
be zero-free on both $|y|=r,\ |z|\le s$ and $|z|=s,\ |y|\le r$.
The number of interior $y$-zeros is then constant in $z$ by the
argument principle, and zero at $|z|=s$. Hence $Q$ is zero-free
throughout. Its models are constants, so $A(z)=Q(0,z)^k$,
$B(y)=Q(y,0)^m$, and both bracketings give $Q(0,0)^{km}$.

If inner expressions are computed only near the necessary outer
roots and then continued holomorphically, equality can fail. Take
\[
 r=s=\tfrac12,\quad p=y-\tfrac14,\quad
 Q=y-z-\tfrac58,\quad h=z-\tfrac18 .
\]
Near $z=1/8$ the $y$-root of $Q$ is outside, giving
$A(z)=-z-5/8$. Near $y=1/4$ its $z$-root is inside and
$B(y)=3/4-y$. Both continuations are zero-free on their closed
disks. Their models are the constants $A(0)$ and $B(0)$,
so $\Res^{\mathrm{norm}}_s(A,h)=-5/8$ and $\Res^{\mathrm{norm}}_r(p,B)=3/4$.

\paragraph{19. Degree changes.}\label{ap:law:3:19}
\textbf{Counts alone do not suffice. The correction also involves the units.}
Assume $A,B$ are admissible continuations on their respective
disks. Require agreement with the inner formulas of law~18 on
nonempty open subsets of $D_s$ and $D_r$ containing, respectively,
the outer root lists $(b_j)$ of $h$ and $(a_i)$ of $p$. If a list is empty, the
corresponding open set must still be specified. Otherwise there
is no germ from which to continue.
Let $e$ count the interior roots of $A$ and $n_i$ those of
$Q(a_i,\cdot)$. With $T=\prod_{i,j}Q(a_i,b_j)$, laws~5 and~9 give
\[
 \begin{aligned}
 \Res^{\mathrm{norm}}_s(A,h)&=(-1)^{me} C_s(h,A)
             \prod_j C_r(p,Q(\cdot,b_j))\,T,\\
 \Res^{\mathrm{norm}}_r(p,B)&=(-1)^{m\sum_i n_i} C_r(p,B)
             \prod_i C_s(h,Q(a_i,\cdot))\,T .
 \end{aligned}
\]
Indeed the first line evaluates $A$ at all $b_j$, the second
evaluates $B$ at all $a_i$. Swapping the arguments to put each
root list first gives the indicated signs. No factor of $T$ was
cancelled.

For polynomial inputs suppose all roots of $p,h$ lie inside
their respective circles. On the specified open sets suppose each
slice of $Q$ has full degree in the eliminated variable and all
its roots lie inside the corresponding circle. The inner models
then equal the polynomials, so the two Sylvester determinants
of the prescribed degrees agree with the inner expressions there.
These determinants are polynomials in the parameter. Uniqueness
therefore identifies them with $A,B$ on the respective disks,
regardless of where the roots of $A,B$ lie. If the outer models
also retain all roots of $A,B$, the two outer resultants are the
actual-degree polynomial resultants and obey
Proposition~\ref{th:nest:degrees}.

To see why counts alone cannot determine
the correction, keep $r=s=1/2$, $p=y-1/4$, $h=z-1/8$ and set
\[
 Q_t(y,z)=\frac{y-z-t}{1/8-t},\qquad t\in\{5/8,2/3\}.
\]
Both choices give $T=Q_t(1/4,1/8)=1$. At $z=1/8$ the $y$-root
$t+1/8$ is outside the disk. At $y=1/4$ the $z$-root $1/4-t$
is inside. Both strict inequalities persist on open neighborhoods.
Thus the first slice has a constant model, whereas the second
retains its full degree. The continuations are
\[
 A_t(z)=\frac{-z-t}{1/8-t},\qquad B_t(y)=\frac{t+1/8-y}{1/8-t}.
\]
Both are zero-free on the closed disks. Their models are their
values at zero. The two outer results, in the order displayed
above, are therefore $(5/4,-3/2)$ and $(16/13,-19/13)$,
respectively. All counts agree, yet the ratios are $-5/6$
and $-16/19$.

\paragraph{20. A common root of three inputs.}\label{ap:law:3:20}
\textbf{Yes, on any nonempty open set of admissible pencil parameters.}
Fix admissible $F$ and holomorphic $G,H$ near $\overline D_r$.
On any nonempty open set of $t$ for which $G+tH$ is admissible,
\[
 \Res^{\mathrm{norm}}_r(F,G+tH)=C_r(F,G+tH)\prod_i\bigl(G(a_i)+tH(a_i)\bigr).
\]
The first factor never vanishes. On that open set the polynomial product vanishes
identically precisely when one linear factor does, equivalently
when $F,G,H$ share an interior zero. If there are no admissible
parameters, for instance $G=H=z-r$, this test supplies no data.

\clearpage
\subsection{Normalized scalar resultant and discriminant for meromorphic functions}\label{ap:th:mer:normalized}
\running{\thesubsection\quad Meromorphic functions on a disk}

Fix $r>0$. Let $F,G$ be nonzero meromorphic functions near
$\overline D_r$, with neither zeros nor poles on its boundary.
List the interior zeros and poles of $F$ with repetitions as
$(a_i,\epsilon_i)_{i=1}^L$, assigning $+1$ to zeros and $-1$ to
poles. Set $s_F=\sum_i\epsilon_i$. Write $Z_F,P_F$ for the monic
polynomials of its zeros and poles, respectively. Then
\[
 F=U_F Z_F/P_F,\qquad c_F=U_F(0),\qquad \Pi_F=c_F Z_F/P_F.
\]
Indeed $U_F=FP_F/Z_F$ extends to a holomorphic unit near the
closed disk by removal of the exact orders. This gives a quotient
of holomorphic functions for every input. Use $(b_j,\eta_j)$ for
the corresponding list of $G$.

\begin{resultantdefinition}[Normalized meromorphic resultant and discriminant]\label{ap:th:mer:def}
A pair is admissible if no interior zero of either input is a pole
of the other. For an admissible pair define
\[
 \boxed{\Res^{\mathrm{norm}}_r(F,G)
                  :=\Res_{\rm rat}(\Pi_F,\Pi_G).}
\]
Equivalently, if $F=f/g$ and $G=h/k$ have holomorphic entries
nonvanishing on the circle and the displayed denominator is nonzero,
\[
 \boxed{\displaystyle
 \Res^{\mathrm{norm}}_r(f/g,h/k)=
 \frac{\Res^{\mathrm{norm}}_r(f,h)\Res^{\mathrm{norm}}_r(g,k)}{\Res^{\mathrm{norm}}_r(f,k)\Res^{\mathrm{norm}}_r(g,h)}.}
\]
For a single input define
\[
 \boxed{\displaystyle
 \Disc^{\mathrm{norm}}_r(F)=\Disc_{\rm rat}(\Pi_F)
   =c_F^{2s_F-2}\frac{\Disc(Z_F)\Disc(P_F)}{\Res(Z_F,P_F)^2}.}
\]
\end{resultantdefinition}

\begin{proposition}[Independence of the meromorphic presentations]\label{ap:mer:welldefined}
The quotient in Definition~\ref{ap:th:mer:def} agrees with the
resultant of the reduced models whenever its denominator is nonzero.
Such a presentation exists exactly when neither function has an
interior zero at a pole of the other. The discriminant also depends
only on the meromorphic function.
\end{proposition}
\begin{proof}
For any such representation of $F$, subtracting orders gives
$Z_f/Z_g=Z_F/P_F$ after cancellation. Thus $U_f/U_g=U_F$
and $\Pi_f/\Pi_g=\Pi_F$. The same holds for $G$.
Definition~\ref{ap:th:frac:ratquot} now gives the quotient formula
and independence of both presentations, even for zero numerator.
Conversely, an admissible pair has the presentations
$(U_F Z_F)/P_F$ and $(U_G Z_G)/P_G$, whose cross denominators
are nonzero by the holomorphic common-root test. A zero at a pole
of the other input would persist in the models and exclude every
presentation. Finally, $Z_F$ and $P_F$ are coprime, so the
discriminant is intrinsic. If there are no poles, both definitions
reduce to those of \S\ref{ap:th:normalized}.
\end{proof}

In particular Proposition~\ref{ap:rat:reduced} gives
\[
 \Res^{\mathrm{norm}}_r(F,G)
     =\RR_{1/z}(\Pi_F,\Pi_G)
     =c_F^{s_G}\prod_i \Pi_G^{\epsilon_i}(a_i).
\]
Indeed $\Pi_F$ has leading scalar $c_F$ at infinity, and all
finite divisor entries of the rational models belong to $D_r$.
Thus the choice specific to the disk is the passage to the two
models with their units evaluated at zero. The pairing applied
to them is the reduced sphere pairing. This description uses
no continuation of $F,G$ themselves outside their given domains.

\paragraph{1. Determinant.}\label{ap:law:4:1}
\textbf{Yes. The determinant uses two blocks for like signs and two for opposite signs.}
Put $A_F=c_F Z_F$, $A_G=c_G Z_G$. With $S$ the Sylvester matrix,
let
\[
 S_+=S(A_F,A_G)\oplus S(P_F,P_G),\qquad
 S_-=S(A_F,P_G)\oplus S(P_F,A_G).
\]
Both sizes equal the combined list length $N$. Admissibility makes
$S_-$ invertible, so $\Res^{\mathrm{norm}}_r(F,G)=\det(S_-^{-1}S_+)$ by block
multiplication of determinants.

\paragraph{2. Common roots.}\label{ap:law:4:2}
\textbf{No. A common interior pole also gives zero.}
The two diagonal blocks of $S_+$ test for a common interior zero
and a common interior pole. Thus either contact gives zero, and
these are the only ways the resultant can vanish on its domain.

\paragraph{3. Multiplicity and rank.}\label{ap:law:4:3}
\textbf{Yes, counting shared interior zeros and poles separately.}
The corank of $S_-^{-1}S_+$ is
$\deg\gcd(Z_F,Z_G)+\deg\gcd(P_F,P_G)$ by the polynomial rank
formula applied to the two blocks. For $1\le j\le N$ the sum
is at least $j$ exactly when all minors of size $N-j+1$ vanish.

\paragraph{4. B\'ezout identities.}\label{ap:law:4:4}
\textbf{Yes. Two holomorphic B\'ezout identities are required after clearing the poles.}
Nonvanishing is equivalent to simultaneous solvability of
\[
 (FP_F)u+(GP_G)v=1,\qquad P_F x+P_G y=1
\]
with holomorphic coefficients near $\overline D_r$. Indeed the
first pair has the interior zeros of $F,G$ and the second their
poles. Apply the holomorphic B\'ezout criterion twice.
An identity of holomorphic germs holding on the closed disk
holds on an open neighborhood as well, by the identity theorem
on the connected component containing the disk. With
meromorphic coefficients $Fu+Gv=1$ alone is always solvable
by $u=1/F$, $v=0$.

\paragraph{5. Product over roots.}\label{ap:law:4:5}
\textbf{Yes, with signed orders and a correction for the units.}
Applying \eqref{ap:th:rat:product} to the models and substituting
$\Pi_G=c_G G/U_G$ gives
\[
 \begin{aligned}
 \Res^{\mathrm{norm}}_r(F,G)&=c_F^{s_G}c_G^{s_F}
    \prod_{i,j}(a_i-b_j)^{\epsilon_i\eta_j}
    =C_r(F,G)\prod_i G^{\epsilon_i}(a_i),\\
 C_r(F,G)&=c_F^{s_G}c_G^{s_F}
             \prod_i U_G(a_i)^{-\epsilon_i}\ne0 .
 \end{aligned}
\]
At a pole of $F$ we evaluate the reciprocal of $G$, which is
regular there by admissibility.

\paragraph{6. Irreducibility.}\label{ap:law:4:6}
\textbf{No. Common zeros and common poles can give separate factors.}
In the family $F=U(z)(z-a)/(z-b)$, $G=V(z)(z-c)/(z-d)$,
with $U,V$ holomorphic units and all four points inside, suppose
$a\ne b$, $c\ne d$, $a\ne d$ and $b\ne c$. The scalar is
$(a-c)(b-d)/((a-d)(b-c))$. In this entire domain of one simple
zero and one simple pole per input the two factors $a-c$ and
$b-d$ are holomorphic, and either may vanish alone. Indeed the
locations themselves are coordinates in these reduced presentations.
The reciprocal denominator is a holomorphic unit on this open set.
Both numerator factors are nonunits there, since one may impose
$a=c$ with $b\ne d$, or $b=d$ with $a\ne c$. At a simultaneous
contact the two differences are independent local coordinates.
Thus irreducibility fails even locally there.

\paragraph{7. Multiplicativity.}\label{ap:law:4:7}
\textbf{Yes, for admissible pairs.}
In a product, opposite orders cancel in the monic fractions and
the units multiply. Thus $\Pi_{FH}=\Pi_F\Pi_H$. If $(F,G)$
and $(H,G)$ are admissible, so is $(FH,G)$, and
$\Res^{\mathrm{norm}}_r(FH,G)=\Res^{\mathrm{norm}}_r(F,G)\Res^{\mathrm{norm}}_r(H,G)$ by the rational law. The same
argument applies in the second slot.

\paragraph{8. Bihomogeneity.}\label{ap:law:4:8}
\textbf{Yes. Signed interior counts give the exponents.}
For nonzero scalars, the replacement $c_F,c_G\mapsto
\lambda c_F,\mu c_G$ in property~5 gives
$\Res^{\mathrm{norm}}_r(\lambda F,\mu G)=\lambda^{s_G}\mu^{s_F}\Res^{\mathrm{norm}}_r(F,G)$.

\paragraph{9. Interchange.}\label{ap:law:4:9}
\textbf{Yes. The sign depends on the signed counts.}
Each difference reverses sign in property~5, giving the factor
$(-1)^{\sum_{i,j}\epsilon_i\eta_j}=(-1)^{s_Fs_G}$.

\paragraph{10. Shears.}\label{ap:law:4:10}
\textbf{No. Preserving the relevant evaluations need not preserve the normalization.}
Suppose $G$ and $\widetilde G=G+HF$ are admissible against $F$ and $HF$
vanishes at each $a_i$. The values of $G$ or its reciprocal used
in property~5 are then unchanged. At a finite value this follows
by evaluation of the vanishing summand. At a pole adding a
holomorphic germ leaves the principal part unchanged, and the
two reciprocals both vanish there. Thus the multiplier is
$C_r(F,\widetilde G)/C_r(F,G)$. At poles the vanishing assumption
matters. Take $F=1/z$, $G=1/(z-b)$, $0<|b|<r$. Then $\Res^{\mathrm{norm}}_r(F,G)=-b$,
whereas $G+F=(2z-b)/(z(z-b))$ shares a pole with $F$, giving zero.

\paragraph{11. Linear combinations.}\label{ap:law:4:11}
\textbf{No. Even nonvanishing can change under an invertible mixing.}
The last example has mixing determinant one and preserves both
signed counts $-1,-1$. It disproves both a determinant-power
formula and invariance of nonvanishing under general invertible
mixing. Diagonal matrices and interchange satisfy properties~8--9.

\paragraph{12. Changes of variables.}\label{ap:law:4:12}
\textbf{A corrected formula holds for disk automorphisms. It includes the units.}
For an automorphism $\phi(z)=(\alpha z+\beta)/(\gamma z+1)$
of $D_r$,
\[
 \Res^{\mathrm{norm}}_r(F\circ\phi,G\circ\phi)
 =(\alpha-\beta\gamma)^{s_Fs_G}
 \left(\frac{U_F(\beta)}{c_F}\right)^{s_G}
 \left(\frac{U_G(\beta)}{c_G}\right)^{s_F}\Res^{\mathrm{norm}}_r(F,G).
\]
Apply the holomorphic transformation law to all four pairs from
the canonical presentations. The denominator polynomials have
unit factor one, and subtracting the exponents in the quotient
gives the signed counts displayed. The automorphism preserves
admissibility by bijectivity.

\paragraph{13. Derivative and discriminant.}\label{ap:law:4:13}
\textbf{Yes, using reciprocal derivatives at poles and the unit factors.}
By the rational derivative formula,
\[
 \Disc^{\mathrm{norm}}_r(F)=(-1)^{L(L-1)/2}c_F^{s_F-2}
       \prod_i\left[\left(\frac{c_F}{U_F(a_i)}\right)^{\epsilon_i}
              (F^{\epsilon_i})'(a_i)\right].
\]
Indeed $\Pi_F^{\epsilon_i}=(c_F/U_F)^{\epsilon_i}F^{\epsilon_i}$
and the last factor vanishes at $a_i$, so the derivative of the
unit contributes zero there. This detects precisely repeated
interior zeros or poles. Taking $F'$ directly as second argument
would give zero even for the simple pole of $F=1/z$. Indeed
$F'=-1/z^2$, so both pole lists contain zero, while both
zero lists are empty.

\paragraph{14. Discriminant of a product.}\label{ap:law:4:14}
\textbf{Yes, for an admissible pair without cancellation between the factors.}
For an admissible pair $\Pi_{FG}=\Pi_F\Pi_G$, so the rational
product formula gives
\[
 \Disc_r^{\mathrm{norm}}(FG)=
 \Disc_r^{\mathrm{norm}}(F)\Disc_r^{\mathrm{norm}}(G)\Res^{\mathrm{norm}}_r(F,G)^2 .
\]
When a zero cancels a pole, $\Res^{\mathrm{norm}}_r(F,G)$ is undefined and one
must reduce $FG$ first.

\paragraph{15. Division and quotients.}\label{ap:law:4:15}
\textbf{Yes, when all four pairings exist and the denominator is nonzero.}
For meromorphic inputs with all four values defined and nonzero
denominator,
\[
 \Res^{\mathrm{norm}}_r(F/H,G/K)=\frac{\Res^{\mathrm{norm}}_r(F,G)\Res^{\mathrm{norm}}_r(H,K)}{\Res^{\mathrm{norm}}_r(F,K)\Res^{\mathrm{norm}}_r(H,G)}.
\]
Indeed $\Pi_{1/H}=1/\Pi_H$ by property~7. Apply the rational
quotient law to the four models. The denominator condition
excludes opposite contacts after inversion, so the left side exists.

\paragraph{16. Cancellation.}\label{ap:law:4:16}
\textbf{Yes. A common factor may be removed before evaluation.}
In either presentation, multiplying numerator and denominator by
the same holomorphic factor nonvanishing on the circle leaves
the quotient of the two models unchanged by property~7.
This preserves the displayed scalar whenever its denominator stays
nonzero. For arbitrary holomorphic representatives first cancel
the common roots in $\overline D_r$, removing the smaller order
at each point. Division by that finite monic polynomial preserves
holomorphy by removable singularities. The reduced entries then
have no boundary zero, since the quotient has none and no pole there. For $F=z/z$, $G=z$ the unreduced ratio is $0/0$ yet
$\Res^{\mathrm{norm}}_r(1,z)=1$. By contrast, $F=z$ against $G=1/z$ has an
opposite contact after reduction, so no value is assigned.

\paragraph{17. Successive elimination.}\label{ap:law:4:17}
\textbf{Yes, if the inner quotient specializes correctly at the marked parameters.}
Let $F=f/g$, $G=h/k$ on $\overline D_r\times\overline D_s$,
with all four entries holomorphic nearby and nonvanishing for
$|z|=r$, $|w|\le s$. With $w$ the parameter, put
\[
 E(w)=\frac{\Res^{\mathrm{norm}}_r(f,h)\Res^{\mathrm{norm}}_r(g,k)}{\Res^{\mathrm{norm}}_r(f,k)\Res^{\mathrm{norm}}_r(g,h)}.
\]
Each factor is holomorphic near $\overline D_s$ by the contour
calculation in \S\ref{ap:th:normalized}. Suppose neither numerator
nor denominator is identically zero. Then $E$ is meromorphic.
Let $(H,E)$ be admissible on $D_s$, with the displayed denominator
nonzero at every zero and pole of $H$ in $D_s$. Then $\Res^{\mathrm{norm}}_s(H,E)=0$
exactly when at some interior zero $b$ of $H$ the functions
$F(\cdot,b),G(\cdot,b)$ share an interior zero or pole.
Indeed $E$ is regular on this list, so no pole of $H$ can be
a shared pole. Apply property~2 to each step. The denominator
hypothesis ensures that specialization gives the stated quotient.
This condition is used at the marked parameters themselves.
Agreement on generic slices alone would only specify a meromorphic
continuation, as in \S\ref{ap:th:gt}, law~\lawref{5}{17}.

\paragraph{18. Associativity along a chain.}\label{ap:law:4:18}
\textbf{Yes when the middle function is a unit near both boundary faces. Local continuation alone does not suffice.}
Let $p(y),h(z)$ be meromorphic inputs on the two disks with signed
counts $k,m$. Write
\[
 A(z)=\Res^{\mathrm{norm}}_r(p,Q(\cdot,z)),\qquad B(y)=\Res^{\mathrm{norm}}_s(Q(y,\cdot),h).
\]
Suppose $Q$ is meromorphic near the closed bidisk and
holomorphic and nonzero near both faces $|y|=r,\,|z|\le s$
and $|y|\le r,\,|z|=s$. Then $Q$ is a unit on the whole bidisk.
Indeed
\[
 \frac{1}{2\pi i}\int_{|\xi|=r}
            \frac{Q(\xi,z)}{\xi-y}\,\dd\xi
\]
is holomorphic inside and agrees with $Q$ for $z$ near its
boundary circle by Cauchy's formula. It agrees everywhere
as a meromorphic function by the identity theorem. Applying
the same argument to $1/Q$ excludes zeros.
Thus the two slice models are constants, $A(z)=Q(0,z)^k$,
$B(y)=Q(y,0)^m$, both units, and
$\Res^{\mathrm{norm}}_s(A,h)=\Res^{\mathrm{norm}}_r(p,B)=Q(0,0)^{km}$.

The two answers can differ if only germs near the outer lists
are used and continued. Take $r=s=1/2$ and
\[
 p=1/(y-1/4),\qquad Q=1/(y-z-5/8),\qquad h=1/(z-1/8).
\]
Inverting both inputs preserves the resultant by property~5.
Near $z=1/8$ the root $y=z+5/8$ lies outside, so the model
of $1/Q$ in $y$ is the constant $-z-5/8$. Near $y=1/4$ the
root $z=y-5/8$ lies inside, so the model in $z$ is $1/Q$
itself. Hence $A(z)=-z-5/8$ and $B(y)=3/4-y$ on these neighborhoods.
Their continuations are units. The outer signed counts are $-1$,
giving $\Res^{\mathrm{norm}}_s(A,h)=-8/5$ and $\Res^{\mathrm{norm}}_r(p,B)=4/3$.

\paragraph{19. Degree changes.}\label{ap:law:4:19}
\textbf{The correction requires both signed counts and unit factors.}
Use signed lists $(a_i,\epsilon_i)$ of $p$ and $(b_j,\eta_j)$
of $h$. Let $Q$ be meromorphic near the closed bidisk. Suppose $A,B$ are meromorphic continuations agreeing
with the admissible inner evaluations on nonempty open
neighborhoods of the lists $(b_j),(a_i)$, respectively, and
both outer pairs are admissible. As in \S\ref{ap:th:normalized},
law~\lawref{3}{19}, require a nonempty open set even for an
empty list.
Require $Q$ to be holomorphic at the grid points and nonzero
there unless $\epsilon_i=\eta_j=1$. In particular two negative
signs require a nonzero entry even though their product is
positive, since the separate inner evaluations involve division. Put
$Q_j=Q(\cdot,b_j)$, $Q^i=Q(a_i,\cdot)$, let $e=s_A$ and
$n_i=s_{Q^i}$, and set $T=\prod_{i,j}Q(a_i,b_j)^{\epsilon_i\eta_j}$.
Then
\[
 \begin{aligned}
 \Res^{\mathrm{norm}}_s(A,h)&=(-1)^{me} C_s(h,A)
    \prod_j C_r(p,Q_j)^{\eta_j}\,T,\\
 \Res^{\mathrm{norm}}_r(p,B)&=(-1)^{m\sum_i\epsilon_i n_i} C_r(p,B)
    \prod_i C_s(h,Q^i)^{\epsilon_i}\,T .
 \end{aligned}
\]
Indeed interchange $A,h$ and evaluate $A$ at the $b_j$ by
property~5. Substituting its inner expression gives the first
line. For the second, evaluate $B$ at the $a_i$ and interchange
$Q^i,h$ before substituting. A negative outer exponent only
occurs on a row or column of nonzero values, so no factor of
$T$ was divided out. Thus the corrections involve both the
actual signed counts and the units, including when $T=0$.

\paragraph{20. A common root of three inputs.}\label{ap:law:4:20}
\textbf{Yes for common zeros, with a regular pencil and no simultaneous vanishing at a pole.}
Assume $G,H$ are regular at all $a_i$ of $F$. On any nonempty
open parameter set where $(F,G+tH)$ is admissible, property~5 gives
\[
 \Res^{\mathrm{norm}}_r(F,G+tH)=C_r(F,G+tH)
 \frac{\prod_{\epsilon_i=1}(G(a_i)+tH(a_i))}
      {\prod_{\epsilon_i=-1}(G(a_i)+tH(a_i))}.
\]
Admissibility excludes denominator zeros there. The multiplier
is nonzero, and the numerator vanishes identically precisely
when one linear factor does. This tests for an interior zero
shared by $F,G,H$. Applying the test to their reciprocals under
the corresponding hypotheses detects a shared interior pole.

\subsubsection{Cancellation on a smaller disk}

The discriminant in Definition~\ref{ap:th:mer:def} uses the pole
polynomial after cancellation. Fix $0<r<1$ and work in the
original coordinate with nonzero meromorphic functions near the
closed disk of radius $r$, without poles on its boundary.
Write $F=A/B$, $G=C/D$ with $B=P_F$ and $D=P_G$ the monic
pole polynomials. The numerators $A=BF$ and $C=DG$ are
holomorphic and nonzero at the roots of their respective
denominators. Indeed clearing each pole removes its entire
principal part and leaves a nonzero leading coefficient at
that point. The absence of boundary poles extends the cleared
germs across the contour by compactness. The gcd of a holomorphic function and a monic
polynomial takes the smaller of the two zero orders at each
root of the polynomial and is monic. For this calculation alone
boundary zeros of the numerators cause no difficulty. For rational
functions one can also take all finite poles and do the calculation
at infinity separately in the coordinate $1/z$.

\begin{proposition}[Reduced pole lists]\label{th:arith:reduction}
For nonzero $F,G$ the product has pole polynomial
\begin{equation}\label{th:arith:cancel}
 P_{FG}=\frac{B}{\gcd(C,B)}\,\frac{D}{\gcd(A,D)} .
\end{equation}
For $t\ne0$ with $F+tG\not\equiv0$, put
\[
 J=\gcd(B,D),\quad b=B/J,\quad d=D/J,\quad
 L=Jbd=\operatorname{lcm}(B,D),\quad T_t=Ad+tCb.
\]
Then
\begin{equation}\label{th:arith:sum}
 F+tG=\frac{T_t}{L},\qquad
 P_{F+tG}=\frac{L}{K_t},\qquad K_t=\gcd(T_t,J).
\end{equation}
Only a common pole of equal orders can lose order relative to
$L$, and at most one nonzero parameter can cause this at any
given pole.
\end{proposition}

\begin{proof}
At a common pole both numerators are nonzero and the orders in
the product add. At a pole of only one factor, subtract the zero
order of the other and keep the positive part. This gives
\eqref{th:arith:cancel}. If $G$ has no boundary zeros, the same
calculation with $1/G$ in place of $G$ gives the quotient rule.
The pole polynomial of $1/G$ is $Z_G$.

The displayed common denominator for the sum follows from
$B=Jb$, $D=Jd$. At a root of $b$, both $A$ and $d$ are nonzero,
so $T_t$ is nonzero. Likewise at a root of $d$ the term $tCb$
is nonzero and the other term vanishes. Hence $\gcd(T_t,bd)=1$,
which proves \eqref{th:arith:sum}. The argument uses coprimality
of $b$ and $d$. Either may share roots with $J$.
Unequal pole orders leave
the larger one unchanged. At a common pole of order $j$ in
both fractions the coefficient of $(z-a)^{-j}$ is $u+tv$,
where $u,v$ are their nonzero leading Laurent coefficients.
Only $t=-u/v$ can cancel this term. The lower principal
coefficients determine the remaining order.
More explicitly, at each candidate pole $a$ the cancellation
exponent is $\min(\operatorname{ord}_a T_t,\operatorname{ord}_a J)$.
If $T_t$ vanishes identically this minimum is the second entry.
One can use $1+\operatorname{ord}_a J$ as a finite stand-in for
infinite order in this test. The zero member is excluded whenever
a nonzero fraction is required. Multiplying the surviving powers
of $z-a$ gives the asserted monic polynomial, since no other
poles occur.
\end{proof}

Consequently $P_{F+tG}$ and its discriminant are constant for
$t\ne0$ outside a finite exceptional set. For the example
$F=z^{-2}$ and $G=-z^{-2}+z^{-1}$ from \S\ref{th:arith},
\[
 F+tG=(1-t+tz)/z^2,\qquad
 P_{F+tG}=
 \begin{cases}z^2,&t\ne1,\\ z,&t=1.\end{cases}
\]
Taking $G=1-z^{-2}$ instead makes the pole disappear entirely
at $t=1$. In particular, a change in the discriminant here
can result from a change of degree.

For rational $F,G$ with disjoint divisor supports on the sphere
and nonconstant $F/G$, the zeros of $F+tG$, $t\ne0$, are the
preimages of $-t$ under $F/G$, counted with their local degrees.
Indeed, none of the zeros or poles of either input can be a zero
of the sum. Elsewhere $F+tG=G(F/G+t)$ and $G$ is a unit.
Thus a multiple zero occurs exactly when $-t$ is a critical
value, using local coordinates also at infinity.

\subsubsection{Recovering poles from ordinary contour moments}

Suppose only the values of $F$ on $|z|=r$ are given. Let
$a_1,\ldots,a_s$ be its distinct interior poles of orders
$k_1,\ldots,k_s$. Put $P=P_F=\prod_{\ell=1}^s(z-a_\ell)^{k_\ell}$
and $d=\deg P\ge1$. Then $Y=PF$ is holomorphic near the closed
disk and nonzero at the poles. With the circle oriented positively, put
\[
 h_j=\frac{1}{2\pi i}\int_{|z|=r} z^j F(z)\,dz,\qquad
 H=[h_{i+j}]_{0\le i,j<d},\quad K=[h_{i+j+1}]_{0\le i,j<d}.
\]
Here $K$ denotes a finite matrix. We reserve $K_{\rm u}$ for
the unitary symbol in \S\ref{th:poles}. The ordinary moments retain the
higher principal parts. Indeed a term $c_{\ell,-q}(z-a_\ell)^{-q}$
contributes
\[
 \frac{c_{\ell,-q}}{(q-1)!}
 \left.\frac{d^{q-1}}{dz^{q-1}} z^j\right|_{z=a_\ell}
\]
to $h_j$ by Cauchy's formula. Reconstruction from sums of values
and derivatives at finitely many nodes is the confluent Prony
problem. See Batenkov and Yomdin \cite[Theorem~3.6]{BY}.

The following calculation uses the classical moment determinant
\cite[preprint, Theorem~1.5, (1.13), (1.23)--(1.26), Corollary~1.10]{HoltzTyaglov}
and the contour matrix pencil discussed in
\cite[\S4.8, (4.20)--(4.22)]{ItoNakatsukasa}.
The triangular basis calculation below treats all multiplicities at once.

\begin{proposition}[Ordinary moments and pole recovery]\label{th:pole:raw}
The infinite Hankel matrix $(h_{i+j})_{i,j\ge0}$ has rank $d$, and
\begin{equation}\label{th:pole:pencil}
 \det H=(-1)^{d(d-1)/2}\prod_{\ell=1}^sY(a_\ell)^{k_\ell}\ne0,
 \qquad
 P(\zeta)=\frac{\det(\zeta H-K)}{\det H}.
\end{equation}
For simple poles one also has
\begin{equation}\label{th:pole:product}
 \det H=\Disc(P)\prod_{\ell=1}^d\operatorname{res}_{a_\ell} F .
\end{equation}
\end{proposition}
\begin{proof}
List the roots of $P$ with repetition as $x_1,\ldots,x_d$.
For any $Y$ holomorphic near the closed disk, consider the bilinear form
\[
 (p,q)\longmapsto\frac{1}{2\pi i}\int_{|z|=r}
           p(z)q(z)\frac{Y(z)}{P(z)}\,dz .
\]
Its matrix in the two monomial bases is $H$ for $F=Y/P$.
Use instead the row and column bases
\[
 A_i(z)=\prod_{k=1}^{i}(z-x_k),\qquad
 B_j(z)=\prod_{k=j+2}^{d}(z-x_k),\qquad 0\le i,j<d .
\]
The row change is unit triangular. The column change is unit
triangular followed by reversal, with sign $(-1)^{d(d-1)/2}$.
For $i>j$, the product $A_iB_j$ is divisible by $P$, so the entry
vanishes by Cauchy's theorem. For $i=j$ the quotient $A_iB_i/P$
equals $1/(z-x_{i+1})$, giving the diagonal entry $Y(x_{i+1})$.
Taking determinants proves the first identity even when $Y$ vanishes
at a listed point. Replacing $Y(z)$ by $(\zeta-z)Y(z)$ now gives
$\det(\zeta H-K)=P(\zeta)\det H$ without dividing by any factor.
For the actual pole list $Y(x_k)\ne0$, so division gives the recovery
formula in \eqref{th:pole:pencil}.

Writing $P(z)=z^d+\sum_{j<d}p_jz^j$ and integrating $z^nPF$
gives $h_{n+d}=-\sum_{j<d}p_jh_{n+j}$ for every $n\ge0$.
Thus the first $d$ columns span the infinite column space and
the invertible leading block proves their independence.
For simple poles the residue at $a_\ell$ is $Y(a_\ell)/P'(a_\ell)$.
By \S\ref{ap:th:cl:case}, property~\lawref{1}{13},
$\prod_\ell P'(a_\ell)=(-1)^{d(d-1)/2}\Disc(P)$,
which gives \eqref{th:pole:product}.
\end{proof}

When $d$ is known the first $2d$ moments suffice. The traces
$\tr((H^{-1}K)^j)$ equal $t_j=\sum_\ell k_\ell a_\ell^j$,
since the eigenvalues of $C_P$ are the roots of $P$ counted
with multiplicity. Thus ordinary contour data determine the
logarithmic residue matrix $H_{\rm pole}=[t_{i+j}]_{0\le i,j<d}$
of \S\ref{th:poles} without differentiating $F$. Equation~\eqref{th:pole:idx}
then gives the completion index from its nullity. The rank assertion
about the infinite matrix alone supplies no stopping rule for
an unknown number of poles.

\begin{example}[Two simple poles become one double pole]\label{th:pole:example}
Take $F_t(z)=1/(z^2-t)$, $|t|<r^2$. The moments on $|z|=r$ give
\[
 H=\begin{pmatrix}0&1\\1&0\end{pmatrix},\qquad
 K=\begin{pmatrix}1&0\\0&t\end{pmatrix},\qquad
 H_{\rm pole}=\begin{pmatrix}2&0\\0&2t\end{pmatrix}.
\]
Indeed, for $P=z^2-t$ the pole-counting logarithmic derivative
is $-F'_t/F_t=P'/P$. On the circle the series
$2\sum_{k\ge0}t^k z^{-2k-1}$ converges uniformly to this function.
After multiplication by $1,z,z^2$, respectively, the coefficients
of $z^{-1}$ are $2,0,2t$. This includes the coalescence at $t=0$.
For $t\ne0$ the two residues are $\pm1/(2\sqrt t)$.
Their product $-1/(4t)$ cancels the discriminant $4t$ in
\eqref{th:pole:product}. At $t=0$ the ordinary residue is zero and
$\det H$ remains $-1$. The logarithmic determinant vanishes and
the negative completion index increases from zero to one.
\end{example}

\clearpage
\subsection{The Gustafsson--Tkachev meromorphic resultant and its discriminant}\label{ap:th:gt}
\running{\thesubsection\quad The Gustafsson--Tkachev resultant}

Let $X$ be a compact connected Riemann surface. For a nonzero
meromorphic function $F$ let $m_a=\ord_a F$ and
$S_F=\{a:m_a\ne0\}$. In a local coordinate $u$ vanishing at $a$,
$F=u^{m_a}V$ with $V(a)$ finite and nonzero. Its divisor is the
finite formal sum $(F)=\sum_{a\in S_F}m_a[a]$. The sum of the
orders is zero by the residue theorem applied to $\dd F/F$.
For $G$ use $n_a=\ord_a G$.

\begin{resultantdefinition}[Gustafsson--Tkachev resultant]\label{ap:th:gt:res}
A pair is admissible if the products $m_an_a$ are all nonnegative
or all nonpositive. For such pairs define
\cite[preprint, \S3.3, Definitions~1--2 and (23)--(26)]{GustafssonTkachev2009}
\[
 \boxed{\displaystyle \RR_X(F,G)=\prod_{a\in S_F}G(a)^{m_a}
             \ \in\widehat{\C}.}
\]
For a negative order evaluate the corresponding positive power
of $1/G$. The admissibility condition excludes a product containing
both zero and infinity.
\end{resultantdefinition}

The elimination criterion of
\cite[preprint, \S3.3, Proposition~1]{GustafssonTkachev2009}
is stated for two nonconstant functions. It extends to nonzero
constants in property~\lawref{5}{2} below. Indeed, if $F$ is constant,
the product is empty. If $G=c\ne0$ is constant, the product is
$c^{\sum_{a\in S_F}m_a}=1$ by the degree of the divisor.
In either case there is no common zero or common pole.

\begin{resultantdefinition}[Rational discriminant of Gustafsson and Tkachev]\label{ap:th:gt:disc}
On the sphere choose an affine coordinate $z$ with infinity outside
$S_F$. Write $F/F(\infty)=P/Q$ with $P,Q$ monic, coprime and of
the same degree $d$. For $d>0$ the renormalized self-resultant
of Gustafsson and Tkachev~\cite[\S5.2, (37)]{GustafssonTkachev2009}\ is
\[
 \boxed{\displaystyle
 \operatorname{Dis}_{{\rm GT},z}(F)=
 \frac{\Res(P,P')\Res(Q,Q')}
      {\Res(P,Q)\Res(Q,P)}
 =(-1)^d\frac{\Disc(P)\Disc(Q)}{\Res(P,Q)^2}.}
\]
For constants take the empty product $1$.
\end{resultantdefinition}

The last equality follows from polynomial properties~9 and~13.
The two derivative signs cancel and $(-1)^{d^2}=(-1)^d$.
The denominator is nonzero by reduction.

\begin{resultantdefinition}[Extension to a compact surface]\label{ap:th:gt:surface}
For each $a\in S_F$ set $\epsilon_a=\operatorname{sgn}m_a$.
We extend the preceding discriminant by taking
\[
 \mathfrak D_X(F)=
 \bigotimes_{a\in S_F}
     \bigl(\dd(F^{\epsilon_a})_a\bigr)^{\otimes |m_a|}
 \ \in\ \bigotimes_{a\in S_F}(T_a^*X)^{\otimes |m_a|}.
\]
An empty tensor product gives $1$. Here $T_a^*X$ is the one-dimensional space of complex differentials
at $a$. Equivalently, choose a local coordinate $u_a$ at each point
and multiply the derivatives of $F^{\epsilon_a}$ in those coordinates,
each repeated $|m_a|$ times. This gives the scalar coefficient of
the tensor in the chosen bases.
\end{resultantdefinition}

This construction assigns a tensor to each individual function.
When divisor points move or coalesce the spaces in the tensor
product also change. The following identities compare tensors
only where their factors have the indicated natural identifications.
They make no assertion about a holomorphic bundle across collisions.

\paragraph{1. Determinant.}\label{ap:law:5:1}
\textbf{Yes. Local multiplication determinants give the finite values.}
For a finite effective divisor $D=\sum k_a[a]$ put
$J_D=\bigoplus_{k_a>0}\mathcal O_{X,a}/(u_a^{k_a})$, where
$\mathcal O_{X,a}$ denotes holomorphic germs at $a$. For $W$
holomorphic on the support of $D$, multiplication $M_D(W)$ on
$J_D$ has determinant $\prod W(a)^{k_a}$ by triangularity in
the local powers of $u_a$. Write $(F)=Z_F-P_F$ for the effective
divisors of zeros and poles. If $m_an_a\ge0$ everywhere, then
\[
 \RR_X(F,G)=\det\bigl(M_{Z_F}(G)\oplus M_{P_F}(1/G)\bigr).
\]
Both multipliers are regular at the required points. For the
opposite inequality replace $G$ by $1/G$ and take the reciprocal,
allowing $1/0=\infty$. On the sphere, choosing infinity off both
supports also gives the polynomial determinant quotient in
\S\ref{ap:th:rat} when the value is finite.

\paragraph{2. Common roots.}\label{ap:law:5:2}
\textbf{No. Shared zeros or shared poles give zero. A zero meeting a pole gives infinity for admissible pairs.}
An admissible pair has value zero exactly at a shared zero or a
shared pole. Its value is infinite exactly when a zero of one is
a pole of the other. Indeed the sign of $m_an_a$ makes the
corresponding factor zero, infinite or a nonzero finite number
according as the sign is positive, negative or zero. In particular
two nonconstant polynomials have a common pole at infinity.

\paragraph{3. Multiplicity and rank.}\label{ap:law:5:3}
\textbf{Yes for finite values. Rank loss counts common zeros and poles with multiplicity.}
In the finite case the corank of the matrix in property~1 is
\[
 \sum_{m_an_a>0}\min(|m_a|,|n_a|).
\]
Each local multiplication is a shift of the powers by $|n_a|$
times a unit, on a space of dimension $|m_a|$. Thus for size $N$
the sum is at least $j$, $1\le j\le N$, precisely when all
minors of size $N-j+1$ vanish. The analogous construction
with $1/G$ in place of $G$ counts opposite signs when the value is infinite.

\paragraph{4. B\'ezout identities.}\label{ap:law:5:4}
\textbf{Yes for finite values, using local identities and reciprocals at poles.}
In the finite case, nonvanishing is equivalent to solvability of
\[
 Fu+Gv=1\ \text{in }\mathcal O_{X,a}\quad(a\in Z_F),\qquad
 F^{-1}u+G^{-1}v=1\ \text{in }\mathcal O_{X,a}\quad(a\in P_F).
\]
Here the equations are separate at each point of the indicated
supports. In each equation the first coefficient vanishes at $a$, so the second must
be a unit, which also suffices by inversion. This is precisely
invertibility of the blocks in property~1. With arbitrary global
meromorphic coefficients $u=1/F$, $v=0$ always solve the first
equation, so it alone cannot test the resultant.

\paragraph{5. Product over roots.}\label{ap:law:5:5}
\textbf{Yes. Evaluate over the full divisor, including infinity on the sphere.}
With repetitions let $a_i,b_i$ list the zeros and poles of $F$,
and $c_j,d_j$ those of $G$. Then $\RR_X(F,G)=\prod_i G(a_i)/G(b_i)$
with reciprocals taken before multiplication. On the sphere,
taking infinity off both supports, substitution of the linear
factors of $G$ gives
\[
 \RR_X(F,G)=\prod_{i,j}
 \frac{(a_i-c_j)(b_i-d_j)}{(a_i-d_j)(b_i-c_j)} .
\]
The scalar $G(\infty)$ cancels because the two lists of $F$
have equal length.

\paragraph{6. Irreducibility.}\label{ap:law:5:6}
\textbf{No. Two distinct components already occur on the sphere.}
Already on the sphere take $F=(z-a)/(z-b)$ and $G=(z-c)/(z-d)$,
with $a\ne b$, $c\ne d$, $a\ne d$, $b\ne c$. The numerator
$(a-c)(b-d)$ has two distinct zero components. Each can occur
without the other. Thus the general irreducibility claim fails.

\paragraph{7. Multiplicativity.}\label{ap:law:5:7}
\textbf{Yes, whenever the indicated products are defined.}
For admissible pairs with defined products on the right,
\[
 \RR_X(F_1F_2,G)=\RR_X(F_1,G)\RR_X(F_2,G),\qquad
 \RR_X(F,G_1G_2)=\RR_X(F,G_1)\RR_X(F,G_2).
\]
In the first slot orders add, and in the second values multiply.
At a point where two orders cancel, the other input must have
order zero there, since otherwise the right side contains
$0\cdot\infty$. At all other contacts the nonzero order products
have the same sign. Hence the left pairs are admissible and
the local products give the identities.

\paragraph{8. Bihomogeneity.}\label{ap:law:5:8}
\textbf{Yes, with bidegree $(0,0)$. Rescaling either input has no effect.}
$\RR_X(\lambda F,\mu G)=\RR_X(F,G)$ for nonzero scalars.
The first divisor stays fixed, and the second scaling contributes
$\mu^{\sum m_a}=1$. The bidegree is $(0,0)$.

\paragraph{9. Interchange.}\label{ap:law:5:9}
\textbf{Yes, with exact symmetry by reciprocity.}
One has $\RR_X(F,G)=\RR_X(G,F)$ (Weil reciprocity).
Property~2 proves this at contacts. The constant case follows
from the empty product and property~8. For disjoint supports
and nonconstant $F$ define a function on the sphere by
\[
 N(t)=\prod_{F(x)=t}G(x)
\]
on regular fibers away from the images of $S_G$. It extends
meromorphically with $\ord_t N=\sum_{F(x)=t} n_x$, the sum
here over distinct points. Indeed take local coordinates $v,u$
at $t,x$ with $v\circ F=u^e$, obtained by absorbing the local
unit into an $e$th root. If $G=u^{n_x}V(u)$, multiplication over
the $e$ roots of $v$ gives $((-1)^{e-1}v)^{n_x}$ times a
holomorphic unit. The unit product is single valued and extends
at zero with value $V(0)^e$. This proves the order assertion,
including at infinity. In particular $N(0)/N(\infty)=\RR_X(F,G)$.
Since $F(x)$ is finite and nonzero on $S_G$, the divisor just
computed gives $N(t)=C\prod_{x\in S_G}(t-F(x))^{n_x}$ for a
nonzero constant $C$. Taking the ratio at zero and infinity gives
$\prod_{x\in S_G} F(x)^{n_x}=\RR_X(G,F)$, since $\sum n_x=0$.

One can also compute the local norm directly by disk evaluation.
In any centred coordinates write $w=q(z)$ for the projection,
where $q$ has order $e$ at zero, and $G=z^n V(z)$ with $V$ a
holomorphic unit. Choose a small closed disk on which $q$ has
no other zero and $q'$ has no zero off the centre. For small $w$
the factorization of \S\ref{ap:th:normalized} gives
\[
 q(z)-w=U_w(z)\prod_{j=1}^e(z-z_j(w)),\qquad
 \prod_{j=1}^e z_j(w)=\frac{(-1)^{e+1}w}{U_w(0)}.
\]
The product includes multiplicities. Both $U_w(0)$ and
$\prod_j V(z_j(w))$ are holomorphic units in $w$, by the
contour argument of \S\ref{ap:th:normalized} applied also to
the power sums of the values of $V$. Thus multiplication over
this part of the fibre gives $w^n$ times a holomorphic unit.
For $n=0$ its central value is $V(0)^e$. Disjoint disks about
the points of the central fibre suffice, since the image of
their compact complement misses a neighbourhood of the target
point. This also proves the local count used in property~\lawref{5}{12}.

\paragraph{10. Shears.}\label{ap:law:5:10}
\textbf{No in general. Vanishing of the added term on the whole support suffices.}
Adding $HF$ to $G$ preserves the value if $HF$ vanishes on
$S_F$ and $G+HF\not\equiv0$. The finite values at those points
are then unchanged and poles remain poles. At a pole of $F$
of order $j$ the condition requires $\ord_a H\ge j+1$.
For $F=z$, $G=(z-1)/(z-2)$ on the sphere, $\RR_X(F,G)=1/2$.
Adding $F$ to $G$ produces a common pole at infinity and gives
zero. Even within disjoint pairs, adding $(1/z)F$ changes the
value to $(3/2)/2=3/4$.

\paragraph{11. Linear combinations.}\label{ap:law:5:11}
\textbf{No. A determinant-one change can alter the value.}
The constant shear in property~10 is an invertible linear
combination of determinant one, with both original functions of
degree one as maps to the sphere. The change from $1/2$ to zero
rules out the polynomial determinant multiplier.
Diagonal scalings and interchange preserve the value by properties~8--9.

\paragraph{12. Changes of variables.}\label{ap:law:5:12}
\textbf{Yes. Pullback raises the resultant to the degree of the map.}
If $\phi:Y\to X$ is a nonconstant holomorphic map of compact
connected Riemann surfaces of degree $k$, then
\[
 \RR_Y(F\circ\phi,G\circ\phi)=\RR_X(F,G)^k.
\]
Label the source points by the disjoint union of the finite
fibers over the target marks. Distinct target points have disjoint
fibers. At a point of local degree $e$ both orders are multiplied by $e$,
so admissibility is preserved. The local degrees above each
point sum to $k$ by counting the nearby inverse images in the
local coordinates of property~9. This gives the formula, including
zero and infinity. In particular biholomorphisms preserve the scalar.

\paragraph{13. Derivative and discriminant.}\label{ap:law:5:13}
\textbf{Yes, with local derivatives and reciprocal derivatives at poles.}
Under $v=\varphi(u)$ a local derivative in the $v$ coordinate
is the one in the $u$ coordinate divided by $\varphi'(0)$,
and $dv=\varphi'(0)\,du$ at the point. This gives the same
covector, also when the function used is $1/F$.
A local derivative in Definition~\ref{ap:th:gt:surface} vanishes
exactly when $|m_a|>1$. On the sphere use the rational presentation of
Definition~\ref{ap:th:gt:disc} and the local coordinates $u_a=z-a$.
Thus infinity lies outside the support, $F=cP/Q$, $c=F(\infty)\ne0$,
and $P,Q$ are monic and coprime of degree $d$. For $d=0$ the empty tensor has coefficient $1$.
For $d>0$ the order at a zero of $P$ is its multiplicity in $P$,
since $Q$ is nonzero there. Apply the same argument to $1/F$ at
a zero of $Q$. Each root contributes one factor per occurrence.
At a zero $a$ and a pole $b$, respectively,
\[
 F'(a)=c\,\frac{P'(a)}{Q(a)},\qquad
 (1/F)'(b)=c^{-1}\frac{Q'(b)}{P(b)}.
\]
Thus multiplying the function by $c$ contributes $c^dc^{-d}=1$.
Applying the polynomial product formula to the monic pair
$P,Q$ gives the affine coefficient
\[
 \prod_{P(a)=0}F'(a)\prod_{Q(b)=0}(1/F)'(b)
 =\frac{\Res(P,P')\Res(Q,Q')}{\Res(P,Q)\Res(Q,P)}
 =\operatorname{Dis}_{{\rm GT},z}(F).
\]
A repeated entry makes both sides zero. The denominator is
nonzero by coprimality.

A change of coordinate acts differently.
Under $v_a=\lambda_a u_a+O(u_a^2)$ the chain rule
multiplies the scalar by $\prod_a\lambda_a^{-|m_a|}$. In
particular $z\mapsto\lambda z$ as a change of coordinate gives
$\lambda^{-2d}$, since $\sum_a|m_a|=\deg P+\deg Q=2d$. A scalar obtained this way needs a choice of
coordinates or tangent vectors. The tensor is independent of
those choices.

\paragraph{14. Discriminant of a product.}\label{ap:law:5:14}
\textbf{Yes, for finite pairings, with the discriminants in their natural tensor spaces.}
When $\RR_X(F,G)$ is finite, one has
\[
 \mathfrak D_X(FG)=
 \bigl(\mathfrak D_X(F)\otimes\mathfrak D_X(G)\bigr)\,\RR_X(F,G)^2 .
\]
There is no opposite-sign contact, so the absolute orders add
and the tensor factors identify by regrouping. For disjoint
supports the product rule for differentials contributes
$G(a)^{\epsilon_a}$ at each entry of $F$, and the analogous
factor at each entry of $G$. Their product is
$\RR_X(F,G)\RR_X(G,F)$, which proves the assertion by symmetry.
A shared zero or shared pole forces a repeated entry of $FG$
and a zero resultant, giving zero on both sides. In one common
affine coordinate on the sphere this is the scalar polarization
identity of Gustafsson and Tkachev, written without division.

\paragraph{15. Division and quotients.}\label{ap:law:5:15}
\textbf{Yes, for finite pairings and a nonzero denominator.}
For nonzero meromorphic functions and finite pairings on the right
with nonzero denominator,
\[
 \RR_X(F/H,G/K)=
 \frac{\RR_X(F,G)\RR_X(H,K)}{\RR_X(F,K)\RR_X(H,G)} .
\]
Inverting one input reciprocates a finite nonzero value.
Inverting both changes both signs and preserves even a zero
value. Apply property~7 to $F,H^{-1}$ and $G,K^{-1}$.

\paragraph{16. Cancellation.}\label{ap:law:5:16}
\textbf{Yes. Cancel in the divisor before evaluating.}
The equality $(F/H)=(F)-(H)$ of divisors proves cancellation
before evaluation. In a displayed quotient of pairings, a
finite nonzero factor cancels by property~7. For nonconstant $F$,
$\RR_X(F/F,F)=1$, although
$\RR_X(F,F)/\RR_X(F,F)$ reads $0/0$. Reduction cannot resolve
mixed signs in the final pair. For example $F=z$, $G=z/(z-1)^2$
have a common zero at $0$ and opposite orders at infinity.

\paragraph{17. Successive elimination.}\label{ap:law:5:17}
\textbf{Yes, when the required slices exist and the signed powers are regular on the grid.}
Let $X,Y$ be compact connected Riemann surfaces, and let
$p$ on $X$ and $h$ on $Y$ be nonzero meromorphic functions
with divisors $\sum m_a[a]$ and $\sum n_b[b]$, respectively.
Let $Q$ be a nonzero meromorphic function on $X\times Y$.
For each $a\in S_p$ assume that $Q$ restricts on $\{a\}\times Y$
to a nonzero meromorphic function $Q_a$ on $Y$. In local
coordinates $Q=U/V$, this means that the orders of $U$ and $V$
transverse to the section are equal. Cancel the common power
of the transverse coordinate before restriction. The remaining
numerator and denominator on the section are both nontrivial.
We use the same convention for horizontal slices.
Define the meromorphic function
\[
 A(y)=\prod_{a\in S_p}Q_a(y)^{m_a}.
\]
It is the unique continuation of
$\RR_X(p,Q(\cdot,y))$ from generic $y$. Here
\emph{generic} on a compact surface means outside a finite set.

To verify this assertion, cover $X\times Y$ by finitely many
smaller coordinate bidisks whose closures are contained in
bidisks where $Q=U/V$ with $U,V$ holomorphic and neither
identically zero. In each larger bidisk choose a fixed first
coordinate at which $U$ is not identically zero as a function
of the second coordinate, and do the same for $V$.
Their one-variable zero sets meet the smaller closed parameter
disk in finite sets. Outside the union of these exceptions both
restrictions to the $x$-slice are nontrivial in every chart
meeting it. The local quotients agree by cross multiplication
and define a nonzero meromorphic slice on $X$.

Near a marked section $x=a$, use a local variable $u$ with
$u(a)=0$ and remove the common power of $u$ from $U,V$.
The two remaining restrictions at $u=0$ are both nontrivial
by hypothesis. Away from their isolated zeros, the reduced
numerator and denominator are units near $(a,y)$. Their quotient
is a jointly holomorphic, nonvanishing representative of the
meromorphic germ there. Values assigned to the original quotient
where both entries vanish have no bearing on this assertion.
Compactness and finiteness of $S_p$ again exclude only finitely
many parameters.
Intersect the cofinite set of parameters giving nonzero meromorphic
slices with the cofinite sets giving joint units at the finitely many
marks. On this same cofinite set the defining product gives
$\RR_X(p,Q(\cdot,y))=A(y)$. The identity theorem proves
uniqueness. For an empty list the product is $1$.

At any further parameter where the slice is nonzero meromorphic
and $Q$ is a holomorphic map to the sphere near all marked
points, the restrictions give the same values there. To see this,
choose one sphere chart near the joint value, using $1/Q$ at
infinity. Its holomorphic representative restricts along both
axes, and each restriction agrees on a punctured neighborhood
with the corresponding reduced germ. In fact, if $Q=U/V$
and the finite chart is represented by $C/D$ with $D$ a unit,
then $UD=CV$. After canceling the common transverse power,
restriction gives that identity on the marked axis with a
nontrivial denominator. In the reciprocal chart use $VD=CU$
instead. Apply the same argument to the other axis, canceling
its transverse power separately if necessary. Uniqueness of
continuation gives the same sphere value at the center. The orders along the
axes can differ, as for $x+y^2$ at the origin. In particular, when the slice pairing is admissible, it agrees
with $A$ as a sphere value. Indeed, when all contact factors
are finite one can multiply their holomorphic germs, and when
the contacts have the opposite sign one applies the same
argument to the reciprocal. Regularity of a \emph{reduced
one-variable slice} alone would not ensure this agreement.

Suppose now that at each $(a,b)\in S_p\times S_h$ the map $Q$
is holomorphic to the sphere and $Q(a,b)^{m_a n_b}$ is finite.
For a negative power use the reciprocal chart at a pole.
Then
\[
 \RR_Y(A,h)=\RR_Y(h,A)
    =\prod_{a\in S_p,\,b\in S_h} Q(a,b)^{m_a n_b}.
\]
Indeed at each $b$ the germ $A^{n_b}$ is the product of the
holomorphic germs $Q_a^{m_a n_b}$. Hence
$n_b\ord_b A\ge0$, so the outer pair is admissible and its
value is finite. For evaluation in both orders use the finite
union $S_h\cup S_A$, assigning order zero at points outside
each function's support. In the $h$-first product every point
of $S_A\setminus S_h$ contributes one. The remaining factors
give the grid product by the preceding germ calculation. Apply
law~9 on the full union to reverse the order. The extra points
cannot in general be omitted from this reverse evaluation.
If either function is constant the same conclusion follows
from the empty product and the zero sum of the orders of a
principal divisor. No division by a grid value is involved.
The value is zero precisely when $Q$ has a zero at a like-sign pair
or a pole at an unlike-sign pair of the grid.

\paragraph{18. Associativity along a chain.}\label{ap:law:5:18}
\textbf{Yes, under the grid hypotheses in both directions, even when the answer is zero.}
Keep the grid hypotheses of law~17 and suppose also that the
restrictions $Q^b=Q(\cdot,b)$ are nonzero meromorphic functions
on $X$ for all $b\in S_h$. Then
$B(x)=\prod_b Q^b(x)^{n_b}$ continues the generic values of
$\RR_Y(Q(x,\cdot),h)$ by laws~9 and~17. At each $a$ the
germ $B^{m_a}$ is holomorphic, by the same signed-power
argument. Thus both orders of elimination are admissible and
\[
 \RR_X(p,B)=\prod_a\prod_b Q(a,b)^{m_a n_b}=\RR_Y(A,h).
\]
At each cell take the direct chart for a positive exponent
and the reciprocal chart for a negative exponent. The grid
hypothesis gives a finite value in the indicated chart, which
may be zero. Both outer products have exactly these same finite
factors. No cancellation is necessary.

\begin{example}[Specialization of a reduced slice]\label{ap:gt:slice}
On two spheres put
\[
 p(x)=\frac{x}{x-1},\qquad h(y)=\frac{y-2}{y-3},\qquad
 Q(x,y)=\frac{x+y}{x+2y}.
\]
The entire grid $\{0,1\}\times\{2,3\}$ consists of regular,
nonzero values of $Q$. For $0<|y|<1/4$ the evaluations at
$x=0,1$ give
\[
 A(y)=\frac{1+2y}{2(1+y)}.
\]
At $y=0$ the reduced slice $x/x$ is the constant $1$, so
$\RR_X(p,Q(\cdot,0))=1$, whereas $A(0)=1/2$. All the
reduced slices for $|y|<1/4$ are finite and nonzero at $0,1$.
It is the joint map at $(0,0)$ that is indeterminate.
The outer identity still holds. In fact
$B(x)=(x+2)(x+6)/((x+4)(x+3))$, and
$A(2)/A(3)=B(0)/B(1)=20/21$.
This also illustrates the role of the union of supports in law~17.
The divisor of $A$ is $[-1/2]-[-1]$. Thus the reverse evaluation is
$h(-1/2)/h(-1)=(5/7)/(3/4)=20/21$.
Restricting it to $S_h=\{2,3\}$ would give $1$, since both orders
of $A$ there are zero.

If the final divisor meets the indeterminacy, even the outer
answers may differ. Replace $h$ by $y/(y-1)$. Now the two
restrictions through the grid point $(0,0)$ give $1/2$ and $1$.
The generic products give the same $A$ as before and
$B(x)=(x+2)/(x+1)$. Both outer pairings exist, but
\[
 \RR_Y(A,h)=A(0)/A(1)=2/3,\qquad
 \RR_X(p,B)=B(0)/B(1)=4/3 .
\]
\end{example}

\paragraph{19. Degree changes.}\label{ap:law:5:19}
\textbf{The order at infinity supplies the correction to the affine formula.}
On the sphere put $s=-\ord_\infty F$, $t=-\ord_\infty G$.
First reduce both fractions. For $F=P/Q$, the finite orders are
the root multiplicities of $P$ minus those of $Q$. In the
coordinate $w=1/z$,
\[
 F(1/w)=w^{-s}
 \frac{w^{\deg P}P(1/w)}{w^{\deg Q}Q(1/w)},\qquad s=\deg P-\deg Q.
\]
The remaining quotient is a unit with value the ratio of
leading coefficients at zero. The same description holds for
$G$. Thus the intrinsic divisor product uses exactly the reduced
finite root lists and this one additional order at infinity.
In particular, admissibility checks the contact signs at the
finite points and the sign of $st$ together.
When the supports are disjoint, $st=0$ and
\[
 \RR_X(F,G)=\Res_{\rm rat}(F,G)
 \begin{cases}
  G(\infty)^{-s},&t=0,\\
  F(\infty)^{-t},&s=0 .
 \end{cases}
\]
The branches agree for $s=t=0$. In the first branch the finite
factors give the affine quotient by \eqref{ap:th:rat:product} and
the missing order at infinity gives the correction. Interchange
proves the other branch. If $st\ne0$, admissibility gives zero
for $st>0$ and infinity for $st<0$ by property~2.
Thus a degree drop calls for recomputing the actual orders,
including infinity. For $F=z$ and $G_u=(uz+1)/(z+2)$ the
resultant is $1/(2u)$ for $u\ne0$, and infinity for $u=0$.

\paragraph{20. A common root of three inputs.}\label{ap:law:5:20}
\textbf{Yes, if the pencil is regular on the support and has no fixed zero at a pole.}
Suppose $G,H$ are holomorphic at $S_F$ and do not vanish
simultaneously at any pole of $F$. For generic $t$ one has
\[
 \RR_X(F,G+tH)=
 \frac{\prod_{m_a>0}(G(a)+tH(a))^{m_a}}
      {\prod_{m_b<0}(G(b)+tH(b))^{-m_b}} .
\]
The denominator is a nonzero polynomial. Outside its roots
and any parameter giving the identically zero function, the
pair is admissible and the formula follows by evaluation.
This rational function of $t$ is identically zero exactly when
one numerator factor is, equivalently when $F,G,H$ share a zero.
Without the hypotheses, $F=z$, $G=z+1$, $H=z+2$ on the sphere
have no common zero, yet the generic pairing vanishes because
of the common pole at infinity.

\clearpage
\subsection{Evaluation on a disk and its discriminant}\label{ap:th:eval}\running{\thesubsection\quad Evaluation on a disk}

\begingroup
\setlength{\abovedisplayskip}{7pt plus 2pt minus 3pt}
\setlength{\belowdisplayskip}{7pt plus 2pt minus 3pt}
\setlength{\belowdisplayshortskip}{5pt plus 2pt minus 2pt}
Fix $0<r\le1$ and let $D_r=\{z:|z|<r\}$.

\begin{resultantdefinition}[Evaluation on the disk]\label{ap:th:frac:disk}
Write $\ord_a F$ for the integer $k$ such that $(z-a)^{-k}F(z)$
extends holomorphically and is nonzero at $a$.
Let $F,G$ be nonzero meromorphic functions near $\overline D_r$,
with neither zeros nor poles on its boundary. Let $S_F$ consist of
the zeros and poles of $F$ in $D_r$, and likewise for $G$. For
$S_F\cap S_G=\varnothing$ define
\[
 \boxed{\displaystyle \Nm_r(F;G)=\prod_{a\in S_F}G(a)^{\ord_a F}.}
\]
We also use the following holomorphic extension of the rule.
If $f$ is holomorphic near $\overline D_r$ and nonzero on the circle,
allow \emph{any} $g$ holomorphic near $\overline D_r$, even $g=0$.
Then $\Nm_r(f;g)$ is the product of $g$ over the zeros of $f$ with
multiplicity, with value $1$ for an empty list.
\end{resultantdefinition}

This is divisor evaluation \cite[Remark~1]{GustafssonTkachev2009}.
The disjoint case is called the meromorphic rule.

List the points of $S_F$ with repetitions as $a_i$, assigning
$\epsilon_i=1$ to zeros and $\epsilon_i=-1$ to poles. Thus a pole of
order $k$ supplies $k$ entries of sign $-1$. Put
\[
 s_F=\sum_i\epsilon_i,\qquad q_F=\sum_{i<j}\epsilon_i\epsilon_j,\qquad
 F(z)=U_F(z)\prod_i(z-a_i)^{\epsilon_i}
     =U_F(z)\frac{Z_F(z)}{P_F(z)}.
\]
Here $Z_F,P_F$ are the monic zero and pole polynomials. Removing
the specified orders leaves $U_F$ holomorphic and nowhere zero
near $\overline D_r$. These lists always use the reduced function.

\begin{resultantdefinition}[Discriminant for disk evaluation]\label{ap:th:eval:disc}
For holomorphic $f$ nonvanishing on the circle, with $m$ interior
zeros counted with multiplicity, set
\[
 \boxed{\displaystyle
 \Disc^{\mathrm{ev}}_r(f)=(-1)^{m(m-1)/2}\Nm_r(f;f').}
\]
For meromorphic $F$ with distinct entries set
\[
 \Disc^{\mathrm{ev}}_r(F)=(-1)^{q_F}\prod_i c_i^{\epsilon_i},
 \qquad c_i=\lim_{z\to a_i}(z-a_i)^{-\epsilon_i}F(z).
\]
Set the value to zero at a repeated entry. Empty products are one.
\end{resultantdefinition}

At a simple zero $c_i=F'(a_i)$, and at a simple pole
$c_i^{-1}=(1/F)'(a_i)$. Thus the prescriptions agree for a
holomorphic input, including a repeated zero where $f'$ vanishes.

\paragraph{1. Determinant.}\label{ap:law:6:1}
\textbf{Yes. Use one multiplication determinant for holomorphic evaluation and a ratio for meromorphic evaluation.}
For a monic polynomial $P$ with all its roots in $D_r$, let
$M_P(G)$ be multiplication by $G$ modulo $P$, using the Taylor
expansion at each root through one less than its order. It suffices
that $G$ be holomorphic at those points. Indeed the Chinese remainder
theorem identifies $\C[z]/(P)$ with the direct sum of the truncated
Taylor rings. In each summand the matrix is triangular with diagonal
$G(a)$. Consequently
\[
 \Nm_r(f;g)=\det M_{Z_f}(g),\qquad
 \Nm_r(F;G)=\frac{\det M_{Z_F}(G)}{\det M_{P_F}(G)}.
\]
The second formula uses the meromorphic rule. The empty determinant
is one. For polynomials of degrees $m,n$ with all roots inside and
first leading coefficient $A$, the Sylvester determinant is
$A^n\Nm_r(f;g)$.

\paragraph{2. Common roots.}\label{ap:law:6:2}
\textbf{Yes for holomorphic evaluation. The meromorphic rule excludes all contacts.}
The holomorphic product vanishes exactly at a shared zero in $D_r$.
The meromorphic rule gives only nonzero values on its domain.
It excludes shared zeros and shared poles as well as contacts of
opposite signs. The four polynomial tests pairing $Z_F,P_F$ with
$Z_G,P_G$ distinguish these cases by the ordinary common-root criterion.

\paragraph{3. Multiplicity and rank.}\label{ap:law:6:3}
\textbf{Yes. The multiplication matrix counts shared orders for each holomorphic test.}
On a summand of length $k$, multiplication by $g$ of order $l$ has
nullity $\min(k,l)$, since a unit is invertible and multiplication by
$(z-a)^l$ shifts the basis by $l$ places. For $g=0$ take $l=\infty$.
Thus nullity adds the common orders, and nullity at least $j$ is
equivalent to vanishing of all minors of size $m-j+1$ for
$1\le j\le m$. The same calculation applies to each of the four
polynomial tests in law~2.

\paragraph{4. B\'ezout identities.}\label{ap:law:6:4}
\textbf{Yes for holomorphic inputs. Meromorphic admissibility instead tests coprimality of the support polynomials.}
For $m>0$ take a polynomial $v$ representing
$\operatorname{adj}(M_{Z_f}(g))[1]$, where $[1]$ is the constant class.
Then $\Nm_r(f;g)-gv$ is divisible by $Z_f$, hence by $f$ in the ring
of functions holomorphic near the closed disk. This gives
$fu+gv=\Nm_r(f;g)$ there. For $m=0$ take $u=1/f$ and $v=0$.
Division by a nonzero value gives target $1$, which a common zero
precludes. For meromorphic data disjointness instead amounts to a
polynomial B\'ezout identity for $Z_FP_F,Z_GP_G$. Allowing meromorphic
coefficients in $Fu+Gv=1$ would always permit $u=1/F$.

\paragraph{5. Product over roots.}\label{ap:law:6:5}
\textbf{Yes. The unit of the second input is evaluated at the first input's support.}
With $b_j,\eta_j$ the signed list for $G$, substitution gives
\[
 \Nm_r(F;G)=
 \prod_i U_G(a_i)^{\epsilon_i}
 \prod_{i,j}(a_i-b_j)^{\epsilon_i\eta_j}.
\]
This also holds for holomorphic inputs with shared zeros if $g$
has no boundary zero. In general the defining holomorphic product
requires no factorization of $g$.

\paragraph{6. Irreducibility.}\label{ap:law:6:6}
\textbf{Yes for fixed positive holomorphic counts. The disjoint meromorphic pairing never vanishes.}
On the fixed positive count domains of \S\ref{ap:th:normalized},
\eqref{ap:th:norm:unitproduct} gives
\[
 \Nm_r(f;g)=\Res^{\mathrm{norm}}_r(f,g)\,\frac{\prod_i U_g(a_i)}{c_f^n c_g^m}.
\]
The multiplier is holomorphic and nowhere zero. Indeed $Z_g$ and
$U_g=g/Z_g$ on the contour depend holomorphically on $g$ by
\S\ref{ap:th:normalized}. Since $U_g$ extends across the zeros of
$g$, the residue theorem gives
\[
 \sum_{i=1}^{m}U_g(a_i)^j
 =\frac{1}{2\pi i}\int_{|z|=r}
      U_g(z)^j\frac{f'(z)}{f(z)}\,\dd z,\qquad 1\le j\le m .
\]
The right sides are holomorphic in the pair. In particular
the compact-open continuity follows from the same contour estimate
as in \S\ref{ap:th:normalized}, since $U_g=g/Z_g$ on the contour
and $Z_g$ stays uniformly separated from zero there locally.
Newton's identities
therefore give a holomorphic product, nonzero because $U_g$ is a
unit. This is the power-sum argument used again in
property~\lawref{6}{17}. Property~\lawref{3}{6} of
\S\ref{ap:th:normalized} now proves irreducibility up to
holomorphic units.
The disjoint meromorphic rule has no vanishing locus.

\paragraph{7. Multiplicativity.}\label{ap:law:6:7}
\textbf{Yes, using the same evaluation rule throughout.}
In the first slot
orders add, and in the second slot values multiply. For holomorphic
inputs a zero factor simply gives zero.
For either the meromorphic rule or the compact-surface pairing in
\S\ref{ap:th:gt}, write $L$ for the evaluation. If every pair
$F_i,G_j$ has disjoint supports, addition of orders gives, for
finite families and integers $u_i,v_j$,
\[
 L\left(\prod_i F_i^{u_i},\prod_j G_j^{v_j}\right)
   =\prod_{i,j} L(F_i,G_j)^{u_i v_j}.
\]
All values on the right are finite and nonzero.
To see why cancellation within a family causes no problem, write
$H=\prod_i F_i^{u_i}$ and $K=\prod_j G_j^{v_j}$ as meromorphic
germs, reducing each product before evaluation. The order of $H$
at $a$ is $\sum_i u_i\ord_a F_i$, so its support is contained
in the finite union $S$ of the first supports. Every $G_j$ is a
unit on $S$. Hence $K$ is a unit there too and
\[
 L(H,K)=\prod_{a\in S}
   \left(\prod_j G_j(a)^{v_j}\right)^{\sum_i u_i\ord_a F_i}.
\]
Points removed by cancellation contribute $1$. Expanding the
finite products gives the formula, including negative exponents.

\paragraph{8. Bihomogeneity.}\label{ap:law:6:8}
\textbf{Only the second scaling contributes, with exponent given by the first signed count.}
For nonzero scalars,
$\Nm_r(\lambda F;\mu G)=\mu^{s_F}\Nm_r(F;G)$, by the defining
product. The first scaling drops out. For holomorphic $f$ one has
$s_f=m$.

\paragraph{9. Interchange.}\label{ap:law:6:9}
\textbf{No in general. Swapping the inputs also changes the unit factors.}
The difference factors in law~5 acquire $(-1)^{s_Fs_G}$ on
interchange, but the unit factors need not agree. In particular,
if $f=UP$ and $g=VQ$ have monic interior zero polynomials $P,Q$
of degrees $m,n$ and holomorphic units $U,V$, property~5 gives
\[
 \Nm_r(f;g)=(-1)^{mn}
 \frac{\prod_{P(a)=0}V(a)}{\prod_{Q(b)=0}U(b)}\,\Nm_r(g;f).
\]
The denominator is a unit even at a shared zero. For $F=z$,
$G=2$ the values are $2$ and $1$. Thus even a sign cannot in
general account for the difference.

\paragraph{10. Shears.}\label{ap:law:6:10}
\textbf{Yes for holomorphic shears in the second input. Meromorphic shears need additional conditions.}
For holomorphic $h$ the identity
$\Nm_r(f;g+hf)=\Nm_r(f;g)$ holds by evaluation. For meromorphic
inputs it suffices that $HF$ vanish on $S_F$ and both evaluations
exist. This condition matters at poles. For $F=1/z$, $G=1$,
$H=z$ the value changes from $1$ to $1/2$.

\paragraph{11. Linear combinations.}\label{ap:law:6:11}
\textbf{No. Changing the first input can move the evaluation points.}
Even a determinant-one change of the first input can change the
value while preserving both counts. Take $f=z$, $g=z-b$,
$0<|b|<r$. Then $\Nm_r(f;g)=-b$, whereas
$\Nm_r(f+g;g)=g(b/2)=-b/2$.

\paragraph{12. Changes of variables.}\label{ap:law:6:12}
\textbf{Yes. Proper pullback raises the value to the degree of the map.}
Suppose $\phi$ maps $D_s$ properly onto $D_r$ with degree $d$,
extends holomorphically past the circle and takes boundary to
boundary. Here degree $d$ counts each interior fiber with
its local multiplicities. Then
\[
 \Nm_s(F\circ\phi;G\circ\phi)=\Nm_r(F;G)^d.
\]
Each point contributes the same value at its preimages, and their
local degrees add to $d$. In particular a rotation leaves the
evaluation unchanged. This proof includes holomorphic zero values.

\paragraph{13. Derivative and discriminant.}\label{ap:law:6:13}
\textbf{A modified formula holds. The unit contributes once at each selected entry with its sign.}
Substitution of the factorization of $F$ in $c_i$ gives
\[
 \Disc^{\mathrm{ev}}_r(F)=
 \prod_i U_F(a_i)^{\epsilon_i}
 \prod_{i<j}(a_i-a_j)^{2\epsilon_i\epsilon_j}.
\]
Indeed reversing one difference for each pair supplies exactly
$(-1)^{q_F}$. A repetition in a reduced list has equal signs, so
the formula also gives zero there. In particular
$\Disc^{\mathrm{ev}}_r(f)=\Disc(Z_f)\Nm_r(f;U_f)$.
Thus for $f=A Z_f$ of positive degree $m$ the answer is
$A^m\Disc(Z_f)$, in general different from the classical
$A^{2m-2}\Disc(Z_f)$.

\paragraph{14. Discriminant of a product.}\label{ap:law:6:14}
\textbf{A modified formula holds. The cross term uses both orders of evaluation.}
For disjoint meromorphic supports one has
\[
 \boxed{\displaystyle
 \Disc^{\mathrm{ev}}_r(FG)=(-1)^{s_Fs_G}
 \Disc^{\mathrm{ev}}_r(F)\Disc^{\mathrm{ev}}_r(G)
 \Nm_r(F;G)\Nm_r(G;F).}
\]
Indeed $q_{FG}=q_F+q_G+s_Fs_G$, and the leading coefficient at
$a_i$ acquires the factor $G(a_i)$, with the corresponding factor
$F(b_j)$ on the other list. Repetitions give zero on both sides.
For holomorphic pairs with neither factor vanishing on the circle
the identity extends to a shared zero, again by vanishing. Both
orders of evaluation are essential. For $f=z$, $g=2(z-b)$,
$0<|b|<r$, the cross factor is $2b^2$, whereas $\Nm_r(f;g)^2=4b^2$.

\paragraph{15. Division and quotients.}\label{ap:law:6:15}
\textbf{Yes, when all four cross evaluations are nonzero.}
For holomorphic representatives with no boundary zeros, if all
four cross evaluations are nonzero then
\[
 \Nm_r(A/B;C/D)=
 \frac{\Nm_r(A;C)\Nm_r(B;D)}{\Nm_r(A;D)\Nm_r(B;C)} .
\]
Subtract the two orders at each point and evaluate $C/D$ there.
This proves independence of the representatives. The same calculation
allows meromorphic representatives with pairwise disjoint supports
across the two slots.

\paragraph{16. Cancellation.}\label{ap:law:6:16}
\textbf{Yes. Reduce the fractions before evaluating.}
Equal numerator and denominator orders cancel by subtraction, so
one may first reduce each fraction. For instance $z/z$ against $z$
gives $1$ after reduction, though the unreduced ratio is $0/0$.
In the holomorphic rule a zero common factor of two scalar products
cannot be cancelled from an equality of their values.

\paragraph{17. Successive elimination.}\label{ap:law:6:17}
\textbf{Yes. A complete interior list gives a holomorphic intermediate product.}
Suppose $f,g$ are holomorphic near $\overline D_r\times\overline D_s$
and $f$ is nonvanishing for $|z|=r$, $|w|\le s$. Then
\[
 E(w)=\Nm_{z,r}(f;g)(w)=\prod_{f(a,w)=0,\ |a|<r} g(a,w)
\]
is holomorphic near $\overline D_s$. In fact the power sums of
the displayed list of values, starting at power zero, are
\[
 \frac{1}{2\pi i}\int_{|z|=r}
        g(z,w)^j\frac{f_z(z,w)}{f(z,w)}\,\dd z .
\]
The residue theorem gives the formula including multiplicities.
The count is locally constant and Newton's identities give the product
holomorphically. Thus $\Nm_{w,s}(h;E)$ vanishes exactly when
$f(a,b)=g(a,b)=h(b)=0$ at some interior pair, for holomorphic $h$
nonvanishing on $|w|=s$. For meromorphic families represented by
quotients of such holomorphic functions, assume the four evaluations
in law~15 are defined and nonzero on every fiber. Their quotient is
then holomorphic and nonzero, and evaluation at a second signed list
uses the same product with signed exponents. A vanishing test requires
the holomorphic rule.

\paragraph{18. Associativity along a chain.}\label{ap:law:6:18}
\textbf{Yes for complete compatible lists. Specialization and reduction need separate checks.}
Let $p(y)$ be holomorphic near $\overline D_r$ and nonvanishing
on $|y|=r$, let $q(y,z)$
be holomorphic near the closed bidisk and nonvanishing for
$|y|\le r$, $|z|=s$, and let $h(z)$ be holomorphic near
$\overline D_s$.
Writing $a_i$ for the interior root list of $p$, we obtain
\[
 \Nm_{z,s}\bigl(\Nm_{y,r}(p;q);h\bigr)
 =\prod_i\prod_{\substack{q(a_i,b)=0\\|b|<s}}h(b)
 =\Nm_{y,r}\bigl(p;\Nm_{z,s}(q;h)\bigr).
\]
The first pivot is $\prod_i q(a_i,z)$, whose root list is the
concatenation of the lists in the middle. Law~17 justifies the
other bracketing.

\emph{The meromorphic rule.}
Let $p,h$ be nonzero meromorphic functions near the respective
closed disks, with no zeros or poles on the corresponding circles.
Write $(a_i,\epsilon_i)$ for the reduced signed list of $p$.
Suppose $q=U/V$, with $U,V$ holomorphic near the closed bidisk
and nonzero for every $|y|\le r$ and
$z\in\partial D_s\cup S_h$. Put
\[
 A(z)=\prod_i q(a_i,z)^{\epsilon_i},\qquad
 B(y)=\Nm_{z,s}\bigl(q(y,\cdot);h\bigr).
\]
In $A$ the restrictions are meromorphic functions of $z$.
Then $A$ continues the first evaluation from an open collar of
$|z|=s$, $B$ is a holomorphic unit near $\overline D_r$, and
\[
 \Nm_{z,s}(A;h)=\prod_i B(a_i)^{\epsilon_i}
                =\Nm_{y,r}(p;B).
\]

\begin{proof}[Proof of the meromorphic rule in law~\lawref{6}{18}]
Compactness gives an open collar of $|z|=s$ on which both
representatives are nonzero for every $|y|\le r$.
There the $y$-slices are units and
$\Nm_{y,r}(p;q(\cdot,z))=A(z)$. Each $U(a_i,\cdot)$ and
$V(a_i,\cdot)$ is holomorphic near $\overline D_s$ and nonzero
on $\partial D_s\cup S_h$. Their signed product $A$ is therefore
meromorphic near $\overline D_s$ and a unit along that set.
The collar determines
its continuation uniquely. At any other parameter $z_0$
admissible for the meromorphic evaluation, where the joint map is regular at each $(a_i,z_0)$,
restrict the reduced joint germ to define the slice.
Indeed take a local chart $C/D$ there with $D(a_i,z_0)\ne0$
and $UD=CV$. Since $V(a_i,\cdot)$ is nontrivial, it has no
zeros in a sufficiently small punctured neighborhood of $z_0$.
Hence $U(a_i,z)/V(a_i,z)$ tends to $C(a_i,z_0)/D(a_i,z_0)$,
the value of the reduced slice at $a_i$. At negative exponents
these values are nonzero by admissibility. Taking the finite
signed product proves agreement with the continuation.
For example, if $U=V=z$, take $C=D=1$ at $z_0=0$.
Both original entries vanish identically on the slice, yet the
reduced slice is the unit $1$. Each signed factor is therefore
$1$, even at a pole of $p$, and the continued first evaluation
is regular with value $1$.

Write $h=H_1/H_2$ with $H_1,H_2$ holomorphic near $\overline D_s$
and their separate zero lists precisely the zeros and poles of
$h$. This is possible by multiplying $h$ by its monic pole
polynomial. By law~17 each evaluation of $H_1,H_2$ on the
$z$-roots of either $U$ or $V$ is holomorphic in $y$, and
the exclusions on $S_h$ make all four evaluations nonzero.
Law~15 gives $B$ as their quotient, including when $U,V$ have
common roots. This proves the unit assertion.

For $b\in D_s$,
\[
 \ord_b A=\sum_i\epsilon_i\ord_b q(a_i,\cdot).
\]
All points contributing on the right lie outside $S_h$.
Evaluate $h$ on the finite union of these supports and add
exponents, retaining exponent zero at a cancellation. The
result is the product of $B(a_i)^{\epsilon_i}$, which equals
the other outer evaluation because $B$ is a unit.
\end{proof}

\emph{A defined first evaluation can differ from its continuation.}
Take
\[
 r=\tfrac14,\qquad s=\tfrac34,\qquad
 p(y)=1/y,\qquad q(y,z)=\frac{y+z}{y+2z},\qquad h(z)=z-\tfrac12 .
\]
For $|y|\le1/4$ neither representative vanishes at $z=1/2$
or on $|z|=3/4$. For $0<|z|<1/8$ the zero $-z$ and the pole
$-2z$ of the $y$-slice are interior and distinct from $0$.
The first evaluation is $q(0,z)^{-1}=2$, hence $A\equiv2$.
At $z=0$ the reduced slice $y/y$ is $1$, giving instead
$\Nm_{y,r}(1/y;1)=1$. This is the indeterminacy of
Example~\ref{ap:gt:slice}. For the other order, the $z$-root
and pole are $-y$ and $-y/2$ when $y\ne0$, so
$B(y)=h(-y)/h(-y/2)$ and $B(0)=1$ also by reduction.
The two outer answers are both $1$ since $A$ has empty divisor
and $B(0)^{-1}=1$.

\paragraph{19. Degree changes.}\label{ap:law:6:19}
\textbf{Only changes to the selected list matter. Degree loss outside the disk has no effect.}
The preceding identities use actual interior lists, with no nominal
degree or leading coefficient. A degree loss outside the disk creates
no factor. For example $q(y,z)=1+yz$ has no interior $z$-zero for
$|y|\le r$, $s<1$, even at $y=0$ where its degree drops. A change
of the selected list does matter. For $s<t$ and admissible circles,
\[
 \Nm_t(A;h)=\Nm_s(A;h)
   \prod_{\substack{b\in S_A(t)\\s<|b|<t}}h(b)^{\ord_b A},
\]
where $S_A(t)$ is the support inside $D_t$. Splitting the product
proves this correction without division, also for holomorphic zero
values. A zero or pole on the pivot circle itself lies outside the
definition.

\paragraph{20. A common root of three inputs.}\label{ap:law:6:20}
\textbf{Yes for holomorphic inputs. For meromorphic data, test the zero and pole polynomials separately.}
For holomorphic $f,g,h$ with $f$ nonvanishing on the circle,
\[
 \Nm_r(f;g+th)\equiv0\ \text{in }t
 \quad\Longleftrightarrow\quad
 f,g,h\text{ share a zero in }D_r .
\]
The product of the linear polynomials $g(a)+th(a)$ is identically
zero precisely when one factor is identically zero. For meromorphic
data apply this test to $Z_F,Z_G,Z_H$ to detect shared zeros,
or to $P_F,P_G,P_H$ to detect shared poles. These substitutions
are necessary if the disjoint rule excludes the contact in question.
\par\endgroup

\subsubsection{Iterated resultants}\label{th:nest}

An iterated resultant uses the scalar output of one elimination as an
input to the next. In the Hardy setting we must specify a determinant
coordinate for the first step. Knowing whether the operator is onto
does not specify this scalar. The first question is which variable
survives. If $f,g$ are fixed polynomials in $z$, the next
elimination against a polynomial $h(w)$ of degree $n\ge1$ has
only the constant $c=\Res_z(f,g)$ to work with. Even at $c=0$,
the Sylvester matrix for nominal degrees $0,n$ is $cI_n$.
Its determinant cannot locate a common root of $f,g$.

For $c\ne0$, the dependence on the order of the inputs in disk
evaluation is given by Definition~\ref{ap:th:frac:disk} and
\S\ref{ap:th:eval}, property~\lawref{6}{8}. On the sphere the constant has
empty divisor (Definition~\ref{ap:th:gt:res}). The full-disk pairing
$\mathcal P(c,h)$ of Proposition~\ref{th:frac:relative} is one since
both inner parts of $c$ are trivial. These three evaluations on
fractions exclude the zero function.

\paragraph{Eliminating two variables in succession.}

If a parameter $w$ survives the first elimination, write
$E_g(w)=\Res_z(f(z,w),g(z,w))$. For $f$ and $h$ monic of positive
degrees in $z$ and $w$, respectively, the evaluation of the second
resultant, including its sign on interchange, is given in
\S\ref{ap:th:cl:case}, property~\lawref{1}{17}. In the case $E_g\equiv0$,
each root $b$ of $h$ admits a common root of $f(\cdot,b)$ and
$g(\cdot,b)$, since the monic pivot keeps its degree.

\begin{example}\label{ap:iteratedsign}
For $f=z^2-w$, $g=z-a$, $h=w-b$ one obtains $E_g(w)=a^2-w$
and $\Res_w(E_g,h)=b-a^2$. The reverse order gives $a^2-b$.
\end{example}

\begin{example}[A rational identity]\label{ap:nest:ratidentity}
Let $G$ be rational on the sphere and $b$ finite with $G(b)$ finite
and nonzero. Put $F_w(z)=(z-w)/(z-b)$. By Definition~\ref{ap:th:gt:res}
of the meromorphic resultant of Gustafsson and Tkachev
\cite[Definition~1]{GustafssonTkachev2009},
\[
 E(w)=\RR_z(F_w,G)=G(w)/G(b),\qquad \RR_w(E,h)=\RR_w(G,h)
\]
for nonzero rational $h$ with divisor disjoint from that of $G$.
For every finite $w\ne b$ the divisor of $F_w$ is $[w]-[b]$.
Only $w$ can be a contact since $G(b)$ is a unit. Thus the
sphere pairing is admissible even when its value is zero or
infinity, and direct evaluation gives the first identity.
At $w=b$ the reduced first input is $1$ and both sides are $1$.
The quotient $G(w)/G(b)$ extends to the sphere and has the
same divisor as $G$, which proves the second identity.
In a more general family mixed contacts can prevent evaluation,
as for $z$ and $z/(z-1)^2$ in \S\ref{ap:th:gt},
law~\lawref{5}{16}.
\end{example}

For an intermediate fraction on a compact surface,
properties~\lawref{5}{15}--\lawref{5}{16} of \S\ref{ap:th:gt}
allow division and cancellation under the stated finiteness
and nonvanishing conditions, including some admissible contacts.
For the meromorphic disk rule in \S\ref{ap:th:eval},
properties~\lawref{6}{15}--\lawref{6}{16} require disjoint
supports across the two slots when evaluating the four factors.
One can first reduce the fractions to cancel common orders.

\subsubsection{The local norm over a parameter disk}

Take $0<r,s<1$. Suppose $f,g$ are holomorphic near the closed
bidisk $|z|\le r$, $|w|\le s$, and $f$ has no zero on
$|z|=r$, $|w|\le s$. Write $A(w)$ for the list of zeros of
$f(\cdot,w)$ in $|z|<r$, with multiplicity. For the holomorphic
evaluation $E_g(w)=\Nm_{z,r}(f;g)(w)$, the product formula and the
common-zero test after a second elimination are proved in
\S\ref{ap:th:eval}, property~\lawref{6}{17}. We identify the finite free
module and the complex quotient on which multiplication by $g$
realizes these two determinants.

Let $R$ be the ring of germs of holomorphic functions near the closed
$w$-disk and $S$ the analogous ring for the closed bidisk. A germ here
identifies two representatives that agree on a neighborhood of the
specified compact set. The following argument combines preparation
and division \cite[\S6.2, Theorems~6.2.3 and~6.2.5]{Lebl} with
the finite quotient in \S\ref{ap:th:eval}, property~\lawref{6}{1}.

\begin{theorem}[Successive local norms]\label{th:nest:tower}
Write $m$ for the common size of the lists $A(w)$. The monic
polynomial $W(z,w)=\prod_{a\in A(w)}(z-a)$ belongs to $R[z]$,
and $S/(f)\simeq R[z]/(W)$ is free of rank $m$ over $R$.
Multiplication by $g$ on this module has determinant $E_g\in R$.

Let $h\in R$ be nonvanishing on $|w|=s$, with $n$ zeros in $|w|<s$.
Then $\dim_\C S/(f,h)=mn$ and
\begin{equation}\label{th:nest:det}
 \Nm_{w,s}(h;E_g)
 =\det\nolimits_{\C}\bigl(M_g\mid S/(f,h)\bigr),
\end{equation}
where $M_g$ denotes multiplication by $g$.
\end{theorem}

\begin{proof}
Use the contour power sums of \S\ref{ap:th:eval}, property~\lawref{6}{17},
with the coordinate $z$ in place of $g$. Their zeroth term gives
$m$, and Newton's identities express the coefficients of $W$
as elements of $R$. The same contour works near the closed $w$-disk,
since compactness gives a fixed annulus about $|z|=r$ free of zeros
of $f$ for those parameters. If $m=0$, then $f$ is a unit and the
assertions follow with the empty determinant equal to one.

For $m>0$ the remainder of $u\in S$ is
\[
 L_u(z,w)=\frac{1}{2\pi i}\int_{|\zeta|=r}
 \frac{u(\zeta,w)}{W(\zeta,w)}
 \frac{W(\zeta,w)-W(z,w)}{\zeta-z}\dd\zeta .
\]
This is a polynomial in $z$ of degree less than $m$ over $R$.
By Cauchy's formula $u-L_u=Wv$, where $v$ is the Cauchy integral
of $u/W$ on the circle. For the germ assertion one can move
the contour slightly outward without crossing a zero of $W$,
so $v$ is holomorphic near the closed bidisk. For $u=f$ the
remainder vanishes at all the roots of $W$ to their prescribed
orders and is therefore zero. The quotient $f/W$ has no zeros on
the closed bidisk, so it is a unit. The same root count gives
uniqueness of the remainder of every $u$, proving the module
description with basis $1,z,\ldots,z^{m-1}$.

Specializing at a fixed $w$ gives multiplication by $g(\cdot,w)$
modulo $W(\cdot,w)$. Its determinant is $E_g(w)$ by
\S\ref{ap:th:eval}, property~\lawref{6}{1}, which proves the equality over $R$.

Put $B=R/(h)$. Taylor expansion at the distinct zeros $b$, of
orders $n_b$, gives
\[
 B\simeq\bigoplus_b\C[t_b]/(t_b^{n_b}),\qquad t_b=w-b .
\]
Indeed Hermite interpolation gives surjectivity, and the zero jets
are exactly the functions divisible by $h$. Reducing the free
module modulo $h$ gives $S/(f,h)\simeq B[z]/(W)$ of complex dimension
$mn$. On the summand at $b$, the successive quotients by the powers
of $t_b$ carry $n_b$ copies of the matrix at $w=b$. Multiplying
their determinants proves \eqref{th:nest:det}, also for repeated
roots. When $n=0$, $h$ is a unit and the product is empty.
\end{proof}

Representing each entry of the matrix over $B$ by its multiplication
operator on $B$ gives commuting $n$ by $n$ blocks. In these terms
\eqref{th:nest:det} is the classical determinant identity for
commuting blocks recalled in \cite[Theorem~1.1, (1)]{Soth}.

If $E_g$ has no zero on $|w|=s$, one may also put it in the first
slot. The sign and the two unit factors for this change are given by
\S\ref{ap:th:eval}, properties~\lawref{6}{5} and~\lawref{6}{9}.

The identity expresses transitivity of the norm in finite free
algebras. The contour construction specifies the algebra on the
chosen disks and accounts for every selected multiplicity.

The holomorphic determinant $E_g$ is the input to the second
elimination. To compare it with the Szeg\H{o}--Widom metric,
choose $\rho>r$ so that $f,g$ are holomorphic near
$|z|\le\rho$, $|w|\le s$. For each such $w$ the functions
$f(\rho\,\cdot\,,w),g(\rho\,\cdot\,,w)$ belong to $\HH$.
At radius $r/\rho$ their symbols are
$x=f(r\,\cdot\,,w)$ and $y=g(r\,\cdot\,,w)$, with $x$ nonzero
on $\T$. The pivot $x$ has roots $a/r$ for $a\in A(w)$,
so $D_0=\Nm(x;y)=E_g(w)$. Theorem~\ref{th:met:main} and
\eqref{th:met:weight} give $\E(x,y)=w_0|E_g(w)|^2$ with $w_0>0$.
This squared norm can serve as a holomorphic input only when
it is constant, since it is real valued.

\subsubsection{Associativity for complete root lists}

For polynomials $F(x,y),G(y,z)$, monic of fixed positive degrees
in their respective second variables, put
\[
             (F\star G)(x,z)=\Res_y(F(x,y),G(y,z)).
\]
Gotou \cite[preprint, \S4.2, Definition~4.13 and
Proposition~4.14, p.~12]{Gotou} gives this operation on projective
correspondences and proves associativity as an identity of rational
maps. Projective equations are defined up to scalar. The monic
normalization gives an equality of functions. Wolfram
\cite{Wolfram} studies associativity under conditions on
variable occurrences. Here monicity ensures that the
intermediate lists retain their full lengths.
The polynomial law is proved in \S\ref{ap:th:cl:case},
property~\lawref{1}{18}. The next assertion extends the fixed-disk version
of \S\ref{ap:th:eval}, property~\lawref{6}{18}, by allowing several disjoint
disks chosen locally in the parameter.

\begin{proposition}[Associativity for complete root lists]\label{th:nest:assoc}
Let $F(x,y),G(y,z),H(z,u)$ be monic polynomials of fixed positive
degrees in $y,z,u$, with coefficients holomorphic in $x,y,z$ on
disks $U,V,D$, respectively. Suppose that for each $x\in U$
every root $a$ of $F(x,\cdot)$ lies in $V$ and, for each such
$a$, every root $b$ of $G(a,\cdot)$ lies in $D$.
Using local norms on one or more disjoint disks to evaluate
complete lists defines a monic polynomial $F\star G$ in $z$
of degree $\deg_y F\cdot\deg_z G$, holomorphic in $x$, and
\begin{equation}\label{th:nest:brackets}
 (F\star G)\star H=F\star(G\star H)
   =\prod_{F(x,a)=0}\ \prod_{G(a,b)=0}H(b,u).
\end{equation}
The inner elimination $G\star H$ on the right need only be
defined near the $y$-values reached in this way.
\end{proposition}

\begin{proof}
Fix $x_0\in U$. Choose a closed disk
$D_0$ inside $D$ containing in its interior all the roots of
$G(a,\cdot)$ as $a$ runs through the roots of $F(x_0,\cdot)$.
About each distinct $a$ take a small closed disk $V_a$ in $V$.
We can take these disks pairwise disjoint and so small that every
root of $G(y,\cdot)$ stays in the interior of $D_0$ for $y\in V_a$.
Indeed the argument principle on $\partial D_0$ gives the full
degree at $a$ and the same count nearby. On each $\partial V_a$
the argument principle likewise keeps the number of roots of
$F(x,\cdot)$ fixed for $x$ close to $x_0$. These counts exhaust
the degree of $F$.

Apply Theorem~\ref{th:nest:tower} after translation and rescaling
of the disks. For fixed $u$, the product of $H(z,u)$ over the
roots of $G(y,\cdot)$ is holomorphic near each $V_a$. Taking
its norm over the roots of $F$ in each $V_a$ and multiplying
gives the right bracketing holomorphically in $x$. Applying the
same argument with $G(y,z)$ for fixed $z$ gives $F\star G$.
Its coefficients in $z$ are holomorphic by interpolation at fixed
distinct $z$-values, since its degree is fixed. All its roots
lie inside $D_0$, so another local norm gives the left bracketing.
Interpolation in $u$ gives holomorphic coefficients for both
products. Both orders use the same list, since the roots of $F\star G$ are
the concatenated lists of the $G(a,\cdot)$ with multiplicity.
Products on overlapping parameter neighborhoods agree because they use
the complete lists. Repeating this construction along a finite
chain and regrouping the finite products proves the same law
for every bracketing.
\end{proof}

One disk enclosing all first roots need not work for the inner
elimination on the right. Take
\[
 F=y^2-\tfrac14,\qquad G=z-(2-8y^2),\qquad
 H(z,u)=u-(1-z)^{-1}\quad (|z|<1).
\]
At $y=\pm1/2$ the next root is $0$, so both bracketings give
$H(0,u)^2=(u-1)^2$. Every disk containing both $y$-roots contains the segment
between them. At $y=0$ the next root is $2$, outside the stated
domain, and at $y=1/\sqrt{8}$ it meets the pole at $z=1$.
The two small disks in the proof avoid both obstructions. By continuity at $\pm1/2$ their radii can be chosen so that
$|2-8y^2|<1/2$ throughout both disks.

This is a finite analytic realization of composition of root lists.
For the geometric role of multiplicity, Dinh and Sibony
\cite[preprint, p.~4]{DS} count intermediate points when composing
analytic chains on compact K\"ahler manifolds. Here the local
scalar formula follows directly from the monic representatives in
Theorem~\ref{th:nest:tower}. Passing from a holomorphic equation
to its monic representative discards a unit. If the equation is
evaluated as the second input, the values of that unit must be
retained as in \S\ref{ap:th:eval}, property~\lawref{6}{5}.

For a polynomial chain in which the intermediate degrees drop,
Proposition~\ref{th:nest:degrees} gives the correction over any
field. We continue here with the monic representatives of
Proposition~\ref{th:nest:assoc}.

\begin{remark}[Discriminant of an intermediate equation]\label{ap:nest:intermediate}
Write $a_i$ for the root list of $F(x,\,\cdot\,)$ and
$G_i=G(a_i,z)$. Then
\[
 \Disc_z(F\star G)=
       \prod_i\Disc_z G_i\prod_{i<j}\Res_z(G_i,G_j)^2 .
\]
Apply \S\ref{ap:th:cl:case}, properties~\lawref{1}{7} and~\lawref{1}{14}, to the
factors of $F\star G$. The first factors detect a
multiple root of an individual equation. The others detect a
common output from two entries of the first list, including two
copies of the same entry.
\end{remark}

\begin{example}[Independent constraints and cancellation]\label{ap:nest:grid}
For independent monic constraints $p(y),q(z)$ and polynomial
$L(y,z)$, the two eliminations use the grid of roots of $p,q$
by \S\ref{ap:th:cl:case}, properties~\lawref{1}{5} and~\lawref{1}{17}. More generally, for
arbitrary finite signed divisors $\sum_a m_a[a]$, $\sum_b n_b[b]$,
assume $L$ is regular and nonzero on the grid of their supports.
Both orders of evaluation give $\prod_{a,b} L(a,b)^{m_a n_b}$
by regrouping. For $L=A/B$, one can divide separate products
when $A,B$ are both regular and nonzero there.

Cancellation may combine contributions coming from different
points. On the two roots $a,-a$ of $z^2-a^2$, $a\ne0$, take
$L(z,w)=(z-a+w)/(z+a+w)$. The product of its two values is
\[
             \frac{w}{2a+w}\frac{w-2a}{w}
                 =\frac{w-2a}{w+2a}
\]
as a rational function. At $w=0$ the reduced value is $-1$,
although one point gives a zero and the other a pole. The
separate lists are needed to distinguish these contacts.
\end{example}

\subsubsection{Three simultaneous zeros and their multiplicity}

In \S\ref{ap:th:cl:case}, property~\lawref{1}{17}, the last constraint is
independent of $z$. If all three inputs depend on both variables, separate
eliminations may use different roots. For the factorization of
iterated polynomial resultants exhibiting this phenomenon see
Bus\'e and Mourrain \cite[Corollary~3.4 and the discussion
following it]{BM}.

\begin{example}\label{th:nest:extraneous}
Take $f=z(z-1/2)$, $g=z-w$, $h=z-w-1/2$. Then
\[
 \Res_z(f,g)=w(w-1/2),\qquad \Res_z(f,h)=w(w+1/2).
\]
Their resultant in $w$ vanishes. At $w=0$ the first product
vanishes at $z=0$, the second at $z=1/2$. Yet $g-h=1/2$,
so there is no common zero of the three inputs.
\end{example}

For a fixed fiber the pencil criterion in \S\ref{ap:th:cl:case}
and \S\ref{ap:th:eval}, property~\lawref{6}{20}, is Kronecker's method for
three univariate polynomials after taking remainders, as described
by Goldman \cite[\S7, p.~14]{Goldman}. We track the dependence on
the parameter and then examine the multiplicities.

\begin{proposition}[A common point on one fiber]\label{th:nest:pencil}
Use the root list $A(w)$ of size $m$ in Theorem~\ref{th:nest:tower}
and let $g,h\in S$. Alternatively, let $f$ be monic of degree $m$
in $z$ with polynomial inputs $g,h$ and use the whole list.
Put
\[
 K(w,t)=\prod_{a\in A(w)}\bigl(g(a,w)+t h(a,w)\bigr).
\]
Then $K$ has holomorphic coefficients in $w$ and degree at most
$m$ in $t$. For any $m+1$ distinct numbers $t_0,\ldots,t_m$,
\begin{equation}\label{th:nest:point}
 K(b,t_j)=0\ (0\le j\le m)
 \quad\Longleftrightarrow\quad
 \exists a\in A(b)\colon g(a,b)=h(a,b)=0 .
\end{equation}
More precisely, if $A(b)$ has $d$ distinct points, $d+1$
distinct tests suffice. For $d\ge1$ this number is sharp
among tests that use only simultaneous vanishing at prescribed
parameters.
\end{proposition}

\begin{proof}
On the free module of Theorem~\ref{th:nest:tower}, or the
polynomial quotient by the monic $f$, the matrix of
$M_g+tM_h$ has size $m$ and entries affine in $t$ with
holomorphic coefficients. Its determinant is $K$ by the
same theorem or by \S\ref{ap:th:cl:case}, property~\lawref{1}{1}.
This includes the empty determinant for $m=0$.

For $m>0$ let $W_b$ be the monic polynomial of the list at $b$
and let $g_b,h_b$ be the degree-$<m$ remainders of
$g(\cdot,b),h(\cdot,b)$ modulo $W_b$. Then
\[
 K(b,t)=\Res_z\bigl(W_b,(W_b+g_b)+t(W_b+h_b)\bigr),
\]
since adding multiples of $W_b$ leaves the values at its roots
unchanged. This gives the equal-degree construction of
Kronecker's method. Interpolation reduces the $m+1$ tests to
identical vanishing in $t$, and property~20 of
\S\ref{ap:th:cl:case} gives \eqref{th:nest:point}.

For the refinement, write $a_i$ for the $d$ distinct points
and $n_i$ for their multiplicities. In the absence of a common
point each affine factor $g(a_i,b)+t h(a_i,b)$ is nontrivial
and accounts for at most one distinct zero in $t$, irrespective
of its multiplicity $n_i$. Hence $d+1$ vanishings force a
common point. Conversely a common point gives vanishing for
every $t$. If $d\ge1$, given $d$ distinct test values $t_i$, take $h=1$
and interpolate a polynomial $g$ of degree below $d$ in $z$,
independent of $w$, with $g(a_i)=-t_i$. Then
$K(b,t)=\prod_i(t-t_i)^{n_i}$ passes every one of these tests
although $h$ never vanishes.
\end{proof}

In Example~\ref{th:nest:extraneous}, $K(0,t)=-t/4$, excluding the
false common point. The parameter retains information lost in the
scalar $\Nm_{z,r}(f;g)$.

In the polynomial case $K=\Res_z(f,g+th)$. For a monic polynomial
constraint $p(w)$ of positive degree the nested resultant
$\Res_w(p,K(w,t))$ vanishes identically in $t$ exactly when some
root of $p$ satisfies the equivalent conditions in
\eqref{th:nest:point}. Indeed, this
resultant is the product of $K(b,t)$ over that root list.
Its degree in $t$ is at most $m\deg p$.

\begin{example}[Excess multiplicity in a common factor]\label{ap:nest:overcount}
The common factor of the coefficients of $K$ can overcount
multiplicity. For $f=z^2-w^2$, $g=w$ and $h=z$ one finds
$K=w^2(1-t^2)$, whereas the quotient of the local ring at
$(0,0)$ by $(f,g,h)$ is $\C$.
\end{example}

\begin{remark}[Lengths from the maximal minors]\label{ap:nest:length}
For a fixed $b$ let $R_b=\C\{w-b\}$ be the ring of convergent
power series and $B_b=R_b[z]/(W)$ with the monic polynomial
from Theorem~\ref{th:nest:tower}. In the polynomial setting take
$W=f$. Use the remainders for $g,h$ and assume $m\ge1$. The map
\[
 J_b=[M_g\ M_h]\colon B_b^2\longrightarrow B_b
\]
has cokernel $B_b/(g,h)$, the algebra of the simultaneous
equations over the parameter germ. If this module has finite
length over $R_b$, then
\[
 \dim_{\C} B_b/(g,h)=
     \min_{I,\ |I|=m}\ord_b\det (J_b)_I,
\]
where $(J_b)_I$ denotes the submatrix formed from columns $I$
of the $m$ by $2m$ matrix in the monomial bases and
$\ord_b 0=+\infty$.

Indeed, the maximal minors generate the zeroth Fitting ideal
\cite[Lemma~15.8.2 and Definition~15.8.3]{Stacks}. Their ideal is
unchanged by invertible row and column operations by Cauchy--Binet
applied in both directions. The ring $R_b$ is a discrete valuation
ring with uniformizer $w-b$, since every nonzero germ is a power
of $w-b$ times a unit. Finite length forces full row rank over
its fraction field. Smith normal form therefore gives $m$ nonzero
diagonal entries $(w-b)^{e_i}$ up to units. The order of the ideal
is $\sum_i e_i$, and the quotient is the direct sum of
$R_b/((w-b)^{e_i})$, of the same total complex dimension.
This dimension equals the module length since the residue field
is $\C$.

The formula gives the \emph{total} length over $b$. To see its
individual contributions, let $\mathcal O_{(a,b)}$ denote the ring
of holomorphic germs in $z,w$ at $(a,b)$. We claim that
\[
 B_b/(g,h)\simeq
 \bigoplus_{\substack{a\ {\rm distinct}\\W(a,b)=0}}
       \mathcal O_{(a,b)}/(f,g,h).
\]
Take small disjoint circles around the distinct roots at $b$.
The power sums on each circle, as in Theorem~\ref{th:nest:tower},
give a monic factor $W_a\in R_b[z]$ whose specialization at $b$
is $(z-a)^{m_a}$ for the multiplicity $m_a$ of $a$. Their product
is $W$ since the circles exhaust the roots near $b$. The pairwise
resultants are units in $R_b$ because they are nonzero at $b$.
The Sylvester adjugate therefore gives a B\'ezout identity for
each pair over $R_b$. The Chinese remainder theorem splits $B_b$
as the direct sum of $R_b[z]/(W_a)$.

In $\mathcal O_{(a,b)}$ all other factors are units, and $f$ is
$W$ times a unit. Weierstrass division in $z-a$
\cite[\S6.2, Theorem~6.2.5]{Lebl} gives a unique representative
of degree less than $m_a$ in $z-a$ with coefficients in $R_b$.
Thus $R_b[z]/(W_a)\simeq\mathcal O_{(a,b)}/(f)$. Taking the
quotient by $g,h$ gives the claim. A summand vanishes if either
$g(a,b)$ or $h(a,b)$ is nonzero. If both are zero, the ideal is
contained in the maximal ideal and the summand contributes
positive length. Consequently the minimum of the orders of the
minors measures a single local length when there is exactly one
common point above $b$.
\end{remark}

The local arguments above require only finite root lists and
holomorphy near the selected disks. Suppose now that $w$ ranges
over $\D$ and the $m\ge1$ roots in each slice, counted with
multiplicity, form a list $A(w)$ in $\D$. For which such families
is the homogeneous map
\[
 g\longmapsto E_g,\qquad E_g(w)=\prod_{a\in A(w)}g(a,w),
 \qquad H^2(\D^2)\longrightarrow H^{2/m}(\D)
\]
well defined and bounded on the unit ball? See
\S\ref{th:moving:spaces} for the family and norm conventions.
Theorem~\ref{th:moving:norm} gives the optimal bound, allowing
the value $+\infty$.

\clearpage
\subsection{Inner cancellation and the signed Blaschke discriminant}
\label{th:arith:signed}
\running{\thesubsection\quad Signed Blaschke discriminant}

On the full disk a quotient of Hardy functions can have an
infinite zero list or a singular inner denominator. We first
explain how to reduce the inner factors of a sum, including
the singular parts. For the discriminant we then restrict to
Blaschke products and measure collisions within the reduced
list by pseudohyperbolic distances.

\subsubsection{Inner denominators on the full disk}

For a nonzero bounded analytic function $A$ write $I_A$ for
its inner factor. Denote by $(A,B)_i$ the greatest common inner
divisor, defined up to phase. It takes the minimum of the two
multiplicities at each zero and the minimum of the densities
of the two singular measures with respect to their sum.
The least common inner multiple uses the corresponding maxima.
These rules follow from uniqueness of inner factorization
\cite[Chapter~2]{Duren1970}. All equalities of inner factors below
are up to phase.

Use the bounded representatives of \S\ref{th:fractions} and write
$F=A/B$, $G=C/D$ with $(A,B)_i=(C,D)_i=1$. Thus
$I_F^+=I_A$, $I_F^-=I_B$ and similarly for $G$.
For a product the order calculation in \eqref{th:arith:cancel}
gives
\[
 I_{FG}^-=\frac{I_B}{(C,B)_i}\,\frac{I_D}{(A,D)_i}.
\]
Indeed the calculation applies pointwise at zeros and almost
everywhere to densities with respect to the sum of all four
singular measures.

\begin{proposition}[Exceptional parameters for inner cancellation]
\label{th:arith:exceptional}
Put $J=(B,D)_i$, $b=B/J$ and $d=D/J$. For $t\ne0$ with
$F+tG\not\equiv0$,
\begin{equation}\label{th:arith:innersum}
 I_{F+tG}^-=
 \frac{\operatorname{lcm}(I_B,I_D)}{K_t},\qquad
 K_t=(Ad+tCb,J)_i .
\end{equation}
The $K_t$ for different parameters are pairwise coprime. At most
countably many of them are nonconstant.
\end{proposition}

\begin{proof}
The numerator $T_t=Ad+tCb$ over $Jbd$ has no common inner factor
with $b$. Indeed such a factor would divide $Ad$, and $A,d$ are
both coprime to $b$. The same argument applies to $d$. The inner
factor of $Jbd$ is the stated least common multiple, proving
\eqref{th:arith:innersum}. If $s\ne t$, a common divisor of
$K_s,K_t$ divides $J$, $Ad$ and $Cb$ by subtraction. Since $A,C$
are coprime to $J$, it divides both $d$ and $b$ and is constant.

Now apply Sarason's countability lemma
\cite[p.~597, Lemma~8.2 and the proof of Theorem~8.1]{Sar08}.
For clarity, each zero of $J$ occurs in at most one $K_t$.
The singular measures of the $K_t$ are pairwise mutually singular,
each dominated by the finite measure of $J$. Their masses over
every finite subfamily sum to at most its mass. Only countably
many can have positive mass.
\end{proof}

The countable bound can be attained. Let $B$ be the Blaschke product
with simple zeros $a_n=1-2^{-n}$, $n\ge1$. For $F=1/B$ and $G=z/B$,
the numerator $1+tz$ cancels a pole precisely at the parameters
$t=-1/a_n$. These are distinct because the $a_n$ are nonzero
and distinct. No other parameter can cancel a pole since
$1+ta_n=0$ determines $t$ uniquely. There is also cancellation
with no poles at all.
Take $S(z)=\exp(-(1+z)/(1-z))$, $F=1/S$ and $G=1-1/S$.
The singular inner denominator survives in both reduced fractions
since a common inner divisor of $S$ and $S-1$ divides $1$.
At $t=1$ the sum is one.

\subsubsection{The discriminant of a signed Blaschke list}

The relative Gram quotient $\mathcal P(F,G)$ of
Proposition~\ref{th:frac:relative} measures the interaction of
two reduced lists of zeros and poles. To measure collisions within one
list, we omit the pairing of each entry with itself and keep the sign
of every other interaction. This gives a discriminant whose product
law involves $\mathcal P$. We first describe its domain, since the
individual zeros and poles can satisfy the Blaschke condition while
the interaction sum diverges.

Let $F$ be a nonzero quotient of Hardy functions whose reduced inner
factors $I_F^+,I_F^-$ from \S\ref{th:fractions} are Blaschke products,
possibly constant. Thus the signed singular measure vanishes. Let $Z$
and $P$ list its zeros and poles in $\D$ with multiplicities. Write
$S=(a_i)$ for the combined list and $\epsilon_i=1$ on $Z$,
$\epsilon_i=-1$ on $P$. The two supports are disjoint by reduction.
Put
\[
 b_a(z)=\frac{z-a}{1-\bar a z},\qquad
 \rho(a,b)=|b_b(a)|,\qquad
 L(S)=\sum_{i<j}-\log\rho(a_i,a_j).
\]
Here $\rho$ is the pseudohyperbolic distance and $-\log0=+\infty$.

\begin{resultantdefinition}[Signed Blaschke discriminant]\label{th:arith:blaschke:def}
For a simple list $S$ with $L(S)<\infty$ define
\begin{equation}\label{th:arith:blaschke:disc}
 \mathfrak D_\rho(F)=
 \prod_{i<j}\rho(a_i,a_j)^{4\epsilon_i\epsilon_j}.
\end{equation}
An empty product is $1$. If an entry occurs more than once in the
reduced list, set $\mathfrak D_\rho(F)=0$. For a simple list of
infinite energy we leave the discriminant undefined.
\end{resultantdefinition}

For $L(S)<\infty$ the logarithm is absolutely convergent, so the
value is positive and independent of the enumeration. Repetitions
in a reduced list have equal signs. Thus the convention at a
repetition agrees with the vanishing factor in every finite list
containing the two copies. The definition ignores outer factors and
is unchanged by inversion, which reverses all signs. It is also
invariant under disk automorphisms, since substituting $e^{it}b_c$
into both arguments of $\rho$ leaves the distance unchanged.
For instance, if $a\ne b$, then
$\mathfrak D_\rho(b_a b_b)=\rho(a,b)^4$ whereas
$\mathfrak D_\rho(b_a/b_b)=\rho(a,b)^{-4}>1$.

\begin{remark}[Relation to discrete Green energy]\label{ap:blaschke:energy}
The Green function of the disk in logarithmic normalization is
$g_{\D}(a,b)=-\log\rho(a,b)$. For a finite simple list,
\[
 \log\mathfrak D_\rho(F)
   =-2\sum_{i\ne j}\epsilon_i\epsilon_j g_{\D}(a_i,a_j).
\]
The sum is the discrete signed Green energy with the diagonal
omitted. Each unordered pair occurs twice. Compare the energy for
charges on concentric circles in an annulus \cite[p.~266]{Dubinin}
and the rational self-energy in
\cite[\S5.2]{GustafssonTkachev2009}. The same formula holds on an
infinite simple list with $L(S)<\infty$ by absolute convergence.
Below we relate this energy to Hardy kernels and the relative
Gram quotient, then examine what happens to the omitted diagonal
when each point is replaced by all its preimages.
\end{remark}

\paragraph{The unsigned product and the Gram matrix.}
For a finite list $A=(u_i)$ put
\[
 V(A)=\prod_{i<j}\rho(u_i,u_j),\qquad
 k_u(z)=\frac{\sqrt{1-|u|^2}}{1-\bar u z},\qquad
 h(A)=\det\bigl[\ip{k_{u_i}}{k_{u_j}}\bigr]_{i,j}.
\]
Here $V(A)$ is the hyperbolic Vandermonde product of Bos, De Marchi
and Levenberg \cite[(2.2)--(2.3)]{Bos}, and $h(A)$ is the Gram
determinant of the normalized Szeg\H{o} kernels $k_{u_i}$ in $\HH$.
For a finite list of one sign, \eqref{th:arith:blaschke:disc}
is simply $V(S)^4$.
The Gram matrix here is indexed by points of the disk, whereas
$G_N$ in \S\ref{th:row:section} is indexed by Taylor coefficients.

\begin{proposition}[A quotient of kernel Gram determinants]
\label{th:arith:blaschke:gram}
For a simple Blaschke list $S$, the condition $L(S)<\infty$ is
equivalent to the normalized kernel Gram matrix on $S$ differing
from the identity by a Hilbert--Schmidt operator. Under this condition
the sequence is interpolating for $\Hinf$. The limits $h(Z),h(P),h(S)$
over increasing finite sublists exhausting the indicated lists are
positive and independent of the exhaustion, and
\begin{equation}\label{th:arith:blaschke:ratio}
 \mathfrak D_\rho(F)=\frac{h(Z)^4 h(P)^4}{h(S)^2}.
\end{equation}
\end{proposition}

Here $h$ for an infinite list denotes a limit of finite determinants.
We do not assume that the Gram matrix differs from the identity by
a trace class operator. The convergence criterion belongs to the
theory of interpolating sequences. For Volberg's product criterion
and the Schatten class
formulation see Gorkin, McCarthy, Pott and Wick
\cite[Introduction and Theorem~1.1 at $p=2$]{GMPW}. We give the
calculation for the combined list to identify the domain of the
signed quotient.

\begin{proof}
The diagonal Gram entries are $1$. For $i\ne j$,
\[
 |\ip{k_{a_i}}{k_{a_j}}|^2
  =\frac{(1-|a_i|^2)(1-|a_j|^2)}{|1-\bar a_i a_j|^2}
  =1-\rho(a_i,a_j)^2.
\]
Thus square summability of the entries off the diagonal is
equivalent to $L(S)<\infty$. Indeed $1-t^2\le -2\log t$ for
$0<t\le1$, and in the converse direction a finite sum of $1-t^2$
leaves only finitely many $t<1/2$. On $[1/2,1]$ one has
$-\log t\le 2(1-t^2)$. A square-summable array defines a
Hilbert--Schmidt operator on the index space $\ell^2$.

For $\delta_i=\prod_{j\ne i}\rho(a_i,a_j)$, summation of the
nonnegative logarithmic losses gives
\[
 -\tfrac12\sum_i\log\delta_i=L(S),\qquad
 \prod_i\delta_i=\exp(-2L(S)).
\]
When $L(S)$ is finite, each $\delta_i$ is at least this positive
product. Carleson's interpolation criterion
\cite[\S2]{GMPW} now gives interpolation of arbitrary bounded data
on $S$ by functions in $\Hinf$.

For a finite list $A$, the Cauchy determinant formula
\cite[preprint, p.~14, preceding (25)]{PV} gives
\[
 \det\left[\frac1{1-\bar u_i u_j}\right]_{i,j}
 =
 \frac{\prod_{i<j}|u_i-u_j|^2}
 {\prod_i(1-|u_i|^2)\prod_{i<j}|1-\bar u_i u_j|^2}.
\]
Normalizing the kernels gives $h(A)=V(A)^2$. Hence for
$A=Z,P,S$ the finite determinants tend to $\exp(-2L(A))>0$.
In the quotient in \eqref{th:arith:blaschke:ratio}, a pair of like
signs contributes exponent $8-4=4$ and a pair of unlike signs
contributes $-4$. This proves the formula for finite lists.
Absolute convergence gives the result in the limit.
\end{proof}

\begin{remark}[Polarization and the rational discriminant]\label{ap:blaschke:polarization}
Suppose $G$ is another such quotient, with simple list $(c_j)$
and signs $\eta_j$. Assume that the two lists are simple and disjoint
and that their union has finite $L$. Then
\begin{equation}\label{th:arith:blaschke:polar}
 \mathfrak D_\rho(FG)=
 \mathfrak D_\rho(F)\mathfrak D_\rho(G)\,\mathcal P(F,G)^2 .
\end{equation}
Indeed, disjointness precludes cancellation. Finiteness of the
cross sum $\sum_{i,j}-\log\rho(a_i,c_j)$ ensures admissibility in
\eqref{th:frac:rel}. By Proposition~\ref{th:in:blaschke} the cross
factors in the discriminant are
\[
 \prod_{i,j}\rho(a_i,c_j)^{4\epsilon_i\eta_j}
 =\left(\prod_{i,j}\rho(a_i,c_j)^{2\epsilon_i\eta_j}\right)^2
 =\mathcal P(F,G)^2 .
\]
This explains the choice of exponent four. Replacing $G$ by $1/G$
gives the quotient law with cross factor $\mathcal P(F,G)^{-2}$.

For the comparison on the sphere take a nonempty finite simple list with
$a_i\ne0$, set $a_i^*=1/\bar a_i$ and put
\[
 r_i(z)=\frac{z-a_i}{z-a_i^*},\qquad
 R(z)=\prod_i r_i(z)^{\epsilon_i}.
\]
Each $r_i$ is a constant multiple of $b_{a_i}$, normalized to be $1$
at infinity. In particular $R$ has the same signed disk list as $F$.
In the monic equal-degree convention of \S\ref{th:poles},
\begin{equation}\label{th:arith:blaschke:gt}
 \operatorname{Dis}_{\rm GT}(R)=
 \mathfrak D_\rho(F)\prod_i\frac{-1}{(a_i-a_i^*)^2}.
\end{equation}
Indeed the one-factor discriminant of $r_i$ or its inverse is
$-1/(a_i-a_i^*)^2$. Distinct factors have disjoint divisors on the
sphere. The reflection identity
$b_{a_j}(a_i^*)=1/\overline{b_{a_j}(a_i)}$ gives
$\mathcal R(r_i,r_j)=\rho(a_i,a_j)^2$. By multiplicativity,
raising the two factors to their respective signs raises this
resultant to $\epsilon_i\epsilon_j$. Successive applications of
Gustafsson and Tkachev's polarization identity
\cite[\S5.2, (37) and the display immediately before \S5.3]{GustafssonTkachev2009}
give \eqref{th:arith:blaschke:gt}. The restriction $a_i\ne0$
keeps infinity outside the divisor of $R$. The disk definition
itself permits the origin.
\end{remark}

\paragraph{Pullback by a finite Blaschke product.}
In the pairing of two lists, simultaneous pullback raises the
value to the degree of the map by Proposition~\ref{th:arith:pullback}.
A discriminant has an additional contribution from pairs of
preimages of the same point. For an infinite signed list it
is necessary to control this contribution over all fibers
before rearranging the product. The next formula separates
the loss at a critical value from the summable losses on
regular fibers near the circle.

\begin{corollary}[Discriminant of a pulled-back list]
\label{th:arith:blaschke:fibres}
Let $S$ be simple with $L(S)<\infty$ and let $\phi$ be a finite
Blaschke product of degree $k\ge1$. Then
\begin{equation}\label{th:arith:blaschke:pull}
 \mathfrak D_\rho(F\circ\phi)
 =\mathfrak D_\rho(F)^k\prod_i\mathfrak D_\rho(b_{a_i}\circ\phi).
\end{equation}
The correction is independent of the signs. For each $a\in\D$ its
individual factor is
\[
 \mathfrak D_\rho(b_a\circ\phi)
  =\left(\prod_{\phi(x)=a}
    \frac{(1-|x|^2)|\phi'(x)|}{1-|a|^2}\right)^2,
\]
where the product counts preimages with their local degrees.
The correction in \eqref{th:arith:blaschke:pull} vanishes precisely
when $S$ contains a critical value of $\phi$. Otherwise the
logarithms of its factors are absolutely summable.
\end{corollary}

\begin{proof}
The reduced inner factors pull back by composition as in the
proof of Proposition~\ref{th:arith:pullback}. Write
$X_a=\phi^{-1}(a)$ for the list of $k$ preimages counted with
local degrees. Since $b_a\circ\phi$ is a finite Blaschke product
with this zero list, it equals $\lambda_a\prod_{x\in X_a}b_x$
with $|\lambda_a|=1$. Thus for a finite list $L$, including
repetitions, and $|\eta|=1$,
\[
 \left(\eta\prod_{a\in L}b_a\right)\circ\phi
  =\left(\eta\prod_{a\in L}\lambda_a\right)
    \prod_{a\in L}\prod_{x\in X_a}b_x.
\]
The new list concatenates the complete fibers and the new
constant has modulus one. For the empty list the function
remains $\eta$. Disjoint zero and pole lists stay disjoint
because each preimage has only one image.

For an infinite list we first check convergence.
Fix a zero $p$ of $\phi$. For $x\in X_a$, factoring $b_p$ out
of $\phi$ gives $|a|\le |b_p(x)|$. Hence
\begin{equation}\label{th:arith:blaschke:bound}
 1-|a|^2\ \ge\ 1-|b_p(x)|^2
 =\frac{(1-|p|^2)(1-|x|^2)}{|1-\bar p x|^2}
 \ \ge\ \frac{1-|p|}{1+|p|}(1-|x|^2).
\end{equation}
The combined preimages of a Blaschke list therefore satisfy
the Blaschke condition. Factoring each $b_a\circ\phi$ and taking
absolute values in the convergent products shows that the
composed inner function has the modulus of the Blaschke product
of those preimages throughout $\D$. More explicitly, on
evaluating at $z$, group the preimage product by complete
finite fibers. Each group has modulus $\rho(\phi(z),a_i)$.
Grouping is valid also when the product vanishes, since all
modulus factors lie in $[0,1]$ and finite unions of whole
fibers contain every finite sublist. On any small ball where
the preimage product is nonzero the quotient of the two analytic
functions has modulus one and is constant by the maximum
principle. The identity theorem extends the equality up to
this single unimodular constant throughout $\D$. Distinct fibers are disjoint,
so every entry in $X_{a_i}$ inherits the sign $\epsilon_i$.

For a simple fiber $X_a$, differentiate the factorization
$b_a\circ\phi=\lambda\prod_{y\in X_a} b_y$, $|\lambda|=1$, at
$x\in X_a$. Since $b_x'(x)=(1-|x|^2)^{-1}$, the chain rule gives
\[
 \frac{(1-|x|^2)|\phi'(x)|}{1-|a|^2}
   =\prod_{\substack{y\in X_a\\y\ne x}}\rho(x,y).
\]
Multiplying over $x$ counts each unordered pair twice. Squaring
gives the fourth power in \eqref{th:arith:blaschke:disc}.
If $x$ is a multiple preimage, then $\phi'(x)=0$ and the repeated
entry makes the discriminant zero by definition. This proves the
derivative formula for every fiber.

For $a\ne b$ and $x\in X_a$, factorization of $b_b\circ\phi$
gives $\prod_{y\in X_b}\rho(x,y)=|b_b(a)|$. Consequently
\[
 \prod_{x\in X_a,\ y\in X_b}\rho(x,y)=\rho(a,b)^k.
\]
Thus pairs in distinct fibers give total absolute logarithmic
loss $kL(S)$ before the factor four and contribute
$\mathfrak D_\rho(F)^k$ with their signs. Within $X_{a_i}$ the
sign product is $\epsilon_i^2=1$. If $a_i$ is a critical value,
its fiber contains a repetition. Both sides of
\eqref{th:arith:blaschke:pull} then vanish, with the correction
product understood as the limit of finite products of factors
in $[0,1]$.

Assume all listed fibers are simple. For $|a|$ sufficiently close
to $1$, distinct points of $X_a$ have Euclidean separation bounded
below uniformly in $a$. Otherwise two such points would tend
along a subsequence to the same point $\zeta$ of $\T$, by
\eqref{th:arith:blaschke:bound} and compactness. This contradicts
local injectivity there. Indeed $\phi$ extends holomorphically past
$\T$, and logarithmic differentiation gives
\[
 \frac{\zeta\phi'(\zeta)}{\phi(\zeta)}
 =\sum_{\phi(p)=0}\frac{1-|p|^2}{|\zeta-p|^2}>0
 \qquad (\zeta\in\T),
\]
with multiplicities. For distinct $x,y\in X_a$ near the boundary,
$|1-\bar x y|\ge|x-y|$ and \eqref{th:arith:blaschke:bound} imply
\[
 1-\rho(x,y)^2
 =\frac{(1-|x|^2)(1-|y|^2)}{|1-\bar x y|^2}
 =O_\phi\bigl((1-|a|)^2\bigr).
\]
The same bound holds for $-\log\rho(x,y)$ since $\rho(x,y)$ tends
uniformly to $1$. Each fiber contributes at most $\binom{k}{2}$
pairs. Only finitely many $a_i$ lie away from the boundary, and
$\sum_i(1-|a_i|)^2\le\sum_i(1-|a_i|)<\infty$. This proves the
claimed summability and justifies grouping the factors in
\eqref{th:arith:blaschke:pull}.
\end{proof}

\subsubsection{The twenty laws for signed Blaschke lists}
\label{ap:blaschke:laws}

The two-input quantity paired with $\mathfrak D_\rho$ in
\eqref{th:arith:blaschke:polar} is the relative Gram quotient
$\mathcal P$ of Proposition~\ref{th:frac:relative}. We use it on
nonzero Hardy quotients whose reduced inner factors are Blaschke
products. Outer factors are allowed. For the distinct points of the
two supports put $\alpha_a=\ord_a F$ and $\beta_b=\ord_b G$.
The domain of the pairing is
\[
 L_\times(F,G):=\sum_{a,b}|\alpha_a\beta_b|\,(-\log\rho(a,b))<\infty .
\]
Indeed the four sums obtained by separating the signs are the
negative logarithms of the four inner pairings by
Proposition~\ref{th:in:blaschke}. This condition concerns interactions
\emph{between} lists. Definition~\ref{th:arith:blaschke:def}
specifies the separate condition \emph{within} one list.

\paragraph{1. Determinant.}\label{ap:law:7:1}
\textbf{Yes for finite lists. For infinite lists, take limits of finite determinants.}
Put $U_\pm=I_F^\pm$ and $V_\pm=I_G^\pm$. For finite lists write
$d(U,V)=|\det(P_U M_V|_{K_U})|^2$. Multiplication by $V$ on
$\HH/U\HH$ is triangular on each jet block, with diagonal $V(a)$
at a zero $a$ of $U$. Thus $d(U,V)=\Delta(U,V)^2$ by
Proposition~\ref{th:in:blaschke}, including the empty determinant.
It follows that
\[
 \mathcal P(F,G)=\frac{d(U_+,V_+)d(U_-,V_-)}
                        {d(U_+,V_-)d(U_-,V_+)}.
\]
For infinite lists, finite truncations converge by absolute
summability of the logarithms. Equation~\eqref{th:frac:rel} gives
the equivalent limit using Taylor coefficients. The kernel
determinants in Proposition~\ref{th:arith:blaschke:gram} compute
the one-list discriminant.

\paragraph{2. Common roots.}\label{ap:law:7:2}
\textbf{No. A shared point makes the pairing undefined, and every defined value is positive.}
A shared point makes a summand infinite. It excludes the pair
from the domain of $\mathcal P$, which is strictly positive wherever
defined. For two finite lists, disjointness suffices. For infinite
lists even finite energy within each list need not suffice.
Take Blaschke products $U,V$ with respective simple zeros
\[
 a_n=1-x_n,\qquad b_n=1-\tfrac34 x_n,\qquad
 x_n=2^{-n^2},\qquad n\ge1 .
\]
Both lists satisfy the Blaschke condition since $\sum x_n<\infty$.
The two sets are disjoint, but $\rho(a_n,b_n)\to1/7$. Hence
$\Delta(U,V)=0$. Within either list, if $0<e<d<1$ are distances
from $1$, then $1-\rho(1-d,1-e)\le2e/d$. The sum of the ratios
is finite since $\sum_{n,k\ge1}x_{n+k}/x_n\le
\sum_{n,k\ge1}2^{-2nk}<\infty$. The logarithmic losses are
therefore summable, by $-\log t\le 2(1-t)$ for $t\ge1/2$.

\paragraph{3. Multiplicity and rank.}\label{ap:law:7:3}
\textbf{Yes for each finite multiplier test. A zero of the pairing itself cannot measure rank.}
In each finite test, the nullity of the multiplier in law~1 is
$\sum_a\min(\ord_a U,\ord_a V)$, with $U,V$ the chosen factors.
Indeed a shift by $l$ places in a block of length $k$ has
nullity $\min(k,l)$. This test applies even at excluded contacts.
Two clusters of signed orders $\alpha,\beta$ at $a,b$ contribute
$|a-b|^{2\alpha\beta}|1-\bar b a|^{-2\alpha\beta}$ by law~5.
Fix the lengths and signed multiplicities of the two finite lists.
Suppose $a,b$ approach the same point in the disk through admissible
pairs, while every other cross distance stays above some $\delta>0$.
Write $e_\nu$ for the remaining exponents in law~5 and put
$M(e)=\prod_\nu\max\{1,\delta^{e_\nu}\}$. Each remaining distance
lies in $[\delta,1]$. Applying the resulting upper bound to both
the product of the remaining factors and its reciprocal places the
product in $[1/M(-e),M(e)]$. These bounds are fixed and positive.
Thus the full pairing tends to zero at a
like-sign contact and to infinity at an opposite-sign contact.

\paragraph{4. B\'ezout identities.}\label{ap:law:7:4}
\textbf{Only with an extra Hilbert--Schmidt condition in the infinite case.}
By Proposition~\ref{th:in:pairing} and Theorem~\ref{th:row:gap},
admissibility is equivalent to requiring, for all four choices
$U\in\{U_+,U_-\}$, $V\in\{V_+,V_-\}$, both a solution of $UX+VY=1$ in $\Hinf$
and the Hilbert--Schmidt condition on $P_UP_V$.
The latter is automatic for finite lists.
For the example in law~2 a bounded solution exists even though
admissibility fails. Indeed, order the distances from $1$
in the combined list decreasingly. Successive ratios are at most
$3/4$. For two distances with ratio $t$ of smaller to larger,
$\rho\ge(1-t)/(1+t)$, so $-\log\rho\le C t$ for $t\le3/4$.
At each point the total loss against all the others is bounded
by $2C\sum_{j\ge1}(3/4)^j$. By the interpolation criterion used in
Proposition~\ref{th:arith:blaschke:gram}, some $H\in\Hinf$ is zero
on the first list and one on the second. Inner factorization gives
$X=H/U$ and $Y=(1-H)/V$ in $\Hinf$. Thus the block
Toeplitz operator $\diagrow{U}{V}$ is onto in this example.
The divergent cross sum precludes the Hilbert--Schmidt
condition by the cited equivalence. This separates the
operator test from existence of the signed pairing.

\paragraph{5. Product over roots.}\label{ap:law:7:5}
\textbf{Yes. Use pseudohyperbolic distances and signed multiplicities.}
Expanding the four determinants of law~1 into their diagonal
products and grouping by sign gives
\[
 \mathcal P(F,G)=\prod_{a,b}\rho(a,b)^{2\alpha_a\beta_b}.
\]
The domain condition justifies every regrouping. Each exponent
uses the orders after cancellation.

\paragraph{6. Irreducibility.}\label{ap:law:7:6}
\textbf{The polynomial irreducibility question does not apply. This scalar need not be holomorphic.}
There is no holomorphic coefficient polynomial for this scalar.
For $F=z$, $G=z-w$ and $0<|w|<1$ the value is $|w|^2$, whose
$\bar w$ derivative is $w$. For two finite zero lists with
monic polynomials $P,Q$, one has instead
\[
 \mathcal P(P,Q)=
 \frac{|\Res(P,Q)|^2}{\prod_{a,b}|1-\bar b a|^2},
\]
with repetitions. This follows by the polynomial product formula.
The denominator stays positive at contact. Thus the underlying
polynomial equation is the classical one, while its squared modulus
is a real-analytic quantity.

\paragraph{7. Multiplicativity.}\label{ap:law:7:7}
\textbf{Yes, for admissible pairs.}
If $F_1,F_2$ are both admissible against $G$, so is $F_1F_2$,
since the absolute value of each summed order is at most the sum
of the absolute values. Adding the exponents in law~5 gives
$\mathcal P(F_1F_2,G)=\mathcal P(F_1,G)\mathcal P(F_2,G)$.
The argument in the other variable is identical.

\paragraph{8. Bihomogeneity.}\label{ap:law:7:8}
\textbf{Yes, with bidegree $(0,0)$.}
Multiplying a Hardy numerator by a nonzero constant leaves its
inner factor unchanged up to phase, since the closed shift-invariant
subspace it generates is the same. The same cancellation therefore
gives the same reduced inner factors. In particular the Blaschke
condition on these factors, the domain of the pairing and its value
are unchanged. The orders, signs and energy of the reduced list
are unchanged as well, so $\mathfrak D_\rho$ retains both its
domain and its value.

\paragraph{9. Interchange.}\label{ap:law:7:9}
\textbf{Yes, with exact symmetry.}
Symmetry of $\rho$ gives $\mathcal P(G,F)=\mathcal P(F,G)$.
The value contains no alternating sign.

\paragraph{10. Shears.}\label{ap:law:7:10}
\textbf{No. Even a constant shear can move a zero and change the value.}
For $0<a<1$, take $F=z$ and $G=z-a$. Replacing $G$ by $G+F$
moves its zero to $a/2$, changing $\mathcal P$ from $a^2$ to
$a^2/4$. Both pairs are admissible. A sufficient congruence for
invariance of inner quotients is proved in
Proposition~\ref{th:arith:congruence}.

\paragraph{11. Linear combinations.}\label{ap:law:7:11}
\textbf{No. The mixing determinant alone cannot determine the result.}
The shear in law~10 has determinant one and preserves both degrees.
The identity matrix has the same determinant and preserves the
value. Hence no transformation rule depending only on the matrix
determinant and the degrees can hold.

\paragraph{12. Changes of variables.}\label{ap:law:7:12}
\textbf{Yes for finite Blaschke pullbacks. The discriminant needs a separate fiber factor.}
Let $F,G$ be classes of nonzero Hardy quotients and let $\phi$
be a finite Blaschke product of degree $k\ge1$.
By Proposition~\ref{th:arith:pullback} the original and pulled-back
pairs are admissible simultaneously. On this domain
$\mathcal P(F\circ\phi,G\circ\phi)=\mathcal P(F,G)^k$.

For the discriminant assume that the two reduced inner factors of
$F$ are Blaschke products, possibly constant. Put
$m_a=\ord_a F$ and $S_F=\{a\in\D:m_a\ne0\}$.
If any $|m_a|>1$, both discriminants are zero.
If every $|m_a|=1$ on $S_F$, the discriminant of $F$ is defined
exactly when $L(S_F)<\infty$. In this case
\[
 \mathfrak D_\rho(F\circ\phi)
 =\mathfrak D_\rho(F)^k
    \prod_{a\in S_F}\mathfrak D_\rho(b_a\circ\phi).
\]
The product includes the distances within each fiber and is $1$
for empty support. It vanishes precisely when $S_F$ contains a
critical value of $\phi$.

To check the formula on classes, two representatives agree on a
punctured neighborhood of each point after excluding the isolated
zeros of their denominators. Their orders agree, including at a
canceled factor. These orders are the differences of the orders
of the reduced inner factors. Thus in the simple case the support
itself indexes the list, with signs $m_a$, independently of the
representative. Relabeling preserves both the unsigned energy and,
when it is finite, the absolutely convergent signed sum.

The same substitution carries both reduced factors to reduced
Blaschke products by Proposition~\ref{th:arith:pullback} and
Corollary~\ref{th:arith:blaschke:fibres}. At a point $x$ above $a$
of local degree $e_x$ the order of the composite is $e_xm_a$,
by substituting the local factorizations. Distinct fibers are
disjoint. Hence a multiple entry stays multiple without any energy
assumption, and for a simple list of finite energy the corollary
applies to precisely the divisor of the pulled-back class.
In particular, under a disk automorphism each fiber has one point
of local degree one, so both invariants are preserved wherever defined.
For $0<r<1$, dilation
changes the value for $(F,G)$ in law~10 to $a^2/r^2$ if $a<r$
and to $1$ if $a>r$, since the second zero then leaves the disk.

\paragraph{13. Derivative and discriminant.}\label{ap:law:7:13}
\textbf{Yes for simple lists of finite energy, using normalized derivative magnitudes.}
Put $B=I_F^+/I_F^-$. Then
\[
 \boxed{\displaystyle
 \mathfrak D_\rho(F)=
 \prod_i\left((1-|a_i|^2)\left|(B^{\epsilon_i})'(a_i)\right|\right)^2 .}
\]
Indeed $B^{\epsilon_i}$ has a simple zero at $a_i$. Factoring off
$b_{a_i}$ and using $b_{a_i}'(a_i)=(1-|a_i|^2)^{-1}$ gives the
factor before squaring as
$\prod_{j\ne i}\rho(a_i,a_j)^{\epsilon_i\epsilon_j}$.
The unimodular phases in convergent Blaschke products disappear.
Each unordered pair occurs twice, and the sum of absolute
logarithmic losses before squaring is bounded by $2L(S)$.
At a repeated entry the corresponding derivative is zero and
the definition gives zero separately. The classical substitution
of $F'$ into the pairing fails already for $F=1/z$. Its derivative
shares its pole, although $\mathfrak D_\rho(F)=1$.

\paragraph{14. Discriminant of a product.}\label{ap:law:7:14}
\textbf{Yes, for a simple disjoint union of finite energy.}
\[
 \mathfrak D_\rho(FG)=
 \mathfrak D_\rho(F)\mathfrak D_\rho(G)\mathcal P(F,G)^2 .
\]
The within-list factors give the two discriminants. The cross
exponents are twice those of law~5, as proved in
\eqref{th:arith:blaschke:polar}. For disjoint supports with finite
cross energy and a repetition in either list, both sides vanish
whenever the individual discriminants are defined.

\paragraph{15. Division and quotients.}\label{ap:law:7:15}
\textbf{Yes. Inversion reciprocates the pairing and preserves the discriminant.}
By law~5, inversion reverses all orders. Thus
$\mathcal P(F/G,H)=\mathcal P(F,H)/\mathcal P(G,H)$ whenever
the right side exists. Under the simple-union hypothesis of law~14,
$\mathfrak D_\rho(F/G)=
\mathfrak D_\rho(F)\mathfrak D_\rho(G)/\mathcal P(F,G)^2$
by applying that law to $F,1/G$.

\paragraph{16. Cancellation.}\label{ap:law:7:16}
\textbf{Yes. Cancel orders before testing the domain.}
Subtracting orders before law~5 removes any common factor in
a presentation of a quotient. The reduced value may exist even
when separate evaluations fail. For example
$\mathcal P(z/z,z)=1$ since the first list is empty, although
$\mathcal P(z,z)$ is undefined. Here $\mathfrak D_\rho(z/z)=1$
as well.

\paragraph{17. Successive elimination.}\label{ap:law:7:17}
\textbf{No in general. The first scalar can fail to be meromorphic in the remaining parameter.}
On $0<|w|<1$ law~6 gives the intermediate value $|w|^2$.
In fact a meromorphic function taking the positive values of this
pairing on a connected open parameter domain is constant there by
the open mapping theorem. Using a nonzero constant in the next
pairing gives $1$ by law~5. Thus the holomorphic iteration of
\S\ref{th:nest} cannot in general be performed with this scalar.

\paragraph{18. Associativity along a chain.}\label{ap:law:7:18}
\textbf{Yes for signed lists. The intermediate scalar alone is insufficient.}
For a finite signed list with orders $m_a$, attach to
each $a$ a finite signed list with orders $n_{ab}$ at $b$.
Write $Q_a(z)=\prod_b b_b(z)^{n_{ab}}$ and $M_b=\sum_a m_a n_{ab}$.
For $H$ admissible against each $Q_a$,
\[
 \mathcal P\left(\prod_b b_b^{M_b},H\right)
     =\prod_a \mathcal P(Q_a,H)^{m_a}.
\]
Indeed the first input is $\prod_a Q_a^{m_a}$ and laws~7 and~15
apply. For a third stage with orders $p_{bc}$ both bracketings
give $\sum_{a,b}m_a n_{ab}p_{bc}$ at $c$, by finite summation.
This identity concerns composition of lists. Law~17 explains
the obstruction to composing scalar values.

\paragraph{19. Degree changes.}\label{ap:law:7:19}
\textbf{No correction based only on the count works. The locations of the deleted points matter.}
A deleted sublist contributes its own pairing factor by law~7
when both sublists are admissible. Its size alone does not determine
the correction. Removing the single zero $a$ of $z-a$ for $0<a<1$
changes its pairing with $z$ from $a^2$ to $1$. Thus even a
one-point loss can remove any factor in $(0,1)$.

\paragraph{20. A common root of three inputs.}\label{ap:law:7:20}
\textbf{A modified test works for polynomial pencils. It detects inadmissibility instead of vanishing.}
Let $B$ be a Blaschke product with at least one zero, and let
$g,h$ be polynomials, not both identically zero. Omit the at most
one $t$ for which $g+th$ is the zero polynomial.
Then $B,g,h$ share a zero exactly when $\mathcal P(B,g+th)$
is inadmissible for uncountably many $t\in\C$. If $B$ has $m$
distinct zeros, it suffices to test any $m+1$ distinct remaining parameters
for simultaneous inadmissibility.

Indeed, at a fixed point $c$ outside the zero list of $B$ the
product of the distances from $c$ to that list is $|B(c)|>0$.
The second list is finite, so inadmissibility is equivalent to
a shared zero. In the absence of a triple zero each of the
countably many zeros $a$ of $B$ excludes at most one parameter
through $g(a)+th(a)=0$. A triple zero excludes all parameters.
Finiteness of the second list matters. With $B=U$ and $g=h=V$
from law~2, every $t\ne-1$ is inadmissible despite the absence of
a common zero.

\clearpage
\subsection{Hardy norms for moving root families}\label{th:moving}
\running{\thesubsection\quad Hardy norms for moving roots}

The disk evaluation of Theorem~\ref{th:nest:tower} leaves a
function of the parameter $w$.
Can we use that function in a second Hardy-space calculation on the
whole disk? The example $f(z,w)=z^m$ shows why this question needs
a norm estimate. A second input $g(z,w)=v(w)$ gives the product
$v(w)^m$. For $v\in\HH$ the natural exponent of this product is
$2/m$, which can be less than one.

We first give the estimate that uses only a bound on the radii of
the roots. We then determine the best constant for a prescribed
family, including families whose roots cannot be labeled by global
holomorphic functions. The constant depends on the distribution of
the roots through the mean of their Poisson kernels.
Two questions remain even when we know this constant. Can we
compute it by a determinant, and can a single input realize it?
Theorems~\ref{th:moving:outer} and~\ref{th:moving:attain} answer
these questions. For a fixed list, \S\ref{th:moving:outersec}
expresses the optimal product of evaluations through a quotient
determinant involving the outer factor of the derivative of a
finite Blaschke product. This yields a formula in
terms of critical values and a version valid at repeated roots.

For a family confined to a compact subdisk we prove that a single
input attains the optimal Hardy bound exactly when the list is
constant, and we describe all such inputs. The difficulty is that
the best value can be the same on almost every boundary slice
while the maximizing functions on those slices fail to fit together
holomorphically. We give two proofs of this rigidity, one using
determinants of Taylor coefficients and one using the backward
shift.

What changes if the space in the root variable is another
Hilbert space of holomorphic functions? The norm formula in
Theorem~\ref{th:moving:rkhs} requires only continuous point
evaluations. Rigidity requires more. We prove that it suffices to
approximate certain monomials uniformly on the disk containing
the roots. For lists of length $m$ the first $m$ residue classes
modulo $q\ge m$ suffice. A Fourier rank condition allows other
choices. The proof combines shifted samples into one sequence of
analytic moments.

The distinction between a variable and a fixed modulus is important.
For $m\ge2$ and every multiple $q>m$ of $m$, any choice of fewer
than $m$ progressions, even with any prescribed finite set of
extra powers, admits a counterexample in a Hilbert space with
orthogonal monomials (Example~\ref{th:moving:onefewer}). Thus the first $m$ classes give a sharp bound when a single
choice of the number of tests must work for all $q\ge m$. For $m=1$
the corresponding example is Example~\ref{th:moving:finiteX}.
At a fixed modulus, failure of the rank condition alone does
not prove failure of rigidity. We give an exact test for pairs
in Corollary~\ref{th:moving:pairmod}. For $m\ge3$ in spaces with
an orthogonal basis of monomials, the first $m-1$ classes suffice
when $m<q<3m/2$ (Theorem~\ref{th:moving:shortmod}).
For even $m\ge4$ this assertion fails at the upper endpoint
(Corollary~\ref{th:moving:endpoint}).
For fixed lists we also
ask whether every extremizer separates into a function of $z$
times a function of $w$. For two points the answer is determined
by a single value of the reproducing kernel.

\subsubsection{The product on a moving list of roots}\label{th:moving:spaces}

\begin{resultantdefinition}[Holomorphic root families and their evaluation]\label{ap:moving:definition}
By a \emph{holomorphic family of root lists} of size $m\ge1$ we mean
the roots $A(w)$, repeated according to multiplicity, of
\[
 W(z,w)=z^m+\sum_{j=0}^{m-1} c_j(w)z^j,\qquad w\in\D,
\]
where the $c_j$ are holomorphic and every root lies in $\D$.
A holomorphic $f$ on $\D^2$ with exactly $m$ zeros in each slice
$f(\,\cdot\,,w)$, counted with multiplicity, gives such a family.
Indeed, near any $w_0$ a circle $|z|=r_0<1$ enclosing all the
roots at $w_0$ remains free of zeros and encloses $m$ roots by
the argument principle. Since the total count is $m$, there are no
other roots. The power sums in the proof of
Theorem~\ref{th:nest:tower} give the coefficients locally. The
monic polynomials agree on overlaps by uniqueness.
Equivalently, rescale the first variable by $r_0$ and use the local
quotient determinant for the pivot $f(r_0\,\cdot\,,w)$ and the
multiplier $x\mapsto z-r_0x$. At each fixed $z$ it is holomorphic
in $w$ and equals $\prod_{a\in A(w)}(z-a)$, including repeated
factors. Interpolation at $m+1$ fixed distinct values of $z$
therefore recovers the holomorphic coefficients.

For holomorphic $g$ on the bidisk define
\begin{equation}\label{th:moving:product}
 E_g(w)=\prod_{a\in A(w)}g(a,w).
\end{equation}
This is the holomorphic determinant in Theorem~\ref{th:nest:tower}
on each of the smaller disks just described. It is consequently
holomorphic even at a parameter where roots coincide. If $g$ is
bounded, then $\|E_g\|_\infty\le\|g\|_\infty^m$. For the Hardy
estimate use the norms
\[
 \|g\|_{H^2(\D^2)}^2=\sum_{j,k\ge0}|g_{jk}|^2,\qquad
 \|v\|_{H^p}^p=\sup_{0<R<1}\int_\T |v(R\zeta)|^p\dd\sigma(\zeta)
 \quad(0<p<\infty),
\]
where $g(z,w)=\sum_{j,k\ge0}g_{jk}z^j w^k$ and $\sigma$ is normalized
arc length. The second expression defines an extended quasi-norm
after taking the $p$th root. We allow the value $+\infty$ when
testing membership.
\end{resultantdefinition}

\subsubsection{The twenty laws for moving root lists}
\label{ap:moving:laws}

Here the scalar is the disk evaluation of Definition~\ref{ap:th:frac:disk}
on each fiber. The output is a holomorphic function of $w$.
Write $W_A=W$ and $E_A(g)=E_g$ to display the first input.
When a second list $B$ occurs it has size $n$ and monic
polynomial $W_B$. We work with holomorphic functions.
In a particular Hardy or reproducing kernel space we require
membership separately for every input. The following laws
specialize finite algebra norms and polynomial elimination to the
chosen lists. Their role here is to specify when the successive
operations are defined. An algebraic identity
for the values need not hold for their optimal norm bounds. For example, even in
$H^2(\D^2)$ the square of $(1-w)^{-1/3}$ leaves the space.
Indeed $|1-Re^{i\theta}|$ is comparable to $1-R+|\theta|$
for $1/2<R<1$, $|\theta|\le\pi$. The integral of the power
$-2/3$ stays bounded, whereas that of the power $-4/3$ diverges
as $R\uparrow1$.

\paragraph{1. Determinant.}\label{ap:law:8:1}
\textbf{Yes. The determinant acts on a free module of rank equal to the list size.}
Let $R=\mathcal O(\D)$ in the variable $w$. The algebra
$\mathcal O(\D^2)/(W_A)$ is isomorphic to $R[z]/(W_A)$, free of
rank $m$ over $R$. Indeed, near each parameter the contour
division in the proof of Theorem~\ref{th:nest:tower} gives a
remainder of degree less than $m$ in $z$. Two such remainders
agree since their difference vanishes on the whole list with its
multiplicities. Indeed, at each parameter in the overlap both
remainders have the same jets as $g$ at every selected point,
through one less than its multiplicity. Their difference is
divisible by $W_A$ and has degree below $m$, so it is zero.
They therefore glue, and the quotient of $g$
minus its remainder by $W_A$ extends holomorphically at every
root by local division. This proves the assertion. If $M_g$ is
multiplication on this algebra, specializing at each $w$ gives
\[
 E_A(g)=\det\nolimits_R M_g
\]
by the jet calculation in \S\ref{ap:th:eval}, law~\lawref{6}{1}.

\paragraph{2. Common roots.}\label{ap:law:8:2}
\textbf{Yes on each fiber. Identical vanishing requires contact on every fiber.}
The equality $E_A(g)(b)=0$ holds exactly when $g(a,b)=0$ for
some $a\in A(b)$, by the finite product. Thus $E_A(g)\equiv0$
requires a contact on every fiber. A single contact suffices
for a zero at the corresponding parameter.

\paragraph{3. Multiplicity and rank.}\label{ap:law:8:3}
\textbf{Yes. The nullity counts common orders on each fiber.}
At $w=b$ the nullity is
$\sum_a\min(\ord_a W_A(\cdot,b),\ord_a g(\cdot,b))$ over
distinct roots, by \S\ref{ap:th:eval}, law~\lawref{6}{3}.
We set $\ord_a 0=+\infty$ when the entire slice $g(\cdot,b)$
vanishes, in which case the fiber nullity is $m$.
If $E_A(g)\not\equiv0$, its order at $b$ equals the complex
dimension of the cokernel of $M_g$ over the local ring
$\C\{w-b\}$. In fact Smith reduction gives entries
$(w-b)^{e_i}$ up to units. Both numbers are $\sum_i e_i$,
whereas the fiber nullity counts the positive $e_i$.
For $W_A=z$, $g=w^k$ at zero the two counts are $k$ and $1$
for every $k\ge1$.

\paragraph{4. B\'ezout identities.}\label{ap:law:8:4}
\textbf{Yes. A holomorphic identity with target one exists exactly when the output never vanishes.}
Choose the remainder $v$ representing $\operatorname{adj}(M_g)[1]$.
Law~1 gives $W_Au+gv=E_A(g)$ with $u,v$ holomorphic on the bidisk.
Consequently target $1$ is possible precisely when $E_A(g)$
is zero-free, by division in $w$ and law~2. The coefficients
need not be bounded or even in $H^2(\D^2)$. With $W_A=z$ and
$g=1-w$, target $1$ forces $v(0,w)=(1-w)^{-1}$, whose Taylor
coefficients fail square summability.

\paragraph{5. Product over roots.}\label{ap:law:8:5}
\textbf{Yes. The product counts repetitions without requiring holomorphic labels.}
Apply \eqref{th:moving:product} on each fiber. In particular
\[
 E_A(W_B)(w)=\prod_{a\in A(w),\,b\in B(w)}(a-b)
             =\Res_z(W_A,W_B)(w)
\]
by monicity. Replacing $W_B$ by $V W_B$ for a holomorphic unit
$V$ multiplies the product by $\prod_{a\in A(w)} V(a,w)$.

\paragraph{6. Irreducibility.}\label{ap:law:8:6}
\textbf{Yes for independent polynomial coefficients. Specialization can destroy irreducibility.}
For independent coefficients of the monic $W_A$ and a polynomial
remainder $p$ of degree less than $m$, the universal determinant
is irreducible. For $m=1$ the determinant is the constant coefficient
of $p$. For $m\ge2$ write the determinant as $FG$. As in
\S\ref{ap:th:cl:case}, law~\lawref{1}{6}, substitute
$W_A-W_A(a)$ and $p-p(a)$, with $a$ an indeterminate. This
preserves monicity and gives a common root, so one factor, say
$F$, vanishes after substitution. Thus $F$ vanishes at every pair
with a common root. In particular the determinant is a nonunit.

Replace $p$ by $1+t(p-1)$. The product over the $m$ roots has
degree at most $m$ in $t$ and equals $1$ at $t=0$. Specialize to
$p=1-z$ and choose $W_A$ with distinct nonzero roots $b_j$.
Then $F$ vanishes at all $m$ distinct parameters $t=1/b_j$.
Consequently $F$ already has degree at least $m$ before specialization,
so $G$ is independent of $t$. Comparing $t=1$ and $t=0$ gives
$G(W_A,p)=G(W_A,1)$, a unit since $F(W_A,1)G(W_A,1)=1$.

Irreducibility can fail after holomorphic specialization.
For $W_A=z^2$, $g=w$ the output is $w^2$.

\paragraph{7. Multiplicativity.}\label{ap:law:8:7}
\textbf{Yes, both for joining lists and for multiplying the function being evaluated.}
Write $A\sqcup B$ for concatenation with repetitions.
Its polynomial is $W_AW_B$. Splitting either the list or
the value of a product gives
\[
 E_{A\sqcup B}(g)=E_A(g)E_B(g),\qquad
 E_A(gh)=E_A(g)E_A(h).
\]
For the optimal constant $M$ of Lemma~\ref{th:moving:fixed} this
gives only $M(L\sqcup L')\le M(L)M(L')$ in general, by taking
suprema over the same unit ball. For distinct singletons, an extremizer for the combined
list exists by that lemma. Equality would force it to maximize
both evaluations. By equality in Cauchy--Schwarz it would be proportional
to two distinct, linearly independent Szeg\H{o} kernels.

\paragraph{8. Bihomogeneity.}\label{ap:law:8:8}
\textbf{Only the evaluated function contributes a scaling factor. The pivot contributes none.}
A nowhere-zero factor multiplying the pivot preserves its root
list. For a holomorphic multiplier $\mu(w)$ the product gives
$E_A(\mu g)=\mu^m E_A(g)$. In particular the bidegree under
constant rescalings of the original functions is $(0,m)$.

\paragraph{9. Interchange.}\label{ap:law:8:9}
\textbf{Yes for monic pivots. Units can change the rule.}
For the monic pivots $E_A(W_B)=(-1)^{mn}E_B(W_A)$, since each
difference in law~5 changes sign. For $U W_A,V W_B$ with units
$U,V$, the two evaluations acquire factors $E_A(V)$ and $E_B(U)$,
respectively. These need not coincide, even for constant units.

\paragraph{10. Shears.}\label{ap:law:8:10}
\textbf{Yes, for shears of the second input, including at collisions.}
For holomorphic $h$ one has $E_A(g+hW_A)=E_A(g)$ since all the
listed values are unchanged. This holds at collisions too.

\paragraph{11. Linear combinations.}\label{ap:law:8:11}
\textbf{No for the scalar. Invertible mixing still preserves the common zero set.}
An invertible holomorphic matrix acting on the two functions
preserves their common zero set pointwise. When the new pivot
still has a complete moving list, law~2 preserves the set of
parameters giving zero. Even with both degrees fixed, the value
need not obey the classical determinant rule. Sending
$(z,z-a)$ to $(2z-a,z-a)$ for $0<a<1$ has determinant one
and moves the first root from $0$ to $a/2$, changing $-a$
to $-a/2$.

\paragraph{12. Changes of variables.}\label{ap:law:8:12}
\textbf{Yes. Parameter substitution commutes with evaluation, and finite Blaschke pullback gives a power.}
Substituting $w=\psi(t)$ for a holomorphic self-map of the disk
in both inputs gives $E_A(g)\circ\psi$ directly. If $\phi$ is a
finite Blaschke product of degree $k\ge1$, the roots of
$W_A(\phi(z),w)$ form a holomorphic list $\phi^{-1}A$ of size
$km$ by the local contour argument above. Each root has $k$
preimages counted with local degrees. Thus
\[
 E_{\phi^{-1}A}\bigl(g(\phi(z),w)\bigr)=E_A(g)^k .
\]

\paragraph{13. Derivative and discriminant.}\label{ap:law:8:13}
\textbf{Yes. Differentiate the monic pivot in the root variable.}
The discriminant of the moving monic polynomial is
\[
 D_A(w)=\Disc_z W_A(\cdot,w)
       =(-1)^{m(m-1)/2}E_A(\partial_z W_A)(w).
\]
Apply the polynomial identity on each fiber. By law~1 this function
is holomorphic even at collisions, and by law~2 it vanishes precisely
at parameters giving a repeated root. For a pivot $U W_A$ with
$U$ a unit, the disk-evaluation discriminant becomes $E_A(U)D_A$,
since the derivative at a root acquires the factor $U$ there.

\paragraph{14. Discriminant of a product.}\label{ap:law:8:14}
\textbf{Yes, even when the two lists meet.}
Splitting all squared differences into pairs within each list
and pairs across the lists gives
\[
 D_{A\sqcup B}=D_A D_B E_A(W_B)^2 .
\]
This follows also at shared roots since no factor has been divided out.

\paragraph{15. Division and quotients.}\label{ap:law:8:15}
\textbf{Yes as a meromorphic quotient if the denominator does not vanish identically.}
For $g=U/V$ with holomorphic representatives and $E_A(V)\not\equiv0$,
the quotient $E_A(U)/E_A(V)$ is meromorphic in $w$. For another
such representation, apply law~7 to $UV_1=U_1V$ and divide in
the field of meromorphic functions. This proves independence
of the representation. Corollary~\ref{th:moving:fractions} gives
a condition ensuring bounded type.

\paragraph{16. Cancellation.}\label{ap:law:8:16}
\textbf{Yes, when the common factor has an evaluation that is not identically zero.}
A common factor $H$ cancels by law~7 when $E_A(H)\not\equiv0$.
If $H=W_A$, both unreduced products vanish identically.
Even isolated cancellation can hide distinct contacts. For
$W_A=z(z-a)$, $0<a<1$, $U=z-w$ and $V=z-a-w$, one has
\[
 \frac{E_A(U)}{E_A(V)}
 =\frac{(-w)(a-w)}{(-a-w)(-w)}=\frac{w-a}{w+a}.
\]
The continued value at zero is $-1$ although $U,V$ vanish there
at different selected roots.

\paragraph{17. Successive elimination.}\label{ap:law:8:17}
\textbf{Yes. Multiply the inner evaluations over the outer list.}
Now let $B(t)$ be a holomorphic family of lists of $n$ values
of the parameter $w$, with $n$ fixed. Evaluating the holomorphic output in the next variable gives
\[
 E_B(E_A(g))(t)=\prod_{b\in B(t)}\prod_{a\in A(b)}g(a,b).
\]
Law~1 applies a second time with the input independent of $t$.
The product vanishes precisely when at least one selected pair
annihilates $g$. Holomorphy alone does not ensure that the first
output belongs to $H^2$. Two copies of zero and
$g(z,w)=(1-w)^{-1/3}$ give the square considered above.

\paragraph{18. Associativity along a chain.}\label{ap:law:8:18}
\textbf{Yes, with multiplicities. Keep the intermediate parameter when the function depends on it.}
The composite list $C(t)=\bigsqcup_{b\in B(t)} A(b)$ is
holomorphic. Its monic polynomial $\prod_{b\in B(t)} W_A(z,b)$
has degree $mn$ in $z$ and is holomorphic in $t$ for fixed $z$
by law~1. Interpolation at $mn+1$ distinct points of $\D$
gives holomorphic coefficients. For any holomorphic $h(z)$,
$E_C(h)=E_B(E_A(h))$ by law~17. For three successive lists
both bracketings enumerate the same triples with the same
multiplicities. For a general $g(z,w)$ in law~17 one must
keep the intermediate value $b$ as well.

\paragraph{19. Degree changes.}\label{ap:law:8:19}
\textbf{No correction is needed for a degree drop in the second input while the pivot list stays fixed.}
For instance $g=1+wz$ gives $E_A(g)(0)=1$.
If the selection of roots changes, the missing factor is the
product on the omitted list by law~7. For $W_A=z-w$ and $g=2$,
selecting only roots in $|z|<r$ gives $2$ for $|w|<r$ and the
empty product $1$ for $|w|>r$. This selection ceases to be a
fixed-size family at the circle.

\paragraph{20. A common root of three inputs.}\label{ap:law:8:20}
\textbf{Yes. With $d$ distinct points on the fiber, $d+1$ pencil tests suffice and are sharp.}
Fix a parameter $b$ and let $a_1,\ldots,a_d$ be the
\emph{distinct} points of $A(b)$, of multiplicities $n_i$.
Fix any $d+1$ distinct values of $t$. A common zero of
$W_A(\cdot,b),g(\cdot,b),h(\cdot,b)$ exists if and only if
$E_A(g+th)(b)$ vanishes at all those values, as in
Proposition~\ref{th:nest:pencil}. This count is sharp for tests using
only vanishing at the prescribed parameters.

Indeed,
\[
 E_A(g+th)(b)=\prod_{i=1}^{d}\bigl(g(a_i,b)+t h(a_i,b)\bigr)^{n_i}.
\]
A common zero makes a factor identically zero. Otherwise each
factor excludes at most one value of $t$, regardless of $n_i$.
Conversely, given $d$ distinct test values $t_i$, take $h=1$
and choose by interpolation a polynomial $g$ in $z$ of degree
less than $d$ with $g(a_i)=-t_i$. The product is then
$\prod_i(t-t_i)^{n_i}$, which vanishes at all the tests without
any common zero. In particular $m+1$ tests suffice without
knowledge of $d$ and are necessary uniformly over lists of
size $m$, by taking $m$ distinct constant roots.

\subsubsection{The uniform Hardy estimate}

We now return to the analytic bound for $E_g=E_A(g)$.
The algebraic laws above use individual fibers. A uniform estimate
must also control how close those fibers come to the boundary.

\begin{proposition}[Sharp estimate from a common radius]\label{th:moving:radius}
Suppose $|a|\le r<1$ for every $a\in A(w)$ and every $w\in\D$.
For $g\in H^2(\D^2)$,
\begin{equation}\label{th:moving:radiusbound}
 \|E_g\|_{H^{2/m}}\le (1-r^2)^{-m/2}\|g\|_{H^2(\D^2)}^m .
\end{equation}
The constant is optimal uniformly over these families. There is a single
$g\in H^2(\D^2)$ for which $E_g\notin H^p$ for every $m\ge1$,
every such family of size $m$ and every $p>2/m$.
\end{proposition}

\begin{proof}
Write $g(z,w)=\sum_{j\ge0}g_j(w)z^j$. By Parseval,
$\sum_j\|g_j\|_2^2=\|g\|_{H^2(\D^2)}^2$. Point evaluation in $\HH$
shows $\sum_j|g_j(w)|^2<\infty$ for each $w$. At a root $a$,
Cauchy--Schwarz gives
\[
 |g(a,w)|^2\le\frac{\sum_j |g_j(w)|^2}{1-|a|^2}.
\]
Take the geometric mean of these $m$ inequalities. Integration
over $w=R\zeta$ bounds $\|E_g\|_{H^{2/m}}^{2/m}$ by
$(1-r^2)^{-1}\sum_j\|g_j\|_2^2$.

For $W=(z-r)^m$ and $g(z,w)=(1-rz)^{-1}$ the squared input norm
is $(1-r^2)^{-1}$ and $E_g=(1-r^2)^{-m}$. This gives equality.
For sharpness of the exponent, put $a_j=(1-2^{-j^2})^{1/2}$ and
\[
 g(z,w)=x(w)=\sum_{j=1}^\infty
      2^{-j}\frac{\sqrt{1-a_j^2}}{1-a_j w}.
\]
Each fraction has Hardy norm one, so the series converges in
$H^2$. All summands are positive at $a_j$, hence
$x(a_j)\ge 2^{-j}(1-a_j^2)^{-1/2}$. Every family gives $E_g=x^m$.
If $E_g\in H^p$, the Poisson bound for the subharmonic function
$|E_g|^p$ on circles of radius $R>a_j$ gives
$|E_g(a_j)|^p\le (R+a_j)(R-a_j)^{-1}\|E_g\|_{H^p}^p$.
Letting $R\uparrow1$ yields
\[
 4\|E_g\|_{H^p}^p\ge(1-a_j^2)|x(a_j)|^{mp}
 \ge 2^{j^2(mp/2-1)-jmp}.
\]
For every $p>2/m$ the right side tends to infinity.
\end{proof}

For a single graph $A(w)=\{\varphi(w)\}$ this is a restriction
operator of the kind studied by Izuchi, Nguyen and Ohno
\cite[Theorems~2.1 and~2.4, Corollaries~2.6 and~2.8]{INO}.
Take their map to be $\Phi(w)=(\varphi(w),w)$. Theorem~2.1
gives boundedness for $\|\varphi\|_\infty<1$. In Corollary~2.6
the identity coordinate cancels the numerator in the kernel
test, leaving the necessary bound
$\sup_w(1-|\varphi(w)|^2)^{-1}<\infty$. Corollary~2.8 gives
the obstruction at norm one directly. For globally labeled
graphs, H\"older's inequality combines the individual estimates.
The proof above uses only the unordered list.
This explains the relation of \eqref{th:moving:radiusbound} to
the known one-graph result.

\subsubsection{The optimal constant for a given family}

For a point $a\in\D$ let $P_a(\zeta)=(1-|a|^2)/|\zeta-a|^2$
denote the Poisson kernel. In this subsection its subscript is a
point, distinct from the notation for a pole polynomial in
\S\ref{th:poles}. For one list $L$ of length $m$ set
\begin{equation}\label{th:moving:density}
 q_L=\frac1m\sum_{a\in L}P_a,\qquad
 D(q_L)=\int_\T q_L\log q_L\dd\sigma .
\end{equation}
Thus $q_L$ is a strictly positive continuous probability density
and $D(q_L)$ is its relative entropy with respect to $\sigma$.
All logarithms are natural. We first optimize the product of
point evaluations on this single list.

\begin{lemma}[One list]\label{th:moving:fixed}
For every finite nonempty list in $\D$,
\begin{equation}\label{th:moving:fixedformula}
 M(L):=\sup_{\|u\|_2\le1,\ u\in\HH}\prod_{a\in L}|u(a)|
       =\exp\!\left(\frac m2 D(q_L)\right).
\end{equation}
The extremizers are the outer functions with boundary modulus
$q_L^{1/2}$, unique up to a constant of modulus one.
\end{lemma}

\begin{proof}
The product for $u=1$ is one, so a function vanishing at a listed
point cannot be an extremizer. For all other $u$ in the unit ball,
write $u^*$ for the boundary function. Inner--outer factorization
\cite[Chapter~2]{Duren1970} gives
$\log|u(a)|\le\int_\T P_a\log|u^*|\dd\sigma$.
Summing and then applying Jensen's inequality for the probability
measure $q_L\dd\sigma$ gives
\begin{align*}
 \frac2m\log\prod_{a\in L}|u(a)|
 &\le\int_\T q_L\log |u^*|^2\dd\sigma\\
 &=D(q_L)+\int_\T q_L\log\frac{|u^*|^2}{q_L}\dd\sigma\\
 &\le D(q_L)+\log\|u\|_2^2\le D(q_L).
\end{align*}
This last bound is the entropy inequality in
\cite[p.~291, Lemma~5.1]{KS}, with the opposite entropy sign.
An outer function of modulus $q_L^{1/2}$ exists since $\log q_L$
is integrable. It has norm one and realizes equality throughout.
Conversely equality requires norm one and $|u^*|^2/q_L$ constant
almost everywhere by strict concavity of the logarithm. A nonconstant
inner factor would have modulus less than one at every listed point.
The outer formula identifies any two outer functions with these
boundary moduli up to a unimodular constant. In particular the
converse requires only $|u^*|^2=q_L$ almost everywhere and
outerness. No continuation of $u$ across the circle is assumed.
\end{proof}

\begin{theorem}[Exact Hardy norm for a moving family]\label{th:moving:norm}
Let $A(w)$ be a holomorphic family of root lists of size $m\ge1$
in $\D$ and put $p=2/m$. The optimal constant for the homogeneous
map $g\mapsto E_g$ is
\begin{equation}\label{th:moving:exact}
 \boxed{\displaystyle
 C_A:=\sup_{\|g\|_{H^2(\D^2)}\le1}\|E_g\|_{H^p}
   =\sup_{b\in\D}\exp\!\left(\frac m2 D(q_{A(b)})\right).}
\end{equation}
Both sides may be infinite. There is no requirement that the
supremum in $b$ be attained. Here the norm of the homogeneous
map is the least constant in
$\|E_g\|_{H^p}\le C_A\|g\|_{H^2(\D^2)}^m$ when a finite
bound exists. We use the Hardy quasi-norm also for $p<1$.
\end{theorem}

\begin{proof}
Put $C=\sup_{b\in\D}M(A(b))$. For finite $C$ apply
Lemma~\ref{th:moving:fixed} to the slice $u=g(\,\cdot\,,w)$.
By homogeneity, including when the slice is zero,
\[
 |E_g(w)|^p\le C^p\|g(\,\cdot\,,w)\|_2^{mp}
             =C^p\sum_{j\ge0}|g_j(w)|^2 .
\]
Integrating on each parameter circle and using nonnegativity
to exchange summation and integration gives
$\|E_g\|_{H^p}^p\le C^p\|g\|_{H^2(\D^2)}^2$. Thus $C_A\le C$.
The inequality is automatic for $C=+\infty$.

For the other direction fix $b\in\D$. Choose the norm-one
extremizer $u$ for the single list $A(b)$ and put
\[
 k_b(w)=\frac{(1-|b|^2)^{1/2}}{1-\bar b w},\qquad
 g(z,w)=u(z)k_b(w).
\]
The coefficient array of $g$ is a tensor product and both factors
have norm one. At the chosen parameter,
\[
 |E_g(b)|=(1-|b|^2)^{-m/2}M(A(b)).
\]
For every holomorphic $v$ and $0<p<\infty$,
$(1-|b|^2)^{1/p}|v(b)|\le\|v\|_{H^p}$. For a nonzero $v$ of finite
norm, take its outer factor $O$. Since $O$ is zero-free, $O^{p/2}$
has a holomorphic branch, belongs to $\HH$ and has squared norm
$\|v\|_{H^p}^p$. The $\HH$ point evaluation bound and $|v|\le|O|$
give the inequality. The other cases are immediate. Applying this
to $E_g$ and using $1/p=m/2$ gives $C_A\ge M(A(b))$. This holds
for every $b$ with a test function chosen separately for that $b$.
Taking the supremum and using \eqref{th:moving:fixedformula}
proves \eqref{th:moving:exact}.
\end{proof}

\begin{remark}[Localization for homogeneous polynomials]\label{ap:moving:homogeneous}
The two norm comparisons in the proof have a general form.
For a complex Hilbert space $X$, let $H^2(\D;X)$ consist of
series $G(w)=\sum_{j\ge0}x_j w^j$ with squared norm
$\sum_j\|x_j\|_X^2<\infty$. Suppose that $P_w$ is a continuous
scalar $m$-homogeneous polynomial on $X$ for each $w$ and that
$w\mapsto P_w(G(w))$ is holomorphic for every such $G$. Then
\[
 \sup_{\|G\|_{H^2(\D;X)}\le1}\|w\mapsto P_w(G(w))\|_{H^{2/m}}
 =\sup_{b\in\D}\sup_{\|x\|_X\le1}|P_b(x)|.
\]
Indeed, for a finite right side $C$ integrate
$|P_w(G(w))|^{2/m}\le C^{2/m}\|G(w)\|_X^2$. For every input
in the coefficient unit ball, Parseval gives
\[
 \int_\T\|G(R\xi)\|_X^2\dd\sigma(\xi)
   =\sum_{j\ge0}R^{2j}\|x_j\|_X^2\le1\qquad (0<R<1).
\]
Indeed, Cauchy--Schwarz gives uniform convergence on each
such circle, so the finite-sum identity passes to the limit.
Conversely, for $\|x\|_X\le1$ the input $G=k_b x$ has squared
coefficient norm $(1-|b|^2)\sum_{j\ge0}|b|^{2j}\|x\|_X^2
=\|x\|_X^2\le1$. For $v(w)=P_w(G(w))$, point evaluation gives
\[
 \|v\|_{H^{2/m}}\ge (1-|b|^2)^{m/2}|v(b)|
       =(1-|b|^2)^{m/2}|k_b(b)|^m|P_b(x)|=|P_b(x)|.
\]
Taking both suprema proves equality even when the right side is
infinite. Neither a maximizing vector for $P_b$ nor an interior
maximizing parameter is required.
\end{remark}

In Theorem~\ref{th:moving:norm} we have $X=\HH$ and $P_w$
is a product of point evaluations. Lemma~\ref{th:moving:fixed}
computes the inner supremum explicitly for every list, including
those with repeated points.

\begin{corollary}[When elimination preserves the target space]
\label{th:moving:confined}
For the family of Theorem~\ref{th:moving:norm} the following
conditions are equivalent.
\begin{enumerate}
\item All the roots stay in a common compact subdisk of $\D$.
\item $C_A<\infty$.
\item $E_g\in H^{2/m}(\D)$ for every $g\in H^2(\D^2)$.
\item The same membership holds for every $g(z,w)=u(z)v(w)$
with $u,v\in\HH$ and $\re u,\re v\ge1$ throughout $\D$.
\end{enumerate}
\end{corollary}
\begin{proof}
For each list $L$ one has
\begin{equation}\label{th:moving:twosided}
 m^{-m/2}\prod_{a\in L}(1-|a|^2)^{-1/2}
 \le M(L)\le \prod_{a\in L}(1-|a|^2)^{-1/2}.
\end{equation}
The upper bound follows by point evaluation. For the lower bound,
use $\log q_L\ge\log P_a-\log m$ separately for each summand in
$D(q_L)=m^{-1}\sum_a\int_\T P_a\log q_L\dd\sigma$.
The Poisson formula for $\log|1-\bar a z|$ gives
$\int_\T P_a\log P_a\dd\sigma=-\log(1-|a|^2)$.
Exponentiation proves the lower bound. It also follows from
Ball's complex plank theorem \cite[Theorem~2]{Ball} for the normalized
evaluation kernels with equal thresholds $m^{-1/2}$. Theorem~\ref{th:moving:norm}
and \eqref{th:moving:twosided} give the equivalence of the first
two conditions, and the second implies the third. The third
implies the fourth by the tensor product norm formula.

Suppose the first condition fails. Choose $a_n\in A(b_n)$,
$n\ge1$, so that $(1-|a_n|^2)^{-1/2}\ge 2^{(m+2)n}$.
With the normalized kernels of Theorem~\ref{th:moving:norm} put
\[
 u=1+\sum_{n\ge1}2^{-n}k_{a_n},\qquad
 v=1+\sum_{n\ge1}2^{-n}k_{b_n}.
\]
Both series converge in $\HH$ and locally uniformly. Since
$\re(1-\bar c z)>0$ for $c,z\in\D$, each $k_c$ has positive
real part. Thus $\re u,\re v\ge1$. At $a_n,b_n$ the selected
terms give lower bounds for the real parts, and every other
factor $u(a)$ has modulus at least one. For $g(z,w)=u(z)v(w)$,
\begin{align*}
 (1-|b_n|^2)^{m/2}|E_g(b_n)|
 &\ge (1-|b_n|^2)^{m/2}|v(b_n)|^m |u(a_n)|\\
 &\ge 2^{-(m+1)n}(1-|a_n|^2)^{-1/2}\ge 2^n .
\end{align*}
The Hardy point estimate rules out $E_g\in H^{2/m}$.
This proves the implication from the fourth condition to the first.
\end{proof}

\paragraph{A second proof of automatic boundedness.}
The implication from the third condition to the second also
follows without constructing an input. Set $p=2/m$ and assume
the third condition. The sets
$S_n=\{g\in H^2(\D^2):\|E_g\|_{H^p}\le n\}$ are closed.
Indeed, for each fixed parameter circle a finite cover by local
root bounds puts all its roots in a common compact subdisk.
Norm convergence of $g$ implies uniform convergence on compact
subsets by Cauchy--Schwarz in the two variables. Products of the
$m$ evaluations therefore converge uniformly on this circle.
The bound by $n^p$ for its integral passes to the limit on
every circle.

By the Baire category theorem some $S_n$ contains a ball of radius
$\delta>0$ about $g_0$. Choose $m+1$ distinct numbers $t_j$ with
$|t_j|<\delta$. For $\|g\|_{H^2(\D^2)}\le1$ the degree-$m$ coefficient
of the polynomial $E_{g_0+tg}(w)$ in $t$ is $E_g(w)$, including
when the degree drops. Interpolation gives
$E_g=\sum_j c_j E_{g_0+t_jg}$, where the $c_j$ depend only on the
chosen nodes. For $p\ge1$ this gives
$\|E_g\|_{H^p}\le n\sum_j|c_j|$. For $p<1$ it gives
$\|E_g\|_{H^p}^p\le n^p\sum_j|c_j|^p$. Thus $C_A$ is finite.

\begin{remark}[One root and a fixed pair]\label{ap:moving:twonorms}
For a single graph the formula gives
$C_A=(1-\|\varphi\|_\infty^2)^{-1/2}$ when $\|\varphi\|_\infty<1$.
For a fixed pair of roots, $M(\{a,b\})$ is the numerical radius
of the rank-one operator $u\mapsto\langle u,K_a\rangle K_b$,
where $K_a(z)=(1-\bar a z)^{-1}$ and the inner product here is
linear in the first entry. Indeed, the absolute value of its
quadratic form at a unit vector $u$ is $|u(a)u(b)|$. The
Fujii--Kubo formula, as restated in \cite[(1.2)]{Dencic}, gives
\[
 M(\{a,b\})=\tfrac12\bigl(\|K_a\|_2\|K_b\|_2+
                       |\langle K_a,K_b\rangle|\bigr).
\]
For $b=-a\ne0$ this gives $1/(1-|a|^4)$, strictly smaller
than the product $1/(1-|a|^2)$ of the two evaluation norms.
For a direct proof in this case rotate $a$ to $r=|a|$ and write
$u(z)=u_e(z^2)+zu_o(z^2)$. Orthogonality of the even and odd
coefficient sequences and point evaluation at $r^2$ give
\[
 |u(r)u(-r)|
 \le |u_e(r^2)|^2+r^2|u_o(r^2)|^2
 \le \frac{\|u_e\|_2^2+r^2\|u_o\|_2^2}{1-r^4}
 \le \frac{\|u\|_2^2}{1-r^4}.
\]
Applying this bound to each slice and integrating in $w$ gives
the same estimate from $H^2(\D^2)$ to $H^1(\D)$ for the product.
The unit input $\sqrt{1-r^4}/(1-r^2z^2)$ independent of $w$
attains equality. Thus attainment for the fixed family need not
give equality in the uniform estimate \eqref{th:moving:radiusbound}.
For $b=a$ the uniform bound is attained. Thus even for two
constant branches the separate graph estimates can lose information.
The entropy inequality, point evaluation and the two-point
numerical radius formula are classical. Our formula uses the
relative entropy of the average Poisson kernel to compute the
optimal Hardy bound for unordered holomorphic families of
arbitrary fixed size, including branched families.
\end{remark}

\begin{remark}[Entropy of a rational density]\label{ap:moving:entropy}
There is another way to view the integral in \eqref{th:moving:density}.
Under the Cayley map $\lambda(z)=i(1+z)/(1-z)$ the measure
$P_a\dd\sigma$ becomes the Cauchy law of density
\[
 R_a(x)=\frac{\operatorname{Im}\lambda(a)}
                   {\pi|x-\lambda(a)|^2},\qquad x\in\R .
\]
This follows by substituting $\zeta=(x-i)/(x+i)$ in the Poisson
kernel and using $\dd\sigma=\dd x/(\pi(1+x^2))$ in these coordinates.
Consequently, for $R=m^{-1}\sum_{a\in L}R_a$,
\[
 D(q_L)=\int_{\R} R(x)\log\frac{R(x)}{R_0(x)}\dd x .
\]
For two distinct support points Nielsen
\cite[preprint, Proposition~1, p.~15]{Nielsen} evaluates the
differential entropy $-\int R\log R$. For general finite lists
$R/R_0$ is a quotient of positive polynomials. Splitting its
logarithm gives integrals of a rational density against the
logarithm of a polynomial, as in the spectral factor and residue
calculation of Trinh \cite[Chapter~5, Theorem~5.2.1, p.~126]{Trinh}.
Here both integrals converge since $R(x)=O(|x|^{-2})$ at infinity.
In \S\ref{th:moving:outersec} we evaluate the same quantity
directly in the disk and compute the corresponding determinant.
\end{remark}

\begin{example}[Two different optimal constants at the same radius]
\label{th:moving:branched}
Let $0<r<1$, $m\ge2$. For the constant list of $m$ copies of $r$
the value of $C_A$ is $(1-r^2)^{-m/2}$. Take instead the family
of all roots of $z^m=r^m w$. The roots have the same supremal
radius $r$. They admit no single holomorphic choice near zero,
since a holomorphic $m$th power cannot have a simple zero.
For $w\ne0$ the roots are equally spaced in angle. Averaging
the absolutely convergent expansion
\[
 P_a(\zeta)=1+2\re\sum_{n\ge1}a^n\bar\zeta^n
\]
removes the terms with $m\nmid n$, giving
$q_{A(w)}(\zeta)=P_{r^m w}(\zeta^m)$. The identity holds at zero
as well. The map $\zeta\mapsto\zeta^m$ preserves normalized arc
length. The Poisson integral just computed and \eqref{th:moving:exact}
therefore give
\[
 C_A=\sup_{w\in\D}(1-r^{2m}|w|^2)^{-m/2}
     =(1-r^{2m})^{-m/2}<(1-r^2)^{-m/2}.
\]
For $m=2$ and $r=1/2$ the branched family has constant $16/15$
and the repeated root has constant $4/3$.
\end{example}

\begin{remark}[Evaluation along a family]\label{ap:moving:pointwise}
For the moving list $L=A(w)$ form the Blaschke product $B_w$
with zeros $A(w)$, the Blaschke product $I_w$ of the critical
points and $O_w=B_w'/I_w$ as in \S\ref{th:moving:outersec},
separately at each $w$. Theorems~\ref{th:moving:norm} and
\ref{th:moving:outer} give, also for an infinite bound,
\[
 C_A^2=m^{-m}\sup_{w\in\D}|\Nm(B_w;O_w)|
     =m^{-m}\sup_{w\in\D}\left|\det(P_{B_w}M_{O_w}|_{K_{B_w}})\right|.
\]
This is where the quotient determinant of the block Toeplitz
operator enters the norm formula. Indeed $1/O_w\in\Hinf$ for
each fixed $w$, so $\diagrow{B_w}{O_w}$ is always onto, with
right inverse $h\mapsto(0,h/O_w)$. Surjectivity alone gives no
value for $C_A$. For example, the constant lists of $m$ copies
of $a$ below have varying values of $C_A$.
The calculation is pointwise in $w$. The factors $b_a$ contain
$\bar a$, so the formula makes no claim of holomorphic dependence
of $B_w$ or $O_w$ on $w$. The intermediate holomorphic function
for a second elimination is still $E_g$.
For $m$ copies of one point $a$ the critical list consists of
$m-1$ copies of $a$ and the residual factor $J$ in
Theorem~\ref{th:moving:outer} is one. Equation~\eqref{th:moving:multipleeq}
gives $M(L)^2=(1-|a|^2)^{-m}$, whereas direct substitution in
\eqref{th:moving:simpleeq} would give $0/0$ for $m>1$.
\end{remark}

\subsubsection{Quotients and the boundary of the disk}

\begin{corollary}[Using the product in a second elimination]
\label{th:moving:fractions}
Assume the confinement condition of
Corollary~\ref{th:moving:confined}. Write $g=U/V$ with
$U,V\in H^2(\D^2)$ and $E_V\not\equiv0$. The numerator
product may vanish identically.
Then $E_U/E_V$ is a meromorphic function of bounded type in $w$,
independent of the representation among such quotients.
\end{corollary}
\begin{proof}
By Corollary~\ref{th:moving:confined}, both products belong to
$H^{2/m}$. For any $p>0$, a nonzero
$H^p$ function is a quotient of bounded holomorphic functions.
Indeed, for the modulus $v$ of its outer factor take the outer
functions of boundary moduli $\min(v,1)$ and $\min(1,1/v)$.
Their logarithms are integrable, their difference is $\log v$
and the outer formula recovers the original outer factor up to
phase as their quotient. Include the inner part in the numerator.
For $E_U\not\equiv0$ apply this factorization to both products
and divide. For $E_U\equiv0$ the quotient is the bounded function
zero, since $E_V\not\equiv0$. If $U/V=U_1/V_1$, then
$UV_1=U_1V$. Multiplying the values over each finite list gives
$E_UE_{V_1}=E_{U_1}E_V$, proving the independence.
\end{proof}

The quotient is defined by meromorphic continuation of the
generic evaluations, as in law~\lawref{8}{15}. At exceptional
parameters the specialization caveat of
\S\ref{ap:th:eval}, law~\lawref{6}{18}, applies.
A further elimination using this quotient as a nonzero pivot
requires $E_U\not\equiv0$. Under this extra hypothesis reduction
gives an input to Definition~\ref{ap:th:frac:disk} on smaller disks with the stipulated
boundary and support conditions. The pairing on the entire disk
still requires the four positive factors of
Proposition~\ref{th:frac:relative}. Even for a holomorphic second
input the product can leave the field of bounded type if the
roots approach the boundary.

\begin{example}[Diagonal restriction]\label{th:moving:diagonal}
For $f=z-w$ let
\[
 g(z,w)=\sum_{j\ge1}\frac{1}{2^j+1}
                   \sum_{\ell=0}^{2^j}z^\ell w^{2^j-\ell}.
\]
This is the isometric lift from the Bergman space used by
Izuchi, Nguyen and Ohno \cite[p.~1336, before Lemma~2.11]{INO},
applied to the lacunary series $\sum_{j\ge1}w^{2^j}$.
The coefficient of $z^k w^\ell$ is $(k+\ell+1)^{-1}$ if
$k+\ell=2^j$ for some $j\ge1$, and zero otherwise. The
antidiagonals are disjoint, so the squared bidisk norm is
$\sum_{j\ge1}(2^j+1)^{-1}<\infty$. The series converges absolutely
on each smaller closed bidisk by comparison with the product of
two geometric series. On the diagonal, the $2^j+1$ terms on the
$j$th selected antidiagonal sum to $w^{2^j}$, giving
$E_g(w)=g(w,w)=\sum_{j\ge1}w^{2^j}$.
Ash and Karaev \cite[Theorem~10, pp.~163--164]{AK} prove that
the series starting at $j=0$ has no finite radial limit at any
boundary point. See also Ash \cite[Theorem~1, p.~2]{Ash}.
Removing its first monomial leaves this property unchanged.
This rules out bounded
type because quotients of bounded holomorphic functions have
finite radial limits almost everywhere.

Here is a direct proof using integral means. On $|w|=R<1$ the mean
square of $E_g$ is $S_R=\sum_j R^{2\cdot2^j}\to\infty$ as $R\uparrow1$.
Put $c_j=R^{2^j}$. Absolute convergence allows us to square
the series. Binary expansion determines the unordered pair in
each sum of two powers of two, including a repeated power.
Parseval's identity applied to $E_g^2$ now gives
\[
 \int_{\T}|E_g(R\zeta)|^4\dd\sigma(\zeta)
 =\sum_j c_j^4+4\sum_{j<k}c_j^2c_k^2
 =2S_R^2-\sum_j c_j^4\le 2S_R^2.
\]
On $B_R=\{\zeta\in\T:|E_g(R\zeta)|^2\ge S_R/2\}$,
\[
 S_R/2\le\int_{B_R}|E_g(R\zeta)|^2\dd\sigma(\zeta)
             \le\bigl(2S_R^2\sigma(B_R)\bigr)^{1/2}.
\]
Thus $\sigma(B_R)\ge1/8$ and the means of $\log^+|E_g|$ are
unbounded. For a holomorphic quotient of bounded functions,
cancel any denominator zero at the origin and scale both entries
to have norm at most one. If $v$ is the resulting denominator,
then $\log^+|E_g|\le-\log|v|$ off its zeros. Jensen's formula
bounds the mean by $-\log|v(0)|$ on every circle, a contradiction.
\end{example}

\begin{example}[An unconfined graph with bounded-type outputs]\label{ap:moving:boundedtype}
Corollary~\ref{th:moving:confined} characterizes membership in
the indicated Hardy space for every input. Failure of confinement
alone does not imply that some output leaves the field of bounded
type. For the single root $\varphi(w)=(1+w)/2$ we have
$\|\varphi\|_\infty=1$, but
\[
 1-|\varphi(w)|^2=\frac{|1-w|^2}{4}+\frac{1-|w|^2}{2}.
\]
Point evaluation in the first variable now gives
$|(1-w)g(\varphi(w),w)|^2\le4\sum_j|g_j(w)|^2$.
Integration shows $\|(1-w)E_g\|_2\le2\|g\|_{H^2(\D^2)}$.
Thus each output is a quotient of two $\HH$ functions and
has bounded type. Some outputs fail to lie in $\HH$ by
Corollary~\ref{th:moving:confined}. The diagonal in
Example~\ref{th:moving:diagonal} illustrates the stronger failure
that is possible for a different graph.
\end{example}

\subsubsection{When is the optimal bound attained?}
\label{th:moving:attainsec}

For each parameter $b$ the proof of Theorem~\ref{th:moving:norm}
selects an input using the single list $A(b)$. If $M(A(b))=C_A$
at some $b$, that input attains the norm. There is a second
possibility to examine. Could one input realize the optimal
Hardy bound by having extremal boundary slices, even when no
interior parameter realizes the supremum? We first examine the linear case, in which
the obstruction can be read from powers of an adjoint.

\begin{remark}[One moving point, with any multiplicity]\label{ap:moving:onepoint}
Suppose $A(w)$ consists of $m$ copies of $\varphi(w)$, where
$s=\|\varphi\|_\infty<1$. Put
$R_\varphi g(w)=g(\varphi(w),w)$. Then
$\|E_g\|_{H^{2/m}}=\|R_\varphi g\|_2^m$.
The adjoint series and the reciprocal norm appear in the
quotient-module description of Izuchi and Yang
\cite[(2.1), p.~435, and the display after (4.2), p.~447]{IY}.
In our notation, with $M_\varphi$ acting on $\HH$ in $w$,
\[
 R_\varphi^*h=\sum_{j\ge0}z^j(M_\varphi^*)^j h,\qquad
 \|R_\varphi\|=(1-s^2)^{-1/2}.
\]
Indeed testing against $z^j g_j(w)$ gives the adjoint coefficients,
and summing their squared norms gives the upper bound. For the
reverse bound use $M_\varphi^* k_b=\overline{\varphi(b)} k_b$
and let $|\varphi(b)|$ tend to $s$. To identify the quotient
space, write $P_0g=g(0,\cdot)$. The adjoint formula gives
$P_0R_\varphi^*=I$. Thus $R_\varphi^*P_0$ is a bounded projection
onto $\operatorname{ran}R_\varphi^*$, which is consequently closed.
Since its orthogonal complement is $\ker R_\varphi$, every coset
modulo this kernel has a unique representative $R_\varphi^*h$
of minimum norm, by orthogonal decomposition. Evaluation at
$z=0$ on this representative gives $h$. Its minimum modulus is
$\inf_{h\ne0}\|h\|_2/\|R_\varphi^*h\|_2=1/\|R_\varphi\|
=\sqrt{1-s^2}$.

If $\varphi$ is nonconstant, put $\psi=\varphi/s$.
Then $(M_\psi^*)^j$ tends strongly to zero, a special case of
Sarkar \cite[arXiv v1, Theorem~3.10, p.~16]{Sarkar}. Indeed,
$|\psi(b)|<1$ throughout $\D$, so this holds on the span of
the kernels. That span is dense and all powers are contractions.
For every $h\ne0$ it follows that
\[
 \|R_\varphi^*h\|_2^2
   =\sum_{j\ge0}s^{2j}\|(M_\psi^*)^jh\|_2^2
   <(1-s^2)^{-1}\|h\|_2^2 .
\]
A unit maximizer $g$ for $R_\varphi$ would make
$h=R_\varphi g/\|R_\varphi\|$ a unit maximizer for the adjoint,
by pairing $R_\varphi^* h$ with $g$. This proves nonattainment.
\end{remark}

More generally, normalize the analytic row
$(1,\varphi,\varphi^2,\ldots)$ by its multiplier norm and pad it
with zero rows to obtain a square operator on $\ell^2$. The
factorization criterion of Bala, Dhara, Sarkar and Sensarma
\cite[preprint, Theorems~4.1 and~4.4(i)]{BDSS} applies to this
linear multiplier. Their necessary condition on boundary norms
here forces $|\varphi^*|=s$ almost everywhere. Even $\varphi(w)=sw$,
$0<s<1$, passes this test. Conversely a general analytic row
can attain its norm without reaching its largest pointwise norm
inside $\D$. The block Toeplitz operator with symbol $(1,w)/\sqrt2$ takes the unit input
$(w,1)^t/\sqrt2$ to $w$, although the norm of the symbol at each interior point
is strictly less than one.

\paragraph{Several distinct points.}
The product in \eqref{th:moving:product} evaluates the same input
at all the roots. A maximizing input must realize pointwise equality
on almost every boundary slice, and the full sequence of its
coefficients must be compatible with holomorphic dependence on $w$.
A related requirement appears in Peller and Treil's criterion for
bad approximation of an operator symbol under a gap in the essential
norm of its Hankel operator
\cite[preprint, Theorem~7.1, pp.~20--21]{Pet}. Their analytic
vector lies in a Toeplitz kernel and maximizes the symbol almost
everywhere. Here the quantity being maximized is a product of
evaluations. Even if one writes this product as a linear functional
on a tensor power, the allowed tensors must be powers of one and
the same input. A general extremal vector for the enlarged linear problem need
not have this form. In the next theorem the requirement of one
analytic input forces constancy of the whole multiset.

\begin{theorem}[Norm attainment for moving root lists]
\label{th:moving:attain}
Suppose all roots of $A(w)$ lie in $|z|\le r<1$ for every $w\in\D$.
The following conditions are equivalent.
\begin{enumerate}
\item Some $g\in H^2(\D^2)$ of norm one satisfies
      $\|E_g\|_{H^{2/m}}=C_A$.
\item The list $A(w)$ is independent of $w$, including multiplicities.
\item Some $b\in\D$ satisfies $M(A(b))=C_A$.
\end{enumerate}
For a constant list $L$, fix a norm-one extremizer $u_L$ of
Lemma~\ref{th:moving:fixed}. All the norm-one extremizing inputs
are exactly
\[
 g(z,w)=u_L(z)v(w),\qquad v\in\HH,\quad\|v\|_2=1.
\]
\end{theorem}

\begin{proof}[Proof by determinants of Taylor coefficients]
A constant list gives the third condition by
Theorem~\ref{th:moving:norm}. The kernel test in its proof gives
the first condition from the third. We prove that the first
condition forces constancy. The argument has two main steps.
Equality in the integral bound constrains the Taylor coefficients
of the boundary slices. Determinants of these coefficients then
recover the distinct roots without choosing holomorphic branches.

\emph{Equality on boundary slices.}
Assume the first condition and put $p=2/m$. Write
$g(z,w)=\sum_{j\ge0}g_j(w)z^j$. A star on a scalar Hardy function
denotes its radial boundary values. We use the boundary norm and
uniqueness theorems for $H^q$, $0<q<\infty$
\cite[Chapter~2]{Duren1970}. By Tonelli's theorem,
\[
 \int_\T\sum_{j\ge0}|g_j^*(\xi)|^2\dd\sigma(\xi)
   =\sum_{j\ge0}\|g_j\|_2^2=1 .
\]
Thus $G_\xi(z)=\sum_{j\ge0}g_j^*(\xi)z^j$ belongs to $\HH$ for
almost every $\xi$. It is nonzero almost everywhere because at
least one coefficient function $g_j$ is not identically zero.
Moreover
\[
 \int_\T\|g(\cdot,R\xi)-G_\xi\|_2^2\dd\sigma(\xi)
  =\sum_{j\ge0}\|g_j(R\,\cdot)-g_j^*\|_{L^2(\T)}^2
  \longrightarrow 0\quad(R\uparrow1).
\]
Indeed each summand tends to zero and is at most $4\|g_j\|_2^2$.
Choose radii tending to one along which these integrals are
summable. Tonelli's theorem gives $\HH$ convergence of the slices
for almost every $\xi$ along this one sequence of radii.

The coefficients of $W(z,w)$ are bounded since they are elementary
symmetric functions of $m$ roots in $|z|\le r$. Their radial limits
define a monic polynomial with root list $L_\xi$ for almost every
$\xi$. Continuity of polynomial roots with their multiplicities
gives $A(R\xi)\to L_\xi$ as unordered lists. This follows, for
example, by taking arbitrarily small disjoint circles about the
distinct limiting roots and applying Rouch\'e's theorem. The
convergence in $\HH$ along the selected sequence implies uniform
convergence on $|z|\le r$. Since $E_g\in H^p$, its radial limit
must therefore satisfy
\[
 E_g^*(\xi)=\prod_{a\in L_\xi}G_\xi(a)
 \quad\text{for almost every }\xi .
\]
The Poisson kernels depend uniformly continuously on $(a,\zeta)$
for $|a|\le r$, $\zeta\in\T$, and are bounded away from zero there.
Consequently \eqref{th:moving:fixedformula} is continuous in the
list and $M(L_\xi)\le C_A$. It follows that
\begin{equation}\label{th:moving:sliceeq}
 |E_g^*(\xi)|^p\le M(L_\xi)^p\|G_\xi\|_2^2
                        \le C_A^p\|G_\xi\|_2^2.
\end{equation}
The first and last expressions have the same finite integral
$C_A^p$. Equality holds throughout almost everywhere. In particular
$G_\xi/\|G_\xi\|_2$ is extremal for $L_\xi$ and $G_\xi$ does
not vanish at any listed point.

\emph{A polynomial for the distinct support.}
Let $d$ be the maximum number of distinct points of $A(w)$ in
the open parameter disk. The general scarcity theorem for analytic
multifunctions gives a related description of the generic number of
points \cite[Theorem~3.8, p.~133]{Ave}. Here a finite computation
also identifies the support on the boundary. Put $s_0(w)=m$ and
$s_j(w)=\sum_{a\in A(w)}a^j$ for $j\ge1$. These functions are
bounded and holomorphic by Newton's identities. We use the
finite Hankel factorization and recurrence underlying Prony's
method \cite[author manuscript, \S2, (5)--(8), pp.~3--4]{PT}.
The algebra below permits a zero node, with $0^0=1$.
Form the matrix
$S(w)=[s_{i+j}(w)]_{0\le i,j<d}$. If the distinct points at $w$
are $\alpha_1,\ldots,\alpha_\ell$ of multiplicities
$n_1,\ldots,n_\ell$, then
\[
 S(w)=V\diag(n_1,\ldots,n_\ell)V^t,\qquad
 V_{ij}=\alpha_j^i\quad(0\le i<d,\ 1\le j\le\ell).
\]
For $\ell<d$ the rank is less than $d$. For $\ell=d$ the
Vandermonde determinant is nonzero. Thus $\det S$ is a bounded
holomorphic function which is not identically zero.

Off the discrete zero set of $\det S$, solve the equations
\[
 \sum_{j=0}^{d-1}s_{i+j}(w)Q_j(w)=-s_{i+d}(w),\qquad 0\le i<d.
\]
The monic polynomial $Q(w,z)=z^d+\sum_{j<d}Q_j(w)z^j$ is
$\prod_{j=1}^d(z-\alpha_j)$ there. Indeed this product solves
the equations by summing $n_j\alpha_j^i Q(w,\alpha_j)=0$
over the distinct roots, and the solution is unique. The
coefficients are holomorphic by matrix inversion and bounded
by the root bound. They extend holomorphically across the
exceptional set. At a collision we need only these extended
coefficients, without asserting that the fiber of $Q$ is simple.

Almost everywhere on $\T$ the boundary value of $\det S$ is
nonzero by Hardy uniqueness. A limit of lists with at most $d$
distinct points has at most $d$ distinct points, since disjoint
neighborhoods of distinct limiting points must all be occupied
eventually. The boundary determinant and the same Vandermonde
calculation show that $L_\xi$ has exactly $d$ distinct points
almost everywhere. The boundary equations give
\begin{equation}\label{th:moving:boundaryQ}
 Q^*(\xi,z)=\prod_{j=1}^d(z-\alpha_j),
\end{equation}
where $Q^*$ denotes boundary values of the coefficients and the
$\alpha_j$ now denote the distinct points of $L_\xi$.

\emph{The form of an extremal slice.}
Fix $\xi$ with all these properties. Write $G=G_\xi$ and let
$n_j$ be the multiplicity of $\alpha_j$ in $L_\xi$. The first
equality in \eqref{th:moving:sliceeq} means that $G$ maximizes
\[
 U\longmapsto
 \sum_{j=1}^d n_j\log |U(\alpha_j)|-m\log\|U\|_2
\]
on the open set where the evaluations are nonzero. The stationarity
identity below is the weighted identity of Ortega-Moreno
\cite[published Lemma~3, (1)]{OM} in the complex plank problem.
Indeed, projection to the kernel span preserves all evaluations
and strictly decreases the norm unless $G$ is already in that span.
In this finite-dimensional space take the unit kernels as the
vectors, the weights $t_j^2=n_j/m$ and the maximizing unit vector
$G/\|G\|_2$. We include the calculation to show that every distinct
point contributes a nonzero coefficient. Differentiate
at $G$ in the real direction $v\in\HH$. With inner product linear
in the first argument this gives
\[
 \re\sum_{j=1}^d\frac{n_j v(\alpha_j)}{G(\alpha_j)}
       =m\,\frac{\re\ip{v}{G}}{\|G\|_2^2}.
\]
Replacing $v$ by $iv$ yields equality of the imaginary parts as
well. Using $v(a)=\ip{v}{K_a}$ with $K_a(z)=(1-\bar a z)^{-1}$
we obtain
\[
 G=\sum_{j=1}^d\gamma_j K_{\alpha_j},\qquad
 \gamma_j=\frac{n_j\|G\|_2^2}{m\overline{G(\alpha_j)}}\ne0 .
\]
It follows that
$g_i^*(\xi)=\sum_{j=1}^d\gamma_j\bar\alpha_j^{\,i}$ for $i\ge0$.

\emph{Recovering conjugate powers from analytic determinants.}
The remainder of the rigidity argument uses just the support
polynomial $Q$ and a sequence $g_i\in\HH$ with the boundary moments
above. The weights may depend on $\xi$. Only their nonvanishing
matters. Fix $x\in\C$ and set $f(w)=(-1)^d Q(w,x)\in\Hinf$.
For integers $n\ge0$ define
\begin{equation}\label{th:moving:shifted}
 D_n(w)=\det\left[
 \sum_{\ell=0}^n\binom n\ell(-\bar x)^{n-\ell}
                   g_{i+j+\ell}(w)\right]_{0\le i,j<d}.
\end{equation}
Every entry belongs to $\HH$. H\"older's inequality for products
of $d$ such entries and closure under finite sums give
$D_n\in H^{2/d}$, including when $2/d<1$. For the boundary
matrix at $n=0$, the preceding expansion gives
$\bar V\diag(\gamma_1,\ldots,\gamma_d)\bar V^t$
with $V$ the square Vandermonde matrix of the boundary list's
distinct points. In particular $D_0^*\ne0$ almost everywhere.
For general $n$ the binomial theorem multiplies the $j$th weight
$\gamma_j$ by $(\bar\alpha_j-\bar x)^n$. Taking determinants and
using \eqref{th:moving:boundaryQ} gives
\[
 D_n^*=D_0^*\overline{f^*}^{\,n}
 \quad\text{almost everywhere}.
\]
This identity is independent of the order of the points.

\emph{Constancy.}
For each $n\ge1$, the functions $D_1^n$ and $D_0^{n-1}D_n$
belong to $H^{2/(dn)}$ by H\"older. Their boundary values agree,
so Hardy uniqueness and the boundary norm formula give
\[
 D_1^n=D_0^{n-1}D_n,\qquad
 \|D_n\|_{H^{2/d}}\le\|D_0\|_{H^{2/d}}\|f\|_\infty^n .
\]
For each $w$ with $D_0(w)\ne0$, point evaluation now yields
\[
 \left|\frac{D_1(w)}{D_0(w)}\right|^n
 =\frac{|D_n(w)|}{|D_0(w)|}
 \le (1-|w|^2)^{-d/2}
      \frac{\|D_0\|_{H^{2/d}}}{|D_0(w)|}\,\|f\|_\infty^n .
\]
The boundary identity at $n=1$ alone would allow poles in the
quotient, as the identity $\bar\xi=1/\xi$ on $\T$ illustrates.
Taking $n$th roots and letting $n$ tend to infinity gives the
bound $\|f\|_\infty$ for the quotient. Its isolated singularities
are removable. This bounded analytic function has boundary values
$\overline{f^*}$ because $D_0^*\ne0$ almost everywhere. Both
$f^*$ and its conjugate therefore have vanishing negative Fourier
coefficients, so $f$ is constant. Taking $d+1$ distinct values
of $x$ and interpolating shows that $Q$ is independent of $w$.

Outside the discrete exceptional set the original monic
polynomial $W(\cdot,w)$ now has fixed distinct support and only
finitely many possible multiplicity patterns. By continuity its
coefficient vector lies in the same finite set everywhere.
Connectedness of the disk forces that vector to be constant.

\emph{All extremizers in the constant case.}
If the list is fixed, Lemma~\ref{th:moving:fixed} and
\eqref{th:moving:sliceeq} put $G_\xi$ in the line spanned by
$u_L$ almost everywhere. Write $u_L(z)=\sum_{j\ge0}u_j z^j$
and choose $i$ with $u_i\ne0$. Then $v=g_i/u_i$ belongs to
$\HH$ and $g_j^*=u_j v^*$ for every $j$ almost everywhere.
Hardy uniqueness gives $g_j=u_j v$, hence $g=u_L v$ and
$\|v\|_2=1$. Conversely each such product has norm one and
$E_g(w)=v(w)^m\prod_{a\in L}u_L(a)$. Since $mp=2$, its
$H^p$ norm is $M(L)=C_A$.
\end{proof}

\begin{remark}[A criterion in terms of boundary moments]\label{ap:moving:detargument}
We record the implication that will be used in the extension to
other Hilbert spaces. Suppose a holomorphic family as above has
distinct boundary points $\alpha_1,\ldots,\alpha_d$ almost
everywhere, with repetitions suppressed. If there are functions
$h_i\in\HH$, $i\ge0$, such that on one set of full measure
\[
 h_i^*(\xi)=\sum_{j=1}^d\gamma_j(\xi)\bar\alpha_j^{\,i}
 \quad(i\ge0),\qquad \gamma_j(\xi)\ne0,
\]
then the family is constant, including multiplicities. Indeed the
construction of $Q$ uses only the family. Substitution of $h_i$
for $g_i$ in \eqref{th:moving:shifted} gives the same determinants
with nonzero initial boundary determinant. The constancy argument
then applies verbatim. There is no assumption here that the
functions $h_i$ come from a maximizing input.
\end{remark}

The scalar step has a classical antecedent. Gamelin
\cite[Theorem~1(ii), p.~98, and p.~101]{Gam} relates weak-star
maximality to the following condition. If $h\in L^\infty(\T)$,
$F\ne0$ and $Fh^n\in H^1$ for every $n\ge0$, then
$h\in\Hinf$, identifying Hardy functions with their boundary
values. In our setting $h=\overline{f^*}$. To pass from
$H^{2/d}$ to this condition, choose a bounded outer function $v$
with $|v^*|=(1+|D_0^*|)^{-1}$. Its logarithmic modulus is
integrable since $D_0\in H^{2/d}$. Each $vD_n$ lies in $H^{2/d}$
and has essentially bounded boundary values, hence is bounded by
Hardy factorization \cite[Chapter~2]{Duren1970}. Thus $F=vD_0$
is nonzero and $Fh^n$ is the boundary function of $vD_n$.

For completeness, in this case
\[
 \mathcal V=\{a\in\HH:a h^n\in\HH\text{ for every } n\ge0\}
\]
is closed because each multiplier $h^n$ is bounded on $L^2(\T)$.
It contains $F$ and is shift invariant. Beurling's theorem
\cite[preprint, Theorem~2.20]{Gar} gives $\mathcal V=\theta\HH$
for an inner function $\theta$. Since $h\mathcal V\subseteq
\mathcal V$, we can cancel $\theta$ in $h\theta\in\theta\HH$
almost everywhere. Hence $h\in\HH\cap L^\infty=\Hinf$, as required.
This gives a second justification of the scalar step, also when
$2/d<1$.

\paragraph{An interior maximum.}
It is instructive to deduce the second condition directly from
the third. For such a $b$ let $u$ maximize the product for $A(b)$.
The holomorphic function $\prod_{a\in A(w)}u(a)$ has modulus
bounded by $C_A$ and has this modulus at $b$. It is constant by
the maximum principle. Hence $u$ is extremal for every list.
By Lemma~\ref{th:moving:fixed} we have $q_{A(w)}=|u^*|^2$ almost
everywhere for each $w$. Thus
\[
 \frac1m\sum_{a\in A(w)}a^k
     =\int_\T\zeta^k q_{A(w)}(\zeta)\dd\sigma(\zeta),
       \qquad 1\le k\le m,
\]
is independent of $w$. Newton's identities give constancy with
multiplicities. What requires proof in the first condition is
that a single global maximizer precludes a supremum reached only
at the boundary.

\subsubsection{A second proof using the backward shift}
\label{th:moving:shiftsec}

The second proof reads the distinct roots from the eigenvalues
of a finite-dimensional restriction of the backward shift. In the
parameter variable this restriction has an analytic matrix
representation. In the root variable the eigenvalues are conjugates
of the roots. These two descriptions force the coefficients of
the support polynomial to be constant.

\begin{proof}[Second proof of Theorem~\ref{th:moving:attain}]
The implications from the second condition to the third and from
the third to the first, and the classification for a fixed list,
are as in the first proof. Suppose the first condition holds.
We use its boundary consequences \eqref{th:moving:sliceeq}
and \eqref{th:moving:boundaryQ} and the stationarity formula
\[
  G_\xi=\sum_{j=1}^d\gamma_j K_{\alpha_j},\qquad \gamma_j\ne0 .
\]
Thus for almost every $\xi$, the $\alpha_j$ are the distinct
roots of $Q^*(\xi,\cdot)$. We replace the shifted determinants
\eqref{th:moving:shifted} by an invariant subspace argument.

Identify $H^2(\D^2)$ with $H^2(\D;\HH)$ in the parameter $w$.
Write $T=S_z^*$ for the backward shift
$u(z)\mapsto (u(z)-u(0))/z$ acting in the first variable,
and $S_w$ for multiplication by $w$. Form
\[
 \mathcal M=\overline{\operatorname{span}}\{w^nT^kg:n,k\ge0\},
 \qquad F=\mathcal M\ominus w\mathcal M .
\]
The two operators commute and preserve $\mathcal M$.
The restriction of $S_w$ is a pure isometry, since
$\bigcap_{n\ge0}w^n\mathcal M=\{0\}$ by Taylor expansion.
Iterating $\mathcal M=F\oplus w\mathcal M$ gives
$\mathcal M=\bigoplus_{n\ge0}w^nF$. Indeed any vector in $\mathcal M$
orthogonal to all $w^nF$ belongs to that intersection. This is the setting
of the shift commutant theorem, for which see
Maji, Mundayadan, Sarkar and Sankar
\cite[Theorem~2.1, p.~450]{Maji}. We construct the matrix on the
boundary explicitly.

\emph{The boundary span.}
Take an orthonormal basis $(e_j)$ of $F$, at most countable by
separability. Its boundary values $e_j^*(\xi)$ belong to $\HH$
in the $z$ variable. They form an orthonormal system there for
almost every $\xi$. Indeed, the scalar functions
$\ip{e_j^*(\xi)}{e_i^*(\xi)}$ belong to $L^1(\T)$.
All their Fourier coefficients are determined by
\[
 \int_\T \xi^{n-k}\ip{e_j^*(\xi)}{e_i^*(\xi)}\dd\sigma(\xi)
      =\ip{w^n e_j}{w^k e_i}=\delta_{nk}\delta_{ij}
      \qquad(n,k\ge0).
\]
Fourier uniqueness gives the assertion.

For almost every $\xi$ one has
\[
 \overline{\operatorname{span}}\{e_j^*(\xi):j\}
 =\overline{\operatorname{span}}\{T^kG_\xi:k\ge0\}
 =\operatorname{span}\{K_{\alpha_1},\ldots,K_{\alpha_d}\}.
\]
For the first equality approximate each $e_j$ by finite sums of
generators of $\mathcal M$. Conversely approximate each $T^kg$
by finite sums of $w^ne_j$. In both directions convergence in the
bidisk norm gives convergence in $L^2(\T;\HH)$ on the boundary.
For each approximation sequence a subsequence converges in
$\HH$ almost everywhere, and countability permits a common
exceptional null set. For the second equality use
$TK_\alpha=\bar\alpha K_\alpha$. The vectors $T^kG_\xi$ for
$0\le k<d$ recover all $d$ kernels by inversion of the Vandermonde
matrix on the distinct $\bar\alpha_j$, since all $\gamma_j$ are
nonzero. The kernels are independent by polynomial interpolation.
It follows in particular that $\dim F=d$.

\emph{The characteristic polynomial.}
With respect to this boundary basis the restriction of $T$ to
the displayed span has matrix
\[
 U_{ij}(\xi)=\ip{Te_j^*(\xi)}{e_i^*(\xi)},\qquad 1\le i,j\le d.
\]
The entries are bounded by one. For each integer $n\ge1$ their
Fourier coefficients of index $-n$ are
\[
 \int_\T \xi^n U_{ij}(\xi)\dd\sigma(\xi)
    =\ip{w^nTe_j}{e_i}=0,
\]
because $Te_j\in\mathcal M$ and $e_i\perp w\mathcal M$.
Thus their Poisson extensions are bounded analytic functions of
$w$. The characteristic coefficients of $U$ are consequently
boundary values of bounded analytic functions. But in the kernel
basis the same restriction is diagonal with entries
$\bar\alpha_1,\ldots,\bar\alpha_d$. Therefore
\[
 \det(t\,\mathrm{Id}_d-U(\xi))
   =\prod_{j=1}^d(t-\bar\alpha_j)
   =t^d+\sum_{j=0}^{d-1}\overline{Q_j^*(\xi)}\,t^j .
\]
Each $Q_j^*$ and its conjugate now have no negative Fourier
coefficients. The $Q_j$ are constant. As in the first proof,
the coefficients of $W$ can then take only finitely many values
off the exceptional set, and by continuity on the entire disk.
Connectedness makes the multiset constant.
\end{proof}

This subspace is invariant under a forward shift in one
coordinate and a backward shift in the other. Such mixed invariant
subspaces have been studied, for example, under a rank-one
commutator hypothesis by Izuchi and Izuchi \cite{II} and under
double commutation of compressed coordinates by Maji and Sankar
\cite[preprint, Theorem~4.6]{MS}. We use neither additional
hypothesis. Equality of the product bound supplies the finite
boundary span and determines its spectrum.

\begin{example}[Constant boundary optima without a maximizing input]\label{ap:moving:boundaryopt}
Let $W(z,w)=z^m-\psi(w)$ with $\|\psi\|_\infty<1$.
As in Example~\ref{th:moving:branched},
$q_{A(w)}(\zeta)=P_{\psi(w)}(\zeta^m)$. The unit outer
extremizer is $k_{\psi(w)}(z^m)$ up to phase, since it is a
holomorphic unit on the closed disk with that squared modulus.
It follows that $M(A(w))=(1-|\psi(w)|^2)^{-m/2}$.
For a global maximizer, \eqref{th:moving:sliceeq} and the same
fixed-list description with $\psi^*(\xi)$ force all coefficients
of $z^j$ with $m\nmid j$ to vanish almost everywhere on the
parameter circle. By Hardy uniqueness they vanish identically.
Hence $g(z,w)=h(z^m,w)$ with $\|h\|_2=\|g\|_2$ and
$E_g=(R_\psi h)^m$. The one-graph argument already excludes
attainment here for nonconstant $\psi$.

In particular, for $\psi(w)=r^m w$, $0<r<1$, every boundary
list has maximum $(1-r^{2m})^{-m/2}=C_A$. Kernel tests with
$|b|\to1$ approach this bound, but no unit input attains it.
For the repeated constant root at the same radius,
Theorem~\ref{th:moving:attain} describes every input attaining
the same bound for $m=1$ and a strictly larger bound for $m>1$.
\end{example}

\subsubsection{Rigidity in holomorphic reproducing kernel Hilbert spaces}
\label{th:moving:rkhssec}

In the root variable the Hardy norm served two purposes. It
gave an explicit value of $M(L)$ and a unique maximizing line.
The proof of constancy used only analytic functions in the
parameter whose boundary values recover moments of the conjugate
roots. We now construct those functions from evaluation kernels.
The parameter variable retains its Hardy norm throughout.

Let $X$ be a complex Hilbert space of holomorphic functions on
$\D$ in which each point evaluation is continuous. Its reproducing
kernel at $a$ is the unique vector $K_a^X$ such that
$u(a)=\ip{u}{K_a^X}_X$, with the inner product linear in its
first argument. The space $H^2(\D;X)$ consists of the series
$G(w)=\sum_{n\ge0}x_nw^n$ with squared norm
$\sum_{n\ge0}\|x_n\|_X^2<\infty$. Write
$g(z,w)=G(w)(z)$ and define
\[
 E_G(w)=\prod_{a\in A(w)}G(w)(a),\qquad
 M_X(L)=\sup_{\|u\|_X\le1}\prod_{a\in L}|u(a)|,\qquad
 C_{A,X}=\sup_{\|G\|_{H^2(\D;X)}\le1}\|E_G\|_{H^{2/m}} .
\]
Fix $0<r<1$. On the closed disk $\overline{D}_r=\{z:|z|\le r\}$
denote the uniform
closure of the restrictions $X|_{\overline{D}_r}$ in $C(\overline{D}_r)$ by $X_r$.
Thus $u\in X_r$ means that functions in $X$ approximate $u$
uniformly on $\overline{D}_r$. Their norms in $X$ may be unbounded.

For an integer $q\ge m$ and $0\in R\subseteq\{0,\ldots,q-1\}$
write $\omega=e^{2\pi i/q}$ and put
\[
 F_R=(\omega^{-j\ell})_{j\in R,\,0\le\ell<q},\qquad
 (\mathcal A_R):\quad z^{qk+j}\in X_r\quad(k\ge0,\ j\in R).
\]
We ask whether these tests separate roots whose $q$th powers
coincide. The Fourier matrix $F_R$ describes the finite part of
this question. We will use the approximation and Fourier conditions
only to deduce rigidity. Neither enters the norm identity or the
description of equality for a fixed list. In particular, if $|R|=m$, independence of any $m$
columns is the usual \emph{full spark} condition.

\begin{theorem}[Norm and rigidity for moving lists in a holomorphic Hilbert space]
\label{th:moving:rkhs}
Let $A(w)$ be a holomorphic family of multisets of size $m\ge1$
in $\overline{D}_r$. For every holomorphic reproducing kernel Hilbert space
$X$ on $\D$ the optimal bound is
\begin{equation}\label{th:moving:rkhsnorm}
 C_{A,X}=\sup_{b\in\D}M_X(A(b))<\infty .
\end{equation}
For a constant list $L$ with $M_X(L)>0$, a unit $G$ is extremal
if and only if $G^*(\xi)/\|G^*(\xi)\|_X$ maximizes the fixed-list
product almost everywhere. Here $G^*$ denotes the $L^2(\T;X)$
boundary function. If all unit maximizers for $L$ are unimodular
multiples of $u_L$, then the unit extremizers are precisely the
tensors $G(w)=v(w)u_L$ with $\|v\|_{\HH}=1$.

Suppose in addition that $(\mathcal A_R)$ holds for some $q,R$
as above and that every set of at most $m$ columns of $F_R$ is
linearly independent. In particular, one may take
$R=\{0,\ldots,m-1\}$. Then $C_{A,X}>0$ and the following assertions
are equivalent.

\begin{enumerate}
\item Some unit $G\in H^2(\D;X)$ attains $C_{A,X}$.
\item The multiset $A(w)$ is independent of $w$, including multiplicities.
\item Some $b\in\D$ satisfies $M_X(A(b))=C_{A,X}$.
\end{enumerate}
\end{theorem}

For $q=m$ this asks for all monomials. For $q>m$ it permits
arbitrarily long gaps as $q$ increases. Two steps connect finite
sampling with the analytic assertion. Equality controls the
coefficients in the kernel expansion of a boundary slice, allowing
uniform approximation in the root variable. A single analytic
sequence then detects all the distinct powered roots almost
everywhere, even when individual progressions lose some roots.

\begin{proof}
\emph{Evaluation and holomorphy.}
For each $0<t<1$ the evaluation functionals on $\overline{D}_t$ are pointwise
bounded since each $u\in X$ is continuous there. Uniform boundedness
gives $B_t=\sup_{a\in \overline{D}_t}\|K_a^X\|_X<\infty$.
For $t<s<1$, Cauchy's estimate gives
\[
 \sup_{a\in \overline{D}_t}|u'(a)|\le \frac{B_s}{s-t}\|u\|_X,\qquad
 \|K_a^X-K_b^X\|_X\le\frac{B_s}{s-t}|a-b|
             \quad(a,b\in \overline{D}_t).
\]
In particular $X$-norm convergence implies uniform convergence on
compact subsets. For $G(w)=\sum_{n\ge0}x_n w^n$ the series
$\sum_n x_n(z)w^n$ converges locally uniformly on the bidisk
by Cauchy--Schwarz and the bounds $B_t$. Thus $g$ is jointly
holomorphic and \eqref{th:moving:product} defines a holomorphic
$E_G$ also at collisions.

\emph{The two suprema.}
For any list of length $m$ in $\overline{D}_r$ we have $M_X(L)\le B_r^m$.
Projection onto
$\operatorname{span}\{K_a^X:a\in L\}$ preserves the evaluations.
The unit ball of this finite-dimensional space is compact, so the
supremum is reached. If it is positive, homogeneity forces every
maximizer to have norm one.
For two enumerated lists in $\overline{D}_r$, telescoping their products gives
\[
 |M_X(L)-M_X(L')|
 \le B_r^{m-1}\sum_{j=1}^m\|K_{a_j}^X-K_{a'_j}^X\|_X .
\]
Indeed the bound holds for the difference of the absolute products
at each unit $u$, hence for their suprema. This proves continuity
on unordered lists.

Put $p=2/m$ and $C=\sup_{b\in\D}M_X(A(b))$. One has
$|E_G(w)|^p\le C^p\|G(w)\|_X^2$. Integrating on circles and using
the coefficient-ball estimate of Remark~\ref{ap:moving:homogeneous}
gives $C_{A,X}\le C$. For each $b$ choose a maximizer
$u_b$ in the unit ball for $A(b)$. The input $G(w)=k_b(w)u_b$
has norm at most one and satisfies
\[
 (1-|b|^2)^{1/p}|E_G(b)|=M_X(A(b)).
\]
The point evaluation estimate in the proof of
Theorem~\ref{th:moving:norm} proves \eqref{th:moving:rkhsnorm}.

\emph{Boundary equality without approximation.}
Let $G$ be any unit input. Its partial sums
$\sum_{n=0}^N x_n\xi^n$ converge in $L^2(\T;X)$ to a boundary
function $G^*$ of norm one by orthogonality. Moreover
\[
 \int_\T\|G(\rho\xi)-G^*(\xi)\|_X^2\dd\sigma(\xi)
      =\sum_{n\ge0}(1-\rho^n)^2\|x_n\|_X^2\longrightarrow0\quad(\rho\uparrow1).
\]
Choose radii tending to one along which these integrals are
summable. Along them the slices converge in $X$ almost everywhere.
For any $v\in X$ the scalar function $\ip{G(\cdot)}{v}_X$
belongs to $\HH$ and has boundary values $\ip{G^*}{v}_X$.
Choosing a nonzero coefficient $x_n$ as $v$ gives a nonzero
scalar function, so $G^*(\xi)\ne0$ almost everywhere by Hardy
uniqueness. This argument requires no density of polynomials
in the norm of $X$.

The limiting lists $L_\xi$ and their support polynomial $Q^*$
from the first proof of Theorem~\ref{th:moving:attain} depend
only on $W$. Uniform convergence on $\overline{D}_r$ along the chosen radii
and convergence of the lists give
$E_G^*(\xi)=\prod_{a\in L_\xi}G^*(\xi)(a)$ almost everywhere.
By continuity $M_X(L_\xi)\le C$, so
\[
 |E_G^*(\xi)|^p\le M_X(L_\xi)^p\|G^*(\xi)\|_X^2
             \le C^p\|G^*(\xi)\|_X^2 .
\]
The right side integrates to $C^p$. Thus attainment is equivalent
to equality throughout almost everywhere. For a fixed list this
is the asserted slice condition. If the unit maximizers lie in
one line, set $v(w)=\ip{G(w)}{u_L}_X$. The boundary function of
$G-vu_L$ vanishes, so Parseval gives $G=vu_L$ and $\|v\|_2=1$.
Conversely each such tensor realizes equality.

\emph{Positivity and stationarity.}
Now impose the approximation hypothesis. Approximate $1$ within
$1/2$ on $\overline{D}_r$ by one element of $X$. After normalization this
gives a positive lower bound for $M_X(L)$ uniform over the lists.
In particular $C>0$. If the third condition holds, the preceding
kernel test at that $b$ is a unit maximizer, giving the first
condition. The second condition implies the third.

Suppose the first condition holds. At almost every boundary
point write $Y=G^*(\xi)$ and let $\alpha_1,\ldots,\alpha_d$
be the distinct points of $L_\xi$, of multiplicities $n_j$.
The support calculation leading to \eqref{th:moving:boundaryQ}
shows that $d$ is constant almost everywhere. We have
$\prod_{a\in L_\xi}|Y(a)|=C\|Y\|_X^m>0$. Differentiating
$\sum_j n_j\log|Y(\alpha_j)|-m\log\|Y\|_X$ in the directions
$u$ and $iu$ gives
\[
 \sum_j\frac{n_j u(\alpha_j)}{Y(\alpha_j)}
   =m\,\frac{\ip{u}{Y}_X}{\|Y\|_X^2}\qquad(u\in X).
\]
This is again the weighted stationarity identity
\cite[published Lemma~3, (1)]{OM}, applied in the span of
the normalized evaluation kernels with weights $n_j/m$.
Equivalently,
\[
 Y=\sum_{j=1}^d\gamma_j K_{\alpha_j}^X,\qquad
 \gamma_j=\frac{n_j\|Y\|_X^2}{m\overline{Y(\alpha_j)}}\ne0 .
\]
Fixing one occurrence of $\alpha_j$, bound the other $m-1$
factors by $B_r\|Y\|_X$. This gives
\[
 |Y(\alpha_j)|\ge\frac{C\|Y\|_X}{B_r^{m-1}},\qquad
 \sum_j|\gamma_j|\le\frac{B_r^{m-1}}{C}\|Y\|_X .
\]

\emph{Analytic moments from uniform approximation.}
Whenever $z^k\in X_r$, we claim that there is $h_k\in\HH$ with
\begin{equation}\label{th:moving:rkhsmoments}
 h_k^*(\xi)=\sum_{j=1}^d\gamma_j\bar\alpha_j^{\,k},\qquad
 \|h_k\|_2\le (B_r^{m-1}/C)r^k .
\end{equation}
If $z^k\in X$, take $h_k(w)=\ip{G(w)}{z^k}_X$ directly.
These pairings need not be Taylor coefficients in $z$.
In general choose $u_{k,l}\in X$ tending to $z^k$ uniformly
on $\overline{D}_r$. By the reproducing property,
\[
 \left|\ip{Y}{u_{k,l}}_X-\sum_{j=1}^d\gamma_j\bar\alpha_j^{\,k}\right|
 \le \frac{B_r^{m-1}}{C}\|Y\|_X
          \sup_{z\in \overline{D}_r}|u_{k,l}(z)-z^k| .
\]
The sum is unchanged by reordering and is measurable as the
pointwise limit of the pairings. The bound gives convergence in
$L^2(\T)$. The pairings on the left are boundary values of
$\ip{G(w)}{u_{k,l}}_X\in\HH$. Since the Hardy boundary subspace
is closed, the limiting sum is the boundary function of some
$h_k\in\HH$, as required in \eqref{th:moving:rkhsmoments}.
This step uses no bound on $\|u_{k,l}\|_X$.

The norm bound follows from the estimate on $\sum_j|\gamma_j|$.
When all powers are available the moment implication following
Theorem~\ref{th:moving:attain} proves constancy immediately.
Indeed the $h_k$ even define a bidisk Hardy function
$\sum_k h_k(w)z^k$ by the geometric norm bound. The argument
uses only its moments and requires no extremality of this new
function.

\emph{Recovering the list from the prescribed progressions.}
For the general case form the multiset
\[
             A^{[q]}(w)=\{a^q:a\in A(w)\},
\]
retaining all repetitions. Its power sums of order $k$ are
$s_{qk}(w)$ in the notation of the first proof of
Theorem~\ref{th:moving:attain}. Newton's identities give a
holomorphic monic polynomial for this list. Its roots are in
$\overline{D}_{r^q}$, and the limiting list consists of the $q$th powers
of the limiting roots. Let $d'$ be the maximum number of distinct
points of $A^{[q]}(w)$ in the disk. By the same support argument
as in \eqref{th:moving:boundaryQ}, there are exactly $d'$ distinct
powered points almost everywhere on $\T$.

Different roots can have the same $q$th power. Their weights
in $h_{qk}^*$ may cancel. To distinguish them, combine the
tested progressions using a real number $t$ independent of $w$.
For $k\ge0$ put
\[
 H_{t,k}=\sum_{j\in R}t^j h_{qk+j}\in\HH .
\]
Work on a common set of full measure where the radial limits in
\eqref{th:moving:rkhsmoments} hold for all the indicated indices
and both support counts are as above. This is possible since
there are countably many indices. For each distinct powered
point $\beta$ let $I_\beta=\{i:\alpha_i^q=\beta\}$. Then
\[
 H_{t,k}^*=\sum_\beta\Gamma_\beta(t)\bar\beta^k,\qquad
 \Gamma_\beta(t)=
       \sum_{j\in R}t^j\sum_{i\in I_\beta}\gamma_i\bar\alpha_i^{\,j}.
\]
For $\beta\ne0$, write $\alpha_i=a\omega^{\ell_i}$ for
$i\in I_\beta$, where $a^q=\beta$. The vector of coefficients
of $t^j$, $j\in R$, is
\[
 \diag(\bar a^j)_{j\in R}
 ( \omega^{-j\ell_i} )_{j\in R,\,i\in I_\beta}
 ( \gamma_i )_{i\in I_\beta}.
\]
It is nonzero by column independence, since the $\ell_i$ are
distinct modulo $q$ and each $\gamma_i$ is nonzero. A group at
zero consists of one distinct point, detected by $j=0$. Thus no
$\Gamma_\beta$ vanishes identically. For the first $m$ classes
and a group of size $s$, the rows $0,\ldots,s-1$ already give
a square Vandermonde matrix at the distinct $\bar\alpha_i$.

The loss of information on taking every $q$th sample occurs in
decimated Prony systems \cite[preprint, Remark~2.12]{Bat}.
Cuyt and Lee \cite[\S4, (16) and Lemma~4]{CL} use shifted samples
to resolve cancellation. Their Lemma~4 on p.~1075 prints the
inclusive range $0,\ldots,s$ in the notation above. The square
system just used explains why $s$ shifts suffice.

It remains to make one choice of $t$ work almost everywhere.
Fix one point $\xi_0$ of the common set above. At that point
choose $t$ outside the finite union of the real zero sets of the
$\Gamma_\beta$. Keep this $t$ fixed and form
\[
 \Delta_t(w)=\det[H_{t,i+j}(w)]_{0\le i,j<d'}\in H^{2/d'}.
\]
Membership follows by H\"older as in \eqref{th:moving:shifted}.
On the common set let $V$ be the square matrix with entries
$V_{i,\beta}=\bar\beta^i$, $0\le i<d'$, over the distinct $\beta$.
Factoring the boundary matrix as
$V\diag(\Gamma_\beta(t))V^{\mathsf T}$ gives
\[
             \Delta_t^*=(\det V)^2\prod_\beta\Gamma_\beta(t).
\]
In particular the actual radial limit at $\xi_0$ is nonzero,
so $\Delta_t$ is not identically zero. Hardy uniqueness gives
$\Delta_t^*\ne0$ almost everywhere. The factorization now shows
that every group has nonzero weight almost everywhere for this
single choice of $t$.

The functions $H_{t,k}$ therefore meet the moment condition
of Remark~\ref{ap:moving:detargument} for $A^{[q]}$.
It follows that the powered multiset is constant. The original
roots can take values only among the finitely many $q$th roots
of these fixed points. The coefficient vector of $W(\cdot,w)$
is continuous on the connected disk and ranges in a finite set.
It too is constant, proving the second assertion.
\end{proof}

\paragraph{Choosing the residue classes.}
A progression of $m$ rows with step coprime to $q$ works when it
includes zero. Indeed, after removing nonzero column factors the
matrix on any $m$ columns is Vandermonde at distinct powers of
$\omega$. Two useful classical results concern sets of exactly
$m$ rows. For prime $q$ every choice gives full spark by
Chebotarev's theorem. For prime-power $q$ this holds precisely
when, for each divisor of $q$, the counts of selected indices
in the residue classes modulo that divisor differ by at most one.
See Osgood, Siripuram and Wu
\cite[preprint, Proposition~7 and Theorems~3--4]{OSW}
and Alexeev, Cahill and Mixon
\cite[preprint, Theorems~4, 6 and 9]{ACM}. These facts concern
Fourier rank. Below we examine the separate question of necessity
for analytic rigidity.

\begin{remark}[A family-dependent condition on the progressions]\label{ap:moving:fewer}
In Theorem~\ref{th:moving:rkhs} one may weaken the column
condition. It suffices that on a boundary set of positive measure
all the groups $I_\beta$ with $\beta\ne0$ have independent columns
within each group. Indeed, for a unit extremizer the approximation
hypothesis already gives \eqref{th:moving:rkhsmoments}. Choose a
point of the indicated set where the support counts are generic
and all the countably many moment identities hold for actual
radial limits. Such points exist because the latter conditions
hold almost everywhere. At this point column independence makes
each $\Gamma_\beta$ for $\beta\ne0$ a nonzero polynomial.
The row $j=0$ handles a possible group at zero. Choosing $t$
there gives a nonzero $\Delta_t$ as in the proof, and its
boundary nonvanishing almost everywhere completes that argument.
If at most $s$ distinct limiting roots have any given $q$th power
almost everywhere, the first $s$ classes suffice since the first
$|I_\beta|$ rows on each group form a Vandermonde matrix. In particular, if
taking $q$th powers is injective on the distinct boundary points
almost everywhere, the single progression $z^{qk}$ suffices.
\end{remark}

\begin{example}[Spaces satisfying the approximation condition]\label{ap:moving:approximations}
The theorem applies to the Bergman space of the disk
with normalized area measure. Polynomials belong to that space
and the submean inequality bounds evaluations on compact subdisks.
The approximation hypothesis also permits spaces without constants.
Take $X=(1-z)\HH$ with $\|(1-z)u\|_X=\|u\|_2$. Here $1\notin X$
since $(1-z)^{-1}\notin\HH$, but
$(1-z)z^k\sum_{j=0}^N z^j=z^k(1-z^{N+1})$ tends uniformly to
$z^k$ on $\overline{D}_r$.

For $q>m$ consider instead the closed span in $\HH$ of
$\{z^{qk+j}:k\ge0,\ 0\le j<m\}$. This space satisfies the
hypothesis but every element has zero Taylor coefficient of
order $m$. That coefficient is continuous for uniform convergence
on $\overline{D}_r$ by Cauchy's formula, so even the uniform closure misses
$z^m$. Thus the condition is strictly weaker than approximation
of all monomials.
\end{example}

For comparison, a radial kernel restricted to a circle of positive
radius is strictly positive definite on \emph{all} finite
configurations of distinct points exactly when its Fourier support
meets every residue class modulo every positive integer. This is
the circle case of Emonds and F\"uhr
\cite[preprint, Theorems~1.1 and~2.2]{EF}. The span just considered
misses a whole class, yet has rigidity at size $m$. In the other
direction, interpolation at every $m$ distinct points alone will
fail to give rigidity in Example~\ref{th:moving:onefewer}.

The next two examples separate two possible failures. The
first concerns constancy of the list. The second concerns
uniqueness of the maximizing line for a list already fixed.

\begin{example}[Point separation alone does not give rigidity]
\label{th:moving:finiteX}
The polynomial below is exactly the basis vector $e_N$ in
Izuchi and Yang \cite[Example~1, p.~446]{IY} with their parameter
$a=r>0$. They use it in the quotient module for the graph $z=rw$.
Here it attains the restriction norm after truncation in $z$.

Let $X$ consist of the polynomials of degree at most $N\ge1$
with their $\HH$ norm. This space separates points. For the
single moving root $a(w)=rw$, $0<r<1$, put
$S=\sum_{j=0}^N r^{2j}$. The evaluation norm at $rw$ is
$(\sum_{j=0}^N r^{2j}|w|^{2j})^{1/2}<\sqrt S$ in the open disk
by the coefficient inner product. Thus integrating on parameter
circles bounds $C_{A,X}$ by $\sqrt S$. Yet the input
\[
 G(w)(z)=S^{-1/2}\sum_{j=0}^N r^j z^j w^{N-j}
\]
has squared norm $S^{-1}\sum_{j=0}^N r^{2j}=1$ and
$E_G(w)=\sqrt S\,w^N$. It attains the bound for a nonconstant
family. No fixed finite collection of initial monomials suffices
for the general assertion.

The reversal of the powers of $w$ has a simple explanation. For
the polynomial row $P(w)=(1,rw,\ldots,r^Nw^N)/\sqrt S$ the column
$U(w)=w^NP(1/\bar w)^*$, continued across zero, is precisely the
coefficient vector of $G(w)$. Here the star on a matrix is its
conjugate transpose. Thus $P(w)U(w)=w^N$. Compare the reflection
in Alpay, Jorgensen and Lewkowicz
\cite[preprint, \S1.2, (1.3) and following display]{AJL}
and the unit sphere criterion in D'Angelo, Huo and Xiao
\cite[preprint, Proposition~4.1]{DHA}.
\end{example}

\begin{example}[A fixed list with an extremizer that is not a tensor]
\label{th:moving:nonunique}
On the functions $u(z)=\sum_{n\ge0}u_nz^n$ in $\HH$ use the
equivalent Hilbert norm
\[
 \|u\|_X^2=|u_0|^2+\tfrac13\sum_{n\ge1}|u_n|^2 .
\]
This is a weighted Hardy norm in the convention of
Le \cite[preprint, pp.~1--2]{Le}. Equivalently,
$\|u\|_X^2=(\|u\|_2^2+2|u(0)|^2)/3$. For a related point
mass perturbation producing kernel zeros in a Bergman space,
see Zeytuncu \cite[preprint, remark after (2.3)]{Zey}.
The coefficient inner product gives
$K_b^X(z)=1+3\sum_{n\ge1}\bar b^n z^n=(1+2\bar b z)/(1-\bar b z)$.
For $a=1/\sqrt2$ and $L=(a,-a)$ the kernels at $\pm a$
are orthogonal and have squared norm four. Thus
$e_\pm=K_{\pm a}^X/2$ are orthonormal. Every unit $u$ satisfies
\[
 |u(a)u(-a)|=4|\ip{u}{e_+}_X\ip{u}{e_-}_X|
     \le 2\big(|\ip{u}{e_+}_X|^2+|\ip{u}{e_-}_X|^2\big)\le2 .
\]
Equality holds exactly for the vectors
$(\lambda e_++\mu e_-)/\sqrt2$ with $|\lambda|=|\mu|=1$.
The freedom of the two phases is the orthogonal equality case
of Buzano's inequality. See Gavrea
\cite[p.~281, Theorem~2.1 and Corollary~2.2 on p.~285]{Gav},
who credits Fujii and Kubo for the earlier equality statement.
Now $G(w)=(e_++we_-)/\sqrt2$ has norm one in $H^2(\D;X)$
and $E_G(w)=2w$, of $H^1$ norm two. Its two Taylor vectors
are independent, so it cannot have the form $v(w)u$ for a
fixed $u\in X$. Thus the rigidity of the list persists under
this change of norm, while the classification by a single
maximizing line in Theorem~\ref{th:moving:attain} need not.
\end{example}

\subsubsection{The number of powers and the role of interpolation}
\label{th:moving:powersec}

Can one choose fewer than $m$ progressions in
Theorem~\ref{th:moving:rkhs} if one also requires all polynomials
up to a prescribed degree? There is no such reduction valid
for every modulus $q>m$.
When $m$ divides $q$, the vertices of a regular $m$-gon centred
at zero have the same $q$th power. A missing residue modulo $m$
then leaves one Fourier mode on the polygon uncontrolled by the
progressions. We use that mode to construct a single extremizer
for a moving polygon.

\begin{example}[A missing residue class and finitely many extra powers]
\label{th:moving:onefewer}
Let $m\ge2$ and let $q>m$ be a multiple of $m$. Let
$R_0\subseteq\{0,\ldots,q-1\}$ be any set whose reduction
modulo $m$ misses some $h\in\{0,\ldots,m-1\}$. This includes
every choice of fewer than $m$ classes, and $R_0$ need not
contain zero. Fix any finite set $F$ of nonnegative integers
and $0<r<1$. There is an infinite-dimensional holomorphic
reproducing kernel Hilbert space $X$ containing $1$, $z$ and all
the monomials
\[
 z^{qk+j}\quad(k\ge0,\ j\in R_0),\qquad z^d\quad(d\in F)
\]
for which the nonconstant family of roots of
\[
                      W(z,w)=z^m-r^mw
\]
attains $C_{A,X}$ at a unit input even though
$M_X(A(w))<C_{A,X}$ throughout $\D$.
\end{example}

\begin{proof}
Choose an integer $N\ge0$ so that $h+mk\in F$ with $k\ge0$
implies $k\le N$. Require also $N\ge1$ if $h=0$. Put
\[
 S=\sum_{k=0}^N r^{2mk},\qquad
 \lambda>\frac{1}{r^{2h}S(1-r^{2m})}.
\]
Write $J=\{0,\ldots,m-1\}\setminus\{h\}$. Define $X$ by
\begin{align*}
 u(z)&=z^h p(z^m)+\sum_{j\in J}z^j f_j(z^m),
       \qquad \deg p\le N,\quad f_j\in\HH,\\
 \|u\|_X^2&=\|p\|_2^2+\lambda\sum_{j\in J}\|f_j\|_2^2 ,
\end{align*}
where $p$ is a polynomial with its Hardy norm.
The Taylor supports are disjoint, so the representation is unique.
The Hilbert direct sum is complete, and
$|f(z^m)|\le(1-|z|^{2m})^{-1/2}\|f\|_2$ on each summand gives
continuous point evaluations. The space contains all degrees
from $0$ to $m-1$, so it separates points and even interpolates
on any $m$ distinct points. Since $m\mid q$, each tested degree
$qk+j$ reduces modulo $m$ to a member of $J$. The choice of $N$
supplies every extra degree in $F$ that reduces to $h$.
Conversely, the coefficient of degree $h+mk$ vanishes for
$k>N$ on all of $X$, hence on $X_r$ by Cauchy's formula on
$|z|=r$. Uniform approximation cannot restore the omitted tail.

For $w\ne0$, put $\rho=r|w|^{1/m}$ and write the roots as
$\alpha\omega^\ell$, $0\le\ell<m$, where $\alpha^m=r^mw$ and
$\omega=\exp(2\pi i/m)$. The functions $p$ and $f_j$ are all
evaluated at the same point $r^mw$. In the mean square the
cross terms vanish by $\sum_{\ell=0}^{m-1}\omega^{\ell(j-k)}=0$
for distinct $j,k\in\{0,\ldots,m-1\}$. The identity extends to
$w=0$ by continuity, counting zero $m$ times and taking
$\rho^0=1$. For $\|u\|_X\le1$ the arithmetic--geometric mean
inequality and Cauchy--Schwarz give
\begin{align*}
 \left(\prod_{a\in A(w)}|u(a)|\right)^{2/m}
 &\le \frac1m\sum_{a\in A(w)}|u(a)|^2\\
 &=\rho^{2h}|p(r^mw)|^2+\sum_{j\in J}\rho^{2j}|f_j(r^mw)|^2\\
 &\le \rho^{2h}\sum_{k=0}^N(r^m|w|)^{2k}\|p\|_2^2
       +\frac{1}{1-r^{2m}}\sum_{j\in J}\|f_j\|_2^2\\
 &\le\max\left\{\rho^{2h}\sum_{k=0}^N(r^m|w|)^{2k},
                     \frac1{\lambda(1-r^{2m})}\right\}
 <r^{2h}S .
\end{align*}
For $h>0$ the first entry is strictly smaller because $\rho<r$.
For $h=0$ strictness follows from $N\ge1$ and $|w|<1$.
This bound is uniform over the unit ball at each fixed $w$.
Thus $M_X(A(w))<r^{hm}S^{m/2}$, and
\eqref{th:moving:rkhsnorm} gives $C_{A,X}\le r^{hm}S^{m/2}$.

Now take the polynomial input
\[
 G(w)(z)=\frac{z^h}{\sqrt S}\sum_{k=0}^N r^{mk}z^{mk}w^{N-k}.
\]
Its parameter coefficients have squared $X$-norms $r^{2mk}/S$
with sum one. At each listed root $a$ the evaluation equals
$a^h\sqrt S\,w^N$ since $a^m=r^mw$. As the product of the
roots is $(-1)^{m+1}r^mw$, we obtain
\[
 E_G(w)=\big((-1)^{m+1}r^mw\big)^h S^{m/2}w^{mN},\qquad
 \|E_G\|_{H^{2/m}}=r^{hm}S^{m/2}.
\]
This proves attainment. The product of the roots varies with $w$,
so the family is nonconstant.
\end{proof}

For the first $m-1$ classes $R_0=\{0,\ldots,m-2\}$, take
$F=\varnothing$, $h=m-1$ and $N=0$. This works for $q=2m$
and every larger multiple of $m$. The exceptional summand is
$\C z^{m-1}$, the weight condition is
$\lambda>r^{-2m+2}/(1-r^{2m})$, and $G(w)(z)=z^{m-1}$
attains $r^{m(m-1)}$. In particular the power $z^{q+m-1}$
is missing even from $X_r$.

Thus $m$ progressions are necessary for a result uniform over
$q>m$, even if the classes may be chosen and supplemented by
any finite set of powers. The first $m$ classes suffice by
Theorem~\ref{th:moving:rkhs}. The example does not settle the
minimum for each fixed $q$ or each particular space.
For $m=1$, dropping the only class already permits
Example~\ref{th:moving:finiteX}.

\begin{remark}[The fixed polygon and the analytic input]\label{ap:moving:polygoninput}
The maximization at one polygon is a familiar finite-dimensional
calculation. For a rotation-invariant kernel, let
$Tu=(u(a_1),\ldots,u(a_m))$ with the vertices in cyclic order.
The matrix $TT^*$ is circulant since simultaneous rotation of both
kernel arguments leaves its entries unchanged. A unit Fourier
eigenvector $d$ for its largest eigenvalue $\Lambda$ has
$|d_i|=1/\sqrt m$. For $\|u\|_X\le1$ the product is at most
$(\|Tu\|_2^2/m)^{m/2}\le(\Lambda/m)^{m/2}$. When $\Lambda>0$,
the unit vector $T^*d/\sqrt\Lambda$ maps to $\sqrt\Lambda\,d$
and realizes equality. For $\Lambda=0$ the product vanishes.
This is the Fourier eigenvector argument used by Yuan and Parrilo
\cite[Corollary~4.6 and its proof]{YP} to obtain a rank-one
optimizer for their relaxation for products of linear forms
with circulant Gram matrix. Here we also need the extremizing
input to depend holomorphically on the parameter. In the notation
of Izuchi and Yang \cite[Example~1, p.~446]{IY} our input is
$G(w)(z)=z^h e_N(z^m,w)$ with their parameter $a=r^m$.
The weight $\lambda$ makes this summand decisive for the moving
family. The extra step in Example~\ref{th:moving:onefewer} is
the choice of the space and the truncation in the missing
class. This preserves all prescribed finite supplements, makes
one analytic input extremal and excludes equality at every
interior parameter.
\end{remark}

\paragraph{An interior maximum requires much less.}
The counterexample has no interior maximizing list. At an
interior maximum one extremizer works for every list. Interpolation
then gives a first constancy test. The discriminant saves one
further degree of interpolation.

\begin{proposition}[Constancy from an interior maximum]
\label{th:moving:interp}
Suppose $C_{A,X}>0$ in \eqref{th:moving:rkhsnorm} and
$M_X(A(b))=C_{A,X}$ for some $b\in\D$. Then $A(w)$ is constant
with multiplicities under either of the following hypotheses.
\begin{enumerate}
\item $X$ interpolates arbitrary values on the union of the
distinct supports of any two lists of the family.
\item $m\ge2$ and $X$ contains the polynomials of degree at most
$2m-2$.
\end{enumerate}
\end{proposition}

\begin{proof}
Take a unit maximizer $u$ at $A(b)$. Such a vector exists by
projection onto the finite span of the evaluation kernels there
and compactness of its unit ball. The holomorphic product
$\prod_{a\in A(w)}u(a)$ has modulus bounded by $C_{A,X}$ and
reaches this value at $b$. It is a nonzero constant by the
maximum modulus principle. Thus $u$ never vanishes at a listed
point and maximizes every list. Stationarity gives a single
linear functional
\[
 L(v)=m\ip{v}{u}_X
     =\sum_{a\in A(w)}\frac{v(a)}{u(a)}\qquad(v\in X).
\]
Indeed, differentiate the logarithm of the absolute product
at $(u+tv)/\|u+tv\|_X$ for real $t$ at zero, then repeat with
$iv$ to obtain the imaginary part. This is the identity in
\cite[published Lemma~3, (1)]{OM} on the finite kernel span.

Under the first hypothesis, subtract the identities for two
lists. At one point of the union prescribe $v$ to equal $u$
there and zero elsewhere on the union. The multiplicities at
that point must agree. This proves constancy. Polynomials through
degree $2m-1$ suffice for this argument since there are at most
$2m$ distinct points to interpolate.

Now assume the second hypothesis and suppose that the family
varies. Two different lists must be simple and disjoint.
Otherwise their union has at most $2m-1$ points, so the same
interpolation argument proves equality. Every list can be
compared with a different one, hence every list is simple.

Put $W_w(z)=W(z,w)=\prod_{a\in A(w)}(z-a)$. Since each polynomial
$z^kW_w$ with $0\le k\le m-2$ belongs to $X$, we have
\[
                         L(z^kW_w)=0\qquad(0\le k\le m-2).
\]
These are $m-1$ independent affine equations on the lower $m$
coefficients of a monic polynomial of degree $m$. Indeed, fix
one list $a_1,\ldots,a_m$. Variations $Q$ of degree less than $m$
interpolate arbitrary values $Q(a_i)$. In these coordinates the
linear part has entries $a_i^k/u(a_i)$, a Vandermonde matrix
with nonzero column scalings and rank $m-1$. Compare the affine
moment equations of Goldman, Salman and Yomdin
\cite[preprint, (2.2) and Theorem~2.3(2)]{GSY} for real ordered
nodes. The solution set is therefore an affine line
\[
                         W_w=P+t(w)D ,
\]
where $P$ is one member of the family and $D\ne0$ has degree
$n<m$. Reading a coefficient for which $D$ is nonzero shows
that $t$ is holomorphic, and it is nonconstant by assumption.
Disjointness of two different lists gives $\gcd(P,D)=1$.

For any list let $V=(a_j^i)_{0\le i<m,\,1\le j\le m}$.
The moment matrix $H=(L(z^{i+j}))_{0\le i,j<m}$ is independent
of $w$. The factorization
\[
 H=V\operatorname{diag}\big(1/u(a_1),\ldots,1/u(a_m)\big)V^{\mathsf T}
\]
gives, by the monic discriminant formula,
\[
                 \det H=\frac{\operatorname{disc}(W_w)}
                                    {\prod_{a\in A(w)}u(a)} .
\]
Simplicity gives $\det H\ne0$ and the denominator is a nonzero
constant. Hence $\operatorname{disc}(P+tD)$, a polynomial in
$t$, equals one nonzero constant at infinitely many values of
$t$ and must be identically that constant.

On the other hand $P'D-PD'$ has degree $m+n-1>n$, with leading
coefficient $m-n$ times that of $D$. At a zero of $D$ of order
$k$ the polynomial $P$ is nonzero, so $PD'$ has order $k-1$
and $P'D$ has order at least $k$. Thus these zeros account for
at most $n$ zeros of $P'D-PD'$ counted with multiplicity.
At a remaining zero $c$ we have $D(c)\ne0$, and the polynomial
$P-P(c)D/D(c)$ vanishes together with its derivative at $c$.
Its discriminant is zero, a contradiction.
\end{proof}

\begin{example}[Limits of the degree bound]\label{ap:moving:degree}
For $m\ge2$ let $X$ consist of the polynomials through degree
$m-1$ with the Hardy norm and take $W(z,w)=z^m-r^mw$ again.
For $u(z)=\sum_{j=0}^{m-1}c_jz^j$ in its unit ball, cyclic
averaging as above gives
\[
 \left(\prod_{a\in A(w)}|u(a)|\right)^{2/m}
 \le\sum_{j=0}^{m-1}|c_j|^2(r|w|^{1/m})^{2j}\le1 .
\]
The constant $u=1$ gives equality for every $w$, so the varying
family has $M_X(A(w))=C_{A,X}=1$ throughout $\D$. Thus degree
$m-1$ can fail, and the sufficient degree $2m-2$ is exact for
$m=2$. This leaves the optimal degree open here for $m>2$.
Already for $m=1$, Example~\ref{th:moving:finiteX} has the
interpolation property and a unit extremizer. The interior
maximum in the proposition is essential.
\end{example}

\subsubsection{Single graphs and fixed pairs}
\label{th:moving:pairsec}

Examples~\ref{th:moving:finiteX} and~\ref{th:moving:nonunique} admit
more precise descriptions. For a single graph we can see exactly
why truncation changes attainment. For a fixed pair the kernel
itself decides whether every extremizer is a tensor.

\begin{remark}[The kernel on a single graph]\label{ap:moving:graphkernel}
Write $R_\varphi G(w)=G(w)(\varphi(w))$ for evaluation along a
graph with $\|\varphi\|_\infty<1$. Evaluation at $b$ after this
restriction is represented in $H^2(\D;X)$ by the vector
$K_{\varphi(b)}^X/(1-\bar b w)$. This follows by pairing Taylor
coefficients. The range endowed with the minimum preimage norm
therefore has kernel
\[
             \frac{K_{\varphi(b)}^X(\varphi(w))}{1-\bar b w}.
\]
Indeed the representing vector is orthogonal to the kernel of
$R_\varphi$, so its image represents evaluation in that range
norm. This is the restriction and product construction of
Aronszajn \cite[Theorems~I--II, p.~361]{Aron}. We ask about
attainment with the usual $\HH$ norm in the target.
\end{remark}

The next classification specializes analytic multiplier theory.
As in \S\ref{th:moving:attainsec}, the scalar output of the
row multiplier can be embedded isometrically into a fixed
coordinate line. Compare the factorization and boundary norm
conditions of Bala, Dhara, Sarkar and Sensarma
\cite[preprint, Theorems~4.1 and~4.4(i)]{BDSS} and the adjoint
convergence in Sarkar \cite[arXiv v1, Theorem~3.10, p.~16]{Sarkar}.
For $J=\{0,\ldots,N\}$, $c_j=1$ and
$\varphi(w)=sw$, the choice $v=1$ below gives the vector of
Izuchi and Yang \cite[Example~1, p.~446]{IY} discussed in
Example~\ref{th:moving:finiteX}.

\begin{proposition}[Attainment along a single graph]
\label{th:moving:radial}
Suppose $X$ has orthonormal basis $\sqrt{c_j}z^j$ for $j\in J$,
where $J\subseteq\{0,1,\ldots\}$ contains a positive integer,
$c_j>0$, and $\sum_{j\in J}c_j t^{2j}<\infty$ for $0<t<1$.
Let $\varphi$ be nonconstant, $s=\|\varphi\|_\infty<1$,
$\theta=\varphi/s$ and $S=\sum_{j\in J}c_j s^{2j}$.
Then $\|R_\varphi\|=\sqrt S$. This norm is attained if and only
if $J$ is finite and $\theta$ is inner. In that case, with
$N=\max J$, all unit extremizers have coordinates
\[
 G(w)(z)=\sum_{j\in J}\sqrt{c_j}z^j g_j(w),\qquad
 g_j(w)=\frac{\sqrt{c_j}s^j}{\sqrt S}\theta(w)^{N-j}v(w),
 \qquad v\in\HH,\quad\|v\|_2=1 .
\]
\end{proposition}

\begin{proof}
The squared norm of evaluation at $a$ is $\sum_{j\in J}c_j|a|^{2j}$.
This series is continuous for $|a|\le s$, so the norm formula
follows from \eqref{th:moving:rkhsnorm}. In the indicated
orthonormal coordinates $\|G\|^2=\sum_j\|g_j\|_2^2$.
Pairing against an input with only coordinate $j$ nonzero gives
\[
 R_\varphi^*h=\big(\sqrt{c_j}(M_\varphi^*)^j h\big)_{j\in J}.
\]
For infinite $J$, the strong convergence $(M_\theta^*)^j\to0$
proved in \S\ref{th:moving:attainsec} implies that for every
$h\ne0$ some $j\in J$ satisfies $\|(M_\theta^*)^j h\|_2<\|h\|_2$.
The remaining terms satisfy the non-strict bound by contractivity,
so
\[
 \|R_\varphi^*h\|^2
   =\sum_{j\in J}c_j s^{2j}\|(M_\theta^*)^j h\|_2^2
   < S\|h\|_2^2 .
\]
If a unit $G$ attained $\sqrt S$, the unit vector
$h=R_\varphi G/\sqrt S$ would give
$|\ip{G}{R_\varphi^*h}|=\sqrt S$, a contradiction.

For finite $J$ equality requires that the boundary row
$(\sqrt{c_j}(\varphi^*)^j)_{j\in J}$ have norm $\sqrt S$ almost
everywhere, since a unit input has nonzero boundary vector almost
everywhere. The squared row norm is strictly increasing with
$|\varphi^*|$ because a positive exponent occurs. Hence
$|\varphi^*|=s$ almost everywhere and $\theta$ is inner.
Equality in Cauchy--Schwarz forces the coordinate column to be
proportional almost everywhere to
$(\sqrt{c_j}s^j\overline{\theta^*}^{\,j})_{j\in J}$.
Comparing with coordinate $N$ and using $|\theta^*|=1$ gives,
by Hardy uniqueness,
\[
 g_j=\frac{\sqrt{c_j}s^j}{\sqrt{c_N}s^N}\,\theta^{N-j}g_N.
\]
Set $v=\sqrt S\,g_N/(\sqrt{c_N}s^N)$. Multiplication by powers
of an inner function is isometric, so summing the coordinate
norms gives $\|v\|_2=1$. Conversely, the displayed coordinates
in the statement give a unit input and
$R_\varphi G=\sqrt S\,\theta^Nv$, as required.
\end{proof}

\begin{proof}[Second proof by inner divisibility]
Put $b_j=\sqrt{c_j}s^j/\sqrt S$, so $\sum_{j\in J}b_j^2=1$.
For an arbitrary input $G$, denote its normalized output by $y$. Then
\[
 y=R_\varphi G/\sqrt S=\sum_{j\in J}b_j\theta^jg_j.
\]
The series converges absolutely in $\HH$ by Cauchy--Schwarz,
since $\|\theta^jg_j\|_2\le\|g_j\|_2$. Expanding the squares
and using the formula for $y$ gives
\[
 \|G\|^2-\|y\|_2^2
  =\sum_{j\in J}\big(\|g_j\|_2^2-\|\theta^jg_j\|_2^2\big)
   +\sum_{j\in J}\|\theta^jg_j-b_jy\|_2^2.
\]
Each summand is nonnegative. For a unit extremizer,
$\|y\|_2=1$ and $\theta^jg_j=b_jy$ for every $j$.
Choose a positive $j\in J$. Then $g_j\ne0$, and the equality
$\|\theta^jg_j\|_2=\|g_j\|_2$ gives
$(1-|\theta^*|^{2j})|g_j^*|^2=0$ almost everywhere.
Hardy uniqueness now implies that $\theta$ is inner.

For inner $\theta$ the possible normalized outputs are
precisely the unit vectors in $\bigcap_{j\in J}\theta^j\HH$.
Indeed, writing such a $y$ as $\theta^jh_j$ for each $j$
gives $\|h_j\|_2=1$, and $g_j=b_jh_j$ defines a unit input
with normalized output $y$. For infinite $J$, point evaluation
at any $b\in\D$ gives
\[
 |y(b)|\le |\theta(b)|^j\|y\|_2/\sqrt{1-|b|^2}
 \qquad (j\in J).
\]
Since $|\theta(b)|<1$ by nonconstancy, unbounded $j$ would
force $y=0$. For finite $J$ the intersection is
$\theta^N\HH$, $N=\max J$. Substitution of $y=\theta^Nv$
recovers exactly the asserted coordinates.
\end{proof}

This also covers $m$ copies of the same graph, since then
$\|E_G\|_{H^{2/m}}=\|R_\varphi G\|_2^m$. For a single point,
infinite monomial bases with arbitrarily large gaps therefore
give rigidity even when they contain no full arithmetic
progression of exponents.

\paragraph{Fixed pairs.}
Theorem~\ref{th:moving:rkhs} turns the equality cases of
Buzano's inequality \cite[Theorem~2.1, equal weights]{Gav}
into a classification of analytic inputs.

\begin{proposition}[All extremizers for a fixed pair]
\label{th:moving:pair}
Let $L=(a,b)$ in $\D$ with $K_a^X,K_b^X\ne0$. Write
$e=K_a^X/\|K_a^X\|_X$, $f=K_b^X/\|K_b^X\|_X$ and
$c=|\ip{e}{f}_X|$. Then
\[
 M_X(L)=\frac{1+c}{2}\,\|K_a^X\|_X\|K_b^X\|_X.
\]
Every unit extremizer of the constant family $L$ is a tensor
if and only if $K_a^X(b)\ne0$. When $K_a^X(b)=0$, all unit
extremizers have the form
\[
      G(w)=\frac{v(w)}{\sqrt2}
       \big(\theta_1(w)e+\theta_2(w)f\big),
\]
where $v$ is outer of $\HH$ norm one and $\theta_1,\theta_2$
are arbitrary inner functions. Such an input is a tensor exactly
when the two inner functions are proportional.
\end{proposition}

\begin{proof}
Choose a phase multiple $f'$ of $f$ so that $\ip{e}{f'}_X=c$.
For the orthogonal projections $P_e,P_f$ onto the respective
lines and any unit $u$,
\[
 2|\ip{u}{e}_X\ip{u}{f}_X|
 \le \ip{(P_e+P_f)u}{u}_X\le 1+c.
\]
Indeed for $c<1$ the vectors $e+f'$ and $e-f'$ diagonalize the
sum on its range with eigenvalues $1+c$ and $1-c$. The sum
vanishes on the orthogonal complement. For $c=1$ it equals
$2P_e$. The normalized vector in the direction $e+f'$ attains
both bounds. This proves the formula. When $c>0$ the top
eigenspace is a single line, which proves the tensor assertion
in this case by Theorem~\ref{th:moving:rkhs}.

If $c=0$, equivalently $K_a^X(b)=0$, equality requires that
$u$ belong to the span of $e,f$ with both coordinates of modulus
$1/\sqrt2$. For a unit extremizer $G$, its component off this
span has zero boundary function by Theorem~\ref{th:moving:rkhs}
and thus vanishes. The two remaining scalar coordinates have
equal boundary moduli and squared norms $1/2$. By inner--outer
factorization \cite[Chapter~2]{Duren1970} their outer factors
agree up to a constant phase. Garcia
\cite[p.~241, proof of Proposition~3.2]{Garcia} uses this same
argument for Toeplitz kernels. Absorbing the phases into the inner
factors and normalizing the common outer factor gives
the stated form. Conversely the displayed $G$ has norm one
and its normalized boundary vectors realize equality almost
everywhere. It takes values in a fixed line exactly when the two
scalar coordinates are proportional. The choice $\theta_1=1$,
$\theta_2(w)=w$ gives a non-tensor extremizer.
\end{proof}

\begin{corollary}[Arbitrarily small changes of the Hardy norm]
\label{th:moving:perturb}
For every $\varepsilon>0$ some Hilbert norm on $\HH$ with
$(1+\varepsilon)^{-1}\|u\|_2^2\le\|u\|_X^2\le\|u\|_2^2$
admits a non-tensor extremizer for a fixed pair while retaining
the rigidity of Theorem~\ref{th:moving:rkhs}.
\end{corollary}

\begin{proof}
Take $N\varepsilon>1/2$ with $N$ a positive integer. Keep the
monomials orthogonal, assign squared norm $(1+\varepsilon)^{-1}$
to $z,z^3,\ldots,z^{2N-1}$, and keep every other squared norm
equal to one. The norm bounds follow coefficientwise, and
$X$ still contains all polynomials. For real $0\le a<1$, the
reciprocal weights give
\[
 K_a^X(-a)=\frac{1}{1+a^2}
                   -\varepsilon\sum_{j=0}^{N-1}a^{4j+2}.
\]
This continuous function equals one at zero and tends to
$1/2-N\varepsilon<0$ as $a\uparrow1$. Thus for some $0<a<1$
the kernels at $\pm a$ are orthogonal and both are nonzero since
$1\in X$. Apply Proposition~\ref{th:moving:pair} and
Theorem~\ref{th:moving:rkhs}. The correction is bounded by
$\varepsilon a^2/(1-a^4)$ uniformly in $N$, so these pairs
approach the boundary as $\varepsilon\downarrow0$.
\end{proof}

\paragraph{How much must the norm change?}
In the Bergman setting, Zeytuncu
\cite[preprint, Theorem~1.5]{Zey} constructs a radial weight
comparable to one for which the kernel has a zero. Boudreaux
\cite[preprint, Theorem~2 and following remark]{Bou} obtains
a weight with a kernel zero starting from any admissible
Bergman weight, preserving the space of holomorphic functions.
Here we prescribe a bound on the change of squared norm.
When the new inner product is otherwise unrestricted, the answer
at two given points is the orthogonality case of the generalized
Wielandt inequality of Lin and Sinnamon
\cite[preprint, Theorem~2.6, (2.12) and Corollary~2.7]{LS}.
We give the two-vector calculation to exhibit the change of norm.

\begin{proposition}[Orthogonalizing a prescribed pair of kernels]
\label{th:moving:angle}
Let $X$ be a reproducing kernel Hilbert space with nonzero
kernels at $a,b$. Let $c$ be the absolute inner product of
the corresponding unit kernels in $X$. For $\varepsilon>0$,
there is a Hilbert norm satisfying
\[
 (1+\varepsilon)^{-1}\|u\|_X^2\le\|u\|_{\mathrm{new}}^2\le\|u\|_X^2
\]
for which the new kernels at $a,b$ are orthogonal if and only if
\[
                     c\le\frac{\varepsilon}{2+\varepsilon}.
\]
For $c>0$ in this range a rank-one change of the inner product
suffices.
\end{proposition}

\begin{proof}
By the Riesz representation theorem the new inner product is
$\ip{Au}{v}_X$ for a positive operator $A$ satisfying
$(1+\varepsilon)^{-1}I\le A\le I$. Thus $B=A^{-1}$ satisfies
$I\le B\le(1+\varepsilon)I$. Conversely every such $B$ gives
an admissible norm by taking $A=B^{-1}$. The new kernel at $a$
is $BK_a^X$, since $\ip{Au}{BK_a^X}_X=u(a)$. Choose phases
of the original unit kernels $e,f$ so that $\ip{e}{f}_X=c$.
Orthogonality of the new kernels is equivalent to
$\ip{Be}{f}_X=0$. With $\|u\|_B^2=\ip{Bu}{u}_X$, this gives
\[
 2(1+c)\le\|e+f\|_B^2=\|e-f\|_B^2
                 \le 2(1+\varepsilon)(1-c),
\]
which implies the stated bound.

Conversely the bound implies $c<1$. Let $P$ be the orthogonal
projection in $X$ onto the line through $e-f$. Put
\[
 B=I+\frac{2c}{1-c}P,\qquad A=I-\frac{2c}{1+c}P.
\]
These operators are inverses and $2c/(1-c)\le\varepsilon$.
Since $Pe=(e-f)/2$, we have $\ip{Pe}{f}_X=-(1-c)/2$,
so $\ip{Be}{f}_X=0$. The operator $A-I$ has rank one for
$c>0$ and vanishes for $c=0$.
\end{proof}

For the ordinary Hardy kernels at $a,-a$ with $0<a<1$,
$c=(1-a^2)/(1+a^2)$. The condition becomes
$a\ge(1+\varepsilon)^{-1/2}$. The new space still contains
every polynomial, so Theorem~\ref{th:moving:rkhs} applies.
Proposition~\ref{th:moving:pair} then gives a non-tensor
extremizer for the prescribed constant pair. Requiring that
the monomials remain orthogonal changes the question. We can
count exactly how many weights one must modify when the pair
may be chosen freely.

\begin{corollary}[Least number of modified monomial norms]
\label{th:moving:diagcount}
Fix $\varepsilon>0$ and a nonnegative integer $N$. Retain the
monomials as an orthogonal basis of $\HH$ and change at most $N$ of their
squared norms from one to values in $[(1+\varepsilon)^{-1},1]$.
A kernel zero somewhere in $\D\times\D$ can be obtained this
way if and only if $N\varepsilon>1/2$.
The least number of changes is therefore
$\lfloor 1/(2\varepsilon)\rfloor+1$.
\end{corollary}

\begin{proof}
Let $J$ index the modified monomials, and write
$\delta_j=\|z^j\|_X^{-2}-1$ for $j\in J$.
For $a,b\in\D$ and $t=\bar a b$, the orthogonal expansion gives
\[
 K_a^X(b)=\frac{1}{1-t}+\sum_{j\in J}\delta_j t^j,
 \qquad 0\le\delta_j\le\varepsilon.
\]
Since $|1-t|\le 1+|t|<2$, the first term has modulus strictly
greater than $1/2$. The remaining sum has modulus at most
$|J|\varepsilon\le N\varepsilon$. Thus even equality
$N\varepsilon=1/2$ precludes a zero. For $N\varepsilon>1/2$,
the first $N$ odd monomials with $\delta_j=\varepsilon$ give
a zero by the proof of Corollary~\ref{th:moving:perturb}.
\end{proof}

For example, $\varepsilon=0.01$ requires at least $51$ changed
monomial norms, whereas Proposition~\ref{th:moving:angle}
allows a single rank-one change at $a,-a$ for any
$(1.01)^{-1/2}\le a<1$.

\subsubsection{Which residue classes suffice at a fixed modulus?}
\label{th:moving:modsec}

Fix $q>m\ge2$ and $0\in R\subseteq\{0,\ldots,q-1\}$. By \emph{rigidity} we mean the equivalence in Theorem~\ref{th:moving:rkhs} for every holomorphic family of size $m$ in $\overline{D}_r$. We call a space \emph{radial} here if it has an orthonormal basis of the form $\sqrt{c_n}z^n$, $n\in J$, as in Proposition~\ref{th:moving:radial}. Missing degrees are allowed. A linear dependence among columns of $F_R$ need not supply an extremizer. The following construction works when the coefficients of the dependence can be chosen of equal modulus.

\begin{proposition}[A moving list from a Fourier null vector]
\label{th:moving:phases}
Choose $m$ distinct $q$th roots of unity $\lambda_i$. Suppose there are phases $|d_i|=1$ such that
\begin{equation}\label{th:moving:phasetest}
                 \sum_{i=1}^m d_i\bar\lambda_i^j=0\qquad(j\in R).
\end{equation}
Then there is a radial space satisfying $(\mathcal A_R)$ in which
the moving list $(rw\lambda_i)_{i=1}^m$ admits a unit extremizer.
The constant is $C_{A,X}=(q/m)^{m/2}$. No interior list realizes
this fixed-list supremum. The space may also be required to
contain the monomials $z^n$ for any prescribed finite set of
additional degrees $n$.
\end{proposition}

\begin{proof}
Use orthonormal monomials $\sqrt{c_n}z^n$. For $0\le j<q$ with $j\in R$ include every $qk+j$ and set $c_{qk+j}=(1-r^{2q})r^{-2j}$. For $0\le j<q$ outside $R$ include only degree $j$, with $c_j=r^{-2j}$. The coefficients are bounded for fixed $q,r$, so evaluation is continuous on the disk. In each residue class $\sum_{n\equiv j}c_nr^{2n}=1$.

At $|\xi|=1$ the kernels $K_{r\xi\lambda_i}=K_{r\xi\lambda_i}^X$ at $r\xi\lambda_i$ have Gram matrix $qI_m$ since
\[
 K_{r\xi\lambda_l}(r\xi\lambda_i)
  = \sum_n c_n r^{2n}(\bar\lambda_l\lambda_i)^n
  = \sum_{j=0}^{q-1}(\bar\lambda_l\lambda_i)^j=q\,\delta_{il},
\]
where the first sum runs over the included degrees. Thus for a unit $u$ the sum of squared evaluations is at most $q$. The arithmetic--geometric mean inequality bounds their product by $(q/m)^{m/2}$. The scalar maximum principle carries this bound to the disk for each $u$. On the circle equality is attained by the unit vector
\[
 \frac{\xi^{q-1}}{\sqrt{mq}}\sum_i d_i K_{r\xi\lambda_i}.
\]
Indeed its evaluations are $\xi^{q-1}\sqrt{q/m}\,d_i$. All tested residue classes cancel from the kernel sum. The remaining terms extend as the polynomial
\[
 G(w)(z)=\frac{1}{\sqrt{mq}}\sum_{j\notin R,\ 0\le j<q}
    r^{-j}\left(\sum_i d_i\bar\lambda_i^j\right)z^j w^{q-1-j}.
\]
It has unit Hardy norm and attains the bound by boundary integration. The upper bound follows from \eqref{th:moving:rkhsnorm}. The list varies since its product is a nonzero multiple of $w^m$. No fixed unit vector attains the product at an interior $w$, since the modulus at zero is at most $1<(q/m)^{m/2}$ and the maximum principle applies. A fixed-list maximizer exists at each interior point by finite-dimensional projection, so $M_X(A(w))$ is strictly smaller there.

\emph{Additional prescribed degrees.}
Choose an integer $N\ge0$ so that every prescribed degree is
at most $L=q(N+1)-1$. Leave the classes in $R$ unchanged.
For $0\le j<q$ outside $R$, now include $n=qk+j$ for
$0\le k\le N$ with
\[
                        c_n=\frac{r^{-2n}}{N+1}.
\]
Only finitely many basis terms have changed, so evaluations are
still continuous. Each class still contributes one to the kernel
sum at radius $r$. Thus the boundary Gram matrix and product
upper bound are unchanged. In the boundary extremizer replace
$\xi^{q-1}$ by $\xi^L$. The tested classes still cancel by
\eqref{th:moving:phasetest}, leaving the polynomial input
\[
 G(w)(z)=\frac{1}{\sqrt{mq}}\!
   \sum_{\substack{0\le n\le L\\ n\bmod q\notin R}}
       c_n r^n\left(\sum_i d_i\bar\lambda_i^n\right)z^n w^{L-n}.
\]
Its boundary slices have norm one and all evaluation moduli
equal $\sqrt{q/m}$, proving attainment by integration. Since
$0\in R$, the constant coefficient weight is unchanged and the
upper bound at $w=0$ remains one. The same maximum principle
argument excludes any interior maximizing list.
\end{proof}

\begin{corollary}[An exact test for pairs]
\label{th:moving:pairmod}
For $m=2$ and $0\in R$, rigidity for every holomorphic reproducing kernel Hilbert space satisfying $(\mathcal A_R)$ holds exactly when $\gcd(q,j:j\in R)=1$.
\end{corollary}
\begin{proof}
Since row zero is present, proportional columns must coincide. The quotient of the corresponding roots of unity would have order dividing $q$ and every $j\in R$. For greatest common divisor one this forces equal roots. Apply Theorem~\ref{th:moving:rkhs}. For a common divisor $g>1$, take $\lambda_1=1$, $\lambda_2=e^{2\pi i/g}$ with phases $1,-1$ in Proposition~\ref{th:moving:phases}. Thus the first class alone fails for every $q>2$, including odd $q$.
\end{proof}

For instance $q=6$, $R=\{0,2\}$ fails for pairs despite having two classes. For the first $m-1$ classes we can decide exactly when the construction of Proposition~\ref{th:moving:phases} applies.

\begin{proposition}[Configurations for the first $m-1$ classes]
\label{th:moving:polygons}
Let $R=\{0,\ldots,m-2\}$. For distinct unit points $\lambda_i$ there are phases satisfying \eqref{th:moving:phasetest} exactly in the following cases.
\begin{enumerate}
\item For odd $m$ the points form a regular $m$-gon.
\item For $m=2n$ they form two disjoint regular $n$-gons, allowing singletons for $n=1$.
\end{enumerate}
Here regular polygons are equally spaced on the unit circle. For any integer $q\ge1$, such a configuration among the $q$th roots of unity exists precisely when $m\mid q$ for odd $m$, or when $n\mid q$ and $q\ge 2n$ for $m=2n$.
\end{proposition}

\begin{proof}
Put $P(z)=\prod_i(z-\lambda_i)$. Lagrange interpolation gives
\[
          \sum_i \frac{\lambda_i^j}{P'(\lambda_i)}=0
                       \qquad(0\le j\le m-2)
\]
by comparing the top coefficients. These are the classical barycentric weights \cite[(3.2), p.~503]{BerrutTrefethen}. The Vandermonde matrix has nullity one, so by conjugating \eqref{th:moving:phasetest}, the $\bar d_i$ must be a common nonzero multiple of $1/P'(\lambda_i)$. Thus phases exist exactly when all $|P'(\lambda_i)|$ are equal.

Write their common modulus as $L$ and $T=\prod_i\lambda_i$. Conjugate each difference in the product for $P'$ using $\bar\lambda_i=1/\lambda_i$. This gives
\[
           P'(\lambda_i)^2=(-1)^{m-1} L^2 T\,\lambda_i^{m-2}.
\]
Fix a square root $C_0$ of $(-1)^{m-1}L^2T$.

\emph{Even case.} If $m=2n$, write $P'(\lambda_i)=C_0\varepsilon_i\lambda_i^{n-1}$, $\varepsilon_i=\pm1$. The preceding identities at $j=n-1,\ldots,2n-2$ give $\sum_i\varepsilon_i\lambda_i^k=0$ for $0\le k<n$. The two sign sets thus have $n$ elements each and agree in power sums through $n-1$. Newton's identities give monic polynomials with identical intermediate coefficients and different constant terms. For any monic degree-$n$ polynomial $A(z)=\sum a_jz^j$ with unit roots, reversal gives $a_j=a_0\bar a_{n-j}$. Applying this to both polynomials forces every intermediate coefficient to vanish. The two sets are regular $n$-gons, allowing singletons.

\emph{Odd case.} Choose square roots $\eta_i$ of $\lambda_i$ so that $P'(\lambda_i)=C_0\eta_i^{m-2}$, possible since $m-2$ is odd. Substitution gives $\sum_i\eta_i^k=0$ for every positive odd $k<m$. Newton's identities successively eliminate the elementary symmetric functions of odd index below $m$. Indeed for odd order each summand in Newton's recursion contains either an odd power sum or an elementary symmetric function of smaller odd order. Reversal of $\prod_i(z-\eta_i)$ then eliminates the remaining intermediate coefficients because $m$ is odd. Thus the $\eta_i$, and hence their squares since $m$ is odd, form a regular $m$-gon.

Conversely, differentiating $z^m-a$ or $(z^n-a)(z^n-b)$ with distinct unit $a,b$ proves equality of the moduli. A regular $k$-gon among $q$th roots is a coset of the subgroup of order $k$, which exists precisely for $k\mid q$. For $m=2n$ we need two distinct cosets. When $n\mid q$ there are $q/n$ cosets, so this is possible exactly when $q\ge 2n$.
\end{proof}

The classification above concerns a construction. For some moduli we can go further and rule out \emph{every} counterexample in a radial space.

\begin{theorem}[Fewer classes for a radial space]
\label{th:moving:shortmod}
Let $m\ge3$, $m<q<3m/2$ and $R=\{0,\ldots,m-2\}$. Rigidity holds for every radial space satisfying $(\mathcal A_R)$. This includes $q=m+1$.
\end{theorem}

\begin{proof}

Row zero ensures positivity, and an interior maximum gives a unit extremizer by the kernel test in Theorem~\ref{th:moving:rkhs}. A constant list realizes an interior maximum. It remains to exclude a unit extremizer for a nonconstant list. Suppose one exists. Let $d$ and $d'$ be the generic numbers of distinct original and powered nodes. These counts also hold on the boundary almost everywhere by the support argument in Theorem~\ref{th:moving:rkhs}. If $d<m$ or $d'>1$, every group has at most $m-1$ distinct nodes. The groupwise Vandermonde argument there applies and forces constancy. Hence $d=m$, $d'=1$. By the definition of $d'$ the $q$th powers then agree at every interior parameter. Write $\beta(w)=m^{-1}\sum_{a\in A(w)}a^q$ for the common power. It is analytic and nonconstant, since a fixed power would confine the original list to a finite set.

All steps through \eqref{th:moving:rkhsmoments} used only positivity and the indicated monomial approximations. For $0\le j<m-1$ those moments satisfy $h_{qk+j}^*=h_j^*\overline{\beta^*}^{\,k}$ for all $k\ge0$. If any $h_j$ is nonzero, the scalar argument following Theorem~\ref{th:moving:attain}, with $F=h_j^*$ and $h=\overline{\beta^*}$, gives $h\in\Hinf$. Its Fourier support lies also in the nonpositive integers, forcing $\beta$ constant. Thus every such moment vanishes. Choose a boundary point with both generic support counts, all moment identities, a nonzero slice $Y=G^*(\xi)$ of the extremizer $G$, and $\beta^*\ne0$, possible by Hardy uniqueness. Write $\alpha_i$ for the distinct limiting roots and let $P(z)=\prod_i(z-\alpha_i)$. Stationarity and conjugation now give
\[
           \sum_i\frac{\alpha_i^j}{Y(\alpha_i)}=0\quad(0\le j<m-1).
\]
The nullspace calculation in Proposition~\ref{th:moving:polygons} yields $Y(\alpha_i)=cP'(\alpha_i)$ for some $c\ne0$.

Here we use radiality. Every degree $n$ absent from the orthogonal
basis has Taylor coefficient zero on all of $X$ by local uniform
convergence of the basis expansion. The functional extracting
that coefficient has norm at most $r^{-n}$ in the uniform norm
on $\overline{D}_r$, by Cauchy's formula. It therefore vanishes on $X_r$
as well. In particular every tested monomial belongs to the
basis up to normalization, since it is in $X_r$ and its own
coefficient is one. For each tested degree $n$ orthogonality
now gives
\[
           [z^n]Y=c_n\ip{Y}{z^n}_X=c_n h_n^*(\xi)=0 .
\]
Here the boundary point is chosen also in the common full
measure set of these countably many pairing identities.
Put $\ell=q-m$. At these nodes the remaining powers reduce modulo $q$ to $m-1,\ldots,q-1$, so $Y(\alpha_i)=\alpha_i^{m-1}U(\alpha_i)$ for a polynomial $U$ of degree at most $\ell$. Indeed, if $Y(z)=\sum y_n z^n$, the coefficient of $z^{j-m+1}$ in $U$ is $\sum_{k\ge0}y_{qk+j}(\beta^*)^k$ for $m-1\le j<q$. These sums converge absolutely since $0<|\alpha_i|\le r<1$.

Write $z^q-\beta^*=P(z)D(z)$. Using $P'(\alpha_i)D(\alpha_i)=q\alpha_i^{q-1}$ and dividing by $\alpha_i^{m-1}$ gives
$U(\alpha_i)D(\alpha_i)=cq\alpha_i^\ell$ for all $m$ points. Both polynomials have degree at most $2\ell<m$, hence agree identically. But $D$ has a nonzero root, a contradiction.
\end{proof}

\begin{corollary}[The upper endpoint for even lists]
\label{th:moving:endpoint}
Let $m\ge4$ be even, $q=3m/2$ and $R=\{0,\ldots,m-2\}$.
For every $0<r<1$, even with any prescribed finite set of
additional monomials, there is a radial space satisfying
$(\mathcal A_R)$ and a nonconstant family of $m$ roots in $\overline{D}_r$
that admits a unit extremizer. Its fixed-list supremum is
$(3/2)^{m/2}$ and is attained at no interior parameter.
\end{corollary}

\begin{proof}
Write $m=2n$, so $q=3n$. Among the $q$th roots of unity take
the subgroup of order $n$ and its translate by $e^{2\pi i/q}$.
These are disjoint regular $n$-gons. By
Proposition~\ref{th:moving:polygons} their union admits phases
satisfying \eqref{th:moving:phasetest}. Apply the construction
of Proposition~\ref{th:moving:phases}, including its finite
supplements, to obtain the list $(rw\lambda_i)_{i=1}^m$.
Its optimal value is $(q/m)^{m/2}=(3/2)^{m/2}$, as claimed.
\end{proof}

For $m=3,q=4$ the first two classes suffice in
radial spaces by Theorem~\ref{th:moving:shortmod}. One class
fails. For $R=\{0\}$ choose any three fourth roots of unity and
take the three cube roots of unity as phases. Their sum vanishes,
so Proposition~\ref{th:moving:phases} applies. Thus two is exact
here. The proof of sufficiency uses orthogonality to turn moments
into Taylor coefficients. It leaves the corresponding question
for general nonradial norms open here.

\paragraph{Scope of the rigidity results.}
The graph estimates and the one-vector stationarity formula have
the precedents discussed above
\cite{INO,IY,BDSS,OM}. Shifted sampling and Fourier column tests
also occur independently in reconstruction and frame theory
\cite{CL,ACM}. In Theorems~\ref{th:moving:attain}
and~\ref{th:moving:rkhs} equality for one holomorphic input
supplies the analytic moments. In the second theorem one
determinant then detects all distinct powered points on almost
every slice. We have
not found this rigidity conclusion for unordered moving lists
in those results. Proposition~\ref{th:moving:polygons} classifies
the configurations for the phase construction alone.
Theorem~\ref{th:moving:shortmod} has a different scope. In the
indicated range it excludes every counterexample in a radial
space, irrespective of how an extremizer might be constructed.

\clearpage
\section{Computations and verification}\label{appx:computations}
\running{B\quad Computations and verification}

This appendix explains the finite calculations used in the paper.
Some certify inequalities by rational bounds. Others illustrate
asymptotic formulas numerically. A computation at finitely many
orders cannot establish an assertion about all sufficiently large
orders.

\paragraph{How to reproduce a calculation.}
Appendix~\ref{appx:programs} describes the accompanying Python
scripts and their dependencies. Run each script from its own
directory with assertions enabled. The numerical tables in
\S\ref{appx:theory} illustrate the asymptotics. The rational
bounds in Example~\ref{appx:robin} certify the indicated inequalities.

\subsection{Determinants and small eigenvalues}\label{appx:theory}

The four programs in \texttt{checks/theory} illustrate the
determinant and eigenvalue limits in Sections~\ref{th:in:section}
and~\ref{th:sp:section}. The first three use NumPy.
The third and fourth use \texttt{mpmath}. We give independent error
bounds for the finite tables at the end of this subsection.

\subsubsection{Opposite point masses}

\begin{example}[Determinant ratios for two point masses]\label{appx:points}
In Example~\ref{th:in:atoms} let $u=S_{s\delta_1}$,
$v=S_{t\delta_{-1}}$ with $s=0.6$, $t=0.8$.
The program \texttt{experiment.py} computes the two determinant
sequences using Taylor coefficients. The coefficients
of $u$ satisfy
\[
 a_{-1}=0,\quad a_0=e^{-s},\qquad
 (j+1)a_{j+1}=(2j-2s)a_j-(j-1)a_{j-1}
\]
by $(1-z)^2 u'=-2su$. Replace $s$ by $t$ and alternate signs
to obtain the coefficients of $v$. Put $X=G_N(u,0)$ and
$Y=G_N(0,v)$. Since $G_N(u,v)=X+Y$ and $G_N(1,1)=2I$,
the quotient in \eqref{th:in:limit} is
\[
  \frac{2^N\det(X+Y)}{\det(I+X)\det(I+Y)}.
\]
We compute the three log determinants by Cholesky factorization.
The predicted limit of the last column is
$e^{-0.48}=0.618783\ldots$.
\[
 \begin{array}{rcc}
 N&2^{-N}\det G_N(u,v)&\text{quotient in \eqref{th:in:limit}}\\ \hline
 16   &1.159\cdot 10^{-2}&0.647051\\
 64   &1.784\cdot 10^{-4}&0.632751\\
 256  &4.266\cdot 10^{-8}&0.625696\\
 1024 &2.496\cdot 10^{-15}&0.622259
 \end{array}
\]

The program \texttt{atoms.py} makes an independent calculation
using $L=32768$ equally spaced samples on $|z|=r=0.998$ and
symmetric eigensolvers. For $0\le j<L$, discrete orthogonality
selects exactly the powers congruent to $j$ modulo $L$. After
division by $r^j$ the result in exact arithmetic is therefore
$a_j+\sum_{k\ge1}a_{j+kL}r^{kL}$.
For either inner function each coefficient has modulus at most its
Hardy norm, one. Thus the aliasing error is at most
$r^L/(1-r^L)<10^{-28}$, independently of floating-point roundoff.
Indeed $r^{16}<0.9685$, hence $r^{1024}<0.13$ and
$r^L<0.13^{32}<5\cdot10^{-29}$.
Both programs give the same values at the precision of the
table. The finer bounds below come from interval calculations.
\end{example}

\subsubsection{Individual eigenvalues and products}\label{th:sp:numerics}

\begin{example}[Three small eigenvalues]\label{appx:calcs:jets}
Take
$a=0.72e^{0.9i}$, $c=0.72e^{-1.6i}$, $B=b_a^2 b_c$ and
\[
 W(z)=1+(0.3+0.2i)z-0.05iz^2,\qquad
 (f,g)=BW\big((1+iz)/2,(1-iz)/2\big).
\]
Here $W$ is a unit with $W(0)=1$ since
$|W-1|\le\sqrt{0.13}+0.05<1$ on the closed disk. The two linear factors have no common zero and their squared
moduli sum to one on the circle. Thus $W=Q$ for any $0.72<R<1$.
For $1\le j\le3$ put
\[
 r_{j,N}=\frac{\sqrt{\lambda_{j,N}(f,g)}}
                  {\sigma_j^\uparrow(D^N W_B^\sharp)},\qquad
 t_{j,N}=\sqrt{\frac{\lambda_{j,N}(f,g)}{\lambda_{j,N}(BW,0)}}.
\]
Here $D=S^*|_{K_B}$, and $W_B^\sharp$ is the operator on
derivative kernels defined in \S\ref{th:sp:equivalents}.
The script \texttt{finite\_model.py} first
computes the singular values of the rectangular finite section in
double precision. A second calculation starts from the given decimal
inputs at 75 decimal digits of working precision. It obtains the
coefficients of $BW$ by power series division and uses
\[
 G_N=H_N(I-e_0e_0^*/2)H_N^*,\qquad H_N=T_N(BW),
\]
where $e_0$ is the constant coefficient vector. Indeed the cross
terms cancel in the Gram matrix of the two linear factors and
$T_N(z)T_N(z)^*=I-e_0e_0^*$. The same identity holds for the second
example below.

For the model let $E$ have columns $e_{a,0},e_{a,1},e_{c,0}$.
The program denotes $c$ by $b$. With $u=1-|a|^2$, $v=1-a\bar c$,
$w=1-|c|^2$, differentiation of the geometric series gives
\[
 E^*E=\begin{pmatrix}
 1/u&a/u^2&1/v\\
 \bar a/u^2&(1+|a|^2)/u^3&\bar c/v^2\\
 1/\bar v&c/\bar v^2&1/w
 \end{pmatrix},\qquad
 S^*E=EJ,\quad J=\begin{pmatrix}
 \bar a&1&0\\0&\bar a&0\\0&0&\bar c
 \end{pmatrix}.
\]
The second column of $J$ follows from
$S^*e_{a,1}=e_{a,0}+\bar a e_{a,1}$. With the upper triangular
Cholesky factor $R_E^*R_E=E^*E$, the columns of $ER_E^{-1}$ are
orthonormal. Thus the matrix of $D^N W_B^\sharp$ in this basis is
\[
 U_N=R_E J^N\Big(\sum_{k=0}^2\overline{W_k}J^k\Big)R_E^{-1},
 \qquad W_k=[z^k]W.
\]
Taking eigenvalues in increasing order with multiplicity gives, for example,
\[
 r_{2,12}=\sqrt{\lambda_2^\uparrow(G_{12})/
                    \lambda_2^\uparrow(U_{12}^*U_{12})}
 \simeq 0.99946483847607307051.
\]
We round directly from the high-precision calculation. Rounding
the double-precision printout $0.9994648385$ a second time could
change the last digit.
\[
\begin{array}{rcccc}
 N&r_{1,N}&r_{2,N}&r_{3,N}&\max_{j\le3}|t_{j,N}-1|\\ \hline
 12&0.999987657&0.999464838&0.985613971&9.52\cdot10^{-3}\\
 24&0.999999999&0.999999812&0.999973013&1.88\cdot10^{-5}\\
 36&1.000000000&1.000000000&0.999999975&1.72\cdot10^{-8}
\end{array}
\]
The double-precision run also tests the doubled singular values
of Lemma~\ref{th:met:finite}. Relative roundoff in the least
singular value becomes visible as the section size increases.
\end{example}

\begin{example}[An unbounded pair with a singular inner factor]\label{appx:calcs:unbounded}
Take
$R=0.8$, $B=b_{0.6}^2 b_{-0.6}$ and
\[
 W=b_{0.91}S_{0.08\delta_1}(1-z)^{-1/4},\qquad
 (f,g)=BW\big((1+z)/2,(1-z)/2\big).
\]
The remaining inner factor contains both a zero outside the
selected disk and a point mass. The outer factor is unbounded
but belongs to $H^2$. Its squared modulus on $re^{it}$ is
$|1-re^{it}|^{-1/2}$, bounded by a constant times $|t|^{-1/2}$
for $1/2\le r<1$ and $0<|t|\le\pi$, by
$|1-re^{it}|^2=(1-r)^2+4r\sin^2(t/2)$.
The first component $f$ is itself unbounded. Along
$z=i/(t+i)$, $t>0$, we have $|z|<1$ and
$(1+z)/(1-z)=1+2i/t$. Thus the singular factor has constant
modulus $e^{-0.08}$, while $B(z)b_{0.91}(z)(1+z)/2\to1$ and
$|1-z|^{-1/4}\to\infty$ as $t\downarrow0$.

To apply \eqref{th:sp:constant}, put
$\theta=b_{0.91}S_{0.08\delta_1}$ and $Q=(1-z)^{-1/4}$.
Since $W=\theta Q$ is zero-free on $|z|\le0.8$ and
$(1+z)/2+(1-z)/2=1$, the common zeros there are precisely
$0.6,0.6,-0.6$, counted with multiplicity. There is no common
zero at the origin. After division by $B$ the two components
sum to $\theta Q$. Thus every common inner divisor divides
$\theta Q$ and hence $\theta$ by outerness of $Q$. Conversely,
$\theta$ divides both components. The two affine factors have
squared moduli summing to one on the circle and generate the
constant one. This identifies the normalized outer factor $Q$,
with $Q(0)=1$, and the residual weight $W$ of
\S\ref{th:sp:equivalents}. The constant in \eqref{th:sp:constant} is
$C=|W(0.6)|^4|W(-0.6)|^2\simeq 0.109488770918437$
to the displayed precision. Define
$u_{j,N}=\lambda_{j,N}/(0.6^{2N}N^{2j-4})$ for $j=1,2,3$.
The program \texttt{product.py} computes the Gram matrix directly
from the two real Taylor sequences at 95 decimal digits of working
precision. Indeed the binomial series of the outer factor has
successive coefficient ratio $(j+1/4)/(j+1)$, and removing the
first summand in the Gram entry gives
$G_{ij}=f_if_j+g_ig_j+G_{i-1,j-1}$ with negative indices set to zero.
The powers of $N$ cancel in the product and $|B(0)|^{2N}=0.6^{6N}$.
\[
\begin{array}{rcccc}
 N&u_{1,N}&u_{2,N}&u_{3,N}&u_{1,N}u_{2,N}u_{3,N}/C\\ \hline
 24&0.286240&0.723141&0.530088&1.00215008002\\
 48&0.276016&0.723893&0.547976&1.00000022798\\
 72&0.272649&0.724136&0.554556&1.00000000002\\
 96&0.270974&0.724256&0.557891&1.00000000000
\end{array}
\]
For $N\ge3$ write the last column as
\[
 q_N=\frac{u_{1,N}u_{2,N}u_{3,N}}{C}
 =\frac{\lambda_{1,N}\lambda_{2,N}\lambda_{3,N}}{0.6^{6N}C}
 \longrightarrow 1
\]
by \eqref{th:sp:constant}. The calculation uses the eigenvalues
before rounding the three displayed entries. The bounds below
certify this same quotient $q_N$ at each of the four sizes.
In particular $q_{96}>1$ although its printed value is one.
The convergence follows from the product formula independently
of these finite calculations.
\end{example}

\subsubsection{Error bounds for the finite tables}
The four scripts in \texttt{checks/enclosures} give reproducible
interval computations. For a decimal \(y\) with last displayed
unit \(h\), the test is strict inclusion in \((y-h/2,y+h/2)\).
The file \texttt{numbers.csv} records rational enclosures.
The Lean proofs described in Appendix~\ref{appx:lean} establish
the printed rounding bounds by separate interval calculations.
They do not take the output of the scripts as an assumption.

\paragraph{Determinants in Example~\ref{appx:points}.}
For real coefficient lists let \(A(a,b)=(T(a)T(a)^*+T(b)T(b)^*)/2\), with lower triangular Toeplitz matrices. The three pairs are \((u,v),(u,1),(v,1)\). Each symbol has supremum norm at most one, so \(\|A\|\le1\). At each step rotate the two columns of coefficients by a common real orthogonal matrix so the first entries become \(x_0>0\) and \(y_0=0\). The rotation leaves \(A\) unchanged. Write \(x^-\) for \(x\) without the final entry and \(y^+\) for \(y\) without its initial zero. Then
\[
 A(x,y)=xx^*/2 + (0\oplus A(x^-,y^+)).
\]
Eliminating the first coordinate gives the determinant multiplier \(x_0^2/2\). The finite recursion uses only prefixes, so a single run computes several orders.

There are two ways to control the recursion. The formal
calculation propagates rational intervals containing the exact
coefficients and rotations. At each step interval arithmetic
encloses the positive square root defining the pivot and
division is used only after excluding zero from its enclosure.
The displayed identity then bounds the determinant by multiplying
the positive pivot intervals. The initial intervals enclose the
exponentials in the coefficient recurrence. This proof applies
directly to the exact matrices, independently of any model for
the floating-point calculation.

For comparison, the following forward error estimate is conditional
on the indicated local checks in \texttt{atomic.py}. Use mesh
\(\eta=2^{-180}\), compute the polynomial factors exactly and
enclose the exponentials by alternating sums. Require initial
errors below \(2\eta\). At each step compare with the exact
rotation of the current dyadic vectors. Require errors at most
\(\eta\) in each rotation entry, stored input magnitudes at
most two, and rounding errors at most \(\eta\) in each output.
The coordinate error is then at most \(5\eta\). Replacing the
second leading coefficient by zero is exact relative to the
current rotation.

For a current length \(m\), let \(U\) be the concatenated two Toeplitz matrices after exact rotation and \(V\) their dyadic replacement. Their Frobenius norms are at most \(4m\), using invariance for \(U\). Also \(\|U-V\|_F\le 5\sqrt{2}\,m\eta\). Thus the local error of the normalized Gram matrix is at most \(30m^2\eta\). Indeed \(\|UU^*-VV^*\|\le(\|U\|_F+\|V\|_F)\|U-V\|_F\). Keep the rank-one term from the stored first vector and apply the next step only to the trailing block. By induction the resulting matrix has determinant equal to the product of the stored multipliers, by the same Schur complement. Errors from later stages embed in the trailing block without amplification. Including the initial errors, the constructed matrix differs from the original in norm by at most \(E=100N^3\eta\).

For the computed pivot product \(p\), multilinearity in the columns and Hadamard's inequality now give
\[
 |\det A-p|\le NE(1+E)^{N-1}<2NE ,
\]
since \(NE<1/2\). The script checks positivity of the three lower endpoints and uses interval division. The normalized determinants give the desired quotient without a further power of two. At \(N=1024\), the first determinant lies between \(2.4957460167841247\) and \(2.4957460167841248\), in units of \(10^{-15}\). The quotient lies strictly between \(0.62225911533856\) and \(0.62225911533857\).

\paragraph{The two spectral tables.}
\texttt{spectral.py} uses dyadic intervals with 660 fractional bits, rectangular intervals for complex entries, and outward rounding. All exponential arguments have modulus at most two. The degree-180 Taylor polynomial has error at most \(2\cdot 2^{181}/181!<2^{-660}\), by comparison of successive terms. For Example~\ref{appx:calcs:unbounded} the coefficients \(h_n\) of the product of the singular and quarter-power factors, before the Blaschke factors, satisfy
\[
 h_0=e^{-t},\qquad nh_n=\sum_{k=1}^{n}(1/4-2kt)h_{n-k}.
\]
This follows by logarithmic differentiation. Both examples use the diagonal correction \(H\operatorname{diag}(1/2,1,\dots,1)H^*\).

For Example~\ref{appx:calcs:jets} let \(K=E^*E\) and \(M=J^N\sum_{k=0}^2\overline{W_k}J^k\). Congruence by the invertible Cholesky factor identifies the squared model singular values with the generalized eigenvalues of \((M^*KM,K)\). The script checks \(K>0\). For the ordinary eigenvalue computations use \(K=I\).

All interval operations enclose their exact results. For instance we take the minimum and maximum of the four endpoint products and round outwards to the mesh. Reciprocation requires an interval separated from zero. Integer square roots with outward rounding bracket positive square roots. The complex operations use these same real rules. In forming \(b_\alpha h\) by division, the new coefficient at \(k\) is \(h_{k-1}-\alpha h_k+\bar\alpha(b_\alpha h)_{k-1}\), with negative subscripts zero.

The stored trial centres need no accuracy assumption. For each endpoint \(x\), interval elimination of \(A-xK\) certifies a sign for every real diagonal pivot. No pivot enclosure contains zero. Indeed at a real pivot \(d\ne0\) the step replaces the trailing matrix \(C\) by \(C-vv^*/d\) for the column \(v\) below the pivot. Completing the square separates the term with coefficient \(d\). This is a congruence, so the negative pivot count is the number of eigenvalues strictly below \(x\). Counts \(j-1,j\) at the two endpoints isolate the \(j\)-th eigenvalue with multiplicity. Interval arithmetic then bounds the ratios, the maximum over three indices and the normalized product. An inaccurate trial centre would fail the check.
In particular,
\[
 0.9994648384760730705143333<r_{2,12}<0.9994648384760730705143334.
\]
At \(N=96\) the final product ratio satisfies
\(9.86150\cdot10^{-16}<q_{96}-1<9.86152\cdot10^{-16}\).
Thus the last printed value of one is strictly below the exact ratio.

\subsection{Spectral, scattering and control calculations}\label{appx:applications}

The three programs in \texttt{checks/applications} use only the Python
standard library. For each program, the file whose name ends in
\texttt{-output.txt} records the expected output. The Robin calculation uses exact integer and rational arithmetic.
The remaining programs check finite identities exactly and illustrate
analytic estimates numerically. We verify the tabulated
decimals and the two resonance estimates independently in
\texttt{enclosures/applications.py}.

\begin{example}[Exact bounds for the Robin problem]\label{appx:robin}
In Proposition~\ref{app:robin} the coefficients are
$f_j=(-36)^j/(2j)!$ and $p_j=f_j/(2j+1)$. To reproduce the test
in \texttt{certificate.py}, set $A=25G_{24}(f,f')-16I$ and
$D_k=\det A_{1:k,1:k}$ in one-based indices, with $D_0=1$.
The coefficient of degree $23$ in $f'$ is $24f_{24}$, so
$48!$ clears the denominators of both lists. The program prints
$\lfloor D_k/D_{k-1}\rfloor$ for $1\le k\le24$ in order.
\[
\begin{array}{rrrrrr}
8109 & 11113 & 18557 & 42331 & 75496 & 93344\\
99996 & 102752 & 104322 & 105560 & 106730 & 107906\\
109095 & 110284 & 111449 & 112570 & 113627 & 114603\\
115490 & 116282 & 116979 & 117586 & 118107 & 118551 .
\end{array}
\]
Here is an integer recurrence for verifying the signs and values.
Start with $C=(48!)^2 A$, $d_0=1$. At step $k$, save
$d_k=C_{kk}$ and for $i,j>k$ replace each entry by
\[
                  (d_k C_{ij}-C_{ik}C_{kj})/d_{k-1}.
\]
The determinant identity for bordered minors shows inductively
that $d_k=(48!)^{2k}D_k$. Indeed, before step $k$ each
$C_{ij}$ is the minor of the original matrix with the first
$k-1$ rows and columns bordered by row $i$ and column $j$.
Taking the two-by-two determinant of these bordered minors
multiplies the next minor by $d_{k-1}$, as is also seen by
eliminating the common leading block. Thus the displayed
integers are the floors of $d_k/((48!)^2d_{k-1})$. The code takes
this quotient by integer division before updating the previous pivot.
All floors are positive, so induction gives $D_k>0$ for every $k$.
Sylvester's criterion yields $s_{24}>4/5$.

For the remaining bounds let $B_{j,d}(r)$ majorize the absolute
Taylor sum of derivative $d$ of $f$ for $j=0$ and of $p$ for
$j=1$. Use
\[
 b_l=\frac{36^l\,l!\,r^{l-d}}{(2l+j)!(l-d)!},\qquad
 B_{j,d}(r)=\sum_{l=d}^{23}b_l+\frac{b_{24}}{1-b_{25}/b_{24}} .
\]
For $0<r\le1$, $0\le d\le2$ and $l\ge24$,
\[
 \frac{b_{l+1}}{b_l}
 =\frac{36r(l+1)}{(l+1-d)(2l+j+1)(2l+j+2)}
 \le \frac{36\cdot25}{23\cdot49\cdot50}<1 .
\]
Indeed $(l+1)/(l+1-d)$ is nonincreasing and the other denominator
factors increase. This proves the geometric tail bound. At $r=2/3$
rational arithmetic gives
\begin{align*}
 B_{0,0}(1)^2+B_{0,1}(1)^2&<650^2,&
 5\cdot650^2 r^{48}/(1-r^{48})&<(9/100)^2,\\
 B_{1,0}(r)^2+B_{1,1}(r)^2&<43^2,&
 B_{0,2}(r)+B_{1,2}(r)/100&<722 .
\end{align*}
Since $K_{24}(r)=\sqrt5$, the second inequality bounds the
\emph{square} of the tail in Theorem~\ref{app:finite}. The tail is
therefore below $9/100$. For $|\alpha|\le1/100$ the triangle inequality
gives a joint norm for $(f_\alpha,f_\alpha')$ greater than
$4/5-9/100-43/100=28/100$. At a zero this bounds $|f_\alpha'|$
from below. Taylor's formula along the segment between two distinct
zeros at distance $h$ gives $(28/100)h<722h^2/2$, hence
$h>7/9025$.
\end{example}

\begin{example}[Checks on resonance calculations]\label{appx:resonance}
The program \texttt{checks.py} evaluates the exclusion constants
on page~\pageref{app:witnesscost}. It gives $L\simeq21263.41$ and
a necessary section size exceeding $7.5\cdot10^9$ for that
particular sufficient test. The two thresholds on that page can
also be checked by rational arithmetic. The bounds there for
$-\log r_0,M_2,s_1$ reduce the steps with $K_N\ge1$ and then
$K_N>21260$ to
\[
 e^{22.15}<9\cdot10^9/0.545,\qquad
 e^{33.225}<21260\cdot9\cdot10^9/0.545 .
\]
Indeed $e^{m+x}\le 2.71829^m/(1-x)$ for $0\le x<1$ and
integers $m\ge0$, by comparing the exponential and geometric
series for the fractional part. Substitution of $(m,x)=(22,0.15)$
and $(33,0.225)$ proves both strict bounds. The first gives
$N>5\cdot10^9>(L+2)^2$, justifying the second choice of bound
for $K_N$.

The same program checks the inverse B\'ezoutian formula on
page~\pageref{app:bezfinite} in exact examples of degrees two
through eight. It uses $v=P'$ and distinct rational roots
$\alpha_i$, so the diagonal values $P'(\alpha_i)^2$ give
the reciprocal weights in the inverse.

For the second triple collision in Example~\ref{app:triple},
\texttt{examples.py} uses bisection on the scalar equation for the
even block. For $a=t^2$, $0<t\le0.1$ and $0\le\lambda\le a^2$,
put $b=10+2a^2-\lambda$. The constant tail is invertible after
subtracting $\lambda$ since $b>8a$. The branch of its Green
function finite at $a=0$ is
$g=2/(b+\sqrt{b^2-64a^2})$. It increases with $\lambda$ and
lies in $(0,1/9)$ since $b\ge10$ and the square root exceeds $8$.
Thus $q=9+2a^2-\lambda-16a^2g$ decreases, stays positive
and satisfies $q(0)>9$. The residual $a^2-\lambda-9a^2/q$
decreases strictly from a positive to a negative value.
This proves uniqueness of the root in the bisection interval.
At $t=0.1$ the result is $\lambda/t^8\simeq0.0444444642$,
consistent with the limiting value $2/45$.
For a rigorous check, use the same outward interval rules
as for the spectral tables. Substitution of
$\lambda=t^8x$ at $t=0.1$ gives a positive residual at
$x=0.0444444641509$ and a negative one at $x=0.0444444642491$.
One can check these signs directly at the two displayed
rational endpoints. Bound the radical by comparing squares of
positive rationals, substitute the bounds in $g$ and then
in $q$, and clear the positive denominator of the residual.
The opposite strict signs and strict decrease give the claimed
enclosure for the unique root, independently of bisection output.
The exponential series also gives
$21263.41427627<L<21263.41427628$.
\end{example}

\begin{example}[Control calculations without a frequency grid]\label{appx:control}
The program \texttt{checks.py} verifies the corner determinants
in Theorem~\ref{app:orders} for $1\le m,n\le10$ and
$1\le j\le\min(m,n)$, a total of $\sum_{j=1}^{10}(11-j)^2=385$
cases. In the three-level example of \S\ref{app:concrete}, let
$G$ be the Gram matrix of the three kernels and
$D=\operatorname{diag}(3/8,-1/2,-1/2)$ the adjoint matrix in
that basis. The quotient $\det(\lambda G-D^*GD)/\det G$ is a monic
cubic whose roots are the squared singular values, since the
squared norms of a vector and its image have matrices $G$ and
$D^*GD$. Exact agreement with
$(\lambda-9/16)(\lambda-1/4)(\lambda-1/16)$ at four distinct
arguments proves the identity. The program \texttt{examples.py}
evaluates the following margins with 80 decimal digits of
working precision.

Set $a=c=1/\sqrt2$. For the repeated configuration
$D=z^2$, $N=B_t^2$ and the simple configuration of
Example~\ref{app:cub}, respectively, the two exact compressed
matrices of the numerator are
\[
 T_{\rm rep}=\begin{pmatrix}t^2&0\\-2t(1-t^2)&t^2\end{pmatrix},
 \qquad T_{\rm joint}=\begin{pmatrix}u&v t^2\\v&u\end{pmatrix},
\]
where $u=(N_t(t)+N_t(-t))/2$ and
$v=(N_t(t)-N_t(-t))/(2t)$. The first matrix uses the two
Taylor coefficients. For the second use the orthonormal basis
from the proof of Example~\ref{app:cub},
\[
 e_0=\frac{\sqrt{1-t^4}}{1-t^2z^2},\qquad e_1=ze_0 .
\]
The compressed shift $S$ sends $e_0$ to $e_1$ and $e_1$ to
$t^2e_0$, since $(z^2-t^2)e_0\in D_t H^2$. The affine interpolant
$u+vz$ agrees with $N_t$ at $\pm t$, so compression of $N_t$
gives $uI+vS$ in these coordinates. Substitution of
$N_t(t)=-t^2/(1-2t^2)$ and $N_t(-t)=3t^2/(1+2t^2)$ gives
\[
 |\det T_{\rm rep}|=t^4,\qquad
 \rho=|\det T_{\rm joint}|=|N_t(t)N_t(-t)|=\frac{3t^4}{1-4t^4}.
\]
After division by $t$, each matrix tends to the matrix with
sole nonzero entry $-2$ in position $(2,1)$. Thus $s_{\max}\sim2t$
in both cases. Since $s_{\min}=|\det T|/s_{\max}$ and
$\Phi(s)\sim s/2$ for the chosen weights, $b_*=\Phi(s_{\min})$
gives the first two limits below. The other limits follow by
applying the same equivalent to $b_{\rm low}=\Phi(\rho)$ and
$b_{\rm high}=\Phi(\sqrt\rho)$ in \eqref{app:envelope}. These
bounds use the determinant of the simple configuration alone.

\begin{center}
\renewcommand{\arraystretch}{1.35}
\begin{tabular}{@{}rrrrr@{}}
\toprule
$t$&$b_{\rm rep}/t^3$&$b_{\rm joint}/t^3$&
$b_{\rm low}/t^4$&$b_{\rm high}/t^2$\\ \midrule
$10^{-1}$ &0.25188439&0.75578563&1.50060026&0.86623116\\
$10^{-2}$ &0.25001875&0.75005627&1.50000006&0.86602542\\
$10^{-3}$ &0.25000019&0.75000056&1.50000000&0.86602540\\
\midrule
Limit & $1/4$ & $3/4$ & $3/2$ & $\sqrt3/2$\\
\bottomrule
\end{tabular}
\end{center}

At $t=0.01$ the simple example gives a margin of about
$7.50\cdot10^{-7}$. With the same denominator, numerator
degree and determinant modulus $\rho$, the best numerator gives about
$8.66\cdot10^{-5}$. The best margin is more than $100$ times the margin for the
given numerator. Indeed the table bounds their ratio from below
by $0.86/(0.76t)>100$. Optimizing the controller alone cannot
close this difference for the given numerator.

For an independent check of every rounding in this table,
a real matrix with rows $(x,y),(z,x)$ has smaller singular
value $\big|\sqrt{4x^2+(z-y)^2}-|z+y|\big|/2$.
Indeed the squares of the half-sum and half-difference of
the two nonnegative terms have sum $2x^2+y^2+z^2$ and
product $(x^2-yz)^2$. Equivalently, writing
$T=2x^2+y^2+z^2$ and $d=x^2-yz$, one has
$T^2-4d^2=(4x^2+(z-y)^2)(z+y)^2$.
Taking the nonnegative square root proves that the displayed
value equals $\sqrt{(T-\sqrt{T^2-4d^2})/2}$, including the
singular case. The latter expression is used for the formal
rounding checks. The independent interval evaluation is
recorded in \texttt{numbers.csv}.
\end{example}

\clearpage
\section{Python scripts}\label{appx:programs}
\running{C\quad Python scripts}
The supplementary directory \texttt{checks} contains the eleven
scripts used in Appendix~\ref{appx:computations}. Use Python 3.11
or later. For example, run \texttt{python experiment.py} in
\texttt{checks/theory}. The scripts require no external data.

\subsection{Determinants and finite matrices}\label{src:theory}
In \texttt{checks/theory}, \texttt{experiment.py} computes the
relative determinant for two point masses by Cholesky factorization.
The script \texttt{atoms.py} provides an independent Fourier and
eigenvalue calculation. The script \texttt{finite\_model.py} compares
a finite matrix with the model built from derivative kernels.
Finally, \texttt{product.py} follows the three small eigenvalue
scales at high precision. The first three scripts use NumPy.
The last two use \texttt{mpmath}.

For rigorous enclosures run, in order, \texttt{atomic.py},
\texttt{spectral.py}, \texttt{applications.py} and
\texttt{verify\_numbers.py} in \texttt{checks/enclosures}.
They use only the standard library. The last program checks
the results against \texttt{computations.tex}, including
the last displayed decimal place. The file \texttt{numbers.csv}
records the 72 table entries and four further quantities.
For the 24 integer floors the bounds certify the floor operation.

\subsection{Spectral, scattering and control examples}\label{src:applications}
The three scripts in \texttt{checks/applications} use only the
standard library. The rational calculation in \texttt{certificate.py}
verifies the Robin bounds in Example~\ref{appx:robin}, including
the tail below $9/100$ and the derivative bound above $28/100$.
The script \texttt{examples.py} evaluates scattering and control
examples at high precision. The script \texttt{checks.py} tests the
resonance threshold, inverse B\'ezoutians, cancellation constants
and the three-level inverse example. Each script has a corresponding
\texttt{-output.txt} file for comparison.

\clearpage
\section{Lean formalization}\label{appx:lean}
\running{D\quad Lean formalization}

The accompanying project uses Lean and mathlib 4.19.0. In the source
archive, change to \texttt{anc/lean}, the directory containing
\texttt{lakefile.toml}. The entry point is \texttt{HardyResultants.lean}.

\paragraph{Finding a proof.}
The directories \texttt{Section02}, \texttt{Section03},
\texttt{AppendixA} and \texttt{AppendixB} follow the paper.
Start with \texttt{doc/proof-index.csv}. Each entry gives the
manuscript identifier, path and Lean declaration. For example, search
for \texttt{A.5 law 09} to find the interchange law. One argument can use
several declarations. Some statements have two proofs. The tables \texttt{doc/coverage.csv} and
\texttt{doc/appendices.csv} give the corresponding locations in
Sections~\ref{theory} and~\ref{applications} and in Appendices~A and~B.
The two sections have 110 and 85 indexed entries, respectively.
The twenty properties for each of the eight notions in Appendix~A
are listed separately in \texttt{doc/appendix-laws.csv}.

\paragraph{What the checks establish.}
Run \texttt{lake build} with the pinned dependencies available.
Then run \texttt{lake env lean -s 65536 AuditBatch.lean} to
inspect the axioms used by the audit lists. For the project-wide
axiom check and comparisons of selected formal statements, run
\texttt{lake env lean -s 65536 CheckProofs.lean} from the same
directory. This last command writes \texttt{checked-edges.tsv} and
\texttt{statement-types.tsv}.

A checked Lean declaration establishes its stated conclusion under
its formal hypotheses. Comparing these hypotheses, conclusions and
proofs with the printed arguments requires separate mathematical
review. For example, Lemma~\ref{th:met:hankel}
has two formal arguments for the loop determinants. In the proof
\texttt{WidomDeterminants.lemma\_2\_5\_3\_shear} the shear calculation
determines the product over the eigenvalues, with their algebraic
multiplicities. The other proof computes the spectral determinant directly.
Cited results may also be inputs, as with Treil's theorem in the
shear reduction after Corollary~2.3.3.

\paragraph{Examples of the correspondence.}
In the namespace \texttt{HardyResultants.RH}, the declarations
\texttt{theorem\_3\_8\_2} and
\texttt{theorem\_3\_8\_2\_by\_jensen} prove the equivalence in
Theorem~\ref{rh:joined:finite}. The second proof uses Jensen's
formula and dominated convergence for the diagonal sums.
For Example~3.3.12, \texttt{reverse\_fourier} reconstructs
the solution and recovers every moment, while
\texttt{schur\_physical\_iff} gives the nontriviality equivalence.

The proof of Theorem~\ref{th:moving:norm} identifies the same set of
finite upper bounds on both sides, allowing both suprema to be
infinite. In Theorem~\ref{th:moving:rkhs} the norm formula applies
to a general holomorphic reproducing kernel Hilbert space.
For rigidity the same theorem assumes $(\mathcal A_R)$ and linear
independence of every set of at most $m$ columns of $F_R$.
Theorem~\ref{th:moving:attain} treats the Hardy space.
Theorem~\ref{th:moving:shortmod} gives a separate sufficient condition
for radial spaces. In A.7, \texttt{HardyResultants.GreenEnergy.property12}
treats the two invariants on Hardy quotient classes. The discriminant
returns \texttt{none} outside its domain, including for simple lists
of infinite energy, and \texttt{some 0} for a repeated point in an
eligible class.

\paragraph{Numerical certificates.}
After building, run
\texttt{lake env lean -s 65536 TableOne.lean} and
\texttt{lake env lean -s 65536 TableSpectral.lean}.
These separate files certify the 36 rounded entries of the three
tables in \S\ref{appx:theory}. The proof of soundness of the interval
algorithms belongs to the library. Large integer tests use
\texttt{native\_decide} and therefore trust Lean's compiler, as
recorded by \texttt{Lean.ofReduceBool}. The file
\texttt{doc/numerics.csv} indexes individual declarations. A single
declaration can certify several entries.

The first computation propagates intervals for the exact rotations.
The forward error estimate is a separate conditional argument.
In the spectral examples, interval elimination certifies the signs
of the endpoint pivots. These counts give bounds on the ordered
eigenvalues and singular values. For Example~\ref{appx:calcs:unbounded},
\texttt{QuarterWitness.lean} establishes the factorization at
$R=0.8$ and obtains the limit from \eqref{th:sp:constant}.
In \texttt{QuarterColumn.lean}, \texttt{column} expresses $q_N$
by the ordered eigenvalue product. \texttt{TableSpectral.lean}
certifies its four rounded values and the strict excess over one
at $N=96$. For Example~\ref{appx:control}, the library proves twelve
rounding bounds directly from the exact matrices. Lean does not
verify the Python implementations or their individual rounding
operations.

\clearpage
\running{References}
\phantomsection
\addcontentsline{toc}{section}{References}
\begingroup
\small
\let\startreferences\thebibliography
\renewcommand{\thebibliography}[1]{%
  \startreferences{#1}%
  \interlinepenalty=10000\relax
  \rightskip=0pt plus 6.0em\relax
  \parfillskip=0pt plus 11.0em\relax
  \frenchspacing
  \exhyphenpenalty=10000\relax
  \hyphenpenalty=3500\relax
  \tolerance=3500\relax
  \hbadness=3500\relax
}
\bibliographystyle{abbrv}
\bibliography{references}

@article{Abak,
  author = {E. V. Abakumov},
  title = {{The inverse spectral problem for finite rank {Hankel} operators}},
  journal = {Zapiski Nauchnykh Seminarov POMI},
  volume = {217},
  pages = {5--15},
  year = {1994},
  relateddoi = {10.1007/BF02355284},
  url = {https://www.mathnet.ru/eng/znsl5955},
  note = {\href{https://www.mathnet.ru/eng/znsl5955}{Russian original}. English translation in \emph{Journal of Mathematical Sciences}, 85(2):1759--1766, 1997, \mbox{\href{https://doi.org/10.1007/BF02355284}{doi:\,10.1007/BF02355284}}}
}

@article{AhernClark74,
  author = {P. R. Ahern and D. N. Clark},
  title = {{On inner functions with {$H^p$}-derivative}},
  journal = {Michigan Mathematical Journal},
  volume = {21},
  number = {2},
  pages = {115--127},
  year = {1974},
  doi = {10.1307/mmj/1029001255},
  note = {\mbox{\href{https://doi.org/10.1307/mmj/1029001255}{doi:\,10.1307/mmj/1029001255}}}
}

@article{AhmedDasPanja2025,
  author = {H. Ahmed and B. K. Das and S. Panja},
  title = {{De Branges--Rovnyak spaces which are complete Nevanlinna--Pick spaces}},
  journal = {The Journal of Geometric Analysis},
  volume = {35},
  number = {2},
  pages = {61},
  year = {2025},
  doi = {10.1007/s12220-024-01881-6},
  archivePrefix = {arXiv},
  eprint = {2403.19377},
  note = {\mbox{\href{https://doi.org/10.1007/s12220-024-01881-6}{doi:\,10.1007/s12220-024-01881-6}}, \mbox{\href{https://arxiv.org/abs/2403.19377}{arXiv:2403.19377}}}
}

@article{Sudler,
  author = {Christoph Aistleitner and Bence Borda},
  title = {{Maximizing {Sudler} products via {Ostrowski} expansions and cotangent sums}},
  journal = {Algebra \& Number Theory},
  volume = {17},
  number = {3},
  pages = {667--717},
  year = {2023},
  doi = {10.2140/ant.2023.17.667},
  archivePrefix = {arXiv},
  eprint = {2104.01379},
  note = {\mbox{\href{https://doi.org/10.2140/ant.2023.17.667}{doi:\,10.2140/ant.2023.17.667}}, \mbox{\href{https://arxiv.org/abs/2104.01379}{arXiv:2104.01379}}}
}

@article{ACV,
  author = {Esteban Andruchow and Eduardo Chiumiento and Alejandro Varela},
  title = {{Grassmann geometry of zero sets in reproducing kernel {Hilbert} spaces}},
  journal = {Journal of Mathematical Analysis and Applications},
  volume = {500},
  number = {1},
  pages = {125107},
  year = {2021},
  doi = {10.1016/j.jmaa.2021.125107},
  archivePrefix = {arXiv},
  eprint = {2007.16181},
  note = {\mbox{\href{https://doi.org/10.1016/j.jmaa.2021.125107}{doi:\,10.1016/j.jmaa.2021.125107}}. Citations follow \mbox{\href{https://arxiv.org/abs/2007.16181}{arXiv:2007.16181}}}
}

@article{ASZ,
  author = {A. C. Antoulas and D. C. Sorensen and Y. Zhou},
  title = {{On the decay rate of {Hankel} singular values and related issues}},
  journal = {Systems \& Control Letters},
  volume = {46},
  number = {5},
  pages = {323--342},
  year = {2002},
  doi = {10.1016/s0167-6911(02)00147-0},
  note = {\mbox{\href{https://doi.org/10.1016/s0167-6911(02)00147-0}{doi:\,10.1016/s0167-6911(02)00147-0}}}
}

@article{AT,
  author = {Yury Arlinskii and Eduard Tsekanovskii},
  title = {{Non-self-adjoint {Jacobi} matrices with a rank-one imaginary part}},
  journal = {Journal of Functional Analysis},
  volume = {241},
  number = {2},
  pages = {383--438},
  year = {2006},
  doi = {10.1016/j.jfa.2006.05.002},
  archivePrefix = {arXiv},
  eprint = {math/0602033},
  note = {\mbox{\href{https://doi.org/10.1016/j.jfa.2006.05.002}{doi:\,10.1016/j.jfa.2006.05.002}}. Citations follow \mbox{\href{https://arxiv.org/abs/math/0602033}{arXiv:math/0602033}}}
}

@article{Arveson1975,
  author = {W. Arveson},
  title = {{Interpolation problems in nest algebras}},
  journal = {Journal of Functional Analysis},
  volume = {20},
  number = {3},
  pages = {208--233},
  year = {1975},
  doi = {10.1016/0022-1236(75)90041-5},
  note = {\mbox{\href{https://doi.org/10.1016/0022-1236(75)90041-5}{doi:\,10.1016/0022-1236(75)90041-5}}}
}

@article{BJV,
  author = {Zheng-Jian Bai and Xiao-Qing Jin and Seak-Weng Vong},
  title = {{On some inverse singular value problems with {Toeplitz}-related structure}},
  journal = {Numerical Algebra, Control \& Optimization},
  volume = {2},
  number = {1},
  pages = {187--192},
  year = {2012},
  doi = {10.3934/naco.2012.2.187},
  note = {\mbox{\href{https://doi.org/10.3934/naco.2012.2.187}{doi:\,10.3934/naco.2012.2.187}}. Locators follow the \href{https://www.researchgate.net/publication/265159927_On_some_inverse_singular_value_problems_with_Toeplitz-related_structure}{author manuscript} uploaded by X.-Q. Jin on 31 October 2014}
}

@article{BDES,
  author = {Estelle Basor and J{\'e}r{\^o}me Dubail and Thorsten Emig and Raoul Santachiara},
  title = {{Modified {Szeg{\H o}--Widom} asymptotics for block {Toeplitz} matrices with zero modes}},
  journal = {Journal of Statistical Physics},
  volume = {174},
  number = {1},
  pages = {28--39},
  year = {2019},
  doi = {10.1007/s10955-018-2177-8},
  archivePrefix = {arXiv},
  eprint = {1806.09494},
  note = {\mbox{\href{https://doi.org/10.1007/s10955-018-2177-8}{doi:\,10.1007/s10955-018-2177-8}}, \mbox{\href{https://arxiv.org/abs/1806.09494}{arXiv:1806.09494}}}
}

@incollection{BP,
  author = {Estelle Basor and Doug Pickrell},
  title = {{Loops in $SU(2)$ and factorization, II}},
  editor = {Estelle Basor and Albrecht B{\"o}ttcher and Torsten Ehrhardt and Craig A. Tracy},
  booktitle = {Toeplitz Operators and Random Matrices: In Memory of Harold Widom},
  series = {Operator Theory: Advances and Applications},
  volume = {289},
  pages = {117--149},
  publisher = {Birkh{\"a}user},
  year = {2022},
  doi = {10.1007/978-3-031-13851-5_9},
  archivePrefix = {arXiv},
  eprint = {2009.14267v3},
  note = {\mbox{\href{https://doi.org/10.1007/978-3-031-13851-5_9}{doi:\,10.1007/978-3-031-13851-5\_9}}. Citations follow \mbox{\href{https://arxiv.org/abs/2009.14267v3}{arXiv:2009.14267v3}}}
}

@article{BT,
  author = {F. S. V. Baz{\'a}n and Ph. L. Toint},
  title = {{Conditioning of infinite {Hankel} matrices of finite rank}},
  journal = {Systems \& Control Letters},
  volume = {41},
  number = {5},
  pages = {347--359},
  year = {2000},
  doi = {10.1016/S0167-6911(00)00080-3},
  note = {\mbox{\href{https://doi.org/10.1016/S0167-6911(00)00080-3}{doi:\,10.1016/S0167-6911(00)00080-3}}}
}

@article{Well,
  author = {B. Belchev and S. G. Neale and M. A. Walton},
  title = {{Flow of {$S$}-matrix poles for elementary quantum potentials}},
  journal = {Canadian Journal of Physics},
  volume = {89},
  number = {11},
  pages = {1127--1140},
  year = {2011},
  doi = {10.1139/p11-107},
  archivePrefix = {arXiv},
  eprint = {1110.4902},
  note = {\mbox{\href{https://doi.org/10.1139/p11-107}{doi:\,10.1139/p11-107}}. Citations follow \mbox{\href{https://arxiv.org/abs/1110.4902}{arXiv:1110.4902}}}
}

@article{BBK1,
  author = {Ben Belgacem, Faker and Sidi-Mahmoud Kaber},
  title = {{On the {Dirichlet} boundary controllability of the one-dimensional heat equation: semi-analytical calculations and ill-posedness degree}},
  journal = {Inverse Problems},
  volume = {27},
  number = {5},
  pages = {055012},
  year = {2011},
  doi = {10.1088/0266-5611/27/5/055012},
  note = {\mbox{\href{https://doi.org/10.1088/0266-5611/27/5/055012}{doi:\,10.1088/0266-5611/27/5/055012}}}
}

@article{BBK2,
  author = {Ben Belgacem, Faker and Sidi-Mahmoud Kaber},
  title = {{Cauchy matrices in the observation of diffusion equations}},
  journal = {Journal of Mathematical Study},
  volume = {48},
  number = {4},
  pages = {330--344},
  year = {2015},
  doi = {10.4208/jms.v48n4.15.02},
  note = {\mbox{\href{https://doi.org/10.4208/jms.v48n4.15.02}{doi:\,10.4208/jms.v48n4.15.02}}. Locators follow \href{https://hal.sorbonne-universite.fr/hal-01026457v1}{HAL 01026457v1}}
}

@article{BBM,
  author = {Benabdallah, Assia and Franck Boyer and Morgan Morancey},
  title = {{A block moment method to handle spectral condensation phenomenon in parabolic control problems}},
  journal = {Annales Henri Lebesgue},
  volume = {3},
  pages = {717--793},
  year = {2020},
  doi = {10.5802/ahl.45},
  note = {\mbox{\href{https://doi.org/10.5802/ahl.45}{doi:\,10.5802/ahl.45}}}
}

@misc{Degree,
  author = {Pierluigi Benevieri and Massimo Furi and Maria Patrizia Pera and Marco Spadini},
  title = {{An introduction to topological degree in {Euclidean} spaces}},
  howpublished = {\mbox{\href{https://arxiv.org/abs/2304.06463}{arXiv:2304.06463}}},
  year = {2023},
  archivePrefix = {arXiv},
  eprint = {2304.06463}
}

@article{Bertola,
  author = {Marco Bertola},
  title = {{The Malgrange form and Fredholm determinants}},
  journal = {Symmetry, Integrability and Geometry: Methods and Applications},
  volume = {13},
  pages = {046},
  year = {2017},
  doi = {10.3842/SIGMA.2017.046},
  archivePrefix = {arXiv},
  eprint = {1703.00046},
  note = {\mbox{\href{https://doi.org/10.3842/SIGMA.2017.046}{doi:\,10.3842/SIGMA.2017.046}}, \mbox{\href{https://arxiv.org/abs/1703.00046}{arXiv:1703.00046}}}
}

@article{Binyamini,
  author = {Gal Binyamini},
  title = {{Point counting for foliations over number fields}},
  journal = {Forum of Mathematics, Pi},
  volume = {10},
  pages = {e6},
  year = {2022},
  doi = {10.1017/fmp.2021.20},
  archivePrefix = {arXiv},
  eprint = {2009.00892},
  note = {\mbox{\href{https://doi.org/10.1017/fmp.2021.20}{doi:\,10.1017/fmp.2021.20}}, \mbox{\href{https://arxiv.org/abs/2009.00892}{arXiv:2009.00892}}}
}

@article{Bornemann,
  author = {Folkmar Bornemann},
  title = {{On the numerical evaluation of Fredholm determinants}},
  journal = {Mathematics of Computation},
  volume = {79},
  number = {270},
  pages = {871--915},
  year = {2010},
  doi = {10.1090/S0025-5718-09-02280-7},
  archivePrefix = {arXiv},
  eprint = {0804.2543},
  note = {\mbox{\href{https://doi.org/10.1090/S0025-5718-09-02280-7}{doi:\,10.1090/S0025-5718-09-02280-7}}, \mbox{\href{https://arxiv.org/abs/0804.2543}{arXiv:0804.2543}}}
}

@article{BBD,
  author = {Jack Borthwick and Nabile Boussa{\"i}d and Thierry Daud{\'e}},
  title = {{Inverse {Regge} poles problem on a warped ball}},
  journal = {Inverse Problems and Imaging},
  volume = {18},
  number = {1},
  pages = {239--270},
  year = {2024},
  doi = {10.3934/ipi.2023031},
  archivePrefix = {arXiv},
  eprint = {2203.13850},
  note = {\mbox{\href{https://doi.org/10.3934/ipi.2023031}{doi:\,10.3934/ipi.2023031}}, \mbox{\href{https://arxiv.org/abs/2203.13850}{arXiv:2203.13850}}}
}

@incollection{BG2005,
  author = {A. B{\"o}ttcher and S. M. Grudsky},
  title = {{Singular values}},
  booktitle = {Spectral Properties of Banded Toeplitz Matrices},
  series = {Other Titles in Applied Mathematics},
  volume = {96},
  chapter = {9},
  pages = {211--243},
  publisher = {Society for Industrial and Applied Mathematics},
  year = {2005},
  isbn = {9780898715996},
  doi = {10.1137/1.9780898717853.ch9},
  note = {\mbox{\href{https://doi.org/10.1137/1.9780898717853.ch9}{doi:\,10.1137/1.9780898717853.ch9}}}
}

@article{Bott,
  author = {Albrecht B{\"o}ttcher},
  title = {{Borodin--Okounkov and Szeg{\H o} for Toeplitz operators on model spaces}},
  journal = {Integral Equations and Operator Theory},
  volume = {78},
  number = {3},
  pages = {407--414},
  year = {2014},
  doi = {10.1007/s00020-013-2118-5},
  archivePrefix = {arXiv},
  eprint = {1307.0329},
  note = {\mbox{\href{https://doi.org/10.1007/s00020-013-2118-5}{doi:\,10.1007/s00020-013-2118-5}}, \mbox{\href{https://arxiv.org/abs/1307.0329}{arXiv:1307.0329}}}
}

@article{CGL,
  author = {Mattia Cafasso and Pavlo Gavrylenko and Oleg Lisovyy},
  title = {{Tau functions as Widom constants}},
  journal = {Communications in Mathematical Physics},
  volume = {365},
  number = {2},
  pages = {741--772},
  year = {2019},
  doi = {10.1007/s00220-018-3230-9},
  archivePrefix = {arXiv},
  eprint = {1712.08546},
  note = {\mbox{\href{https://doi.org/10.1007/s00220-018-3230-9}{doi:\,10.1007/s00220-018-3230-9}}, \mbox{\href{https://arxiv.org/abs/1712.08546}{arXiv:1712.08546}}}
}

@article{Carleson1962,
  author = {Lennart Carleson},
  title = {{Interpolations by bounded analytic functions and the corona problem}},
  journal = {Annals of Mathematics},
  volume = {76},
  number = {3},
  pages = {547--559},
  year = {1962},
  doi = {10.2307/1970375},
  note = {\mbox{\href{https://doi.org/10.2307/1970375}{doi:\,10.2307/1970375}}}
}

@article{CF,
  author = {Laura Christian and Jim Freudenberg},
  title = {{Limits on achievable robustness against coprime factor uncertainty}},
  journal = {Automatica},
  volume = {30},
  number = {11},
  pages = {1693--1702},
  year = {1994},
  doi = {10.1016/0005-1098(94)90072-8},
  note = {\mbox{\href{https://doi.org/10.1016/0005-1098(94)90072-8}{doi:\,10.1016/0005-1098(94)90072-8}}}
}

@article{CC,
  author = {T. J. Christiansen and T. Cunningham},
  title = {{Singularities and asymptotic distribution of resonances for {Schr\"odinger} operators in one dimension}},
  journal = {Asymptotic Analysis},
  volume = {143},
  number = {1},
  pages = {619--640},
  year = {2025},
  doi = {10.3233/asy-241928},
  archivePrefix = {arXiv},
  eprint = {2311.00804},
  note = {\mbox{\href{https://doi.org/10.3233/asy-241928}{doi:\,10.3233/asy-241928}}. Citations follow \mbox{\href{https://arxiv.org/abs/2311.00804}{arXiv:2311.00804}}}
}

@article{Cox,
  author = {Steven J. Cox and Michael L. Overton},
  title = {{Perturbing the critically damped wave equation}},
  journal = {SIAM Journal on Applied Mathematics},
  volume = {56},
  number = {5},
  pages = {1353--1362},
  year = {1996},
  doi = {10.1137/S0036139994277403},
  note = {\mbox{\href{https://doi.org/10.1137/S0036139994277403}{doi:\,10.1137/S0036139994277403}}}
}

@article{CZ,
  author = {Steven J. Cox and Enrique Zuazua},
  title = {{The rate at which energy decays in a damped string}},
  journal = {Communications in Partial Differential Equations},
  volume = {19},
  number = {1--2},
  pages = {213--243},
  year = {1994},
  doi = {10.1080/03605309408821015},
  note = {\mbox{\href{https://doi.org/10.1080/03605309408821015}{doi:\,10.1080/03605309408821015}}}
}

@article{Curtain,
  author = {Ruth F. Curtain},
  title = {{Robust stabilizability of normalized coprime factors: the infinite-dimensional case}},
  journal = {International Journal of Control},
  volume = {51},
  number = {6},
  pages = {1173--1190},
  year = {1990},
  doi = {10.1080/00207179008934125},
  note = {\mbox{\href{https://doi.org/10.1080/00207179008934125}{doi:\,10.1080/00207179008934125}}}
}

@article{Davidson2012,
  author = {Kenneth R. Davidson},
  title = {{The mathematical legacy of William Arveson}},
  journal = {Journal of Operator Theory},
  volume = {68},
  number = {2},
  pages = {307--334},
  year = {2012},
  url = {https://jot.theta.ro/jot/archive/2012-068-002/2012-068-002-001.html},
  note = {\href{https://jot.theta.ro/jot/archive/2012-068-002/2012-068-002-001.html}{Journal record}}
}

@article{Derpich2021,
  author = {M. S. Derpich and M. M{\"u}ller and J. {\O}stergaard},
  title = {{The entropy gain of linear systems and some of its implications}},
  journal = {Entropy},
  volume = {23},
  number = {8},
  pages = {947},
  year = {2021},
  doi = {10.3390/e23080947},
  note = {\mbox{\href{https://doi.org/10.3390/e23080947}{doi:\,10.3390/e23080947}}}
}

@article{DH,
  author = {Oles Dobosevych and Rostyslav Hryniv},
  title = {{Direct and inverse spectral problems for rank-one perturbations of self-adjoint operators}},
  journal = {Integral Equations and Operator Theory},
  volume = {93},
  number = {2},
  pages = {18},
  year = {2021},
  doi = {10.1007/s00020-021-02630-y},
  archivePrefix = {arXiv},
  eprint = {2007.08841},
  note = {\mbox{\href{https://doi.org/10.1007/s00020-021-02630-y}{doi:\,10.1007/s00020-021-02630-y}}, \mbox{\href{https://arxiv.org/abs/2007.08841}{arXiv:2007.08841}}}
}

@misc{Dogan,
  author = {Mahmut Levent Do{\u g}an and Elias Tsigaridas and Zafeirakis Zafeirakopoulos},
  title = {{Resultant multiplicity via projective degrees and applications to tensor eigenvalues}},
  howpublished = {\mbox{\href{https://arxiv.org/abs/2609.01268}{arXiv:2609.01268}}},
  year = {2026},
  archivePrefix = {arXiv},
  eprint = {2609.01268}
}

@article{Dolecki,
  author = {Szymon Dolecki},
  title = {{Observability for the one-dimensional heat equation}},
  journal = {Studia Mathematica},
  volume = {48},
  number = {3},
  pages = {291--305},
  year = {1973},
  doi = {10.4064/sm-48-3-291-305},
  note = {\mbox{\href{https://doi.org/10.4064/sm-48-3-291-305}{doi:\,10.4064/sm-48-3-291-305}}}
}

@incollection{DouglasSarkar2010,
  author = {R. G. Douglas and J. Sarkar},
  title = {{A note on semi-Fredholm Hilbert modules}},
  editor = {Joseph A. Ball and Vladimir Bolotnikov and Leiba Rodman and J. William Helton and Ilya M. Spitkovsky},
  booktitle = {Topics in Operator Theory, Vol. 1: Operators, Matrices and Analytic Functions},
  series = {Operator Theory: Advances and Applications},
  volume = {202},
  pages = {143--150},
  publisher = {Birkh{\"a}user},
  year = {2010},
  doi = {10.1007/978-3-0346-0158-0_8},
  archivePrefix = {arXiv},
  eprint = {0902.4714},
  note = {\mbox{\href{https://doi.org/10.1007/978-3-0346-0158-0_8}{doi:\,10.1007/978-3-0346-0158-0\_8}}, \mbox{\href{https://arxiv.org/abs/0902.4714}{arXiv:0902.4714}}}
}

@book{Duren1970,
  author = {Peter L. Duren},
  title = {{Theory of {$H^p$} Spaces}},
  series = {Pure and Applied Mathematics},
  volume = {38},
  publisher = {Academic Press},
  address = {New York},
  year = {1970},
  isbn = {9780122251504},
  url = {https://shop.elsevier.com/books/theory-of-h-superscript-p-spaces/duren/978-0-12-225150-4},
  note = {\href{https://shop.elsevier.com/books/theory-of-h-superscript-p-spaces/duren/978-0-12-225150-4}{Publisher}}
}

@phdthesis{Flores,
  author = {Flores Becerra, Georgina},
  title = {{Algoritmos secuenciales y paralelos para la resoluci{\'o}n del problema inverso de valores singulares}},
  school = {Universitat Polit{\`e}cnica de Val{\`e}ncia},
  year = {2006},
  url = {https://documat.unirioja.es/servlet/tesis?codigo=19824},
  note = {\href{https://documat.unirioja.es/servlet/tesis?codigo=19824}{Thesis record}. Citations follow the November 2005 manuscript, \S5.1}
}

@incollection{FS,
  author = {Marie Frentz and Amol Sasane},
  title = {{A subalgebra of the {Hardy} algebra relevant in control theory and its algebraic-analytic properties}},
  editor = {Ronald G. Douglas and Steven G. Krantz and Eric T. Sawyer and Sergei Treil and Brett D. Wick},
  booktitle = {The Corona Problem: Connections Between Operator Theory, Function Theory, and Geometry},
  series = {Fields Institute Communications},
  volume = {72},
  pages = {85--106},
  publisher = {Springer},
  year = {2014},
  doi = {10.1007/978-1-4939-1255-1_5},
  archivePrefix = {arXiv},
  eprint = {1305.1452},
  note = {\mbox{\href{https://doi.org/10.1007/978-1-4939-1255-1_5}{doi:\,10.1007/978-1-4939-1255-1\_5}}. Citations follow \mbox{\href{https://arxiv.org/abs/1305.1452}{arXiv:1305.1452}}}
}

@article{FHRT1,
  author = {Emmanuel Fricain and Andreas Hartmann and William T. Ross and Dan Timotin},
  title = {{Sharp estimates of the solutions to {B\'ezout}'s polynomial equation and a corona theorem}},
  journal = {The Journal of Geometric Analysis},
  volume = {33},
  number = {8},
  pages = {256},
  year = {2023},
  doi = {10.1007/s12220-023-01315-9},
  archivePrefix = {arXiv},
  eprint = {2205.00740},
  note = {\mbox{\href{https://doi.org/10.1007/s12220-023-01315-9}{doi:\,10.1007/s12220-023-01315-9}}. Citations follow \mbox{\href{https://arxiv.org/abs/2205.00740}{arXiv:2205.00740}}}
}

@misc{FHRT2,
  author = {Emmanuel Fricain and Andreas Hartmann and William T. Ross and Dan Timotin},
  title = {{An analytic approach to estimating the solutions of {B\'ezout}'s polynomial identity}},
  howpublished = {\mbox{\href{https://arxiv.org/abs/2310.12734v3}{arXiv:2310.12734v3}}},
  year = {2024},
  archivePrefix = {arXiv},
  eprint = {2310.12734v3}
}

@article{Fuchs,
  author = {Jacob Fuchs and J{\"o}rg Main and Holger Cartarius and G{\"u}nter Wunner},
  title = {{Harmonic inversion analysis of exceptional points in resonance spectra}},
  journal = {Journal of Physics A: Mathematical and Theoretical},
  volume = {47},
  number = {12},
  pages = {125304},
  year = {2014},
  doi = {10.1088/1751-8113/47/12/125304},
  archivePrefix = {arXiv},
  eprint = {1402.4032},
  note = {\mbox{\href{https://doi.org/10.1088/1751-8113/47/12/125304}{doi:\,10.1088/1751-8113/47/12/125304}}. Citations follow \mbox{\href{https://arxiv.org/abs/1402.4032}{arXiv:1402.4032}}, pp.~8--13}
}

@article{Fuhr,
  author = {Paul A. Fuhrmann},
  title = {{A duality theory for robust stabilization and model reduction}},
  journal = {Linear Algebra and its Applications},
  volume = {203--204},
  pages = {471--578},
  year = {1994},
  doi = {10.1016/0024-3795(94)90214-3},
  note = {\mbox{\href{https://doi.org/10.1016/0024-3795(94)90214-3}{doi:\,10.1016/0024-3795(94)90214-3}}}
}

@article{FD,
  author = {Paul A. Fuhrmann and Biswa N. Datta},
  title = {{On {Bezoutians}, {Van der Monde} matrices, and the {Lienard--Chipart} stability criterion}},
  journal = {Linear Algebra and its Applications},
  volume = {120},
  pages = {23--37},
  year = {1989},
  doi = {10.1016/0024-3795(89)90367-4},
  note = {\mbox{\href{https://doi.org/10.1016/0024-3795(89)90367-4}{doi:\,10.1016/0024-3795(89)90367-4}}}
}

@book{GKZBook,
  author = {Israel M. Gelfand and Mikhail M. Kapranov and Andrei V. Zelevinsky},
  title = {{Discriminants, Resultants, and Multidimensional Determinants}},
  series = {Mathematics: Theory \& Applications},
  publisher = {Birkh{\"a}user},
  address = {Boston},
  year = {1994},
  doi = {10.1007/978-0-8176-4771-1},
  note = {\mbox{\href{https://doi.org/10.1007/978-0-8176-4771-1}{doi:\,10.1007/978-0-8176-4771-1}}}
}

@article{GS,
  author = {T. T. Georgiou and M. C. Smith},
  title = {{Optimal robustness in the gap metric}},
  journal = {IEEE Transactions on Automatic Control},
  volume = {35},
  number = {6},
  pages = {673--686},
  year = {1990},
  doi = {10.1109/9.53546},
  note = {\mbox{\href{https://doi.org/10.1109/9.53546}{doi:\,10.1109/9.53546}}}
}

@misc{GG,
  author = {Patrick G{\'e}rard and Sandrine Grellier},
  title = {{Multiple singular values of {Hankel} operators}},
  howpublished = {\mbox{\href{https://arxiv.org/abs/1402.1716}{arXiv:1402.1716}}},
  year = {2014},
  archivePrefix = {arXiv},
  eprint = {1402.1716}
}

@book{GGbook,
  author = {Patrick G{\'e}rard and Sandrine Grellier},
  title = {{The cubic {Szeg\H{o}} equation and {Hankel} operators}},
  series = {Ast{\'e}risque},
  number = {389},
  publisher = {Soci{\'e}t{\'e} Math{\'e}matique de France},
  year = {2017},
  isbn = {9782856298541},
  doi = {10.24033/ast.1014},
  archivePrefix = {arXiv},
  eprint = {1508.06814},
  note = {\mbox{\href{https://doi.org/10.24033/ast.1014}{doi:\,10.24033/ast.1014}}, \mbox{\href{https://arxiv.org/abs/1508.06814}{arXiv:1508.06814}}}
}

@article{GPdisc,
  author = {Patrick G{\'e}rard and Alexander Pushnitski},
  title = {{Inverse spectral theory for a class of non-compact {Hankel} operators}},
  journal = {Mathematika},
  volume = {65},
  number = {1},
  pages = {132--156},
  year = {2019},
  doi = {10.1112/S0025579318000281},
  archivePrefix = {arXiv},
  eprint = {1803.06169},
  note = {\mbox{\href{https://doi.org/10.1112/S0025579318000281}{doi:\,10.1112/S0025579318000281}}, \mbox{\href{https://arxiv.org/abs/1803.06169}{arXiv:1803.06169}}}
}

@article{GPline,
  author = {Patrick G{\'e}rard and Alexander Pushnitski},
  title = {{An inverse problem for {Hankel} operators and turbulent solutions of the cubic {Szeg\H{o}} equation on the line}},
  journal = {Journal of the European Mathematical Society},
  volume = {27},
  number = {11},
  pages = {4591--4648},
  year = {2025},
  doi = {10.4171/JEMS/1457},
  archivePrefix = {arXiv},
  eprint = {2202.03783},
  note = {\mbox{\href{https://doi.org/10.4171/JEMS/1457}{doi:\,10.4171/JEMS/1457}}, \mbox{\href{https://arxiv.org/abs/2202.03783}{arXiv:2202.03783}}}
}

@article{GPX,
  author = {S. P. Glasby and Cheryl E. Praeger and Binzhou Xia},
  title = {{Decomposing modular tensor products, and periodicity of {Jordan} partitions}},
  journal = {Journal of Algebra},
  volume = {450},
  pages = {570--587},
  year = {2016},
  doi = {10.1016/j.jalgebra.2015.11.025},
  archivePrefix = {arXiv},
  eprint = {1401.2748v3},
  note = {\mbox{\href{https://doi.org/10.1016/j.jalgebra.2015.11.025}{doi:\,10.1016/j.jalgebra.2015.11.025}}. Citations follow \mbox{\href{https://arxiv.org/abs/1401.2748v3}{arXiv:1401.2748v3}}}
}

@techreport{Glover,
  author = {Keith Glover},
  title = {{A tutorial on {Hankel}-norm approximations}},
  number = {WP-89-079},
  institution = {International Institute for Applied Systems Analysis},
  year = {1989},
  url = {https://pure.iiasa.ac.at/id/eprint/3265/7/WP-89-079.pdf},
  note = {\href{https://pure.iiasa.ac.at/id/eprint/3265/7/WP-89-079.pdf}{Working paper}}
}

@article{GM,
  author = {Keith Glover and Duncan McFarlane},
  title = {{Robust stabilization of normalized coprime factor plant descriptions with {$H^\infty$}-bounded uncertainty}},
  journal = {IEEE Transactions on Automatic Control},
  volume = {34},
  number = {8},
  pages = {821--830},
  year = {1989},
  doi = {10.1109/9.29424},
  note = {\mbox{\href{https://doi.org/10.1109/9.29424}{doi:\,10.1109/9.29424}}}
}

@article{GKK1996,
  author = {I. Gohberg and M. A. Kaashoek and J. Kos},
  title = {{The asymptotic behavior of the singular values of matrix powers and applications}},
  journal = {Linear Algebra and its Applications},
  volume = {245},
  pages = {55--76},
  year = {1996},
  doi = {10.1016/0024-3795(96)82454-2},
  note = {\mbox{\href{https://doi.org/10.1016/0024-3795(96)82454-2}{doi:\,10.1016/0024-3795(96)82454-2}}}
}

@article{GohbergLerer1978,
  author = {I. C. Gohberg and L. E. Lerer},
  title = {{Resultant operators of a pair of analytic functions}},
  journal = {Proceedings of the American Mathematical Society},
  volume = {72},
  number = {1},
  pages = {65--73},
  year = {1978},
  doi = {10.1090/S0002-9939-1978-0493487-8},
  note = {\mbox{\href{https://doi.org/10.1090/S0002-9939-1978-0493487-8}{doi:\,10.1090/S0002-9939-1978-0493487-8}}}
}

@article{GrayHashimoto2008,
  author = {R. M. Gray and T. Hashimoto},
  title = {{A note on rate-distortion functions for nonstationary Gaussian autoregressive processes}},
  journal = {IEEE Transactions on Information Theory},
  volume = {54},
  number = {3},
  pages = {1319--1322},
  year = {2008},
  doi = {10.1109/TIT.2007.915713},
  archivePrefix = {arXiv},
  eprint = {cs/0702150},
  note = {\mbox{\href{https://doi.org/10.1109/TIT.2007.915713}{doi:\,10.1109/TIT.2007.915713}}, \mbox{\href{https://arxiv.org/abs/cs/0702150}{arXiv:cs/0702150}}}
}

@article{Delay,
  author = {Suat Gumussoy},
  title = {{Coprime-inner/outer factorization of {SISO} time-delay systems and {FIR} structure of their optimal {$H^\infty$} controllers}},
  journal = {International Journal of Robust and Nonlinear Control},
  volume = {22},
  number = {9},
  pages = {981--998},
  year = {2012},
  doi = {10.1002/rnc.1740},
  archivePrefix = {arXiv},
  eprint = {2003.10044},
  note = {\mbox{\href{https://doi.org/10.1002/rnc.1740}{doi:\,10.1002/rnc.1740}}, \mbox{\href{https://arxiv.org/abs/2003.10044}{arXiv:2003.10044}}}
}

@article{GustafssonTkachev2009,
  author = {B. Gustafsson and V. G. Tkachev},
  title = {{The resultant on compact Riemann surfaces}},
  journal = {Communications in Mathematical Physics},
  volume = {286},
  number = {1},
  pages = {313--358},
  year = {2009},
  doi = {10.1007/s00220-008-0622-2},
  archivePrefix = {arXiv},
  eprint = {0710.2326},
  note = {\mbox{\href{https://doi.org/10.1007/s00220-008-0622-2}{doi:\,10.1007/s00220-008-0622-2}}, \mbox{\href{https://arxiv.org/abs/0710.2326}{arXiv:0710.2326}}. Locators follow the preprint}
}

@article{HJPP,
  author = {Bernhard H. Haak and Birgit Jacob and Jonathan R. Partington and Sandra Pott},
  title = {{Admissibility and controllability of diagonal {Volterra} equations with scalar inputs}},
  journal = {Journal of Differential Equations},
  volume = {246},
  number = {11},
  pages = {4423--4440},
  year = {2009},
  doi = {10.1016/j.jde.2009.02.004},
  archivePrefix = {arXiv},
  eprint = {0803.0897},
  note = {\mbox{\href{https://doi.org/10.1016/j.jde.2009.02.004}{doi:\,10.1016/j.jde.2009.02.004}}, \mbox{\href{https://arxiv.org/abs/0803.0897}{arXiv:0803.0897}}, preprint author order differs}
}

@article{HL,
  author = {G. H. Hardy and J. E. Littlewood},
  title = {{Notes on the theory of series ({XXIV}): a curious power-series}},
  journal = {Proceedings of the Cambridge Philosophical Society},
  volume = {42},
  number = {2},
  pages = {85--90},
  year = {1946},
  doi = {10.1017/S0305004100022805},
  note = {\mbox{\href{https://doi.org/10.1017/S0305004100022805}{doi:\,10.1017/S0305004100022805}}}
}

@article{HW,
  author = {Michael Hartz and Brett D. Wick},
  title = {{Ideal membership in {$H^\infty$}: {Toeplitz} corona approach}},
  journal = {Integral Equations and Operator Theory},
  volume = {90},
  number = {6},
  pages = {66},
  year = {2018},
  doi = {10.1007/s00020-018-2488-9},
  archivePrefix = {arXiv},
  eprint = {1709.07939v2},
  note = {\mbox{\href{https://doi.org/10.1007/s00020-018-2488-9}{doi:\,10.1007/s00020-018-2488-9}}. Citations follow \mbox{\href{https://arxiv.org/abs/1709.07939v2}{arXiv:1709.07939v2}}}
}

@article{HashimotoArimoto1980,
  author = {T. Hashimoto and S. Arimoto},
  title = {{On the rate-distortion function for the nonstationary Gaussian autoregressive process}},
  journal = {IEEE Transactions on Information Theory},
  volume = {26},
  number = {4},
  pages = {478--480},
  year = {1980},
  doi = {10.1109/TIT.1980.1056214},
  note = {\mbox{\href{https://doi.org/10.1109/TIT.1980.1056214}{doi:\,10.1109/TIT.1980.1056214}}}
}

@techreport{HR,
  author = {Georg Heinig and Karla Rost},
  title = {{Bezoutians}},
  number = {09},
  type = {Preprint},
  institution = {Chemnitz University of Technology},
  year = {2008},
  url = {https://www.tu-chemnitz.de/mathematik/preprint/2008/PREPRINT_09.pdf},
  note = {\href{https://www.tu-chemnitz.de/mathematik/preprint/2008/PREPRINT_09.pdf}{Full text}, Proposition~9.1, p.~54}
}

@article{HJM,
  author = {E. Hern{\'a}ndez and A. J{\'a}uregui and A. Mondrag{\'o}n},
  title = {{Jordan blocks and {Gamow--Jordan} eigenfunctions associated with a degeneracy of unbound states}},
  journal = {Physical Review A},
  volume = {67},
  number = {2},
  pages = {022721},
  year = {2003},
  doi = {10.1103/physreva.67.022721},
  archivePrefix = {arXiv},
  eprint = {quant-ph/0204084},
  note = {\mbox{\href{https://doi.org/10.1103/physreva.67.022721}{doi:\,10.1103/physreva.67.022721}}, \mbox{\href{https://arxiv.org/abs/quant-ph/0204084}{arXiv:quant-ph/0204084}}, earlier title}
}

@article{JP,
  author = {Birgit Jacob and Jonathan R. Partington},
  title = {{On controllability of diagonal systems with one-dimensional input space}},
  journal = {Systems \& Control Letters},
  volume = {55},
  number = {4},
  pages = {321--328},
  year = {2006},
  doi = {10.1016/j.sysconle.2005.08.008},
  note = {\mbox{\href{https://doi.org/10.1016/j.sysconle.2005.08.008}{doi:\,10.1016/j.sysconle.2005.08.008}}. Locator follows the \href{https://www.academia.edu/14157900/On_controllability_of_diagonal_systems_with_one_dimensional_input_space}{manuscript of 14 May 2004}}
}

@article{JPP,
  author = {Birgit Jacob and Jonathan R. Partington and Sandra Pott},
  title = {{Weighted interpolation in {Paley--Wiener} spaces and finite-time controllability}},
  journal = {Journal of Functional Analysis},
  volume = {259},
  number = {9},
  pages = {2424--2436},
  year = {2010},
  doi = {10.1016/j.jfa.2010.06.014},
  note = {\mbox{\href{https://doi.org/10.1016/j.jfa.2010.06.014}{doi:\,10.1016/j.jfa.2010.06.014}}}
}

@misc{Janson,
  author = {Svante Janson},
  title = {{Resultant and discriminant of polynomials}},
  howpublished = {Uppsala University, \href{https://people.kth.se/~jockum/Janson_Diskriminanter.pdf}{notes revised 16 August}},
  year = {2010},
  url = {https://people.kth.se/~jockum/Janson_Diskriminanter.pdf}
}

@article{KN,
  author = {Jens Kaad and Ryszard Nest},
  title = {{Canonical holomorphic sections of determinant line bundles}},
  journal = {Journal f{\"u}r die reine und angewandte Mathematik},
  volume = {746},
  pages = {67--116},
  year = {2019},
  doi = {10.1515/crelle-2015-0114},
  archivePrefix = {arXiv},
  eprint = {1403.7937},
  note = {\mbox{\href{https://doi.org/10.1515/crelle-2015-0114}{doi:\,10.1515/crelle-2015-0114}}, \mbox{\href{https://arxiv.org/abs/1403.7937}{arXiv:1403.7937}}}
}

@article{KaadNest,
  author = {Jens Kaad and Ryszard Nest},
  title = {{Tate tame symbol and the joint torsion of commuting operators}},
  journal = {Annals of K-Theory},
  volume = {5},
  number = {2},
  pages = {181--211},
  year = {2020},
  doi = {10.2140/akt.2020.5.181},
  archivePrefix = {arXiv},
  eprint = {1408.3851},
  note = {\mbox{\href{https://doi.org/10.2140/akt.2020.5.181}{doi:\,10.2140/akt.2020.5.181}}. Citations follow \mbox{\href{https://arxiv.org/abs/1408.3851}{arXiv:1408.3851}}}
}

@article{Kon1986Haifa,
  author = {B. A. Kon},
  title = {{Perturbed and mixed Toeplitz matrices as generalization of the resultant matrix}},
  journal = {Linear Algebra and its Applications},
  volume = {80},
  pages = {221--224},
  year = {1986},
  relateddoi = {10.1016/0024-3795(86)90284-3},
  url = {https://math.haifa.ac.il/yair/WEBPAGE-AFTER-200915/haifa-1985-matrix-conf.pdf},
  note = {In A.~Berman, Y.~Censor, and H.~Schneider, \href{https://math.haifa.ac.il/yair/WEBPAGE-AFTER-200915/haifa-1985-matrix-conf.pdf}{Haifa 1985 Conference on Matrix Theory}, pp.~173--260. Conference report, \mbox{\href{https://doi.org/10.1016/0024-3795(86)90284-3}{doi:\,10.1016/0024-3795(86)90284-3}}}
}

@article{KonLerer1986,
  author = {B. A. Kon and L. E. Lerer},
  title = {{Resultant operators for analytic functions in a simple-connected domain}},
  journal = {Integral Equations and Operator Theory},
  volume = {9},
  number = {1},
  pages = {106--120},
  year = {1986},
  doi = {10.1007/BF01257064},
  note = {\mbox{\href{https://doi.org/10.1007/BF01257064}{doi:\,10.1007/BF01257064}}}
}

@article{Kor,
  author = {Evgeny Korotyaev},
  title = {{Estimates of {1D} resonances in terms of potentials}},
  journal = {Journal d'Analyse Math{\'e}matique},
  volume = {130},
  number = {1},
  pages = {151--166},
  year = {2016},
  doi = {10.1007/s11854-016-0032-x},
  archivePrefix = {arXiv},
  eprint = {1209.2109v2},
  note = {\mbox{\href{https://doi.org/10.1007/s11854-016-0032-x}{doi:\,10.1007/s11854-016-0032-x}}. Citations follow \mbox{\href{https://arxiv.org/abs/1209.2109v2}{arXiv:1209.2109v2}}}
}

@article{KorV,
  author = {Evgeny Korotyaev},
  title = {{Discretization of inverse scattering on a half line}},
  journal = {Mathematische Nachrichten},
  volume = {296},
  number = {11},
  pages = {5322--5345},
  year = {2023},
  doi = {10.1002/mana.202200236},
  archivePrefix = {arXiv},
  eprint = {2007.07870v2},
  note = {\mbox{\href{https://doi.org/10.1002/mana.202200236}{doi:\,10.1002/mana.202200236}}. Citations follow \mbox{\href{https://arxiv.org/abs/2007.07870v2}{arXiv:2007.07870v2}}}
}

@article{Kink,
  author = {Micha{\l} Kowalczyk and Yvan Martel and Claudio Mu{\~n}oz},
  title = {{Kink dynamics in the {$\phi^4$} model: asymptotic stability for odd perturbations in the energy space}},
  journal = {Journal of the American Mathematical Society},
  volume = {30},
  number = {3},
  pages = {769--798},
  year = {2017},
  doi = {10.1090/jams/870},
  archivePrefix = {arXiv},
  eprint = {1506.07420},
  note = {\mbox{\href{https://doi.org/10.1090/jams/870}{doi:\,10.1090/jams/870}}, \mbox{\href{https://arxiv.org/abs/1506.07420}{arXiv:1506.07420}}}
}

@article{GesztesyTkachenkoHill,
  author = {Fritz Gesztesy and Vadim Tkachenko},
  title = {{A criterion for Hill operators to be spectral operators of scalar type}},
  journal = {Journal d'Analyse Math{\'e}matique},
  volume = {107},
  pages = {287--353},
  year = {2009},
  doi = {10.1007/s11854-009-0012-5},
  archivePrefix = {arXiv},
  eprint = {math/0610502},
  note = {\mbox{\href{https://doi.org/10.1007/s11854-009-0012-5}{doi:\,10.1007/s11854-009-0012-5}}, \mbox{\href{https://arxiv.org/abs/math/0610502}{arXiv:math/0610502}}}
}

@article{Kuchment,
  author = {Peter Kuchment},
  title = {{An overview of periodic elliptic operators}},
  journal = {Bulletin of the American Mathematical Society},
  volume = {53},
  number = {3},
  pages = {343--414},
  year = {2016},
  doi = {10.1090/bull/1528},
  archivePrefix = {arXiv},
  eprint = {1510.00971},
  note = {\mbox{\href{https://doi.org/10.1090/bull/1528}{doi:\,10.1090/bull/1528}}, \mbox{\href{https://arxiv.org/abs/1510.00971}{arXiv:1510.00971}}}
}

@article{Leech2014,
  author = {R. B. Leech},
  title = {{Factorization of analytic functions and operator inequalities}},
  journal = {Integral Equations and Operator Theory},
  volume = {78},
  number = {1},
  pages = {71--73},
  year = {2014},
  doi = {10.1007/s00020-013-2107-8},
  note = {\mbox{\href{https://doi.org/10.1007/s00020-013-2107-8}{doi:\,10.1007/s00020-013-2107-8}}}
}

@article{LererWoerdeman1987I,
  author = {L. Lerer and H. J. Woerdeman},
  title = {{Resultant operators and the Bezout equation for analytic matrix functions, I}},
  journal = {Journal of Mathematical Analysis and Applications},
  volume = {125},
  number = {2},
  pages = {531--552},
  year = {1987},
  doi = {10.1016/0022-247X(87)90105-3},
  note = {\mbox{\href{https://doi.org/10.1016/0022-247X(87)90105-3}{doi:\,10.1016/0022-247X(87)90105-3}}}
}

@article{LererWoerdeman1987II,
  author = {L. Lerer and H. J. Woerdeman},
  title = {{Resultant operators and the Bezout equation for analytic matrix functions, II}},
  journal = {Journal of Mathematical Analysis and Applications},
  volume = {125},
  number = {2},
  pages = {553--567},
  year = {1987},
  doi = {10.1016/0022-247X(87)90106-5},
  note = {\mbox{\href{https://doi.org/10.1016/0022-247X(87)90106-5}{doi:\,10.1016/0022-247X(87)90106-5}}}
}

@article{Letrouit,
  author = {Cyril Letrouit},
  title = {{From internal to pointwise control for the {1D} heat equation and minimal control time}},
  journal = {Systems \& Control Letters},
  volume = {133},
  pages = {104549},
  year = {2019},
  doi = {10.1016/j.sysconle.2019.104549},
  archivePrefix = {arXiv},
  eprint = {2002.02398},
  note = {\mbox{\href{https://doi.org/10.1016/j.sysconle.2019.104549}{doi:\,10.1016/j.sysconle.2019.104549}}. Citations follow \mbox{\href{https://arxiv.org/abs/2002.02398}{arXiv:2002.02398}}, Theorem~4}
}

@article{Lissy,
  author = {Pierre Lissy},
  title = {{The cost of the control in the case of a minimal time of control: the example of the one-dimensional heat equation}},
  journal = {Journal of Mathematical Analysis and Applications},
  volume = {451},
  number = {1},
  pages = {497--507},
  year = {2017},
  doi = {10.1016/j.jmaa.2017.01.096},
  note = {\mbox{\href{https://doi.org/10.1016/j.jmaa.2017.01.096}{doi:\,10.1016/j.jmaa.2017.01.096}}}
}

@incollection{Lub,
  author = {Doron S. Lubinsky},
  title = {{A survey of {Erd\H{o}s--Szekeres} products}},
  editor = {Panos M. Pardalos and Themistocles M. Rassias},
  booktitle = {Geometry and Non-Convex Optimization},
  series = {Springer Optimization and Its Applications},
  volume = {223},
  pages = {293--314},
  publisher = {Springer},
  year = {2025},
  doi = {10.1007/978-3-031-87057-6_12},
  note = {\mbox{\href{https://doi.org/10.1007/978-3-031-87057-6_12}{doi:\,10.1007/978-3-031-87057-6\_12}}}
}

@article{Ludlage2003,
  author = {J. H. A. Ludlage and S. Weiland and A. A. Stoorvogel and T. A. C. P. M. Backx},
  title = {{Finite-time behavior of inner systems}},
  journal = {IEEE Transactions on Automatic Control},
  volume = {48},
  number = {7},
  pages = {1134--1149},
  year = {2003},
  doi = {10.1109/TAC.2003.814108},
  note = {\mbox{\href{https://doi.org/10.1109/TAC.2003.814108}{doi:\,10.1109/TAC.2003.814108}}}
}

@article{Mir09,
  author = {L. A. Mironovskii},
  title = {{Linear systems with multiple singular values}},
  journal = {Automation and Remote Control},
  volume = {70},
  number = {1},
  pages = {43--63},
  year = {2009},
  doi = {10.1134/S0005117909010044},
  note = {\mbox{\href{https://doi.org/10.1134/S0005117909010044}{doi:\,10.1134/S0005117909010044}}. Locators follow the \href{https://www.mathnet.ru/eng/at8}{Russian original}, \emph{Avtomatika i Telemekhanika}, (1):51--73, 2009}
}

@article{MK10,
  author = {L. A. Mironovskii and I. R. Kurmaev},
  title = {{Synthesis of trisingular dynamical systems}},
  journal = {Informatsionno-Upravliaiushchie Sistemy, no.~6},
  pages = {77--85},
  year = {2010},
  url = {https://www.i-us.ru/index.php/ius/article/download/14283/14300},
  note = {\href{https://www.i-us.ru/index.php/ius/article/download/14283/14300}{Russian original} (title translated)}
}

@article{MS07,
  author = {L. A. Mironovskii and D. V. Shintyakov},
  title = {{Frequency characteristics of phase-shifting and bisingular systems}},
  journal = {Informatsionno-Upravliaiushchie Sistemy, no.~5},
  pages = {36--41},
  year = {2007},
  url = {https://www.i-us.ru/index.php/ius/article/download/14698/14689},
  note = {\href{https://www.i-us.ru/index.php/ius/article/download/14698/14689}{Russian original} (title translated)}
}

@article{MS13,
  author = {L. A. Mironovskii and T. N. Solov'eva},
  title = {{Analysis and synthesis of modally balanced systems}},
  journal = {Automation and Remote Control},
  volume = {74},
  number = {4},
  pages = {588--603},
  year = {2013},
  doi = {10.1134/S0005117913040036},
  note = {\mbox{\href{https://doi.org/10.1134/S0005117913040036}{doi:\,10.1134/S0005117913040036}}}
}

@article{Moro,
  author = {Julio Moro and Froil{\'a}n M. Dopico},
  title = {{Low rank perturbation of {Jordan} structure}},
  journal = {SIAM Journal on Matrix Analysis and Applications},
  volume = {25},
  number = {2},
  pages = {495--506},
  year = {2003},
  doi = {10.1137/S0895479802417118},
  note = {\mbox{\href{https://doi.org/10.1137/S0895479802417118}{doi:\,10.1137/S0895479802417118}}}
}

@article{MortiniNicolau04,
  author = {Raymond Mortini and Artur Nicolau},
  title = {{{Frostman} shifts of inner functions}},
  journal = {Journal d'Analyse Math{\'e}matique},
  volume = {92},
  number = {1},
  pages = {285--326},
  year = {2004},
  doi = {10.1007/BF02787765},
  note = {\mbox{\href{https://doi.org/10.1007/BF02787765}{doi:\,10.1007/BF02787765}}}
}

@misc{DLMF,
  author = {{National Institute of Standards and Technology}},
  title = {{Digital Library of Mathematical Functions}},
  howpublished = {Version 1.2.9, \href{https://dlmf.nist.gov/2.10.E1}{2.10.1}, \href{https://dlmf.nist.gov/18.12}{18.12}, \href{https://dlmf.nist.gov/24.8}{24.8}, \href{https://dlmf.nist.gov/24.8.E1}{24.8.1}, \href{https://dlmf.nist.gov/25.2}{25.2}, \href{https://dlmf.nist.gov/25.4}{25.4}, \href{https://dlmf.nist.gov/25.10}{25.10}, \href{https://dlmf.nist.gov/25.11}{25.11}, \href{https://dlmf.nist.gov/28.4.E4}{28.4.4} and \href{https://dlmf.nist.gov/28.6}{28.6}},
  year = {2026},
  url = {https://dlmf.nist.gov/}
}

@book{Newton,
  author = {Roger G. Newton},
  title = {{Scattering Theory of Waves and Particles}},
  edition = {Second},
  publisher = {Springer},
  year = {1982},
  isbn = {9783642881282},
  doi = {10.1007/978-3-642-88128-2},
  note = {\mbox{\href{https://doi.org/10.1007/978-3-642-88128-2}{doi:\,10.1007/978-3-642-88128-2}}}
}

@article{Nuss,
  author = {H. M. Nussenzveig},
  title = {{The poles of the {$S$}-matrix of a rectangular potential well or barrier}},
  journal = {Nuclear Physics},
  volume = {11},
  pages = {499--521},
  year = {1959},
  doi = {10.1016/0029-5582(59)90293-7},
  note = {\mbox{\href{https://doi.org/10.1016/0029-5582(59)90293-7}{doi:\,10.1016/0029-5582(59)90293-7}}}
}

@article{Ober,
  author = {Raimund Ober},
  title = {{A note on a system theoretic approach to a conjecture by {Peller--Khrushchev}: the general case}},
  journal = {IMA Journal of Mathematical Control and Information},
  volume = {7},
  number = {1},
  pages = {35--45},
  year = {1990},
  doi = {10.1093/imamci/7.1.35},
  note = {\mbox{\href{https://doi.org/10.1093/imamci/7.1.35}{doi:\,10.1093/imamci/7.1.35}}}
}

@article{PK,
  author = {V. V. Peller and S. V. Khrushchev},
  title = {{{Hankel} operators, best approximations, and stationary {Gaussian} processes}},
  journal = {Russian Mathematical Surveys},
  volume = {37},
  number = {1},
  pages = {61--144},
  year = {1982},
  doi = {10.1070/RM1982v037n01ABEH003192},
  note = {\mbox{\href{https://doi.org/10.1070/RM1982v037n01ABEH003192}{doi:\,10.1070/RM1982v037n01ABEH003192}}}
}

@article{P08,
  author = {Doug Pickrell},
  title = {{Homogeneous Poisson structures on loop spaces of symmetric spaces}},
  journal = {Symmetry, Integrability and Geometry: Methods and Applications},
  volume = {4},
  pages = {069},
  year = {2008},
  doi = {10.3842/SIGMA.2008.069},
  archivePrefix = {arXiv},
  eprint = {0801.3277},
  note = {\mbox{\href{https://doi.org/10.3842/SIGMA.2008.069}{doi:\,10.3842/SIGMA.2008.069}}, \mbox{\href{https://arxiv.org/abs/0801.3277}{arXiv:0801.3277}}}
}

@article{P11,
  author = {Doug Pickrell},
  title = {{Loops in $SU(2)$ and factorization}},
  journal = {Journal of Functional Analysis},
  volume = {260},
  number = {8},
  pages = {2191--2221},
  year = {2011},
  doi = {10.1016/j.jfa.2011.01.001},
  archivePrefix = {arXiv},
  eprint = {0903.4983},
  note = {\mbox{\href{https://doi.org/10.1016/j.jfa.2011.01.001}{doi:\,10.1016/j.jfa.2011.01.001}}, \mbox{\href{https://arxiv.org/abs/0903.4983}{arXiv:0903.4983}}}
}

@article{Pronska,
  author = {N. I. Pronska},
  title = {{Asymptotics of eigenvalues and eigenfunctions of energy-dependent {Sturm--Liouville} equations}},
  journal = {Matematychni Studii},
  volume = {40},
  number = {1},
  pages = {38--52},
  year = {2013},
  doi = {10.30970/ms.40.1.38-52},
  archivePrefix = {arXiv},
  eprint = {1306.2450},
  note = {\mbox{\href{https://doi.org/10.30970/ms.40.1.38-52}{doi:\,10.30970/ms.40.1.38-52}}, \mbox{\href{https://arxiv.org/abs/1306.2450}{arXiv:1306.2450}}}
}

@article{RogozhinSilbermann2007,
  author = {A. Rogozhin and B. Silbermann},
  title = {{Banach algebras of operator sequences: approximation numbers}},
  journal = {Journal of Operator Theory},
  volume = {57},
  pages = {325--346},
  year = {2007},
  url = {https://jot.theta.ro/jot/archive/2007-057-002/2007-057-002-006.pdf},
  note = {\href{https://jot.theta.ro/jot/archive/2007-057-002/2007-057-002-006.pdf}{Journal article}}
}

@article{Salamon,
  author = {P. Salamon and R. G. Lovas and {Id Betan}, R. M. and T. Vertse and L. Balkay},
  title = {{Strictly finite-range potential for light and heavy nuclei}},
  journal = {Physical Review C},
  volume = {89},
  number = {5},
  pages = {054609},
  year = {2014},
  doi = {10.1103/PhysRevC.89.054609},
  archivePrefix = {arXiv},
  eprint = {1210.1721},
  note = {\mbox{\href{https://doi.org/10.1103/PhysRevC.89.054609}{doi:\,10.1103/PhysRevC.89.054609}}, \mbox{\href{https://arxiv.org/abs/1210.1721}{arXiv:1210.1721}}}
}

@incollection{Sandstede,
  author = {Bj{\"o}rn Sandstede},
  title = {{Stability of travelling waves}},
  editor = {Bernold Fiedler},
  booktitle = {Handbook of Dynamical Systems},
  volume = {2},
  pages = {983--1055},
  publisher = {North-Holland},
  year = {2002},
  doi = {10.1016/S1874-575X(02)80039-X},
  note = {\mbox{\href{https://doi.org/10.1016/S1874-575X(02)80039-X}{doi:\,10.1016/S1874-575X(02)80039-X}}}
}

@article{Sarason,
  author = {Donald Sarason},
  title = {{Generalized interpolation in {$H^\infty$}}},
  journal = {Transactions of the American Mathematical Society},
  volume = {127},
  number = {2},
  pages = {179--203},
  year = {1967},
  doi = {10.1090/S0002-9947-1967-0208383-8},
  note = {\mbox{\href{https://doi.org/10.1090/S0002-9947-1967-0208383-8}{doi:\,10.1090/S0002-9947-1967-0208383-8}}}
}

@article{Scott,
  author = {Simon Scott},
  title = {{Splitting the curvature of the determinant line bundle}},
  journal = {Proceedings of the American Mathematical Society},
  volume = {128},
  number = {9},
  pages = {2763--2775},
  year = {2000},
  doi = {10.1090/S0002-9939-99-05311-3},
  archivePrefix = {arXiv},
  eprint = {math/9812124},
  note = {\mbox{\href{https://doi.org/10.1090/S0002-9939-99-05311-3}{doi:\,10.1090/S0002-9939-99-05311-3}}, \mbox{\href{https://arxiv.org/abs/math/9812124}{arXiv:math/9812124}}}
}

@article{Silvester,
  author = {John R. Silvester},
  title = {{Determinants of block matrices}},
  journal = {The Mathematical Gazette},
  volume = {84},
  number = {501},
  pages = {460--467},
  year = {2000},
  doi = {10.2307/3620776},
  note = {\mbox{\href{https://doi.org/10.2307/3620776}{doi:\,10.2307/3620776}}}
}

@techreport{Soderstrom,
  author = {Torsten S{\"o}derstr{\"o}m},
  title = {{Perturbation results for singular values}},
  number = {1999-001},
  institution = {Uppsala University},
  year = {1999},
  url = {https://www.diva-portal.org/smash/get/diva2:1861798/FULLTEXT01.pdf},
  note = {\href{https://www.diva-portal.org/smash/get/diva2:1861798/FULLTEXT01.pdf}{Full text}}
}

@misc{Statnik,
  author = {Evgeny Statnik},
  title = {{Singular loci of sparse resultants}},
  howpublished = {\mbox{\href{https://arxiv.org/abs/2110.13872v2}{arXiv:2110.13872v2}}},
  year = {2022},
  archivePrefix = {arXiv},
  eprint = {2110.13872v2}
}

@book{Sturmfels,
  author = {Bernd Sturmfels},
  title = {{Solving Systems of Polynomial Equations}},
  series = {CBMS Regional Conference Series in Mathematics},
  volume = {97},
  publisher = {American Mathematical Society},
  year = {2002},
  doi = {10.1090/cbms/097},
  note = {\mbox{\href{https://doi.org/10.1090/cbms/097}{doi:\,10.1090/cbms/097}}}
}

@article{TW,
  author = {Craig A. Tracy and Harold Widom},
  title = {{Level spacing distributions and the {Bessel} kernel}},
  journal = {Communications in Mathematical Physics},
  volume = {161},
  number = {2},
  pages = {289--309},
  year = {1994},
  doi = {10.1007/BF02099779},
  archivePrefix = {arXiv},
  eprint = {hep-th/9304063},
  note = {\mbox{\href{https://doi.org/10.1007/BF02099779}{doi:\,10.1007/BF02099779}}, \mbox{\href{https://arxiv.org/abs/hep-th/9304063}{arXiv:hep-th/9304063}}}
}

@article{TradlerWilsonZeinalian2016,
  author = {T. Tradler and S. O. Wilson and M. Zeinalian},
  title = {{One more proof of the index formula for block Toeplitz operators}},
  journal = {Journal of Operator Theory},
  volume = {76},
  number = {1},
  pages = {171--174},
  year = {2016},
  doi = {10.7900/jot.2015oct22.2075},
  note = {\mbox{\href{https://doi.org/10.7900/jot.2015oct22.2075}{doi:\,10.7900/jot.2015oct22.2075}}}
}

@article{Treil2004,
  author = {S. Treil},
  title = {{Lower bounds in the matrix corona theorem and the codimension one conjecture}},
  journal = {Geometric and Functional Analysis},
  volume = {14},
  number = {5},
  pages = {1118--1133},
  year = {2004},
  doi = {10.1007/s00039-004-0485-4},
  note = {\mbox{\href{https://doi.org/10.1007/s00039-004-0485-4}{doi:\,10.1007/s00039-004-0485-4}}}
}

@article{Treil1985,
  author = {S. R. Treil'},
  title = {{Moduli of {Hankel} operators and a problem of {V. V. Peller} and {S. V. Khrushchev}}},
  journal = {Zapiski Nauchnykh Seminarov LOMI},
  volume = {141},
  pages = {39--55},
  year = {1985},
  relateddoi = {10.1007/bf01327038},
  url = {https://www.mathnet.ru/eng/znsl4087},
  note = {\href{https://www.mathnet.ru/eng/znsl4087}{Russian original}. English translation in \emph{Journal of Soviet Mathematics}, 37(5):1287--1296, 1987, \mbox{\href{https://doi.org/10.1007/bf01327038}{doi:\,10.1007/bf01327038}}}
}

@article{Treil,
  author = {Sergei Treil},
  title = {{The stable rank of the algebra $H^\infty$ equals 1}},
  journal = {Journal of Functional Analysis},
  volume = {109},
  number = {1},
  pages = {130--154},
  year = {1992},
  doi = {10.1016/0022-1236(92)90015-B},
  note = {\mbox{\href{https://doi.org/10.1016/0022-1236(92)90015-B}{doi:\,10.1016/0022-1236(92)90015-B}}}
}

@article{VT,
  author = {V. I. Vasyunin and S. R. Treil'},
  title = {{The inverse spectral problem for the modulus of a {Hankel} operator}},
  journal = {Algebra i Analiz},
  volume = {1},
  number = {4},
  pages = {54--66},
  year = {1989},
  url = {https://www.mathnet.ru/eng/aa31},
  note = {\href{https://www.mathnet.ru/eng/aa31}{Russian original}. English translation in \emph{Leningrad Mathematical Journal}, 1(4):859--870, 1990}
}

@article{WB,
  author = {Sander Wahls and Holger Boche},
  title = {{Lower bounds on the infima in some {$\mathcal H_\infty$} optimization problems}},
  journal = {IEEE Transactions on Automatic Control},
  volume = {57},
  number = {3},
  pages = {788--793},
  year = {2012},
  doi = {10.1109/TAC.2011.2168913},
  note = {\mbox{\href{https://doi.org/10.1109/TAC.2011.2168913}{doi:\,10.1109/TAC.2011.2168913}}}
}

@article{WahlsBochePohl2009,
  author = {Sander Wahls and Holger Boche and Volker Pohl},
  title = {{Zero-forcing precoding for frequency selective MIMO channels with $H^\infty$ criterion and causality constraint}},
  journal = {Signal Processing},
  volume = {89},
  number = {9},
  pages = {1754--1761},
  year = {2009},
  doi = {10.1016/j.sigpro.2009.03.010},
  archivePrefix = {arXiv},
  eprint = {0803.0428},
  note = {\mbox{\href{https://doi.org/10.1016/j.sigpro.2009.03.010}{doi:\,10.1016/j.sigpro.2009.03.010}}, \mbox{\href{https://arxiv.org/abs/0803.0428}{arXiv:0803.0428}}}
}

@article{Widom,
  author = {Harold Widom},
  title = {{Asymptotic behavior of block Toeplitz matrices and determinants. II}},
  journal = {Advances in Mathematics},
  volume = {21},
  number = {1},
  pages = {1--29},
  year = {1976},
  doi = {10.1016/0001-8708(76)90113-4},
  note = {\mbox{\href{https://doi.org/10.1016/0001-8708(76)90113-4}{doi:\,10.1016/0001-8708(76)90113-4}}}
}

@article{Wiersig,
  author = {Jan Wiersig},
  title = {{Petermann factors and phase rigidities near exceptional points}},
  journal = {Physical Review Research},
  volume = {5},
  number = {3},
  pages = {033042},
  year = {2023},
  doi = {10.1103/PhysRevResearch.5.033042},
  archivePrefix = {arXiv},
  eprint = {2304.00764},
  note = {\mbox{\href{https://doi.org/10.1103/PhysRevResearch.5.033042}{doi:\,10.1103/PhysRevResearch.5.033042}}, \mbox{\href{https://arxiv.org/abs/2304.00764}{arXiv:2304.00764}}}
}

@article{Wu,
  author = {Xuewen Wu},
  title = {{Inverse eigenvalue problems for singular rank one perturbations of a {Sturm--Liouville} operator}},
  journal = {Advances in Mathematical Physics},
  volume = {2021},
  pages = {1681873},
  year = {2021},
  doi = {10.1155/2021/1681873},
  note = {\mbox{\href{https://doi.org/10.1155/2021/1681873}{doi:\,10.1155/2021/1681873}}}
}

@misc{Jensen,
  author = {Henning Wunderlich},
  title = {{Finite-radius {Jensen} and relative-entropy formulations of the {Balazard--Saias--Yor} criterion}},
  howpublished = {\mbox{\href{https://arxiv.org/abs/2610.10584}{arXiv:2610.10584}}},
  year = {2026},
  archivePrefix = {arXiv},
  eprint = {2610.10584}
}

@article{XG,
  author = {Gen-Qi Xu and Bao-Zhu Guo},
  title = {{Riesz basis property of evolution equations in {Hilbert} spaces and application to a coupled string equation}},
  journal = {SIAM Journal on Control and Optimization},
  volume = {42},
  number = {3},
  pages = {966--984},
  year = {2003},
  doi = {10.1137/S0363012901400081},
  note = {\mbox{\href{https://doi.org/10.1137/S0363012901400081}{doi:\,10.1137/S0363012901400081}}}
}

@article{Yang,
  author = {Rongwei Yang},
  title = {{A trace formula for isometric pairs}},
  journal = {Proceedings of the American Mathematical Society},
  volume = {131},
  number = {2},
  pages = {533--541},
  year = {2003},
  doi = {10.1090/S0002-9939-02-06687-X},
  note = {\mbox{\href{https://doi.org/10.1090/S0002-9939-02-06687-X}{doi:\,10.1090/S0002-9939-02-06687-X}}}
}

@misc{ZT,
  author = {Peiran Zhang and Roumei Tian and Yufeng Lu and Yixin Yang and Chao Zu},
  title = {{Compactness of products and commutators of inner projections}},
  howpublished = {\mbox{\href{https://arxiv.org/abs/2604.22284}{arXiv:2604.22284}}},
  year = {2026},
  archivePrefix = {arXiv},
  eprint = {2604.22284}
}

@article{ZQC,
  author = {Min Zhao and Jiangang Qi and Xiao Chen},
  title = {{A new approach to inverse {Sturm--Liouville} problems based on point interaction}},
  journal = {Journal of Mathematical Physics},
  volume = {66},
  number = {3},
  pages = {033502},
  year = {2025},
  doi = {10.1063/5.0230925},
  archivePrefix = {arXiv},
  eprint = {2407.17223},
  note = {\mbox{\href{https://doi.org/10.1063/5.0230925}{doi:\,10.1063/5.0230925}}, \mbox{\href{https://arxiv.org/abs/2407.17223}{arXiv:2407.17223}}}
}

@article{HoltzTyaglov,
  author = {Olga Holtz and Mikhail Tyaglov},
  title = {{Structured matrices, continued fractions, and root localization of polynomials}},
  journal = {SIAM Review},
  volume = {54},
  number = {3},
  pages = {421--509},
  year = {2012},
  doi = {10.1137/090781127},
  archivePrefix = {arXiv},
  eprint = {0912.4703},
  note = {\mbox{\href{https://doi.org/10.1137/090781127}{doi:\,10.1137/090781127}}, \mbox{\href{https://arxiv.org/abs/0912.4703v3}{arXiv:0912.4703v3}}}
}

@article{ItoNakatsukasa,
  author = {Shinji Ito and Yuji Nakatsukasa},
  title = {{Stable polefinding and rational least-squares fitting via eigenvalues}},
  journal = {Numerische Mathematik},
  volume = {139},
  number = {3},
  pages = {633--682},
  year = {2018},
  doi = {10.1007/s00211-018-0948-4},
  note = {\mbox{\href{https://doi.org/10.1007/s00211-018-0948-4}{doi:\,10.1007/s00211-018-0948-4}}}
}

@misc{ParkTame,
  author = {Efton Park},
  title = {{The tame symbol and determinants of {Toeplitz} operators}},
  archivePrefix = {arXiv},
  eprint = {0905.4510},
  year = {2010},
  note = {\mbox{\href{https://arxiv.org/abs/0905.4510v2}{arXiv:0905.4510v2}}}
}

@article{Piorkowski,
  author = {Mateusz Piorkowski},
  title = {{Arctic curves of periodic dimer models and generalized discriminants}},
  journal = {Selecta Mathematica. New Series},
  volume = {32},
  number = {5},
  pages = {99},
  year = {2026},
  doi = {10.1007/s00029-026-01210-5},
  archivePrefix = {arXiv},
  eprint = {2410.17138},
  note = {\mbox{\href{https://doi.org/10.1007/s00029-026-01210-5}{doi:\,10.1007/s00029-026-01210-5}}, \mbox{\href{https://arxiv.org/abs/2410.17138}{arXiv:2410.17138}}}
}

@inproceedings{RoyHermite,
  author = {Marie-Fran\c{c}oise Roy},
  title = {{Subdiscriminants of symmetric matrices are sums of squares}},
  editor = {Thierry Coquand and Henri Lombardi and Marie-Fran\c{c}oise Roy},
  booktitle = {Mathematics, Algorithms, Proofs},
  series = {Dagstuhl Seminar Proceedings},
  volume = {5021},
  pages = {1--4},
  year = {2006},
  publisher = {Schloss Dagstuhl~--~Leibniz-Zentrum f{\"u}r Informatik},
  address = {Dagstuhl, Germany},
  doi = {10.4230/DagSemProc.05021.20},
  note = {\mbox{\href{https://doi.org/10.4230/DagSemProc.05021.20}{doi:\,10.4230/DagSemProc.05021.20}}}
}

@article{AMR,
  author = {Victor M. Adukov and Gennady Mishuris and Sergei V. Rogosin},
  title = {{Exact conditions for preservation of the partial indices of a perturbed triangular $2\times 2$ matrix function}},
  journal = {Proceedings of the Royal Society A: Mathematical, Physical and Engineering Sciences},
  volume = {476},
  number = {2237},
  pages = {20200099},
  year = {2020},
  doi = {10.1098/rspa.2020.0099},
  note = {\mbox{\href{https://doi.org/10.1098/rspa.2020.0099}{doi:\,10.1098/rspa.2020.0099}}, \href{https://research.aber.ac.uk/en/publications/exact-conditions-for-preservation-of-the-partial-indices-of-a-per/}{Aberystwyth repository}}
}

@article{BY,
  author = {Dmitry Batenkov and Yosef Yomdin},
  title = {{Geometry and singularities of the {Prony} mapping}},
  journal = {Journal of Singularities},
  volume = {10},
  pages = {1--25},
  year = {2014},
  doi = {10.5427/jsing.2014.10a},
  note = {\mbox{\href{https://doi.org/10.5427/jsing.2014.10a}{doi:\,10.5427/jsing.2014.10a}}, \href{https://www.journalofsing.org/volume10/batenkov-yomdin.pdf}{open text}}
}

@article{Chen,
  author = {Haotian Chen},
  title = {{On locating the zeros and poles of a meromorphic function}},
  journal = {Journal of Computational and Applied Mathematics},
  volume = {402},
  pages = {113796},
  year = {2022},
  doi = {10.1016/j.cam.2021.113796},
  archivePrefix = {arXiv},
  eprint = {2103.09047},
  note = {\mbox{\href{https://doi.org/10.1016/j.cam.2021.113796}{doi:\,10.1016/j.cam.2021.113796}}, \mbox{\href{https://arxiv.org/abs/2103.09047}{arXiv:2103.09047}}}
}

@article{Chy,
  author = {Igor E. Chyzhykov},
  title = {{Asymptotic behaviour of $p$th means of analytic and subharmonic functions in the unit disc and angular distribution of zeros}},
  journal = {Israel Journal of Mathematics},
  volume = {236},
  number = {2},
  pages = {931--957},
  year = {2020},
  doi = {10.1007/s11856-020-1996-x},
  archivePrefix = {arXiv},
  eprint = {1509.02141},
  note = {\mbox{\href{https://doi.org/10.1007/s11856-020-1996-x}{doi:\,10.1007/s11856-020-1996-x}}, \mbox{\href{https://arxiv.org/abs/1509.02141v2}{arXiv:1509.02141v2}} under an earlier title}
}

@article{IN,
  author = {Oleg Ivrii and Artur Nicolau},
  title = {{{Beurling--Carleson} sets, inner functions and a semi-linear equation}},
  journal = {Analysis \& PDE},
  volume = {17},
  number = {7},
  pages = {2585--2618},
  year = {2024},
  doi = {10.2140/apde.2024.17.2585},
  archivePrefix = {arXiv},
  eprint = {2210.01270},
  note = {\mbox{\href{https://doi.org/10.2140/apde.2024.17.2585}{doi:\,10.2140/apde.2024.17.2585}}, \mbox{\href{https://arxiv.org/abs/2210.01270}{arXiv:2210.01270}}}
}

@incollection{KVH,
  author = {Peter Kravanja and Marc {Van Barel} and Anny Haegemans},
  title = {{On computing zeros and poles of meromorphic functions}},
  editor = {N. Papamichael and St. Ruscheweyh and E. B. Saff},
  booktitle = {Computational Methods and Function Theory 1997},
  publisher = {World Scientific},
  address = {Singapore},
  series = {Series in Approximations and Decompositions},
  volume = {11},
  year = {1999},
  pages = {359--369},
  doi = {10.1142/9789812833044_0027},
  note = {\mbox{\href{https://doi.org/10.1142/9789812833044_0027}{doi:\,10.1142/9789812833044\_0027}}, \href{https://www.academia.edu/1472812/1999_On_Computing_Zeros_and_Poles_of_Meromorphic_Functions}{author manuscript}}
}

@article{BM,
  author = {Laurent Bus{\'e} and Bernard Mourrain},
  title = {Explicit factors of some iterated resultants and discriminants},
  journal = {Mathematics of Computation},
  volume = {78},
  number = {265},
  pages = {345--386},
  year = {2009},
  doi = {10.1090/S0025-5718-08-02111-X},
  eprint = {cs/0612050},
  archivePrefix = {arXiv},
  note = {\href{https://doi.org/10.1090/S0025-5718-08-02111-X}{Journal article}. See \mbox{\href{https://arxiv.org/pdf/cs/0612050}{arXiv:cs/0612050v2}}}
}

@article{Ball,
  author = {Keith M. Ball},
  title = {The complex plank problem},
  journal = {Bulletin of the London Mathematical Society},
  volume = {33},
  number = {4},
  pages = {433--442},
  year = {2001},
  doi = {10.1017/S002460930100813X},
  url = {https://keithmball.wordpress.com/wp-content/uploads/2011/12/plank2.pdf},
  note = {\mbox{\href{https://doi.org/10.1017/S002460930100813X}{doi:\,10.1017/S002460930100813X}}, \href{https://keithmball.wordpress.com/wp-content/uploads/2011/12/plank2.pdf}{Full text}}
}

@article{Bos,
  author = {Len Bos and Stefano {De Marchi} and Norm Levenberg},
  title = {Fekete type points for ridge function interpolation and hyperbolic potential theory},
  journal = {Publications de l'Institut Math\'ematique, Nouvelle S\'erie},
  volume = {96 (110)},
  pages = {41--48},
  year = {2014},
  doi = {10.2298/PIM1410041B},
  url = {https://www.math.unipd.it/~demarchi/papers/mastroianni.pdf},
  note = {\mbox{\href{https://doi.org/10.2298/PIM1410041B}{doi:\,10.2298/PIM1410041B}}, \href{https://www.math.unipd.it/~demarchi/papers/mastroianni.pdf}{Full text}}
}

@article{DS,
  author = {Tien-Cuong Dinh and Nessim Sibony},
  title = {Upper bound for the topological entropy of a meromorphic correspondence},
  journal = {Israel Journal of Mathematics},
  volume = {163},
  number = {1},
  pages = {29--44},
  year = {2008},
  doi = {10.1007/s11856-008-0002-9},
  archivePrefix = {arXiv},
  eprint = {math/0604507},
  note = {\mbox{\href{https://doi.org/10.1007/s11856-008-0002-9}{doi:\,10.1007/s11856-008-0002-9}}, \mbox{\href{https://arxiv.org/pdf/math/0604507}{arXiv:math/0604507}}}
}

@article{Gotou,
  author = {Rin Gotou},
  title = {Dynamical systems of correspondences on the projective line {I}: Moduli spaces and multiplier maps},
  journal = {Conformal Geometry and Dynamics},
  volume = {27},
  number = {8},
  pages = {294--321},
  year = {2023},
  doi = {10.1090/ecgd/387},
  archivePrefix = {arXiv},
  eprint = {2109.06394},
  note = {\mbox{\href{https://doi.org/10.1090/ecgd/387}{doi:\,10.1090/ecgd/387}}, \mbox{\href{https://arxiv.org/pdf/2109.06394}{arXiv:2109.06394}}}
}

@article{Wolfram,
  author = {David A. Wolfram},
  title = {A condition for associativity of univariate resultants},
  journal = {Examples and Counterexamples},
  volume = {3},
  pages = {100113},
  year = {2023},
  doi = {10.1016/j.exco.2023.100113},
  url = {https://www.researchgate.net/publication/370004243_A_Condition_for_Associativity_of_Univariate_Resultants},
  note = {\mbox{\href{https://doi.org/10.1016/j.exco.2023.100113}{doi:\,10.1016/j.exco.2023.100113}}, \href{https://www.researchgate.net/publication/370004243_A_Condition_for_Associativity_of_Univariate_Resultants}{Author record}}
}

@article{Soth,
  author = {Nat Sothanaphan},
  title = {Determinants of block matrices with noncommuting blocks},
  journal = {Linear Algebra and its Applications},
  volume = {512},
  pages = {202--218},
  year = {2017},
  doi = {10.1016/j.laa.2016.10.004},
  archivePrefix = {arXiv},
  eprint = {1805.06027},
  note = {\mbox{\href{https://doi.org/10.1016/j.laa.2016.10.004}{doi:\,10.1016/j.laa.2016.10.004}}, \mbox{\href{https://arxiv.org/pdf/1805.06027}{arXiv:1805.06027}}}
}

@article{INO,
  author = {Kei Ji Izuchi and Quang Dieu Nguyen and Sh{\^u}ichi Ohno},
  title = {Composition operators induced by analytic maps to the polydisk},
  journal = {Canadian Journal of Mathematics},
  volume = {64},
  number = {6},
  pages = {1329--1340},
  year = {2012},
  doi = {10.4153/CJM-2011-073-3},
  url = {https://www.cambridge.org/core/services/aop-cambridge-core/content/view/2A982B3A50FAD20A858E31F2D34C8564/S0008414X00009469a.pdf/composition-operators-induced-by-analytic-maps-to-the-polydisk.pdf},
  note = {\mbox{\href{https://doi.org/10.4153/CJM-2011-073-3}{doi:\,10.4153/CJM-2011-073-3}}, \href{https://www.cambridge.org/core/services/aop-cambridge-core/content/view/2A982B3A50FAD20A858E31F2D34C8564/S0008414X00009469a.pdf/composition-operators-induced-by-analytic-maps-to-the-polydisk.pdf}{Full text}}
}

@article{KS,
  author = {Rowan Killip and Barry Simon},
  title = {Sum rules for {Jacobi} matrices and their applications to spectral theory},
  journal = {Annals of Mathematics},
  volume = {158},
  number = {1},
  pages = {253--321},
  year = {2003},
  doi = {10.4007/annals.2003.158.253},
  archivePrefix = {arXiv},
  eprint = {math-ph/0112008},
  note = {\mbox{\href{https://doi.org/10.4007/annals.2003.158.253}{doi:\,10.4007/annals.2003.158.253}}, \mbox{\href{https://arxiv.org/pdf/math-ph/0112008}{arXiv:math-ph/0112008}}}
}

@article{GMPW,
  author = {Pamela Gorkin and John E. McCarthy and Sandra Pott and Brett D. Wick},
  title = {Thin sequences and the {Gram} matrix},
  journal = {Archiv der Mathematik},
  volume = {103},
  number = {1},
  pages = {93--99},
  year = {2014},
  doi = {10.1007/s00013-014-0667-8},
  archivePrefix = {arXiv},
  eprint = {1404.3088},
  note = {\mbox{\href{https://doi.org/10.1007/s00013-014-0667-8}{doi:\,10.1007/s00013-014-0667-8}}, \mbox{\href{https://arxiv.org/pdf/1404.3088}{arXiv:1404.3088}}}
}

@article{PV,
  author = {Yuval Peres and B{\'a}lint Vir{\'a}g},
  title = {Zeros of the i.i.d. {Gaussian} power series: a conformally invariant determinantal process},
  journal = {Acta Mathematica},
  volume = {194},
  number = {1},
  pages = {1--35},
  year = {2005},
  doi = {10.1007/BF02392515},
  archivePrefix = {arXiv},
  eprint = {math/0310297},
  note = {\mbox{\href{https://doi.org/10.1007/BF02392515}{doi:\,10.1007/BF02392515}}, \mbox{\href{https://arxiv.org/pdf/math/0310297}{arXiv:math/0310297}}}
}

@article{Sar07,
  author = {Donald Sarason},
  title = {Algebraic properties of truncated {Toeplitz} operators},
  journal = {Operators and Matrices},
  volume = {1},
  number = {4},
  pages = {491--526},
  year = {2007},
  doi = {10.7153/oam-01-29},
  url = {https://files.ele-math.com/articles/oam-01-29.pdf},
  note = {\mbox{\href{https://doi.org/10.7153/oam-01-29}{doi:\,10.7153/oam-01-29}}, \href{https://files.ele-math.com/articles/oam-01-29.pdf}{Full text}}
}

@article{Sar08,
  author = {Donald Sarason},
  title = {Unbounded operators commuting with restricted backward shifts},
  journal = {Operators and Matrices},
  volume = {2},
  number = {4},
  pages = {583--601},
  year = {2008},
  doi = {10.7153/oam-02-36},
  url = {https://files.ele-math.com/articles/oam-02-36.pdf},
  note = {\mbox{\href{https://doi.org/10.7153/oam-02-36}{doi:\,10.7153/oam-02-36}}, \href{https://files.ele-math.com/articles/oam-02-36.pdf}{Full text}}
}

@misc{Ash,
  author = {J. Marshall Ash},
  title = {An analytic function without boundary values},
  howpublished = {\href{https://condor.depaul.edu/mash/nolimit1.pdf}{Undated author manuscript}, Theorem~1, p.~2. Accessed 26 December 2026},
  url = {https://condor.depaul.edu/mash/nolimit1.pdf}
}

@misc{Dencic,
  author = {Du{\v s}an Den{\v c}i{\'c} and Hranislav Stankovi{\'c} and Mihailo Krsti{\'c} and Ivan Damnjanovi{\'c}},
  title = {{$q$-numerical radius of rank-one operators and the generalized Buzano inequality}},
  year = {2025},
  archivePrefix = {arXiv},
  eprint = {2503.05036},
  howpublished = {\mbox{\href{https://arxiv.org/pdf/2503.05036}{arXiv:2503.05036}}}
}

@misc{Lebl,
  author = {Ji{\v r}{\'i} Lebl},
  title = {{Tasty Bits of Several Complex Variables}},
  year = {2026},
  howpublished = {\href{https://jirilebl.github.io/scv/scv.pdf}{Version 4.5}, \S6.2},
  url = {https://jirka.org/scv/}
}

@misc{Stacks,
  author = {{The Stacks Project Authors}},
  title = {Fitting ideals},
  howpublished = {\href{https://stacks.math.columbia.edu/tag/07Z6}{The Stacks Project, Tag 07Z6}, \S15.8. Accessed 26 December 2026},
  url = {https://stacks.math.columbia.edu/tag/07Z6}
}

@incollection{Goldman,
  author = {Ron Goldman},
  title = {Algebraic geometry and geometric modeling: insight and computation},
  editor = {Mohamed Elkadi and Bernard Mourrain and Ragni Piene},
  booktitle = {Algebraic Geometry and Geometric Modeling},
  series = {Mathematics and Visualization},
  pages = {1--22},
  publisher = {Springer},
  address = {Berlin and Heidelberg},
  year = {2006},
  doi = {10.1007/978-3-540-33275-6_1},
  note = {\mbox{\href{https://doi.org/10.1007/978-3-540-33275-6_1}{doi:\,10.1007/978-3-540-33275-6\_1}}}
}

@article{Dubinin,
  author = {V. N. Dubinin},
  title = {Green energy of discrete signed measure on concentric circles},
  journal = {Izvestiya: Mathematics},
  volume = {87},
  number = {2},
  pages = {265--283},
  year = {2023},
  doi = {10.4213/im9343e},
  note = {\mbox{\href{https://doi.org/10.4213/im9343e}{doi:\,10.4213/im9343e}}}
}

@article{AK,
  author = {J. M. Ash and M. T. Karaev},
  title = {On the boundary behavior of special classes of {$C^\infty$}-functions and analytic functions},
  journal = {International Mathematical Forum},
  volume = {7},
  number = {4},
  year = {2012},
  pages = {153--166},
  url = {https://www.m-hikari.com/imf/imf-2012/1-4-2012/ashIMF1-4-2012.pdf},
  note = {\href{https://www.m-hikari.com/imf/imf-2012/1-4-2012/ashIMF1-4-2012.pdf}{Full text}}
}

@article{DyaExt,
  author = {Konstantin M. Dyakonov},
  title = {An extremal problem for functions annihilated by a {Toeplitz} operator},
  journal = {Analysis and Mathematical Physics},
  volume = {9},
  number = {3},
  pages = {1019--1029},
  year = {2019},
  doi = {10.1007/s13324-019-00291-0},
  eprint = {1812.06586},
  archivePrefix = {arXiv},
  note = {\mbox{\href{https://doi.org/10.1007/s13324-019-00291-0}{doi:\,10.1007/s13324-019-00291-0}}, \mbox{\href{https://arxiv.org/pdf/1812.06586}{arXiv:1812.06586}}}
}

@article{DyaRev,
  author = {Konstantin M. Dyakonov},
  title = {A reverse {Schwarz--Pick} inequality},
  journal = {Computational Methods and Function Theory},
  volume = {13},
  number = {3},
  pages = {449--457},
  year = {2013},
  doi = {10.1007/s40315-013-0029-8},
  eprint = {1308.3016},
  archivePrefix = {arXiv},
  note = {\mbox{\href{https://doi.org/10.1007/s40315-013-0029-8}{doi:\,10.1007/s40315-013-0029-8}}, \mbox{\href{https://arxiv.org/pdf/1308.3016}{arXiv:1308.3016}}}
}

@article{MO,
  author = {Nazar Miheisi and Ryan O'Loughlin},
  title = {{Szeg\H{o}} limit theorem for truncated {Toeplitz} operators},
  journal = {Integral Equations and Operator Theory},
  volume = {97},
  number = {1},
  pages = {8},
  year = {2025},
  doi = {10.1007/s00020-025-02793-y},
  eprint = {2404.03087},
  archivePrefix = {arXiv},
  note = {\mbox{\href{https://doi.org/10.1007/s00020-025-02793-y}{doi:\,10.1007/s00020-025-02793-y}}, \mbox{\href{https://arxiv.org/pdf/2404.03087}{arXiv:2404.03087}}}
}

@article{INArea,
  author = {Oleg Ivrii and Artur Nicolau},
  title = {Analytic mappings of the unit disk which almost preserve hyperbolic area},
  journal = {Proceedings of the London Mathematical Society},
  volume = {129},
  number = {5},
  pages = {e70001},
  year = {2024},
  doi = {10.1112/plms.70001},
  eprint = {2403.02798},
  archivePrefix = {arXiv},
  note = {\mbox{\href{https://doi.org/10.1112/plms.70001}{doi:\,10.1112/plms.70001}}, \mbox{\href{https://arxiv.org/pdf/2403.02798}{arXiv:2403.02798}}}
}

@article{BDSS,
  author = {Neeru Bala and Kousik Dhara and Jaydeb Sarkar and Aryaman Sensarma},
  title = {Idempotent, model, and {Toeplitz} operators attaining their norms},
  journal = {Linear Algebra and its Applications},
  volume = {622},
  pages = {150--165},
  year = {2021},
  doi = {10.1016/j.laa.2021.03.032},
  eprint = {2101.03585},
  archivePrefix = {arXiv},
  note = {\mbox{\href{https://doi.org/10.1016/j.laa.2021.03.032}{doi:\,10.1016/j.laa.2021.03.032}}, \mbox{\href{https://arxiv.org/pdf/2101.03585}{arXiv:2101.03585}}}
}

@article{OM,
  author = {Oscar Ortega-Moreno},
  title = {The complex plank problem, revisited},
  journal = {Discrete \& Computational Geometry},
  volume = {71},
  number = {2},
  pages = {683--687},
  year = {2024},
  doi = {10.1007/s00454-022-00423-7},
  eprint = {2111.03961},
  archivePrefix = {arXiv},
  note = {\mbox{\href{https://doi.org/10.1007/s00454-022-00423-7}{doi:\,10.1007/s00454-022-00423-7}}, \mbox{\href{https://arxiv.org/pdf/2111.03961}{arXiv:2111.03961}}}
}

@article{Sarkar,
  author = {Srijan Sarkar},
  title = {Characterization of pure contractive multipliers and applications},
  journal = {Complex Analysis and Operator Theory},
  volume = {16},
  number = {8},
  pages = {119},
  year = {2022},
  doi = {10.1007/s11785-022-01301-z},
  eprint = {2112.08332},
  archivePrefix = {arXiv},
  note = {\mbox{\href{https://doi.org/10.1007/s11785-022-01301-z}{doi:\,10.1007/s11785-022-01301-z}}, \mbox{\href{https://arxiv.org/abs/2112.08332v1}{arXiv:2112.08332v1}} under the earlier title \emph{Pure contractive multipliers of some reproducing kernel Hilbert spaces and applications}}
}

@article{PT,
  author = {Gerlind Plonka and Manfred Tasche},
  title = {{Prony} methods for recovery of structured functions},
  journal = {GAMM-Mitteilungen},
  volume = {37},
  number = {2},
  pages = {239--258},
  year = {2014},
  doi = {10.1002/gamm.201410011},
  note = {\mbox{\href{https://doi.org/10.1002/gamm.201410011}{doi:\,10.1002/gamm.201410011}}, \href{https://num.math.uni-goettingen.de/plonka/pdfs/gamm-tma-pl-ta-rev1.pdf}{Author manuscript}}
}

@article{II,
  author = {Kou Hei Izuchi and Kei Ji Izuchi},
  title = {Mixed invariant subspaces over the bidisk {II}},
  journal = {Acta Mathematica Vietnamica},
  volume = {38},
  number = {2},
  pages = {213--239},
  year = {2013},
  doi = {10.1007/s40306-013-0016-1},
  note = {\mbox{\href{https://doi.org/10.1007/s40306-013-0016-1}{doi:\,10.1007/s40306-013-0016-1}}}
}

@article{IY,
  author = {Keiji Izuchi and Rongwei Yang},
  title = {{$N_\varphi$}-type quotient modules on the torus},
  journal = {New York Journal of Mathematics},
  volume = {14},
  pages = {431--457},
  year = {2008},
  eprint = {0707.3801},
  archivePrefix = {arXiv},
  note = {\href{https://nyjm.albany.edu/j/2008/14-21.pdf}{Published text}, \mbox{\href{https://arxiv.org/pdf/0707.3801}{arXiv:0707.3801}}}
}

@article{Maji,
  author = {Amit Maji and Aneesh Mundayadan and Jaydeb Sarkar and Sankar, T. R.},
  title = {Characterization of invariant subspaces in the polydisc},
  journal = {Journal of Operator Theory},
  volume = {82},
  number = {2},
  pages = {445--468},
  year = {2019},
  doi = {10.7900/jot.2018jun07.2204},
  eprint = {1710.09853},
  archivePrefix = {arXiv},
  note = {\mbox{\href{https://doi.org/10.7900/jot.2018jun07.2204}{doi:\,10.7900/jot.2018jun07.2204}}, \mbox{\href{https://arxiv.org/pdf/1710.09853}{arXiv:1710.09853}}}
}

@article{MS,
  author = {Amit Maji and Sankar, T. R.},
  title = {Doubly commuting mixed invariant subspaces in the polydisc},
  journal = {Bulletin des Sciences Math\'ematiques},
  volume = {172},
  pages = {103051},
  year = {2021},
  doi = {10.1016/j.bulsci.2021.103051},
  eprint = {2103.17102},
  archivePrefix = {arXiv},
  note = {\mbox{\href{https://doi.org/10.1016/j.bulsci.2021.103051}{doi:\,10.1016/j.bulsci.2021.103051}}, \mbox{\href{https://arxiv.org/pdf/2103.17102}{arXiv:2103.17102}}}
}

@incollection{Nielsen,
  author = {Frank Nielsen},
  title = {The analytic dually flat space of the mixture family of two prescribed distinct {Cauchy} distributions},
  editor = {Frank Nielsen and Arni S. R. Srinivasa Rao and C. R. Rao},
  booktitle = {Geometry and Statistics},
  series = {Handbook of Statistics},
  volume = {46},
  pages = {225--256},
  publisher = {Elsevier},
  year = {2022},
  doi = {10.1016/bs.host.2022.02.002},
  eprint = {2104.13801},
  archivePrefix = {arXiv},
  note = {\mbox{\href{https://doi.org/10.1016/bs.host.2022.02.002}{doi:\,10.1016/bs.host.2022.02.002}}, \mbox{\href{https://arxiv.org/pdf/2104.13801}{arXiv:2104.13801}}}
}

@phdthesis{Trinh,
  author = {Yen Thuan Trinh},
  title = {Option Pricing and {CVA} Calculations Using the {Monte Carlo-Tree} ({MC-Tree}) Method},
  school = {University College Cork},
  year = {2022},
  url = {https://hdl.handle.net/10468/13565},
  note = {\href{https://hdl.handle.net/10468/13565}{University repository}}
}

@article{Aron,
  author = {N. Aronszajn},
  title = {Theory of reproducing kernels},
  journal = {Transactions of the American Mathematical Society},
  volume = {68},
  number = {3},
  pages = {337--404},
  year = {1950},
  doi = {10.1090/S0002-9947-1950-0051437-7},
  note = {\mbox{\href{https://doi.org/10.1090/S0002-9947-1950-0051437-7}{doi:\,10.1090/S0002-9947-1950-0051437-7}}, \href{https://pages.stat.wisc.edu/~wahba/stat860/pdf2/aronszajn.pdf}{Published text}}
}

@article{Gam,
  author = {T. W. Gamelin},
  title = {Remarks on compact groups with ordered duals},
  journal = {Revista de la Uni\'on Matem\'atica Argentina},
  volume = {23},
  number = {3},
  pages = {97--108},
  year = {1967},
  note = {\href{https://inmabb.criba.edu.ar/revuma/pdf/v23n3/p097-108.pdf}{Published text}}
}

@incollection{Gar,
  author = {Stephan Ramon Garcia and William T. Ross},
  title = {Model spaces: a survey},
  editor = {Javad Mashreghi and Emmanuel Fricain and William Ross},
  booktitle = {Invariant Subspaces of the Shift Operator},
  series = {Contemporary Mathematics},
  volume = {638},
  pages = {197--245},
  publisher = {American Mathematical Society},
  address = {Providence, RI},
  year = {2015},
  doi = {10.1090/conm/638/12811},
  eprint = {1312.5018},
  archivePrefix = {arXiv},
  note = {\mbox{\href{https://doi.org/10.1090/conm/638/12811}{doi:\,10.1090/conm/638/12811}}, \mbox{\href{https://arxiv.org/pdf/1312.5018}{arXiv:1312.5018}}}
}

@article{Pet,
  author = {V. V. Peller and S. R. Treil},
  title = {Approximation by analytic operator functions. {F}actorizations and very badly approximable functions},
  journal = {St. Petersburg Mathematical Journal},
  volume = {17},
  number = {3},
  pages = {493--510},
  year = {2006},
  doi = {10.1090/S1061-0022-06-00917-4},
  eprint = {math/0407458},
  archivePrefix = {arXiv},
  note = {\mbox{\href{https://doi.org/10.1090/S1061-0022-06-00917-4}{doi:\,10.1090/S1061-0022-06-00917-4}}, \mbox{\href{https://arxiv.org/pdf/math/0407458}{arXiv:math/0407458}}}
}

@article{Ave,
  author = {Jonas Avelin},
  title = {Hardy spaces of analytic multifunctions},
  journal = {Mathematica Scandinavica},
  volume = {81},
  number = {1},
  pages = {127--148},
  year = {1997},
  doi = {10.7146/math.scand.a-12869},
  note = {\mbox{\href{https://doi.org/10.7146/math.scand.a-12869}{doi:\,10.7146/math.scand.a-12869}}}
}

@article{AJL,
  author = {Daniel Alpay and Palle Jorgensen and Izchak Lewkowicz},
  title = {Characterizations of families of rectangular, finite impulse response, para-unitary systems},
  journal = {Journal of Applied Mathematics and Computing},
  volume = {54},
  number = {1--2},
  pages = {395--423},
  year = {2017},
  doi = {10.1007/s12190-016-1015-x},
  eprint = {1410.0280},
  archivePrefix = {arXiv},
  note = {\mbox{\href{https://doi.org/10.1007/s12190-016-1015-x}{doi:\,10.1007/s12190-016-1015-x}}, \mbox{\href{https://arxiv.org/pdf/1410.0280}{arXiv:1410.0280}}}
}

@article{DHA,
  author = {John P. D'Angelo and Zhenghui Huo and Ming Xiao},
  title = {Proper holomorphic maps from the unit disk to some unit ball},
  journal = {Proceedings of the American Mathematical Society},
  volume = {145},
  number = {6},
  pages = {2649--2660},
  year = {2017},
  doi = {10.1090/proc/13425},
  eprint = {1608.02885},
  archivePrefix = {arXiv},
  note = {\mbox{\href{https://doi.org/10.1090/proc/13425}{doi:\,10.1090/proc/13425}}, \mbox{\href{https://arxiv.org/pdf/1608.02885}{arXiv:1608.02885}}}
}

@article{Le,
  author = {Trieu Le},
  title = {Inner functions in weighted {Hardy} spaces},
  journal = {Analysis and Mathematical Physics},
  volume = {10},
  number = {2},
  pages = {25},
  year = {2020},
  doi = {10.1007/s13324-020-00373-4},
  eprint = {1912.05715},
  archivePrefix = {arXiv},
  note = {\mbox{\href{https://doi.org/10.1007/s13324-020-00373-4}{doi:\,10.1007/s13324-020-00373-4}}, \mbox{\href{https://arxiv.org/pdf/1912.05715}{arXiv:1912.05715}}}
}

@article{Zey,
  author = {Yunus E. Zeytuncu},
  title = {Weighted {Bergman} projections and kernels: {$L^p$} regularity and zeros},
  journal = {Proceedings of the American Mathematical Society},
  volume = {139},
  number = {6},
  pages = {2105--2112},
  year = {2011},
  doi = {10.1090/S0002-9939-2010-10795-5},
  eprint = {1009.2806},
  archivePrefix = {arXiv},
  note = {\mbox{\href{https://doi.org/10.1090/S0002-9939-2010-10795-5}{doi:\,10.1090/S0002-9939-2010-10795-5}}, \mbox{\href{https://arxiv.org/pdf/1009.2806}{arXiv:1009.2806}}}
}

@article{Gav,
  author = {Ioan Gavrea},
  title = {An extension of {Buzano}'s inequality in inner product spaces},
  journal = {Mathematical Inequalities \& Applications},
  volume = {10},
  number = {2},
  pages = {281--285},
  year = {2007},
  doi = {10.7153/mia-10-24},
  note = {\mbox{\href{https://doi.org/10.7153/mia-10-24}{doi:\,10.7153/mia-10-24}}, \href{https://files.ele-math.com/articles/mia-10-24.pdf}{Published text}}
}

@article{CL,
  author = {Annie Cuyt and Lee, Wen-shin},
  title = {How to get high resolution results from sparse and coarsely sampled data},
  journal = {Applied and Computational Harmonic Analysis},
  volume = {48},
  number = {3},
  pages = {1066--1087},
  year = {2020},
  doi = {10.1016/j.acha.2018.10.001},
  eprint = {1710.09694},
  archivePrefix = {arXiv},
  note = {\mbox{\href{https://doi.org/10.1016/j.acha.2018.10.001}{doi:\,10.1016/j.acha.2018.10.001}}, \mbox{\href{https://arxiv.org/pdf/1710.09694}{arXiv:1710.09694}}}
}

@article{OSW,
  author = {Brad Osgood and Aditya Siripuram and William Wu},
  title = {Discrete sampling and interpolation: {U}niversal sampling sets for discrete bandlimited spaces},
  journal = {IEEE Transactions on Information Theory},
  volume = {58},
  number = {7},
  pages = {4176--4200},
  year = {2012},
  doi = {10.1109/TIT.2012.2193871},
  eprint = {1204.0992},
  archivePrefix = {arXiv},
  note = {\mbox{\href{https://doi.org/10.1109/TIT.2012.2193871}{doi:\,10.1109/TIT.2012.2193871}}, \mbox{\href{https://arxiv.org/pdf/1204.0992}{arXiv:1204.0992}}}
}

@article{ACM,
  author = {Boris Alexeev and Jameson Cahill and Dustin G. Mixon},
  title = {Full spark frames},
  journal = {Journal of Fourier Analysis and Applications},
  volume = {18},
  number = {6},
  pages = {1167--1194},
  year = {2012},
  doi = {10.1007/s00041-012-9235-4},
  eprint = {1110.3548},
  archivePrefix = {arXiv},
  note = {\mbox{\href{https://doi.org/10.1007/s00041-012-9235-4}{doi:\,10.1007/s00041-012-9235-4}}, \mbox{\href{https://arxiv.org/pdf/1110.3548}{arXiv:1110.3548}}}
}

@misc{Bat,
  author = {Dmitry Batenkov},
  title = {Decimated generalized {Prony} systems},
  year = {2013},
  eprint = {1308.0753},
  archivePrefix = {arXiv},
  note = {\mbox{\href{https://arxiv.org/pdf/1308.0753}{arXiv:1308.0753}}}
}

@article{BerrutTrefethen,
  author = {Jean-Paul Berrut and Lloyd N. Trefethen},
  title = {Barycentric {Lagrange} interpolation},
  journal = {SIAM Review},
  volume = {46},
  number = {3},
  pages = {501--517},
  year = {2004},
  doi = {10.1137/S0036144502417715},
  note = {\mbox{\href{https://doi.org/10.1137/S0036144502417715}{doi:\,10.1137/S0036144502417715}}, \href{https://people.maths.ox.ac.uk/trefethen/barycentric.pdf}{Published text}}
}

@article{EF,
  author = {Jan Emonds and Hartmut F\"uhr},
  title = {Strictly positive definite functions on compact abelian groups},
  journal = {Proceedings of the American Mathematical Society},
  volume = {139},
  number = {3},
  pages = {1105--1113},
  year = {2011},
  doi = {10.1090/S0002-9939-2010-10533-6},
  eprint = {1002.3017},
  archivePrefix = {arXiv},
  note = {\mbox{\href{https://doi.org/10.1090/S0002-9939-2010-10533-6}{doi:\,10.1090/S0002-9939-2010-10533-6}}, \mbox{\href{https://arxiv.org/pdf/1002.3017}{arXiv:1002.3017}}}
}

@article{YP,
  author = {Chenyang Yuan and Pablo A. Parrilo},
  title = {Maximizing products of linear forms, and the permanent of positive semidefinite matrices},
  journal = {Mathematical Programming},
  volume = {193},
  number = {1},
  pages = {499--510},
  year = {2022},
  doi = {10.1007/s10107-021-01616-3},
  note = {\mbox{\href{https://doi.org/10.1007/s10107-021-01616-3}{doi:\,10.1007/s10107-021-01616-3}}, \href{https://chenyang.co/assets/pdfs/Yuan-Parrilo2021_Article_MaximizingProductsOfLinearForm.pdf}{Published text}}
}

@misc{GSY,
  author = {Gil Goldman and Yehonatan Salman and Yosef Yomdin},
  title = {Geometry and singularities of {Prony} varieties},
  year = {2018},
  eprint = {1806.02204},
  archivePrefix = {arXiv},
  note = {\mbox{\href{https://arxiv.org/pdf/1806.02204}{arXiv:1806.02204}}}
}

@article{Garcia,
  author = {Stephan Ramon Garcia},
  title = {Conjugation, the backward shift, and {Toeplitz} kernels},
  journal = {Journal of Operator Theory},
  volume = {54},
  number = {2},
  pages = {239--250},
  year = {2005},
  note = {\href{https://www.theta.ro/jot/archive/2005-054-002/2005-054-002-002.pdf}{Published text}}
}

@article{Bou,
  author = {Blake J. Boudreaux},
  title = {Equivalent {Bergman} spaces with inequivalent weights},
  journal = {Journal of Geometric Analysis},
  volume = {29},
  number = {1},
  pages = {217--223},
  year = {2019},
  doi = {10.1007/s12220-018-9986-5},
  eprint = {1802.01099},
  archivePrefix = {arXiv},
  note = {\mbox{\href{https://doi.org/10.1007/s12220-018-9986-5}{doi:\,10.1007/s12220-018-9986-5}}, \mbox{\href{https://arxiv.org/pdf/1802.01099}{arXiv:1802.01099}}}
}

@article{LS,
  author = {Minghua Lin and Gord Sinnamon},
  title = {The generalized {Wielandt} inequality in inner product spaces},
  journal = {Eurasian Mathematical Journal},
  volume = {3},
  number = {1},
  pages = {72--85},
  year = {2012},
  eprint = {1201.6294},
  archivePrefix = {arXiv},
  note = {\mbox{\href{https://arxiv.org/pdf/1201.6294}{arXiv:1201.6294}}}
}

@article{AMT2024,
  author = {Michel Alexis and Gevorg Mnatsakanyan and Christoph Thiele},
  title = {{Quantum signal processing and nonlinear {Fourier} analysis}},
  journal = {Revista Matem{\'a}tica Complutense},
  volume = {37},
  number = {3},
  pages = {655--694},
  year = {2024},
  doi = {10.1007/s13163-024-00494-5},
  archivePrefix = {arXiv},
  eprint = {2310.12683},
  note = {\mbox{\href{https://doi.org/10.1007/s13163-024-00494-5}{doi:\,10.1007/s13163-024-00494-5}}, \mbox{\href{https://arxiv.org/abs/2310.12683v2}{arXiv:2310.12683v2}}}
}

@misc{NiSYL,
  author = {Hongkang Ni and Rahul Sarkar and Lexing Ying and Lin Lin},
  title = {{Stable inverse nonlinear fast {Fourier} transform on {$SU(2)$} with applications to quantum signal processing}},
  year = {2025},
  archivePrefix = {arXiv},
  eprint = {2505.12615},
  note = {\mbox{\href{https://arxiv.org/abs/2505.12615v2}{arXiv:2505.12615v2}}, revised 2026}
}

@inproceedings{Matiyasevich2007,
  author = {Yu. V. Matiyasevich},
  title = {{Riemann}'s zeta function: Some computations and conjectures},
  editor = {Anne-Maria Ernvall-Hyt{\"o}nen and Matti Jutila and Juhani Karhum{\"a}ki and Arto Lepist{\"o}},
  booktitle = {Proceedings of Conference on Algorithmic Number Theory 2007},
  series = {TUCS General Publication Series},
  volume = {46},
  pages = {87--112},
  address = {Turku, Finland},
  publisher = {Turku Centre for Computer Science},
  year = {2007},
  isbn = {978-952-12-2014-2},
  url = {https://logic.pdmi.ras.ru/~yumat/personaljournal/zetahiddenlife/talks/turku2007/Matiyasevich_2007.pdf},
  note = {\href{https://logic.pdmi.ras.ru/~yumat/personaljournal/zetahiddenlife/talks/turku2007/Matiyasevich_2007.pdf}{Author's copy}}
}

@article{Bagchi2006,
  author = {Bhaskar Bagchi},
  title = {On {Nyman}, {Beurling} and {Baez-Duarte}'s {Hilbert} space reformulation of the {Riemann} hypothesis},
  journal = {Proceedings of the Indian Academy of Sciences -- Mathematical Sciences},
  volume = {116},
  number = {2},
  pages = {137--146},
  year = {2006},
  doi = {10.1007/BF02829783},
  archivePrefix = {arXiv},
  eprint = {math/0607733},
  note = {\mbox{\href{https://doi.org/10.1007/BF02829783}{doi:\,10.1007/BF02829783}}, \mbox{\href{https://arxiv.org/abs/math/0607733}{arXiv:math/0607733}}}
}
\endgroup
\end{document}